\documentclass[10pt,reqno,oneside]{amsart}
\usepackage[a4paper,textwidth=158mm,textheight=240mm,centering]{geometry}
\usepackage{amsmath,amsthm,amssymb,mathtools,graphicx,xcolor}
\usepackage{mathrsfs}
\DeclareMathSizes{10}{10}{8}{6}
\DeclareFontShape{OMX}{cmex}{m}{n}{<->cmex10}{}
\ifdefined\XeTeXversion
\DeclareFontShape{TU}{lmr}{bx}{n}{<->s*[1.0]"[lmroman10-bold]:mapping=tex-text;"}{}
\DeclareFontShape{TU}{lmr}{m}{it}{<->s*[1.0]"[lmroman10-italic]:mapping=tex-text;"}{}
\fi
\definecolor{ink}{RGB}{26,49,69}
\definecolor{link}{RGB}{0,91,96}
\usepackage[colorlinks,linkcolor=link,citecolor=link,urlcolor=link,bookmarksnumbered]{hyperref}
\hypersetup{pdftitle={Symmetry Breaking and Phase Transitions in Gaussian Noise Stability},
 pdfsubject={The standard simplex, the optimal agreement probability and low-influence voting},
 pdfkeywords={Gaussian partitions, extreme values, first transition, Poisson process, plurality},
 bookmarksopen=true,bookmarksopenlevel=0,bookmarksdepth=2}
\newtheorem{theorem}{Theorem}[section]
\newtheorem{proposition}[theorem]{Proposition}
\newtheorem{lemma}[theorem]{Lemma}
\newtheorem{corollary}[theorem]{Corollary}
\theoremstyle{definition}
\newtheorem{question}[theorem]{Question}
\theoremstyle{remark}
\newtheorem{remark}[theorem]{Remark}
\ifdefined\XeTeXversion
  \newcommand{\GraphPath}[1]{}
\else
  \ifdefined\directlua
    \newcommand{\GraphPath}[1]{\pdfextension literal {q #1 Q}}
  \else
    \newcommand{\GraphPath}[1]{\pdfliteral{q #1 Q}}
  \fi
\fi
\newcommand{\R}{\mathbb R}
\newcommand{\E}{\mathbb E}
\newcommand{\PP}{\mathbb P}
\newcommand{\ind}{\mathbf 1}
\newcommand{\dd}{\,d}
\newcommand{\eps}{\varepsilon}
\newcommand{\tail}{\overline\Phi}
\newcommand{\V}{\mathcal V_\alpha}
\newcommand{\gen}{\mathcal L}
\newcommand{\av}[1]{\langle #1\rangle}
\newcommand{\gm}{\gamma_n}
\newcommand{\HH}{\mathrm{HS}}
\newcommand{\NN}{\mathcal N}

\DeclareMathOperator*{\argmax}{arg\,max}
\DeclareMathOperator{\Cov}{Cov}
\DeclareMathOperator{\Var}{Var}
\DeclareMathOperator{\law}{Law}
\DeclareMathOperator{\Exp}{Exp}

\newcommand{\boxk}{\mathcal B_k}
\DeclareMathOperator{\Inf}{Inf}
\DeclareMathOperator{\PLUR}{PLUR}
\allowdisplaybreaks[2]
\numberwithin{equation}{section}
\makeatletter
\def\ps@headings{\let\@oddfoot\@empty\let\@evenfoot\@empty
 \def\@oddhead{\normalfont\small\color{ink}\textsc{\RunningHead}\hfil\thepage}%
 \let\@evenhead\@oddhead}
\def\@settitle{\global\topskip20pt\relax\begin{center}\color{ink}\normalfont\bfseries\Large
 \baselineskip=21pt\relax\@title\par\end{center}}
\makeatother
\newcommand{\RunningHead}{Symmetry breaking in Gaussian noise stability}
\newcommand{\chapterhead}[2]{\par
 \ifdim\pagetotal<.36\textheight
   \ifdim\pagetotal>0pt\bigskip\bigskip\fi
 \else\clearpage\fi
 \renewcommand{\RunningHead}{#1.\enspace #2}
 \pdfbookmark[0]{#1. #2}{part.#1}
 \begin{center}\normalfont\large\bfseries\color{ink}#1.\quad #2\par\end{center}
 \nobreak}
\title[Symmetry breaking in Gaussian noise stability]{Symmetry Breaking and Phase Transitions\\
 in Gaussian Noise Stability}
\author{ZeHua Lu}
\thanks{Independent Researcher. ORCID: \href{https://orcid.org/0009-0000-2307-5599}{0009-0000-2307-5599}.}
\date{}
\begin{document}
\begin{abstract}
We study Gaussian noise stability for $m$ cells of equal measure,
optimizing over all finite dimensions. We disprove the Standard
Simplex and Plurality is Stablest conjectures for positive
correlations. For every fixed $0<r<1$ and all sufficiently large
$m$, replacing one Gaussian score by a constant improves on the
regular simplex.

For large $m$ we determine how the simplex first loses optimality.
At a correlation asymptotic to $\log 2/\log\log m$, it coexists
with exactly one other maximizer up to isometries and relabeling.
This partition has a curved exceptional cell and uses one fewer
dimension. A sequence of transitions, growing in length with $m$,
adds one exceptional cell at a time.

At fixed positive correlation we determine the sharp asymptotic
agreement probability and characterize all asymptotically optimal
sequences. The limiting relative gain over the simplex is strictly
positive but less than $3\times10^{-41}$. For large $m$, transitivity
on unordered pairs of labels restores exact simplex optimality
and yields the corresponding plurality bound for low-influence
voting rules.
\end{abstract}
\begingroup
\let\footnotesize\small
\maketitle
\endgroup
\vspace{-12pt}

\section{Introduction}\label{sec:first}

Two observers see correlated Gaussian vectors. Without communicating,
each must choose one of $m$ labels, each with probability $1/m$.
How often can they agree?

The standard simplex rule chooses the largest of $m$ independent
Gaussian scores. Every label has the same chance of winning. Every
label also contributes the same amount to the probability of
agreement. The problem prescribes the first equality. We show that
for many labels it is advantageous to give up the second.

\subsection{One constant score}
Let $X,Y$ be standard Gaussian vectors in $\R^n$ with joint Gaussian
law and $\Cov(X,Y)=rI_n$, $0<r<1$. For a measurable partition $f$
of Gaussian space into $m$ cells of equal measure put
\[
 S_r(f)=\PP\{f(X)=f(Y)\},\qquad
 B_{m,n}(r)=\sup_f S_r(f),\qquad B_m(r)=\sup_{n\ge1} B_{m,n}(r).
\]
Write $C_m$ for the standard simplex rule and $s_m(r)=S_r(C_m)$,
with $s_1=1$. Subtracting the mean of the scores realizes $C_m$
in dimension $m-1$. The positive-correlation Standard Simplex
Conjecture \cite[Conjecture~1.4(i)]{IM} asserts that $B_m(r)=s_m(r)$
for $m\ge3$.

To add a label to $k$ old ones, give it a constant score. It wins
when all the old scores are low. This event can be made as likely
as any other victory and yet be very unlikely conditional on an
agreement among the old labels.

Write $\Phi$ for the standard normal distribution function.
\begin{theorem}[One reserved label]\label{thm:one}
Let $m=k+1\ge3$ and let $A_{k,1}$ be the rule on $\R^k$ returning the index
of the largest entry of
\begin{equation}\label{eq:scores}
 (x_1,\ldots,x_k,q_k),\qquad q_k=\Phi^{-1}\big((k+1)^{-1/k}\big).
\end{equation}
Then $A_{k,1}$ is balanced. For every fixed $0<r<1$,
\begin{equation}\label{eq:one}
 S_r(A_{k,1})-s_{k+1}
 =\left(\frac{1-r}{1+r}+o(1)\right)\frac{s_k}{k}
 \qquad(k\to\infty),
\end{equation}
uniformly on compact subsets of $(0,1)$. For every $k\ge 2^{128}$,
\begin{equation}\label{eq:finite}
 S_{1/2}(A_{k,1})>\left(1+\frac{1}{400k}\right)s_{k+1}(1/2).
\end{equation}
\end{theorem}

The last cell is the box $(-\infty,q_k]^k$, of mass $\Phi(q_k)^k=1/(k+1)$.
Symmetry divides the remaining mass equally among the first $k$ labels.
The point of the choice is visible in the two losses
\[
 s_k-s_{k+1}\sim\frac{1-r}{1+r}\frac{s_k}{k},\qquad
 s_k-S_r(A_{k,1})=o(s_k/k).
\]
For the second estimate let $M$ be the largest old score and
$W$ the event that the same old score wins twice. Without conditioning,
$k(1-\Phi(M))$ converges to a unit exponential variable. Given $W$,
its limiting law is gamma of shape $1/(1+r)<1$ and rate one.
At the moving cutoff $\log k+o(1)$ this change suppresses the
upper tail by a factor of order $(\log k)^{-r/(1+r)}$. The
uniform tail estimate in Lemma~\ref{lem:gamma} is essential here.
Weak convergence alone would give no comparison at this cutoff.

\begin{figure}[!htb]
\centering
\begingroup\normalfont\small
\setlength{\unitlength}{1bp}
\resizebox{.97\linewidth}{!}{%
\begin{picture}(440,102)%
\put(0,0){\GraphPath{%
0.86 0.93 0.96 rg 14 22 180 78 re f 246 22 180 78 re f
0.82 0.92 0.89 rg 104 61 m 104 100 l 14 100 l 14 22 l 36.45 22 l h f
336 66.51 m 336 100 l 246 100 l 246 22 l 291.49 22 l h f
0.99 0.90 0.76 rg 104 61 m 171.55 22 l 36.45 22 l h f
336 66.51 m 380.51 22 l 291.49 22 l h f
0.16 0.26 0.33 RG 0.85 w 36.45 22 m 104 61 l 104 100 l 104 61 m 171.55 22 l S
291.49 22 m 336 66.51 l 336 100 l 336 66.51 m 380.51 22 l S
0.35 0.46 0.51 RG 0.45 w 14 22 180 78 re S 246 22 180 78 re S
0.15 0.22 0.28 rg 102.65 59.65 2.7 2.7 re f 334.65 59.65 2.7 2.7 re f
}}%
\put(54,76){\makebox(0,0){$2$}}%
\put(154,76){\makebox(0,0){$1$}}%
\put(104,35){\makebox(0,0){$3$}}%
\put(284,76){\makebox(0,0){$2$}}%
\put(388,76){\makebox(0,0){$1$}}%
\put(336,35){\makebox(0,0){$3$}}%
\put(104,9){\makebox(0,0){$\argmax\{X_1,X_2,X_3\}$}}%
\put(336,9){\makebox(0,0){$\argmax\{X_1,X_2,q_2\}$}}%
\end{picture}}%
\endgroup
\caption{Three labels illustrate the change of rule. On the left
are three equal sectors in the centered score plane. On the right
the third label wins a translated quadrant in the plane of two
independent scores. The squares mark the origins. Both rules are
balanced. The strict comparison in Theorem~\ref{thm:one} is for
large $m$.}\label{fig:cells}
\end{figure}
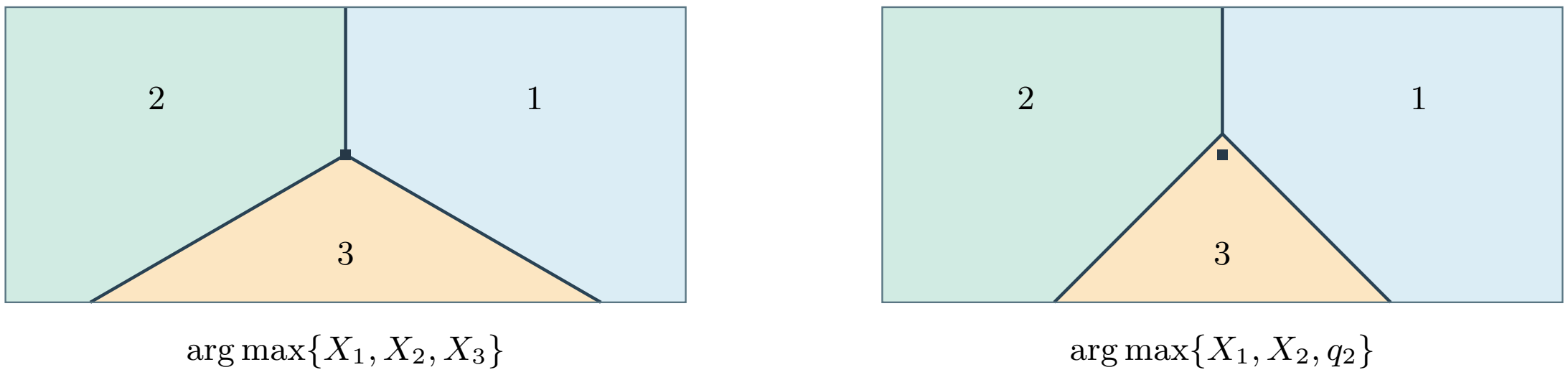

Reserving a fixed proportion of labels for a low maximum makes
the relative gain persist. Within that event a second simplex
chooses the winner.

\begin{theorem}[A fixed proportion of reserved labels]\label{thm:fixed}
For every nonempty compact set $J\subset(0,1)$ there are $c_J>0$ and
$m_J$ such that for each $m\ge m_J$ a single balanced partition $f_m$
of $\R^{m-1}$ into $m$ convex polyhedral cells satisfies
\[
 S_r(f_m)>(1+c_J)s_m(r) \qquad(r\in J).
\]
\end{theorem}

The asymptotic proofs of Theorems~\ref{thm:one} and \ref{thm:fixed}
occupy Sections~\ref{sec:maxima} and \ref{sec:comparison}. The rest of
the paper asks what the optimal partition does with the freedom
exhibited by this construction.

\subsection{The extremal problem}
We identify a partition with its vector of indicators $f_i$ and
also allow fractional rules $f_i\ge0$, $\sum_i f_i=1$,
$\E f_i=1/m$. The two observers randomize independently given
their inputs. For a scalar or vector function $h$ write
\[
 T_r h(x)=\E[h(Y)\mid X=x],\qquad
 S_r(h)=\E\langle h(X),h(Y)\rangle=\|T_{\sqrt r}h\|_2^2.
\]
In particular $S_r(f)=\sum_i S_r(f_i)$. Different rules for the
two observers cannot improve the supremum by Cauchy--Schwarz
after applying $T_{\sqrt r}$. Fractional rules give the same
supremum as partitions. Theorem~\ref{thm:compact} gives attainment,
$B_m=B_{m,m-1}$ and compactness of maximizing sequences up to
rotations, even as the ambient dimension varies.

Let $J_r(a)$ be the probability that two standard normals of
correlation $r$ both lie in the upper tail of mass $a$. We use
\[
 J=J_r(1/m),\quad u_i(f)=S_r(f_i)/J,\quad
 \alpha=(1+r)^{-1},\quad\beta=1-\alpha,\quad
 \delta=2\alpha-1=\frac{1-r}{1+r}.
\]
By Borell's theorem \cite{Borell}, each cell energy $u_i$ is
at most one. Its average over labels is $S_r(f)/(mJ)$.
Thus the question is how efficiently a partition can use the
individual half-space bounds. All logarithms are natural
unless a base is specified. We identify partitions up to null sets,
orthogonal transformations, adding unused coordinates and
permuting the labels. Effective dimension is the least dimension
in which a partition can be realized in this way.

\subsection{Historical background and relation to previous work}
For two labels the optimal rule is a half-space through the origin,
by Borell's inequality \cite{Borell} and its equality case
\cite[Theorems~1.1 and 1.3]{MN}. Its discrete counterpart is
majority. Khot, Kindler, Mossel and O'Donnell \cite{KKMO} conjectured
that among balanced voting rules in which no voter has appreciable
influence, majority is asymptotically the most stable. Mossel,
O'Donnell and Oleszkiewicz \cite[Theorem~4.4]{MOO} proved this
by an invariance principle that reduces the upper bound to a
Gaussian inequality.

What Gaussian inequality would do the same for plurality?
Subtract the mean count from each candidate's vote total. After
a common rescaling, the vector of centered counts converges to
a standard Gaussian on the zero-sum subspace. For two elections
coupled by independently resampling each ballot with probability
$1-r$, the two limiting vectors have correlation $r$ in every
direction. Taking the largest coordinate gives exactly $C_m$.
This calculation underlies the plurality conjecture of
Khot et al.\ \cite{KKMO}. Isaksson and Mossel \cite[Conjectures~1.4
and 1.9, Theorems~1.10 and 1.11]{IM} credit Mossel with the
Gaussian conjecture and establish the correspondence between
the two problems. Our counterexamples concern positive correlation.
The prediction for negative correlations that enters the analysis
of MAX-$m$-CUT in \cite{IM} is separate.

There are geometric reasons to expect the simplex to be optimal.
For three equal cells and sufficiently small positive $r$, the
planar theorem of Heilman \cite[Theorem~1.2]{HeilmanPlane} and the
dimension reduction of Heilman and Tarter \cite[Theorem~1.9]{HT}
give precisely this conclusion. At the other endpoint, the first
loss of agreement as $r\uparrow1$ for a fixed smooth partition
is proportional to its Gaussian perimeter times $\sqrt{1-r}$.
The multi-bubble theorem of Milman and Neeman \cite{MilmanNeeman}
makes the regular simplex the unique perimeter minimizer for
equal masses in dimension $n\ge m-1$. Passing from this limit to
optimality at positive noise requires a comparison with partitions
that can themselves vary with $r$. The obstructions found by
Heilman, Mossel and Neeman \cite{HMN} for shifted flat partitions
with unequal masses leave the equal-mass problem open.

Growing $m$ poses a different problem. The stability theory
for Borell's inequality \cite{MN,Eldan,Heilman} asks how well a
nearly optimal set can be approximated by a half-space. Here even
an error of order $1/m$ per cell can change a positive fraction
of all decisions. We therefore measure the error relative to the
cell mass and the deficit relative to $J_r(1/m)$
(Section~\ref{sec:rigidity}). To compare the cells we also need
to know how often several of their scores are high at once.
It is this second question that leads to the allocation problem
below.

\subsection{The first loss of symmetry}
For $m\ge4$ we prove exact simplex optimality on
$0<r\le 1/(4096m(\log m)^2)$, with a quadratic deficit
(Theorem~\ref{thm:low}). For large $m$ we determine the entire
initial interval. Put $L=\log m$ and $\ell=\log L$. As $r$ increases,
one label first ceases to compete on equal terms with the others.
Its cell occupies the lower end of the distribution of the
ordinary maximum, but its boundary depends on all the scores.

Here is a description of the new partition. Put $k=m-1$ and
work on the zero-sum space $V\subset\R^k$. For an event $D$
of Gaussian mass $1/m$ invariant under coordinate permutations,
let $P_D$ give the last label to $D$ and otherwise choose
$I=\argmax_{i\le k}x_i$. To select $D_*$, maximize $S_r(P_D)$
among such events which are lower sets in the successive gaps
$x_{(i)}-x_{(i+1)}$ between decreasingly ordered scores.
Compactness gives existence in this class. Every such maximizing
event satisfies the equation
\begin{equation}\label{eq:referenceintro}
 D_*=\left\{x:\max_{i\le k}
  \big(T_r\ind_{D_*^c\cap\{I=i\}}(x)-T_r\ind_{D_*}(x)\big)
                        \le\lambda_*\right\},
\end{equation}
where the threshold imposes the mass. Indeed, assigning $D$ where
the advantage of the best ordinary choice is smallest improves
the linearized objective, and the quadratic remainder is nonnegative.
The key facts are preservation of the order in the gaps and a
strict comparison with perturbations outside this class.

\begin{theorem}[The first two phases]\label{thm:initialintro}
For all sufficiently large $m$ there are $0<r_0<r_1<1$ such that
the complete list of maximizers of $B_m(r)$ up to equivalence is
\[
\begin{array}{c|c|c}
\text{correlation} &\text{maximizers}&\text{effective dimensions}\\ \hline
0<r<r_0 & C_m &m-1\\
r=r_0 & C_m,\ P_{D_*} &m-1,\ m-2\\
r_0<r<r_1 & P_{D_*} &m-2 .
\end{array}
\]
At $r_1$ the curved partition $P_{D_*}$ is still optimal.
Writing $\gamma_{\rm E}$ for Euler's constant, we have
\begin{align}
 r_0&=\frac{\log 2}{\ell}
 +\frac{\log 2\,(\log 2+2-\gamma_{\rm E})}{\ell^2}
 +O(\ell^{-3}),\label{eq:leadingr}\\
 r_1-r_0&\sim\frac{2(\log 2)^2}{L\ell^2}.\nonumber
\end{align}
For each $\eta>0$ and all sufficiently large $m$ depending on
$\eta$, $B_m(r)>s_m(r)$ throughout $r_0<r\le1-\eta$.
\end{theorem}

The initial interval and the first spacing follow from
Theorems~\ref{thm:firstphase} and \ref{thm:manysteps}.
Theorem~\ref{thm:firstbranch} identifies every maximizer with
one exceptional label. The symmetry used to construct $P_{D_*}$
is a conclusion for the unrestricted maximizer. In its effective
space the exceptional cell is star-shaped about the origin, has
the whole space as its convex hull and has no line segment in its
boundary (Corollary~\ref{cor:onegeometry}). At coexistence the
distance to the closest simplex in probability of disagreement
is $(2+o(1))/m$.

One might try to locate $r_0$ by solving $S_r(A_{k,1})=s_m(r)$.
This equation has exactly two solutions $r_k^-<r_k^+$ in $(0,1)$
for large $k$. The constant wins between them, and
\begin{equation}\label{eq:delayintro}
 r_k^--r_0\sim
 \frac{L}{2k\log 2}\exp\!\left(\frac{r_0^2 d_k^2}{1+r_0^2}\right),
 \qquad
 1-r_k^+\sim\frac4{\sqrt{\pi L}},\qquad
 d_k=\Phi^{-1}(1-1/k).
\end{equation}
See Theorems~\ref{thm:crossings} and \ref{thm:branchgain}.
The first discrepancy is smaller than any power of $1/L$.
At both crossings a local exchange still improves on the two
tied rules (Proposition~\ref{prop:exchange}).

\begin{corollary}\label{cor:failureinterval}
For all sufficiently large $m=k+1$, there is $b_m>r_k^+$ such
that $B_m(r)>s_m(r)$ for every $r_0<r<b_m$.
\end{corollary}
\begin{proof}
By \eqref{eq:delayintro}, $r_k^--r_0=m^{-1+o(1)}=o(r_1-r_0)$.
Thus the curved branch has already improved on the simplex by
$r_k^-$. The constant score wins from there to $r_k^+$, excluding
the endpoints. The exchange at $r_k^+$ continues to win on a
neighborhood by continuity.
\end{proof}

It follows in particular that any return to global simplex
optimality must occur closer to one than the upper crossing
of these two explicit competitors.

\subsection{Counting exceptional cells}
To see the next transition we must distinguish probabilities of
order $1/m$. Call a label exceptional in the small-correlation
analysis if $u_i(f)\le 1-r^{1/8}$. At a maximizing partition in
the transition window each such energy is $o(1)$ and every
other energy is $1-o(1)$ by \eqref{eq:fineequal}. Thus any
fixed cutoff in $(0,1)$ gives the same count there.

\begin{theorem}[The successive changes of count]\label{thm:countintro}
For any fixed $\lambda\in\R$, set
$r=r_0+(\lambda+o(1))\log 2/(L\ell^2)$. Then
\begin{equation}\label{eq:envelopeintro}
  \frac{B_m(r)-s_m(r)}{J_r(1/m)\,\beta/L}
       \longrightarrow F(\lambda)
       :=\max_{j\in\mathbb Z_{\ge0}}\{j\lambda-j\log j\},
                  \qquad 0\log0=0 .
\end{equation}
For some absolute $a_0>0$ and all sufficiently large $m$, there
are successive transitions $r_0<r_1<\cdots<r_{N_m}$ with
$N_m=\lfloor m^{a_0/\ell}\rfloor$. At $r_j$ precisely the two
counts $j,j+1$ occur among maximizers. On $(r_{j-1},r_j)$ the
only count is $j$. With
$\Lambda_j=(j+1)\log(j+1)-j\log j$,
\[
 r_j-r_{j-1}\sim\frac{\log 2}{L\ell^2}
     (\Lambda_j-\Lambda_{j-1}),\qquad
 B_m'(r_j+)-B_m'(r_j-)\sim J_{r_j}(1/m)\,\ell ,
\]
uniformly over the indicated indices, with $j\ge1$ for the spacing.
\end{theorem}

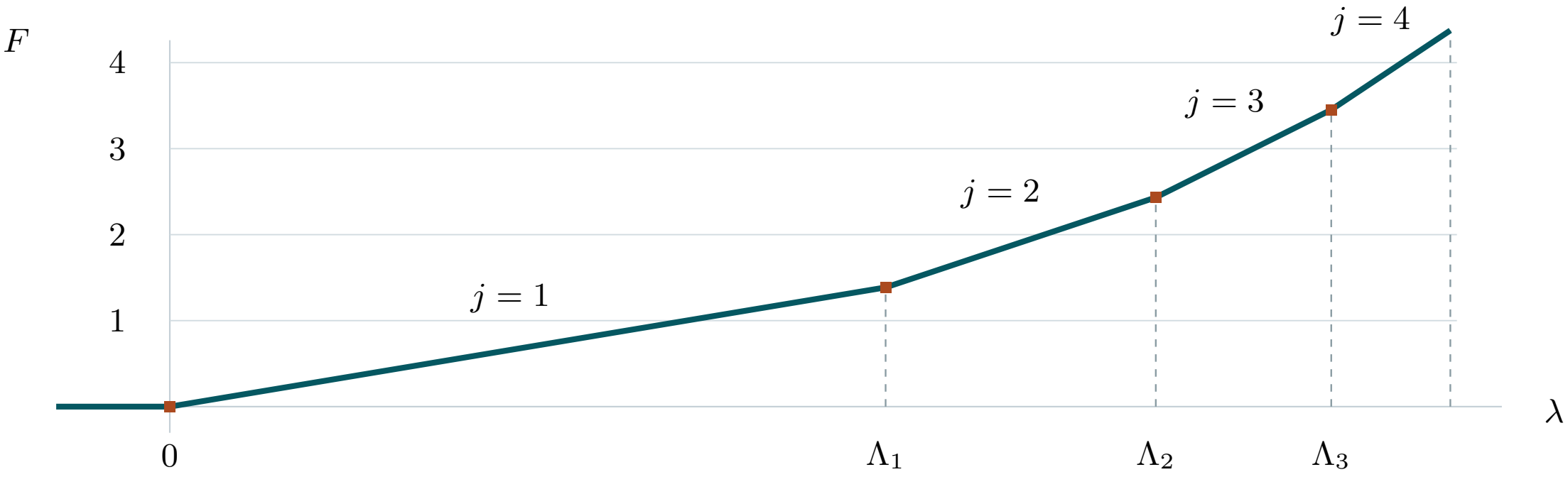
\begin{figure}[!htb]
\centering
\begingroup\normalfont\small
\setlength{\unitlength}{1bp}
\resizebox{.97\linewidth}{!}{%
\begin{picture}(440,130)%
\put(0,0){\GraphPath{%
0.77 0.81 0.84 RG 0.4 w 25 24 m 409 24 l S 53 17 m 53 122 l S
0.82 0.86 0.88 RG 0.35 w 53 47 m 397 47 l S
0.82 0.86 0.88 RG 0.35 w 53 70 m 397 70 l S
0.82 0.86 0.88 RG 0.35 w 53 93 m 397 93 l S
0.82 0.86 0.88 RG 0.35 w 53 116 m 397 116 l S
0.54 0.61 0.64 RG 0.45 w [2 2] 0 d 53 24 m 53 24 l S [] 0 d
0.02 0.34 0.38 RG 1.55 w 22.64 24 m 53 24 l S
0.54 0.61 0.64 RG 0.45 w [2 2] 0 d 244.31 24 m 244.31 55.88 l S [] 0 d
0.02 0.34 0.38 RG 1.55 w 53 24 m 244.31 55.88 l S
0.67 0.29 0.12 rg 51.5 22.5 3 3 re f
0.54 0.61 0.64 RG 0.45 w [2 2] 0 d 316.52 24 m 316.52 79.95 l S [] 0 d
0.02 0.34 0.38 RG 1.55 w 244.31 55.88 m 316.52 79.95 l S
0.67 0.29 0.12 rg 242.81 54.38 3 3 re f
0.54 0.61 0.64 RG 0.45 w [2 2] 0 d 363.41 24 m 363.41 103.4 l S [] 0 d
0.02 0.34 0.38 RG 1.55 w 316.52 79.95 m 363.41 103.4 l S
0.67 0.29 0.12 rg 315.02 78.45 3 3 re f
0.54 0.61 0.64 RG 0.45 w [2 2] 0 d 395.24 24 m 395.24 124.62 l S [] 0 d
0.02 0.34 0.38 RG 1.55 w 363.41 103.4 m 395.24 124.62 l S
0.67 0.29 0.12 rg 361.91 101.9 3 3 re f

}}%
\put(12,122){\makebox(0,0){$F$}}%
\put(423,23){\makebox(0,0){$\lambda$}}%
\put(39,47){\makebox(0,0){$1$}}%
\put(39,70){\makebox(0,0){$2$}}%
\put(39,93){\makebox(0,0){$3$}}%
\put(39,116){\makebox(0,0){$4$}}%
\put(53,11){\makebox(0,0){$0$}}%
\put(244.31,11){\makebox(0,0){$\Lambda_1$}}%
\put(144,53){\makebox(0,0){$j=1$}}%
\put(316.52,11){\makebox(0,0){$\Lambda_2$}}%
\put(275,81){\makebox(0,0){$j=2$}}%
\put(363.41,11){\makebox(0,0){$\Lambda_3$}}%
\put(335,105){\makebox(0,0){$j=3$}}%
\put(374,127){\makebox(0,0){$j=4$}}%
\end{picture}}%
\endgroup
\caption{The limiting gain $F$ in \eqref{eq:envelopeintro}.
Each slope is the number of exceptional labels. The corners occur
at $\Lambda_j$, starting with $\Lambda_0=0$. At finite $m$ the
existence of a single transition near each corner requires
control of derivatives as well as values.}\label{fig:envelope}
\end{figure}

The reason for the logarithm is that reserving $j$ labels changes
the mass of the exceptional event from $1/m$ to $j/m$. On the
exponential scale of the maximum the cutoff moves from $L$ to
$L-\log j$. To first order the cost per reserved label therefore
changes by $(\beta/L)\log j$ in units of $J$. Maximizing over $j$
gives the corners of $F$ (Theorem~\ref{thm:finesteps}).

Why is there just one change near each corner, even for a growing
number of corners? Write $W_j$ for the predicted gain at count $j$
in units of $J$, $d_j=W_{j+1}-W_j$ and $D_f=(S_r(f)-s_m)/J$.
For a small fixed $\chi>0$, Theorem~\ref{thm:manysteps} uses the
spacing $d_{j-1}-d_j\ge m^{-8\chi r}$ for $1\le j\le m^{7\chi r}$.
At any maximizer $f$ of count $j$ in the comparison window,
\[
       D_f=W_j+O(m^{-48\chi r}),\qquad
       D_f'=W_j'+O(m^{-40\chi r}).
\]
By \eqref{eq:fineequal} only adjacent counts can tie. The slope
estimate requires a separate argument with $f$ fixed
(Proposition~\ref{prop:fineslope}). As $d_j'\sim\ell$, the larger
count wins just to the right of a tie. Compactness rules out a
return (Theorem~\ref{thm:finejumps}).

\subsection{A second simplex}
Given that a label is exceptional, which of the $j$ labels wins?
A second independent simplex gives a feasible answer with a
constant threshold. The optimum allocates more mass to this group
when one of its members is particularly likely to win again.

For an optimizer with $j\ge1$ in the preceding range, let $M$ be
the maximum of a suitable family of $m-j$ ordinary projections
and put $U=mF_M(M)$, where $F_M$ is its distribution function.
There are centered simplex coordinates $Z$ for the exceptional
labels and a function $V$ with $\E V(Z)=j$ for which
\begin{equation}\label{eq:innerintro}
   \text{if }U\le V(Z),\quad
               \text{choose the exceptional label }\argmax_{i\le j}Z_i .
\end{equation}
When $U>V(Z)$ the prescription is to choose an ordinary label.
The probability of error in deciding whether to enter the
exceptional group and, on entry, which label to choose is at
most $m^{-1-1/1000}$. The two frames need not be assumed
independent. Theorem~\ref{thm:insidegeometry} gives the precise
conditional law.

Here the original question recurs. Write $w_i$ for the mass in
units of $1/m$ assigned to exceptional label $i$ at a Gaussian
observation. With $a=m^{-2}/J$, the new objective is
\[
 a\sum_{i\le j} S_r(w_i)-2\E P_0\Big(\sum_{i\le j}w_i\Big),
 \qquad w_i\ge0,\quad \E w_i=1 .
\]
The derivative of $P_0$ is the ordinary reward at the boundary
of that mass. Theorem~\ref{thm:insidereduce} gives the precise
range and error of this reduction. In this auxiliary problem
the exact maximizer is a simplex with variable total weight,
$w_i=V\ind_{\{\argmax Z=i\}}$ (Theorem~\ref{thm:insidesolve}).
For $j=1$, $V=1$. Recovering the much finer curvature in
\eqref{eq:referenceintro} requires going beyond this approximation.

For instance, when $j=2$ take $x=(G_1-G_2)/\sqrt2$ for independent
standard normals $G_i$. The larger centered score is $|x|/\sqrt2$.
Put $c_2^0=1/\sqrt\pi$ and $y=(U-2)/(8aL c_2^0)$.
By \eqref{eq:insidechange}, the threshold for $y$ converges in
$L^2$ under the Gaussian law of $x$ to $|x|/\sqrt2-1/\sqrt\pi$.
An unusually decisive inner contest makes it profitable to
admit the exceptional group even when $U$ exceeds two.

\begin{figure}[!htb]
\centering
\begingroup\normalfont\small
\setlength{\unitlength}{1bp}
\resizebox{.97\linewidth}{!}{%
\begin{picture}(440,123)%
\put(0,0){\GraphPath{%
0.94 0.96 0.97 rg 42 15 369 96 re f
0.83 0.92 0.90 rg 42 103.23 m 226.5 35.35 l 226.5 15 l 42 15 l h f
0.87 0.92 0.96 rg 226.5 35.35 m 411 103.23 l 411 15 l 226.5 15 l h f
0.24 0.34 0.40 RG 0.45 w 42 111 m 42 15 l 411 15 l S
[2.5 2.5] 0 d 42 53.4 m 411 53.4 l S [] 0 d
0.02 0.32 0.36 RG 1.15 w 42 103.23 m 226.5 35.35 l 411 103.23 l S 226.5 35.35 m 226.5 15 l S
0.24 0.34 0.40 RG 0.45 w
42 15 m 42 12 l 103.5 15 m 103.5 12 l 165 15 m 165 12 l 226.5 15 m 226.5 12 l 288 15 m 288 12 l 349.5 15 m 349.5 12 l 411 15 m 411 12 l S
42 21.4 m 39 21.4 l 42 53.4 m 39 53.4 l 42 85.4 m 39 85.4 l S
}}%
\put(226.5,86){\makebox(0,0){ordinary winner}}%
\put(109,34){\makebox(0,0){exceptional label 2}}%
\put(343,34){\makebox(0,0){exceptional label 1}}%
\put(41,119){\makebox(0,0){$y$}}%
\put(426,15){\makebox(0,0){$x$}}%
\put(29,21.4){\makebox(0,0){$-1$}}%
\put(29,53.4){\makebox(0,0){$0$}}%
\put(29,85.4){\makebox(0,0){$1$}}%
\put(42,5){\makebox(0,0){$-3$}}%
\put(103.5,5){\makebox(0,0){$-2$}}%
\put(165,5){\makebox(0,0){$-1$}}%
\put(226.5,5){\makebox(0,0){$0$}}%
\put(288,5){\makebox(0,0){$1$}}%
\put(349.5,5){\makebox(0,0){$2$}}%
\put(411,5){\makebox(0,0){$3$}}%
\end{picture}}%
\endgroup
\caption{The first correction to the inner threshold for $j=2$.
The dashed line is the constant threshold $U=2$. The two sloping
lines give the limiting threshold in the rescaled variables.}\label{fig:inner}
\end{figure}
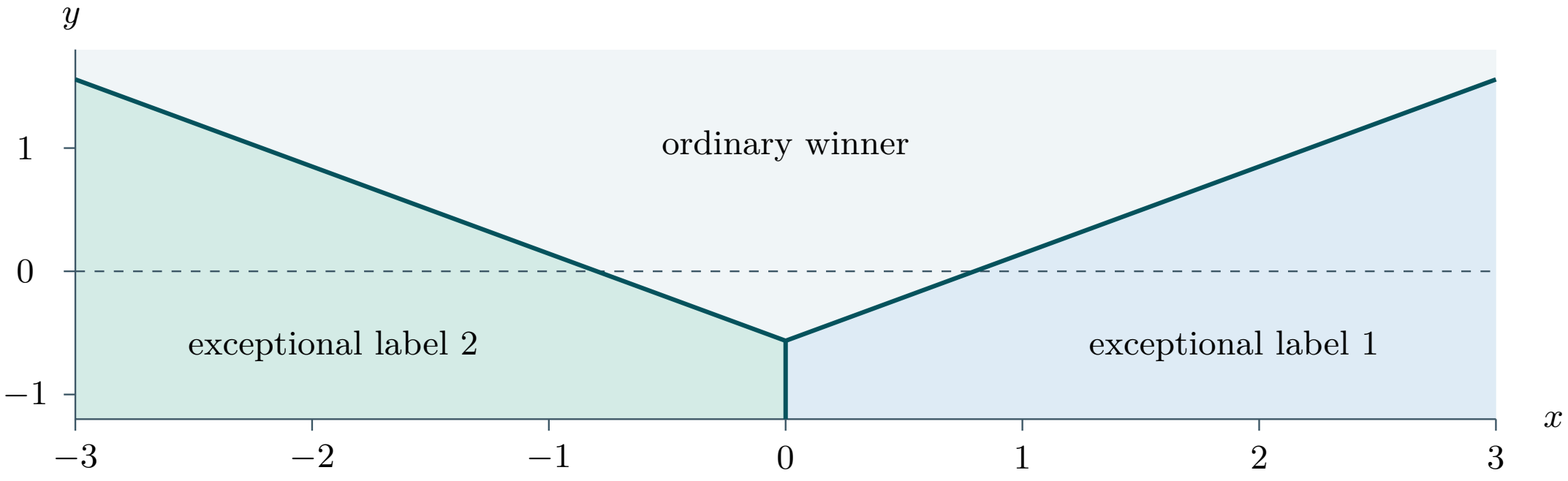

\subsection{From a number of cells to a fraction of the labels}
When $r\to0$ and $\liminf r\ell>\log 2$, put
\[
       L_0=\left(\frac{2}{\delta\Gamma(\alpha)}\right)^{1/\beta}.
\]
By Theorem~\ref{thm:weakglobal}, a maximizing partition has
asymptotically $m e^{-L_0}$ exceptional labels and
\begin{equation}\label{eq:intermediateintro}
   \frac{B_m(r)-s_m(r)}{s_m(r)}
                         \sim\frac{\delta\beta}{L_0} e^{-L_0}.
\end{equation}
One can already read the first transition scale from this formula.
The prediction of one exceptional label is $L_0=L$, or
$\beta\ell=\log 2-\log(\delta\Gamma(\alpha))$.
This extrapolation suggests the two terms in \eqref{eq:leadingr}.
It cannot determine the transition itself, where a one-label
change is as large as the entire predicted effect.

At fixed $r$ a fraction of the labels can now be reserved.
Theorem~\ref{thm:fixed} already shows the benefit of this choice.
How should the opportunities for agreement be shared if we are
free to use any number of groups?

\subsection{The sharp constant at fixed correlation}
To see the source of the sharp constant, divide the labels into
groups of proportions $\pi_j$ and give each label an independent
clock. The first clock to ring wins. Suppose for the moment that
$m\pi_j$ are integers. Let a clock in group $j$ survive past time
$t$ with probability $e^{-x_j(t)/m}$, where $x_j$ increases smoothly
from zero to infinity.
For the first arrival to have the unit exponential law we need
$\prod_j e^{-\pi_jx_j(t)}=e^{-t}$. A label in group $j$ then wins
with probability $m^{-1}\int_0^\infty e^{-t}x_j'(t)\dd t$.
Integrating by parts gives the individual mean constraints below.
For the two observers, couple corresponding
clocks using correlated Gaussian scores $Z,Z'$. The tail coordinates
$v=-m\log\Phi(Z)$ and $v'=-m\log\Phi(Z')$ have joint density
asymptotically proportional to $(vv')^{\alpha-1}$ on bounded windows.
Integrating $v^{\alpha-1}$ up to $x_j(t)$ explains the power
$x_j(t)^\alpha$ in the objective. Section~\ref{sec:construct} derives
the square by considering the two arrival times together.

Write $\av{h}=\int_0^\infty h(t)e^{-t}\dd t$. For a finite probability
vector $\pi$ with positive entries set
\begin{equation}\label{eq:alloc}
 V(\pi)=\sup\left\{\sum_j\pi_j\av{x_j^\alpha}^{\,2}:
  x_j\ge0,\quad \av{x_j}=1,\quad \sum_j\pi_jx_j(t)=t\right\},
 \qquad \V=\sup_\pi V(\pi).
\end{equation}
The functions are measurable and identities hold almost everywhere.
We impose no monotonicity here. For finite weights, Lemma~\ref{lem:price} shows how to replace
any allocation by increasing functions without decreasing the value.

\begin{theorem}[Optimal agreement]\label{thm:main}
Fix $0<r<1$. Uniformly in $n\ge1$,
\[
                B_{m,n}(r)\le (\V+o(1))mJ_r(1/m).
\]
For any sequence of dimensions $n=n_m$,
\begin{equation}\label{eq:main}
 \frac{B_{m,n}(r)}{mJ_r(1/m)}\longrightarrow\V
 \quad\Longleftrightarrow\quad
 \frac{n}{(\log m)^2}\longrightarrow\infty .
\end{equation}
Under this dimension condition,
\[
 B_{m,n}(r)\sim
 \frac{\V\,m^{-\delta}(4\pi\log m)^{-\beta}}{\alpha^2\sqrt{1-r^2}},
 \qquad
 \frac{B_{m,n}(r)}{s_m(r)}\longrightarrow
                          \frac{\V}{\Gamma(1+\alpha)^2}>1.
\]
All statements hold for partitions and for fractional rules.
\end{theorem}

One group forces $x(t)=t$ and gives $\Gamma(1+\alpha)^2$, the
simplex constant. Two groups already suffice for strict improvement.
For $L>0$, put $w=e^{-L}$ and $\pi=(1-w,w)$. Run the first group
until time $L$ and the second thereafter. This gives
\begin{equation}\label{eq:trunc}
 x_1(t)=\frac{\min(t,L)}{1-w},\qquad x_2(t)=\frac{(t-L)_+}{w}.
\end{equation}
Their objective divided by $\Gamma(1+\alpha)^2$ is
\begin{equation}\label{eq:ratio}
 (1-w)^{-\delta}P_\alpha(L)^2+w^{2-\delta},\qquad
 P_a(L)=\frac1{\Gamma(a)}\int_0^L t^{a-1}e^{-t}\dd t .
\end{equation}
The rule reserves a fraction $w$ of the labels for the event that
all the first group's scores are low. In Section~\ref{sec:comparison}
we derive \eqref{eq:ratio} directly from the law of the two maxima.
The first term alone exceeds one for large $L$, since
$1-P_\alpha(L)\le wL^{-\beta}/\Gamma(\alpha)=o(w)$ as $L\to\infty$.

At fixed $n$ the ratio in \eqref{eq:main} tends to zero by the
trace bound in Section~\ref{sec:norm}. At fixed $m$ and $n\ge m-1$,
a maximizer depends on at most $m-1$ coordinates after rotation
\cite[Theorem~1.9]{HT}. De, Mossel and Neeman \cite{DMN} obtained
dimension bounds for prescribed additive errors in stability and
output masses. Here the optimum tends to zero, so relative error
matters. There is also a quantitative link between the two regimes.
If $r\downarrow0$, $m\to\infty$ and
$d^2/\sqrt{2n}\to\kappa<\infty$, where $d=\Phi^{-1}(1-1/m)$,
Theorem~\ref{thm:weakvalue} gives
\[
 \frac{B_{m,n}(r)}{mJ}=1-2r(1-\gamma_{\rm E}+\kappa^2/2)+o(r).
\]
Thus dimensions of order $(\log m)^2$ leave a visible loss even
as the correlation tends to zero.

For $m$ a power of two this is a problem of generating $\log_2 m$
uniform bits of common randomness without communication \cite{YT}.
Ghazi and Jayram \cite{GJ} attain the exponent $\delta$ up to
polynomial factors in this bit length, using polynomially many
samples. We obtain the sharp leading factor and exact balance,
without a bound on decoding time.

\subsection{The optimal allocation}
Call $x_j$ a type and let $V_N$ be the best value in \eqref{eq:alloc}
with at most $N$ types. For $n\ge m-1$, $V_N$ is the sharp
limiting constant if the individual stabilities $\E f_i(X)f_i(Y)$
take at most $N$ values (Theorem~\ref{thm:classes}). In particular,
the simplex is asymptotically optimal among partitions whose symmetry
group acts transitively on the cells. This remains true under the
weaker condition that all individual stabilities agree.
More quantitatively,
Corollary~\ref{thm:root} bounds the excess over the simplex
constant, up to $o(1)$, by the variance of the square roots of the
normalized cell stabilities.

Set $q=1/\beta$, $p=q-1$, $b=q/2$ and $\tau=b-1$.
\begin{theorem}\label{thm:var}
The one-dimensional problem has the dual representation
\begin{equation}\label{eq:dual}
 \V=\min_{H\ge0}\left\{\av{tH(t)}:
 (2\alpha)^p u^\tau \av{(H+\delta u)^{-p}}\le1\quad(u>0)\right\}.
\end{equation}
The minimizing function is unique up to null sets. If arbitrary
probability distributions on the functions in \eqref{eq:alloc} are
allowed, the maximum is attained by a unique distribution, supported
on countably infinitely many distinct functions. Moreover,
\begin{gather}
 \Gamma(1+\alpha)^2=V_1<V_2<\cdots<\V<\Gamma(2\alpha)<1,
 \qquad 0<\V-V_N\le 1/(4N^2).\label{eq:hierarchy}
\end{gather}
\end{theorem}

For a type $x$ call $u=\av{x^\alpha}^2$ its energy. The minimizing
function $H$ can be taken strictly decreasing. Each optimal type is
determined by its energy through
\[
          x_u(t)=\left(\frac{2\alpha\sqrt u}{H(t)+\delta u}\right)^q.
\]
Unless other weights are specified, $\pi$ will denote the
optimal law of the energies. It has atoms $1>u_1>u_2>\cdots\downarrow0$
and $\V=\int u\dd\pi(u)$. The ratios $u_{j+1}/u_j$ are less than
$e^{-49}$. Both the energies and their masses are asymptotically
geometric (Theorem~\ref{thm:ladder}).

\subsection{The size of the gain}
How close is the explicit two-group partition to optimal?
\begin{theorem}\label{thm:beta}
Set
\[
   L_0=\left(\frac{2}{\delta\Gamma(\alpha)}\right)^{1/\beta},
   \qquad w_0=e^{-L_0},\qquad
   E_0=(1-w_0)^{-\delta}P_\alpha(L_0)^2-1 .
\]
For each $r\in(0,1)$ the limiting relative gain satisfies
\begin{equation}\label{eq:tiny}
 0<E_0<E_0+w_0^{2-\delta}
   <\Delta(r):=\frac{\V}{\Gamma(1+\alpha)^2}-1
   <(1+10^{-14})E_0<3\cdot10^{-41}.
\end{equation}
At either endpoint $r\downarrow0$ or $r\uparrow1$,
$\Delta(r)\sim\delta\beta e^{-L_0}/L_0$.
\end{theorem}

Why is this gain so small? For a reserved fraction $w=e^{-L}$,
the first term of \eqref{eq:ratio} gains about $\delta w$ from
reducing the first group, but loses about
$2wL^{-\beta}/\Gamma(\alpha)$ at its cutoff. These two expressions
balance at $L=L_0$, and $L_0>86.79$ throughout the range of
correlations. At this scale the next term of the gamma tail decides
the sign. Thus the explicit two-group rule at $L_0$ captures the limiting
\emph{gain itself} to relative error less than $10^{-14}$, although
every finite number of types leaves a strict gap. Here the limit in $m$
precedes either endpoint limit in $r$. At the lower endpoint the
same expression appears in \eqref{eq:intermediateintro}, where the
two parameters vary together.

As a function of $\beta=r/(1+r)$ the limiting gain is strictly
log-concave (Theorem~\ref{thm:peak}). Its unique peak satisfies
\[
 \begin{gathered}
 .48385758067<r_{\max}<.48385758069,\\
 2.588937865411316960<10^{41}\Delta(r_{\max})<2.588937865411316962
 \end{gathered}
\]
by Corollary~\ref{cor:peak}. These numbers describe the large-$m$
limit. They give no bound on the gain of an individual finite
partition at fixed $m$.

Appendix~\ref{sec:betaproof} bounds the contribution of the largest
type at a given mass by truncating a linear function. To control
the remaining mass, Appendix~\ref{sec:ladder} solves the equations
for all the types and verifies the dual inequalities between them.
Appendix~\ref{sec:peak} uses analytic continuation to control the
curvature of the gain. Only the numerical enclosure of the peak
uses computer assistance. In particular the finite counterexample
\eqref{eq:finite} and uniqueness of the peak have analytic proofs.

\subsection{The geometry of near equality}
Draw a label $I$ given $X$ with probabilities $f_i(X)$. A sequence
is asymptotically optimal if the empirical mean of the energies
$u_i(f)$ tends to $\V$.

\begin{theorem}[Characterization by projections]\label{thm:geometry}
Fix $0<r<1$ and let $m\to\infty$. A sequence of balanced rules is
asymptotically optimal if and only if there exist deterministic
unit vectors $e_i$ in the original input space and weights
$w_i\in[0,1]$ with the following properties. Put
$U_i=m\tail(e_i\cdot X)$, where $\tail=1-\Phi$. Then
\begin{equation}\label{eq:introprocess}
        \frac1m\sum_i\delta_{w_i}\Longrightarrow\pi,\qquad
                   \min_i U_i\Longrightarrow\Exp(1),
\end{equation}
and, with any measurable convention for ties,
\begin{equation}\label{eq:geometryintro}
 \PP\left(I=\argmax_i\{2\alpha\sqrt{w_i}\,U_i^{-\beta}
                          -\delta w_i\}\right)\longrightarrow1.
\end{equation}

One can take $w_i=u_i(f)$. For any two such representations
$(e_i,w_i)$ and $(\tilde e_i,\tilde w_i)$ and an index $j$ sampled
uniformly from the labels,
\[
    |w_j-u_j(f)|+\sqrt{\log m}\,|e_j-\tilde e_j|
                       \longrightarrow0\quad\mathrm{in\ probability}.
\]
\end{theorem}

The first test in \eqref{eq:introprocess} concerns only the table
of weights. The second concerns only the largest \emph{unweighted}
projection. Together they force the full limit
\[
 \sum_i\delta_{(U_i,w_i)}
        \Longrightarrow\operatorname{PPP}(\dd v\,\pi(\dd u))
                 \qquad(0<v\le B,\ B<\infty).
\]
In fact Theorem~\ref{thm:marking} shows that the law of the maximum
alone determines the joint extreme process for \emph{any}
deterministic marks with a limiting empirical distribution. This
also gives a way of constructing balanced partitions. The law of
the projected winner is within $o(1)$ in total variation of uniform,
so changing a vanishing fraction of the decisions suffices to
balance it exactly (Corollary~\ref{cor:projectbalance}).

The score in \eqref{eq:geometryintro} has two corrections. The
weight $\sqrt{w_i}$ reflects the strength of the cell, while the
price $\delta w_i$ prevents the strongest cells from winning too
often. A choice of equal weights would give the usual largest
projection. The theorem concerns disagreement at a random input.
The projected rule need only be approximately balanced, and the
directions need not form a simplex. In the reverse implication
neither the cell energies nor the agreement probability need to
be known in advance.

The types also determine the cost of using the same sequence at
a different correlation $s$. Put $\alpha_s=1/(1+s)$. Theorem~\ref{thm:transfer}
gives, for $0<s<1$ and $s\ne r$,
\[
      \lim_{m\to\infty}\frac{S_s(f)}{mJ_s(1/m)}
             =\int\av{x_u^{\alpha_s}}^2\,\pi(\dd u)
             <\mathcal V_{\alpha_s}.
\]
Thus the dependence of the optimal law on the correlation is
unavoidable even if the directions and the dimension can vary
freely with $m$.

\subsection{The cost of convexity}
The example in Theorem~\ref{thm:fixed} uses convex cells.
Nevertheless, for any $m\ge3$ and $0<r<1$, a partition attaining
$B_m(r)$ with all cells convex must be the regular simplex
(Theorem~\ref{thm:flat}). Thus whenever a convex partition beats
the simplex, every global maximizer must have a nonconvex cell.

The limiting competition helps explain this obstruction.
Two labels of equal weight compete across a hyperplane. When their
weights differ, the price difference in \eqref{eq:geometryintro}
bends the interface. This curvature has a measurable cost.

Suppose $n\ge m-1$ and each cell is a union of at most $K$ convex
sets. After normalization by $mJ_r(1/m)$ the best stability falls
short of $\V$ by order $K^{-4}$, in the sense of upper and lower
limits as $m\to\infty$ at fixed $K$ (Theorem~\ref{thm:convexity}).
The lower bound on the loss uses a two-dimensional section where
two different types compete for first place. The upper bound
comes from a partition defined by the largest of $Km$ affine
functions. Consequently, a budget of convex pieces growing
arbitrarily slowly suffices, and a bounded budget never does.

\subsection{When does the simplex regain optimality?}
A group acts on the labels and acts orthogonally on the input. We
say a rule is equivariant if applying a group element to the input
permutes the output probabilities by the same element. When the
group is transitive on unordered pairs of distinct labels, the
following bound holds for every equivariant rule in any dimension
at fixed $r$ and all sufficiently large $m$,
\begin{equation}\label{eq:symintro}
                 S_r(f)\le s_m(r)(1-c_r d_{\mathcal G}(f)^2).
\end{equation}
Here $c_r>0$ is independent of the group. The distance $d_{\mathcal G}$ is the least
probability of disagreement with a simplex respecting the action,
or one if there is none. Theorem~\ref{thm:neutral} proves that
equality with $s_m$ holds precisely for such simplices, and that the
power two is sharp. The proof must handle perturbations arbitrarily
close to ties. Asymptotic optimality within the symmetric class
would leave the sign of their effect undecided.

The two-group example transfers to voting with its fixed relative
gain. Given a nonempty compact $J\subset(0,1)$, for every sufficiently
large fixed $m$ and then every sufficiently large prime number
of voters, a single deterministic rule beats plurality throughout
$J$ (Corollary~\ref{cor:votegain}). It is exactly balanced, has
low influences and is invariant under cyclic shifts of the voters.
Changing any ballot to the winner preserves the victory. This
disproves the positive-correlation Plurality is Stablest conjecture.

Permuting voters leaves the two groups of candidates intact.
Requiring symmetry on unordered \emph{candidate} pairs restores the
plurality bound in the limit of low influences at each bounded
degree. Corollary~\ref{cor:neutral_votes} describes all equality
cases. Under full candidate neutrality they are asymptotically
weighted pluralities. Under double transitivity on
candidates and transitivity on voters, the quadratic bound
\eqref{eq:symintro} transfers with the same constant up to $o(1)$.
The distance is to the closer of the rules choosing the highest
and lowest vote count. With switch monotonicity it is the distance
to ordinary plurality (Corollary~\ref{cor:vote_stability}).

For unrestricted low-influence voting the optimum at fixed $m,r$
is exactly $B_m(r)$ in the limit (Theorem~\ref{thm:voteopt}).
Every sequence attaining it is
described, along subsequences, by a Gaussian maximizing partition
applied to linear statistics of the original ballots
(Theorem~\ref{thm:voteinverse}). Thus the changes of maximizing
count occur at the very same correlations.

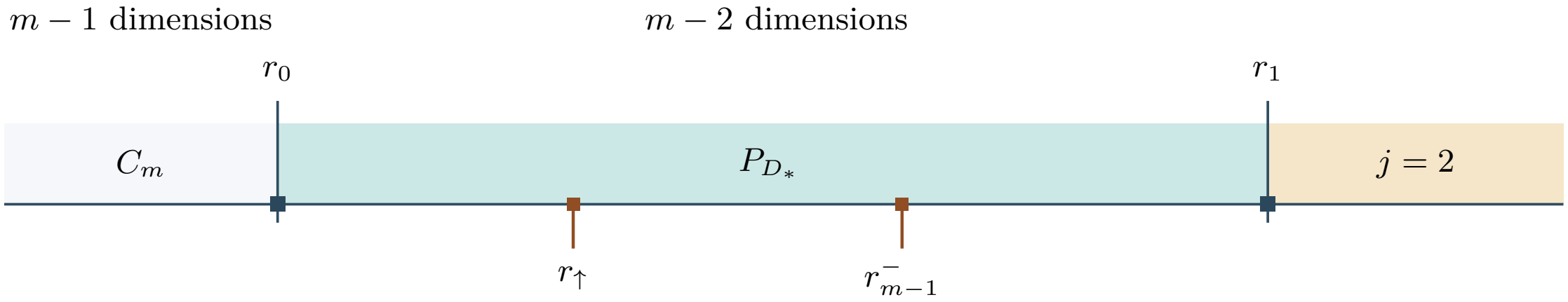
\begin{figure}[!htb]
\centering
\begingroup\normalfont\small
\setlength{\unitlength}{1bp}
\resizebox{.97\linewidth}{!}{%
\begin{picture}(440,90)%
\put(0,0){\GraphPath{%
0.96 0.97 0.98 rg 8 34 74 22 re f
0.80 0.91 0.90 rg 82 34 268 22 re f
0.96 0.90 0.79 rg 350 34 80 22 re f
0.19 0.30 0.38 RG 0.7 w 8 34 m 430 34 l S
82 29 m 82 62 l S 350 29 m 350 62 l S
0.57 0.30 0.14 RG 0.85 w 162 33 m 162 22 l S 251 33 m 251 22 l S
0.57 0.30 0.14 rg 160.2 32.2 3.6 3.6 re f 249.2 32.2 3.6 3.6 re f
0.17 0.28 0.36 rg 80 32 4 4 re f 348 32 4 4 re f
}}%
\put(45,45){\makebox(0,0){$C_m$}}%
\put(215,45){\makebox(0,0){$P_{D_*}$}}%
\put(390,45){\makebox(0,0){$j=2$}}%
\put(82,70){\makebox(0,0){$r_0$}}%
\put(350,70){\makebox(0,0){$r_1$}}%
\put(162,14){\makebox(0,0){$r_\uparrow$}}%
\put(251,14){\makebox(0,0){$r_{m-1}^-$}}%
\put(45,84){\makebox(0,0){$m-1$ dimensions}}%
\put(217,84){\makebox(0,0){$m-2$ dimensions}}%
\end{picture}}%
\endgroup
\caption{The order of the first thresholds for large $m$.
The shaded intervals refer to unrestricted Gaussian maximizers.
The lower marks locate the onset of strict improvement by monotone
voting and the lower crossing of the constant score. Distances on
the correlation axis are schematic.}\label{fig:order}
\end{figure}

Switch monotonicity separates the two problems. The exceptional
cell of $P_{D_*}$ has zero first moment, whereas every cell of
a nondegenerate Gaussian partition realizable by monotone votes
has nonzero first moment (Theorem~\ref{thm:switchlift}). Let
$r_\uparrow$ be the infimum of the correlations at which monotone
rules can beat plurality in the low-influence limit. We prove
\[
  r_\uparrow-r_0=m^{-2+o(1)},\qquad
  r_{m-1}^- -r_0=m^{-1+o(1)},\qquad
  r_1-r_0\sim\frac{2(\log 2)^2}{L\ell^2}.
\]
The first estimate is Theorem~\ref{thm:switchdelay}. These scales
give the strict ordering in Figure~\ref{fig:order}. Despite this
delay, even deterministic cyclic monotone rules attain the full
leading constant $\V$ at fixed positive correlation, with the
electorate growing first (Corollary~\ref{cor:votemonotone}).

\subsection{Methods and organization}
The main obstacle in proving the upper bound is that every cell can
depend on every coordinate. We first study one function $0\le f\le1$
of mean $1/m$. For $T_r f(x)=\E[f(Y)\mid X=x]$ and the scale $c$
in \eqref{eq:scale}, put $g=T_rf/c$. On subsequences, the high
scores obey a power law $m\PP(g>v)\to a v^{-q}$ for every $v>0$.
Comparing two nearby correlations localizes the Hermite degrees
after smoothing. A weighted Bochner identity then controls the Hessian
of $\log g$ on the relevant levels (Section~\ref{sec:score}).

Along a short Ornstein--Uhlenbeck path, each high log score moves
to first order by a projection of the same Brownian motion plus a
deterministic drift. Section~\ref{sec:union} gives the bound
\[
 \PP(\exists i:\ g_i>v_i)
 \le 1-\exp\Big(-\sum_i\PP(g_i>v_i)\Big)+o(1)
\]
for thresholds in a compact subinterval of $(0,\infty)$.
The comparison also solves a prediction problem in which the
targets may overlap. Given $m$ sets $E_i$ of mass $1/m$, select
a target after seeing $X$ and try to hit it with $Y$. Even if the
selector must be balanced, the sharp success probability over all
target families and selectors is asymptotic to
$\Gamma(1+\alpha)mJ_r(1/m)$ in dimensions $n\ge m-1$
(Corollary~\ref{thm:prediction}). For partitions we subtract a price
from each score to get the upper bound \eqref{eq:alloc}. Independent
clocks give the matching lower bound.

The deficit identity \eqref{eq:deficit} gives two tests for
optimality in terms of the smoothed scores
(Corollary~\ref{cor:articlechoice}). To pass from these scores
to actual directions we use a relative form of Borell's theorem for small
sets (Theorem~\ref{thm:smallrigidity}). It supplies one direction
per cell that works simultaneously at all fixed levels. Equality
in the comparison of maxima then forces the extremal process.
An independent perturbation of each high projection would make
this last implication immediate. The actual perturbations are
correlated. We show first that the projections visible together
at the top have small inner products, then use changes of Gaussian
measure to recover the law with arbitrary marks.

At the first transition even an error of order $J$ in the value
can conceal the answer. Three successive comparisons reduce the
error. We first charge for the total mass of the exceptional
labels using a common lower bound on the reward for an ordinary
decision. Next we correct for correlated directions and for the
prices imposing equal mass. Keeping both corrections makes the
remaining error smaller than the spacing of the competing values
away from a transition. Finally we bound the error relative to the
cost of a deformation of the maximizing configuration. This last
step gives exact equality cases even for arbitrarily small changes.

\begin{center}
\small
\renewcommand{\arraystretch}{1.22}
\begin{tabular}{@{}cllr@{}}
\hline
 & Question & Principal results & Page\\ \hline
 I & Why does the simplex fail? & Common winners and two crossings & \pageref{sec:maxima}\\
 II & How large can agreement be? & Comparison, allocation and duality & \pageref{sec:score}\\
 III & What does near equality force? & Projections, Poisson limits and symmetry & \pageref{sec:rigidity}\\
 IV & Where does the gain come from? & Rare cells and the curved competitor & \pageref{sec:rarepart}\\
 V & When do the maximizers change? & Integer counts, slopes and rigidity & \pageref{sec:finepart}\\
 VI & What replaces the simplex? & Conditional choice and exact classification & \pageref{sec:insidepart}\\
 VII & Which decisions survive voting? & Gaussian limits and monotonicity & \pageref{sec:voting}\\
\hline
\end{tabular}
\end{center}

\clearpage
\begin{figure}[!htb]
\centering
\begingroup\normalfont\small
\setlength{\unitlength}{1bp}
\resizebox{.97\linewidth}{!}{%
\begin{picture}(440,200)%
\put(0,0){\GraphPath{%
.94 .955 .968 rg .55 .65 .68 RG .55 w 2 165 126 32 re B
.94 .955 .968 rg .55 .65 .68 RG .55 w 157 165 126 32 re B
.94 .955 .968 rg .55 .65 .68 RG .55 w 312 165 126 32 re B
.906 .957 .95 rg .55 .65 .68 RG .55 w 2 111 126 32 re B
.982 .953 .906 rg .55 .65 .68 RG .55 w 157 111 126 32 re B
.906 .957 .95 rg .55 .65 .68 RG .55 w 2 57 126 32 re B
.982 .953 .906 rg .55 .65 .68 RG .55 w 157 57 126 32 re B
.982 .953 .906 rg .55 .65 .68 RG .55 w 312 57 126 32 re B
.944 .942 .966 rg .55 .65 .68 RG .55 w 2 3 126 32 re B
.944 .942 .966 rg .55 .65 .68 RG .55 w 312 3 126 32 re B
.17 .34 .4 RG .17 .34 .4 rg .85 w
[] 0 d 157 181 m 128 181 l S [] 0 d 128 181 m 133 178.8 l 133 183.2 l h f
[] 0 d 283 181 m 312 181 l S [] 0 d 312 181 m 307 183.2 l 307 178.8 l h f
[] 0 d 65 165 m 65 143 l S [] 0 d 65 143 m 67.2 148 l 62.8 148 l h f
[] 0 d 65 111 m 65 89 l S [] 0 d 65 89 m 67.2 94 l 62.8 94 l h f
[] 0 d 220 165 m 220 143 l S [] 0 d 220 143 m 222.2 148 l 217.8 148 l h f
[] 0 d 220 111 m 220 89 l S [] 0 d 220 89 m 222.2 94 l 217.8 94 l h f
[] 0 d 98 165 m 98 154 l 185 154 l 185 143 l S [] 0 d 185 143 m 187.2 148 l 182.8 148 l h f
[2 1.8] 0 d 128 127 m 157 127 l S [] 0 d 157 127 m 152 129.2 l 152 124.8 l h f
[] 0 d 283 73 m 312 73 l S [] 0 d 312 73 m 307 75.2 l 307 70.8 l h f
[2 1.8] 0 d 375 165 m 375 89 l S [] 0 d 375 89 m 377.2 94 l 372.8 94 l h f
[] 0 d 65 57 m 65 35 l S [] 0 d 65 35 m 67.2 40 l 62.8 40 l h f
[] 0 d 220 57 m 220 46 l 98 46 l 98 35 l S [] 0 d 98 35 m 100.2 40 l 95.8 40 l h f
[] 0 d 375 57 m 375 35 l S [] 0 d 375 35 m 377.2 40 l 372.8 40 l h f
[] 0 d 128 19 m 312 19 l S [] 0 d 312 19 m 307 21.2 l 307 16.8 l h f
}}%
\put(65,186){\makebox(0,0){\color{ink}\bfseries Gaussian estimates}}%
\put(65,175){\makebox(0,0){\footnotesize\S\S\ref{sec:norm}--\ref{sec:low}}}%
\put(220,186){\makebox(0,0){\color{ink}\bfseries Common winners}}%
\put(220,175){\makebox(0,0){\footnotesize\S\S\ref{sec:maxima}--\ref{sec:comparison}}}%
\put(375,186){\makebox(0,0){\color{ink}\bfseries Two crossings}}%
\put(375,175){\makebox(0,0){\footnotesize\S\ref{sec:crossings}}}%
\put(65,132){\makebox(0,0){\color{ink}\bfseries Optimal allocation}}%
\put(65,121){\makebox(0,0){\footnotesize\S\S\ref{sec:score}--\ref{sec:types}}}%
\put(220,132){\makebox(0,0){\color{ink}\bfseries Rare cells}}%
\put(220,121){\makebox(0,0){\footnotesize\S\S\ref{sec:rarepart}--\ref{sec:curvedpart}}}%
\put(65,78){\makebox(0,0){\color{ink}\bfseries Geometry and symmetry}}%
\put(65,67){\makebox(0,0){\footnotesize\S\S\ref{sec:rigidity}--\ref{sec:symmetry}}}%
\put(220,78){\makebox(0,0){\color{ink}\bfseries Counts and rigidity}}%
\put(220,67){\makebox(0,0){\footnotesize\S\S\ref{sec:finepart}--\ref{sec:initialpart}}}%
\put(375,78){\makebox(0,0){\color{ink}\bfseries Exceptional geometry}}%
\put(375,67){\makebox(0,0){\footnotesize\S\S\ref{sec:insidepart}--\ref{sec:endpart}}}%
\put(65,24){\makebox(0,0){\color{ink}\bfseries Voting limits}}%
\put(65,13){\makebox(0,0){\footnotesize\S\S\ref{sec:voting}--\ref{sec:neutral_votes}}}%
\put(375,24){\makebox(0,0){\color{ink}\bfseries Monotone voting}}%
\put(375,13){\makebox(0,0){\footnotesize\S\S\ref{sec:switchlift}--\ref{sec:switchconstruct}}}%
\put(345,132){\makebox(0,0){\scriptsize Threshold}}%
\put(345,123){\makebox(0,0){\scriptsize displacement}}%
\put(220,26){\makebox(0,0){\footnotesize Gaussian transfer}}%
\end{picture}}%
\endgroup
\caption{Selected proof dependencies. An arrow points from an
ingredient to a proof that uses it. The dashed arrows isolate
two uses of earlier results. Section~\ref{sec:rarepart} needs
Lemma~\ref{lem:linear} from the comparison of high scores.
Section~\ref{sec:endpart} uses the constant-score crossing only
to compute the displacement in Theorem~\ref{thm:branchgain}.}
\label{fig:routes}
\end{figure}
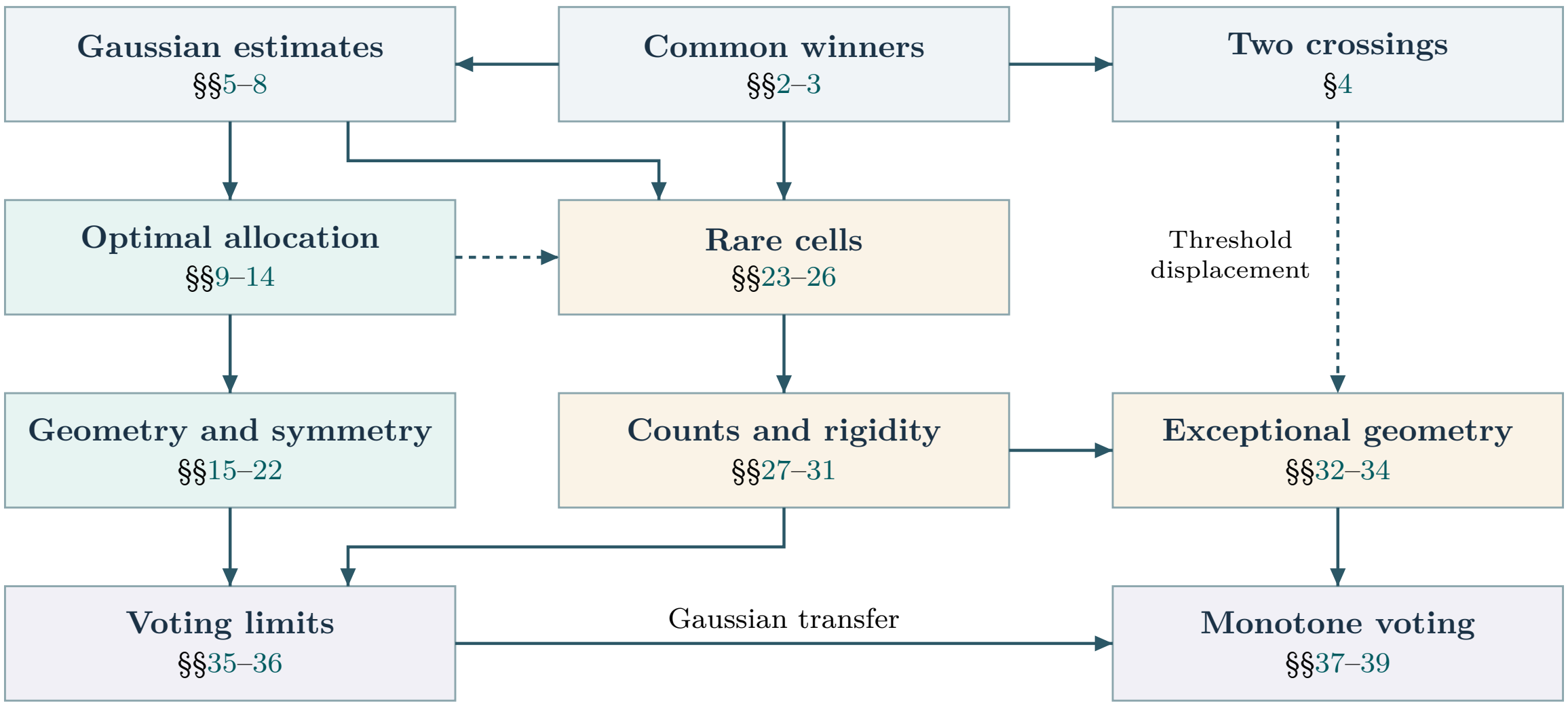

There is a short route to both counterexamples. Read
Sections~\ref{sec:maxima}--\ref{sec:comparison} for the Gaussian
comparison and Appendix~\ref{sec:finite} for the explicit bound.
For voting, go from \eqref{eq:fixed} to the matching argument
of Lemma~\ref{lem:voteprices} and the two-group construction in
Theorem~\ref{thm:voting}. Corollary~\ref{cor:votegain} gives the
uniform gain over plurality. The classification of the curved
partition enters when we ask how early a monotone rule can
improve on plurality. Here Lemma~\ref{lem:switchnear} extends
the estimates of Section~\ref{sec:endpart} to nearly optimal
fractional rules in arbitrary dimension.

\subsection*{Normalizations}
With $\eps=1/m$ and $J=J_r(\eps)$, put $c=\alpha^2mJ$. This choice
removes the constant factor from the limiting joint density in
Lemma~\ref{lem:scale}. The three normalizations are related by
\[
 \underbrace{g_i(X)=T_rf_i(X)/c}_{\text{random score}},\qquad
 \underbrace{u_i=\alpha^2\E[f_i g_i]/\eps}_{\text{cell energy}},
 \qquad
 \underbrace{\frac{S_r(f)}{mJ}=\frac1m\sum_i u_i}_{\text{normalized stability}} .
\]
For a type of energy $u$, its tail coordinate $v$ and arrival
time $t$ satisfy $v=x_u(t)$. The first arrival time is exponential.
The winning coordinate generally has a different law.

The following notation will recur in the transition argument.
Within a calculation concerning a list of $k$ ordinary scores we
occasionally use $L=\log k$, $\ell=\log L$ and $J=J_r(1/k)$,
as specified there. The symbol $H$ for the dual minimizer at
fixed correlation is local to the allocation problem.

\begin{center}\small
\renewcommand{\arraystretch}{1.18}
\begin{tabular}{@{}ll@{}}
\hline
Symbol & Meaning in the transition argument\\ \hline
$m,\ k,\ j$ & Total, ordinary and exceptional counts, $m=k+j$\\
$L,\ \ell$ & $\log m,\ \log\log m$\\
$\alpha,\ \beta,\ \delta$ & $1/(1+r),\ r/(1+r),\ (1-r)/(1+r)$\\
$\eps,\ J,\ s$ & $1/m,\ J_r(1/m),\ mJ$\\
$s_m,\ B_m$ & Simplex agreement and unrestricted optimum\\
$q,\ h$ & Probability of beating a Poisson list and its smoothed score
  \eqref{eq:weakq}\\
$c_*,\ T_*$ & Ordinary score threshold and its tail coordinate
  \eqref{eq:weakstar}\\
$r_c,\ r_0$ & First transitions with one distinguished label and without restrictions\\
$H,\ V$ & Marginal cost and total mass in the inner problem
  \eqref{eq:insidefixed}\\
\hline
\end{tabular}
\end{center}

\chapterhead{I}{Failure of simplex optimality}

\section{The maximum given a common winner}\label{sec:maxima}

Fix $0<r<1$. In this section $p$ denotes a fraction of the labels
and $q$ a normal quantile. Write $M=\max_{i\le k}X_i$, let $I$ be the winning index, and define
$M',I'$ from $Y$ in the same way. Put $W_k=\{I=I'\}$, so $\PP(W_k)=s_k$.
Adding an independent score changes the stability from $s_k$ to
$s_{k+1}$. Adding a constant score can destroy an agreement only if $W_k$ occurs and at
least one maximum falls below the cutoff. The joint law of $M,M'$
on $W_k$ gives both costs.

\subsection*{The construction}
For $k+\ell=m$, $k,\ell\ge1$, put $p=\ell/m$ and choose $q$ so that
$\Phi(q)^k=p$. On $\R^k\times\R^{\ell-1}$ define
\begin{equation}\label{eq:rule}
 A_{k,\ell}(x,z)=
 \begin{cases}
 I(x),&M(x)>q,\\
 k+C_\ell(z),&M(x)\le q,
 \end{cases}
\end{equation}
where $C_\ell$ is the standard simplex rule on $\ell-1$ independent
coordinates and $C_1=1$. Each of the first $k$ cells has mass
$(1-p)/k=1/m$ and is cut out by $x_i>q$ and $x_i\ge x_j$ for $j\le k$.
Each remaining cell is a product of a box and a simplex cone, of mass
$p/\ell=1/m$. We identify cells up to null sets throughout.

Let $B=B_r$ and $b=b_r$ be the distribution function and density
of a standard bivariate normal pair with correlation $r$. Separating
agreements in the two groups gives
\begin{equation}\label{eq:split}
 S_r(A_{k,\ell})
 =s_k\bigl(1-\PP\{\min(M,M')\le q\mid W_k\}\bigr)
       +B(q,q)^k s_\ell .
\end{equation}
Indeed, both observations enter the box with probability $B(q,q)^k$,
and the last $\ell-1$ coordinates are independent of this event.

\subsection*{The two distributions of the maximum}
Write $\varphi=\Phi'$. At height $x$ we expect
$k\tail(x)$ exceedances in a fresh sample of $k$ scores. Set
\[
 T=k\tail(M),\quad T'=k\tail(M'),\qquad
 \tail=1-\Phi.
\]
A low maximum corresponds to a large $T$. Unconditionally,
$\PP(T>t)=(1-t/k)^k\to e^{-t}$ for fixed $t>0$. Conditioning on $W_k$
changes the limiting density by the factor $t^{-\beta}/\Gamma(\alpha)$.
This factor tends to zero as $t\to\infty$.

\begin{lemma}\label{lem:gamma}
As $k\to\infty$,
\begin{equation}\label{eq:common}
 s_k\sim c_k\Gamma(\alpha)^2,\qquad
 c_k=\frac{e^{\beta d^2}}{k\sqrt{1-r^2}}
 \sim\frac{k^{-\delta}(4\pi\log k)^{-\beta}}{\sqrt{1-r^2}},
 \qquad d=\tail^{-1}(1/k).
\end{equation}
Given $W_k$, the law of $(T,T')$ converges in total variation to the
product of two gamma laws of shape $\alpha$ and rate one. Moreover,
\begin{equation}\label{eq:moment}
 \E[k(1-B(M,M'))\mid W_k]\longrightarrow 2\alpha .
\end{equation}
For $1\le Q\le 4\log k$ we have the uniform bound
\begin{equation}\label{eq:loss}
 \PP\{\max(T,T')\ge Q\mid W_k\}
 \le (2+o(1))\,\frac{e^{-Q}Q^{-\beta}}{\Gamma(\alpha)}
       +\frac{2k^{-4}}{s_k}.
\end{equation}
All estimates are uniform for $r$ in compact subsets of $(0,1)$.
\end{lemma}

\begin{proof}
For a specified index to win twice with scores $x,y$, the other
$k-1$ pairs must all lie below $(x,y)$ coordinatewise. Hence
\begin{equation}\label{eq:density}
 \PP\{W_k,M\in\dd x,M'\in\dd y\}
      =k b(x,y)B(x,y)^{k-1}\dd x\dd y .
\end{equation}
Its integral is the sample concurrence probability of Dombry, Ribatet
and Stoev \cite{DRS}. For the related problem of the covariance of
Gaussian maxima, see Majumdar and Schehr \cite{MS}.

Change variables to $t=k\tail(x)$ and $w=k\tail(y)$. Write
$x=x(t)=\tail^{-1}(t/k)$, $y=x(w)$, and $h=\varphi/\tail$.
In these coordinates the measure in \eqref{eq:density} is
$c_k\psi_k(t,w)\dd t\dd w$, where, with $B=B(x,y)$,
\begin{align}
 \psi_k(t,w)&=(tw)^{-\beta} F_k(t,w) B^{k-1},\label{eq:psi}\\
 F_k(t,w)&=\left(\frac{h(d)^2}{h(x)h(y)}\right)^\beta
        \exp\left(-\frac{r(x-y)^2}{2(1-r^2)}\right).
 \label{eq:factor}
\end{align}
Indeed, dividing $b(x,y)$ by $\varphi(x)\varphi(y)$ gives the exponent
$\beta(x^2+y^2)/2-r(x-y)^2/(2(1-r^2))$, and
$e^{(x^2-d^2)/2}=h(d)/(t h(x))$.

We keep the whole square $\boxk=(0,4\log k]^2$ because the cutoff for a
single reserved label tends to infinity. The mass of \eqref{eq:density}
outside this square is at most $2k^{-4}$ by the unconditional tail of
$T$. On $\boxk$, both $x$ and $y$ are at least $u=x(4\log k)$.
Mills' bounds give
\[
 u\sim d\sim\sqrt{2\log k},\qquad
 h(z)\sim z\quad(z\to\infty),\qquad
 e^{-d^2/2}\sim\sqrt{2\pi}\,d/k .
\]
The last relation gives the equivalent for $c_k$ in \eqref{eq:common}.
Since $h$ is increasing, $F_k\le(h(d)/h(u))^{2\beta}=1+o(1)$ on
$\boxk$. For fixed $t,w>0$, $F_k\to1$ because
$dx/d\log t=-1/h(x)$ gives $x,y=d+O(1/d)$.

The error in replacing $k(1-B)$ by $t+w$ is a joint exceedance.
Bounding it by the tail of $X_1+Y_1$ gives, throughout $\boxk$,
\begin{equation}\label{eq:sum}
 0\le t+w-k(1-B)
 \le k\tail\left(\frac{2u}{\sqrt{2(1+r)}}\right)
 \le k^{-\delta+o(1)} .
\end{equation}
As $1-B\le8\log k/k$, expanding $\log B$ shows that
$B^{k-1}=(1+o(1))e^{-t-w}$ uniformly on the square.

Put $g_\alpha(t)=t^{\alpha-1}e^{-t}$. We have proved the pointwise
limit and the uniform upper bound
\begin{equation}\label{eq:dom}
 \psi_k(t,w)\longrightarrow g_\alpha(t)g_\alpha(w),\qquad
 \psi_k(t,w)\le(1+o(1))g_\alpha(t)g_\alpha(w)\quad\text{on }\boxk .
\end{equation}
Dominated convergence gives $s_k/c_k\to\Gamma(\alpha)^2$ and convergence
of the conditional densities in $L^1$. With the extra factor $k(1-B)$,
bounded by $t+w$ on the square, the limit after normalization is the
sum of two gamma means. The omitted mass contributes at most $2k^{-3}$
before division by $s_k$. This proves \eqref{eq:moment}.
Finally, integrate the bound in \eqref{eq:dom} over $t\ge Q$ or $w\ge Q$
and use $\int_Q^\infty g_\alpha(t)\dd t\le Q^{-\beta}e^{-Q}$ to obtain
\eqref{eq:loss}. The same argument works along every sequence of
correlations converging to an interior point, since
$g_\alpha(t)\le(1+t^{-1/2})e^{-t}$. Compactness gives uniformity.
\end{proof}

\subsection*{The cost of an independent score}
Subtracting the leading terms in \eqref{eq:common} cannot resolve
$s_k-s_{k+1}$. Add an independent pair of scores. Given $W_k,M,M'$,
the old winner retains both wins with probability $B(M,M')$. By
symmetry, $s_k\E[B(M,M')\mid W_k]=k s_{k+1}/(k+1)$. Indeed, among the $k+1$ possible common winners in the enlarged
sample, exactly $k$ would be old winners retained at both observations.
Equivalently
\[
    s_k-s_{k+1}=s_k\,\E[1-B(M,M')\mid W_k]-\frac{s_{k+1}}{k+1}.
\]
The first term counts lost agreements on old labels and the second
subtracts the agreements on the new label. Solving for $s_{k+1}/s_k$
in the symmetry identity and using \eqref{eq:moment} gives
\begin{equation}\label{eq:adj}
 \frac{k(s_k-s_{k+1})}{s_k}
 =(k+1)\E[1-B(M,M')\mid W_k]-1\longrightarrow 2\alpha-1=\delta .
\end{equation}

\section{The cost of reserving labels}\label{sec:comparison}

\begin{proof}[Proof of Theorem~\ref{thm:one}]
For the constant score $q_k$, the event $\min(M,M')\le q_k$ in
\eqref{eq:split} is $\max(T,T')\ge Q$, where
\[
 Q=k\tail(q_k)=k\bigl(1-e^{-\log(k+1)/k}\bigr)=\log k+o(1).
\]
Convergence in distribution alone would give no useful rate at this
moving threshold. By \eqref{eq:loss} and \eqref{eq:common},
\[
 \PP\{\min(M,M')\le q_k\mid W_k\}
 = O\big(k^{-1}(\log k)^{-\beta}\big)=o(1/k).
\]
Thus the box contains a fraction $1/(k+1)$ of all observations but
intercepts only $o(1/k)$ of the pairs with a common winner.
The remaining term in \eqref{eq:split} counts agreements on the new
label. By \eqref{eq:sum}, $k(1-B(q_k,q_k))=2Q+o(1)$, so
\[
 B(q_k,q_k)^k\sim k^{-2}=o(s_k/k)
\]
since $\delta<1$. Thus $S_r(A_{k,1})=s_k+o(s_k/k)$. Comparing with
\eqref{eq:adj} proves \eqref{eq:one}. Appendix~\ref{sec:finite} proves
\eqref{eq:finite} without taking limits.
\end{proof}

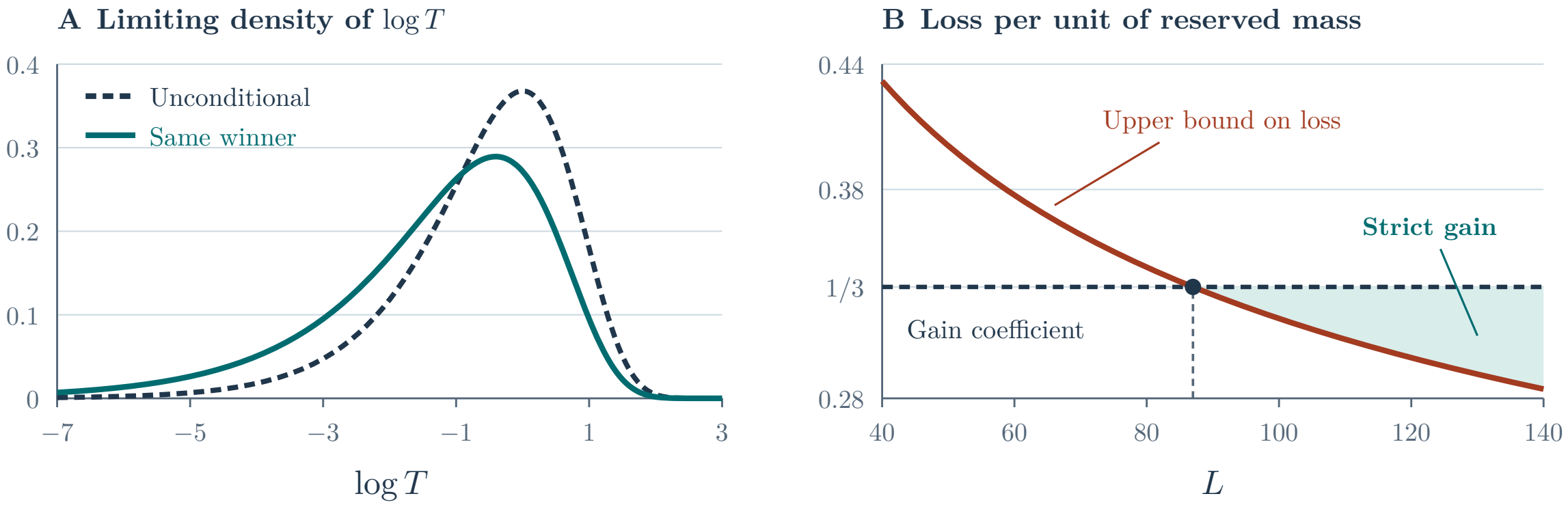
\begin{figure}[!htb]
\centering
\begingroup\normalfont\normalsize
\setlength{\unitlength}{1bp}%
\resizebox{.98\linewidth}{!}{%
\begin{picture}(450,146)%
\put(0,0){\GraphPath{%
q 0.804 0.855 0.882 RG 0.4 w [] 0 d 1 j 23 52.5 m 210 52.5 l S Q
q 0.804 0.855 0.882 RG 0.4 w [] 0 d 1 j 23 76 m 210 76 l S Q
q 0.804 0.855 0.882 RG 0.4 w [] 0 d 1 j 23 99.5 m 210 99.5 l S Q
q 0.804 0.855 0.882 RG 0.4 w [] 0 d 1 j 23 123 m 210 123 l S Q
q 0.329 0.404 0.475 RG 0.55 w [] 0 d 1 j 23 29 m 210 29 l S Q
q 0.329 0.404 0.475 RG 0.55 w [] 0 d 1 j 23 29 m 23 123 l S Q
q 0.329 0.404 0.475 RG 0.55 w [] 0 d 1 j 23 29 m 23 26.5 l S Q
q 0.329 0.404 0.475 RG 0.55 w [] 0 d 1 j 60.4 29 m 60.4 26.5 l S Q
q 0.329 0.404 0.475 RG 0.55 w [] 0 d 1 j 97.8 29 m 97.8 26.5 l S Q
q 0.329 0.404 0.475 RG 0.55 w [] 0 d 1 j 135.2 29 m 135.2 26.5 l S Q
q 0.329 0.404 0.475 RG 0.55 w [] 0 d 1 j 172.6 29 m 172.6 26.5 l S Q
q 0.329 0.404 0.475 RG 0.55 w [] 0 d 1 j 210 29 m 210 26.5 l S Q
q 0.125 0.212 0.294 RG 1.45 w [3 1.8] 0 d 1 j 23 29.214 m 32.163 29.349 l 40.204 29.536 l 47.31 29.784 l 53.481 30.089 l 59.091 30.467 l
64.14 30.918 l 68.815 31.457 l 73.303 32.115 l 77.604 32.907 l 81.531 33.801 l 85.271 34.836 l
88.637 35.952 l 91.816 37.194 l 94.995 38.648 l 97.987 40.238 l 100.979 42.073 l 103.41 43.767 l
105.654 45.507 l 107.898 47.433 l 110.142 49.558 l 112.386 51.896 l 114.443 54.238 l 116.5 56.778 l
118.557 59.524 l 120.614 62.48 l 122.858 65.946 l 125.102 69.658 l 127.346 73.606 l 129.403 77.413 l
131.647 81.739 l 138.566 95.63 l 140.81 100.023 l 143.054 104.165 l 145.111 107.617 l 146.42 109.581 l
147.542 111.09 l 148.664 112.413 l 149.786 113.527 l 150.908 114.408 l 151.843 114.949 l 152.404 115.183 l
152.965 115.345 l 153.9 115.452 l 154.648 115.382 l 155.209 115.235 l 155.77 115.006 l 156.331 114.692 l
156.892 114.291 l 157.453 113.803 l 158.014 113.226 l 158.575 112.56 l 159.697 110.954 l 160.819 108.986 l
161.941 106.659 l 163.25 103.505 l 164.185 100.976 l 165.307 97.659 l 166.429 94.062 l 167.551 90.222 l
169.608 82.69 l 175.031 61.915 l 176.527 56.553 l 178.023 51.574 l 179.706 46.544 l 180.641 44.043 l
181.389 42.202 l 182.137 40.506 l 182.885 38.955 l 183.633 37.549 l 184.568 35.99 l 185.316 34.895 l
186.251 33.706 l 187.186 32.705 l 188.121 31.874 l 189.056 31.195 l 189.991 30.649 l 191.113 30.143 l
192.235 29.772 l 193.357 29.507 l 194.479 29.323 l 195.788 29.184 l 197.284 29.091 l 201.024 29.012 l
210 29 l S Q
q 0 0.424 0.439 RG 1.6 w [] 0 d 1 j 23 30.63 m 28.61 30.991 l 34.033 31.414 l 39.082 31.889 l 43.757 32.411 l 48.245 33 l
52.546 33.658 l 56.66 34.388 l 60.587 35.19 l 64.327 36.062 l 67.88 37.002 l 71.433 38.064 l
74.799 39.195 l 77.978 40.388 l 81.157 41.713 l 84.336 43.185 l 87.328 44.716 l 90.133 46.289 l
92.751 47.886 l 95.369 49.616 l 97.8 51.346 l 100.418 53.349 l 102.849 55.343 l 105.28 57.469 l
107.898 59.908 l 111.638 63.654 l 115.378 67.693 l 119.866 72.863 l 127.907 82.554 l 130.899 86.062 l
132.582 87.946 l 134.265 89.734 l 135.761 91.221 l 137.07 92.425 l 138.379 93.525 l 139.688 94.503 l
140.997 95.344 l 142.119 95.943 l 143.241 96.418 l 144.363 96.758 l 145.485 96.952 l 146.42 96.996 l
147.168 96.949 l 147.916 96.826 l 148.664 96.625 l 149.412 96.344 l 150.16 95.978 l 150.908 95.528 l
152.217 94.53 l 152.965 93.837 l 153.713 93.054 l 155.022 91.465 l 156.331 89.599 l 157.827 87.134 l
158.949 85.063 l 160.258 82.418 l 161.567 79.549 l 162.876 76.482 l 165.307 70.375 l 171.478 54.106 l
173.161 49.948 l 174.844 46.086 l 176.714 42.231 l 177.649 40.499 l 178.584 38.905 l 179.332 37.731 l
180.267 36.393 l 181.202 35.195 l 182.137 34.136 l 183.072 33.211 l 184.007 32.411 l 184.942 31.729 l
186.064 31.052 l 186.999 30.593 l 188.121 30.153 l 189.243 29.816 l 190.552 29.529 l 191.674 29.355 l
192.983 29.215 l 195.975 29.059 l 199.902 29.007 l 210 29 l S Q
q 0.125 0.212 0.294 RG 1.6 w [3 1.8] 0 d 1 j 31 114 m 45 114 l S Q
q 0 0.424 0.439 RG 1.6 w [] 0 d 1 j 31 103 m 45 103 l S Q
q 0.804 0.855 0.882 RG 0.4 w [] 0 d 1 j 255 60.333 m 441 60.333 l S Q
q 0.804 0.855 0.882 RG 0.4 w [] 0 d 1 j 255 87.75 m 441 87.75 l S Q
q 0.804 0.855 0.882 RG 0.4 w [] 0 d 1 j 255 123 m 441 123 l S Q
q 0.329 0.404 0.475 RG 0.55 w [] 0 d 1 j 255 29 m 441 29 l S Q
q 0.329 0.404 0.475 RG 0.55 w [] 0 d 1 j 255 29 m 255 123 l S Q
q 0.329 0.404 0.475 RG 0.55 w [] 0 d 1 j 255 29 m 255 26.5 l S Q
q 0.329 0.404 0.475 RG 0.55 w [] 0 d 1 j 292.2 29 m 292.2 26.5 l S Q
q 0.329 0.404 0.475 RG 0.55 w [] 0 d 1 j 329.4 29 m 329.4 26.5 l S Q
q 0.329 0.404 0.475 RG 0.55 w [] 0 d 1 j 366.6 29 m 366.6 26.5 l S Q
q 0.329 0.404 0.475 RG 0.55 w [] 0 d 1 j 403.8 29 m 403.8 26.5 l S Q
q 0.329 0.404 0.475 RG 0.55 w [] 0 d 1 j 441 29 m 441 26.5 l S Q
q 0.851 0.929 0.922 rg 342.407 60.333 m 347.665 58.257 l 352.924 56.266 l 358.182 54.354 l 363.44 52.516 l 369.356 50.531 l
375.271 48.627 l 381.187 46.799 l 387.102 45.042 l 393.018 43.35 l 399.591 41.542 l 406.164 39.806 l
412.737 38.135 l 419.31 36.527 l 426.54 34.824 l 433.77 33.187 l 441 31.611 l 441 60.333 l
h f Q
q 0.125 0.212 0.294 RG 1.25 w [3 1.8] 0 d 1 j 255 60.333 m 441 60.333 l S Q
q 0.639 0.231 0.129 RG 1.6 w [] 0 d 1 j 255 118.224 m 258.348 114.528 l 262.068 110.663 l 265.788 107.027 l 269.508 103.596 l 273.228 100.351 l
277.32 96.977 l 281.412 93.788 l 285.876 90.5 l 290.34 87.393 l 295.176 84.212 l 300.012 81.205 l
304.848 78.357 l 310.056 75.449 l 315.264 72.694 l 320.472 70.077 l 326.052 67.414 l 332.004 64.72 l
337.956 62.163 l 343.908 59.731 l 350.232 57.275 l 356.556 54.937 l 363.252 52.581 l 369.948 50.337 l
377.016 48.081 l 384.084 45.93 l 391.524 43.771 l 399.336 41.611 l 407.148 39.551 l 415.332 37.493 l
423.516 35.528 l 432.072 33.566 l 441 31.611 l S Q
q 0.329 0.404 0.475 RG 0.7 w [2 1.5] 0 d 1 j 342.407 29 m 342.407 60.333 l S Q
q 0.125 0.212 0.294 rg 344.707 60.333 m
344.707 61.604 343.677 62.633 342.407 62.633 c
341.137 62.633 340.107 61.604 340.107 60.333 c
340.107 59.063 341.137 58.033 342.407 58.033 c
343.677 58.033 344.707 59.063 344.707 60.333 c f Q
q 0.639 0.231 0.129 RG 0.6 w [] 0 d 1 j 333 101 m 303.5 83.313 l S Q
q 0 0.424 0.439 RG 0.6 w [] 0 d 1 j 412 71 m 422.4 46.625 l S Q
}}%
\put(18,26.3){\makebox[0pt][r]{\color[rgb]{0.329,0.404,0.475}\scalebox{0.731}{$0$}}}%
\put(18,49.8){\makebox[0pt][r]{\color[rgb]{0.329,0.404,0.475}\scalebox{0.731}{$0.1$}}}%
\put(18,73.3){\makebox[0pt][r]{\color[rgb]{0.329,0.404,0.475}\scalebox{0.731}{$0.2$}}}%
\put(18,96.8){\makebox[0pt][r]{\color[rgb]{0.329,0.404,0.475}\scalebox{0.731}{$0.3$}}}%
\put(18,120.3){\makebox[0pt][r]{\color[rgb]{0.329,0.404,0.475}\scalebox{0.731}{$0.4$}}}%
\put(23,17){\makebox[0pt][c]{\color[rgb]{0.329,0.404,0.475}\scalebox{0.731}{$-7$}}}%
\put(60.4,17){\makebox[0pt][c]{\color[rgb]{0.329,0.404,0.475}\scalebox{0.731}{$-5$}}}%
\put(97.8,17){\makebox[0pt][c]{\color[rgb]{0.329,0.404,0.475}\scalebox{0.731}{$-3$}}}%
\put(135.2,17){\makebox[0pt][c]{\color[rgb]{0.329,0.404,0.475}\scalebox{0.731}{$-1$}}}%
\put(172.6,17){\makebox[0pt][c]{\color[rgb]{0.329,0.404,0.475}\scalebox{0.731}{$1$}}}%
\put(210,17){\makebox[0pt][c]{\color[rgb]{0.329,0.404,0.475}\scalebox{0.731}{$3$}}}%
\put(23,133){\makebox[0pt][l]{\color[rgb]{0.125,0.212,0.294}\scalebox{0.812}{\bfseries A\enspace Limiting density of $\log T$}}}%
\put(117,2){\makebox[0pt][c]{\color[rgb]{0.125,0.212,0.294}\scalebox{0.959}{$\log T$}}}%
\put(49,111.2){\makebox[0pt][l]{\color[rgb]{0.125,0.212,0.294}\scalebox{0.74}{Unconditional}}}%
\put(49,100.2){\makebox[0pt][l]{\color[rgb]{0,0.424,0.439}\scalebox{0.74}{Same winner}}}%
\put(250,26.3){\makebox[0pt][r]{\color[rgb]{0.329,0.404,0.475}\scalebox{0.731}{$0.28$}}}%
\put(250,57.633){\makebox[0pt][r]{\color[rgb]{0.329,0.404,0.475}\scalebox{0.731}{$1/3$}}}%
\put(250,85.05){\makebox[0pt][r]{\color[rgb]{0.329,0.404,0.475}\scalebox{0.731}{$0.38$}}}%
\put(250,120.3){\makebox[0pt][r]{\color[rgb]{0.329,0.404,0.475}\scalebox{0.731}{$0.44$}}}%
\put(255,17){\makebox[0pt][c]{\color[rgb]{0.329,0.404,0.475}\scalebox{0.731}{$40$}}}%
\put(292.2,17){\makebox[0pt][c]{\color[rgb]{0.329,0.404,0.475}\scalebox{0.731}{$60$}}}%
\put(329.4,17){\makebox[0pt][c]{\color[rgb]{0.329,0.404,0.475}\scalebox{0.731}{$80$}}}%
\put(366.6,17){\makebox[0pt][c]{\color[rgb]{0.329,0.404,0.475}\scalebox{0.731}{$100$}}}%
\put(403.8,17){\makebox[0pt][c]{\color[rgb]{0.329,0.404,0.475}\scalebox{0.731}{$120$}}}%
\put(441,17){\makebox[0pt][c]{\color[rgb]{0.329,0.404,0.475}\scalebox{0.731}{$140$}}}%
\put(255,133){\makebox[0pt][l]{\color[rgb]{0.125,0.212,0.294}\scalebox{0.812}{\bfseries B\enspace Loss per unit of reserved mass}}}%
\put(348,2){\makebox[0pt][c]{\color[rgb]{0.125,0.212,0.294}\scalebox{0.959}{$L$}}}%
\put(317,105){\makebox[0pt][l]{\color[rgb]{0.639,0.231,0.129}\scalebox{0.74}{Upper bound on loss}}}%
\put(262,46){\makebox[0pt][l]{\color[rgb]{0.125,0.212,0.294}\scalebox{0.74}{Gain coefficient}}}%
\put(409,75){\makebox[0pt][c]{\color[rgb]{0,0.424,0.439}\scalebox{0.715}{\bfseries Strict gain}}}%
\end{picture}}%
\endgroup
\caption{The comparison at $r=1/2$. Conditioning on a common winner
shifts $\log T$ toward smaller values and the maximum toward larger ones.
The bound $2L^{-1/3}/\Gamma(2/3)$ in \eqref{eq:strict} falls below $1/3$
when $L>(6/\Gamma(2/3))^3$. By \eqref{eq:gammaest}, $L=90$ suffices.
The corresponding limiting fraction of reserved labels is $e^{-90}$.}
\label{fig:gamma}
\end{figure}

\begin{proof}[Proof of Theorem~\ref{thm:fixed}]
Fix $L\ge1$, let $p_0=e^{-L}$, and take
$\ell=\lfloor p_0m\rfloor$, $k=m-\ell$. Use the exact fraction
$p=\ell/m$ in \eqref{eq:rule}. Then $k\tail(q)=k(1-p^{1/k})\to L$
and $B(q,q)^k\to p_0^2$ by \eqref{eq:sum}. By Lemma~\ref{lem:gamma}, the conditional probability of keeping both
maxima above $q$ tends to $P_\alpha(L)^2$. Since $s_k/s_m\to
(1-p_0)^{-\delta}$ and $s_\ell/s_m\to p_0^{-\delta}$, \eqref{eq:split}
gives
\begin{equation}\label{eq:fixed}
 \frac{S_r(A_{k,\ell})}{s_m}
 \longrightarrow (1-p_0)^{-\delta}P_\alpha(L)^2+p_0^{\,2-\delta}.
\end{equation}
Even the first term exceeds one for large $L$. Indeed,
$1-P_\alpha(L)\le p_0 L^{-\beta}/\Gamma(\alpha)$. Choose $L$ so that
$2L^{-\beta}/\Gamma(\alpha)<\delta$ throughout $J$, which is possible
since $\beta$ and $\delta$ are bounded away from zero there. Then
\begin{equation}\label{eq:strict}
 P_\alpha(L)^2\ge 1-\frac{2p_0L^{-\beta}}{\Gamma(\alpha)}
 >1-\delta p_0\ge(1-p_0)^\delta
\end{equation}
by concavity of $t^\delta$. Figure~\ref{fig:gamma} illustrates the comparison.
The limit in \eqref{eq:fixed} is continuous in $r$
and convergence is uniform on $J$. We may therefore take $c_J$ to be
half the minimum excess over one on $J$.
\end{proof}

The right side of \eqref{eq:fixed} is exactly \eqref{eq:ratio} with
$w=p_0$. To see why, let $S$ be unit exponential. Integrating by parts
and using the lack of memory of $S$ give
\[
 \E\min(S,L)^\alpha=\Gamma(1+\alpha)P_\alpha(L),\qquad
 \E(S-L)_+^\alpha=e^{-L}\Gamma(1+\alpha).
\]
Thus the two agreement probabilities are the contributions of the two
types in \eqref{eq:trunc}. For the lower bound we will let all groups
compete throughout the time interval. The harder direction is to show
that this construction exhausts the possibilities to first order.

\section{Two crossings for a single reserved label}\label{sec:crossings}

The gain in Theorem~\ref{thm:one} changes sign near both endpoints
of the correlation interval. Write $L=\log k$, $\ell=\log L$ and
\[
 D_k(r)=\frac{k}{s_k(r)}\big(S_r(A_{k,1})-s_{k+1}(r)\big).
\]

\begin{theorem}\label{thm:crossings}
For all sufficiently large $k$, $D_k$ has exactly two zeros
$r_k^-<r_k^+$ in $(0,1)$. It is positive between them and negative
on $(0,r_k^-)\cup(r_k^+,1)$. Moreover
\[
 r_k^-\sim\frac{\log 2}{\log\log k},\qquad
 1-r_k^+\sim\frac{4}{\sqrt{\pi\log k}},\qquad
 D_k'(r_k^-)\sim\ell,\qquad D_k'(r_k^+)\to-\tfrac12 .
\]
\end{theorem}

The theorem compares the constant and Gaussian choices for the last score.

\begin{proof}
Retain the notation of Section~\ref{sec:maxima}, with $q=q_k$,
$Q=k\tail(q)=L+O(L^2/k)$, $\sigma^2=1-r^2$ and $\tau=(1-r)L$.
By \eqref{eq:split} and \eqref{eq:adj},
\begin{equation}\label{eq:crossgain}
 D_k=\E[(k+1)(1-B)-1-k\ind_{\{\max(T,T')\ge Q\}}\mid W_k]
       +R,\qquad R=k B(q,q)^k/s_k ,
\end{equation}
where $B$ inside the expectation is evaluated at the two maxima.

\smallskip\noindent\emph{Separated maxima.}
For $\tau\ge\ell^3$ write $O_*(u)$ for a quantity bounded in
absolute value, together with its derivative $(1-r)\partial_r$,
by $Cu$. We claim
\begin{align}
 D_k&=\delta+O_*(L^{-1})-
     \frac{2L^{-\beta}}{\Gamma(\alpha)}
          \big(1+O_*(\ell^2/\tau)\big)+R,\label{eq:crossapprox}\\
 R&=\frac{\sigma e^{-\beta d^2}}{\Gamma(\alpha)^2}
                       \big(1+O_*(1/\tau)\big).\nonumber
\end{align}
The accuracy $O_*(L^{-1})$ in the first term matters when
$\tau$ is of order $\sqrt L$. We obtain it by differentiating
in the common scale of the two tail variables.

Use \eqref{eq:psi} on $0<t,w\le12L$. Here $x,y\ge\sqrt{2L-O(\ell)}$.
By \eqref{eq:sum} and $\partial_r B=b$ (integrate
$\partial_r b=\partial_x\partial_y b$), both the joint exceedance
multiplied by $k$ and $kb$ are at most $\exp(-\delta L+O(\ell))$.
Thus $(k+1)(1-B)$ and $B^{k-1}e^{t+w}$ may be replaced by $t+w$
and $1$ with errors $O_*(L^{-N})$ for every fixed $N$. Likewise
$k^2B(q,q)^k=1+O_*(L^{-N})$. Outside the square the probability
of a common winner is at most $2k^{-12}$, also with an extra pair
required to stay below the two maxima. The derivative of either
probability is controlled by Cauchy--Schwarz since the logarithmic
density derivative $(1-r)\partial_r\log\prod_i b(X_i,Y_i)$ has
$L^2$ norm $O(\sqrt k)$ by independence. Even after multiplication
by $k/c_k\le k^2$ this error is negligible, as
$(1-r)\partial_r\log c_k=O(L)$.

Put $P=1+|\log t|+|\log w|$, $\zeta=r/(2\sigma^2)$ and
$E=t\partial_t+w\partial_w$. On the square,
\[
       F_k=1+O_*(P^2/\tau),\qquad EF_k=O_*(P^4/L).
\]
Indeed $|x-y|\le CP/\sqrt L$, and the logarithm of the hazard
ratio in \eqref{eq:factor} is $O(P/L)$ by
$1-x/h(x)=O(1/L)$. The ratio is bounded above. Moreover
\[
 E\log F_k=\beta(2-x/h(x)-y/h(y))
       -2\zeta(x-y)(1/h(y)-1/h(x)).
\]
Since $(1/h)'(x)=x/h(x)-1$, the last difference is
$O(|x-y|/L)$. These bounds give both estimates by the product
rule, using $(1-r)|\partial_r\zeta|\le C L/\tau$.

Thus $s_k/c_k=\Gamma(\alpha)^2+O_*(1/\tau)$ by integration
against $g_\alpha(t)g_\alpha(w)$. All fixed logarithmic moments
are uniformly bounded, including the extra logarithm from a
derivative. Integrating $EF_k$ against the same weight gives the
integral of $(t+w-2\alpha)F_k$ up to exponentially small boundary
terms. Hence the mean of $t+w$ under the normalized weight with
factor $F_k$ is $2\alpha+O_*(1/L)$.
For the interception term integrate over $t=Q+v$, $v\ge0$.
After extracting $ke^{-Q}L^{-\beta}$ the first weight becomes
$e^{-v}((Q+v)/L)^{-\beta}$, with the power equal to
$1+O_*((1+v)/L)$. The error from $F_k$ now integrates to
$O_*(\ell^2/\tau)$ since $\log(Q+v)=\ell+O((1+v)/L)$.
The symmetric tail contributes equally and the overlap is
exponentially small in $L$. This proves \eqref{eq:crossapprox}.

On compact positive intervals of $b_0$ and $a$, respectively,
\begin{equation}\label{eq:crosslimits}
 D_k(b_0/\ell)\longrightarrow 1-2e^{-b_0},\qquad
 \sqrt L\,D_k(1-a/\sqrt L)\longrightarrow a/2-2/\sqrt\pi ,
\end{equation}
uniformly with one derivative in the displayed parameter. Thus
each limiting zero gives one simple crossing with the stated slope.
For clarity, consider all remaining sequences with $\tau\ge\ell^3$.
When $rL$ stays bounded, $R$ is bounded below and
$R'/R\sim-2L$, whereas $(D_k-R)'=O(\ell)$. Since $D_k(0)=0$,
this gives strict negativity. When $rL\to\infty$, $R=o(1)$.
For $r\to0$ and $rL\to\infty$, \eqref{eq:crossapprox} gives
$D_k\to-1$ if $r\ell\to0$ and $D_k\to1$ if $r\ell\to\infty$.
Interior limits give positive gain. For $r\to1$ the term $R$ is
exponentially small in $L$. If $a=(1-r)\sqrt L\to0$, then
$L^{-\beta}\sim L^{-1/2}$ dominates $\delta$. If $a\to\infty$,
then $L^{-\beta}=o(1-r)$, as is seen by splitting at
$1-r=\ell^{-2}$. This gives the asserted signs throughout this range.

\smallskip\noindent\emph{Nearly coincident maxima.}
Suppose now $0<\tau\le\ell^3$. We first prove
\begin{equation}\label{eq:crossadj}
             0\le k(s_k-s_{k+1})\le C\sqrt\tau\,e^{-\tau/2}/L .
\end{equation}
In \eqref{eq:density} put $y=rx+\sigma z$, $B=B(x,y)$,
$m(x)=1/h(x)$ and
\[
 U(x,z)=\int_0^\infty\varphi(x-u)\tail(z+ru/\sigma)\dd u .
\]
Thus $1-B=\tail(x)+U$. Integrating $B^k$ against
$\varphi(x)=-\tail'(x)$ by parts at fixed $z$ gives
\begin{align*}
 k(s_k-s_{k+1})
    &= k^2\int \varphi(x)\varphi(z)B^{k-1} J(x,z)\dd x\dd z,\\
 J&=1-B-m(x)\frac{\dd B}{\dd x}
   =\int_0^\infty [1+(u-x)m(x)]\varphi(x-u)\tail(z+ru/\sigma)\dd u .
\end{align*}
In particular $0\le J\le1$, by Mills' bound and monotonicity of $B$.

For $\tau\ge1$, restrict to $t,w\le4L$ at cost $2k^{-3}$.
The first moment in $u$ in $U$ is at most
$\E[(x-X_1)_+\ind_{\{Y_1>y\}}]\le((x-ry)_++\sigma)\tail(y)$
by regression. Since $x-ry=(1-r)x+r(x-y)$ and
$|x-y|\le CP/\sqrt L$, we get $J\le C(\tau+P)\tail(y)/L$.
Now $\psi_k\le C(tw)^{-\beta}e^{-(t+w)/4}$ by
$1-B\ge(t+w)/(2k)$, and $c_k\le C e^{-\tau/2}/\sqrt\tau$
by $d^2=2L-\ell+O(1)$ and $\tau\le\ell^3$. This proves
\eqref{eq:crossadj} in this case.

For $\tau\le1$ use $B\le\Phi(x)$ and average in $z$, replacing
the tail in $J$ by $\tail(ru/(\sqrt2\sigma))$.
On $d/2\le x\le2d$ the resulting integral is at most
$C\sigma\varphi(x)/L$ by putting $u=\sigma v$, since
$1-xm(x)=O(1/L)$, $d\sigma=O(1)$ and
$\varphi(x-u)\le\varphi(x)e^{xu}$.
Here $\varphi(x)\le Cd\tail(x)$ and
$k^2\int\varphi(x)\tail(x)\Phi(x)^{k-1}\dd x\le1$.
Below $d/2$ use $\Phi(x)^{k-1}\le e^{-\sqrt k}$ and
$\int(\varphi(x)+|x-u|\tail(x))\varphi(x-u)\dd x\le C$.
Above $2d$ the averaged $J$ is at most $C\sigma$ by bounding
$\varphi(x-u)$ by one. The two tails cost $O(\sigma/k)$, proving
\eqref{eq:crossadj} even for arbitrarily small $\tau$.

\smallskip\noindent\emph{The loss at the cutoff.}
Let $H=\PP(W_k,M'\ge M\mid M\le q)$ and
$G=\PP(M'\le q\mid M\le q)$. Ordering the maxima in \eqref{eq:split}
gives
\[
 s_kD_k=k(s_k-s_{k+1})-\frac{k}{k+1}(2H-G).
\]
Conditional on $M\le q$, write $x=M$ by taking
$-k\log\Phi(x)=\log(k+1)+V$ with $V$ unit exponential.
Given the maximum and its index, the other scores are independent
normals truncated at $x$. With $a_x=(1-r)x/\sigma$ and $U_x(z)=U(x,z)/\Phi(x)$,
\[
 H=\E\int_{a_x}^\infty\varphi(z)(1-U_x(z))^{k-1}\dd z,\qquad
 G=(1-U_q(a_q))^k .
\]
Put $\kappa=Ld\sigma/r\sim2L\sqrt\tau$. If $\kappa\to b_*<\infty$,
then for fixed $V,z$,
\[
 kU_x(z)/\kappa\to R_0(z):=\int_0^\infty\tail(z+v)\dd v
\]
by setting $u=\sigma v/r$ and using $k\varphi(x)/\Phi(x)\sim Ld$.
The same holds at $q$ with $z=a_q\to0$. Thus
\[
 \frac{2H-G}{\kappa}\longrightarrow
 2\int_0^\infty\varphi(z)
       \frac{e^{-b_* R_0(z)}-e^{-b_* R_0(0)}}{b_*}\dd z>0 ,
\]
with the quotient interpreted by continuity. Indeed
$\E|a_x|=O(\sigma d)=o(\kappa)$ since $|x|\le C(d+\sqrt{V/k})$.
For $z\ge0$ we have $kU_x(z)\le C\kappa(1+V)$ by
$k\varphi(x)/\Phi(x)\le Cd(\log(k+1)+V)$ from Mills' bounds
and the integrable majorant $e^v\tail(v)$ after substitution.
These estimates justify dominated convergence even at $b_*=0$
after subtracting one from each power. This loss dominates
\eqref{eq:crossadj}, whose right side divided by $\kappa$ is
$O(L^{-2})$.

Finally let $\kappa\to\infty$. Then $G\le e^{-c\min(\kappa,L)}$.
For $\tau\le1$ restrict to $0<u<\sigma$ in $U(q,a_q)$.
For $\tau\ge1$ use symmetry to count $q<X_1<q+1/d$, $Y_1\le q$,
an event of probability at least $cL/k$. For lower bounds on $H$
restrict to $V\le1$. If $\tau\le\ell/3$, choose $z_0>0$ by
$\tail(z_0)=z_0/\kappa$, so $z_0\sim\sqrt{2\log\kappa}$.
Then $x\sigma/r\le0.9z_0$ for large $k$, since for $\tau\ge1$
the ratio is at most $\sqrt{2/3}+o(1)$, and otherwise tends to zero.
Hence $a_x<z_0$ and $kU_x(z_0)\le C$ by
$\tail(z_0+v)\le\tail(z_0)e^{-z_0v}$. Thus $H\ge c z_0/\kappa$,
dominating both $G$ and \eqref{eq:crossadj}.

If $\ell/3\le\tau\le\ell^3$, require the winner's second score
to exceed $d$. Each other score exceeds $d$ with conditional
probability at most $1/(k\Phi(x))$. Since
$d(d-x)=\ell+O(\ell^2/L)$ by Mills' bounds,
\[
 \frac{(d-rx)^2}{2\sigma^2}
    =\frac\tau2+\frac\ell2+\frac{\ell^2}{8\tau}+o(1)
    \le\frac\tau2+\frac78\ell+o(1).
\]
Consequently $H\ge c e^{-\tau/2}L^{-7/8}/(1+\ell^2)$, again
dominating both terms. In particular its ratio to the bound in
\eqref{eq:crossadj} is at least a constant times
$L^{1/8}/\ell^{7/2}\to\infty$. This proves strict negativity in the
remaining range and completes the proof.
\end{proof}

\begin{proposition}\label{prop:exchange}
For every $k\ge2$, $n\ge k$ and $0<r<1$,
$B_{k+1,n}(r)>S_r(A_{k,1})$. In particular, for large $k$ the
simplex is strictly suboptimal on an open interval containing
$[r_k^-,r_k^+]$.
\end{proposition}

\begin{proof}
Write $F_i$ for the cells of $A_{k,1}$ and put
$H(x)=\PP(Y\in F_1\mid X=x)-\PP(Y\in F_{k+1}\mid X=x)$.
This continuous function varies along their common face
$x_1=q_k$, $x_j<q_k$ for $2\le j\le k$. Indeed let
$x_3,\ldots,x_k$ tend to $-\infty$, and put
$p=\Phi((1-r)q_k/\sqrt{1-r^2})>1/2$ since $2^k>k+1$.
As $x_2\to-\infty$ the limiting value is $1-2p$.
As $x_2\uparrow q_k$ the first two conditional scores become
identically distributed and independent, giving
$(1-p^2)/2-p^2$. The increase is $(1-p)(3p-1)/2>0$.

Exchange a set of small positive mass in $F_1$ near a lower value
of $H$ with a set of equal mass in $F_{k+1}$ near a higher value.
For the change $w$ in the indicator vector, the linear gain
$2\E[w_1(X)H(X)]$ is strictly positive and the quadratic term
$\E\langle w(X),w(Y)\rangle$ is nonnegative by conditioning on
the common Gaussian part. Unused coordinates allow any $n\ge k$.
At each crossing the improved rule still beats the simplex on a
neighborhood by continuity in $r$. Apply Theorem~\ref{thm:crossings}
between the two crossings.
\end{proof}

\section{From maxima to arbitrary cells}\label{sec:norm}

Unless indicated otherwise, $r\in(0,1)$ is fixed and $m\to\infty$.
The exponents $p,q,b,\tau$ are those of Section~\ref{sec:first}.
For a function $f$ on Gaussian space write
\[
 T_r f(x)=\E f(rx+\sqrt{1-r^2}\,Z),\qquad Z\sim\gm ,
 \quad \gen=\Delta-x\cdot\nabla,\qquad T_{e^{-t}}=\exp(t\gen).
\]
Here $\gm$ is standard Gaussian measure on $\R^n$. Write $\Phi,\varphi$
for the standard normal distribution function and density,
$\tail=1-\Phi$, and use
\begin{equation}\label{eq:scale}
 \eps=\frac1m,\quad L=\log m,\quad D=\sqrt{2L},\quad
 d=\tail^{-1}(\eps),\quad c=\alpha^2J_r(\eps)/\eps.
\end{equation}
The distinction between $d$ and $D$ matters for the leading constant.
We take $m>2$ in calculations with $d$.

\begin{lemma}\label{lem:scale}
As $m\to\infty$,
\begin{equation}\label{eq:normal}
 c\sim c_m\sim\frac{\eps^\delta(4\pi L)^{-\beta}}{\sqrt{1-r^2}},\qquad
 s_m(r)\sim c\Gamma(\alpha)^2.
\end{equation}
If $Z,Z'$ form a standard normal pair of correlation $r$ and
$U=-m\log\Phi(Z)$, $U'=-m\log\Phi(Z')$, the joint density of $U,U'$
divided by $\eps c$ converges in $L^1((0,B)^2)$ to
$(uv)^{-\beta}$ for every fixed $B<\infty$.
\end{lemma}

\begin{proof}
Write $c_m=\eps e^{\beta d^2}/\sqrt{1-r^2}$ as in \eqref{eq:common}.
That formula gives the equivalents for $c_m$ and $s_m$.
For $t=m\tail(Z)$, $w=m\tail(Z')$, the joint density divided by
$\eps c_m$ is precisely
\begin{equation}\label{eq:copula}
             (tw)^{-\beta} F_m(t,w)
\end{equation}
by \eqref{eq:factor}, now without any condition on the other labels.
On each bounded square $F_m$ is bounded uniformly for large $m$ and
tends pointwise to one. Integrating on the unit square gives
$J_r(\eps)/(\eps c_m)\to(\int_0^1 t^{-\beta}\dd t)^2=1/\alpha^2$,
so $c/c_m\to1$.
For $U=u$ we have $t=m(1-e^{-u/m})$, and likewise for $U'$.
The Jacobian tends to one and a constant times $(uv)^{-\beta}$
dominates on each bounded square. This proves the $L^1$ assertion.
\end{proof}

We use the following consequences of Borell's two-set comparison.
For $0\le f\le1$ of mean $a$,
\begin{equation}\label{eq:borell}
 \|T_{\sqrt r}f\|_2^2=\E f T_r f\le J_r(a)
                  \le C_r a^{2\alpha}(1+\log(1/a))^{-\beta}
                    \quad(0<a\le1).
\end{equation}
For a fractional function, maximize the bilinear expression over
each input in turn by taking an upper level set of the other smoothed
input with the prescribed mass, splitting a level set if necessary.
Then apply the set comparison. The last bound follows from
\eqref{eq:normal} for small $a$ by the same half-space calculation,
with $1/m$ replaced by $a$, and by continuity otherwise.
The function $J_r$ is convex with $J_r(0)=0$, since its derivative is
$2\Phi(\sqrt\delta\,\Phi^{-1}(a))$ in the interior.

\subsection{Attainment at fixed dimension}
In fact, for fixed $m,n$ the supremum over balanced fractional
rules is attained and every maximizer is a partition. The feasible set is a
bounded closed convex subset of $L^2(\gm)^m$, hence weakly compact.
In fixed dimension $T_{\sqrt r}$ is compact on
$L^2(\gm)$, since its eigenvalue on Hermite degree $j$ is $r^{j/2}$
and each degree has finite multiplicity. Thus
$S_r(f)=\sum_i\|T_{\sqrt r}f_i\|_2^2$ is weakly continuous on this
set. It is strictly convex because all the eigenvalues are positive.

If a feasible $f$ is fractional on a set of positive measure, then
for some $i\ne j$ and $\xi>0$ both $f_i$ and $f_j$ exceed $\xi$
on a set of positive measure. Split that set into two parts of equal
measure and let $h$ be $\xi$ times the difference of their indicators.
Adding $h$ to $f_i$ and subtracting it from $f_j$, or doing the
reverse, gives two distinct feasible rules with midpoint $f$.
Strict convexity excludes such a midpoint from the maximizers.

There is a simple obstruction to attaining the dimension-free
asymptotic in a fixed dimension. For a maximizing partition the
functions $\sqrt m\, f_i$ are orthonormal. Bessel's inequality in
a Hermite basis and positivity give
\[
 mB_{m,n}(r)=\sum_i\langle\sqrt m\, f_i,T_r(\sqrt m\, f_i)\rangle
       \le\operatorname{tr}T_r
       =\sum_{\nu\in\mathbb N_0^n}r^{|\nu|}=(1-r)^{-n}.
\]
Thus $B_{m,n}(r)/(mJ_r(1/m))\to0$ at fixed $n$ by \eqref{eq:normal}.
The threshold in Theorem~\ref{thm:main} will require finer
information about the maximizing labels.

\section{First moments and compactness across dimensions}\label{sec:compact}

For a fixed number of cells, near maximizers cannot escape into
higher dimensions. Their first moments identify a subspace on which
almost all the stability is already visible. We prove this for
arbitrary prescribed positive masses. In Section~\ref{sec:voting}
it will let us recover the decisions of optimal voting rules.

Write $\Delta_m$ for the probability simplex. For $m\ge2$,
$p\in\Delta_m$ and $p_*=\min_i p_i>0$, let
$V_n(p,r)$ be the supremum of $S_r(f)$ over measurable
$f:\R^n\to\Delta_m$ with $\E f=p$. Put $Z(f)=\E[f(X)X^\top]$.
For $\R^n=H\oplus K$ an orthogonal decomposition write
$Q_H f=\E[f\mid P_H X]$, where $P_H$ is orthogonal projection. The
projection $Q_H$ commutes with Gaussian smoothing, so the loss is
\[
 D_H(f)=S_r(f)-S_r(Q_H f)=\|T_{\sqrt r}(f-Q_H f)\|_2^2 .
\]

\begin{theorem}[Quantitative dimension reduction]\label{thm:compact}
For every $n\ge1$, $0<r<1$ and $f$ as above,
\begin{equation}\label{eq:compact}
 \frac{p_*(1-r)^4}{2048}D_H(f)
 \le V_n(p,r)-S_r(f)+\frac{r(1-r)}4\|Z(f)P_K\|_{\HH}^2 .
\end{equation}
Every maximizer is a partition depending only on the row space of
$Z(f)$, of dimension at most $m-1$. Thus
\[
 V(p,r):=\sup_n V_n(p,r)=V_{m-1}(p,r),\qquad
 B_m(r):=V(\mathbf1/m,r)=B_{m,m-1}(r).
\]
Fix $m$ and let $p_l\to p$, $r_l\to r\in(0,1)$. If $\E f_l=p_l$ and
$V(p_l,r_l)-S_{r_l}(f_l)\to0$, then after adjoining unused coordinates,
rotating and passing to a subsequence, $f_l$ converges strongly in
$L^2$ on a common Gaussian product space to a maximizing partition
for $p,r$ in the first $m-1$ coordinates.
\end{theorem}

The exact dimension bound is due to Heilman and Tarter
\cite[Theorem~1.9]{HT}. To pass from maximizers to arbitrary
competitors in \eqref{eq:compact}, we perturb the quadratic form.
The perturbation rewards dependence on $K$ but penalizes the first
moments there. We will show that at a maximizer the penalty pays
for the entire reward.

\subsection{A perturbed variational problem}
Put $s=1-r$, $\theta=rs/4$ and $0\le\eta\le s/4$. Let $\Pi_{0,1}$
project onto linear functions of the $K$ coordinates alone. Set
\[
 T=(1+\eta)T_r-\eta T_rQ_H-\theta\Pi_{0,1}.
\]
On Hermite bidegree $(a,b)$ in $H,K$ its multiplier is
$\lambda_{a,b}=r^{a+b}(1+\eta\ind_{\{b>0\}})
-\theta\ind_{\{(a,b)=(0,1)\}}$. In particular
\begin{equation}\label{eq:compactmult}
 \tfrac34 r^{a+b}\le\lambda_{a,b}\le\tfrac54 r^{a+b},
 \qquad \lambda_{a,b}\le(1-3s/4)\lambda_{a,b-1}\quad(b\ge1).
\end{equation}
The ratio in the second bound is at most $r(1+s/4)$ for $b=1$,
at most $r/(1-s/4)$ at $(0,2)$ and equal to $r$ otherwise.

Take a maximizer $g$ of $\langle g,Tg\rangle$ with masses $p$.
Existence and purity follow as in Section~\ref{sec:norm} since
$T$ is compact and strictly positive. Put $U=Tg$. Differentiating
toward any competitor shows that $g$ also maximizes the linear
objective $\langle f,U\rangle$ with these masses. Its optimal value
as a function of the masses is finite and concave. Take a supporting
affine majorant at the interior point $p$, with slope $\lambda$.
Then $g$ maximizes $\langle f,U-\lambda\rangle$ even without mass
constraints, so it selects a largest component of $U-\lambda$.

The same price argument applies to $T_r$ itself. In this case
the maximizing partition has a representative continuous off a
closed Gaussian null set. Indeed each $T_r(g_i-g_j)$ for $i\ne j$
is real analytic by Gaussian convolution and nonconstant by
injectivity, since both cells have positive mass. Thus all pairwise
ties of the adjusted scores form such a null set.

\subsection{Translations and correction of the masses}
Let $b$ be a constant vector field plus a smooth field of compact
support. Write $D_b=b\cdot\nabla$ and
$\operatorname{div}_\gamma b=\operatorname{div} b-x\cdot b$.
Using distributional derivatives and Gaussian pairings, set
\[
 M_b=-\E[g\operatorname{div}_\gamma b],\qquad
 \mathcal B(b)=\|T^{1/2}D_b g\|_2^2,\qquad
 \mathcal H(b)=\langle D_b g,D_b U\rangle .
\]
Both forms are nonnegative and
\begin{equation}\label{eq:compactvar}
             M_b=0\quad\Longrightarrow\quad
                              \mathcal B(b)\le\mathcal H(b).
\end{equation}
To see this, let $\phi_t$ be the flow of $b$. By the price rule,
$\langle g\circ\phi_t,U-\lambda\rangle$ is maximal at zero.
Its first derivative vanishes also for every smooth compactly
supported multiple of $b$. Integration by parts gives
\[
 \langle D_b^2g,U-\lambda\rangle
  =-\mathcal H(b)
   -\langle D_b g,(\operatorname{div}_\gamma b)(U-\lambda)\rangle
  =-\mathcal H(b).
\]
For the last equality cut off the multiplier
$\operatorname{div}_\gamma b$ and use Gaussian tails. This proves
$\mathcal H\ge0$. Along the same flow the second derivative of
$\langle g,Tg\rangle/2-\lambda\cdot\E g$ is
$\mathcal B(b)-\mathcal H(b)$.

These differentiations require no boundary regularity. Change
variables in the one- and two-point integrals. For $T_rQ_H$ the
two $K$ coordinates are independent, and the projection term has
a polynomial kernel. The differentiated densities are locally
dominated by Gaussian bounds times polynomials. The mixed derivative
in the two arguments is $\mathcal B(b)$, as is seen first for smooth
approximations $T_u g$, $u\uparrow1$. To pass to the limit,
integration by parts against $T^{1/2}a$ for $\|a\|_2=1$ gives
\[
 \|T^{1/2}D_b g\|_2\le\sqrt{5/4}
   \left(\|\operatorname{div}_\gamma b\|_2+
                    \sqrt{r/s}\,\|b\|_2\right)
\]
by $|g|\le1$, \eqref{eq:compactmult} and $j r^j\le r/s$
for $j\ge1$. For the difference $g-T_u g$, the same bound holds
with both fields on the right multiplied by $|g-T_u g|$. It tends
to zero by boundedness and $L^2$ convergence.

The mass derivative is $M_b$. Its image on compactly supported
smooth fields is $\mathbf1^\perp$. Indeed a vector orthogonal to
the image gives a linear combination of the $g_i$ with all
distributional derivatives zero, hence constant. Since $g$ is a
partition of positive masses, all coefficients coincide. Choose
fields whose images form a basis. If $M_b=0$, compose the flow with
the flows of these fields with parameters $O(t^2)$ restoring the
masses exactly, by the implicit function theorem. The Lagrangian
has zero first variation in all directions, so its second derivative
is unchanged. Maximality gives \eqref{eq:compactvar}.

For $z\in\mathbf1^\perp$ put $A^2=\sum_i z_i^2/p_i$. We claim
there are smooth compactly supported fields $b_l$ with $M_{b_l}=z$
and
\begin{equation}\label{eq:compactcorr}
 \limsup_l\mathcal B(b_l)\le5A^2/s,\qquad
 \limsup_l\mathcal H(b_l)\le7A^2/s .
\end{equation}
Set $h=\sum_i(z_i/p_i)g_i$ and $b=\nabla(-\gen)^{-1}h$ on the
mean-zero subspace. Then $-\operatorname{div}_\gamma b=h$,
$\E[gh]=z$ and
\[
 \|b\|_2^2+\|\nabla b\|_{2,\HH}^2
             =\|\operatorname{div}_\gamma b\|_2^2=\|h\|_2^2=A^2 .
\]
In degree $j$ the two terms receive fractions $1/j,(j-1)/j$ of
the squared norm of $h$. Approximate in all three field norms by
Hermite truncation and smooth cutoff, adding vanishing combinations
of the basis fields to correct the image exactly. The bound on
$\mathcal B$ follows from the preceding dual estimate.

For each component $\|\nabla U_i\|_\infty\le2/\sqrt s$ and
$\|\nabla^2 U_i\|_{\infty,\mathrm{op}}\le3/s$. Indeed the two
convolutions on inputs in $[0,1]$ have directional derivative bounds
$r/\sqrt{1-r^2}$ and $\sqrt2\,r^2/(1-r^2)$ of orders one and two
by Gaussian integration by parts. The linear term adds at most
$\theta$ to the gradient. Integrating by parts and using that $g$
selects just one component gives, for each approximating field,
\[
 \mathcal H(b_l)\le\frac2{\sqrt s}\|b_l\|_2
     \big(\|\operatorname{div}_\gamma b_l\|_2+\|\nabla b_l\|_{2,\HH}\big)
                         +\frac3s\|b_l\|_2^2.
\]
This proves \eqref{eq:compactcorr}.

\subsection{The first moment subspace}
For constant $v\in K$, differentiation lowers the $K$ degree by one.
Writing $g_{a,b}$ for the Hermite components gives
\begin{align*}
 \mathcal B(v)&=\sum_{a\ge0,\,b\ge1}\lambda_{a,b-1}\|D_vg_{a,b}\|_2^2,\\
 \mathcal H(v)&=\sum_{a\ge0,\,b\ge1}\lambda_{a,b}\|D_vg_{a,b}\|_2^2
                      \le(1-3s/4)\mathcal B(v).
\end{align*}
Take $z=M_v=Z(g)v$ in \eqref{eq:compactcorr}. The square roots
of both forms are seminorms. By \eqref{eq:compactvar} for $v-b_l$,
\[
 \sqrt{\mathcal B(v)}\le
 \sqrt{\mathcal B(b_l)}+\sqrt{\mathcal H(b_l)}+\sqrt{\mathcal H(v)} .
\]
Since $1-\sqrt{1-3s/4}\ge3s/8$, this gives
$\mathcal B(v)\le196s^{-3}\sum_i|(Z(g)v)_i|^2/p_i$.
Summing over an orthonormal basis of $K$, each term of bidegree
$(a,b)$ contributes $b\lambda_{a,b-1}\|g_{a,b}\|_2^2$ for $b\ge1$.
The sum is at least $3D_H(g)/(4r)$, whence
\[
 D_H(g)\le\frac{262r}{p_*s^3}\|Z(g)P_K\|_{\HH}^2 .
\]
Now take $\eta=p_*s^4/2048$. Then
$\eta D_H(g)\le\theta\|Z(g)P_K\|_{\HH}^2$, so
\[
 S_r(f)+\eta D_H(f)-\theta\|Z(f)P_K\|_{\HH}^2
      \le\langle g,Tg\rangle\le S_r(g)\le V_n(p,r).
\]
This proves \eqref{eq:compact}. For a maximizer take $H$ to be
the row space of $Z(f)$. Then $D_H(f)=0$, so injectivity gives
$f=Q_Hf$. The rows sum to zero, proving the dimension bound.

For compactness align the row spaces of $Z(f_l)$ inside the first
$m-1$ coordinates, adjoining unused coordinates if necessary. Let
$q_l$ be the conditional expectations on these coordinates. By
\eqref{eq:compact}, $S_{r_l}(f_l)-S_{r_l}(q_l)\to0$.
The optimum is continuous in the parameters. Excess mass can be
redistributed proportionally among deficient labels at integrated
$\ell^1$ cost $\|p_l-p\|_1$, changing stability by at most twice that
amount. The multipliers $r^j$ give operator norm continuity at
interior $r$. A weak limit $q$ of a subsequence of $q_l$ is therefore
maximizing by compactness of $T_r$ in fixed dimension. Hence $q$ is
a partition. Since $\langle f_l,q\rangle=\langle q_l,q\rangle\to1$
and $\|f_l\|_2\le1$, the original rules converge strongly. This
proves Theorem~\ref{thm:compact}.

\section{The assignment inequality used in both comparisons}
\label{sec:weighted}

For a probability vector $p$ and a matrix $V$ with Euclidean
rows $v_i$ let
\[
    F(p,V)=\inf_z\{\E\max_i(v_i\cdot G+z_i)-p\cdot z\},
\]
where $G$ is standard Gaussian. We also write $F(p,C)$ for the
same quantity with covariance $C=VV^\top$ as argument. Only the
compression to $E=\mathbf1^\perp$ matters, since adding a common
centered score preserves the value. This is the greatest expected
linear score of a fractional rule with mean $p$. Indeed for
positive masses the minimum exists by coercivity on $E$.
The minimizing price gives the prescribed means by splitting
ties, by the supporting hyperplane condition. To see it directly
the feasible masses among maximizing choices form a compact convex
set. Separation of $p$ from this set would give a decreasing
direction of the objective. Zero masses can be deleted.
For distinct $v_i$ ties have zero probability and no splitting
is required.

\begin{proposition}\label{prop:weightedP}
For any polyhedral Gaussian partition $A$ with masses $p$,
let $P_{ij}(A)$ be the Gaussian area of its interface between
$i,j$, counting it once. For any Euclidean vectors $v_i$, even
in a different dimension,
\begin{equation}\label{eq:weightedP}
                  F(p,V)\le\sum_{i<j}P_{ij}(A)|v_i-v_j|.
\end{equation}
Equality holds for a partition maximizing $v_i\cdot G+z_i$
with the prescribed masses when the vectors are distinct.
\end{proposition}

We give the argument for the polyhedral case needed here.
The geometric input is concavity of $F(p,C)$ in $C$ at every
fixed $p$. One way to obtain it is to pass to the Gaussian
limit in the spherical Gram inequalities of
Wang \cite[Proposition~3.3]{Wang} or
Xu \cite[Theorem~3.1]{Xu}. For precision, take $l$ labels,
center the rows and realize them in $d=l-1$ dimensions.
Replace $G$ by the first $d$ coordinates of $\sqrt N\,\theta$
with $\theta$ uniform on $S^{N-1}$, $N\ge\max(3,d)$.
The resulting functional $F_N$ has concave square by
\cite[(3.1) and Theorem~3.1]{Xu}: if $s_N$ is the sphere's area,
then $F_N=\sqrt N\,\Phi_{s_Np}(V^\top)/s_N$ with zero padding.
Couple by $G=(R\theta)_{1:d}$ with the standard Gaussian radius
$R$ independent. Since $\E(R^2-N)^2=2N$,
\[
     |F_N-F|\le\max_i|v_i|
        \left(\frac dN\E(\sqrt N-R)^2\right)^{1/2}
                       \le\max_i|v_i|\sqrt{2d/N}.
\]
This bound is uniform in the prices. Hence $F^2$, and thus $F$
since $F\ge0$, is concave in $C$, including at singular matrices.
Only this last concavity is needed. Appendix~\ref{sec:directgram}
gives a direct Gaussian proof. For the corresponding first moments
at the regular simplex base see also \cite{ZhangEqual,ZhangMass}.

\begin{proof}[Proof of Proposition~\ref{prop:weightedP}]
Assume first $p_i>0$ and $C$ positive definite on $E$ after
centering. Let $\Gamma_{ij}$ be the winning facets of the
maximizing assignment for $V$ and write
\[
 J=\sum_{i<j}\frac{\gamma_{\rm surf}(\Gamma_{ij})}{|v_i-v_j|}
                     (e_i-e_j)(e_i-e_j)^\top .
\]
Varying the prices displaces the $ij$ hyperplane with normal
speed $(\dot z_i-\dot z_j)/|v_i-v_j|$. Thus $J$ is the derivative
of the mass vector, positive definite on $E$ since all facets
have positive area. Equivalently differentiate the Gaussian
convolution of the maximum on $E$. The price is unique there,
and the first moment matrix of the maximizing assignment is
$JV$ by integration by parts. It follows that
\begin{equation}\label{eq:assignD}
  F=\operatorname{tr}(JC),\qquad F_p=-z,\qquad F_{pp}=-J^{-1},
       \qquad d_C F[H]=\tfrac12\operatorname{tr}(JH).
\end{equation}
The inverse and price derivatives are on $E$. For the last
identity vary $V$ itself; the price derivative at the minimum
vanishes and $d_V F=\langle JV,dV\rangle_{\HH}$.
In particular these formulas do not require differentiation
of the price at a singular covariance.

For any fractional rule of masses $p$ on any Gaussian space
let $M$ be its first moment matrix. For a matrix $U$ of the same
size with columns in $E$, the assignment bound and the tangent
inequality give
\[
  \operatorname{tr}(U^\top M)\le F(p,UU^\top)
        \le \tfrac12\{F(p,C)+\operatorname{tr}(JUU^\top)\}.
\]
Taking $U=J^{-1}M$ gives
$\operatorname{tr}(M^\top J^{-1}M)\le F(p,C)$.

For standard Brownian motion $B_s$ in the input space define
$p_s=\E[1_A(B_1)\mid B_s]$ with $1_A$ the vector of cell
indicators. Its diffusion matrix is $M_s/\sqrt{1-s}$, where
$M_s$ is the conditional first moment matrix against
$(B_1-B_s)/\sqrt{1-s}$. The conditional masses are positive for
$s<1$. It\^o's formula gives the drift of
$F(p_s,C)/\sqrt{1-s}$ as
\[
 \frac{F(p_s,C)-\operatorname{tr}(M_s^\top J(p_s,C)^{-1}M_s)}
      {2(1-s)^{3/2}}\ge0 .
\]
Use compact interior stopping and bounded convergence on each
time interval $[0,s_0]$ with $s_0<1$. Thus
$F(p,C)\le \E F(p_s,C)/\sqrt{1-s}$.

We detail the limit for polyhedral cells. Write $u=\sqrt{1-s}$
and let $\mathscr H$ be a finite list of distinct hyperplanes
containing all boundaries. Conditional on $B_s=x$ the final
observation is $x+uZ$. If the distance from $x$ to the nearest
hyperplane is $u t$, the probability of leaving its chamber is
at most $|\mathscr H|P(t)$, where $P=1-\Phi$.
By bounding the linear reward after subtracting the chamber
label via Cauchy--Schwarz, $F(p_s(x),C)\le C_V\sqrt{P(t)}$,
with a constant depending on this finite partition.
Integrate on the region nearest each hyperplane, writing
$x=y+u z n$ in its normal coordinates and dividing by $u$.
The Gaussian density of $B_s$ for $s\ge1/2$ is bounded by a
constant times $e^{-|y|^2/4}$ after adjusting a constant for
the hyperplane's offset, so dominated convergence applies.
At surface almost every $y$ only the two neighboring chambers
are seen in the limit, with probabilities $\Phi(z),1-\Phi(z)$.
The assignment value there is $|v_i-v_j|\varphi(z)$ by the
one-dimensional rearrangement, and is zero if the labels agree.
Continuity in masses follows by transferring excess mass at
a cost bounded by a constant times its square root.
Integrating in $z$ gives exactly the right side of
\eqref{eq:weightedP}. General covariances follow by perturbing
the labels with small independent coordinates and taking limits.
Finally on the maximizing assignment itself, integration by
parts across each face gives equality directly.
\end{proof}

\section{An explicit interval of exact optimality}\label{sec:low}

For a balanced fractional rule let $d(f)$ be the least
disagreement probability $1-\E\langle f,C\rangle$ with a
regular simplex on the input space, allowing rotations and
permutations. Write $a_m=\E\max_{i\le m}G_i$ for independent
standard normals.
\begin{theorem}\label{thm:low}
For every $m\ge4$ and
\[
                   0<r\le\frac1{4096\,m(\log m)^2}
\]
the regular simplex is globally optimal in dimensions $n\ge m-1$
and
\begin{equation}\label{eq:low}
             s_m(r)-S_r(f)\ge \frac{r\, d(f)^2}{200m(m-1)} .
\end{equation}
In lower dimensions the inequality $S_r(f)<s_m(r)$ is strict.
The conclusion includes fractional rules.
\end{theorem}

\subsection{The polar frame}

In this section put $P=I-\mathbf1\mathbf1^\top/m$, $d=m-1$,
$a=a_m$, $c=a/d$, $L=\sqrt{2\log m}$. We use
\begin{equation}\label{eq:lowconst}
      a\ge1/\sqrt\pi,\qquad c\ge L/(5m),\qquad
                I_m=\varphi(\Phi^{-1}(1-1/m))\le 8c/5 .
\end{equation}
For the first bound take the first two normals. With $u=\tail(t)$,
\[
 a=\int_0^\infty[1-(1-u)^m-u^m]\,dt,\qquad
        m I_m=\int_0^\infty\min(1,mu)\,dt .
\]
The second identity follows by parts. The bracket is increasing
and concave in $u\in[0,1/2]$ and at $1/m$ it exceeds $5/8$,
since $1-e^{-1}-4^{-4}>5/8$. Thus $a\ge5m I_m/8$.
Also $\tail^{-1}(1/m)\ge L/3$: at $m=4$ use
$\Phi(x)\le1/2+x/\sqrt{2\pi}$, then note that
$e^{9x^2/2}\tail(x)$ increases for $x\ge\sqrt{2\log4}/3$
by $\varphi(x)/\tail(x)\le x+1/x<9x$. Hence $m I_m\ge L/3$.

Embed in a larger Gaussian space if necessary. In the polar
decomposition of $D=\E f(X)X^\top$, choose coordinates so
$D=[B,0]$, $B=(DD^\top)^{1/2}$, $B\mathbf1=0$.
This uses extension of a partial isometry on the kernel.
Let $G$ be the first $m$ coordinates and $C$ the simplex
indicator vector of the largest. Its moment matrix is $cP$
on these coordinates by symmetry and the trace. Put
$H=B-cP$, $h=\|H\|_{\HH}$, $\eta=1/(11m)$.
Each row norm of $B$ is at most $I_m$ by upper-tail rearrangement.
The Gaussian area of a simplex interface is $\sqrt2 c/m$ by
symmetry and the equality in \eqref{eq:weightedP} for the
simplex labels. In this section $F(B)$ denotes the assignment
value for the \emph{rows} of $B$ at uniform masses, thus
$F(p,B^2)$ in covariance notation. The inequality gives
\begin{align}
 2F(B)&\le c^2d+\|B\|_{\HH}^2
   -\frac1m\sum_{i<j}(|B(e_i-e_j)|-\sqrt2 c)^2
 \le c^2d+\|B\|_{\HH}^2-\eta h^2 .                   \label{eq:lowpolar}
\end{align}
For the last step set $M=B^2-c^2P$. For $u_{ij}=e_i-e_j$,
expansion using $M\mathbf1=0$ gives
\[
 \sum_{i<j}(u_{ij}^\top M u_{ij})^2
   =2\|M\|_{\HH}^2+m\sum_i M_{ii}^2+(\operatorname{tr} M)^2.
\]
The denominator $(|B u_{ij}|+\sqrt2 c)^2$ is at most
$(16/5+\sqrt2)^2c^2<22c^2$ and $\|M\|_{\HH}\ge c h$
by diagonalizing on $\mathbf1^\perp$. Thus for optimal
centered prices $z$ at $B$, with $T=BG+z$,
\begin{equation}\label{eq:lowprice}
   0\le\E[\max_i T_i-C\cdot T]=F(B)-c\operatorname{tr}B
                                  \le(1-\eta)h^2/2 .
\end{equation}

We record the coarse bound $\operatorname{osc}z\le400m^2 L h$.
At $h=0$ this follows from \eqref{eq:lowprice}.
For $h\ge c$ a label of smallest price is among the maximizers
with probability at least $1/m$ since a balanced winning
selection exists. Comparing to a label of largest price and
using the Gaussian tail gives $\operatorname{osc}z\le(16/5)cL$.
For $0<h<c$ take $i,j$ with largest and smallest prices,
respectively. On
\[
 \begin{gathered}
 L\le G_j\le L+1/L,\quad G_j-h/c\le G_i\le G_j,\quad
 \max_{k\notin\{i,j\}}G_k\le L,\\
       \left|\sum_{k\notin\{i,j\}}(H_{ik}-H_{jk})G_k\right|\le4h
 \end{gathered}
\]
we have $C=e_j$ and $T_i-T_j\ge\operatorname{osc}z-(2L+7)h$.
The last two restrictions have joint probability at least $1/4$
by the union bound and variance at most $2h^2$.
The first two have probability at least
$h\varphi(L+1/L)^2/(Lc)$. Thus their intersection has
probability at least $h/(600m^2 Lc)$.
Equation~\eqref{eq:lowprice} gives the asserted bound, since
$c\le L/(m-1)\le1$ by the Gaussian exponential moment.

\subsection{Truncating the gap}

Draw $J_X$ from $f(X)$ and write $i$ for the simplex winner.
Set $v=G_i-G_{J_X}$, $R=8L$, $K=\E\min(v,R)$ and
$\delta=\PP(v>R)\le m^2e^{-R^2/4}=m^{-30}$.
Use $C+(e_{J_X}-C)1_{\{v\le R\}}$ as a test in
\eqref{eq:lowprice}. Since $\E(e_{J_X}-C)=0$ and the full
pairing of $e_{J_X}-C$ with $HG$ equals $h^2$, we get
\[
 (1+\eta)h^2\le 2c\E[v1_{\{v\le R\}}]+
               2h(2\delta^{3/4}+400m^2 L\delta).
\]
Here $\E|HG|^4\le3h^4$. Use
$2hA\le h^2/(132m)+132m A^2$ and
\[
 132m(8m^{-15}+320000m^{-26}L^2)\le 2cR
\]
by \eqref{eq:lowconst}, checking the decreasing powers at $m=4$.
This proves
\begin{equation}\label{eq:lowK}
                 (1+1/(12m))h^2\le 2c K .
\end{equation}

\subsection{The exact score difference}

Put $\sigma=\sqrt{1-r^2}$. If $G_i\ge G_l$ for all $l$, then
\begin{equation}\label{eq:lowexchange}
 (T_r C)_i-(T_r C)_j\ge b(r(G_i-G_j)/\sigma),\qquad
 b(t)=\frac{1-m\int\varphi(x+t)\Phi(x)^{m-1}\,dx}{m-1}.
\end{equation}
Indeed the conditional second scores, after rescaling, are
independent unit-variance normals with means $rG_l/\sigma$.
Exchange the two competing coordinates on the region where
$i$ leads $j$. The density difference is nonnegative there
and is multiplied by the probability that all others are
below the larger coordinate. This last factor is smallest
when their means are all raised to $rG_i/\sigma$, giving
the displayed expression by symmetry among $m-1$ labels.

By integration by parts,
$b(0)=0$, $b'(t)=m\int\varphi(x+t)\varphi(x)\Phi(x)^{m-2}\,dx>0$,
$b'(0)=c$. The probability measure
$\nu(dx)=(m/c)\varphi(x)^2\Phi(x)^{m-2}\,dx$ has density at
most $m^2$ relative to $N(0,1/2)$ by $c\ge1/(2m)$.
Jensen and the exponential moment at $2L$ give
$\E_\nu x\le L$ and $\E_\nu e^{x/L}\le e$.
Consequently $b'(t)\ge c e^{-tL-t^2/2}$ for $t\ge0$.
Integration to $r\min(v,R)$ gives
\begin{equation}\label{eq:lowlin}
 \frac2r\langle C-f,T_r C\rangle
  \ge2c K(1-rRL/2-r^2R^2/6)\ge(2-9rL^2)cK ,
\end{equation}
where $r\le3/64$ suffices for the last inequality.

\subsection{A trace estimate for the higher degrees}

We prove $S_t(f-C)\le150cK$ at $t=1/L^2$. Let $p=1+1/t$,
$\alpha_0=1-2/p$, $U=T_{\sqrt t}u$ for a vector field of
joint $L^2$ norm one. For $v>1/L$ the absolute contribution
to $\E(U_{J_X}-U_i)$ is bounded by
\[
   (4L m^{-\alpha_0} K_f)^{1/2},\qquad
     K_f=\E[\min(v,R)1_{\{v>1/L\}}].
\]
Use Cauchy--Schwarz, then H\"older with the two label laws
both uniform, and $\|T_{\sqrt t}u_l\|_p\le\|u_l\|_2$.
The coefficient is at most $55c$ since $m^{1-\alpha_0}\le e$.

For $0<v\le1/L$ group transfers by unordered pair $\{i,j\}$.
Write $s=(G_i-G_j)/\sqrt2$ and let $Y$ be the other orthogonal
coordinates, which determine $z=(G_i+G_j)/2$.
A transfer requires $|s|\le w=1/(\sqrt2 L)$ and the event
$E_{ij}=\{\max_{k\ne i,j}G_k\le z+1/(2L)\}$.
As $z$ has variance $1/2$, translating its density and using
$\E_\nu e^{x/L}\le e$ gives
$\PP(E_{ij})\le 2\sqrt\pi\,e c/m=:q$.
For $\psi_{ij}(Y)=\|u_i(\cdot,Y)-u_j(\cdot,Y)\|_{L^2(\gamma_1)}$
the Mehler row norm gives
\[
 \sup_{|s|\le w}|U_i-U_j|\le M T_{\sqrt t}^Y\psi_{ij},\qquad
   M^2=(1-t^2)^{-1/2}\exp(t w^2/(1+t))<1.15
\]
using $L^2\ge2\log4$. If $F(s,Y)$ is the conditional probability
of a transfer in this pair in the small-gap range, then
\[
       \left(\int F\,d\gamma_1(s)\right)^2
           \le\frac2{\sqrt\pi}\int \sqrt2|s|F\,d\gamma_1(s)
\]
by filling the density nearest zero. Cauchy--Schwarz over the
fibers and pairs, followed by H\"older on $E_{ij}$ and
hypercontractivity, bounds the square of the small-gap
contribution by
\[
     (K-K_f)\frac2{\sqrt\pi} M^2 q^{\alpha_0}
           \sum_{i<j}\|\psi_{ij}\|_2^2 \le 93 c(K-K_f).
\]
Indeed $\sum_{i<j}|u_i-u_j|^2\le m|u|^2$ and
$q^{\alpha_0}\le e^2 q$ since $q\ge m^{-2}$.
Combining the two ranges and taking the supremum over $u$
proves the estimate since $55+93<150$.

\begin{proof}[Proof of Theorem~\ref{thm:low}]
The constant degree of $f-C$ vanishes and the first has squared
norm $h^2$. By nonnegativity of the squared Hermite norms,
the contribution of degrees at least two to $S_r(f-C)/r$
is bounded by $r S_t(f-C)/t^2\le150rL^4 cK$. Apply
\eqref{eq:lowK} and \eqref{eq:lowlin} in the quadratic expansion:
\[
 \frac{s_m-S_r(f)}r\ge
    c K\left(\frac{2}{12m+1}-9rL^2-150rL^4\right)
                      \ge \frac{cK}{100m}.
\]
For the last step $r\le1/(1024mL^4)$ and
$2m/(12m+1)\ge8/49$.
If $K=0$ the rule equals the simplex almost everywhere.
Its moment matrix has rank $m-1$ and its row space contains
all score differences, so the conclusion descends to the
original space. This also gives the low-dimensional strictness.

For $n\ge m-1$ the polar frame can be completed in the original
space on $\mathbf1^\perp$, with an auxiliary common mean that
does not affect the decision or gaps. Thus
$p=\PP(J_X\ne i)\ge d(f)$. Let $\Delta$ be the top-two gap.
For $u\ge0$ its density is
\begin{align*}
 q_\Delta(u)&=m(m-1)\int\varphi(x+u)\varphi(x)\Phi(x)^{m-2}\,dx\\
   &=e^{-u^2/4}m(m-1)\int\varphi(z)^2\Phi(z-u/2)^{m-2}\,dz
          \le q_\Delta(0)=a ,
\end{align*}
where the last identity follows by parts. Since $p/a<R$ and
on a mistake $v\ge\Delta$,
$K\ge\int_0^{p/a}(p-au)\,du=p^2/(2a)$.
This gives \eqref{eq:low}.
\end{proof}

\chapterhead{II}{The sharp bound at fixed correlation}

The preceding arguments compare individual partitions with the
simplex. We now optimize over all partitions at once. Throughout
this part $0<r<1$ is fixed, $m$ tends to infinity and the dimension
may vary arbitrarily. We return to the notation of
Section~\ref{sec:norm}, in particular $L=\log m$,
$D=\sqrt{2L}$ and $c=\alpha^2mJ_r(1/m)$.

For a prescribed partition the best prediction of the second
label from the first observation is the index with the largest
conditional probability. This prediction can violate the mass
constraints. We therefore estimate the distribution of the largest
conditional probability after subtracting a separate price for
each label. We first control the tail for one label, then compare
the union of high levels across labels with independent events.
Optimizing the prices leads to the allocation problem
in \eqref{eq:alloc}.

\section{A tail law for the score of a small set}\label{sec:score}

Consider a single measurable function $0\le f\le1$ with $\E f=\eps$,
in a dimension that may vary with $m$. We call $T_r f/c$ its
\emph{score}. We shall relate the frequency of high scores to the
noise stability of $f$. Write
\[
 g=\frac{T_r f}{c},\qquad \ell=\log g,\qquad B=\nabla\ell/D,\qquad
 A=|B|^2,\qquad s=\frac{\E fg}{\eps},\qquad \lambda_0=\alpha\beta .
\]
The Gaussian kernel is strictly positive, so $\ell$ is well defined.
By \eqref{eq:normal} and \eqref{eq:borell}, $s\le\alpha^{-2}$.
Unmarked integrals in this section are with respect to $\gm$.

\begin{theorem}\label{thm:tail}
Every such sequence admits a subsequence and constants $s_0,a\ge0$
such that $s\to s_0$ and
\begin{equation}\label{eq:tail}
 \eps^{-1}\PP(g>v)\longrightarrow a v^{-q}\quad(v>0),
                    \qquad a^\beta\le\sqrt{s_0}.
\end{equation}
Along the full sequence, for each fixed $h\in\R$,
\begin{equation}\label{eq:grad}
 \int_{\ell\ge h}|A-\beta^2|=o(\eps),\qquad
 \int_{\ell\ge h}\|\nabla^2\ell\|_{\HH}^2=o(\eps D^4),
\end{equation}
where $\HH$ denotes the Hilbert--Schmidt norm. Uniformly for $v$ in
each compact subinterval of $(0,\infty)$,
\begin{equation}\label{eq:sharptail}
       \eps^{-1}\PP(g>v)\le (\sqrt{s}/v)^q+o(1).
\end{equation}
The errors in \eqref{eq:grad} and \eqref{eq:sharptail} are uniform in
the dimension and the choice of $f$.
\end{theorem}

The conclusion allows high scores to disappear altogether ($a=0$).
Otherwise their exponent is universal. The proof starts with an
exponential tilt in Hermite degree. This makes $g$ an approximate
eigenfunction of $\gen$ on its high level sets. A second identity
controls the Hessian of $\ell$, so that one can keep track of the
gradient length in the limiting equation for the law of $\ell$.
That equation determines the exponent. Comparing $f$ with a level
set of $g$ then gives the sharp coefficient.

\subsection{Preliminary tail estimates}
For $E=\{g\ge v\}$ of positive measure $z$, Cauchy--Schwarz after
applying $T_{\sqrt r}$ and \eqref{eq:borell} give
\begin{equation}\label{eq:level}
 zv\le\int_E g
 \le c^{-1}\sqrt{J_r(z)\E fT_r f}
 \le C_r\eps (z/\eps)^\alpha
                  \left(\frac L{1+\log(1/z)}\right)^{\beta/2}.
\end{equation}
Dropping $\log(1/z)$ gives $z\le C_r\eps v^{-q}\sqrt L$.
For $v\ge e^{-\kappa L}$
with $\kappa=1/(4q)$ this gives $\log(1/z)\ge L/2$ for large $m$.
Substitution in \eqref{eq:level} yields
\begin{equation}\label{eq:weak}
        \PP(g\ge v)\le C_r\eps v^{-q}\qquad(v\ge e^{-\kappa L}).
\end{equation}
In particular $\int_{g\ge v_0}g^2=O_{r,v_0}(\eps)$ for every fixed
$v_0>0$, since $q>2$.

For a scalar or Euclidean vector field $U$ with
$|U|\le g\ind_{\{g\ge v_0\}}$ we also have
\begin{equation}\label{eq:test}
                \|T_{\sqrt r}U\|_2=O_{r,v_0}(\sqrt{\eps c}).
\end{equation}
Indeed, use $|T_{\sqrt r}U|\le T_{\sqrt r}|U|$, layer integration and
Minkowski's inequality to bound the norm by
\[
 v_0\sqrt{J_r(\PP(g\ge v_0))}
     +\int_{v_0}^\infty \sqrt{J_r(\PP(g>v))}\dd v .
\]
The integrand is at most $C_r\sqrt{\eps c}\,v^{-q\alpha}$ for large
$m$ by \eqref{eq:borell} and \eqref{eq:weak}, and $q\alpha>1$.

\subsection{Localization in Hermite degree}

\begin{lemma}\label{lem:error}
Let $w=(\gen+\lambda_0 D^2)g$. For every fixed $h\in\R$,
\begin{equation}\label{eq:error}
 \int_{\ell\ge h}g|w|=o(\eps D^2),\qquad
 \int_{\ell\ge h}g|\nabla w|=o(\eps D^3).
\end{equation}
\end{lemma}

\begin{proof}
Let $f_j$ be the projection of $f$ onto Hermite degree $j$. On this
space $\gen$ acts by $-j$ and $T_r$ by $r^j$. Thus the weights
$\mu_j=r^j\|f_j\|_2^2/(\eps c)$ have sum $s$, and tilting them by
$e^{tj}$ amounts to changing the correlation. For fixed $t$ of either
sign with $|t|$ sufficiently small,
\[
 \sum_j e^{tj}\mu_j=\frac{\E fT_{re^t} f}{\eps c}
 \le\frac{J_{re^t}(\eps)}{\eps c}
 \le \exp\{D^2(\lambda_0 t+O_r(t^2))+O_{r,t}(\log L)\}.
\]
Indeed, writing $\delta(v)=(1-v)/(1+v)$, the logarithm of the ratio
involving $J_{re^t}$ is $L(\delta(r)-\delta(re^t))+O_{r,t}(\log L)$
by \eqref{eq:normal}. Its leading term has derivative $2L\alpha\beta$
at zero. This explains the centering $k_j=j-\lambda_0 D^2$.

Given $\xi>0$, choose $t_0>0$ so small that the quadratic error at
$\pm t_0$ is at most $\xi t_0/4$. The positive tilt controls degrees
above the center and the negative tilt controls those below. For
either sign we have
\[
 \sum_{\pm k_j\ge\xi D^2}e^{t_0|k_j|/2}\mu_j
 \le e^{-\xi t_0D^2/2}\sum_j e^{\pm t_0k_j}\mu_j
 \le \exp\{-\xi t_0D^2/4+O_{r,t_0}(\log L)\}.
\]
This absorbs the weight $(1+j/D^2)^3$. On the remaining interval
$k_j^2\le\xi^2D^4$ and $\sum_j\mu_j=O(1)$. Letting $\xi\downarrow0$
gives
\begin{equation}\label{eq:hermite}
 \sum_j(j-\lambda_0D^2)^2(1+j/D^2)\mu_j=o(D^4).
\end{equation}
To use these weights in a pairing with $w$, split the factor $r^j$
in $g$ equally between the two inputs. For $U$ as in \eqref{eq:test}
with $v_0=e^h$, orthogonality and Cauchy--Schwarz give
\[
 \left|\int U w\right|\le c^{-1}\|T_{\sqrt r}U\|_2
  \left(\sum_j(j-\lambda_0D^2)^2 r^j\|f_j\|_2^2\right)^{1/2}.
\]
For the pairing of a vector field $U$ with $\nabla w$, replace $r^j$
in the sum by $j r^{j+1}$. In fact $\nabla f_j$ has degree $j-1$,
its squared norm is $j\|f_j\|_2^2$, and the factor paired with
$r^{(j-1)/2}$ from $T_{\sqrt r}U$ is $r^{(j+1)/2}$.
Choose $U=g\ind_{\{\ell\ge h\}}$ times the sign of $w$ or the unit
direction of $\nabla w$ (zero when the latter vanishes). Now apply
\eqref{eq:test} and \eqref{eq:hermite}.
\end{proof}

\subsection{The Hessian of the log score}
Gaussian convolution yields two pointwise estimates,
\begin{equation}\label{eq:point}
 \nabla^2\ell\succeq-\frac{r^2}{1-r^2}I_n,\qquad
 |\nabla\ell|\le\frac r{\sqrt{1-r^2}}\,
                         \frac{\varphi(\Phi^{-1}(cg))}{cg}.
\end{equation}
For the first, multiply $g$ by $\exp(r^2|x|^2/(2(1-r^2)))$ to get the
Laplace transform of a positive measure. For the second, a directional
derivative of $T_r f$ is $r/\sqrt{1-r^2}$ times a Gaussian first moment
of a function of mass $cg$ taking values in $[0,1]$. Its absolute
maximum is attained by a half-space. The ratio
$\varphi(\Phi^{-1}(u))/u$ decreases and is asymptotic at zero to
$\sqrt{2\log(1/u)}$. Thus for each fixed $h$,
\begin{equation}\label{eq:gradmax}
        |B|\le \beta+o(1)\quad\text{on }\{\ell\ge h\},
\end{equation}
since $r\sqrt{\delta/(1-r^2)}=\beta$.

Put $P=|\nabla\ell|^2$, $e=w/g$. The chain rule and the Gaussian
Bochner identity give
\begin{align}
 \gen\ell&=-\lambda_0 D^2-P+e,\label{eq:drift}\\
 \gen P+2\nabla\ell\cdot\nabla P
    &=2P+2\|\nabla^2\ell\|_{\HH}^2+2\nabla\ell\cdot\nabla e.\nonumber
\end{align}
Let $\chi$ be smooth and nondecreasing, zero below $h-1$ and one
above $h$. Multiply the second identity by $g^2\chi(\ell)$ and integrate
by parts. The derivative of $g^2$ cancels the transport term, leaving
\[
 2\int g^2\chi(P+\|\nabla^2\ell\|_{\HH}^2)
     =-\int g^2\chi'\nabla\ell\cdot\nabla P
                      -2\int g^2\chi\nabla\ell\cdot\nabla e .
\]
For each fixed $m,n$, $g$ and its derivatives are bounded, the cutoff
keeps denominators away from zero and factors of $x$ have polynomial
growth. This justifies integration by parts. By \eqref{eq:point},
$\nabla\ell\cdot\nabla P\ge-2r^2 P/(1-r^2)$. Hence the first term on
the right is bounded above by $O_h(\eps D^2)$ using \eqref{eq:weak}
and \eqref{eq:gradmax}. Since
$g|\nabla e|\le|\nabla w|+|w||\nabla\ell|$, the absolute value of
the second term is bounded by a constant times
\[
 D\int_{\ell\ge h-1}g|\nabla w|+
 D^2\int_{\ell\ge h-1}g|w|=o(\eps D^4)
\]
by Lemma~\ref{lem:error}. This proves the Hessian estimate of
\eqref{eq:grad}. Since $\nabla A=2(\nabla^2\ell)\nabla\ell/D^2$,
it also proves
\begin{equation}\label{eq:gradA}
            \int_{\ell\ge h}|\nabla A|^2=o(\eps D^2).
\end{equation}

\subsection{The exponent and the sharp coefficient}
\begin{proof}[Completion of the proof of Theorem~\ref{thm:tail}]
By \eqref{eq:weak} the measures $\nu_m=\eps^{-1}\law(\ell,A)$ have
uniformly bounded mass on compact subsets of $\R\times[0,\infty)$.
From any subsequence we may therefore extract a further subsequence
with $s\to s_0$ and $\nu_m$ converging vaguely to a Radon measure
$\nu$. By
\eqref{eq:gradmax} its support is contained in $0\le z\le\beta^2$,
where $(y,z)$ denote the coordinates. Furthermore
\begin{equation}\label{eq:vague}
                 \nu\{y>h\}\le C_r e^{-qh}\qquad(h\in\R).
\end{equation}
Test \eqref{eq:drift} against $\psi(\ell,A)$ for
$\psi\in C_c^\infty(\R^2)$. Integrating by parts and using
$|\nabla\ell|^2=D^2 A$ gives
\[
 \int\bigl((\lambda_0+z)\psi-z\partial_y\psi\bigr)\dd\nu_m
 =\frac{1}{\eps D^2}\int
    \bigl(e\psi+\partial_z\psi\,\nabla\ell\cdot\nabla A\bigr),
\]
where the tests on the right are evaluated at $(\ell,A)$.
Their support lies in $\{\ell\ge h\}$ for some fixed $h$.
Here $g\ge e^h$, so \eqref{eq:error} makes the first term negligible.
For the second use Cauchy--Schwarz with \eqref{eq:gradA} and
$\int_{\ell\ge h}|\nabla\ell|^2=O_h(\eps D^2)$ from \eqref{eq:weak}
and \eqref{eq:gradmax}. Passing to the limit yields
\begin{equation}\label{eq:limitode}
           \int(\lambda_0+z)\psi\dd\nu=\int z\partial_y\psi\dd\nu .
\end{equation}
Only the $y$-derivative appears, so we can localize in $z$ without
differentiating a cutoff. Take $\psi(y,z)=\phi(y)\zeta(kz)$ with
$\phi,\zeta\in C_c^\infty(\R)$ and $\zeta=1$ near zero.
As $k\to\infty$, dominated convergence gives
$\lambda_0\int_{\{z=0\}}\phi(y)\dd\nu=0$. Thus $z=0$ carries no mass.
On $z>0$ the measure has the form
\[
             d\nu=e^{-(1+\lambda_0/z)y}\dd y\dd\xi(z).
\]
Indeed, on strips bounded away from zero insert
$\psi=e^{(1+\lambda_0/z)y}\phi(y,z)/z$ in \eqref{eq:limitode}.
The resulting weighted measure has zero distributional derivative
in $y$ and is therefore Lebesgue measure in $y$ times a transverse
measure. These measures agree on overlapping strips.

The upper tail bound now matters at \emph{negative} levels. If a closed
interval $[z_1,z_2]\subset(0,\beta^2)$ had positive $\xi$-mass, the
mass of $h<y<h+1$ would grow at least as fast as a positive constant
times $\exp(-(1+\lambda_0/z_2)h)$ as $h\to-\infty$. This contradicts
\eqref{eq:vague}, since $1+\lambda_0/z_2>1+\lambda_0/\beta^2=q$.
Consequently $d\nu=aqe^{-qy}\dd y\,\delta_{\beta^2}(\dd z)$ for
some $a\ge0$. Every level $y=h$ is a continuity level. The bounds
\eqref{eq:weak} and \eqref{eq:gradmax} allow passage to the full
region $y>h$ and also to $y\ge h$. This gives the tail limit and
the first estimate in \eqref{eq:grad}, the latter along the full
sequence by the subsequence principle.

For $v>0$, layer integration and \eqref{eq:weak} give
\[
        \eps^{-1}\E[g\ind_{\{g>v\}}]
        \longrightarrow a v^{1-q}+\int_v^\infty a t^{-q}\dd t
                         = a v^{1-q}/\alpha.
\]
For $a>0$ use the middle bound in \eqref{eq:level} on $\{g>v\}$,
retaining $\E f T_r f=\eps c s$. Since $z\sim\eps a v^{-q}$,
\eqref{eq:normal} at mass $z$ yields
\[
        a v^{1-q}/\alpha\le\sqrt{s_0}\,(a v^{-q})^\alpha/\alpha .
\]
Since $1-q=-q\alpha$, the powers of $v$ cancel, leaving
$a^{1-\alpha}\le\sqrt{s_0}$. This also holds for $a=0$.
Monotonicity of the tails gives uniform convergence on
compact positive intervals along the extracted subsequence.
Any failure of uniformity in \eqref{eq:grad} or \eqref{eq:sharptail}
would give a sequence contradicting these conclusions.
\end{proof}

\section{A comparison for unions of high scores}\label{sec:union}

Different scores may be strongly dependent. We show that, to first
order, their high level sets cover at most as much Gaussian mass as
independent events with the same probabilities. The key is to view all
the log scores along a common Ornstein--Uhlenbeck path. On the time
scale $D^{-2}$, each high log score moves like Brownian motion with
the same drift and variance rate. The directions of motion can be
arbitrary, which leads to the following Gaussian comparison.

\subsection{Linear events}

\begin{lemma}\label{lem:linear}
Let $Z_i$ be any finite family of jointly Gaussian standard normal
variables, possibly with singular covariance. Write
$p_i=\PP(Z_i>z_i)$ and $\Lambda=\sum_i p_i$. As $\min_i z_i\to\infty$,
\begin{equation}\label{eq:linear}
              \PP(\exists i:\ Z_i>z_i)\le 1-e^{-\Lambda}+o(1)
\end{equation}
uniformly in the number of variables and their covariance.
\end{lemma}

\begin{proof}
Suppose first that $\Lambda\le K$. For independent standard normals
$N_i$ independent of the $Z_i$, put $Z_i(t)=\sqrt t\,Z_i+\sqrt{1-t}\,N_i$.
Write $P(t)=\PP(Z_i(t)\le z_i\ \forall i)$. At $t=1-\eta$ with
$0<\eta<1/2$, the exceedances are conditionally independent given
all the $Z_i$. If $P_i$ are their conditional probabilities, then
\[
 P(1-\eta)=\E\prod_i(1-P_i)
     \ge \E e^{-\sum_i P_i}-\tfrac12\sum_i\E P_i^2
                      \ge e^{-\Lambda}-o_{\eta,K}(1).
\]
Indeed, telescope the products using
$0\le e^{-x}-(1-x)\le x^2/2$ on $[0,1]$, and apply Jensen's inequality.
Two draws using the same $Z_i$ and independent copies of $N_i$ have
correlation $1-\eta$. Thus $\E P_i^2=J_{1-\eta}(p_i)=o_\eta(p_i)$
uniformly as $\max_i p_i\to0$. It remains to remove the added noise
while controlling the possible decrease in $P$.

With $R_{ij}=\E Z_iZ_j$, the Gaussian differentiation formula
\cite{Plackett} gives, for $1-\eta\le t<1$,
\begin{equation}\label{eq:plackett}
 P'(t)=\sum_{i<j} R_{ij}\varphi_{tR_{ij}}(z_i,z_j)
 \PP\bigl(Z_l(t)\le z_l\ \forall l\ne i,j\mid
                  Z_i(t)=z_i,Z_j(t)=z_j\bigr).
\end{equation}
Here $\varphi_v$ is the bivariate standard normal density of correlation
$v$. For $t<1$ the covariance is nonsingular. Differentiation of the
Gaussian density with respect to a symmetric pair of off-diagonal
entries gives the mixed spatial derivative $\partial_i\partial_j$.
Integration over the rectangle gives the boundary term in
\eqref{eq:plackett}.

For $R_{ij}<0$ put $a=-tR_{ij}\in(0,1)$. If $x,y\ge1$,
\[
 \frac{\varphi_{-a}(x,y)}{\varphi(x)\varphi(y)}
              \le (1-a^2)^{-1/2}\exp(-axy/(1-a)).
\]
Only negative correlations can decrease $P(t)$. After multiplication
by $|R_{ij}|\le2a$ the right side is at most $2/(xy)$, by
$u e^{-u}\le1$ with $u=axy/(1-a)$. Thus $\varphi(x)/x\le2\tail(x)$
gives
\begin{equation}\label{eq:negative}
 \sum_{i<j:\,R_{ij}<0}|R_{ij}|\varphi_{tR_{ij}}(z_i,z_j)
       \le 8\sum_{i<j}p_i p_j\le4\Lambda^2,\qquad
                  t\ge1/2,\quad \min_i z_i\ge1 ,
\end{equation}
for $t<1$. Thus $P(1)\ge P(1-\eta)-4\eta K^2$, using continuity
at one since each coordinate is atomless. First send the thresholds
to infinity, then $\eta$ to zero. When $\Lambda>K$ the error in
\eqref{eq:linear} is at most $e^{-K}$. Letting $K\to\infty$
proves the lemma.
\end{proof}

\subsection{Linear motion on a short time scale}
Consider the stationary process
\begin{equation}\label{eq:ou}
 dX_t=-X_t\dd t/D^2+(\sqrt2/D)\dd W_t,\qquad X_0\sim\gm ,
\end{equation}
where $W$ is an independent standard $n$-dimensional Brownian motion.
The generator is $\gen/D^2$. By \eqref{eq:drift} the drift of
$\ell(X_t)$ is therefore $-\lambda_0-A+e/D^2$. On high level sets
\eqref{eq:grad} puts $A$ close to $\beta^2$, giving drift close to
$-\beta$. To compare several scores driven by the same $W$, we also
need the direction of each gradient to remain nearly constant.
Let $v=B/|B|$ where $B\ne0$, and take any fixed unit vector elsewhere.
An unused coordinate may be added if needed.

\begin{lemma}\label{lem:path}
For fixed $h\in\R$, $T>0$, $\xi>0$, uniformly in $n,f$ as in
Section~\ref{sec:score},
\begin{equation}\label{eq:path}
 \PP\left(\ell(X_0)\ge h,\ 
 \sup_{0\le t\le T}\left|\ell(X_t)-\ell(X_0)+\beta t
                   -\sqrt2\beta\,v(X_0)\cdot W_t\right|>\xi\right)
        =o(\eps).
\end{equation}
\end{lemma}

\begin{proof}
Fix $a<h$ and stop at $\sigma=\inf\{t\ge0:\ell(X_t)\le a\}$.
Write $J=\{\ell(X_0)\ge h\}$, so $\PP(J)=O_h(\eps)$. We estimate
probabilities of intersections with $J$ throughout.
Recall $P=|\nabla\ell|^2$ and $e=w/g$ from \eqref{eq:drift}.
The commutator $\gen\nabla\ell=\nabla\gen\ell+\nabla\ell$ gives
\[
             D^{-2}\gen B=D^{-3}(-\nabla P+\nabla e)+D^{-2}B .
\]
On $\{\ell\ge a\}$ the integral of the norm of the right side is
$o(\eps)$. For $\nabla P$ use
$|\nabla P|\le2\|\nabla^2\ell\|_{\HH}|\nabla\ell|$,
\eqref{eq:grad}, \eqref{eq:gradmax} and Cauchy--Schwarz. For
$\nabla e$ use $g|\nabla e|\le|\nabla w|+|w||\nabla\ell|$,
\eqref{eq:error} and $g\ge e^a$.

Apply It\^o's formula to $B(X_{t\wedge\sigma})$. After multiplication
by $\ind_J$ the expected total variation of the drift is bounded by
$T$ times the preceding integral by stationarity. The expected trace
of the quadratic variation of its martingale part is at most
\[
              \frac{2T}{D^4}\int_{\ell\ge a}
                   \|\nabla^2\ell\|_{\HH}^2\dd\gm=o(\eps).
\]
Indeed, all times before stopping on $J$ lie in the displayed region,
and $\ind_J$ is measurable at time zero. Markov's and Doob's
inequalities therefore give, for every $\eta>0$,
\[
 \PP\Big(J\cap\big\{\sup_{t\le T}
        |B(X_{t\wedge\sigma})-B(X_0)|>\eta\big\}\Big)=o(\eps).
\]
On $J$ the supremum is bounded by \eqref{eq:gradmax}. Its second
moment restricted to $J$ is thus at most $\eta^2\PP(J)+o(\eps)$ for
every $\eta>0$. Letting $\eta\downarrow0$ and applying
$(|B|-\beta)^2\le|A-\beta^2|$ at time zero, we obtain from \eqref{eq:grad}
\[
  \E\ind_J \sup_{t\le T}
       |B(X_{t\wedge\sigma})-\beta v(X_0)|^2=o(\eps).
\]
Before stopping,
\[
        d\ell=(-\lambda_0-A+e/D^2)\dd t+\sqrt2 B\cdot dW_t .
\]
Replacing the drift by $-\lambda_0-\beta^2=-\beta$ costs $o(\eps)$
in expected total variation on $J$ by \eqref{eq:grad},
\eqref{eq:error} and stationarity. The preceding supremum bound and
Doob's inequality allow replacement of $B$ in the stochastic integral
by $\beta v(X_0)$ with expected squared supremum error $o(\eps)$
on $J$. This proves \eqref{eq:path} with all processes stopped
at the same time.

On $J$, if $\sigma\le T$ then, outside an event of probability
$o_a(\eps)$,
\[
       \inf_{t\le T}(\sqrt2\beta\,v(X_0)\cdot W_t-\beta t)
                        \le a-h+1 .
\]
Conditionally on $X_0$ the projection is a standard Brownian motion.
The probability of this last event together with $J$ is bounded by
$C_h\eps$ times a probability tending to zero as $a\to-\infty$.
First take $m\to\infty$ and then $a\to-\infty$ to remove the stopping.
\end{proof}

\subsection{Comparison with independent events}

\begin{theorem}\label{thm:union}
Let $f_i:\R^n\to[0,1]$, $1\le i\le m$, have means $1/m$, and put
$\ell_i=\log(T_r f_i/c)$. For any fixed $h_0\in\R$, uniformly for
$h_i\ge h_0$,
\begin{equation}\label{eq:union}
   \PP(\exists i:\ell_i>h_i)\le
       1-\exp\left(-\sum_i\PP(\ell_i>h_i)\right)+o(1).
\end{equation}
No condition on $\sum_i f_i$ is needed.
\end{theorem}

\begin{proof}
Use \eqref{eq:ou} with the same initial point and path for all $i$.
By stationarity we can evaluate the log scores at any fixed time $T>0$.
We first approximate them by affine functions of $W_T$, keeping
only indices that start above $-M$. Compare the events
\begin{align*}
 E_i&=\{\ell_i(X_T)>h_i\},\\
 F_i&=\{\ell_i(X_0)>-M,\ 
 \ell_i(X_0)-\beta T+\sqrt2\beta\,v_i(X_0)\cdot W_T>h_i\},
\end{align*}
where $v_i$ is the unit direction in Lemma~\ref{lem:path}. Then
\begin{equation}\label{eq:coupling}
   \lim_{M\to\infty}\limsup_{m\to\infty}
                         \sum_i\PP(E_i\triangle F_i)=0.
\end{equation}
The discarded indices may be numerous. For any one of them to matter,
its log score must rise from at most $-M$ to above $h_0$. By reversibility
this has the same probability as starting above $h_0$ and ending
at or below $-M$. We can now use Lemma~\ref{lem:path} from the high
end with tolerance one. By \eqref{eq:weak} the probability is at most
\[
    o_{T,h_0}(\eps)+C_{h_0}\eps\,
       \PP(\sqrt2\beta N_T-\beta T\le -M-h_0+1),\qquad N_T\sim N(0,T).
\]
For starting values above $-M$, use the same lemma forward with
tolerance $\xi$. The conditional probability that the linear endpoint
lies within $\xi$ of the threshold is at most $C_{r,T}\xi$ by the
normal density bound. The resulting error per index is at most
$o_{T,M,\xi}(\eps)+C_{M,r,T}\eps\xi$ by \eqref{eq:weak}.
Sum and let $m\to\infty$, $\xi\downarrow0$, then $M\to\infty$.

Condition on $X_0$. For each active index the event $F_i$ becomes
\[
       v_i(X_0)\cdot\frac{W_T}{\sqrt T}>
       \frac{h_i-\ell_i(X_0)+\beta T}{\sqrt2\beta\sqrt T}.
\]
The left sides are jointly Gaussian with standard normal marginals
and correlations $v_i(X_0)\cdot v_j(X_0)$. The drift raises the
thresholds by $\sqrt{T/2}$, allowing us to use Lemma~\ref{lem:linear} irrespective
of these correlations. Put $\Lambda_0=\sum_i\PP(F_i\mid X_0)$.
When $\max_i\ell_i(X_0)\le\beta T/2$, every threshold is at least
\[
                 z(T)=\frac{\beta T/2+h_0}{\sqrt2\beta\sqrt T}.
\]
The exceptional probability is at most $C_r e^{-T/2}$ by
\eqref{eq:weak}, since $q\beta=1$. Apply Lemma~\ref{lem:linear}
conditionally, then average and use concavity of $1-e^{-x}$ to get
\[
        \PP(\cup_i F_i)\le 1-e^{-\E\Lambda_0}
                       +\eta(z(T))+C_r e^{-T/2}
\]
with $\eta(z)\to0$ as $z\to\infty$, uniformly in the directions,
number of events and $M$. Since $1-e^{-x}$ is $1$-Lipschitz on
$[0,\infty)$, the cost of replacing the union probability and the sum
of marginal probabilities by those of the $E_i$ is at most
$2\sum_i\PP(E_i\triangle F_i)$. For fixed $T$ this cost vanishes in
the limits $m\to\infty$ followed by $M\to\infty$ in
\eqref{eq:coupling}. Stationarity identifies the resulting
probabilities with those in \eqref{eq:union}. We can now let
$T\to\infty$, as both $\eta(z(T))$ and $C_r e^{-T/2}$ tend to zero.
\end{proof}

\subsection{A prediction problem}
We isolate what the comparison achieves before the partition
constraint enters. After observing $X$, a player chooses one of
$m$ targets $E_i$ of Gaussian measure $1/m$ and wins if $Y$ lies
in that target. The targets can overlap. The optimal conditional
probability of success is $\max_i T_r\ind_{E_i}(X)$.

\begin{corollary}\label{thm:prediction}
For fixed $0<r<1$ and $n\ge m-1$,
\[
       \sup_{(E_i),I}\PP(Y\in E_{I(X)})
                    \sim\Gamma(1+\alpha)\,mJ_r(1/m).
\]
The upper bound holds in every dimension. The same equivalent
holds when the selector $I(X)$ must be uniform on $[m]$.
\end{corollary}

\begin{proof}
Set $Z_m=c^{-1}\max_i T_r\ind_{E_i}(X)$. By \eqref{eq:borell},
the parameter $s$ in Theorem~\ref{thm:tail} for each target is at
most $\alpha^{-2}$. Combining \eqref{eq:sharptail} with
Theorem~\ref{thm:union} gives
\[
       \PP(Z_m>v)\le1-\exp\big(-(\alpha v)^{-q}\big)+o(1)
                                                  \qquad(v>0).
\]
For sharpness take the $E_i$ to be upper half-spaces of threshold
$d$ whose normals point toward the unit vertices of a centered
regular simplex. The vector of projections has the law of
$\sqrt{m/(m-1)}(G_i-\bar G)$ for independent standard normals $G_i$
with average $\bar G$. Selecting the largest projection is balanced
and optimal for these targets. If $M$ is this maximum, then
$d(M-d)\Rightarrow-\log S$ for $S\sim\Exp(1)$ by Mills' formula,
since $d\bar G\to0$ in probability. At projection $d+t/d$ the
normalized conditional probability is
\[
     c^{-1}\tail\left(\frac{d-r(d+t/d)}{\sqrt{1-r^2}}\right)
                                 \longrightarrow\alpha^{-1}e^{\beta t}
\]
locally uniformly in $t$, by \eqref{eq:normal}. Thus $Z_m$ converges
to $\alpha^{-1}S^{-\beta}$, attaining the tail bound. The union
bound and \eqref{eq:weak} give $C_r v^{-q}$ as a common majorant
for $v\ge1$. Integrating and using $c=\alpha^2mJ_r(\eps)$ proves
the result.
\end{proof}

In a partition each target must also be the set on which it is
chosen. Even before imposing this condition in full, we can see why
treating the cells alike limits the attainable agreement.

\subsection{Why different cell stabilities are necessary}
The two comparisons already identify a cost of beating the simplex.
Let $u_i=\E f_iT_rf_i/J_r(\eps)$ and take $I$ uniform on $[m]$.

\begin{corollary}\label{thm:root}
Uniformly over balanced rules in all dimensions,
\begin{equation}\label{eq:root}
 \E\sqrt{u_I}\le\Gamma(1+\alpha)+o(1),\qquad
 \frac{S_r(f)}{mJ_r(\eps)}-\Gamma(1+\alpha)^2
                  \le\Var(\sqrt{u_I})+o(1).
\end{equation}
The simplex attains both bounds asymptotically.
\end{corollary}

\begin{proof}
Write $g_i=T_rf_i/c$ and $a_i=\sqrt{\E f_i g_i/\eps}=\sqrt{u_i}/\alpha$.
Fix $\eta>0$ and keep $J=\{i:a_i\ge\eta\}$. For $v>0$,
\eqref{eq:sharptail} gives $m\PP(g_i/a_i>v)\le v^{-q}+o(1)$
uniformly on $J$, since $a_i\le1/\alpha$. For $M=\max_{i\in J}g_i/a_i$
(zero if $J$ is empty), Theorem~\ref{thm:union} and \eqref{eq:weak} give
\[
 \PP(M>v)\le1-e^{-v^{-q}}+o(1),\qquad
 \PP(M>v)\le C_r(\eta v)^{-q}\quad(v\ge1/\eta).
\]
One can send the thresholds of omitted indices to infinity.
The first bound is the tail of $S^{-\beta}$ for $S\sim\Exp(1)$,
up to $o(1)$. Integrating gives
\[
 \frac1m\sum_{i\in J}a_i=\E\sum_{i\in J} f_i g_i/a_i
             \le\E M\le\Gamma(\alpha)+o(1).
\]
The omitted terms cost at most $\eta$ in the average. Let $\eta\downarrow0$
after taking the limit. The second assertion follows by expanding
the variance. For the simplex each $u_i$ tends to $\Gamma(1+\alpha)^2$
by \eqref{eq:normal}.
\end{proof}

\section{Finite prices and the upper bound}\label{sec:upper}

We first record a refinement of Theorem~\ref{thm:main}.
Given $N$ groups of labels of sizes $m_j$ with $m_j/m\to\pi_j>0$,
we consider each of the following restrictions separately.
\begin{enumerate}
 \item Each group has a common value of $\E f_i(X)f_i(Y)$ for its labels.
 \item Every simultaneous choice of permutations within the groups
 can be realized on the labels by an orthogonal map of the input space,
 up to null sets.
\end{enumerate}

\begin{theorem}\label{thm:classes}
Fix $N$ and suppose $n_m\ge m-1$. Under either restriction the
supremum of $S_r(f)/(mJ_r(1/m))$ tends to $V(\pi)$.
If one only requires at most $N$ distinct individual stabilities,
the limit is $V_N$. In each case the result holds both for partitions
and for fractional rules, and the upper bound holds in every dimension.
\end{theorem}

\subsection{The price equation}
For a fixed observation, choosing the largest score maximizes the
conditional chance of agreement with a prescribed second rule.
This choice need not use the labels equally often. We will subtract
a constant $d_j$ from every score in group $j$. The average cost
of these prices under a balanced rule is known in advance. The next
lemma chooses them to enforce balance in the limiting construction.

For the next lemma only, the index $j$ runs over an arbitrary finite
number of classes. Write $A(x)=\av{x^\alpha}$ for $x\ge0$.

\begin{lemma}\label{lem:price}
Given positive probabilities $\pi_j$ and numbers $a_j>0$, there are
prices $d_j$ with $0\le d_j\le a_j$ and $\min_jd_j=0$, and a strictly
decreasing bijection $\lambda:(0,\infty)\to(0,\infty)$, such that
\begin{equation}\label{eq:price}
 x_j(t)=\left(\frac{a_j}{\lambda(t)+d_j}\right)^q,\qquad
             \sum_j\pi_jx_j(t)=t,\qquad \av{x_j}=1.
\end{equation}
These functions uniquely maximize $\sum_j\pi_j a_j A(x_j)$ under the
constraints in \eqref{eq:alloc}. Each $x_j$ is smooth with positive
derivative on $(0,\infty)$ and vanishes continuously at zero.
\end{lemma}

\begin{proof}
For a price vector $d$, maximize
$\sum_j\pi_j(a_j v_j^\alpha/\alpha-d_jv_j)$ over $v_j\ge0$ with
$\sum_j\pi_jv_j=t$. Denote the maximum by $P_d(t)$. For $t>0$ strict
concavity gives uniqueness, and the infinite marginal derivative at
zero forces all entries to be positive. Normalize $\min_jd_j=0$ by
a common shift. The multiplier equation gives the first two relations
in \eqref{eq:price}, with $\lambda$ the inverse of
\[
                    z\longmapsto\sum_j\pi_j(a_j/(z+d_j))^q.
\]
Indeed, the stationarity equations are
$a_j v_j^{\alpha-1}=\lambda+d_j$. A zero price forces $\lambda>0$,
and substituting the equations into the constraint determines it.
The displayed function decreases from infinity to zero with negative derivative.
The claims about $x_j$ follow, including $0\le x_j(t)\le t/\pi_j$.

Minimize $\sum_j\pi_jd_j+\av{P_d}$, which is invariant under a common
shift. With our normalization, $P_d\ge0$ by using only a zero-price
entry, so a minimum exists by coercivity and continuity. Comparing the
optimizers at nearby prices and using $x_j(t)\le t/\pi_j$ for dominated
convergence gives partial derivative $\pi_j(1-\av{x_j})$. At the
minimum in the full price space each derivative vanishes. The mean
constraint implies $d_j\le a_j$, and integrating the pointwise
maximization proves the assertion about the objective.
\end{proof}

In computing $V(\pi)$ we may thus restrict to smooth increasing
functions. Indeed, for any feasible family $y_j$ apply the lemma
with $a_j=A(y_j)>0$. Optimality followed by Cauchy--Schwarz gives
\[
  \sum_j\pi_j A(y_j)^2\le\sum_j\pi_j A(y_j)A(x_j)
          \le\Big(\sum_j\pi_j A(y_j)^2\sum_j\pi_j A(x_j)^2\Big)^{1/2}.
\]
The first inequality is strict if the families differ on a set of
positive measure in any component.

\subsection{From simultaneous scores to prices}
For an arbitrary balanced rule put
\[
 g_i=T_r f_i/c,\qquad a_i=\sqrt{\E f_i g_i/\eps}>0,\qquad
                B_m=m^{-1}\sum_i a_i^2=S_r(f)/c.
\]
Positivity follows from the positive Gaussian kernel, and
$\max_i a_i\le1/\alpha$ by \eqref{eq:borell}.
Group equal $a_i$'s together or use any refinement of these groups.
Let $\pi^{(m)}$ be their proportions. Apply Lemma~\ref{lem:price}
to the common values in the groups and repeat the resulting $x_i,d_i$
over all labels within each group. Thus
\[
 \frac1m\sum_i x_i(t)=t,\qquad
             G_m^d(z):=\frac1m\sum_i(a_i/(z+d_i))^q=\lambda^{-1}(z).
\]
The advantage of this choice is that the tail bound
\eqref{eq:sharptail} for $g_i$ at height $z+d_i$ is precisely
$m^{-1}(a_i/(z+d_i))^q+o(m^{-1})$. Its sum is governed by
$\lambda^{-1}$. To use this fact, average the pointwise inequality
$\sum_i f_i(g_i-d_i)\le\max_i(g_i-d_i)$. Balance gives
\begin{equation}\label{eq:max1}
        B_m-\frac1m\sum_i d_i
        \le \E\big(\max_i(g_i-d_i)\big)_+.
\end{equation}
For fixed $z>0$, the thresholds $z+d_i$ stay in a compact subinterval
of $(0,\infty)$. Apply \eqref{eq:sharptail} and Theorem~\ref{thm:union}
to obtain
\[
         \PP(\max_i(g_i-d_i)>z)\le1-\exp(-G_m^d(z))+o(1).
\]
The positive part of the excess of the left side over the main term
is bounded by one below $z=1$ and by $C_r z^{-q}$ above, by
\eqref{eq:weak}. It therefore tends to zero in $L^1$. If $S$ is unit exponential, then $\lambda(S)>z$ exactly when
$S<G_m^d(z)$, since $\lambda$ is decreasing. Thus the upper bound
$1-\exp(-G_m^d(z))$ is itself a tail probability. Integration gives
\[
                 B_m\le\av{\lambda}+\frac1m\sum_i d_i+o(1).
\]
Differentiate $m^{-1}\sum_i x_i=t$. Integration by parts gives
$\av{x_i'}=\av{x_i}=1$ and $\av{(x_i^\alpha)'}=\av{x_i^\alpha}$,
since $0\le x_i(t)\le mt$. In particular, the two identities
$m^{-1}\sum_i x_i'=1$ and $\av{x_i'}=1$ let us combine the expected
maximum and the price correction in one integral.
Using $\lambda+d_i=a_i x_i^{\alpha-1}$ gives
\begin{align*}
 \av{\lambda}+\frac1m\sum_i d_i
 &=\frac1m\sum_i\av{(\lambda+d_i)x_i'}
   =\frac1{\alpha m}\sum_i a_i\av{x_i^\alpha}\\
 &\le\frac1\alpha\sqrt{B_m V(\pi^{(m)})}.
\end{align*}
The last step is Cauchy--Schwarz followed by feasibility of the
$x_i$ in \eqref{eq:alloc}. Multiplying by $\alpha^2$ and using
$2\alpha\sqrt{B_m V(\pi^{(m)})}\le\alpha^2 B_m+V(\pi^{(m)})$
gives
\begin{equation}\label{eq:upper}
             \alpha^2 S_r(f)/c\le V(\pi^{(m)})+o(1).
\end{equation}
Here $\alpha^2 S_r(f)/c=S_r(f)/(mJ_r(\eps))$ exactly.
In particular, no positive lower bound on the individual energies
was used to divide by the objective. For each fixed $z>0$ the
thresholds lie between $z$ and $z+1/\alpha$, and the integrable
bound above is independent of the group sizes. The error is
therefore uniform even if every group is a singleton or the number
of groups grows with $m$. Since $V(\pi^{(m)})\le\V$, this proves
the upper bound of Theorem~\ref{thm:main}.

\subsection{Continuity in the weights}
Omit entries of weight zero. For probability vectors of the same length,
\begin{equation}\label{eq:continuity}
             |V(\pi)-V(\widetilde\pi)|
                           \le\tfrac12\|\pi-\widetilde\pi\|_1 .
\end{equation}
Couple $J\sim\pi$ and $I\sim\widetilde\pi$ with
$\PP(I=J=i)=\min(\pi_i,\widetilde\pi_i)$. Given an old feasible
family, take $\widetilde x_i=\E[x_J\mid I=i]$. Both constraints hold
and $A(\widetilde x_i)\ge\E[A(x_J)\mid I=i]$ by concavity.
The loss is at most $\E\Var(A(x_J)\mid I)$, which is bounded by
$\PP(I\ne J)$ by predicting $A(x_J)$ with $A(x_I)\in[0,1]$,
giving arbitrary values in $[0,1]$ to absent entries. Interchange the
two vectors for the reverse bound. This proves \eqref{eq:continuity}.
Since the second restriction implies the first,
\eqref{eq:upper} gives all the upper bounds in Theorem~\ref{thm:classes}.

\section{Balanced partitions from first arrivals}\label{sec:construct}

We prove the lower bounds in Theorems~\ref{thm:main}
and \ref{thm:classes}. Fix a finite $\pi$ with positive entries and
a feasible family $x_j$ in \eqref{eq:alloc} with value arbitrarily
close to $V(\pi)$. By Lemma~\ref{lem:price} we may take smooth
functions with positive derivatives. Mixing each $x_j(t)$ with the
same small positive fraction of $t$ preserves feasibility and changes
the objective by arbitrarily little. We can therefore assume
\begin{equation}\label{eq:lines}
                      \eta t\le x_j(t)\le C t
\end{equation}
for some fixed $\eta>0$, $C<\infty$. Use the coupling in
\eqref{eq:continuity} to replace $\pi$ by $\pi^{(m)}=(m_j/m)_j$,
giving feasible functions $x_j^{(m)}$ which satisfy the same bounds
and converge locally uniformly to $x_j$. Their inverses also converge
locally uniformly, by strict increase of the limits.

\subsection{Independent coordinates}
Start in dimension $m$ with independent standard normal coordinates
$X_i$ and put $U_i=-m\log\Phi(X_i)$. Since $\Phi(X_i)$ is uniform on $(0,1)$, the probability
$\PP(U_i>u)$ is exactly $e^{-u/m}$. As $t$ increases, choose the first label $i$ such that
$U_i\le x_{j(i)}^{(m)}(t)$, where $j(i)$ denotes its group.
The probability of no arrival by time $t$ is
\[
       \prod_j \exp(-\pi_j^{(m)}x_j^{(m)}(t))=e^{-t}.
\]
There is a unique first arrival almost surely. For a specified label in group $j$, write $x=x_j^{(m)}$. Its
arrival time has density $e^{-x(t)/m}x'(t)/m$. All other clocks
survive to time $t$ with probability $e^{-t+x(t)/m}$. Multiplying,
the probability that this label wins in $\dd t$ is
$e^{-t}x'(t)\dd t/m$. Integration by parts gives mass
$\av{x_j^{(m)}}/m=1/m$. The rule is equivariant under arbitrary
permutations within the groups.

\begin{figure}[htbp]
 \centering
\begingroup\normalfont\normalsize
\setlength{\unitlength}{1bp}%
\resizebox{.98\linewidth}{!}{%
\begin{picture}(444,169)%
\put(0,0){\GraphPath{%
q 0.843 0.875 0.894 RG 0.45 w [] 0 d 1 j 22 32 m 210 32 l S Q
q 0.843 0.875 0.894 RG 0.45 w [] 0 d 1 j 22 54.4 m 210 54.4 l S Q
q 0.843 0.875 0.894 RG 0.45 w [] 0 d 1 j 22 76.8 m 210 76.8 l S Q
q 0.843 0.875 0.894 RG 0.45 w [] 0 d 1 j 22 99.2 m 210 99.2 l S Q
q 0.843 0.875 0.894 RG 0.45 w [] 0 d 1 j 22 121.6 m 210 121.6 l S Q
q 0.843 0.875 0.894 RG 0.45 w [] 0 d 1 j 22 144 m 210 144 l S Q
q 0.275 0.365 0.435 RG 0.5 w [] 0 d 1 j 22 32 m 22 29 l S Q
q 0.275 0.365 0.435 RG 0.5 w [] 0 d 1 j 59.6 32 m 59.6 29 l S Q
q 0.275 0.365 0.435 RG 0.5 w [] 0 d 1 j 97.2 32 m 97.2 29 l S Q
q 0.275 0.365 0.435 RG 0.5 w [] 0 d 1 j 134.8 32 m 134.8 29 l S Q
q 0.275 0.365 0.435 RG 0.5 w [] 0 d 1 j 172.4 32 m 172.4 29 l S Q
q 0.275 0.365 0.435 RG 0.5 w [] 0 d 1 j 210 32 m 210 29 l S Q
q 0.275 0.365 0.435 RG 0.6 w [] 0 d 1 j 22 32 m 210 32 l S Q
q 0.275 0.365 0.435 RG 0.6 w [] 0 d 1 j 22 32 m 22 144 l S Q
q 0.275 0.365 0.435 RG 1 w [2 2] 0 d 1 j 22 32 m 210 144 l S Q
q 0 0.431 0.424 RG 1.55 w [] 0 d 1 j 22 32 m 25.008 32.377 l 28.768 32.957 l 32.904 33.682 l 37.04 34.477 l 41.552 35.414 l
46.44 36.497 l 51.328 37.646 l 56.216 38.853 l 66.368 41.524 l 77.272 44.611 l 88.552 48.011 l
100.208 51.716 l 112.24 55.723 l 125.024 60.159 l 137.808 64.761 l 151.344 69.795 l 165.256 75.126 l
179.544 80.75 l 194.584 86.817 l 210 93.177 l S Q
q 0.533 0.267 0.106 RG 1.55 w [5 2] 0 d 1 j 22 32 m 25.008 33.415 l 28.768 35.075 l 32.904 36.814 l 37.04 38.483 l 41.552 40.234 l
46.44 42.063 l 56.216 45.531 l 66.368 48.908 l 77.272 52.317 l 88.552 55.637 l 100.208 58.876 l
112.24 62.037 l 125.024 65.217 l 137.808 68.231 l 151.344 71.261 l 165.256 74.218 l 179.544 77.106 l
194.584 79.999 l 210 82.823 l S Q
q 0.275 0.365 0.435 RG 0.6 w [] 0 d 1 j 77.648 117.12 m 120.512 93.152 l S Q
q 0.843 0.875 0.894 RG 0.45 w [] 0 d 1 j 252 32 m 434 32 l S Q
q 0.843 0.875 0.894 RG 0.45 w [] 0 d 1 j 252 54.4 m 434 54.4 l S Q
q 0.843 0.875 0.894 RG 0.45 w [] 0 d 1 j 252 76.8 m 434 76.8 l S Q
q 0.843 0.875 0.894 RG 0.45 w [] 0 d 1 j 252 99.2 m 434 99.2 l S Q
q 0.843 0.875 0.894 RG 0.45 w [] 0 d 1 j 252 121.6 m 434 121.6 l S Q
q 0.843 0.875 0.894 RG 0.45 w [] 0 d 1 j 252 144 m 434 144 l S Q
q 0.275 0.365 0.435 RG 0.5 w [] 0 d 1 j 252 32 m 252 29 l S Q
q 0.275 0.365 0.435 RG 0.5 w [] 0 d 1 j 288.4 32 m 288.4 29 l S Q
q 0.275 0.365 0.435 RG 0.5 w [] 0 d 1 j 324.8 32 m 324.8 29 l S Q
q 0.275 0.365 0.435 RG 0.5 w [] 0 d 1 j 361.2 32 m 361.2 29 l S Q
q 0.275 0.365 0.435 RG 0.5 w [] 0 d 1 j 397.6 32 m 397.6 29 l S Q
q 0.275 0.365 0.435 RG 0.5 w [] 0 d 1 j 434 32 m 434 29 l S Q
q 0.275 0.365 0.435 RG 0.6 w [] 0 d 1 j 252 32 m 434 32 l S Q
q 0.275 0.365 0.435 RG 0.6 w [] 0 d 1 j 252 32 m 252 144 l S Q
q 0.098 0.208 0.298 RG 0.9 w [3 2] 0 d 1 j 252 76.8 m 434 76.8 l S Q
q 0 0.431 0.424 RG 1.6 w [] 0 d 1 j 252 47.893 m 252.364 52.601 l 252.728 54.034 l 253.092 55.095 l 253.82 56.736 l 254.548 58.049 l
255.276 59.174 l 256.004 60.174 l 257.096 61.513 l 258.188 62.711 l 259.28 63.806 l 260.372 64.82 l
261.828 66.073 l 263.284 67.235 l 264.74 68.322 l 266.56 69.596 l 268.38 70.789 l 270.2 71.916 l
274.204 74.2 l 276.388 75.352 l 278.936 76.627 l 283.668 78.824 l 288.764 80.986 l 294.224 83.109 l
300.048 85.189 l 306.236 87.225 l 312.424 89.107 l 318.976 90.953 l 325.892 92.762 l 333.172 94.528 l
340.452 96.17 l 348.46 97.851 l 356.468 99.413 l 365.204 100.999 l 373.94 102.474 l 383.04 103.906 l
392.504 105.293 l 402.332 106.636 l 412.524 107.934 l 423.08 109.187 l 434 110.396 l S Q
}}%
\put(22,154){\makebox[0pt][l]{\color[rgb]{0.098,0.208,0.298}\scalebox{0.812}{\bfseries A\enspace Cumulative rates}}}%
\put(17,29.3){\makebox[0pt][r]{\color[rgb]{0.275,0.365,0.435}\scalebox{0.74}{$0$}}}%
\put(17,51.7){\makebox[0pt][r]{\color[rgb]{0.275,0.365,0.435}\scalebox{0.74}{$1$}}}%
\put(17,74.1){\makebox[0pt][r]{\color[rgb]{0.275,0.365,0.435}\scalebox{0.74}{$2$}}}%
\put(17,96.5){\makebox[0pt][r]{\color[rgb]{0.275,0.365,0.435}\scalebox{0.74}{$3$}}}%
\put(17,118.9){\makebox[0pt][r]{\color[rgb]{0.275,0.365,0.435}\scalebox{0.74}{$4$}}}%
\put(17,141.3){\makebox[0pt][r]{\color[rgb]{0.275,0.365,0.435}\scalebox{0.74}{$5$}}}%
\put(22,20){\makebox[0pt][c]{\color[rgb]{0.275,0.365,0.435}\scalebox{0.74}{$0$}}}%
\put(59.6,20){\makebox[0pt][c]{\color[rgb]{0.275,0.365,0.435}\scalebox{0.74}{$1$}}}%
\put(97.2,20){\makebox[0pt][c]{\color[rgb]{0.275,0.365,0.435}\scalebox{0.74}{$2$}}}%
\put(134.8,20){\makebox[0pt][c]{\color[rgb]{0.275,0.365,0.435}\scalebox{0.74}{$3$}}}%
\put(172.4,20){\makebox[0pt][c]{\color[rgb]{0.275,0.365,0.435}\scalebox{0.74}{$4$}}}%
\put(210,20){\makebox[0pt][c]{\color[rgb]{0.275,0.365,0.435}\scalebox{0.74}{$5$}}}%
\put(70.88,117.12){\makebox[0pt][c]{\color[rgb]{0.275,0.365,0.435}\scalebox{0.74}{Sum}}}%
\put(174.28,105.92){\makebox[0pt][c]{\color[rgb]{0,0.431,0.424}\scalebox{0.74}{Group 1}}}%
\put(168.64,60.224){\makebox[0pt][c]{\color[rgb]{0.533,0.267,0.106}\scalebox{0.74}{Group 2}}}%
\put(116,4){\makebox[0pt][c]{\color[rgb]{0.275,0.365,0.435}\scalebox{0.785}{Time}}}%
\put(252,154){\makebox[0pt][l]{\color[rgb]{0.098,0.208,0.298}\scalebox{0.812}{\bfseries B\enspace Group 1 share at first arrival}}}%
\put(247,29.3){\makebox[0pt][r]{\color[rgb]{0.275,0.365,0.435}\scalebox{0.74}{$0$}}}%
\put(247,51.7){\makebox[0pt][r]{\color[rgb]{0.275,0.365,0.435}\scalebox{0.74}{$0.2$}}}%
\put(247,74.1){\makebox[0pt][r]{\color[rgb]{0.275,0.365,0.435}\scalebox{0.74}{$0.4$}}}%
\put(247,96.5){\makebox[0pt][r]{\color[rgb]{0.275,0.365,0.435}\scalebox{0.74}{$0.6$}}}%
\put(247,118.9){\makebox[0pt][r]{\color[rgb]{0.275,0.365,0.435}\scalebox{0.74}{$0.8$}}}%
\put(247,141.3){\makebox[0pt][r]{\color[rgb]{0.275,0.365,0.435}\scalebox{0.74}{$1$}}}%
\put(252,20){\makebox[0pt][c]{\color[rgb]{0.275,0.365,0.435}\scalebox{0.74}{$0$}}}%
\put(288.4,20){\makebox[0pt][c]{\color[rgb]{0.275,0.365,0.435}\scalebox{0.74}{$1$}}}%
\put(324.8,20){\makebox[0pt][c]{\color[rgb]{0.275,0.365,0.435}\scalebox{0.74}{$2$}}}%
\put(361.2,20){\makebox[0pt][c]{\color[rgb]{0.275,0.365,0.435}\scalebox{0.74}{$3$}}}%
\put(397.6,20){\makebox[0pt][c]{\color[rgb]{0.275,0.365,0.435}\scalebox{0.74}{$4$}}}%
\put(434,20){\makebox[0pt][c]{\color[rgb]{0.275,0.365,0.435}\scalebox{0.74}{$5$}}}%
\put(375.76,63.36){\makebox[0pt][c]{\color[rgb]{0.098,0.208,0.298}\scalebox{0.74}{Overall share 0.4}}}%
\put(343,4){\makebox[0pt][c]{\color[rgb]{0.275,0.365,0.435}\scalebox{0.785}{Time}}}%
\end{picture}}%
\endgroup
 \caption{An example of \eqref{eq:price} with $\pi=(0.4,0.6)$,
 $a=(0.71,1.13)$ and $q=3$. The prices are $0$ and approximately
 $0.35106$. Left, the two cumulative rates $\pi_j x_j(t)$ sum to
 $t$. Right, the probability $\pi_1x_1'(t)$ that group 1 wins given
 first arrival at time $t$. Its exponential average is $0.4$.}
 \label{fig:classes}
\end{figure}
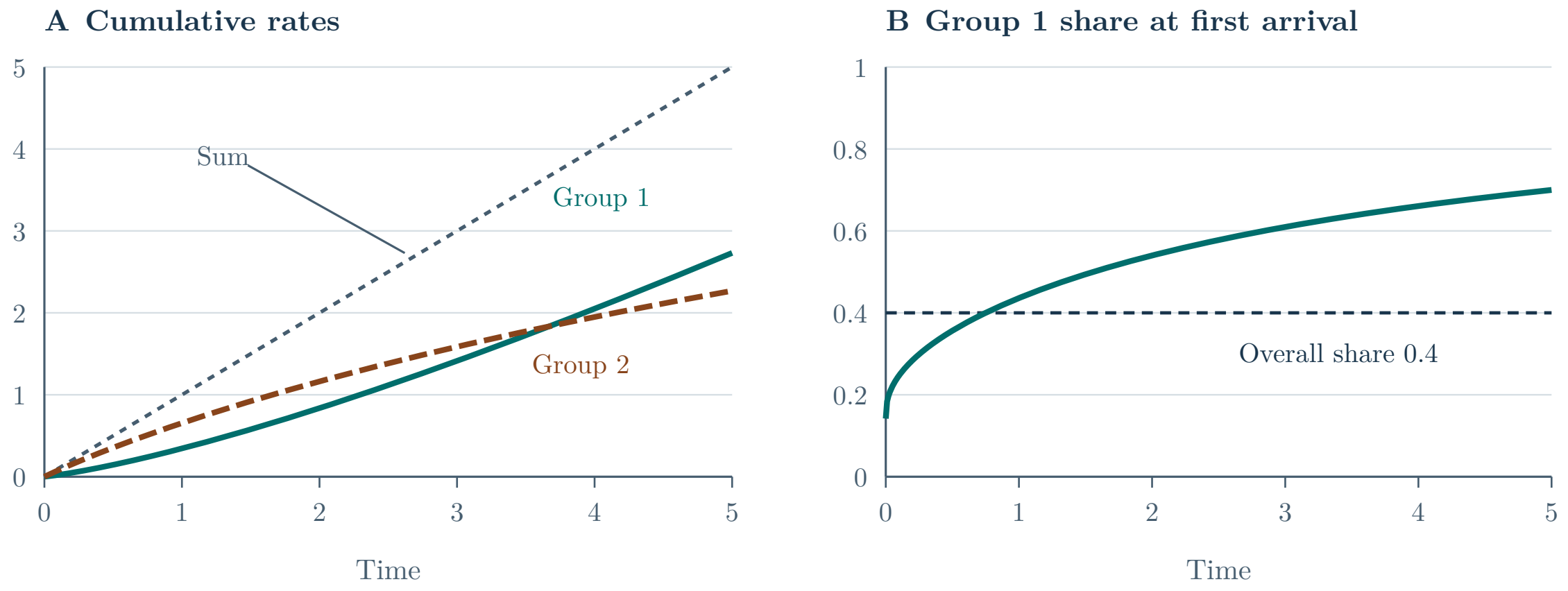

For a specified label in group $j$ condition on its two tail
coordinates taking values $u,v$. Its times tend to
$t=x_j^{-1}(u)$ and $t'=x_j^{-1}(v)$. To win twice it needs every
other label to arrive later at both observations. For bounded times,
a competing label has probability $O(\eps c)=o(1/m)$ of arriving
early at both, by Lemma~\ref{lem:scale} and \eqref{eq:lines}. The
two single-observation probabilities for a competitor in group $k$
at times $a,a'$ are $1-e^{-x_k^{(m)}(a)/m}$ and
$1-e^{-x_k^{(m)}(a')/m}$. Taking the product of the two-observation
survival probabilities over all competitors therefore gives a limit
$e^{-t-t'}$. The omitted label changes the logarithm of this product
by $O(1/m)$ for bounded times.

First integrate over $0<u,v\le B$. The normalized density of the
specified label can be replaced by $(uv)^{-\beta}$ in $L^1$ by
Lemma~\ref{lem:scale}, and the survival probabilities lie in $[0,1]$.
The limit of this truncated contribution divided by $\eps c$ is
\[
                 \left(\int_0^B u^{-\beta}e^{-x_j^{-1}(u)}\dd u\right)^2 .
\]
To evaluate the limit as $B\to\infty$, take $S$ unit exponential.
Then $e^{-x_j^{-1}(u)}=\PP(x_j(S)>u)$, so that
\[
  \int_0^\infty u^{-\beta}e^{-x_j^{-1}(u)}\dd u
   =\E\int_0^{x_j(S)}u^{\alpha-1}\dd u
   =\frac{\E x_j(S)^\alpha}{\alpha}=\frac{A(x_j)}{\alpha}.
\]
There is no loss at infinity. Indeed, deleting all wins with $U_i>B$ removes
total probability at most $e^{-B/C}$ by \eqref{eq:lines}. If the
deleted pieces have masses $b_i\le\eps$, their summed stability
is at most
\begin{equation}\label{eq:pieces}
        \sum_i J_r(b_i)\le mJ_r(\eps)\sum_i b_i
\end{equation}
by convexity. The square root of stability is the norm of the vector
after applying $T_{\sqrt r}$, so the triangle inequality bounds the
change in the normalized square root by $e^{-B/(2C)}$. Hence the
independent construction satisfies
\begin{equation}\label{eq:lower}
       \lim_{m\to\infty}\frac{S_r(f)}{mJ_r(\eps)}
                          =\sum_j\pi_j A(x_j)^2 .
\end{equation}
This argument also covers the rule \eqref{eq:trunc} directly with
$w$ replaced by a group proportion tending to $w$ and $L$ by its
negative logarithm. Use first crossing times, with infinity for a
level never crossed. The two piecewise linear functions have the
same upper bound $Ct$ uniformly for large $m$. Apart from range
endpoints of measure zero the inverse times converge, possibly to
infinity. In the latter case survival by all competitors has limit
zero, by first bounding it at any fixed time and then sending that
time to infinity. The derivative and integration formulas hold
piecewise. This realizes \eqref{eq:ratio} by taking the highest
score of the first group if it exceeds a threshold, and otherwise
the highest of the second.

\subsection{Projection and exact balance}
The construction so far uses one coordinate per label. The simplex
uses one fewer. Orthogonal projection preserves the order of the
scores within each group, but can change which group wins because
the clocks in different groups run at different rates. We first show
that this effect is small and then correct the group probabilities.

Let $Z_i=X_i-\bar X$ with $\bar X=m^{-1}\sum_i X_i$. This vector is
standard Gaussian in the zero-sum subspace. In the independent rule
write the group times as
\[
    T_j=(x_j^{(m)})^{-1}\left(\min_{i:\,j(i)=j}U_i\right)
\]
and use $\widetilde T_j$ for the corresponding times computed from
$Z_i$. The $T_j$ are independent, with survival functions
$\exp(-\pi_j^{(m)}x_j^{(m)}(t))$. They converge jointly to independent
continuous laws of full support on $(0,\infty)$. Their limiting
winning probabilities are $\pi_j$.

For each group $\widetilde T_j-T_j\to0$ in probability.
Indeed, its original maximum $M_j$ satisfies
$m\tail(M_j)=O_{\PP}(1)$ and $M_j/D\to1$ in probability by the
distribution of a Gaussian maximum. As $\bar X=O_{\PP}(m^{-1/2})$,
the normal hazard bound gives
$\tail(M_j-\bar X)/\tail(M_j)\to1$ in probability. The group minima
of $-m\log\Phi$ before and after projection therefore differ by
$o_{\PP}(1)$. Local uniform convergence of the inverse functions and
tightness give the claim.

Restore exact group masses by choosing a winner that minimizes
$\widetilde T_j+\theta_j$ and then takes the highest score in that
group. Such prices exist. For $m>N$, any vector of $N$ selected
coordinates, one from each group, has a nonsingular covariance after
projection. The vector of group maxima thus has a density by taking
the finite union over possible winners. The same holds for the times
by their smooth changes of variables with nonvanishing derivatives.
There are no ties at any fixed prices. Minimize
\[
          \E\max_j(-\widetilde T_j-\theta_j)
                         +\sum_j\pi_j^{(m)}\theta_j .
\]
The times have finite means by \eqref{eq:lines} and
$-\log\Phi(x)\le C'(1+x^2)$. Normalize $\min\theta_j=0$. The first
term is bounded below by $-\sum_j\E\widetilde T_j$, so a minimum
exists. The derivatives in the full price space give exactly the
required winning probabilities.

These normalized prices tend to zero. An unbounded price along a
subsequence would drive that group's probability to zero by tightness
of the times. For any bounded subsequential limit, the priced limiting
times still have no ties. If the prices differed, the union of the
cheapest groups would retain all its wins and gain strictly positive
probability, by independence and full support of the limiting times.
This contradicts its prescribed limiting mass. Thus the projected,
rebalanced rule disagrees with the original one with probability
$o(1)$, since the within-group winners are unchanged and the limiting
times have no ties. It retains all within-group permutation symmetries,
so each label has mass exactly $1/m$.

For two balanced partitions $f,\widetilde f$ on a common space,
with disagreement probability $e_m$, \eqref{eq:pieces} applied
separately to the positive and negative parts of $f-\widetilde f$
gives
\[
       |\sqrt{S_r(f)}-\sqrt{S_r(\widetilde f)}|
                           \le2\sqrt{mJ_r(\eps)e_m}.
\]
Consequently \eqref{eq:lower} still holds in dimension $m-1$.
Taking the supremum over the initial families and then over finite
probability vectors gives the lower bounds in
Theorems~\ref{thm:classes} and \ref{thm:main}. For the restriction
to at most $N$ distinct stabilities use at most $N$ positive limiting
weights, approximated by integer proportions. Higher dimensions
follow by adjoining unused coordinates.

\section{The optimal allocation and its dual}\label{sec:dual}

The finite price equation maximizes a weighted sum of the moments
$A(x_j)$ at fixed type weights. To optimize the weights as well, we ask whether it
can help to introduce a new type. The answer gives a single dual
function $H$ whose equality cases determine all the optimal types.

There are three steps in the proof of Theorem~\ref{thm:var}.
First we obtain an optimal law by compactness. We then transfer a
small part of every existing type to a single new type. Optimality
under every such transfer gives a dual inequality. Its equality
cases reduce the problem to locating the zeros of a real analytic
function.

 Write $d\nu(t)=e^{-t}\dd t$
on $(0,\infty)$. A general allocation is a jointly measurable
nonnegative family $x_\omega(t)$ on a probability space of types
$\omega$, with $\av{x_\omega}=1$ almost surely and
$\E_\omega x_\omega(t)=t$ for $\nu$-almost every $t$. Identify
functions equal $\nu$-almost everywhere. Recall $A(x)=\av{x^\alpha}$.

\subsection{Existence and finite approximation}
By Jensen's inequality $A(x_\omega)\in[0,1]$. Divide this interval
into $N$ intervals of length $1/N$ and let $J$ record the interval
containing $A(x_\omega)$. Replacing each group of positive weight
by its conditional mean function preserves both constraints.
As in \eqref{eq:continuity}, concavity bounds the loss by
$\E\Var(A(x_\omega)\mid J)\le1/(4N^2)$.
Thus the supremum over general allocations is $\V$, and
$\V-V_N\le1/(4N^2)$.

By Lemma~\ref{lem:price} we may approach the supremum by finite
allocations of nondecreasing functions. Let $\mathcal K$ be the space
of nonnegative nondecreasing functions with $\av{x}\le1$, in the
$L^1_{\rm loc}(0,\infty)$ topology. Each has a right-continuous
representative satisfying $x(t)\le e^t$. Helly selection on compact
subintervals, dominated convergence there and Fatou's lemma give
compactness of this metric space. The map $A$ is continuous on it,
since $e^{\alpha t}$ is $\nu$-integrable. The representatives may
be evaluated jointly measurably in $x,t$ by taking limits of averages
over intervals to the right.

Take a weakly convergent subsequence of a maximizing sequence of
laws on $\mathcal K$. For compactly supported continuous $\phi$,
the map $x\mapsto\av{\phi x}$ is bounded and continuous on
$\mathcal K$. Hence the limiting barycenter is still $t$ almost
everywhere. Its integral is one, and $\av{x}\le1$ on $\mathcal K$,
so $\av{x}=1$ almost surely. Continuity of $A^2$ gives attainment.
Laws with at most $N$ atoms form a closed set, as the continuous
image of $\mathcal K^N$ times the closed probability simplex.
This also gives attainment of each $V_N$ and of $V(\pi)$ for fixed
finite weights.

For later use, by Cauchy--Schwarz and concavity,
\begin{equation}\label{eq:coarseV}
 \E_\omega A(x_\omega)^2\le
 \E_\omega\av{x_\omega^\delta}\le\av{t^\delta}
                    =\Gamma(2\alpha)<1,
\end{equation}
where $2\alpha=1+\delta$ and $0<\delta<1$.

\subsection{A variation that adds one type}
For $y\in L^1(\nu)$ nonnegative, define the degree-one homogeneous
functional
\[
 \mathcal F(y)=\frac{\av{y^\alpha}^2}{\av{y}^\delta},\qquad
                      \mathcal F(0)=0.
\]
This functional lets us dispense temporarily with the individual
mean constraints. Suppose a finite measure $\sigma$ on types and
functions $y_\omega\ge0$ satisfy
$\int y_\omega(t)\dd\sigma(\omega)=t$. Set $M_\omega=\av{y_\omega}$.
Then $M_\omega\dd\sigma(\omega)$ is a probability measure because
$\av{t}=1$. Under this measure $y_\omega/M_\omega$ is a feasible
allocation, discarding zero means, and its value is
$\int\mathcal F(y_\omega)\dd\sigma(\omega)$.

Fix a maximizing allocation. Given $0\le y(t)\le C t$, set
$h(t)=y(t)/t$. Replace every $x_\omega$ by $(1-\xi h)x_\omega$
and insert the additional term $\xi y$. This preserves the barycenter,
so by the preceding normalization,
\[
   \E_\omega\mathcal F((1-\xi h)x_\omega)+\xi\mathcal F(y)\le\V
                     \qquad(0\le\xi C\le1/2).
\]
The denominators stay bounded away from zero, and the derivatives
are bounded in terms of $C,\alpha$ because $A(x_\omega)\le1$.
For $A=A(x_\omega)$ the derivative of the old term at zero is
\[
 \left.\frac{d}{d\xi}\mathcal F((1-\xi h)x_\omega)\right|_{\xi=0}
  =-2\alpha A\av{h x_\omega^\alpha}
        +\delta A^2\av{h x_\omega}.
\]
The derivative of the total value is nonpositive. Substituting
$h=y/t$ and moving the old terms to the right gives
\begin{equation}\label{eq:dominate}
 \mathcal F(y)\le\av{Hy},\qquad
 H(t)=\frac{\E_\omega[2\alpha A(x_\omega)x_\omega(t)^\alpha
                   -\delta A(x_\omega)^2 x_\omega(t)]}{t}.
\end{equation}
We have $|H(t)|\le2\alpha t^{-\beta}+\delta$ by concavity. Taking
$y(t)=t\ind_E(t)$ for arbitrary measurable $E$ gives $H\ge0$
almost everywhere. Apply the inequality to $y\wedge Ct$ and
let $C\to\infty$. Monotone convergence in each integral gives
\eqref{eq:dominate} for every nonnegative integrable $y$. Furthermore
\[
           \av{tH(t)}=(2\alpha-\delta)\E_\omega A(x_\omega)^2=\V .
\]
Thus almost every type of the optimal allocation gives equality
in \eqref{eq:dominate}. Conversely, every $H$ satisfying the
domination bounds the objective of every allocation by $\av{tH(t)}$.

\subsection{Scalar constraints and equality}
For $H\ge0$ with $\av{tH(t)}<\infty$, domination of $\mathcal F$
is equivalent to the family
\begin{equation}\label{eq:holderfamily}
  \av{(H+\delta u)y}\ge
    2\alpha u^{\delta/(2\alpha)}\av{y^\alpha}^{1/\alpha}
             \quad(u>0,\ y\in L^1(\nu),\ y\ge0).
\end{equation}
Indeed, for $B=\av{Hy}$ and $M=\av{y}$ positive and finite,
\[
 \inf_{u>0}\frac{B+\delta uM}{2\alpha u^{\delta/(2\alpha)}}
          =B^{1/(2\alpha)}M^{\delta/(2\alpha)}
\]
with minimum at $u=B/M$. The cases $y=0$, $B=0$ or $B=\infty$
follow directly or by taking a limit. For each $u>0$, H\"older gives
\[
       \av{y^\alpha}\le\av{(H+\delta u)y}^\alpha
                                    \av{(H+\delta u)^{-p}}^\beta ,
\]
with equality at $y=(H+\delta u)^{-p-1}$. Hence
\eqref{eq:holderfamily} is equivalent to
\begin{equation}\label{eq:dualconstraint}
            D_H(u):=(2\alpha)^p u^\tau
                        \av{(H+\delta u)^{-p}}\le1\qquad(u>0),
\end{equation}
since $p\delta/(2\alpha)=\tau$. This proves the exact dual
\eqref{eq:dual} without an interchange of infinite-dimensional extrema.

For a unit-mean function $x$ attaining equality in
\eqref{eq:dominate}, take
$u=\av{Hx}=A(x)^2>0$. Both inequalities above must be equalities.
Thus $D_H(u)=1$ and $x$ is a multiple of $(H+\delta u)^{-q}$.
To determine the multiple, write
$x=C(H+\delta u)^{-q}$. Then $(H+\delta u)x=C^{1/q}x^\alpha$.
Averaging gives $2\alpha u=C^{1/q}\sqrt u$. In particular, with
\begin{equation}\label{eq:K}
 K_u(z)=\left(\frac{2\alpha\sqrt u}{z+\delta u}\right)^q
       \quad (z>0,\ u\ge0),\qquad x_u(t)=K_u(H(t)),
\end{equation}
we have $x=x_u$ almost everywhere. For $u>0$ we also use
$K_u(0)$, given by continuity. Here $H>0$ almost everywhere,
since for all $v>0$ the constraint at $u=v$ gives
\begin{equation}\label{eq:smallH}
                 \nu\{H\le v\}\le v^b
\end{equation}
by restricting the integral to $H+\delta v\le 2\alpha v$.

Conversely, call $u>0$ a contact point if $D_H(u)=1$. Since
$D_H\le1$ we then have $D_H'(u)=0$. Differentiating yields
\[
 \av{(H+\delta u)^{-p-1}}=(2\alpha u)^{-1}\av{(H+\delta u)^{-p}} .
\]
Together with $D_H(u)=1$ this gives $\av{x_u}=1$ and
$A(x_u)=\sqrt u$. Also
$\av{Hx_u}=\av{(H+\delta u)x_u}-\delta u=(2\alpha-\delta)u=u$.
In particular $u\le1$. For our minimizing $H$, equality $u=1$
would imply $x_u=1$ by strict concavity, whence $H=1$,
contradicting \eqref{eq:coarseV}.

\subsection{The contact points and uniqueness}
The function $D_H$ is real analytic for $u>0$. Indeed, at any
$u_0>0$ the binomial expansion of $(H+\delta u)^{-p}$ converges
uniformly for $|u-u_0|\le u_0/2$ since $H\ge0$. Moreover
$D_H(u)=O(u^{\tau-p})\to0$ at infinity. Hence the contact set
is discrete with only finitely many points in each compact
subinterval of $(0,\infty)$.

Let $\pi$ now denote the law of $u=A(x_\omega)^2$ of an optimal
allocation. This probability is carried by the contact points, and
the corresponding functions are $x_u$. Each satisfies
$x_u\le(2\alpha/(\delta\sqrt u))^q$. A finite number of such functions
could not have unbounded barycenter $t$. Thus $\pi$ has infinitely
many atoms, which can be listed as $1>u_1>u_2>\cdots\downarrow0$.
For $z>0$ let
\begin{equation}\label{eq:G}
                 G_\pi(z)=\int K_u(z)\dd\pi(u).
\end{equation}
This function is real analytic by the same expansion, has strictly
negative derivative and vanishes at infinity. The barycenter condition
gives
$G_\pi(H(t))=t$ almost everywhere, forcing $G_\pi(0+)=\infty$.
Take the inverse function as a representative of $H$.
It decreases analytically from infinity to zero. Consequently each
$x_u$ for $u>0$ is bounded, real analytic and strictly increasing, and
\begin{equation}\label{eq:bary}
              \int x_u(t)\dd\pi(u)=t\quad(t>0),\qquad
                         \V=\int u\dd\pi(u).
\end{equation}

Any other dual minimizer gives equality on almost every type of this
same maximizing allocation. One common equality function, with
$u=A(x)^2$ fixed, recovers $H=2\alpha\sqrt u\,x^{-1/q}-\delta u$
almost everywhere by \eqref{eq:K}.
This proves uniqueness of the dual minimizer. For the primal, any two
optimal laws satisfy $G_\pi=H^{-1}$. Expanding $z^q G_\pi(z)$ in
powers of $1/z$ for $z>\delta$ gives all integer moments of
$u^b\dd\pi(u)$ on $[0,1]$. Polynomial density determines that measure,
and there is no mass of $\pi$ at zero. Hence $\pi$ and the law of
the functions $x_u$ are unique.

\subsection{Strict hierarchy}
If $V_N=V_{N+1}$, apply the one-type variation in
\eqref{eq:dominate} to an optimizer for $V_N$. Each varied family
has at most $N+1$ types, so the argument still gives domination for
every $y$ and $\av{tH(t)}=V_N$. This forces $V_N=\V$, contradicting
the infinite number of atoms. Finally, equality in the concavity
step of \eqref{eq:coarseV} would force almost every function of the
optimal allocation to equal its barycenter $t$. This too contradicts
the structure just proved. Since the only single-type allocation
is $x(t)=t$, this completes \eqref{eq:hierarchy} and the proof of
Theorem~\ref{thm:var}.

\section{Equality forces the distribution of types}\label{sec:types}

Which features of the construction are forced by optimality?
The dual problem supplies a mark for each cell and a correction
to its score. We will see that asymptotic optimality fixes the
distribution of these marks and forces the selected label to have
nearly maximal corrected score.

Fix the unique dual minimizer $H$ and optimal law $\pi$ of
Section~\ref{sec:dual}. Write $G=G_\pi=H^{-1}$ and recall $K_u$
from \eqref{eq:K}. For a balanced rule use the quantities
\begin{equation}\label{eq:adjust}
 g_i=T_r f_i/c,\qquad u_i=\frac{\alpha^2\E f_i g_i}{\eps},\qquad
 Y_i=2\alpha^2 g_i(X)-\delta u_i,\qquad M=\max_i Y_i .
\end{equation}
Thus $u_i$ is deterministic and $0<u_i=\E f_iT_rf_i/J_r(\eps)\le1$ by \eqref{eq:borell}.
Let $I$ be sampled with probabilities $f_i(X)$ conditionally on $X$.
We call the sequence asymptotically optimal if
\begin{equation}\label{eq:optimal}
             \bar u:=\frac1m\sum_i u_i=S_r(f)/(mJ_r(\eps))\to\V .
\end{equation}
No lower bound on the dimension is imposed in the equality results.

\begin{proposition}\label{prop:marks}
For any asymptotically optimal sequence,
\begin{equation}\label{eq:empirical}
               \frac1m\sum_i\delta_{u_i}\ \Longrightarrow\ \pi .
\end{equation}
Moreover, for each $z>0$,
\begin{equation}\label{eq:void}
 \PP(M\le z)\to e^{-G(z)},\qquad
 \sum_i\PP(Y_i>z)\to G(z),\qquad \E(M_+-Y_I)\to0 .
\end{equation}
The single-cell tail bound is also attained on average. For every
compact interval $J\subset(0,\infty)$,
\begin{equation}\label{eq:celltails}
   \frac1m\sum_i\sup_{z\in J}
       \left|m\PP(Y_i>z)-K_{u_i}(z)\right|\longrightarrow0 .
\end{equation}
\end{proposition}

\begin{proof}
We derive a formula for the deficit of an arbitrary balanced rule.
Put $G_m(z)=m^{-1}\sum_i K_{u_i}(z)$. For fixed $z>0$ the log thresholds
\begin{equation}\label{eq:threshold}
                   h_i(z)=\log\frac{z+\delta u_i}{2\alpha^2}
\end{equation}
are uniformly bounded. The correction in \eqref{eq:adjust} was
chosen so that the tail bound becomes the kernel of the optimal
allocation. The sign of the correction follows from the variation
in \eqref{eq:dominate}. At energy $u$ the marginal value of increasing
$x(t)$ is $2\alpha\sqrt u\,x(t)^{-\beta}-\delta u$, obtained by
differentiating both the numerator and the denominator of
$\mathcal F$. At a common marginal value $z$ this gives $x(t)=K_u(z)$.
The following computation recovers the very same formula for a
Gaussian cell without any prescribed geometry. Indeed, $Y_i>z$ means $g_i>e^{h_i(z)}$, and the
quantity $\sqrt{s}$ in \eqref{eq:sharptail} is $\sqrt{u_i}/\alpha$.
Thus $m\PP(Y_i>z)\le K_{u_i}(z)+o(1)$ uniformly in $i$. By
Theorem~\ref{thm:union},
\begin{equation}\label{eq:Mcontrol}
   \PP(M>z)\le1-\exp\left(-\sum_i\PP(Y_i>z)\right)+o(1)
                      \le 1-e^{-G_m(z)}+o(1).
\end{equation}
Both $\PP(M>z)$ and $1-e^{-G_m(z)}$ are bounded by $C_r z^{-q}$
for $z\ge1$, by \eqref{eq:weak} and the formula for $K_u$.
Consequently the positive part of $\PP(M>z)-(1-e^{-G_m(z)})$
tends to zero in $L^1(\dd z)$.
Conditioning on $X$ gives $\E g_I(X)=\sum_i\E f_i g_i=\bar u/\alpha^2$.
Balance gives $\PP(I=i)=1/m$ and hence $\E u_I=\bar u$. Therefore
\begin{equation}\label{eq:intM}
 (2-\delta)\bar u=\E Y_I\le\E M_+
              \le \int_0^\infty(1-e^{-G_m(z)})\dd z+o(1).
\end{equation}
To compare this integral with $\V$, we need an expression linear
in the empirical distribution of the $u_i$. The tangent to
$y\mapsto1-e^{-y}$ at $G(z)$ gives exactly this bound,
\begin{equation}\label{eq:tangent}
         1-e^{-G_m}\le1-(1+G)e^{-G}+e^{-G}G_m .
\end{equation}
The first two terms together equal $\int_0^{G(z)} t e^{-t}\dd t$.
Since $t<G(z)$ is equivalent to $z<H(t)$, integrating in $z$ first
gives $\av{tH(t)}=\V$. For the last term, if $S$ is unit exponential
then $e^{-G(z)}=\PP(H(S)\le z)$. We can therefore integrate $K_u$
from $H(S)$ to infinity and take the expectation. For $u>0$ this gives
\begin{equation}\label{eq:Kint}
 \int_0^\infty e^{-G(z)}K_u(z)\dd z
    =\frac{(2\alpha\sqrt u)^q}{p}\av{(H+\delta u)^{-p}}
    =2\beta uD_H(u)\le 2\beta u ,
\end{equation}
by \eqref{eq:dualconstraint} and $q/2-\tau=1$.

Let $R_m(z)$ be the right side of \eqref{eq:tangent} minus the
left side. Integrating this identity and averaging \eqref{eq:Kint}
over the labels gives
\[
 \int_0^\infty (1-e^{-G_m(z)})\dd z
 =\V+\frac{2\beta}{m}\sum_i u_iD_H(u_i)-\int_0^\infty R_m(z)\dd z .
\]
Subtract $\E Y_I$ from both sides, insert $\E M_+$ between the
two quantities on the left, and use $2-\delta-2\beta=1$. We obtain
\begin{equation}\label{eq:deficit}
 \begin{aligned}
 \V-\bar u
 &=\frac{2\beta}{m}\sum_i u_i(1-D_H(u_i))
     +\int_0^\infty R_m(z)\dd z+\E(M_+-Y_I)\\
 &\quad+\int_0^\infty
       \left|1-e^{-G_m(z)}-\PP(M>z)\right|\dd z+o(1).
 \end{aligned}
\end{equation}
The absolute value in the last term costs $o(1)$ by the
positive-part estimate above. Each displayed term before the
error is nonnegative, so under \eqref{eq:optimal} all four vanish
in the limit.

Take a subsequence along which the empirical measures converge
weakly on $[0,1]$ to a law $\zeta$. For every $z>0$ we have
$G_m(z)\to G_\zeta(z)=\int K_u(z)\dd\zeta(u)$.
Applying Fatou's lemma to $R_m$ and using strict concavity in
\eqref{eq:tangent} gives $G_\zeta=G$ almost everywhere, hence
everywhere by continuity. The moment argument
of Section~\ref{sec:dual} gives $u^b\dd\zeta=u^b\dd\pi$.
Both laws have mass one and $\pi$ has no atom at zero, so $\zeta=\pi$.
This proves \eqref{eq:empirical}.

Now $1-e^{-G_m}\to1-e^{-G}$ in $L^1$ by dominated convergence.
By \eqref{eq:deficit}, $\PP(M>z)\to1-e^{-G(z)}$ in $L^1(\dd z)$,
hence at every $z>0$ by monotonicity and continuity of the limit.
The two inequalities in \eqref{eq:Mcontrol} force convergence of
the sum of probabilities. Thus at each $z>0$ the average of
$K_{u_i}(z)-m\PP(Y_i>z)$ tends to zero, and the negative parts
are uniformly $o(1)$ by \eqref{eq:sharptail}. This gives convergence
in mean absolute value at each point of any finite grid in $J$.
Monotonicity of the tails and the uniform Lipschitz bound for
$K_u$ on $J$ for $0\le u\le1$ give \eqref{eq:celltails} by refining
the grid.
\end{proof}

The converse to the first and last limits in \eqref{eq:void}
has a useful consequence. It separates a test on the largest
score from a test on the choice of the winner.

\begin{corollary}\label{cor:articlechoice}
A sequence of balanced rules satisfies \eqref{eq:optimal}
if and only if
\[
 \PP(M\le z)\longrightarrow e^{-G(z)}\quad(z>0),
             \qquad \E(M_+-Y_I)\longrightarrow0 .
\]
\end{corollary}
\begin{proof}
For necessity use Proposition~\ref{prop:marks}. Conversely the
integrable tail bound following \eqref{eq:Mcontrol} gives
\[
   \E M_+\to\int_0^\infty(1-e^{-G(z)})\,dz=(1+2\beta)\V .
\]
For the identity take equality in \eqref{eq:tangent} with
$G_m=G$ and integrate \eqref{eq:Kint} against $\pi$, supported
on the contact set. Since $\E(M_+-Y_I)\to0$, we get
$(2-\delta)\bar u=\E Y_I\to(2-\delta)\V$.
\end{proof}

\chapterhead{III}{The geometry of near equality}

The marks in Proposition~\ref{prop:marks} tell us how much each
label contributes. To locate the cells themselves, one must keep
track of the original Gaussian vector. We first recover a
direction from near equality in a small-set inequality.
We then reconstruct the competition among all these directions
from the law of a maximum. The converse uses the same
directions on the original input, with no enlargement of the
dimension.

\section{A relative stability inequality for small sets}\label{sec:rigidity}

By \eqref{eq:weak}, at each fixed positive score level the sets of
exceedances have mass $O(1/m)$. To recover the winning label from the
Gaussian coordinates, we will have to approximate them by half-spaces.
Even the empty set would give an error tending to zero. We need
the error to be small compared with the mass.

\begin{theorem}[Relative stability of half-spaces]\label{thm:smallrigidity}
Fix $0<r<1$. For $0\le f\le1$ on Gaussian space of dimension $n\ge1$,
of mean $0<a\le1/2$, put $d=\tail^{-1}(a)$ and
\[
 H_e=\ind_{\{e\cdot x\ge d\}},\qquad
 D(f)=\inf_{|e|=1}\frac{\|f-H_e\|_1}{a},\qquad
 \Delta_r(f)=1-\frac{\E fT_rf}{J_r(a)} .
\]
There are positive constants depending only on $r$ such that
\begin{equation}\label{eq:relativeborell}
            c_rD(f)^2\le\Delta_r(f)\le C_rD(f)^\alpha .
\end{equation}
The exponent two on the left cannot be decreased, and $\alpha$
on the right cannot be increased, uniformly in the mass.
\end{theorem}

Mossel and Neeman \cite[Theorem~1.4]{MN} estimate the deficit in
the functional form of Borell's inequality. Their Corollary~1.9
treats $[0,1]$-valued functions of mean $1/2$. For sets of general
measure, Eldan's
bound \cite[Corollary~4]{Eldan} uses symmetric difference from the
half-space in the centroid direction, with mass-dependent constants
and a logarithmic loss for small deficits. Heilman
\cite[Theorem~1.6]{Heilman} uses a weighted comparison along the
centroid and assumes a positive lower bound on its norm. In
\eqref{eq:relativeborell} we fix $r$, normalize the two errors by
$J_r(a)$ and $a$, respectively, and optimize the normal direction.
This last freedom is useful when $a$ tends to zero.

In the proof the centroid first locates a coarse
direction. A transverse translation corrects it on the scale of the
boundary layer. Finally we choose the direction by a bounded test
whose derivative is supported near the boundary.

\subsection{A translation estimate}
The second step uses stability in the hypercontractive inequality.
For a related stability result for the Gaussian logarithmic Sobolev
inequality see Dolbeault, Esteban, Figalli, Frank and Loss
\cite[Corollary~1.2]{DEFFL}. We give a direct argument for the two
observations. Use the convention
$H^2(P,Q)=\int(\sqrt{dP}-\sqrt{dQ})^2$.

\begin{lemma}\label{lem:tiltstability}
For any probability density $A$ relative to $\gamma_n$,
\[
  1-\E A(X)^\alpha A(Y)^\alpha
             \asymp_r \inf_{b\in\R^n} H^2(A\dd\gamma_n,N(b,I)).
\]
\end{lemma}

\begin{proof}
First take $A$ smooth, bounded above and bounded away from zero,
with bounded first and second derivatives. Put
$Z=\E A(X)^\alpha A(Y)^\alpha$ and $e=1-Z\ge0$ by
Gaussian hypercontractivity \cite{Nelson}. For the bound on the
distance it suffices to consider $e$ small, since $H^2\le2$.
We realize $A\dd\gamma_n$ as the endpoint law of a Brownian path
with an adapted drift. A deterministic drift gives exactly a
translate. We will control the distance of the drift to a
deterministic function up to the first time its squared error
integrates to one. This truncation suffices for Hellinger distance.

Let $P_r$ be the joint law of Brownian paths $B,\widetilde B$
on $[0,1]$ with cross variation $rI\dd t$, and $P$ Wiener measure.
For the heat semigroup $P_t^{\rm heat}$ with variance $t$ put
\[
 M_t=P_{1-t}^{\rm heat}A(B_t),\qquad
 U_t=\nabla\log P_{1-t}^{\rm heat}A(B_t).
\]
Thus $M_0=1$ and $dM_t=M_t U_t\cdot dB_t$. Define probability laws
\[
 \frac{\dd\mu}{\dd P}=A(B_1),\qquad
 \frac{\dd\Pi}{\dd P_r}=
             A(B_1)^\alpha A(\widetilde B_1)^\alpha/Z .
\]
Write $\lambda$ for either marginal of $\Pi$.
Since $r\alpha=\beta$, It\^o's formula gives the drift of
$R_t=M_t^\alpha\widetilde M_t^\alpha$ as
$-\alpha\beta R_t|U_t-\widetilde U_t|^2/2$.
In particular $R_t\ge\E_{P_r}(R_1\mid\mathcal F_t)$ for the joint
filtration. Integrating the drift gives
\[
 e=\frac{\alpha\beta}{2}\int_0^1
       \E_{P_r}\big[R_t|U_t-\widetilde U_t|^2\big]\dd t .
\]
The squared difference is measurable at time $t$, so replacing
$R_t$ by $R_1$ inside the expectation gives a lower bound. Hence
\begin{equation}\label{eq:driftpair}
 \E_\Pi\|U-\widetilde U\|_{\mathcal H}^2\le\frac{2e}{\alpha\beta Z},
 \qquad \mathcal H=L^2([0,1];\R^n).
\end{equation}

We next pass from this coupling to concentration under a single
marginal. Set $F=A(B_1)$ and $G=(T_r(A^\alpha)(B_1))^{1/\beta}$.
Hypercontractivity $T_r:L^{1/\alpha}\to L^{1/\beta}$ gives
$\int G\dd P\le1$. Conditioning on $B$ gives
$d\lambda/dP=F^\alpha G^\beta/Z$. The scalar inequality
\[
 \alpha x+\beta y-x^\alpha y^\beta\ge c_r(\sqrt x-\sqrt y)^2
\]
follows by homogeneity and Taylor expansion at $x=y$ on $x+y=1$.
Integrating shows that $\|\sqrt F-\sqrt G\|_2^2\le C_re$.
Since $\sqrt{F^\alpha G^\beta}$ lies between $\sqrt F$ and $\sqrt G$,
normalization gives $H^2(\mu,\lambda)\le C_re$.

For any path event $E$, hypercontractivity applied to
$\ind_E F^\alpha$ gives $\Pi(E,E)\le\mu(E)^{2\alpha}/Z$.
This follows first for cylinder functions from the normalized
increments, then by $L^{1/\alpha}$ approximation. For each $\eta>0$
we have $\mu(E)\le(1+\eta)\lambda(E)+C_{r,\eta}e$ by the distance
bound. Choose $\eta$ and then $e$ small enough that
$(1+\eta)^{2\alpha}2^{1-2\alpha}/Z<1-c_r$. As the power $2\alpha$
is Lipschitz on bounded intervals, it follows that
\[
 \Pi(E,E^c)\ge c_r\lambda(E)-C_re\qquad(\lambda(E)\le1/2).
\]
For a real function $|f|\le1$ of the path let $m_f$ be a median
under $\lambda$. Integrate this last bound over the level sets of
$g^2$, where $g=(f-m_f)_+$. By symmetry and Cauchy--Schwarz,
\[
 c_r\int g^2\dd\lambda
 \le\tfrac12\E_\Pi|g^2-\widetilde g^2|+4C_re
 \le\left(\E_\Pi|f-\widetilde f|^2\int g^2\dd\lambda\right)^{1/2}
       +4C_re .
\]
Repeating with the negative part and absorbing gives
$\Var_\lambda f\le C_r(\E_\Pi|f-\widetilde f|^2+e)$.

Applying this inequality coordinate by coordinate would multiply
the error by the dimension. Instead let $Q$ be a finite-rank
orthogonal projection on $\mathcal H$, and $N$ an independent standard
Gaussian on its range. Test with the cosine and sine of $(N,QU)$,
add and average in $N$. The sum of the two variances at fixed $N$
is $1-|\E_\lambda\exp(i(N,QU))|^2$. On the right, the sum of
squared differences is at most $|(N,Q(U-\widetilde U))|^2$,
whose average in $N$ is $\|Q(U-\widetilde U)\|^2$.
The Gaussian characteristic function and \eqref{eq:driftpair} give
\[
 \iint (1-e^{-\|QU(x)-QU(y)\|^2/2})\dd\lambda(x)\dd\lambda(y)\le C_re .
\]
Let $Q$ increase to the identity. Since $1-e^{-s/2}\ge c\min(1,s)$,
averaging in $y$ selects a deterministic $v\in\mathcal H$ such that
$\E_\mu\min(1,\|U-v\|^2)\le C_re$. Here we used
$\int h\dd\mu\le2\int h\dd\lambda+2H^2(\mu,\lambda)$ for $0\le h\le1$.

Let $Q_v$ be Wiener measure with drift $v$ and stop when the integral
of $|U_t-v_t|^2$ first reaches one, or at time one, whichever comes
first. Denote this time by $\sigma$ and write $\nu_\sigma$ for
the restriction of a path law $\nu$ to $\mathcal F^B_\sigma$.
The densities of $\mu_\sigma$ and $(Q_v)_\sigma$ relative to
$P_\sigma$ are $M_\sigma$ and the stopped exponential martingale
for $v$, respectively. Under $\mu$ the process
$B_t^\mu=B_t-\int_0^t U_s\dd s$ is Brownian by Girsanov's theorem.
The log density ratio at $\sigma$ is
\[
  \int_0^\sigma(U_t-v_t)\cdot\dd B_t^\mu
               +\tfrac12\int_0^\sigma|U_t-v_t|^2\dd t .
\]
The first term has mean zero, since its quadratic variation is
bounded by one. The last integral equals $\min(1,\|U-v\|^2)$.
Consequently
\[
 H^2(\mu_\sigma,(Q_v)_\sigma)
 \le D_{\rm KL}(\mu_\sigma\,\|\,(Q_v)_\sigma)
 =\tfrac12\E_\mu\int_0^\sigma |U_t-v_t|^2\dd t\le C_re .
\]
We have $\mu(\sigma<1)\le C_re$, so the stopped distance bound
gives the same estimate under $Q_v$. On $\{\sigma=1\}$ the stopped
densities are the full densities. On the complement use the sum of
the two probabilities. This gives $H^2(\mu,Q_v)\le C_re$.
Projection to the endpoint gives the desired translate with
$b=\int_0^1v_t\dd t$. Truncation, addition of a positive constant,
Ornstein--Uhlenbeck smoothing and renormalization approximate any
density in $L^1$. The power map into $L^{1/\alpha}$ is continuous,
so the deficit converges by hypercontractivity. The distance to
the family of translates converges by the triangle inequality
for $H$ and $H^2(A\dd\gamma_n,A'\dd\gamma_n)\le\|A-A'\|_1$.

For the converse set $F_b(x)=A(x+b)e^{-b\cdot x-|b|^2/2}$.
The Gaussian change of variables gives $\int F_b\dd\gamma_n=1$
and leaves $Z$ unchanged because $\alpha(1+r)=1$.
Apply positivity of $T_r$ as a quadratic form first to
$\min(F_b^\alpha,M)$ and then let $M$ increase to infinity.
Monotone convergence gives
$Z\ge(\int F_b^\alpha\dd\gamma_n)^2$. The scalar bound
$\alpha x+\beta-x^\alpha\le C_r(\sqrt x-1)^2$ now yields
$1-Z\le 2C_r H^2(A\dd\gamma_n,N(b,I))$. Take the infimum.
\end{proof}

\subsection{Finding a direction at the scale of the threshold}
Write $h(x)=\varphi(x)/\tail(x)$, $h=h(d)$, and
$z=\int x f(x)\dd\gamma_n(x)/a$. Rearrangement in the direction of
$z$ gives $|z|\le h$. We first show that
\begin{equation}\label{eq:centroidcoarse}
            \Delta_r(f)\to0\quad\Longrightarrow\quad |z|/h\to1
\end{equation}
along any sequence of masses and dimensions.

Fix a small $\lambda>0$, put $t=\lambda/h^2$,
$r_t=(r-t)/(1-t)$ and $B=T_{\sqrt t}f/a$. Write the two inputs as
$\sqrt t\,W$ plus residual Gaussian vectors of variance $1-t$ and
correlation $r_t$, independent of the common standard Gaussian $W$.
Conditioning on $W$ and using Borell gives
\[
             \E fT_rf\le\E J_{r_t}(a B(W)),
\]
with equality for a half-space. We may assume $r_t\in[r/2,r]$.
The Hermite expansion gives
\[
 B=1+\sqrt t\,z\cdot W+E,\qquad \|E\|_4\le C\lambda,\quad
 \|B-1\|_4\le C\sqrt\lambda .
\]
Indeed take $t_0=c/h^2\le1/2$ with $c$ a small absolute constant.
Then $\|T_{\sqrt{t_0}}f/a\|_2^2\le a^{-2t_0/(1+t_0)}=O(1)$ by
hypercontractivity and Mills' bounds. On degrees at least two the
additional smoothing to parameter $\sqrt{3t}$ costs at most $3t/t_0$
in norm when $3t\le t_0$. Apply $T_{1/\sqrt3}:L^2\to L^4$.

For $F(s)=J_{r_t}(as)/J_r(a)$ we have
\[
 F''(1)\ge c_r,\qquad
 \sup_{1/2\le s\le3/2}\sum_{j=0}^4|F^{(j)}(s)|\le C_r,\qquad
 F(s)\le C_r(1+s^2)\quad(0\le s\le1/a).
\]
To check uniformity, for $\rho\in[r/2,r]$ and $w=\tail^{-1}(b)$
differentiate the bivariate tail to get
\[
 J_\rho'(b)=2\tail\left(\sqrt{\frac{1-\rho}{1+\rho}}w\right),\qquad
 J_\rho''(b)=2\sqrt{\frac{1-\rho}{1+\rho}}e^{\rho w^2/(1+\rho)} .
\]
For small $a$, $J_\rho(a)\asymp_r a^2 e^{\rho d^2/(1+\rho)}$
uniformly for $\rho\in[r/2,r]$, by the substitution in
Lemma~\ref{lem:scale}. Since $|r_t-r|d^2=O_r(\lambda)$ and
$\tail^{-1}(as)=d+O(1/d)$ on the stated compact interval, the ratio
$a^2 J_{r_t}''(as)/J_r(a)$ is bounded above and below by positive
constants there. The same tail estimate bounds $F$ and, by
convexity, $F'$ on the interval, using also $s$ up to $7/4$.
The two further derivatives follow from
$b\partial_b=-h(w)^{-1}\partial_w$, $h(w)\sim w$ and
$h'(w)=h(w)(h(w)-w)=O(1)$ there. For masses away from zero use
compactness. Finally $J_{r_t}\le J_r$ and for $s\ge1$,
$J_r(as)\le s^2 J_r(a)$ by applying fractional Borell to a half-space
indicator of mass $as$ divided by $s$.

The cubic Taylor polynomial at one thus has remainder at most
$C_r|s-1|^4$ on the whole domain, using the growth bound outside
$[1/2,3/2]$. The second central moment of $B$ is $t|z|^2+O(\lambda^2)$
by orthogonality and its third is $O(\lambda^2)$ by the fourth moment
bounds and the vanishing Gaussian third moment. Hence
$\E F(B)=F(1)+F''(1)t|z|^2/2+O_r(\lambda^2)$.
For a half-space the left side equals one and $|z|=h$.
Subtracting yields
$\Delta_r(f)\ge c_r\lambda(1-|z|^2/h^2)-C_r\lambda^2$.
Let the deficit tend to zero, then let $\lambda\downarrow0$.

\subsection{Resolving the boundary layer}
We claim that $\Delta_r(f)\to0$ implies $D(f)\to0$. Choose
$e=z/|z|$, well defined eventually by \eqref{eq:centroidcoarse}.
If $a$ stays bounded below, the identity
\[
 \int|e\cdot x-d|\,|H_e-f|\dd\gamma_n=a(h-|z|)
\]
proves the claim by discarding a narrow band about $d$.
Suppose now $a\to0$. Use coordinates $(x,v)$ with first axis $e$.
Under the probability density $f/a$ the mean of $(d-x)_+$ is at
most $h-|z|=o(d)$, since the mean of $(x-d)_+$ is at most $h-d$.
Choose $\eta\downarrow0$ slowly enough that
$F=f\ind_{\{x\ge(1-\eta)d\}}$ loses $o(a)$ mass. Its normalized
energy still tends to one by the triangle inequality for
$\|T_{\sqrt r}\cdot\|_2$ and convexity of $J_r$.

In the coordinate $u=\tail(x)/a$ the original measure on the first
axis becomes $a\dd u$, and $H_e$ is the interval $0<u\le1$.
Extend $F$ by zero outside the range of this coordinate
and put
\[
 A(v)=\int_0^\infty F(u,v)\dd u,\qquad
 B(v)=\int_0^\infty\alpha u^{-\beta} F(u,v)\dd u .
\]
Then $\int A\dd\gamma_{n-1}\to1$ and $B\le A^\alpha$ by rearrangement.
As in \eqref{eq:copula}, the joint density of the two tail coordinates
relative to $du\,du'$, divided by $J_r(a)$, is
\[
 (1+o(1))\alpha^2(uu')^{-\beta}
 \left(\frac{h(d)^2}{h(x)h(x')}\right)^\beta
 e^{-r(x-x')^2/(2(1-r^2))}.
\]
The error is from the normalization alone. This matters because
the retained range of $u$ can grow with $d$. Throughout this range
$h(x)\ge(1-o(1))h(d)$, so dropping the exponential gives a uniform
upper bound by $(1+o(1))\alpha^2(uu')^{-\beta}$. Integrating against
the two sections and applying hypercontractivity gives, for
transverse Gaussians $V,V'$ of correlation $r$,
\[
 1-o(1)\le\E B(V)B(V')
    \le\left(\int B^{1/\alpha}\dd\gamma_{n-1}\right)^{2\alpha}\le1,
 \qquad \E A(V)^\alpha A(V')^\alpha\to1 .
\]
Applying Lemma~\ref{lem:tiltstability} to $A/\int A$ and using
Cauchy--Schwarz gives $\|A-e^{b\cdot v-|b|^2/2}\|_1=o(1)$ for
some $b$, taken zero in dimension zero.

To recover the sections let $s=A^{-1}\int_A^\infty F\dd u$, taking
$s=0$ if $A=0$. The missing mass below $A$ equals the excess above.
Moving both as close to $A$ as possible shows
\[
 B\le A^\alpha((1-s)^\alpha+(1+s)^\alpha-1)
                \le A^\alpha(1-c_rs^2).
\]
Indeed the maximizing section with this constraint fills
$(0,A(1-s))$ and $(A,A(1+s))$. The second inequality follows
from strict concavity and Taylor expansion at $s=0$.
Since $\int B^{1/\alpha}\to1$
and $\int A\to1$, the bound implies $\int As^2=o(1)$ and then
$\int As=o(1)$. Thus the distance of $F$ from the indicator with
sections $0<u<A(v)$ is $2a\int As=o(a)$ in original mass.
The truncation gives $A\le\tail((1-\eta)d)/a=\exp(o(d^2))$.
Hence $|b|=o(d)$, since otherwise the log density under $N(b,I)$,
of mean $|b|^2/2$ and variance $|b|^2$, would exceed a fixed positive
multiple of $d^2$ with probability tending to one along a subsequence,
contradicting the $L^1$ approximation.

Take $e'=(\sqrt{1-|b|^2/d^2},b/d)$. Conditional on $H_{e'}=1$,
the transverse coordinate has law
\[
 (b/d)S+(I-bb^\top/d^2)^{1/2}G,\qquad
 S\sim N(0,1)\mid S\ge d,
\]
with $G$ independent standard Gaussian. This law is $o(1)$ in
total variation from $N(b,I)$. Only the direction of $b$ changes,
the variance tends to one and the mean translation error is at most
$(|b|/d)(h-d)=o(1)$. As the first component of $e'$ is positive,
the sections of this half-space are initial intervals in $u$ and
their lengths are precisely the density of this conditional transverse
law relative to $\gamma_{n-1}$. The integrated difference of the
lengths is $o(1)$. This proves the claim.

\subsection{A quadratic estimate uniform in the mass}
The preceding argument puts us close to some half-space whenever
the relative deficit is small. To obtain a quadratic bound we
must remove the first transverse Hermite modes, which correspond
to infinitesimal rotations. A bounded test near the boundary
selects the direction without giving distant points large weight.

Choose $0<\xi<1/8$ and a smooth nondecreasing test $\Psi$ with
$\Psi(0)=0$, $0\le\Psi'\le1$, $\Psi'=1$ on $[-\xi,\xi]$ and
$\Psi'=0$ outside $[-2\xi,2\xi]$. Maximize
$\int f(X)\Psi(h(e\cdot X-d))\dd\gamma_n(X)$ over the unit sphere.
Use the maximizing direction as first axis and write $s=h(x-d)$,
$H=H_e$. Since $\int H\Psi$ is independent of the direction and
$(H-f)\Psi=|H-f||\Psi|$, comparison with a closest half-space gives
\[
 m_1=a^{-1}\int_{|s|>\xi}|f-H|\dd\gamma_n\le2D(f),\qquad
                 \int v(f-H)\Psi'(s)\dd\gamma_n=0 .
\]
For the first estimate use $|\Psi|\le2\xi$ everywhere and
$|\Psi|\ge\xi$ outside the band. The second identity follows by
tangent differentiation and is empty in dimension one.
Write $g_0=(f-H)\ind_{\{|s|\le\xi\}}$,
$g_1=f-H-g_0$, and let $B_\pm(v)$ be the integrals of $(g_0)_\pm$
against $d\gamma_1(x)/a$. Put $B=B_+-B_-$ and
$M=\int(B_+^2+B_-^2)\dd\gamma_{n-1}$. Then
\[
             \left|\int B\right|\le m_1,\qquad
             \left|\int vB\right|\le C m_1^{3/4}.
\]
Indeed the tangent identity leaves only the annulus
$\xi<|s|<2\xi$. Its normalized section masses are bounded by $C\xi$
since the density in $s$ is $\varphi(d+s/h)/\varphi(d)=1+O(\xi)$
uniformly in $d\ge0$. The error there has integral at most $m_1$.
Apply H\"older with fourth moments to each unit projection of $v$.

Let $\varphi_r$ denote the bivariate density and set
\[
 K(x,y)=\frac{a^2\varphi_r(x,y)}{J_r(a)\varphi(x)\varphi(y)},\quad
 k=K(d,d),\quad P(s)=\frac a{J_r(a)}T_rH(d+s/h).
\]
Then $k\asymp_r1$, and on $|s|,|s'|\le\xi$,
\[
 K(d+s/h,d+s'/h)=k(1+O_r(\xi)),\qquad
 P'(s)=r K(d+s/h,d)=rk(1+O_r(\xi)).
\]
These follow from the density formula, $d/h\le1$,
$h\ge\sqrt{2/\pi}$ and $\partial_x T_rH(x)=r\varphi_r(x,d)/\varphi(x)$.
Write $Q(g)=\E g T_rg/J_r(a)$ and $B_{\rm lin}=2\E(H-f)T_rH/J_r(a)$.
Subtracting $P(0)$ by balance gives
\[
 B_{\rm lin}=\frac2a\int |H-f|\,|P(s)-P(0)|\dd\gamma_n.
\]
On each side of the threshold the least first moment of mass
$B_\pm$ with density
at most $1+C\xi$ is $B_\pm^2/(2(1+C\xi))$. Outside the band use
monotonicity. This gives
\[
 B_{\rm lin}\ge rk(1-C_r\xi)(M+2\xi m_1).
\]
For the quadratic term replace $K$ by $k$ inside the band.
Integrating both first coordinates gives the transverse quadratic
form of $B$. The error is bounded by $C_r k\xi$ times the same
form applied to $B_++B_-$. The constant and linear Hermite modes
of $B$ are controlled by the preceding moment estimates. On higher
degrees the eigenvalues are at most $r^2$, so
\begin{align*}
 Q(g_0)&\le k\int BT_r B\dd\gamma_{n-1}
                    +C_r k\xi\int(B_++B_-)^2\dd\gamma_{n-1}\\
 &\le k(r^2+C_r\xi)M+C_rk(m_1^2+m_1^{3/2}).
\end{align*}
Here $B^2\le B_+^2+B_-^2$. For $m_1\le1$ apply \eqref{eq:borell}
to $|g_1|$ and use the matching lower bound for $J_r(a)$ from
\eqref{eq:normal} and compactness to get
$Q(g_1)\le J_r(am_1)/J_r(a)\le C_r m_1^{2\alpha}$.

Take $\theta>0$ with $(1+\theta)r^2<r$ and then fix $\xi$ small.
Use $Q(g_0+g_1)\le(1+\theta)Q(g_0)+(1+1/\theta)Q(g_1)$.
Since $2\alpha>1$, for sufficiently small $D(f)$ we obtain
$\Delta_r(f)=B_{\rm lin}-Q(g_0+g_1)\ge c_r(M+m_1)$.
Now $D(f)\le\sqrt{2M}+m_1$. The qualitative implication proved above
bounds the deficit uniformly away from zero outside this neighborhood,
which proves the global lower bound since $D(f)\le2$.
For the upper bound take a closest half-space $H$. If $D(f)\le1$
the triangle inequality and the same power estimate give
\[
 \Delta_r(f)\le \frac{2\|T_{\sqrt r}(H-f)\|_2}{\sqrt{J_r(a)}}
 \le 2\sqrt{\frac{J_r(aD(f))}{J_r(a)}}\le C_rD(f)^\alpha .
\]
For $D(f)>1$ the conclusion is immediate.

For sharpness, fix the mass in dimension one and exchange two adjacent
strips of equal small measure across the threshold. The distance has first
order in their width, whereas $B_{\rm lin}$ has second order and
$Q\ge0$. Thus the lower exponent is sharp. For the upper exponent
let $0<t<1/4$ and take
$f=\ind_{\{t\le\tail(x)/a\le1+t\}}$ in dimension one. For small
$a$ this interval lies in the positive half-line and $D(f)=2t$.
At fixed $t$ the copula limit \eqref{eq:copula} gives
\[
   \lim_{a\downarrow0}\Delta_r(f)
       =1-\big((1+t)^\alpha-t^\alpha\big)^2
       \sim 2t^\alpha\qquad(t\downarrow0).
\]
This proves the other sharpness assertion and completes the proof
of Theorem~\ref{thm:smallrigidity}.\qed

\section{One direction for all levels of a score}\label{sec:directions}

The deficit formula has given us equality in the single-cell tail
estimate, on average over the cells. To see what this says about a
particular cell, look at a high level set of its smoothed indicator.
The indicator of that level set and the cell function, after
smoothing and normalizing, must have inner product close to one.
In particular the level set nearly attains Borell's bound. We will
use this argument twice, at a reference level to choose a direction,
then at every other fixed level to recover the same direction.

Normalize the score of each label by the square root of its energy.
With the marks of \eqref{eq:adjust}, write
\begin{equation}\label{eq:exactmarks}
 J=J_r(\eps),\qquad u_i=\frac{\E f_iT_rf_i}{J},\qquad
 a_i=\sqrt{u_i},\qquad Z_i=\frac{\eps T_rf_i(X)}{\alpha a_iJ}.
\end{equation}
Thus $0<u_i\le1$ and
\begin{equation}\label{eq:exactadjust}
   2\alpha^2g_i(X)=2\alpha a_iZ_i,\qquad
   Y_i=2\alpha a_iZ_i-\delta u_i.
\end{equation}

\subsection{A common direction for small half-spaces}
For a unit vector $e$ and mass $p$ let
$H(e,p)=\{x:e\cdot x\ge\tail^{-1}(p)\}$.

\begin{lemma}\label{lem:directionres}
Suppose $p_j\sim c_j\eps$, $c_j>0$, for $j=1,2$. The vectors
$T_{\sqrt r}\ind_{H(e_j,p_j)}/\sqrt{J_r(p_j)}$ are at distance
$o(1)$ in $L^2$ if and only if
\begin{equation}\label{eq:directionres}
                       D^2(1-e_1\cdot e_2)\to0 .
\end{equation}
For $p_1=p_2$ this is also equivalent to the half-spaces differing
on a set of measure $o(\eps)$.
\end{lemma}

\begin{proof}
The vectors have norm one. Their inner product is a bivariate
upper tail of correlation $r(e_1\cdot e_2)$, divided by
$\sqrt{J_r(p_1)J_r(p_2)}$. At correlation $\rho=r-r\zeta/D^2$ for
fixed $\zeta\ge0$, this ratio tends to $\exp(-r\zeta/(1+r)^2)$.
Indeed the thresholds are $d-(\log c_j+o(1))/d$. In coordinates
$d+x/d,d+y/d$ the density is proportional to
\[
 e^{-d^2/(1+\rho)} e^{-(x+y)/(1+\rho)}
        \exp\left(-\frac{x^2+y^2-2\rho xy}{2d^2(1-\rho^2)}\right).
\]
After the first factor is removed the integral tends by domination
to $(1+r)^2(c_1c_2)^\alpha$, which cancels with the corresponding
factor in the denominator. The density prefactors have ratio tending
to one, and $d^2((1+\rho)^{-1}-(1+r)^{-1})\to r\zeta/(1+r)^2$.
If \eqref{eq:directionres} fails, a subsequence has
$D^2(1-e_1\cdot e_2)\ge\zeta$ for some $\zeta>0$. Monotonicity
in the correlation bounds the upper limit of the inner product
by $\exp(-r\zeta/(1+r)^2)<1$. Conversely,
under \eqref{eq:directionres} the same comparison gives a lower
bound for every $\zeta>0$, which we let decrease to zero.

At a common threshold, condition on an exceedance by $e_1\cdot X$.
The excess times $d$ converges to a unit exponential. Given
$e_1\cdot X=x$, the variable $d(e_1-e_2)\cdot X$ has mean
$d(1-e_1\cdot e_2)x$ and variance $d^2(1-(e_1\cdot e_2)^2)$.
Since $x/d\to1$ in probability on the exceedance, both tend to
zero under \eqref{eq:directionres}. Thus
the probability of disagreement is $o(\eps)$. Conversely, smoothing
a difference supported on a set of that measure costs at most
$\sqrt{J_r(o(\eps))}=o(\sqrt J)$ in $L^2$ by \eqref{eq:borell}.
\end{proof}

\subsection{Equality in the tail estimate}
We isolate the step that recovers the directions, since it only
uses individual functions and their level sets. For any family
$0\le f_i\le1$ of means $\eps$, the normalization \eqref{eq:exactmarks}
gives the uniform bound
\begin{equation}\label{eq:scalarweak}
             \PP(Z_i\ge v)\le C_r\eps(v^{-q}+v^{-2q})
                       \qquad(v>0).
\end{equation}
Indeed for $p=\PP(Z_i\ge v)>0$ and $w=p/\eps$, Cauchy--Schwarz
and \eqref{eq:borell} give
\[
 \alpha vw\le\sqrt{J_r(p)/J}
 \le C_r w^\alpha
       \left(\frac{1+\log(1/\eps)}{1+\log(1/p)}\right)^{\beta/2}
 \le C_r w^\alpha\max(1,w^{\beta/2}).
\]
For $w\ge1$ the logarithmic ratio is at most $1+\log w\le w$.
In particular the bound holds even for arbitrarily small $a_i$.

\begin{lemma}\label{lem:projectionfit}
For $m$ functions as above suppose that for every $0<b<B<\infty$,
\begin{equation}\label{eq:scalartail}
 \frac1m\sum_i\sup_{b\le v\le B}
          \left|\eps^{-1}\PP(Z_i>v)-v^{-q}\right|\longrightarrow0 .
\end{equation}
For each $i$ choose any unit vector $e_i$ minimizing the measure of
$\{Z_i>1\}\triangle H(e_i,\eps)$, and put $U_i=m\tail(e_i\cdot X)$.
Then for each $v>0$,
\begin{equation}\label{eq:directionevents}
   \sum_i\PP\big(\{Z_i>v\}\triangle\{U_i^{-\beta}>v\}\big)\to0 .
\end{equation}
\end{lemma}

\begin{proof}
A minimizer exists by continuity on the sphere. First take a
sequence of labels for which the normalized tails converge locally
uniformly to $v^{-q}$. Write $E_v=\{Z_i>v\}$ and
$p_v=\gm(E_v)\sim\eps v^{-q}$. Layer integration using
\eqref{eq:scalarweak}, and the half-space asymptotic \eqref{eq:normal},
give
\[
 \frac{\E\ind_{E_v}T_rf_i}{Ja_i}
    =\alpha\eps^{-1}\E[\ind_{E_v}Z_i]\to v^{1-q},
            \qquad \sqrt{J_r(p_v)/J}\to v^{1-q}.
\]
Indeed the first limit is
$\alpha(v^{1-q}+\int_v^\infty t^{-q}\dd t)=v^{1-q}$,
and the second is $(v^{-q})^\alpha$ since the logarithmic factors
cancel. Dividing the first expression by the second shows that the
inner product of the two vectors below tends to one. Their norms
are at most one by
\eqref{eq:borell} and \eqref{eq:exactmarks}, so
\begin{equation}\label{eq:normalscore}
 \frac{\E\ind_{E_v}T_r\ind_{E_v}}{J_r(p_v)}\to1,\qquad
 \left\|\frac{T_{\sqrt r}\ind_{E_v}}{\sqrt{J_r(p_v)}}-
                 \frac{T_{\sqrt r}f_i}{a_i\sqrt J}\right\|_2\to0 .
\end{equation}
Theorem~\ref{thm:smallrigidity} gives a half-space of mass $p_v$
differing from $E_v$ by $o(\eps)$ in measure. Adjusting the mass
to $\eps v^{-q}$ costs another $o(\eps)$. At level one we may
therefore take any minimizing direction $e_i$. Each replacement
changes the normalized vector by $o(1)$, by \eqref{eq:borell} and
$J_r(\eps v^{-q})\sim J_r(p_v)$. Both vectors at heights one and
$v$ approach the same normalized smoothing of $f_i$. By
Lemma~\ref{lem:directionres}, at mass $\eps v^{-q}$ we may use
$e_i$ with error $o(\eps)$ in measure. This gives the desired
approximation since $H(e_i,\eps v^{-q})$ agrees almost surely with
$\{U_i^{-\beta}>v\}$.

For a uniformly chosen label, every subsequence admits a further
subsequence with the assumed local uniform convergence almost surely,
by \eqref{eq:scalartail} on $[1/j,j]$, $j\ge2$. The disagreement
probability divided by $\eps$ therefore tends to zero in probability
over the label. It is bounded by \eqref{eq:scalarweak} and the
uniform marginal of $U_i$. Taking the average proves
\eqref{eq:directionevents}.
\end{proof}

\subsection{Simultaneous approximation of the scores}
For a sequence satisfying \eqref{eq:optimal}, choose the directions
of Lemma~\ref{lem:projectionfit}. We write
\begin{equation}\label{eq:projectscore}
 b(v,w)=2\alpha\sqrt w\,v^{-\beta}-\delta w,\qquad
                   \widehat Y_i=b(U_i,u_i).
\end{equation}
The variables $U_i$ are uniform on $(0,m)$ individually. Their
dependence will be the subject of the next section.

\begin{proposition}\label{prop:fit}
Under \eqref{eq:optimal}, \eqref{eq:scalartail} holds and
\begin{equation}\label{eq:sameheights}
       \max_i|Z_i-U_i^{-\beta}|\longrightarrow0
                          \qquad\text{in probability}.
\end{equation}
Consequently $\max_i|Y_i-\widehat Y_i|\to0$ in probability and
\begin{equation}\label{eq:fitvoid}
           \PP\{\max_i\widehat Y_i\le z\}\to e^{-G(z)}
                                              \qquad(z>0).
\end{equation}
\end{proposition}

\begin{proof}
To check
\eqref{eq:scalartail} it suffices first to keep $u_i\ge\eta>0$.
Take any sequence of such labels with $u_i\to u$ and
$m\PP(Y_i>1)-K_{u_i}(1)\to0$. By Theorem~\ref{thm:tail} and
\eqref{eq:exactadjust}, every subsequence admits a further one on
which $m\PP(Z_i>v)\to k v^{-q}$ locally uniformly for $v>0$.
Indeed $Z_i=\alpha g_i/a_i$, the multiplier has a finite positive
limit, and the normalized tails are monotone in $v$. At
$v_i=(1+\delta u_i)/(2\alpha a_i)$ the event is exactly
$\{Y_i>1\}$, and $K_{u_i}(1)=v_i^{-q}$ has a positive limit.
Hence $k=1$. If a positive proportion of the retained labels had
supremum error in \eqref{eq:scalartail} bounded away from zero,
\eqref{eq:celltails} at level one would allow us to select such a
sequence among those labels, a contradiction. The error is uniformly
bounded by \eqref{eq:scalarweak}. The omitted proportion has upper
limit at most $\pi([0,\eta])$, tending to zero as $\eta\downarrow0$.
This proves \eqref{eq:scalartail}.

By \eqref{eq:directionevents}, for any fixed finite grid of positive
levels, with probability tending to one the exceedance indicators
agree at every level for all labels simultaneously. Both maxima
are tight by \eqref{eq:scalarweak} and the uniform marginals.
Use a grid of mesh $\xi$ from $\xi$ to a large cutoff. On the
event of agreement below that cutoff, provided neither maximum
exceeds it, all paired values differ by at most $\xi$. Let the
cutoff increase and $\xi$ decrease to obtain \eqref{eq:sameheights}.
Now use \eqref{eq:exactadjust}, $a_i\le1$ and the continuous limit
in \eqref{eq:void}.
\end{proof}

The maximum comparison \eqref{eq:fitvoid} retains no information
about which label won. To identify the label we need to show that
the gap between the two highest scores is unlikely to be small.

\section{What the largest projection determines}\label{sec:marking}

For a near optimizer we know the limiting distribution of the largest adjusted score by
\eqref{eq:fitvoid}. For a construction it is often much easier to
check the largest projection before assigning any weights. Either
test suffices to recover the whole point process, even if each
label carries additional information.

\begin{theorem}[From a maximum to marked extremes]\label{thm:marking}
Let $e_1,\ldots,e_m$ be deterministic unit vectors in any dimension,
$X$ a standard Gaussian vector and $U_i=m\tail(e_i\cdot X)$. Assume
either
\begin{equation}\label{eq:unmarked}
                    \min_i U_i\Longrightarrow\Exp(1)
\end{equation}
or, for some deterministic $w_i\in[0,1]$ with empirical law tending
to $\pi$,
\begin{equation}\label{eq:weightedmax}
         \PP\{\max_i b(U_i,w_i)\le z\}\to e^{-G(z)}
                                             \qquad(z>0).
\end{equation}
For any deterministic marks $z_i$ in a compact metric space with
$m^{-1}\sum_i\delta_{z_i}\Rightarrow\nu$,
\begin{equation}\label{eq:markedprojections}
 \sum_i\delta_{(U_i,z_i)}
       \Longrightarrow\operatorname{PPP}(\dd v\,\nu(\dd z))
\end{equation}
as finite point measures on each window $0<v\le B<\infty$.
Moreover, for independent uniform indices $I,J$ and each fixed $B$,
\begin{equation}\label{eq:typical_overlap}
 d^2|e_I\cdot e_J|\to0,\qquad
 \max_{\substack{i\ne j\\ U_i,U_j\le B}} d^2|e_i\cdot e_j|\to0
                                \quad\text{in probability},
\end{equation}
where an empty maximum is zero.
\end{theorem}

A typical pair of labels and a pair seen together at an extreme
input can have quite different laws. For instance, replacing
$\lfloor m^{3/4}\rfloor$ members of an orthonormal family by copies
of one direction preserves \eqref{eq:unmarked} by the union bound.
Yet the second moment of the count on $(0,1]$ then diverges.
To control the number of hits we will use its first moment and
the probability that it is positive.

We prove both cases together. For $z>0$ define the cutoffs $t_i(z)$ and their limiting mean
$\Lambda(z)$ by
\[
 (t_i(z),\Lambda(z))=
 \begin{cases}
 (1/z,1/z)&\text{under \eqref{eq:unmarked}},\\
 (K_{w_i}(z),G(z))&\text{under \eqref{eq:weightedmax}}.
 \end{cases}
\]
Indeed $b(v,w)>z$ exactly when $v<K_w(z)$. In either case, for
$N_z=\#\{i:U_i<t_i(z)\}$,
\begin{equation}\label{eq:assumevoid}
       \E N_z\to\Lambda(z),\qquad \PP(N_z=0)\to e^{-\Lambda(z)} .
\end{equation}

\subsection{Resampling the high projections}\label{sec:resampling}
We first prove the second assertion of \eqref{eq:typical_overlap}
without the factor $d^2$. This will allow us to resample the
extreme projections independently. We use heights
$l_i(X)=d(e_i\cdot X-d)$, so $l_i+\log U_i=o(1)$ uniformly when
either $l_i$ or $\log U_i$ stays bounded, by Mills' formula.

\begin{lemma}\label{lem:visible}
Under either hypothesis of Theorem~\ref{thm:marking}, for fixed $h$,
\[
 \max_{\substack{i\ne j\\ l_i(X),l_j(X)\ge h}} |e_i\cdot e_j|
                      \longrightarrow0\qquad\text{in probability}.
\]
\end{lemma}

\begin{proof}
In the weighted case first retain only $w_i\ge\eta>0$.
The probability of discarding a label above $h$ has upper limit
at most $e^{-h}\pi([0,\eta])$, tending to zero as $\eta\downarrow0$.
In the unweighted case retain all labels. We claim that for large
fixed $T$,
\begin{equation}\label{eq:twohigh}
 \limsup_m\PP\{\text{at least two retained heights exceed }T\}
                                      \le C_\eta e^{-2T}.
\end{equation}
In fact $m\tail(d+T/d)\to e^{-T}$. Take $z=e^T/2$ in the
unweighted case and $z=\alpha\sqrt\eta\,e^{\beta T}$ in the
weighted case. For large $T$ the retained cutoffs exceed
$e^{-T}$, since $K_\eta(z)\sim2^q e^{-T}$ and the same lower
bound up to $1+o(1)$ holds uniformly for $w\ge\eta$ by
\eqref{eq:K}. Also $\Lambda(z)=O_\eta(e^{-T})$. Now use
$\PP(N_z\ge2)\le\E N_z-\PP(N_z\ge1)$ and \eqref{eq:assumevoid}, since
$\Lambda-1+e^{-\Lambda}\le\Lambda^2/2$.

Fix $0<\xi<1$. A pair with inner product at most $-\xi$ has
sum of projections of variance at most $2(1-\xi)$. Thus the
chance of seeing such a pair above $h$ is at most
$m^2\exp(-(d+h/d)^2/(1-\xi))=o(1)$.
Suppose instead that with probability at least $c>0$ along a
subsequence we see a retained pair above $h$ with inner product
at least $\xi$. Choose one such pair measurably. Put
\[
   X_T=aX+\sqrt{1-a^2}\,Z,\qquad a=e^{-T/D^2},
\]
with an independent standard Gaussian $Z$. This is one step of
\eqref{eq:ou} starting from $X$. Given $X$, their new heights have means at least $ah-d^2(1-a)\to h-T$ and variances
$d^2(1-a^2)\to2T$ since $d\sim D$. Their correlation is at least $\xi$. By
\eqref{eq:plackett} and \eqref{eq:twohigh}, since $X_T$ is standard,
\[
 c\,\PP\left\{\min(N_1,N_2)>\frac{2T-h}{\sqrt{2T}}\right\}
                                        \le C_\eta e^{-2T}
\]
for standard normals of correlation $\xi$. Integration over a
square of side $1/\sqrt T$ just above the threshold bounds the
left side below by $c\,c_{h,\xi} T^{-1}e^{-2T/(1+\xi)}$ for large
$T$, a contradiction.
\end{proof}

Fix $s>0$ and $\rho=e^{-s/D^2}$. Compare the projections at
$X_s=\rho X+\sqrt{1-\rho^2}\,Z$ with
\[
  Y_i^*=\rho\, e_i\cdot X+\sqrt{1-\rho^2}\,N_i,\qquad
               U_i^*=m\tail(Y_i^*),
\]
where the $N_i$ are independent standard normals independent of $X$.
On any window $(0,B]$ retain the positions \emph{and their label
indices}. Conditional on $X$, let $\mathcal L_B$ and $\mathcal L_B^*$
be the respective laws of these two lists. We claim
\begin{equation}\label{eq:products}
             \E\|\mathcal L_B-\mathcal L_B^*\|_{\rm TV}\to0 .
\end{equation}
First restrict the starting labels to $l_i(X)\ge-M$. Their
expected number tends to $e^M$. For any bounded number of them the
conditional covariance of the standardized noises $e_i\cdot Z$
in the common update is their Gram matrix. This tends to the
identity in probability by
Lemma~\ref{lem:visible}. In fixed dimension the normal densities
then converge in total variation. Truncating the count proves the
claim for this restriction.

For either update the probability of an omitted label ending in
the window is bounded by the expected number of such labels.
By reversibility of each Gaussian pair this equals the expected
number starting in the window and ending below height $-M$.
The starting heights there are at least $-\log B+o(1)$, so the
upper limit of the expectation is at most
\[
                  B\Phi\big((-M+\log B+s)/\sqrt{2s}\big).
\]
Indeed the conditional mean at height $x$ is
$\rho x-d^2(1-\rho)$ and the variance is $d^2(1-\rho^2)$.
Let $M\to\infty$ to obtain \eqref{eq:products}.

\subsection{What the void probability tells us}
For $0<a<1$ and $0<t<m$ write
\[
 b_t=\tail^{-1}(t/m),\qquad
 p_{a,t}(x)=\tail\left(\frac{b_t-ax}{\sqrt{1-a^2}}\right),
                    \qquad p_{a,0}=0 .
\]
Use just one level of \eqref{eq:assumevoid}, setting
$t_i=t_i(1)$ and $\lambda=\Lambda(1)>0$. Given $X$, the events
$U_i^*<t_i$ are independent with probabilities
$P_i=p_{\rho,t_i}(e_i\cdot X)$. For each fixed $s$,
\[
 \E\prod_i(1-P_i)\to e^{-\lambda},\qquad
                       \sum_i\E P_i\to\lambda
\]
by \eqref{eq:products} and stationarity. Moreover, for any fixed
$B>0$,
\begin{equation}\label{eq:Q}
 \limsup_m\sum_i\E p_{\rho,B}(e_i\cdot X)^2\le B e^{-s/2}.
\end{equation}
Two independent updates of one projection given $X$ have unconditional
correlation $\rho^2$. If both exceed $b_B$, their sum exceeds $2b_B$.
The standard normal hazard is at least its argument, giving
\[
 m J_{\rho^2}(B/m)
 \le m\tail\left(b_B\sqrt{2/(1+\rho^2)}\right)
 \le B\exp\left(-\frac{b_B^2}{2}\frac{1-\rho^2}{1+\rho^2}\right)
 \longrightarrow B e^{-s/2}.
\]

Take $s=s_m\to\infty$ sufficiently slowly that $\rho\to1$,
\eqref{eq:products} still holds and the sum in \eqref{eq:Q} tends
to zero for every positive integer $B$. Such a diagonal choice
is possible by taking $s$ through the integers and imposing the
bounds first on finitely many windows. This covers all fixed
windows by restriction. Thus the same void limit holds at $s_m$.
The $t_i$ are uniformly bounded, so
$\sum_i\E P_i^2\to0$. The error in replacing $\prod_i(1-P_i)$ by
$e^{-\sum_i P_i}$ is at most $\tfrac12\sum_i P_i^2$ by telescoping.
Hence
\begin{equation}\label{eq:mark_rate}
                       \sum_i P_i\to\lambda\quad\text{in }L^1 .
\end{equation}
Indeed the expected gap above the tangent to $e^{-x}$ at $\lambda$
tends to zero. Outside any neighborhood of $\lambda$ the gap
bounds a positive multiple of $|x-\lambda|$, by strict convexity
and linear growth at infinity.

\subsection{Changing one coordinate}

The conditional mean count in \eqref{eq:mark_rate} includes all labels.
Why should the count in a specified group concentrate as well?
The difficulty is that excesses in one group might cancel deficits
in another. We first express the conditional probabilities at all
levels in terms of one common level. We will then condition a
single, randomly chosen projection to be high and examine what
this does to the other projections.

Keep the diagonal choice of $\rho$ above. Relative to the
one-dimensional Gaussian law, $m p_{a,t}/t$ is the density of
\begin{equation}\label{eq:onecoordinate}
 W_{a,t}=a(N\mid N>b_t)+\sqrt{1-a^2}\,N',
\end{equation}
where the normals are independent. This follows by conditioning a
standard normal pair of correlation $a$ on the second coordinate
exceeding $b_t$. For $t$ in a compact subinterval of $(0,\infty)$,
Mills' estimates give
\[
 b_t=d+O(1/d),\qquad \E[N-b_t\mid N>b_t]=O(1/d).
\]
At $a=\rho$ the Gaussian summand in \eqref{eq:onecoordinate} has
standard deviation much larger than $1/d$, since
$d^2(1-\rho^2)\sim 2s_m\to\infty$. Translating a normal density
of standard deviation $\sigma$ by $y$ costs at most
$C|y|/\sigma$ in $L^1$ by integration of its derivative. Thus the
law of $W_{\rho,t}$ is within $o(1)$ in total variation of
$N(\rho d,1-\rho^2)$, uniformly on that compact interval. Comparing
with $t=1$ gives, for each fixed $B$,
\begin{equation}\label{eq:Qratio}
 \sup_{0\le t\le B}m\,\E|p_{\rho,t}(N)-t p_{\rho,1}(N)|\to0 .
\end{equation}
At small $t$ use the bound $2t$.

Put $\bar t=m^{-1}\sum_i t_i$, $\omega_i=t_i/\bar t$ and
\[
                  Q_a(x)=\sum_i\omega_i p_{a,1}(e_i\cdot x).
\]
The weights are bounded and average one. In either case
\begin{equation}\label{eq:smallmarkweight}
  \lim_{\eta\downarrow0}\limsup_m
            m^{-1}\#\{i:\omega_i<\eta\}=0 ,
\end{equation}
since $K_w(1)>0$ for $w>0$ and $\pi$ gives no mass to zero.
Equations \eqref{eq:mark_rate} and \eqref{eq:Qratio} give
$\|Q_\rho-1\|_1\to0$. The same holds for $a=1/2$, because
$Q_a=T_{a/\rho}Q_\rho$ for large $m$.

Choose $I$ independently of $X$ with probabilities $\omega_i/m$.
Replace $e_I\cdot X$ by an independent $W_{a,1}$, leaving the
orthogonal complement unchanged, to obtain $X^+$. Use $-W_{a,1}$
for $X^-$. The densities of $X^\pm$ relative to Gaussian measure
are $Q_a(\pm x)$ by \eqref{eq:onecoordinate}. For $a=1/2$ and for $a=\rho$, the new laws therefore approach
Gaussian measure in total variation.

\smallskip\noindent\emph{A typical pair.}
First take $a=1/2$ and abbreviate $p=p_{a,1}$, $Q=Q_a$. We have
$Q(X^\pm)\to1$ in probability. Write $X^\pm=X+h_\pm e_I$.
Since $W_{a,1}/d\to a$ and $(e_I\cdot X)/d\to0$ in probability,
with probability tending to one we have
\[
                 ad/2\le\pm h_\pm\le3ad/2.
\]
Put $x_j=e_j\cdot X$ and $c_j=e_I\cdot e_j$. Retain indices with
$|x_j-ad|\le R$ for fixed $R$. The expected sum of $\omega_jp(x_j)$
over omitted indices is $\PP(|W_{a,1}-ad|>R)$, arbitrarily small
as $R\to\infty$ after $m\to\infty$ by the preceding Mills estimates.

For a retained index, $h\mapsto p(x_j+h c_j)$ is convex on
$[h_-,h_+]$, since $a(x_j+h c_j)<d$ there. Its chord at zero
dominates the average of its values at $\pm ad/2$. This average
is at least $p(x_j)$, and if $d^2|c_j|\ge\xi>0$, it is at least
\[
 \tfrac12\big[p(x_j+a\xi/(2d))+p(x_j-a\xi/(2d))\big]
       =\big(\cosh(a^2\xi/2)+o(1)\big)p(x_j)
\]
by convexity and Mills' formula. Indeed the central argument of
the normal tail is $d\sqrt{1-a^2}+O_R(1)$ and the shifts are
$\mp a^2\xi/(2d\sqrt{1-a^2})$.

The chord weights are the same for every $j$. Summing with weights
$\omega_j$ bounds the resulting sum by $\max(Q(X^+),Q(X^-))$.
Since $Q(X)\to1$, taking $m\to\infty$ and then $R\to\infty$ shows
that $\sum_{d^2|c_j|\ge\xi}\omega_jp(x_j)\to0$ in probability.
Domination by $Q(X)$ gives convergence in $L^1$. The expectation
is precisely the probability of $d^2|e_I\cdot e_J|\ge\xi$ for two
independent indices of law $\omega_i/m$. Restricting both weights
to be at least $\eta$ and using \eqref{eq:smallmarkweight} proves
the first assertion of \eqref{eq:typical_overlap} for uniform indices.

\smallskip\noindent\emph{An arbitrary group of labels.}
Now perform the replacement with $a=\rho$. Write
$q_j(x)=p_{\rho,1}(e_j\cdot x)$, $Q=Q_\rho$. We claim that
\begin{equation}\label{eq:mark_coupling}
           \sum_j\omega_j|q_j(X^+)-q_j(X)|\to0
                            \quad\text{in probability}.
\end{equation}
Both totals tend to one in probability, so it suffices to bound
the sum of the decreases. The indices with $d^2|c_j|>\xi$ cost at
most $\sum_{d^2|c_j|>\xi}\omega_j q_j(X)$, whose expectation tends
to zero by the typical pair estimate. With probability tending to
one $|h_+|\le3d$. For the remaining indices the decrease is at most
$p_{\rho,1}(x_j)-p_{\rho,1}(x_j-3\xi/d)$. The sum of these bounds
with weights $\omega_j$ over \emph{all} indices has mean
\[
         1-m\tail(d+3\rho\xi/d)\longrightarrow1-e^{-3\xi}.
\]
Letting $\xi\downarrow0$ proves \eqref{eq:mark_coupling}.

For any deterministic $0\le a_i'\le1$ write
$Q_* =\sum_i a_i'\omega_i q_i$ and $\theta=m^{-1}\sum_i a_i'\omega_i$.
For bounded Lipschitz $h$ the density formula gives
\[
 \E[Q_*(X)h(Q_*(X))]
  =\E[a_I'h(Q_*(X^+))]
  =\theta\,\E h(Q_*(X))+o(1)
\]
by \eqref{eq:mark_coupling}. Take $h(x)=\min(x,1)$ on $x\ge0$.
Since $\|Q_*-h(Q_*)\|_1\le\E(Q-1)_+\to0$ and $\E Q_*=\theta$,
we have $\E h(Q_*)=\theta+o(1)$ and
$\E[Q_*h(Q_*)]=\E[h(Q_*)^2]+o(1)$. Consequently
$\E[(h(Q_*)-\theta)^2]\to0$, giving $\|Q_*-\theta\|_1\to0$.
For a deterministic subset $A$ use $a_i'=\eta/\omega_i$ on
$A\cap\{\omega_i\ge\eta\}$ and zero elsewhere. Divide by $\eta$,
then remove the cutoff by \eqref{eq:smallmarkweight} and
$\E q_i=1/m$. By \eqref{eq:Qratio} this proves, for every fixed $t>0$,
\begin{equation}\label{eq:markedQ}
 \left\|\sum_{i\in A}p_{\rho,t}(e_i\cdot X)-t\,|A|/m\right\|_1\to0
\end{equation}
even for varying $A$.

\subsection{The conditional point process}
Apply \eqref{eq:markedQ} to the indices with marks in any
$\nu$-continuity set. Taking differences of levels gives the
conditional mean counts of rectangles for the independent updates.
On a bounded window, approximation by these rectangles gives, for
every continuous $\psi\ge0$ on the product of $[0,B]$ and the
mark space, extending it by zero beyond $B$,
\[
 \sum_i \E[(1-e^{-\psi(U_i^*,z_i)})\ind_{\{U_i^*\le B\}}\mid X]
     \longrightarrow \int\!\int_0^B(1-e^{-\psi(v,z)})\dd v\,\nu(\dd z)
                                  \quad\text{in }L^1 .
\]
The approximation error in expectation is bounded by $B$ times
the uniform error. Conditional independence and the sum of squares
bound \eqref{eq:Q} give the limiting conditional Laplace functional
by exponentiating the negative of this integral, with $o(1)$ error
in $L^1$. By \eqref{eq:products} this also holds for the common
input $X_{s_m}$, proving \eqref{eq:markedprojections} by stationarity.
The endpoints have no limiting atoms, and the expected count in
$(0,\eta]$ is $\eta$.

We record two consequences. First, if $|A_m|\le1$ and
\begin{equation}\label{eq:slowobs}
        \E|A_m(X_s)-A_m(X)|\to0\qquad\text{for each fixed }s>0,
\end{equation}
we can slow the diagonal choice so that the same holds at $s_m$.
Thus the Laplace functional multiplied by $A_m(X_{s_m})$ factors
in expectation up to $o(1)$, by replacing this weight by $A_m(X)$.
Second, for the weights of \eqref{eq:weightedmax}, put
$\widehat M(x)=\max_i b(U_i(x),w_i)$. Then
\begin{equation}\label{eq:conditionalvoid}
 \E\sup_{z>0}\left|
    \PP\{\widehat M(X_{s_m})\le z\mid X\}-e^{-G(z)}\right|\to0 .
\end{equation}
For fixed $z>0$ use the same argument for the probability of no
hits in $v<K_w(z)$. This region lies in a bounded window and its
boundary has zero limiting intensity.
Approximation from inside and outside by rectangles is valid since
the expected counts of the rectangles converge. Uniformity follows
by monotonicity on a finite grid in the continuous distribution
function $e^{-G(z)}$, which ranges from zero to one.

\begin{proof}[Completion of the proof of Theorem~\ref{thm:marking}]
It remains to control pairs seen together in the window.
Set $r_i(x)=p_{\rho,B}(e_i\cdot x)$ and
$D_i=\{j\ne i:d^2|e_i\cdot e_j|\ge\xi\}$ for fixed $\xi>0$.
By conditional independence the probability of seeing such a pair
in the independent updates is at most
\[
                 \sum_i\E\left[r_i(X)\min\left(1,
                                      \sum_{j\in D_i}r_j(X)\right)\right].
\]
Choose $I$ uniformly this time and replace $e_I\cdot X$ by
$W_{\rho,B}$. Call the result $X'$. Its density is
$B^{-1}\sum_i r_i$, which tends to one in $L^1$ by
\eqref{eq:markedQ}. Thus the last display equals
\[
                   B\,\E\min\left(1,\sum_{j\in D_I}r_j(X')\right).
\]
As in \eqref{eq:mark_coupling},
$\sum_j|r_j(X')-r_j(X)|\to0$ in probability. Indeed both totals
converge to $B$ in probability. For each $\eta>0$ the decreases over
$d^2|e_I\cdot e_j|>\eta$ have total mean at most
$B\PP(d^2|e_I\cdot e_J|>\eta)=o(1)$. On the
event of a displacement at most $3d$ the remaining decreases are
bounded by a sum of mean
$B-m\tail(b_B+3\rho\eta/d)\to B(1-e^{-3\eta})$.
Let $\eta\downarrow0$. Since
$\E\sum_{j\in D_I}r_j(X)=B\PP(J\in D_I)\to0$, the last display
vanishes. Apply \eqref{eq:products} to transfer this conclusion to
the original input. This proves the second assertion of
\eqref{eq:typical_overlap}.
\end{proof}

\section{The Poisson competition and its winner}\label{sec:poisson}

We return to the original scores in \eqref{eq:adjust}. We can
now identify both the winning label and the geometry of the
competition. The essential point is that the approximation by
projections in Proposition~\ref{prop:fit} pairs scores \emph{with
the same label} on a common input.

\begin{theorem}\label{thm:directions}
Suppose \eqref{eq:optimal} holds. Then $m^{-1}\sum_i\delta_{u_i}$
converges weakly to $\pi$. For the directions of Lemma~\ref{lem:projectionfit},
\begin{equation}\label{eq:projectionprocess}
 \left(\sum_i\delta_{(Z_i^{-q},u_i)},\sum_i\delta_{(U_i,u_i)}\right)
      \ \Longrightarrow\ (\mathcal P,\mathcal P),
 \qquad \mathcal P\sim\operatorname{PPP}(\dd v\,\pi(\dd u)).
\end{equation}
Convergence holds as finite point measures on each window
$0<v\le B<\infty$, $0\le u\le1$. With any measurable tie convention,
\begin{equation}\label{eq:projectionwinner}
 \PP\left(I=\argmax_i\{2\alpha\sqrt{u_i}\,U_i^{-\beta}
                             -\delta u_i\}\right)\longrightarrow1 .
\end{equation}
The winning projection and its mark satisfy
\begin{equation}\label{eq:projectionmark}
 (U_I,u_I)\ \Longrightarrow\ (x_u(t),u),\qquad
                 (t,u)\sim e^{-t}x_u'(t)\dd t\,\pi(\dd u).
\end{equation}
\end{theorem}

For the original scores we also obtain asymptotic independence
from bounded observables that change little under the resampling
of Section~\ref{sec:resampling}. We express this independence
through the Laplace functional.

\begin{theorem}\label{thm:poisson}
For every sequence satisfying \eqref{eq:optimal}, the point process
\[
                  \NN_m=\sum_{i:Y_i>0}\delta_{(Y_i,u_i)}
\]
converges in distribution on $(0,\infty)\times[0,1]$, with the vague
topology, to a Poisson point process of intensity
\begin{equation}\label{eq:intensity}
 d\mu(z,u)=-\partial_z K_u(z)\dd z\dd\pi(u)
        =\frac{q(2\alpha\sqrt u)^q}{(z+\delta u)^{q+1}}\dd z\dd\pi(u).
\end{equation}
More precisely, for every measurable $|A_m|\le1$ satisfying
\eqref{eq:slowobs} and every nonnegative continuous compactly
supported $\psi$ on $(0,\infty)\times[0,1]$, writing
$\NN_m(\psi)=\sum_{i:Y_i>0}\psi(Y_i,u_i)$, we have
\begin{equation}\label{eq:slowLaplace}
  \E\left[A_m(X)e^{-\NN_m(\psi)}\right]
   -\E[A_m(X)]\exp\left(-\int(1-e^{-\psi})\dd\mu\right)\to0 .
\end{equation}
The same assertions hold for the uncorrected scores, with
\begin{equation}\label{eq:rawintensity}
 \NN_m^0=\sum_i\delta_{(2\alpha^2 g_i(X),u_i)},\qquad
 \dd\mu_0(w,u)=q(2\alpha\sqrt u)^q w^{-q-1}\dd w\dd\pi(u)
\end{equation}
in place of $\NN_m,\mu$.
For the label $I$ drawn conditionally according to $f(X)$,
\begin{equation}\label{eq:winning}
                   \PP(I=\argmax_i Y_i)\to1
\end{equation}
with any measurable tie convention. The limiting joint law of
$(G(Y_I),u_I)$, assigning an arbitrary fixed value to the time when
$Y_I\le0$, is
\begin{equation}\label{eq:winninglaw}
                    e^{-t}x_u'(t)\dd t\dd\pi(u),\qquad t>0 .
\end{equation}
The two marginal laws are unit exponential and $\pi$.
\end{theorem}

\begin{proof}[Proof of Theorems~\ref{thm:directions} and \ref{thm:poisson}]
Proposition~\ref{prop:marks} gives the empirical law of the $u_i$.
Proposition~\ref{prop:fit} gives \eqref{eq:weightedmax} with
$w_i=u_i$. By Theorem~\ref{thm:marking} the second process in
\eqref{eq:projectionprocess} therefore has the asserted limit.
On any window $U_i\le B+1$, the map $y\mapsto y^{-q}$ has bounded
derivative near $y=U_i^{-\beta}$, uniformly in $i$. Thus
\eqref{eq:sameheights} moves these positions by $o_{\PP}(1)$
uniformly. Points with $U_i>B+1$ cannot enter $(0,B]$ with
probability bounded away from zero, by the same estimate. The
counts on the larger window are tight and the limiting process
has no point at $B$ or zero. This proves the joint convergence
in \eqref{eq:projectionprocess}.

For a point $(v,u)$ the corrected and uncorrected scores are
$b(v,u)$ and $2\alpha\sqrt u\,v^{-\beta}$. By
\eqref{eq:exactadjust} these formulas are exact at $v=Z_i^{-q}$.
In the limiting process the intensities of scores above $z>0$
at each mark are respectively
\[
                      K_u(z)\pi(\dd u),\qquad
                      (2\alpha\sqrt u/z)^q\pi(\dd u).
\]
Differentiating these tails gives \eqref{eq:intensity} and
\eqref{eq:rawintensity}. For either score it suffices to consider
$v\le(2\alpha/z)^q$. At the other end use
$\PP(\min_i U_i\le\eta)\le\eta$ and the bound $O_r(\eta)$ for
$\PP(\min_i Z_i^{-q}\le\eta)$ by \eqref{eq:scalarweak}. On the
remaining compact window the maps are continuous. These arguments
also give \eqref{eq:slowLaplace} by the observation following
\eqref{eq:slowobs}, since the two paired Laplace functionals differ
by $o(1)$ in $L^1$.

The limiting number of corrected scores above $z$ is Poisson with
mean $G(z)$. The probability that there are fewer than two is
$(1+G(z))e^{-G(z)}\to0$ as $z\downarrow0$. In the limiting process
there are no ties at positive scores. The same window bounds rule
out escape to infinity. The top two scores and their marks converge
jointly, with a strictly positive limiting gap. Now
$\E(M_+-Y_I)\to0$ by \eqref{eq:void}. On the event of a positive
maximum and gap at least $\xi$, a wrong choice costs at least
$\xi$. Letting $\xi\downarrow0$ proves \eqref{eq:winning}. If
$\max_i|Y_i-\widehat Y_i|<\xi/2$ on this event, both competitions
have the same winner. Proposition~\ref{prop:fit} thus proves
\eqref{eq:projectionwinner}.

Finally change variables from positive score $z$ to time $t=G(z)$.
The largest score becomes the first arrival. The intensity of
arrivals by time $t$ with mark in $\dd u$ is
$K_u(H(t))\pi(\dd u)=x_u(t)\pi(\dd u)$. Differentiation gives
$x_u'(t)\dd t\,\pi(\dd u)$, with time marginal $\dd t$ by
\eqref{eq:bary}. Absence of an earlier point contributes the
factor $e^{-t}$ in \eqref{eq:winninglaw}. At each atom $u$,
integration by parts gives
$\int_0^\infty e^{-t}x_u'(t)\dd t=\av{x_u}=1$, so the winning
mark has law $\pi$. Its position is $v=x_u(t)$, proving
\eqref{eq:projectionmark}.
\end{proof}

This first-arrival calculation applies to any projected competition
with the limit \eqref{eq:markedprojections} and weight law $\pi$.
If the labels carry additional marks $a_i$ and the empirical law
of $(w_i,a_i)$ tends to $\nu$, the limiting law at the first
arrival is
\begin{equation}\label{eq:extraarrival}
             e^{-t}x_w'(t)\dd t\,\nu(\dd w,\dd a).
\end{equation}
In particular the winning pair of marks has law $\nu$.

\section{A converse from one projection per cell}\label{sec:converse}

We now start with arbitrary directions. To turn recovery of the
winner into a lower bound on the stability, compare each cell with
the half-space cut out by its direction. The mixed term in the
squared distance involves only the projection of the winning cell.
Keeping the distance in the formula will also establish uniqueness
of the directions at the scale of the extreme fluctuations.

\begin{lemma}\label{lem:projectionmoment}
For a balanced rule let $I$ have conditional probabilities $f_i(X)$.
For any deterministic unit vectors $e_i$ and numbers $0\le w_i\le1$
put $U_i=m\tail(e_i\cdot X)$ and $H_i=\ind_{\{U_i\le1\}}$.
Uniformly in these choices,
\begin{equation}\label{eq:projectionmoment}
 \frac{S_r(f)}{mJ}-2\alpha\,\E[\sqrt{w_I}\,U_I^{-\beta}]
      +\frac1m\sum_i w_i
 =\frac1{mJ}\sum_i\|T_{\sqrt r}(f_i-\sqrt{w_i}H_i)\|_2^2+o(1),
\end{equation}
where $J=J_r(\eps)$.
\end{lemma}

\begin{proof}
Each $U_i$ is uniform on $(0,m)$. Put
\[
 h_i(v)=\E[f_i(X)\mid U_i=v],\qquad
 W_m(v)=\frac{\eps}{J}\PP(U_i'\le1\mid U_i=v),
\]
where $U_i'$ uses $Y$ in place of $X$. The conditional probability
given $X$ depends only on $U_i$. Thus
$\E f_i T_r H_i/J=\int_0^m h_i(v)W_m(v)\dd v$.
Integrating the density in \eqref{eq:copula} over $0<U_i'\le1$
and using \eqref{eq:normal} gives
$W_m(v)\to\alpha v^{-\beta}$ in $L^1(0,B)$ for every fixed $B$.
Here the factor is $\alpha^2\int_0^1 t^{-\beta}\dd t=\alpha$.
Since $r>0$, $W_m$ is decreasing. On $v\ge B$ it is bounded by
$B^{-1}\int_0^B W_m\to B^{-\beta}$. Balance gives
$\int_0^m h_i=1$ and $0\le h_i\le1$. Taking $m\to\infty$ and then
$B\to\infty$ proves uniformly that
\[
 \E f_i T_r H_i/J=\alpha\int_0^m v^{-\beta}h_i(v)\dd v+o(1).
\]
Expand the squares, use $\E H_i T_r H_i=J$ and average this formula
with weights $\sqrt{w_i}$ to obtain \eqref{eq:projectionmoment}.
\end{proof}

\begin{proof}[Proof of Theorem~\ref{thm:geometry}]
Theorem~\ref{thm:directions} gives necessity by taking the smallest
tail coordinate in \eqref{eq:projectionprocess}. Conversely, the two
limits in \eqref{eq:introprocess} give the marked Poisson limit by
Theorem~\ref{thm:marking}. By the first-arrival calculation in
Section~\ref{sec:poisson} and the assumed recovery of the label,
$(U_I,w_I)$ has the limit in \eqref{eq:projectionmark}. Since
$\PP(U_I<v)\le v$ by the union bound, the powers $U_I^{-\beta}$
are uniformly integrable. Integration by parts gives
\begin{align*}
 \lim_m\alpha\,\E[\sqrt{w_I}\,U_I^{-\beta}]
 &=\int\sqrt u\int_0^\infty e^{-t}
                \frac{\dd}{\dd t}x_u(t)^\alpha\dd t\,\pi(\dd u)\\
 &=\int\sqrt u\,\av{x_u^\alpha}\,\pi(\dd u)
   =\int u\,\pi(\dd u)=\V.
\end{align*}
Each $x_u$ for $u>0$ starts at zero and is bounded. By the empirical
law in \eqref{eq:introprocess}, the mean weight tends to $\V$.
Lemma~\ref{lem:projectionmoment} and the dimension-free upper bound
prove the converse.

The sum of squares in \eqref{eq:projectionmoment}, after normalization,
must now tend to zero. The reverse triangle inequality gives
$m^{-1}\sum_i(\sqrt{w_i}-\sqrt{u_i})^2\to0$, hence mean absolute
convergence of the weights to the cell energies. Compare two choices
of directions by applying the triangle inequality through
$T_{\sqrt r} f_i/\sqrt J$. For a uniform index $i$, on $\{u_i\ge\eta\}$
the two smoothed half-spaces divided by $\sqrt J$ are at distance
$o_{\PP}(1)$ for each fixed $\eta>0$. By Lemma~\ref{lem:directionres}
this forces $\sqrt{\log m}\,|e_i-\tilde e_i|\to0$ in probability
there. Let $\eta\downarrow0$ and use $\pi\{0\}=0$ to conclude.
\end{proof}

The converse has a useful consequence for constructions. It eliminates
the need to prove a separate estimate for the mass of each cell.

\begin{corollary}[Balancing the projected rule]\label{cor:projectbalance}
For any directions and weights satisfying \eqref{eq:introprocess},
let $I_*$ maximize the score in \eqref{eq:geometryintro}. Then
\[
            \sum_i\big(\PP(I_*=i)-1/m\big)_+\to0.
\]
Changing the rule on a set of this measure gives an exactly balanced
asymptotically optimal partition.
\end{corollary}

\begin{proof}
Give label $i$ an additional mark $b_i=\ind_{\{\PP(I_*=i)>1/m\}}$.
Pass to a subsequence on which the empirical laws of $(w_i,b_i)$
converge to a law $\nu$. Apply Theorem~\ref{thm:marking} with both
marks. By \eqref{eq:extraarrival} the limiting winner has mark law
$\nu$. The sum in the statement is exactly
$\E b_{I_*}-m^{-1}\sum_i b_i$, which therefore tends to zero along
every such subsequence. Split the excess mass among the deficient
cells by nonatomicity. The resulting partition satisfies
\eqref{eq:geometryintro} and hence Theorem~\ref{thm:geometry}.
\end{proof}

\subsection{How many coordinates are needed?}\label{sec:dimension}
We complete Theorem~\ref{thm:main}. The threshold comes from
comparing the fluctuations of the Gaussian radius with the gap
between extreme scores.

\begin{proof}[Necessity of the dimension condition]
Suppose the upper bound is attained asymptotically along a sequence
with $n\le C(\log m)^2$, $0<C<\infty$. By adding unused coordinates
we may assume $n=\lceil C(\log m)^2\rceil$. Take the directions
of Theorem~\ref{thm:directions}. The smallest $U_i$ converges in law
to a unit exponential, so Mills' estimate gives
\[
       d(M-d)\Longrightarrow Z,\qquad
       M=\max_i e_i\cdot X,\qquad \PP(Z\le x)=\exp(-e^{-x}).
\]
Write $X=R\theta$ in polar coordinates and
$A=\sqrt n\max_i e_i\cdot\theta$. Then $A$ is independent of $R$,
$A/d\to1$ in probability and
\[
 d(M-d)=d(A-d)+d^2(R/\sqrt n-1)\,A/d .
\]
The central limit theorem for $R^2$ gives
$d^2(R/\sqrt n-1)\Rightarrow N(0,2/C)$. Thus $d(A-d)$ is tight.
Along a convergent subsequence $Z$ in law is the sum of a real
random variable and an independent nondegenerate normal. This is
impossible. Bounding the first summand above on an event of positive
probability gives a Gaussian lower bound on the left tail, whereas
$\PP(Z\le-x)=\exp(-e^x)$.
\end{proof}

\begin{proof}[Sufficiency of the dimension condition]
Assume $n/(\log m)^2\to\infty$. Fix a table of weights whose
empirical laws tend to $\pi$, for example by rounding the
frequencies of a slowly growing list of atoms. In view of
Corollary~\ref{cor:projectbalance} we need only realize
\eqref{eq:unmarked}. Draw $e_1,\ldots,e_m$ independently and
uniformly on the unit sphere. For fixed $v>0$ set
\[
 b_v=\tail^{-1}(v/m)=d-\frac{\log v+o(1)}d,\qquad
            D_v(e)=\PP_X(\max_i e_i\cdot X\le b_v).
\]
We show $D_v(e)\to e^{-v}$ in $L^2$ over the random directions.

Write $X=R\theta$ as before. Given $X$, the probability that one
random direction hits the cap $e_i\cdot X>b_v$ is
$1-F_n(\sqrt n\,b_v/R)$, where $F_n$ has density
\[
 \frac{\Gamma(n/2)}{\sqrt{\pi n}\,\Gamma((n-1)/2)}
                         (1-x^2/n)_+^{(n-3)/2}.
\]
The ratio to $\varphi(x)$ is bounded by an absolute constant for
$n\ge4$ by $\log(1-y)\le-y$. At $x=d+t/d$ for bounded $t$ the
logarithm of the ratio is $O((1+d^4)/n)=o(1)$ by Stirling's formula
and Taylor expansion. Integrating, and bounding the remaining
upper tail by the normal tail, gives
$m(1-F_n(d+t/d))\to e^{-t}$ locally uniformly. Since
$d^2(R/\sqrt n-1)\to0$ in probability, the conditional cap mass is
$(v+o_{\PP}(1))/m$. Independence of the directions gives
$\E_e D_v(e)\to e^{-v}$.

For the second moment use two independent inputs $R\theta,R'\theta'$.
With probability tending to one their directions have inner product
at most $1/2$ and both thresholds in spherical coordinates are
$d+O_v(1/d)$. A simultaneous hit requires the projection of
$\sqrt n\,e_i$ on $(\theta+\theta')/|\theta+\theta'|$ to be at
least $(2/\sqrt3)(d-O_v(1/d))$. The density bound makes this
probability $o(1/m)$. The union of the two caps thus has mass
$(2v+o_{\PP}(1))/m$. Taking the $m$th power of its complementary
mass and averaging gives $\E_e D_v(e)^2\to e^{-2v}$.

Choose deterministic tables by a diagonal argument over the positive
rational $v$, imposing a vanishing error on a sufficiently slowly
growing finite list. Monotonicity gives \eqref{eq:unmarked} at
every $v>0$. This completes the proof of Theorem~\ref{thm:main}.
\end{proof}

\section{How the optimizer depends on correlation}\label{sec:transfer}

Suppose we design a partition for correlation $r$ and then evaluate
it at $s$. The optimal law at $r$ determines the entire answer to
first order. In particular, allowing the dimension to grow faster
cannot make one sequence optimal for two different correlations.

\begin{theorem}\label{thm:transfer}
Let $f$ be asymptotically optimal at $r\in(0,1)$, and let
$\pi,x_u$ denote the optimal law and its types at $r$. For every
fixed $s\in(0,1)$, putting $\alpha_s=1/(1+s)$, we have
\begin{equation}\label{eq:transfer}
 \frac{S_s(f)}{mJ_s(1/m)}\longrightarrow
             \int\av{x_u^{\alpha_s}}^2\,\pi(\dd u).
\end{equation}
If $s\ne r$ the right side is strictly smaller than
$\mathcal V_{\alpha_s}$.
\end{theorem}

For a fixed projection of one label, what is its chance of winning
as the remaining coordinates vary? The Poisson answer is the
probability of no better point. To use this answer at two correlated
observations it will be important that the same prediction holds
even after conditioning on a noisy copy of the transverse coordinates.

\subsection{Holding one projection fixed}
Let $e_i,u_i$ be as in Theorem~\ref{thm:directions} and recall
$b(v,u)$ from \eqref{eq:projectscore}. Put
\[
 p(v,u)=
 \begin{cases}
 e^{-G(b(v,u))},& b(v,u)>0,\\
 0,& b(v,u)\le0 .
 \end{cases}
\]
This is continuous for $v>0$ since $G(0+)=\infty$. Write
$b_v=\tail^{-1}(v/m)$ and, for $y\in e_i^\perp$, set
$F_i(v,y)=f_i(b_v e_i+y)$. We claim that for $0<c_0<B<\infty$,
\begin{equation}\label{eq:transverse}
 \frac1m\sum_i\int_{c_0}^B
 \left\|T_{\sqrt s}^{\perp}\big(F_i(v,\cdot)-p(v,u_i)\big)\right\|_2^2
                                    \dd v\longrightarrow0 ,
\end{equation}
where the operator acts on the orthogonal complement for label $i$.

Take $\rho\to1$ as in \eqref{eq:conditionalvoid} for $w_i=u_i$.
Since $\rho>\sqrt s$ eventually, the semigroup property and
$L^2$ contraction allow us to prove \eqref{eq:transverse} with
$\rho$ in place of $\sqrt s$. Let $X,Z$ be independent standard
Gaussian vectors, $\iota$ a uniform index and $V$ uniform on
$[c_0,B]$, all independent. Set
\[
        Y=\rho X+\sqrt{1-\rho^2}\,Z,\qquad
        W=Y+(b_V-e_\iota\cdot Y)e_\iota.
\]
Thus $\E[f_\iota(W)\mid X,\iota,V]$ is $T_\rho^\perp F_\iota(V,\cdot)$
evaluated at the projection of $X$ onto $e_\iota^\perp$.
The left side with $\rho$ is $B-c_0$ times the mean squared
difference between this conditional expectation and $p(V,u_\iota)$.

We will compare the other scores at $W$ with those at $Y$.
For a nonnegative test $\Psi$ we have the exact identity
\begin{equation}\label{eq:resetlaw}
   \E\Psi(\iota,W)=
   \frac1{B-c_0}\E\sum_{i:\ c_0\le U_i(X)\le B}\Psi(i,X).
\end{equation}
Indeed each $U_i(X)$ has density $1/m$ on $(0,m)$ independently
of the transverse coordinates. If $\widehat C_i$ indicates that
label $i$ wins the projected competition, this identity and
\eqref{eq:projectionwinner} give
\[
 \E|f_\iota(W)-\widehat C_\iota(W)|
     \le\frac1{B-c_0}\E\sum_i|f_i(X)-\widehat C_i(X)|=o(1).
\]
Moreover the count in \eqref{eq:resetlaw} converges in law to a
Poisson variable of the same mean $B-c_0$, so it is uniformly
integrable. Events of vanishing probability at a Gaussian input
therefore still have vanishing probability at $W$.

Fix $\eta>0$ and set $z=\max(\eta,b(V,u_\iota))$. A projected
score at least $z$ requires $U_j\le A=(2\alpha/\eta)^q$.
We show that with probability tending to one,
\begin{equation}\label{eq:resetcompetitors}
 \ind_{\{\max_{j\ne \iota} b(U_j(W),u_j)\le z\}}
                   =\ind_{\{\widehat M(Y)\le z\}},
\end{equation}
and that ties at $z$ among the competing scores at $W$ have
vanishing probability. The contribution of $\iota$ to the maximum
test at $Y$ costs at most $A/m$. For fixed $\xi>0$, first consider
$j\ne \iota$ with $d^2|e_j\cdot e_\iota|>\xi$. The probability of
any such score reaching $z$ at $Y$ is at most
\[
       \frac{A}{m^2}\#\{(i,j):d^2|e_i\cdot e_j|>\xi\}=o(1)
\]
by the first part of \eqref{eq:typical_overlap}. At $W$ the
distinguished label itself has $U_\iota(W)\le B$. The second part
of \eqref{eq:typical_overlap} on the window up to $\max(A,B)$,
together with \eqref{eq:resetlaw}, rules out such a pair there.

Since $b_V=d+O_{c_0,B}(1/d)$ and $e_\iota\cdot Y$ is standard
normal, $|W-Y|\le3d$ with probability tending to one. On this
event each remaining projection changes by at most $3\xi/d$. Given
$\iota,V$, crossing or meeting the threshold requires $e_j\cdot Y$
to be within $3\xi/d$ of $\tail^{-1}(K_{u_j}(z)/m)$.
This point is at least $\tail^{-1}(A/m)=d+O_A(1/d)$. For
$0<\xi\le1$ the standard normal mass of the interval is
$O_A(\xi/m)$ by Mills' formula. Summing and letting $\xi\downarrow0$
proves \eqref{eq:resetcompetitors} and the assertion about ties.

When $b(V,u_\iota)\ge\eta$, the left side of
\eqref{eq:resetcompetitors} agrees with $\widehat C_\iota(W)$
apart from ties. When $b(V,u_\iota)<\eta$, it bounds that indicator
above. By \eqref{eq:conditionalvoid}, the conditional expectation
of the right side given $X,\iota,V$ differs from $e^{-G(z)}$ by
$o(1)$ in $L^1$. In the second case both $e^{-G(z)}$ and
$p(V,u_\iota)$ are at most $e^{-G(\eta)}$. Thus the conditional
expectation of $f_\iota(W)$ differs from $p(V,u_\iota)$ by
$o(1)$ in $L^1$ upon letting $\eta\downarrow0$. Boundedness gives
the same conclusion in $L^2$, proving \eqref{eq:transverse}.

\subsection{The new agreement probability}
Restrict both projection coordinates of cell $i$ to $[c_0,B]$.
By \eqref{eq:copula} at correlation $s$, their joint density divided
by $J_s(\eps)$ converges in $L^1$ there to
$\alpha_s^2(vv')^{\alpha_s-1}$. The transverse factor is the inner
product of $T_{\sqrt{s}}^\perp F_i(v,\cdot)$ and
$T_{\sqrt{s}}^\perp F_i(v',\cdot)$. All these functions are bounded
by one. Thus \eqref{eq:transverse} and Cauchy--Schwarz replace the
two factors by $p(v,u_i)$ and $p(v',u_i)$ with $o(1)$ error after
averaging. Weak convergence of the marks now gives the truncated
limit
\[
              \int\left(\int_{c_0}^B\alpha_s v^{\alpha_s-1}
                              p(v,u)\dd v\right)^2\pi(\dd u).
\]
The omitted mass is $\PP(U_I\notin[c_0,B])$, which vanishes in the
successive limits by \eqref{eq:projectionmark}. As in \eqref{eq:pieces}
its square root bounds the change in the normalized square root of
stability at $s$. For a unit exponential $E$, $p(v,u)=\PP(x_u(E)>v)$
by \eqref{eq:K}. Hence
\[
  \int_0^\infty\alpha_s v^{\alpha_s-1}p(v,u)\dd v
        =\E x_u(E)^{\alpha_s}=\av{x_u^{\alpha_s}} .
\]
Monotone convergence yields \eqref{eq:transfer}.

Finally the original allocation is feasible at $s$. Equality with
$\mathcal V_{\alpha_s}$ would make it optimal there too. Let $H_r,H_s$
be the two dual minimizers and write $\beta_s=1-\alpha_s$,
$\delta_s=2\alpha_s-1$. For each atom $u$ put
$u'=\av{x_u^{\alpha_s}}^2$. Eliminating $x_u$ from the two instances
of \eqref{eq:K} gives
\[
 H_s(t)+\delta_s u'=c_u(H_r(t)+\delta u)^{\beta_s/\beta},
 \qquad c_u=2\alpha_s\sqrt{u'}\,(2\alpha\sqrt u)^{-\beta_s/\beta}.
\]
Subtract the identities for two distinct atoms $u_1,u_2$. As $H_r$
ranges over $(0,\infty)$ the difference of the two translated powers
must be constant. Differentiating would therefore make
$((x+\delta u_1)/(x+\delta u_2))^{\beta_s/\beta-1}$ constant for
$x>0$. This forces $\beta_s=\beta$, proving strictness.\hfill$\square$\par

\section{The cost of using finitely many convex pieces}\label{sec:convexity}

The partitions in Theorem~\ref{thm:fixed} have convex cells and
already improve on the simplex. How much do we lose by requiring
convexity? More generally, suppose each label can occupy the union
of at most $K$ convex sets. We determine the order of the loss as
a function of $K$.

Write $B^{(K)}_{m,n}(r)$ for the supremum of $S_r$ over balanced
partitions with this property, up to null sets. The pieces of a
given cell may overlap. With $J=J_r(1/m)$, put
\[
 L_K=\liminf_{m\to\infty}\inf_{n\ge m-1}
             \frac{B^{(K)}_{m,n}(r)}{mJ},\qquad
 U_K=\limsup_{m\to\infty}\sup_{n\ge m-1}
             \frac{B^{(K)}_{m,n}(r)}{mJ}.
\]

\begin{theorem}[Convex pieces per cell]\label{thm:convexity}
For each $0<r<1$ there are constants $0<c_r\le C_r<\infty$ such
that for every integer $K\ge1$,
\begin{equation}\label{eq:convexity}
 c_r K^{-4}\le \V-U_K\le \V-L_K\le C_r K^{-4}.
\end{equation}
The bound $L_K\ge\V-C_r K^{-4}$ can be achieved in $\R^{m-1}$
using at most $Km$ affine functions. Assign at most $K$ functions
to each label and return the label of the largest function.
In particular each piece can be taken to be a convex polyhedron.
\end{theorem}

Thus $\Gamma(1+\alpha)^2<L_1\le U_1<\V$ by
Theorems~\ref{thm:fixed} and \ref{thm:main}. For $n_m\ge m-1$,
a sequence of bounds $K_m$ permits asymptotic optimality exactly
when $K_m\to\infty$, by monotonicity. Equation~\eqref{eq:convexity}
takes $m\to\infty$ at fixed $K$ and leaves open whether $L_K=U_K$.

The fourth power has a geometric explanation. Two labels of different
energies can have a curved interface. Approximating it by $K$
convex pieces costs at least order $K^{-2}$ in area on a suitable
two-dimensional section. The cost of a wrong choice vanishes linearly at a tie,
giving a further factor of order $K^{-2}$. In the reverse direction
we will approximate all the scores by tangents and enforce exact
balance by prices. Here the second factor comes from the probability
of a near tie.

\subsection{A planar obstruction}
We begin with the deterministic estimate used on each section.

\begin{lemma}\label{lem:convexplane}
Let $h$ be twice continuously differentiable on a compact interval
$J_0$ of positive length, with $h''\le-\lambda<0$. Suppose its graph
$u=h(v)$ lies in $I_0\times J_0$ with distance at least $a>0$ from
both endpoints of $I_0$ in the $u$ coordinate. For any union $C$ of
at most $K$ convex sets in this rectangle, let $D$ be its symmetric
difference with $\{u>h(v)\}$ in the rectangle. Then
\[
         |D|\ge c K^{-2},\qquad
         \int_D |u-h(v)|\dd u\dd v\ge c' K^{-4},
\]
where $c,c'>0$ depend only on $a,\lambda,|J_0|$.
\end{lemma}

\begin{proof}
Take $t=t_0/K^2$ with $0<t_0\le a$ and set $s=2\sqrt{t/\lambda}$.
For each piece project its intersection with the strip
$h(v)\le u\le h(v)+t$ onto the $v$ axis. For each nonempty projection
delete the closed $s$-neighborhoods of its infimum and supremum. This
deletes length at most $4Ks$, at most $|J_0|/2$ if $t_0$ is small
enough.

At each remaining $v$, if the section of $C$ misses the strip,
the error in length is at least $t$. Otherwise one piece meets the strip there and also
at two points with coordinates $v_1<v-s$ and $v_2>v+s$.
The chord between the latter two points has height at $v$ at most
\[
 h(v)+t-\tfrac{\lambda}{2}(v-v_1)(v_2-v)\le h(v)-t
\]
by concavity of $h(v)+\lambda v^2/2$. The piece contains the
segment joining this chord to its point in the strip at $v$.
Thus the section again incurs error at least $t$. Integration gives
the area bound. The region where $|u-h(v)|\le y$ has area at most
$2|J_0|y$. Integrating $(|D|-2|J_0|y)_+$ over $y\ge0$ gives the
second bound.
\end{proof}

\subsection{Curvature of the actual scores}
Use $Y_i,M,u_i$ from \eqref{eq:adjust} and $I$ for the label of
the partition. The cost of choosing $I$ is
\[
             \mathcal D(f)=\E[M_+-Y_I].
\]
Keeping just this term in \eqref{eq:deficit} gives
\begin{equation}\label{eq:convexdeficit}
           S_r(f)/(mJ)+\mathcal D(f)\le\V+o(1)
\end{equation}
uniformly in dimension and partition. The deficit formula was
derived for arbitrary balanced rules, before imposing
\eqref{eq:optimal}. Its error tends to zero along every sequence.

\begin{lemma}\label{lem:convexcost}
Along any asymptotically optimal sequence of partitions in which
each cell is a union of at most $K_m$ convex sets up to null sets,
\begin{equation}\label{eq:convexcost}
                  \liminf_{m\to\infty} K_m^4\mathcal D(f)>0 .
\end{equation}
\end{lemma}

\begin{proof}
It would be insufficient to replace the decisions of $f$ by the
projection rule and charge an $o(1)$ error. Such an error might
exceed $K_m^{-4}$. We will use convergence only to locate a region
of positive probability on which the tie curve of the \emph{actual}
scores has curvature bounded away from zero.

Write
\[
 a_w=2\alpha\sqrt w,\qquad b_w=\delta w,\qquad
                    P(x,w)=a_w e^{\beta x}-b_w .
\]
Take the directions chosen in Lemma~\ref{lem:projectionfit} in the
proof of Theorem~\ref{thm:directions}, with
$l_i(X)=d(e_i\cdot X-d)$ as in Lemma~\ref{lem:visible}. We have
\begin{equation}\label{eq:convexuniform}
       \max_i |Y_i(X)-P(l_i(X),u_i)|\to0
                              \quad\text{in probability}.
\end{equation}
By \eqref{eq:exactadjust} and \eqref{eq:sameheights} it remains
to replace $U_i^{-\beta}$ by $e^{\beta l_i}$. The relation
$m\tail(d+x/d)\to e^{-x}$ is locally uniform in $x$. The largest
$l_i$ is tight by the Poisson limit, and below any large negative
cutoff both powers are uniformly small.

\smallskip\noindent\emph{Selecting two competitors.}
Choose two atoms $w_-<w_+$ of $\pi$.
Let $x_-,x_+$ satisfy $P(x_-,w_-)=P(x_+,w_+)=2$.
Near this point the condition $P(x,w_-)>P(y,w_+)$ is
$x>h(y)$, with
\[
 h(y)=\frac1\beta\log\frac{a_{w_+}e^{\beta y}-b_{w_+}+b_{w_-}}{a_{w_-}},
 \qquad
 h''(y)=
 -\frac{\beta(b_{w_+}-b_{w_-})a_{w_+}e^{\beta y}}
             {(a_{w_+}e^{\beta y}-b_{w_+}+b_{w_-})^2}<0 .
\]
Fix a small rectangle $\mathcal B=I_0\times J_0$ around $(0,0)$
in the translation variables $(u,v)$ and a slightly larger rectangle
$\mathcal B'$ containing it in its interior. For
$(x,w)$ near $(x_-,w_-)$ and $(y,w')$ near $(x_+,w_+)$, require
both $P(x+u,w)$ and $P(y+v,w')$ to exceed $3/2$ on $\mathcal B'$.
On $\mathcal B$ require their difference to have $u$ derivative
bounded below by a positive constant and its zero graph to satisfy
Lemma~\ref{lem:convexplane} with fixed $a,\lambda>0$. These choices
are possible by the strict inequalities at the center, first taking
$I_0$ small, then $J_0$ small relative to $I_0$, and finally shrinking
the neighborhoods of the starting points. Take the two mark intervals
disjoint and all intervals with null boundary for the respective
limiting measures.

Fix a sufficiently large $R$. Let $E_m$ be the event that precisely
two heights exceed $-R$, one in each of the two prescribed height
and mark rectangles, indexed by $i$ and $j$ respectively. Require
also $|e_i\cdot e_j|\le\eta_m$ for a deterministic $\eta_m\downarrow0$
sufficiently slowly. The marked Poisson limit in Theorem~\ref{thm:directions}
and the angle estimate in Lemma~\ref{lem:visible} give
\begin{equation}\label{eq:convexpair}
                         \liminf_m\PP(E_m)>0 .
\end{equation}
For a fixed $z=(u,v)\in\mathcal B'$ put
\[
            R_{ij}z=(u e_i+v e_j)/d,\qquad X_z=X+R_{ij}z .
\]
Each height changes by at most $|u|+|v|$. Thus $R$ can be chosen
so that throughout $\mathcal B'$ only $i,j$ exceed $-R/2$ after
translation, and all other projected scores are below $1/4$.
Their marks distinguish the order of $i,j$. Consequently, at fixed
$z$ the images of the events for different ordered pairs are
disjoint. On each such event
$\langle X,R_{ij}z\rangle=u+v+O(d^{-2})$ uniformly. Changing variables
in the Gaussian density therefore gives, for every nonnegative
measurable $F$,
\begin{equation}\label{eq:convexpush}
        \E[\ind_{E_m}F(X_z)]\le C\E F(X)
                           \qquad(z\in\mathcal B').
\end{equation}
In particular \eqref{eq:convexuniform} holds at each fixed translated
input in probability conditional on $E_m$.

\smallskip\noindent\emph{Controlling derivatives.}
We upgrade this last convergence to $C^2$ on $\mathcal B$ for
the two competitors. For any label $k$ the function
\[
 \Lambda_k(z)=\exp\left(\frac{r^2|R_{ij}z|^2}{2(1-r^2)}\right)
                          \big(Y_k(X_z)+b_{u_k}\big)
\]
is the Laplace transform of a finite positive measure on $\R^2$.
Indeed $Y_k+b_{u_k}=2\alpha^2 T_r f_k/c$. Relative to the Gaussian
kernel with mean $rX$ and covariance $(1-r^2)I$, translation of
the mean by $rR_{ij}z$ and multiplication by the displayed exponential
leave the factor
\[
             \exp\big(r\langle R_{ij}z,y-rX\rangle/(1-r^2)\big)
\]
at the integration point $y$. The remaining measure is positive
and independent of $z$.

With conditional probability tending to one, at all four corners
of $\mathcal B'$ the scores of $k\ne i,j$ are at most $1/2$ and
those of $i,j$ are bounded by a fixed constant. This follows
simultaneously for all labels by \eqref{eq:convexuniform} and
\eqref{eq:convexpush}. Convexity bounds $\Lambda_k$ throughout
$\mathcal B'$ by its largest corner value. For $k\ne i,j$ this is
at most $(1+O(d^{-2}))(1/2+b_{u_k})$. Since $0\le b_{u_k}\le\delta$,
these scores remain below one throughout $\mathcal B'$. For the two
competitors the same corner bounds give uniform bounds on all
derivatives through order three on $\mathcal B$. Indeed for any
multi-index $|\nu|\le3$,
\[
 |t^\nu|e^{z\cdot t}\le C\sum_{\zeta\ {\rm corner\ of}\ \mathcal B'}
                                e^{\zeta\cdot t}
             \qquad(z\in\mathcal B,\ t\in\R^2),
\]
by the positive distance between the rectangles. Integrate this
bound and remove the smooth exponential prefactor.

Now $l_i(X_z)=l_i(X)+u+v(e_i\cdot e_j)$, with the analogous identity
for $j$. The angle bound and \eqref{eq:convexuniform} at the translated
inputs give, conditionally on $E_m$,
\begin{equation}\label{eq:convexjets}
 \begin{aligned}
 Y_i(X_z)&=P(l_i(X)+u,u_i)+o_{\PP}(1),\\
 Y_j(X_z)&=P(l_j(X)+v,u_j)+o_{\PP}(1)
 \end{aligned}
                      \quad\text{in }C^2(\mathcal B).
\end{equation}
To justify the norm here, at each fixed point the differences tend to
zero in probability. On the corner event these differences lie in a
fixed relatively compact subset of $C^2$ by the third derivative
bounds. On its closure, point evaluations on a countable dense set
separate functions. Hence for each fixed positive tolerance, small
values at finitely many such points force the $C^2$ norm below that
tolerance, by compactness.

\smallskip\noindent\emph{Charging the wrong choices.}
For $F(z)=Y_i(X_z)-Y_j(X_z)$, on a subset of $E_m$ of probability
bounded below, the two scores exceed one and dominate all others on
$\mathcal B$. Also $F_u\ge c_0>0$ and the tie curve $u=h_X(v)$
satisfies Lemma~\ref{lem:convexplane} with uniform positive constants.
Indeed the signs at the two ends of $I_0$ persist and
\[
 h_X'=-F_v/F_u,\qquad
 h_X''=-(F_{vv}+2F_{uv}h_X'+F_{uu}(h_X')^2)/F_u .
\]
Thus \eqref{eq:convexjets} preserves both the interior margin of the
graph and its strictly negative second derivative.

The preimage of cell $i$ in the translation plane is a union of at
most $K_m$ convex sets, up to a planar null set for almost every
starting point. Indeed we may take the convex pieces closed since
their boundaries have Gaussian measure zero. Apply
\eqref{eq:convexpush} and Fubini to the union over all labels of
the null sets in these representations.
Where the preimage of cell $i$ differs from $\{u>h_X(v)\}$ the cost
$M_+(X_z)-Y_{I(X_z)}(X_z)$ is at least
$|F(z)|\ge c_0|u-h_X(v)|$. A third label costs at least as much as
the loser of the pair. Lemma~\ref{lem:convexplane} now bounds the
integral of this cost over $\mathcal B$ below by $c K_m^{-4}$.
Integrate over the retained starting points and apply
\eqref{eq:convexpush} for each $z$. This gives
$C|\mathcal B|\mathcal D(f)\ge c' K_m^{-4}$, as claimed.
\end{proof}

We can now deduce the left inequality of \eqref{eq:convexity}.
Otherwise there are integers $K_j$ with $K_j^4(\V-U_{K_j})\to0$.
For each fixed $K_j$ choose $m_j$ arbitrarily large, a dimension
and a partition with normalized stability within $1/(jK_j^4)$
of $U_{K_j}$. Take $m_j$ increasing and large enough also to bound
the error in \eqref{eq:convexdeficit} by $1/(jK_j^4)$. This sequence
is asymptotically optimal and has $K_j^4\mathcal D(f)\to0$,
contradicting Lemma~\ref{lem:convexcost}.

\subsection{A comparison with the ideal scores}
For the construction the directions and marks are prescribed
before choosing the partition. Take the $m$ unit normals $e_i$ of
a regular simplex in dimension $m-1$, with $e_i\cdot e_j=-1/(m-1)$
for $i\ne j$. Choose $w_i$ from the positive atoms of $\pi$ so that
their empirical law tends to $\pi$. Write
\[
 t_i=\log a_{w_i}+\beta l_i(X),\qquad
 S_i=P(l_i(X),w_i)=e^{t_i}-b_{w_i},\qquad I_*=\argmax_i S_i.
\]
Denote the top two scores by $M_1,M_2$. There are almost surely
no ties, since each pair of projections has a density for $m\ge3$.

\begin{lemma}\label{lem:convexsupport}
Fix the triangular array of weights just chosen. For every balanced
partition with label $I$,
\begin{equation}\label{eq:convexsupport}
       S_r(f)/(mJ)\ge\V-\E[M_1-S_I]-o(1)
\end{equation}
where the error is uniform over $I$. There is a balanced partition
with label $I_0$ such that $\PP(I_0\ne I_*)\to0$.
\end{lemma}

\begin{proof}
First, uniformly over the choice of $I$, we may replace
$U_I^{-\beta}$ in \eqref{eq:projectionmoment} by $e^{\beta l_I}$ at
cost $o(1)$ in expectation. On bounded intervals of $l_I$ use Mills'
estimate, and below $-A$ both quantities are at most
$(1+o(1))e^{-\beta A}$ for fixed $A$. Above $A$ use uniform
integrability of $\max_i U_i^{-\beta}$ by the union bound, and
\[
 \E\sum_i e^{\beta l_i}\ind_{\{l_i>A\}}
   =\int_A^\infty e^{\beta x}\frac{m\varphi(d+x/d)}{d}\dd x
   \le C\int_A^\infty e^{-(1-\beta)x}\dd x.
\]
Thus $M_1$ is uniformly integrable as well, since $M_1\ge-\delta$.
Dropping the sum of squares in \eqref{eq:projectionmoment} and
using balance gives
\[
 \frac{S_r(f)}{mJ}
 \ge \E S_I-(1-\delta)\frac1m\sum_i w_i-o(1).
\]

The marked heights converge to a Poisson process of intensity
$e^{-x}\dd x\,\pi(\dd w)$. In fact the simplex projections have the
law of $(N_i-\bar N)/\sqrt{1-1/m}$, with independent standard normals
$N_i$ and their average $\bar N$. Centering and rescaling change
all heights by $o_{\PP}(1)$ since $\max_i|N_i|=O_{\PP}(d)$ and
$d\bar N=o_{\PP}(1)$. The largest independent height has limiting distribution function
$\exp(-e^{-x})$, by Mills' formula. Hence \eqref{eq:unmarked}
holds, and Theorem~\ref{thm:marking} gives the assertion by the
change of variables $x=-\log v$, since $l_i+\log U_i=o(1)$
uniformly on compact tail windows away from zero.

In the coordinate $v=e^{-x}$ the intensity is $\dd v\,\pi(\dd w)$
and the score is $a_w v^{-\beta}-b_w$. Thus the top two scores and
their marks converge jointly as in the proof of
Theorem~\ref{thm:geometry}. For a fixed positive score cutoff only
a window bounded below in height is needed, and the limiting top
two scores are strictly positive almost surely. In particular the
largest tends in law to $H(E)$ for a unit exponential $E$. By
\eqref{eq:K} and the type identities in Section~\ref{sec:dual},
\begin{align*}
 \lim_m\E M_1
   &=\int\!\int_0^\infty H(t)e^{-t}x_w'(t)\dd t\,\pi(\dd w)\\
   &=\int\big(2\sqrt w\,\av{x_w^\alpha}-b_w\av{x_w}\big)\pi(\dd w)
     =(2-\delta)\V .
\end{align*}
Here the first equality uses the first arrival law
\eqref{eq:winninglaw}. For the second, multiply
$H+b_w=2\alpha\sqrt w\,x_w^{-\beta}$ by $x_w'$ and integrate by
parts. The mean weight tends to $\V$ by \eqref{eq:bary}, proving
\eqref{eq:convexsupport}.

The two highest scores converge to distinct limits almost surely
in a coupling of the extreme processes. Equivalently the probability
that their gap is less than $\eta$ has upper limit tending to zero
as $\eta\downarrow0$. Replacing $e^{\beta l_i}$ by $U_i^{-\beta}$
changes the maximum absolute score error by $o_{\PP}(1)$, by the
same three-region estimate used above. Thus $I_*$ agrees with the
winner in Corollary~\ref{cor:projectbalance} with probability tending
to one. Take $I_0$ from that corollary. It is used only for comparison
and need satisfy no geometric restriction.
\end{proof}

\subsection{Tangent approximation and exact balance}
For $K\ge2$ let $P_K$ be the maximum of the zero function and
$K-1$ tangents to $e^t$. We can choose the tangent points so that
\begin{equation}\label{eq:convexgrid}
       0\le e^t-P_K(t)\le
       e^t\min\{1,C K^{-2}(1+|t|)^4\}\qquad(t\in\R).
\end{equation}
Take the quantiles $j/K$, $1\le j<K$, of the density
$\tfrac12(1+|t|)^{-2}$. For $|t|\le c\sqrt K$ and large $K$,
the nearest quantile in probability is within
$C(1+|t|)^2/K$ in the $t$ coordinate. This follows by inverting
the upper tail $1/(2(1+t))$ for $t\ge0$ and using symmetry.
For small absolute $c$ this distance is at most one, so Taylor's
formula gives \eqref{eq:convexgrid} there. Elsewhere the zero
function suffices after increasing $C$, also covering bounded $K$.

Put $\widetilde S_i=P_K(t_i)-b_{w_i}$ and $E_i=S_i-\widetilde S_i$.
To avoid flat pieces, replace the zero function by the tangent at
$-A_m$, obtaining scores $\widehat S_i$. Take $A_m$ so large that
the tangent points are distinct and
\[
 \E\max_i|\widehat S_i-\widetilde S_i|
 \le e^{-A_m}\big(1+A_m+\E\max_i|t_i|\big)\le1/m .
\]
This is possible for each finite table. For a tangent at $s_j$ the
gradient of the corresponding affine piece for label $i$ is
$\beta d e^{s_j}e_i$. Hence pieces from different labels have
distinct gradients.

Choose prices $\rho_i$ by minimizing
\[
             \E\max_i(\widehat S_i-\rho_i)
                     \qquad\text{over }\sum_i\rho_i=0 .
\]
This continuous objective is coercive, being bounded below by
$\min_i\E\widehat S_i-\min_i\rho_i$. For any prices, ties are
confined to finitely many hyperplanes. The directional derivative
along a vector of sum zero is therefore minus its average under the
law of the winning label, by dominated convergence. At a minimum
this law is uniform. Write $I$ for the resulting winner. Each of
the $Km$ affine pieces wins on an intersection of half-spaces,
and collecting the pieces of each label gives a balanced partition
of the required form.

Since the expected price is the same for all balanced rules,
$\E\widehat S_I\ge\E\widehat S_{I_0}$. Also
$-\delta\le\widetilde S_i\le M_1$ and $M_1$ is uniformly integrable.
By Lemma~\ref{lem:convexsupport}, replacing $I_0$ by $I_*$ in the
expectation of the approximate score costs $o(1)$. We obtain
\[
 \E(\widetilde S_{I_*}-\widetilde S_I)\le o(1),\qquad
 \ell_*:=\E[M_1-S_I]\le\E[E_{I_*}\ind_{\{I\ne I_*\}}]+o(1).
\]
For the second estimate the two approximation errors cancel
whenever $I=I_*$. This cancellation is crucial. On the remaining
event the cost is at least $M_1-M_2$. Subtracting $\ell_*/2$ gives
\begin{equation}\label{eq:convexnear}
       \ell_*\le 2\E\big(E_{I_*}-(M_1-M_2)/2\big)_++o(1).
\end{equation}

\subsection{The probability of a close second score}
Take $m\to\infty$ at fixed $K$. The expectation in
\eqref{eq:convexnear} passes to the limiting process since
$t_{I_*}=\log(M_1+b_{w_{I_*}})$, the limiting maximum is positive
and the integrand is bounded by $M_1+\delta$. By
\eqref{eq:intensity}, the limiting winner has score and mark law
\[
 e^{-G(z)}k_w(z)\dd z\,\pi(\dd w),\qquad
 k_w(z)=-K_w'(z)=\frac{q K_w(z)}{z+b_w},\qquad z>0.
\]
Indeed there can be no higher point. Conditional on this winner
the remaining positive scores below $z$ have the original Poisson
intensity there, by independence of future increments in the time
coordinate $G(z)$. The limiting approximation error is at most
\[
          E(z,w)=C K^{-2}(z+b_w)(1+|\log(z+b_w)|)^4
\]
by \eqref{eq:convexgrid}. If $E=E(z,w)<z/4$, the conditional
probability of a second score within $2E$ of the first is at most
\[
          G(z-2E)-G(z)\le C_r E G(z)/z .
\]
Here $-G'(y)\le qG(y)/y$ and $G(z/2)\le2^qG(z)$ by \eqref{eq:G}.
If $E\ge z/4$ use the bound $1\le4E/z$. Multiplying by $E$ to
bound the positive part in \eqref{eq:convexnear}, we obtain
\begin{align*}
 \limsup_m \ell_*
 &\le C_r K^{-4}\int_0^\infty
        e^{-G(z)}\frac{1+G(z)}{z}\,A(z)\dd z,\\
 A(z)&=\int k_w(z)(z+b_w)^2
                    (1+|\log(z+b_w)|)^8\pi(\dd w).
\end{align*}

The small scores require care because the marks accumulate at zero.
For $0<z\le1$ we have $A(z)\le C_r G(z)$, since
$y(1+|\log y|)^8$ is bounded on $(0,1+\delta]$. Moreover
\[
             e^{-G(z)}=\PP(H(\mathcal T)\le z)\le z^{q/2}
\]
for a unit exponential $\mathcal T$, by \eqref{eq:smallH}. Since
$e^{-G/2}(1+G)G$ is bounded, the integrand is
$O_r(z^{-1+q/4})$ near zero. At infinity $G(z)=O_r(z^{-q})$,
and the integrand is $O_r(z^{-q}(1+\log z)^8)$. Thus the integral
is finite, independently of $K$.

By \eqref{eq:convexsupport} the constructed partitions give
$L_K\ge\V-C_r K^{-4}$, using cylindrical extension to all
$n\ge m-1$. For $K=1$ take the simplex and enlarge $C_r$.
This completes the proof of Theorem~\ref{thm:convexity}.\qed

\subsection{Convexity of an exact maximizer}\label{sec:flat}

There is a sharper obstruction if the supremum is attained.
It holds at every positive correlation and for every number of
cells. For three cells in the plane see Wu and Peng
\cite[Theorem~3.1]{WP}.

\begin{theorem}\label{thm:flat}
Let $m\ge3$ and $0<r<1$. If a partition attaining $B_m(r)$ has
all its cells convex modulo null sets, it is a regular simplex.
\end{theorem}

\begin{proof}
Take the interiors $A_i$ of convex representatives. They are
nonempty and disjoint. Separating each pair by a hyperplane
shows that each closure is a polyhedron. Indeed the interior
of the intersection of the corresponding closed half-spaces
misses every other open cell, hence lies in $\overline A_i$
since the cells cover up to a null set. Write $f_i=\ind_{A_i}$,
$U_i=T_rf_i$ and $\sigma^2=1-r^2$.

\smallskip\noindent\emph{A test on the faces.}
Orient each common facet toward one of its cells, say $i$ on an
$ij$ facet, and put $b=e_i-e_j$, $n$ the corresponding unit
normal, $h=\partial_n(U_i-U_j)$. Write $\mu$ for surface measure
weighted by the ambient Gaussian density on these facets counted
once, and $K_r$ for the Mehler kernel relative to Gaussian measure.
We claim that for every bounded vector field $v$ on the facets,
\begin{equation}\label{eq:flattest}
 r\iint K_r(x,y)\langle b(x),b(y)\rangle
            \langle v(x),v(y)\rangle\dd\mu(x)\dd\mu(y)
            \le\int h|v|^2\dd\mu ,
\end{equation}
with equality for $v=n$.

Indeed, extend the partition by one unused standard normal $z$.
It remains a maximizer by the definition of $B_m$. Apply
\eqref{eq:compactvar} with the unperturbed operator $T_r$
(take the subspace $K=\{0\}$ there). Prescribe a normal speed
on each open facet equal to one component of $v$ times a smooth
odd truncation of $z$. Start with smooth data supported away
from facet boundaries and infinity, so these speeds extend to
smooth compactly supported fields. Oddness makes the first mass
variations zero. Removing the truncation contributes
$\E zz'=r$ to the two-point term and $\E z^2=1$ to the one-point
term. Sum over components and approximate bounded data on the
facets. Dominated convergence applies since the joint Gaussian
density is integrable on every pair of affine hyperplanes.
The price rule of Section~\ref{sec:compact} makes $U_i-U_j$
constant on the facet. Its gradient there is $hn$. Using
$\nabla T_r=rT_r\nabla$ on distributions gives
\[
 h(x)n(x)=r\int K_r(x,y)\langle b(x),b(y)\rangle n(y)\dd\mu(y).
\]
Pair with $n(x)$ and integrate to obtain equality.

\smallskip\noindent\emph{The two cells at a facet.}
Use coordinates $(y,t)$ in which their common plane is $t=a$
and $A_i$ lies above it. By analyticity the score difference
is constant on the entire plane. Cancelling the tangential
Gaussian convolution gives, for almost every $y$,
\begin{equation}\label{eq:flatfiber}
 \int(f_i-f_j)(y,t)\varphi_\sigma(t-ra)\dd t=\lambda_i-\lambda_j ,
\end{equation}
where $\varphi_\sigma$ is the $N(0,\sigma^2)$ density.
Cancellation is valid on bounded functions since the Gaussian
Fourier multiplier is nowhere zero and the convolution centers
$ry$ cover the plane.

If the right side is positive, the projection of $A_i$ is open,
convex and of full measure, hence the entire plane. The lower
endpoint of its interval fiber is convex. Since the fiber has probability
at least $\lambda_i-\lambda_j>0$, that endpoint is bounded above
by the corresponding upper quantile of $N(ra,\sigma^2)$, hence
constant. The upper endpoint is infinite throughout or concave
and bounded below, hence also constant. The fiber probability
for $A_j$ is now constant and positive, giving the same conclusion
there. Interchange the labels for a negative right side.

If the right side vanishes, the two open convex projections
agree up to null sets, hence agree exactly. Call the common
projection $S$. The fiber endpoints $(l_i,u_i),(l_j,u_j)$ are
continuous piecewise affine on $S$, with any infinite endpoint
infinite throughout. On an open affine piece where any endpoint
varies, we have
\begin{equation}\label{eq:flatmirror}
                  l_j=2ra-u_i,\qquad u_j=2ra-l_i .
\end{equation}
In fact differentiate the equality of the two interval
probabilities. For distinct nonconstant affine functions $p$,
the functions $\exp(-(p-ra)^2/(2\sigma^2))$ are linearly
independent except for the identification $p\leftrightarrow2ra-p$.
Restrict to a generic line, continue analytically and compare
the quadratic and then linear coefficients in the exponent at
infinity. The signs for $u_i,l_i,u_j,l_j$ are respectively
$+,-,-,+$, and reflected endpoints have opposite gradients.
As $l_j<u_j\le a\le l_i<u_i$, only the pairings in
\eqref{eq:flatmirror} can cancel. One such pairing determines
the other by equality of probabilities.

Where \eqref{eq:flatmirror} fails all endpoints are locally
constant by continuity and the finite subdivision. Each component
of this open set is therefore also closed in $S$. By connectedness
either the reflection holds everywhere or both cells are products.
In the reflection case $l_i=u_j=a$ on the facet forces $a=ra=0$.
Thus every facet either reflects the two cells across a plane
through zero or separates products
\[
                  S\times(a,b'),\qquad S\times(d',a).
\]

\smallskip\noindent\emph{Excluding translated facets.}
Among facet planes missing the origin choose one of least
positive distance, if any, and orient it so that $a>0$.
It separates products, and $d'\le0$ since a finite positive
$d'$ would give a nearer facet. Set
$D=\ind_{(a,b')}-\ind_{(d',a)}$ and $D_0(t)=\operatorname{sgn}(t-a)$.
Then $(t-ra)(D-D_0)\le0$ everywhere, with strict inequality on
a set of positive measure. Otherwise the two intervals fill
the line up to one point and balance gives $a=0$. Differentiating
the one-dimensional convolution gives
\[
 (T_rD)'(a)<(T_rD_0)'(a)=2r\varphi_\sigma((1-r)a).
\]
But in \eqref{eq:flattest} take $v=1$ on this facet and zero
elsewhere. The two sides are respectively the right and left
sides of the last display times the same positive factor
$\int_{S\times\{a\}}T_r\ind_S(y)\dd\mu(y,a)$. This is impossible.

\smallskip\noindent\emph{The angles determine the partition.}
All facet planes therefore contain the origin. Each cell, as
an intersection of the half-spaces of its facets, is a cone. Write $z_i=\E Xf_i(X)$. These vectors
are distinct by strict separation of the interiors. All prices
agree since $U_i(0)=1/m$ and every cell approaches zero.
Expanding along rays at zero, where $\nabla U_i(0)=rz_i/\sigma$,
shows that the partition selects the largest $z_i\cdot x$.
For adjacent cells put $d_{ij}=|z_i-z_j|$ and
$n_{ij}=(z_i-z_j)/d_{ij}$. Reflection $R_{ij}$ across the common
plane exchanges the two cells, also in the product case since
the cells are cones. Hence $R_{ij}z_i=z_j$.

For distinct neighbors $j,k$ of $i$, take $x$ in the relative
interior of the $ik$ facet with $x\cdot n_{ij}>0$. The planes
are distinct since no three winning sites can be collinear.
As $R_{ij}x\in\overline A_j$,
\[
 0\le x\cdot(z_i-R_{ij}z_k)
    =(d_{ij}-2d_{ik}\,n_{ij}\cdot n_{ik})\,x\cdot n_{ij}.
\]
Interchanging $j,k$ gives
$n_{ij}\cdot n_{ik}\le\tfrac12\min(d_{ij}/d_{ik},d_{ik}/d_{ij})
\le\tfrac12$.

Finally test \eqref{eq:flattest} with $v=b/\sqrt2$. Its norm
is one. In the double integral the diagonal facet terms agree
with the test $n$, and disjoint label pairs contribute zero.
On facets sharing one label orient both toward that label.
Then $b(x)\cdot b(y)=1$ and $v(x)\cdot v(y)=1/2\ge n(x)\cdot n(y)$.
Equality for $n$ and strict positivity of $K_r$ force every
such angle bound to be an equality. Thus $d_{ij}=d_{ik}$
and $R_{ij}z_k=z_k$. Reflecting an open piece of the $ik$
facet gives a piece of the $jk$ facet, since $j$ and $k$ now
tie for the largest score. The adjacency graph is connected
by joining interior points by generic segments. Every path of
length two can be shortened, so the graph is complete.
All sites are equidistant and sum to zero. Their winning regions
are the regular simplex.
\end{proof}

\section{Symmetry restores exact simplex optimality}\label{sec:symmetry}

The counterexample distinguishes one label from the others.
We now require that any unordered pair of distinct labels can be
carried to any other. This symmetry gives an exact inequality for
all sufficiently large numbers of cells. Its proof has two steps.
The law of the high scores locates a nearby simplex. The remaining
changes can concentrate arbitrarily close to ties, so we compare
their first and second order effects on stability at the same scale.

Let a group $\mathcal G$ act on $[k]$ and by orthogonal maps $U_g$
on a finite dimensional real space $\mathcal H$. Call the action
on $[k]$ \emph{2-homogeneous} if it is transitive on two-element
subsets. For $W$ standard Gaussian in $\mathcal H$ consider probability
vectors $f$ satisfying
\begin{equation}\label{eq:neutral_equivariance}
         f(U_gW)=g f(W)\quad\mathrm{in\ }L^2\quad(g\in\mathcal G).
\end{equation}
For $k\ge3$ this symmetry implies transitivity on labels, hence
balance. We can replace the group by the closure of its image in
$O(\mathcal H)\times S_k$ by strong continuity on Gaussian $L^2$.
Let $P$ project $\R^k$ onto $V=\mathbf1^\perp$. Denote by
$\mathcal E$ the isometries $A:V\to\mathcal H$ intertwining the
actions, so $U_g A=Ag|_V$. Put
\[
 C_A(W)=\argmax_{i\le k}\langle AP e_i,W\rangle,\qquad
 d_{\mathcal G}(f)=\inf_{A\in\mathcal E}(1-\E f_{C_A(W)}(W)),
\]
with distance one if $\mathcal E$ is empty.

\begin{theorem}\label{thm:neutral}
For fixed $0<r<1$ there are $k_0(r)<\infty$ and $c_r>0$ such that
for every $k\ge k_0(r)$, every 2-homogeneous label action and every
orthogonal input representation, \eqref{eq:neutral_equivariance}
implies
\begin{equation}\label{eq:neutral}
          S_r(f)\le s_k(r)\big(1-c_r d_{\mathcal G}(f)^2\big).
\end{equation}
The exponent two cannot be decreased. Equality $S_r(f)=s_k(r)$
holds exactly for the partitions $C_A$, $A\in\mathcal E$, up to
null sets.
\end{theorem}

In particular there is a uniform relative gap when the input contains
no copy of $V$. The group hypothesis is equivalent to irreducibility
of $V$ over $\R$ for $k\ge3$. Indeed a point orbit meets every pair
in the same number of points, forcing point transitivity. A symmetric
matrix commuting with the action has constant diagonal and constant
off-diagonal entries. Thus an invariant orthogonal projection on
$V$, extended by zero on constants, is a multiple of $P$. Conversely
multiple point orbits give a fixed line in $V$. For a transitive
action with several orbits on unordered pairs, the adjacency matrix
of any one orbit has constant row sum and is nonscalar on $V$.
Its eigenspaces give a proper invariant subspace.

We will use two further facts. The ordered pairs of distinct labels
form either one orbit or two orbits interchanged by reversal, since
each unordered pair has two orientations. Thus a point stabilizer
has orbits of size at least $(k-1)/2$ on the other points. In the
one-orbit case, called double transitivity, every commuting matrix
has constant off-diagonal entries, even without symmetry.

\subsection{Locating the simplex and choosing its orientation}
Abbreviate $s_k=s_k(r)$ and write
\[
 \sigma=\sqrt{1-r^2},\quad G=\Gamma(\alpha),\quad L=\log k,\quad
 d=\tail^{-1}(1/k),\quad c_k=\frac{e^{\beta d^2}}{k\sigma},
                  \quad s_k\sim c_kG^2 .
\]
Let $\varphi_\sigma$ be the density of $N(0,\sigma^2)$. For
$A\in\mathcal E$ adjoin an independent standard normal $Z_0$ and set
\[
 X_i=\langle AP e_i,W\rangle+Z_0/\sqrt k,\qquad
 Z=P_{(AV)^\perp}W,\qquad I=\argmax_i X_i .
\]
Then $X_i$ are independent standard normals independent of $Z$.
In the coordinates $(X,Z)$ the rule ignores the common mean.
Write $C_i=\ind_{\{I=i\}}$, $D_i=f_i-C_i$ and $e=1-\E f_I$.

\begin{lemma}\label{lem:neutral_align}
As $k\to\infty$, $\limsup S_r(f)/s_k\le1$. If the ratio tends to
one, then for all large $k$ one can choose $A\in\mathcal E$ so that
$e\to0$ and
\begin{equation}\label{eq:neutral_alignment}
 \E[D_i\varphi_\sigma(d-rX_i)Z]=z_*,\qquad
 \E[D_i\varphi_\sigma(d-rX_i)X_j]=m_*\quad(i\ne j)
\end{equation}
for a common vector $z_*$ and scalar $m_*$.
\end{lemma}

\begin{proof}
Put $\eps=1/k$, $J=J_r(\eps)$, $a_k=\sqrt{S_r(f)/(kJ)}\le1$
and $R_i=\eps T_rf_i/(\alpha Ja_k)$. All cell energies equal
$Ja_k^2$ by transitivity. Along any subsequence with $a_k\to a_*>0$,
Theorem~\ref{thm:tail} and \eqref{eq:normal} give a further subsequence
and $b\in[0,1]$ with $k\PP(R_i>v)\to b v^{-q}$ for $v>0$.
Theorem~\ref{thm:union} bounds the upper limit of
$\PP(\max_i R_i>v)$ by $1-e^{-b v^{-q}}$. Integrate using
\eqref{eq:weak} for the upper tail. For $B$ drawn from $f(W)$,
\[
 a_*/\alpha=\lim\E R_B\le\limsup\E\max_i R_i\le b^\beta G\le G.
\]
Since $s_k/(kJ)\to\alpha^2G^2$, this proves the bound. Equality
in the limit requires $b=1$ and $\E(\max_i R_i-R_B)\to0$.

Assume this equality. The tail convergence is locally uniform on
$(0,\infty)$ by monotonicity. Choose a minimizing direction for
label one at level one as in Lemma~\ref{lem:projectionfit}, and
transport it to every other label. Each transported direction is
a minimizer by equivariance. By \eqref{eq:directionevents} at
$v=1$ the common error is $o(\eps)$. In particular all images of
the first direction under its label stabilizer give half-spaces
differing in measure by $o(\eps)$. Their normals are uniformly
within $o(1/d)$ of one another by Lemma~\ref{lem:directionres},
since $d\sim D$. Normalize their Haar average and transport this
stabilizer-fixed vector to obtain $U_g u_i=u_{gi}$. Each new
direction differs from the chosen minimizer by $o(1/d)$, so at
each fixed mass $\eps v^{-q}$ the change costs $o(\eps)$ per
label by the same lemma. Thus \eqref{eq:directionevents} gives
\begin{equation}\label{eq:neutral_projections}
 \sum_i\PP\big(\{R_i>v\}\triangle
         \{(k\tail(u_i\cdot W))^{-\beta}>v\}\big)\to0\qquad(v>0).
\end{equation}

The common off-diagonal Gram entry $\rho_k$ satisfies
$\rho_k\ge-1/(k-1)$. In fact $d^2|\rho_k|\to0$.
The maximum of the projected power scores in
\eqref{eq:neutral_projections} has mean tending to $G$. Indeed the
two maxima have tails differing by $o(1)$ at each fixed $v>0$.
Integrate first on compact intervals, using the union bound $v^{-q}$
for the projected scores and \eqref{eq:weak} for the $R_i$ to
control the upper tails. For $\rho_k\ge0$ the projections have the law
of $\sqrt{\rho_k}N+\sqrt{1-\rho_k}N_i$ with independent standard
normals. If $d^2\rho_k\to a\in(0,\infty)$, their maximum minus
$d$, multiplied by $d$, tends to $-\log E+\sqrt a N-a/2$, with
$E$ an independent unit exponential, by the independent maximum
law. Mills' estimate gives limiting mean power score
$G e^{-\beta(1-\beta)a/2}<G$. If $d^2\rho_k\to\infty$, the
scaled maximum tends to $-\infty$ in probability by the same
representation, giving limiting mean zero. This proves the claim.

With $\bar u=k^{-1}\sum_i u_i$ set $AP e_i=(u_i-\bar u)/\sqrt{1-\rho_k}$.
The Gram matrix is $P$, so $A\in\mathcal E$. Since
$|\bar u|^2=(1+(k-1)\rho_k)/k$, $X_i-u_i\cdot W=o(1/d)$ in $L^2$.
By Lemma~\ref{lem:directionres} in the enlarged Gaussian space of
$(W,Z_0)$, \eqref{eq:neutral_projections} holds with $X_i$ in place of
$u_i\cdot W$. The largest two independent power scores have a strictly
positive limiting gap by the uniform order statistics limit. Apply
\eqref{eq:neutral_projections} on a fine finite grid in a compact
positive interval containing both with arbitrarily high probability.
Then $\E(\max_i R_i-R_B)\to0$ gives $\PP(B\ne I)\to0$.

Put $w(x)=\tail((d-rx)/\sigma)$ and minimize over the nonempty compact
set $\mathcal E$ the continuous objective
\[
                 \E\left[w(\max_i X_i)-\sum_i f_i w(X_i)\right].
\]
At $x=\tail^{-1}(t/k)$ we have $w(x)/c_k\to t^{-\beta}/\alpha$
locally uniformly for $t>0$ by Mills' estimate. Also
$w(\max_i X_i)/c_k$ is uniformly integrable. Above the threshold
$\tail^{-1}(a/k)$ its expectation is at most
$k\PP(X_1>\tail^{-1}(a/k),Y_1>d)/c_k\to a^\alpha/\alpha^2$
for a correlated copy $Y_1$, by \eqref{eq:copula}. Thus the initial
choice gives objective $o(c_k)$. The gap between the largest two
$w(X_i)$ divided by $c_k$ has a strictly positive limit in law,
so every minimizer still has $e\to0$.

At a minimizer let $z_i,M_{ij}$ denote the two moments on the left
of \eqref{eq:neutral_alignment}. The vectors $z_i$ transform
equivariantly. Unless they coincide, their centered Gram matrix
is a positive multiple of $P$. Thus $z_i-\bar z$ is a common
positive multiple of $A'P e_i$ for an isometric intertwiner into
$(AV)^\perp$. Varying $A$ along $A\cos t+A'\sin t$ gives derivative
$-r\sum_i z_i\cdot A'P e_i<0$, a contradiction. Differentiation is
valid because ties have probability zero and $w'$ is bounded.

There may also be rotations within $AV$. The matrix $M$ commutes
with the group, so $R=M-M^\top$ is skew-symmetric with constant,
hence zero, row sums. Varying $A$ along $A\exp(-tR)|_V$ gives
score derivative $RX$ and objective derivative
$-r\sum_{i,j}M_{ij}R_{ij}=-r\|R\|_{\HH}^2/2$. Hence $M$ is
symmetric, so all its off-diagonal entries agree. This proves
\eqref{eq:neutral_alignment}.
\end{proof}

\subsection{The cost of changing a winner}
Write $Y=rX+\sigma N$ for the second score vector with independent
standard Gaussian $N$, and let
\[
 h_j(X)=\PP(\argmax_l Y_l=j\mid X),\qquad
 \ell=\E\sum_{j\ne I} f_j(h_I-h_j),\qquad
 Q=\sum_i\|T_{\sqrt r}D_i\|_2^2 .
\]
The operators on the rule include $Z$, while $h_j=T_r C_j$
depends only on $X$. The linear term in the expansion of $S_r(f)$
about $C_A$ is $2\E\sum_i D_i h_i=-2\ell$. Thus
$s_k-S_r(f)=2\ell-Q$. We will show that the quadratic term can
recover at most a fraction $r+o(1)$ of the linear loss.

\begin{lemma}\label{lem:neutral_local}
If $e\to0$ and \eqref{eq:neutral_alignment} holds as $k\to\infty$, then
\begin{equation}\label{eq:neutral_local}
                  \ell\ge c_r' s_k e^2,\qquad
                  Q\le(2r+o(1))\ell .
\end{equation}
\end{lemma}

\noindent\emph{Proof of the first bound and reduction of the second.}
The disagreement $e$ may decay faster than every inverse power of $k$.
We start with two gap bounds to handle such small changes.
Put $M=X_I$, $\theta_j=\min(1,d(M-X_j))$ and
$\lambda_0=r/\sigma^2$. Exchanging $Y_I$ and $Y_j$ in the
conditional density gives
\begin{equation}\label{eq:neutral_swap}
 h_I-h_j=\E\left[\ind_{\{\argmax_l Y_l=I\}}
   \big(1-e^{-\lambda_0(M-X_j)(Y_I-Y_j)}\big)\mid X\right].
\end{equation}
The same formula for any two ordered scores shows that the closest
competitor in $h$ is the second largest in $X$. On
$N_I\ge d$, $N_j\le0$ and $N_l\le d$ for $l\ne I,j$, the winning
margin over $j$ is at least $\sigma d$. This event has conditional
probability at least $c/k$, so
\begin{equation}\label{eq:neutral_universal}
                       h_I-h_j\ge c_r\theta_j/k .
\end{equation}

A stronger bound holds at typical inputs. Put $t=k\tail(M)$,
$x=\tail^{-1}(t/k)$. For any fixed $A>0$ and $0<t\le A L$, given
$I,M=x$, outside an event of probability $O_{A,B}(k^{-B})$ for
every $B>0$, simultaneously for all $j\ne I$ we have
\begin{equation}\label{eq:neutral_typical}
              h_I-h_j\ge c_{r,A}s_k(1+t)^{-\beta}\theta_j .
\end{equation}
The exceptional probability bound remains valid after fixing one
further coordinate at any value at most $x$. We need this uniformity
to bound the probability of an exceptional input with two nearly
tied scores.

Indeed the other coordinates are independent normals truncated at
$x$. Choose $v_0=(1+\eta)d$ with $0<\eta<1/r-1$. If $x\le v_0$,
put $p_l=w(X_l)$ for $l\ne I$, where $w(y)=\tail((d-ry)/\sigma)$
as in the alignment proof. Each is bounded by
$k^{-b+o(1)}$, where $b=(1-r(1+\eta))^2/\sigma^2>0$. For an
unfixed coordinate the conditional mean equals
\[
 \frac1{\Phi(x)}\int_{-\infty}^x w(y)\varphi(y)\dd y
 \le\frac1{\Phi(v_0)}\int_{-\infty}^{v_0}w(y)\varphi(y)\dd y
 \le\frac1{k\Phi(v_0)},
\]
since $w$ is increasing and $\E w(X_l)=1/k$ before truncation.
Even with one coordinate
fixed, the sum of means is at most $1+o(1)$ and the sum of variances
is $O(k^{-b+o(1)})$. Bernstein's inequality bounds the probability
of $\sum_{l\ne I}p_l>1.5$ by $\exp(-k^{b+o(1)})$. Otherwise
$\prod_{l\ne I}(1-p_l)\ge\exp(-(1+o(1))\sum_{l\ne I}p_l)>1/10$.
In \eqref{eq:neutral_swap} take $Y_I\ge d$,
$Y_j\le rX_j$ and the rest at most $d$. This gives the lower bound
$c_r w(x)\theta_j$ as $d-rv_0$ is a positive multiple of $d$.
For $1\le t\le AL$, Mills' estimate gives
\[
 x=d-(\log t)/d+O_A((1+\log^2 L)/d^3),\qquad
 w(x)\asymp_{r,A} s_k t^{-\beta}.
\]
For $t\le1$ use monotonicity at $t=1$.

If $x>v_0$, with the same exceptional probability at most
$\lfloor\sqrt L\rfloor$ other coordinates exceed $v_0$. Indeed the
binomial mean before fixing a coordinate is at most
$2k\tail(v_0)=k^{-c+o(1)}$ for $c>0$. A union bound over subsets of
size $\lfloor\sqrt L\rfloor$ costs at most this mean to that power,
and fixing adds at most one to the count.
Conditional on their indices the lower coordinates obey the preceding
product bound. Take $Y_I\ge\max(d,rx+\sigma)$ and $Y_j\le rX_j$.
For $l\ne I,j$ require $Y_l\le rx$ if $X_l>v_0$ and $Y_l\le d$
otherwise.
The margin over $j$ is at least $\sigma$, so \eqref{eq:neutral_swap}
gives a lower bound
\[
 c_r 2^{-\sqrt L}\tail(\max(1,(d-rv_0)/\sigma))\,\theta_j/d
                          = k^{-b+o(1)}\theta_j .
\]
Since $b<\delta$, this proves \eqref{eq:neutral_typical}.

Let $J_2$ index the second largest score. We claim
\begin{equation}\label{eq:neutral_gap}
          \PP(h_I-h_{J_2}\le u s_k)\le C_r u\qquad(u>0).
\end{equation}
For $0<v<1$ the conditional probability of $\theta_{J_2}\le v$
given $I,M=x$ is at most
$(k-1)(\Phi(x)-\Phi(x-v/d))/\Phi(x)$.
For $t\le AL$ this is $O_A((1+t)v)$, by the bound
$\varphi(d-1/d)$ if $x\ge d$ and Mills' estimate otherwise.
For $t>AL$ it is $O(k(1+|x|)v)$ by the lower tail Mills bound.
Both latter bounds continue to hold for $v\ge1$. Integrate using
the density $(1-t/k)^{k-1}\le e^{-t/2}$ on $(0,k)$.
On the good set in \eqref{eq:neutral_typical} take
$v=C_{r,A}u(1+t)^\beta$. On its exceptional set $\mathcal A$ take
$v=C_r k s_k u$ by \eqref{eq:neutral_universal}. When $v<1$ and
$I=i$, conditioning first on each competing score gives
\[
 \PP(\mathcal A,\theta_{J_2}\le v\mid I=i,M=x)
 \le\sum_{j\ne i}\int_{x-v/d}^{x}
       O_A(k^{-5})\frac{\varphi(y)}{\Phi(x)}\dd y
 \le C_A k^{-5}(1+t)v .
\]
For $v\ge1$ the exceptional probability alone is $O_A(k^{-5}v)$.
In particular even the exceptional contribution is proportional to
$u$, however small $u$ may be. Finally on $t>AL$
use the universal bound again. Here
$\E[(1+|M|)\ind_{\{t>AL\}}]=O((1+d)e^{-AL/2})$ by
Cauchy--Schwarz, $\E M^2=O(1+d^2)$ and $\PP(t>AL)\le e^{-AL}$.
Taking $A=10$ proves \eqref{eq:neutral_gap}.

If $e=0$ both estimates are immediate. Otherwise apply
\eqref{eq:neutral_gap} with $u=e/(2C_r)$ to the mass
$1-f_I\in[0,1]$. At least $e/2$ of this mass sees a gap of at least
$us_k$, proving the first inequality of \eqref{eq:neutral_local}.
Conversely, by transitivity the removed mass $C_i(1-f_i)$ has mean
$e/k$ for each label. Cauchy--Schwarz after smoothing both factors
by $T_{\sqrt r}$ and \eqref{eq:borell} give
\[
 \ell\le \sum_i\E[C_i(1-f_i)T_r C_i]
       \le\sqrt{s_k k J_r(e/k)}=O_r(s_k e^\alpha)=o(s_k).
\]
Call the mass $f_j$ moved from $I$ to $j$ far if $d(M-X_j)>1$.
Let $e_F$ be its total mean and $D^F$ its signed change vector.
Both additions and removals have mean $e_F/k$ per label. Hence
\begin{equation}\label{eq:neutral_far}
 \|T_{\sqrt r}D^F\|_2^2\le4kJ_r(e_F/k)
                  \le C_r s_k e_F^{1+\delta}=o(\ell).
\end{equation}
For the last step, if $e_F\ge k^{-B}$, restrict
\eqref{eq:neutral_typical} to $t\le\log(4/e_F)$, losing at most
$e_F/4$ in the tail and $o(e_F)$ exceptionally. Thus
$\ell\ge c_{r,B}s_k e_F(1+\log(1/e_F))^{-\beta}$.
If $0<e_F<k^{-B}$ use $\ell\ge c_r e_F/k$ and take $B>3/\delta$.
Zero far mass requires no estimate.

\subsection{A test on a pair of competing coordinates}
It remains to bound $Q$ when $Q>0$.
Put $c=\sqrt r$ and
\[
 \psi_i=T_cD_i/\sqrt Q,\quad H_i=T_c\psi_i,\quad
 b_{ij}=\frac{G(H_j-H_i)}{\sqrt{s_k}},\quad
 g_{ij}=\frac{G(h_i-h_j)}{s_k},\quad m_0=G\ell/s_k.
\]
The $\psi_i$ have squared norms $1/k$ by transitivity. Consequently
\[
 \sqrt Q=\langle D,H\rangle=\E\sum_{j\ne I} f_j(H_j-H_I),\qquad
 |\langle D^F,H\rangle|\le\|T_c D^F\|_2=o(\sqrt\ell)
\]
by \eqref{eq:neutral_far}. For the remaining changes use
$f_j b_{Ij}\le\lambda f_j g_{Ij}+(b_{Ij}-\lambda g_{Ij})_+$.
Since $g_{Ij}\ge0$, the first term may be summed over all changes.
For $\lambda>0$ put
\[
 R_{k,\lambda}=\E\sum_{i\ne j}
   \ind_{\{I=i,\ d(X_i-X_j)\le1\}}(b_{ij}-\lambda g_{ij})_+ .
\]
We have proved
\begin{equation}\label{eq:neutral_test}
 \frac{G\sqrt Q}{\sqrt{s_k}}\le o(\sqrt{m_0})+\lambda m_0+ R_{k,\lambda},
\end{equation}
where the error comes entirely from the far changes and is independent
of $\lambda$. To balance the last two terms we need to choose
$\lambda$ on a scale that depends on the rule.

\begin{lemma}[Uniform estimate near a tie]\label{lem:neutral_uniform}
Fix $0<r<1$. For every sequence of rules and embeddings satisfying
the hypotheses of Lemma~\ref{lem:neutral_local} with $Q>0$, and
every sequence $L_k\to\infty$,
\begin{equation}\label{eq:neutral_uniform}
 \limsup_{k\to\infty}\ \sup_{\lambda\ge L_k}
                         \lambda R_{k,\lambda}\le\frac{Gr}{2}.
\end{equation}
\end{lemma}

\noindent\emph{Proof.} It suffices to prove the bound along every
sequence $k,\lambda\to\infty$. Indeed a violation of
\eqref{eq:neutral_uniform} would give a subsequence and a choice of
$\lambda\ge L_k$ on which the bound fails by a fixed amount.
We first separate the smoothing in one coordinate from that in
the others to control the effect of the competing score on $b_{ij}$.

Let $K_c$ be the one-coordinate Mehler kernel relative to $\gamma$.
Here $\gamma$ denotes standard normal measure. The semigroup property
gives, with $N(x)=\|K_c(x,\cdot)\|_2$,
\[
 N(x)=\sigma^{-1/2}e^{\beta x^2/2},\qquad
 \frac{\langle K_c(x,\cdot),K_c(y,\cdot)\rangle}{N(x)N(y)}
                 =\exp(-r(x-y)^2/(2\sigma^2)).
\]
Write $W_{-i}$ for all variables except $X_i$, including $Z$.
Define functions of these variables by
\[
 F_i(x)=\frac{\sqrt k}{N(x)}
       \int K_c(x,u)\psi_i(u,W_{-i})\dd\gamma(u),\qquad
 V_i(x)=T_c^{(-i)} F_i(x).
\]
Then $\|F_i(x)\|_2\le1$, $\|F_i(x)-F_i(y)\|_2\le C_r|x-y|$ and
$H_i|_{X_i=x}=N(x)V_i(x)/\sqrt k$.

Fix $c<a<1$ and set $p=1+a^{-2}>2$, $\beta'=a^2/(1+a^2)<1/2$.
Write $\E_j$ for averaging only $X_j$. Uniformly for $i\ne j$,
\begin{equation}\label{eq:neutral_remove}
 \big\|V_i(x)|_{X_j=y}-\E_j V_i(x)\big\|_p
      \le C k^{-1/2}e^{\beta' y^2/2},\qquad
                     \|\E_j V_i(x)\|_p\le1 .
\end{equation}
Indeed $T_{c/a}^{(-i)}F_i(x)$ has bounded squared gradient integral
by its Hermite expansion. The stabilizer of $i$ acts orthogonally
on $Z$ and preserves this function. Thus the squared integrals of
the $X_j$ derivatives agree within each orbit on $j\ne i$.
Each orbit has size at least $(k-1)/2$, so each integral is
$O(1/k)$.
One-coordinate Poincar\'e gives an $O(k^{-1/2})$ bound in $L^2$
after subtracting the $X_j$ mean. Apply the remaining $T_a$ in
coordinate $j$ using its kernel norm at $y$, and in the other
coordinates by $L^2$ to $L^p$ hypercontractivity. This proves
\eqref{eq:neutral_remove} even when the rule couples $Z$ to all
the scores.

Write $\E_{ij}$ for averaging uniformly over ordered pairs of
distinct labels. In the sum defining $R_{k,\lambda}$, multiply
this average by $k(k-1)$. For $0<t<k$ and $0<v\le1$ use
\[
 X_i=x=\tail^{-1}(t/k),\qquad X_j=y=x-v/d,\qquad
 \mathcal B_x=\{X_l\le x:\ l\ne i,j\}.
\]
The integration measure after multiplication is
$(k-1)\varphi(y)\dd t\dd v/d$ with the remaining expectation
restricted to $\mathcal B_x$. As $v\to0$ and $k\to\infty$,
uniformly for $t$ in compact positive intervals, the density tends
to $t$ and $N(x)/\sqrt k,\ N(y)/\sqrt k\sim\sqrt{s_k}t^{-\beta}/G$.
The first bound in \eqref{eq:neutral_remove} is $o(1)$ there.
Together with the Lipschitz estimate on $F_i$ this gives
\begin{equation}\label{eq:neutral_limit_test}
 b_{ij}|_{x,y}=t^{-\beta}B_{ij}+o_{L^2}(1),\qquad
 B_{ij}=\E_i V_j(d)-\E_j V_i(d).
\end{equation}
In particular $B_{ij}$ is independent of the two integration
variables.

Here the alignment of the embedded simplex gives a strict improvement.
Regard $V_i(d)$ as a function on the full space constant in $X_i$.
The constant coefficients coincide by transitivity. For $U=Z$
or $U=X_l$ with $l\ne i$, use $H_i=T_rD_i/\sqrt Q$ and regress on
the other endpoint to obtain
\[
 \E[UV_i(d)]=\frac{r\sqrt k}{N(d)\sqrt Q\,\varphi(d)}
                  \E[D_i\varphi_\sigma(d-rX_i)U] .
\]
Indeed the density in the fixed coordinate gives the ratio of the
two normal densities, and regression on the remaining coordinates
gives $r$. By \eqref{eq:neutral_alignment} the coefficient vector on
$Z$ is common to all $i$, and all coefficients on $X_l$, $l\ne i$,
coincide, of modulus at most $1/\sqrt{k-1}$. Thus the difference
of any two linear parts tends to zero in norm. The part of degree
at least two has squared norm at most $c^4=r^2$. The Gram matrix
of these parts has constant off-diagonal entry, at least
$-r^2/(k-1)$ by positivity. Averaging over $X_i,X_j$ is a contraction,
so $\|B_{ij}\|_2^2\le\|V_j(d)-V_i(d)\|_2^2\le2r^2+o(1)$.
The two orientations need not be in the same orbit. Since
$B_{ji}=-B_{ij}$ on the same space, we nevertheless have
\begin{equation}\label{eq:neutral_second}
       \E_{ij}\E[(B_{ij})_+^2]=\tfrac12\E_{ij}\|B_{ij}\|_2^2
                                          \le r^2+o(1).
\end{equation}

\subsection{The integral near a tie}
Put $z=\lambda v$, so $y=x-z/(\lambda d)$.
The factor $\lambda$ cancels the Jacobian
$\dd v/\dd z$. Thus $\lambda R_{k,\lambda}$ is the integral over
$0<t<k$, $0<z\le\lambda$ of
\[
 \mathcal I_{k,\lambda}(t,z)=
 \frac{(k-1)\varphi(y)}d\,\E_{ij}\E\!\left[
   \ind_{\mathcal B_x}(b_{ij}-\lambda g_{ij})_+
                             \mid X_i=x,X_j=y\right].
\]
The other scores determine the size of the winning advantage
$g_{ij}$ and restrict the test $b_{ij}$ to $\mathcal B_x$.
We treat these effects separately.

For fixed $t,z>0$, conditionally on $\mathcal B_x$ with $x,y$ fixed,
\begin{equation}\label{eq:neutral_slope}
       \lambda g_{ij}\ge(\beta-o_{\PP}(1))t^{-\beta}z .
\end{equation}
Indeed, \eqref{eq:neutral_swap} expresses $h_i-h_j$ as
\[
 \int_\R\varphi_\sigma(u-rx)
  \prod_{l\ne i,j}\Phi((u-rX_l)/\sigma)
  \int_{-\infty}^u \varphi_\sigma(w-ry)
       (1-e^{-r v(u-w)/(\sigma^2d)})\dd w\dd u .
\]
Restrict $h=k\tail(u)$ to a compact positive interval. Then
$\varphi_\sigma(u-rx)|\dd u|=(1+o(1))c_k t^{-\beta}h^{-\beta}\dd h$
by the normal density ratio. The product tends to $e^{-h}$ in
probability locally uniformly. In fact under truncation at $x$,
each failure probability is uniformly $o(1)$, and their sum has
mean tending to $h$ since $k\PP(X_l>x,Y_l>u)=o(1)$ by the bivariate
tail estimate. Independence gives vanishing variance and a monotone
grid gives uniformity. On $|w-ry|\le\sqrt d$ the conditional normal
mass tends to one and $(u-w)/d\to1-r$ uniformly. In particular $w<u$
there for large $k$ and
\[
 \frac{1-e^{-rv(u-w)/(\sigma^2 d)}}{v}
         =\frac{r(u-w)}{\sigma^2d}+O_r(v)\longrightarrow\beta .
\]
All other contributions are nonnegative. Thus on any fixed interval
$0<a_1<a_2<\infty$ of $h$ we get
\[
 \frac{h_i-h_j}{v c_k}\ge
    \beta t^{-\beta}\int_{a_1}^{a_2}h^{-\beta}e^{-h}\dd h-o_{\PP}(1).
\]
Letting the interval expand gives \eqref{eq:neutral_slope}, since
$\int_0^\infty h^{-\beta}e^{-h}\dd h=G$ and $s_k\sim c_k G^2$.
Dividing by $v$ before passing to the limit avoids an additive error
that could exceed the advantage itself.

For fixed $t$ and any functions $F$ of the remaining coordinates
with bounded $L^2$ norms and bounded gradient $L^2$ norms,
\[
               \E[\ind_{\mathcal B_x}F]=e^{-t}\E F+o(1).
\]
Indeed $\PP(\mathcal B_x)\to e^{-t}$ and
$\langle\ind_{\mathcal B_x},T_\rho\ind_{\mathcal B_x}\rangle\to e^{-2t}$
for fixed $0<\rho<1$, since a simultaneous upper tail in one pair
is $o(1/k)$. Each fixed positive Hermite degree of this indicator
therefore tends to zero in norm. The squared norm above degree $n$
of $F$ is at most $\|\nabla F\|_2^2/(n+1)$, proving the assertion.
Apply it to $(B_{ij}-\beta z)_+$, whose gradient bound follows from
the fixed smoothing $T_c$ and the Lipschitz positive part.

To combine these estimates, first replace $b_{ij}$ by
$t^{-\beta}B_{ij}$ using \eqref{eq:neutral_limit_test} and the
Lipschitz property of the positive part. With $x,y$ fixed the error
from using $\beta t^{-\beta}z$ as a lower bound for $\lambda g_{ij}$
is at most
\[
 \E[\ind_{\mathcal B_x}(\beta t^{-\beta}z-\lambda g_{ij})_+]=o(1)
\]
by \eqref{eq:neutral_slope} and nonnegativity of $g_{ij}$ on
$\mathcal B_x$. Now remove the indicator as above to obtain
\[
 \mathcal I_{k,\lambda}(t,z)\le
 t^{1-\beta}e^{-t}\E_{ij}\E[(B_{ij}-\beta z)_+]+o(1).
\]
Write $J_k(t,z)$ for the main term on the right. Apply dominated
convergence to $(\mathcal I_{k,\lambda}-J_k)_+$, which tends
pointwise to zero and is bounded on each compact positive rectangle
by \eqref{eq:neutral_remove}. We can integrate $J_k$ over the entire quadrant
for each $k$. Using $\int_0^\infty (b-\beta z)_+\dd z=b_+^2/(2\beta)$
and \eqref{eq:neutral_second} gives
\[
       \Gamma(1+\alpha)\frac{\E_{ij}\E[(B_{ij})_+^2]}{2\beta}
           \le \frac{\alpha G}{2\beta}(r^2+o(1))
           =Gr/2+o(1).
\]

\subsection{Uniform removal of the cutoffs}
To prove \eqref{eq:neutral_uniform} we verify that no contribution is lost
outside compact rectangles, even if $\lambda$ grows arbitrarily fast.
For $0<v\le1$ the density and \eqref{eq:neutral_remove} give
\begin{align*}
 (k-1)\varphi(y)/d&\le D_0(x):=C k\varphi(x)e^{|x|/d}/d,\\
 \|b_{ij}|_{x,y}\|_p&\le M_0(x):=
  C e^{\beta(x^2-d^2)/2+C|x|/d}
       \big(1+k^{-1/2}e^{\beta' x^2/2+C|x|/d}\big).
\end{align*}
Put $\xi=1-2/p>0$. For fixed $t$ and a fixed ordered pair,
use the law of the remaining coordinates with $X_i=x,X_j=y$ fixed.
Suppose that for each $v\in(0,1]$ an event contained in $\mathcal B_x$
has probability at most $P$ and on it $g_{ij}\ge h v$, for common
$P$ and $h>0$. Its contribution after integration in $z$ is at most
\begin{equation}\label{eq:neutral_envelope}
                  C_p D_0(x)M_0(x)^2 P^\xi/h .
\end{equation}
Indeed the positive part expectation on the event is bounded by
$\min(M_0 P^{1-1/p},M_0^p/(hz)^{p-1})$ by H\"older and the moment
bound. Split the integral at $z=M_0 P^{-1/p}/h$ for $P>0$.
Integrating to infinity gives \eqref{eq:neutral_envelope} since $p>2$.

We can always take $h=c_r/(ks_k)$ by \eqref{eq:neutral_universal}. For
$t\le AL$ we can take $h=c_{r,A}(1+t)^{-\beta}$ on the good set
of \eqref{eq:neutral_typical}, whose exceptional estimate holds
even with $X_j$ fixed. Also $\PP(\mathcal B_x)\le e^{-t/2}$ for
$k\ge4$. Since $\beta+\beta'<1$ and $|\dd t|=k\varphi(x)\dd x$
in the change of orientation,
$\int_0^k D_0(x)M_0(x)^2\dd t\le Ck^2$ by Gaussian integration.
The exceptional contribution with $t\le AL$ is therefore
$O_{A,B}(k^{3-B\xi})$ by \eqref{eq:neutral_envelope} with the
universal slope and $P=O_{A,B}(k^{-B})$. Take $B>3/\xi$. The contribution
from $t>AL$ is at most $Ck^3 e^{-A\xi L/2}=o(1)$ if $A>8/\xi$.

On the good set at $1\le t\le AL$ we have $D_0(x)\le C(1+t)$
and $M_0(x)\le C$. Thus the envelope is dominated by
$C_A(1+t)^{1+\beta}e^{-\xi t/2}$. For $0<t<1$ put $x=d+u/d$,
$u\ge0$. Using $k\varphi(d)/d=O(1)$ and
$k^{-1}e^{\beta' d^2}=O(1)$ gives
\[
 D_0(x)M_0(x)^2|\dd t|\le
 C e^{-(1-\beta-\beta')(2u+u^2/d^2)+Cu/d^2}\dd u .
\]
This has an integrable exponential majorant for large $k$, and at
fixed $u$ we have $t\to e^{-u}$. Finally on a compact positive
$t$-interval the good set bound before integration in $z$ is
$C\min(1,z^{1-p})$. Thus, extending $\mathcal I_{k,\lambda}$ by zero
outside its domain, we have
\[
 \lim_{R\to\infty}\limsup_{k\to\infty}
 \int_{(0,\infty)^2\setminus[1/R,R]^2}
                     \mathcal I_{k,\lambda}(t,z)\dd t\dd z=0
\]
along the chosen sequence. On each square the integral is bounded
by the integral of $J_k$ plus $o(1)$. This proves
\eqref{eq:neutral_uniform}.\hfill$\square$

\begin{proof}[Completion of the proof of Lemma~\ref{lem:neutral_local}]
Since $0<m_0=G\ell/s_k\to0$ on the subsequence with $Q>0$, take
$\lambda=L_k=\sqrt{Gr/(2m_0)}$. Equations
\eqref{eq:neutral_test} and \eqref{eq:neutral_uniform} give
\[
 \frac{G\sqrt Q}{\sqrt{s_k}}
 \le o(\sqrt{m_0})+\lambda m_0+\frac{Gr/2+o(1)}{\lambda}
 =(\sqrt{2Gr}+o(1))\sqrt{m_0}.
\]
Squaring gives $Q\le(2r+o(1))\ell$.
\end{proof}

\begin{remark}[Sharpness of the local coefficient]
The factor $2r$ is attained in the limit. To see the role of
degree two, let $S_k$ act simultaneously on $V$ and on a second
block $Z\in\R^k$. Put $C(x)=e_{\argmax_i x_i}$ and take
$f=C(X+\eta b)$ with $b_i=(Z_i^2-1)/\sqrt2$. This perturbation
satisfies \eqref{eq:neutral_alignment} by parity and permutation
symmetry. For fixed $k$ write
\[
 F(u,v)=\E\langle C(X+u),C(Y+v)\rangle,\qquad
 \kappa=\sum_i\partial_{u_i}\partial_{v_i}F(0,0).
\]
All derivatives of $F$ are bounded by Gaussian convolution.
Indeed, set $U_u=T_{\sqrt r}(C(\cdot+u))$. Then
$F(u,v)=\langle U_u,U_v\rangle$ in Gaussian $L^2$, so
$\kappa=\sum_i\|\partial_{u_i}U_0\|_2^2>0$. For positivity, the
derivative in $u_1$ of the mean of the first component at zero is
$(k-1)\int_{\R}\varphi^2\Phi^{k-2}>0$.
For $b'$ from the correlated copy of $Z$, Taylor expansion gives
\[
 Q=\E[F(\eta b,\eta b')-F(\eta b,0)-F(0,\eta b')+F(0,0)]
       =\eta^2 r^2\kappa+O_{k,r}(\eta^3)
\]
because $\E[b_i b_j']=r^2\ind_{\{i=j\}}$. The term of order two
in $\ell=F(0,0)-\E F(\eta b,0)$ depends only on the
covariance of $b$. Replacing $b$ by $Z$ leaves this term unchanged,
replaces $r^2$ by $r$ in $Q$, and gives $2\ell=Q$ exactly since
the resulting partition is a rotated simplex. Thus for the original
perturbation $Q/\ell\to2r$ as $\eta\downarrow0$. Choosing $\eta$
sufficiently small for each $k$ gives the claim with $e\to0$.
\end{remark}

\begin{proof}[Proof of Theorem~\ref{thm:neutral}]
If the uniform inequality fails, choose $k\to\infty$ and rules of
positive distance such that $(1-S_r(f)/s_k)/d_{\mathcal G}(f)^2$
has upper limit at most
zero. By Lemma~\ref{lem:neutral_align} we must have
$S_r(f)/s_k\to1$ and can choose aligned embeddings. Expanding about
$C_A$ gives exactly
\[
 s_k-S_r(f)=2\ell-Q\ge(2-2r-o(1))\ell
                \ge c_r'' s_k d_{\mathcal G}(f)^2
\]
by Lemma~\ref{lem:neutral_local} and $d_{\mathcal G}(f)\le e$.
This contradiction proves the bound. Compactness of $\mathcal E$
when nonempty and the null set of ties give attainment in the
distance definition. Distance zero therefore means the rule equals
one of the stated partitions almost surely.

For sharpness fix any sufficiently large $k$ and take the full
permutation group acting on $V$. The only isometric intertwiners are
$\pm I_V$. Elect the largest coordinate unless the gap between the
largest two is at most $\eta$, in which case elect the second.
This partition is equivariant. Its distance from the positive
simplex is $\asymp_k\eta$ as $\eta\downarrow0$, since the top gap
of independent normals has density at zero
$k(k-1)\int\varphi(x)^2\Phi(x)^{k-2}\dd x\in(0,\infty)$.
The negative simplex always elects the smallest coordinate.
On the changed set $h_I-h_{J_2}\le C_r\eta$ by
\eqref{eq:neutral_swap} and $1-e^{-u}\le u$ for $u\ge0$,
since $\E[|Y_I-Y_{J_2}|\mid X]\le r\eta+2\sigma$ there.
Thus $s_k-S_r(f)\le2\ell=O_{k,r}(\eta^2)$, as required.
\end{proof}

\chapterhead{IV}{The onset of symmetry breaking}

\section{Uniform estimates for a rare cell}\label{sec:rarepart}
The fixed-correlation limit suppresses the cost of moving a single
label. To see that cost we let $m\to\infty$ and $r\downarrow0$.
In dimensions $n\ge m-1$ the simplex and the optimum both
fall short of $mJ$ by $(2-2\gamma_{\rm E}+o(1))r mJ$
(Theorem~\ref{thm:weakvalue}). To distinguish them we need the
probability that the ordinary maximum falls below a threshold.
The same theorem also describes the loss in smaller dimensions.

\begin{center}\small
\renewcommand{\arraystretch}{1.19}
\begin{tabular}{@{}ll@{}}
\hline
Quantity & Meaning in the small-correlation comparison\\ \hline
$a,\ d=\tail^{-1}(a)$ & Mass of one rare cell and its upper quantile\\
$\eps=1/m,\ J=J_r(\eps)$ & Common mass and the single-cell half-space bound\\
$s=mJ,\ s_m=S_r(C_m)$ & Sum of the bounds and the actual simplex value\\
$L=\log m,\ \ell=\log L$ & Logarithmic scales for the full list\\
$q(z)=\exp(-m\tail(z))$ & Chance of beating a Poisson list of mean $m$\\
$h=T_rq/s,\ c_*$ & Ordinary score and its threshold in \eqref{eq:weakstar}\\
$T_*,\ w_*=\exp(-T_*)$ & Tail coordinate of the threshold and predicted reserved mass\\
\hline
\end{tabular}
\end{center}

The estimates for one cell allow arbitrary relative rates of
$a,r\downarrow0$. For the gain in Section~\ref{sec:masspart}
we take $a=\eps$ and keep $r\ell$ bounded below by a positive
constant. A bounded error in $T_*$ can change $w_*$ by a fixed
factor, so we retain the Gaussian quantile until the last step.
Sections~\ref{sec:singpart} and \ref{sec:curvedpart} specialize to
$k=m-1$ ordinary labels. The comparison there is uniform for
$k^{-2}\le r\le B/\ell$ with $B$ fixed, subject to the narrower
windows specified for the second branch.\par

\subsection{Hypercontractivity as the correlation vanishes}\label{sec:weakhc}

We now let the correlation decrease with the cell mass. How much
can a cell differ from a half-space when its relative loss in
Borell's inequality is of order $r$? On this scale the transverse
coordinates can still carry a nontrivial density. We first locate
that density up to translation.

Here $r\downarrow0$, $\alpha=(1+r)^{-1}$,
$\beta=1-\alpha$ and $S_r(v)=\E v(X)v(Y)$, with $(X,Y)$ a
standard Gaussian pair of correlation $r$ in each coordinate.
All dimensions may vary. For probability measures $P_j,Q_j$, write
$P_j\triangleleft Q_j$ if $Q_j(E_j)\to0$ implies $P_j(E_j)\to0$.
For $P_j\ll Q_j$ this is equivalent to uniform integrability of
$dP_j/dQ_j$ under $Q_j$.

\begin{lemma}\label{lem:drift0}
Let $A\ge0$, $\E A=1$ and $e=1-S_r(A^\alpha)$. If $e=O(r)$
there are translations $b$ such that
\[
              A\,d\gamma\triangleleft N(b,I).
\]
If $e=o(r)$ the total variation distance to such a Gaussian tends
to zero. If each density is invariant under a compact orthogonal
group, the translations may be taken in its fixed space.
\end{lemma}

\begin{proof}
Take jointly Gaussian Brownian motions $B,\widetilde B$ on $[0,1]$ with cross
variation $r I\,dt$, of joint law $P_r$ and marginal law $P$.
On one path let $d\mu=A(B_1)dP$ and
\[
  M_t=\E_P[A(B_1)\mid B_t],\qquad
  U_t=\nabla\log(P^{\rm heat}_{1-t} A)(B_t).
\]
We can first take smooth bounded densities bounded away from zero,
with bounded first two derivatives. Truncation, addition of a
positive constant, Gaussian smoothing and normalization give these
approximants in $L^1$, preserving the symmetries. The defect is
continuous for this approximation by hypercontractivity and
$|a^\alpha-b^\alpha|\le |a-b|^\alpha$. We may make both errors
$o(r^2)$ along any sequence.

Put $Z=1-e$ and let $d\Pi=A(B_1)^\alpha A(\widetilde B_1)^\alpha
dP_r/Z$, with common marginal $\lambda$. The drift of
$M_t(B)^\alpha M_t(\widetilde B)^\alpha$ is the process itself
times $-\alpha\beta |U_t(B)-U_t(\widetilde B)|^2/2$. It dominates
the conditional expectation of its terminal value. Integration gives
\begin{equation}\label{eq:drift0}
  \E_\Pi\|U(B)-U(\widetilde B)\|_{\mathcal H}^2
        \le 2e/(\alpha\beta Z),\qquad
        \mathcal H=L^2([0,1],\R^n).
\end{equation}
The marginal has density $A^\alpha G^\beta/Z$ with respect to $P$,
where $G=(T_r A^\alpha)^{1/\beta}$ on the endpoint and $\int GdP\le1$
by Gaussian hypercontractivity. In particular
\[
  \alpha D(\lambda\Vert\mu)+\beta D(\lambda\Vert G P)=-\log Z.
\]
The second relative entropy is nonnegative even for this subprobability
reference measure. Thus $\int(\sqrt{d\lambda}-\sqrt{d\mu})^2\le C e$,
uniformly as $r\downarrow0$.

For every path event $E$, hypercontractivity gives
$\Pi(E,E)\le\mu(E)^{2\alpha}/Z$. It applies to cylinder functions
by using independent standardized increments, then by approximation.
For any fixed small $\eta>0$, $\mu(E)\le(1+\eta)\lambda(E)+C_\eta e$.
Since $2\alpha\to2$, for $\lambda(E)\le1/2$ we obtain
\[
        \Pi(E,E^c)\ge c\lambda(E)-Ce.
\]
For $|h|\le1$, integrate this inequality over the level sets of
$(h-\operatorname{med}_\lambda h)_+^2$, use the Cauchy--Schwarz
inequality on the difference of squares and repeat for the negative
part. Absorbing half of the second moment gives
\[
  \Var_\lambda h
   \le C\E_\Pi|h(B)-h(\widetilde B)|^2+Ce .
\]
Use $h=\sin(\langle N,QU\rangle/R)$ and the corresponding cosine,
where $Q$ has finite rank and is an orthogonal projection and $N$
is standard Gaussian on its range. Average in $N$ and let $Q$
increase strongly to the identity. The left side after summation
and averaging is the independent $\lambda$-pair average of
$1-\exp(-\|U-U'\|^2/(2R^2))$. By \eqref{eq:drift0} and the
Hellinger estimate, for independent $\mu$-paths,
\begin{equation}\label{eq:drift-tight}
 \E_{\mu\otimes\mu}\min(1,\|U-U'\|^2_{\mathcal H}/R^2)
                        \le C(e/(rR^2)+e).
\end{equation}
To change measure here one may use $\int h\,d\mu\le
2\int h\,d\lambda+2\int(\sqrt{d\lambda}-\sqrt{d\mu})^2$ for
$0\le h\le1$ in each variable.

If $e=O(r)$, choose a deterministic $v\in\mathcal H$ so that
$\|U-v\|\le R_0$ has probability at least $3/4$ for a fixed
sufficiently large $R_0$. Comparing to an independent path in that
ball in \eqref{eq:drift-tight} gives tightness of $\|U-v\|$.
If $e=o(r)$ the same argument permits $R_0=o(1)$ and
$\|U-v\|\to0$ in probability. Group averaging $v$ changes it by
at most $2R_0$, since any two translates of this ball overlap in
measure.

For clarity, let $P_v$ denote Wiener law with deterministic drift
$v$. Stop at time $\tau$ when $\int_0^\tau |U_s-v_s|^2ds$ reaches
$R^2$, stopping at 1 otherwise. By the exponential martingale
formula, $B_t-\int_0^t U_sds$ is Brownian under $\mu$ and
\[
  D(\mu|_{\mathcal F_\tau}\Vert P_v|_{\mathcal F_\tau})
      =\tfrac12\E_\mu\int_0^\tau |U_s-v_s|^2 ds\le R^2/2 .
\]
For a terminal event $E$ the intersection $E\cap\{\tau=1\}$
belongs to $\mathcal F_\tau$. Binary relative entropy gives
\[
 \mu(E)\le\mu(\tau<1)+
            \frac{R^2/2+\log 2}{\log(1/P_v(E))}
                    \qquad (0<P_v(E)<1).
\]
If $P_v(E)\to0$, take $R$ fixed and then let $R\to\infty$.
In the second case take $R=1$. The stopped entropy tends to
zero by bounded convergence in probability. Pinsker's inequality
then controls the stopped laws, including their probabilities of
$\{\tau<1\}$, which both tend to zero. Projecting to
the endpoint proves both assertions with $b=\int_0^1 v_sds$.
\end{proof}

\subsection{Localization of a rare cell at small correlation}\label{sec:weakrare}

Let $a\to0$, $d=\tail^{-1}(a)$, $L=\log(1/a)$ and suppose
$r\downarrow0$, with no relation between these limits. Write $J=J_r(a)$,
$h=\varphi/\tail$, $C_d=e^{\beta d^2}/\sqrt{1-r^2}$.
We use $\gamma$ for standard Gaussian measure in the ambient
dimension. Conditioning on a cell means normalizing its restriction.
We first locate its projection on the scale $d$, then use
Lemma~\ref{lem:drift0} to refine the location to the scale $1/d$.

\begin{theorem}\label{thm:weakrare}
If a set $D$ of mass $a$ satisfies $1-S_r(1_D)/J=O(r)$, there is
a unit vector $v$ for which
\begin{equation}\label{eq:raretight}
               d(v\cdot X-d)\quad\text{is tight given }D.
\end{equation}
The vector can be taken in the fixed space of any compact orthogonal
group preserving $D$. For a defect $o(r)$ one has
$\gamma(D\triangle\{v\cdot X\ge d\})=o(a)$ for a suitable such $v$.
\end{theorem}

\subsubsection{Three uniform estimates}
The density of a correlated scalar pair $(z,z')$ relative to
independent Gaussians is
\begin{equation}\label{eq:rareproduct}
 \begin{gathered}
 C_d\,N(z)N(z')\exp[-r(z-z')^2/(2(1-r^2))],\\
 N(z)=e^{\beta(z^2-d^2)/2}
     =u^{-\beta}(h(d)/h(z))^\beta,\qquad u=\tail(z)/a .
 \end{gathered}
\end{equation}
Consequently
\begin{align}
 J&=a^2 C_d\alpha^{-2}(1+O(r/d^2)),\label{eq:rareJ}\\
 \sqrt{J_r(ap)/J}&\le (1+Cr)p^\alpha\qquad(0\le p\le1),\label{eq:rarep}\\
 \frac\alpha a\int_E N\,d\gamma_1
          &\le e^{Cr(1+\log L)}(\gamma_1(E)/a)^\alpha .
                                                        \label{eq:rareN}
\end{align}
Indeed on $0<u\le1$, $z-d\le|\log u|/d$ and
$0\le\log(h(z)/h(d))\le|\log u|/d^2$ by Mills' inequalities.
Integration of \eqref{eq:rareproduct} proves \eqref{eq:rareJ},
with the error retaining the factor $r$. Replacing $a$ by $ap$
only increases $d$ and $d_{ap}^2-d^2\le2\log(1/p)$, giving
\eqref{eq:rarep}. On each half-line use $h(|z|)\ge h(0)$,
integrate $u^{-\beta}$ from zero and sum the two contributions,
at cost $2^\beta$. This proves \eqref{eq:rareN}.

\subsubsection{A preliminary axis}
Write $z_D=\E[X\mid D]$. We first show that
$|z_D|/h(d)\to1$. For $t=\lambda/h(d)^2<r$ use the common input
$\sqrt t\,G$ in the two correlated vectors and apply Borell's
inequality to the residual pair, of correlation $s=(r-t)/(1-t)$.
Indeed, write each observation as $\sqrt t\,G$ plus $\sqrt{1-t}$
times its residual. Both conditional masses are then $aB$ for
$B=T_{\sqrt t}1_D(G)/a$, giving
\[
       S_r(1_D)/J\le \E J_s(aB)/J ,
\]
with equality for a half-space. For small absolute $\lambda$,
\[
 \|B-1-\sqrt t\,z_D\cdot G\|_4\le C\lambda,\qquad
 \|B-1\|_4\le C\sqrt\lambda .
\]
In fact at $t_0=c/h(d)^2$ the $L^2$ norm of $T_{\sqrt{t_0}}1_D/a$
is bounded by $a^{-t_0/(1+t_0)}$. On degrees at least two, smoothing
to parameter $3t$ costs a factor at most $3t/t_0$, then use
$T_{1/\sqrt3}:L^2\to L^4$. The linear part uses $|z_D|\le h(d)$.
For $F(b)=J_s(ab)/J$ one has $F''(1)\ge c_0>0$ and bounded
first four derivatives on $[1/2,3/2]$, uniformly. This follows from
\eqref{eq:rareJ}, $|s-r|d^2=O(\lambda)$ and
$J_s''(a)=2\sqrt{(1-s)/(1+s)}\,e^{s d^2/(1+s)}$.
Also $F(b)\le1+b^2$ on its domain by scaling the indicator of a
larger half-space and using Borell's inequality for fractional inputs.
Taylor expansion through degree three has remainder at most
$C|b-1|^4$ everywhere. The cubic centered moment is $O(\lambda^2)$
since its purely linear Gaussian term vanishes. Comparing with the
half-space of mass $a$ gives
\[
 1-S_r(1_D)/J\ \ge\ c\lambda(1-|z_D|^2/h(d)^2)-C\lambda^2 .
\]
Take $\lambda=\min(\lambda_0,rh(d)^2/2)$, then send the fixed
$\lambda_0$ to zero. This proves the claim even if $rd^2\to0$.

Use $z=z_D\cdot X/|z_D|$ as first coordinate and $Y$ for the
independent transverse input. Under $D$ we have $z/d\to1$ in
probability by the first moment and
$\E[(z-d)_+\mid D]\le h(d)-d$. This first axis is fixed by the
group.

\subsubsection{Transverse densities and the discarded half-line}
We give an estimate valid for \emph{any} first axis for which
$z/d\to1$ in probability given $D$. Put
\[
 \begin{gathered}
 A(Y)=a^{-1}\int 1_D(z,Y)d\gamma_1(z),\qquad
 A_-(Y)=a^{-1}\int_{z<d/2}1_D(z,Y)d\gamma_1(z),\\
 A_+=A-A_-,\qquad p=\E A_- .
 \end{gathered}
\]
Let $D_-,D_+$ denote the corresponding portions of $D$. In $u$
coordinates, with the integrand zero beyond $1/a$, set
\[
 B_+(Y)=\alpha\int_0^\infty u^{-\beta}1_{D_+}(z(u),Y)\,du,\qquad
 R=A_+^\alpha-B_+\ge0 .
\]
We claim
\begin{align}
 p&=O\big(r/\min(1,rd^2)\big),\label{eq:rarebad}\\
 S_r(1_D)/J&\le S_r(A^\alpha)-\E[R\,T_r A^\alpha]+o(r).
                                                      \label{eq:rarevertical}
\end{align}

For the first estimate split $D_+$ again at $3d/4$, writing $v$
for the relative mass of its lower piece. Both $p,v=o(1)$.
For the cross term of $D_-$ with the upper piece, the exponential
in \eqref{eq:rareproduct} is at most $e^{-c rd^2}$.
Use \eqref{eq:rareN} in the first coordinate, then
hypercontractivity in $Y$. All other terms, grouping the two
pieces of $D_+$ back together for its self term, are bounded by
\eqref{eq:rarep} and Cauchy--Schwarz. Thus, with $H=\min(1,rd^2)$,
\[
  S_r(1_D)/J\le (1+Cr)\{(1-p)^{2\alpha}+p^{2\alpha}
           +2(pv)^\alpha+2(1-c'H)(p(1-p-v))^\alpha\}.
\]
Here $e^{-crd^2+Cr(1+\log L)}\le1-c'H$ for large $d$.
Using $x^\alpha=x+O(r)$ uniformly on $[0,1]$ gives
\eqref{eq:rarebad}.

The integral of $\alpha N1_{D_+}/a$ in $z$ is bounded by
$B_++o_{L^{1/\alpha}}(r)$. Indeed for $z\ge(1-\eta)d$
the excess multiplier $(h(d)/h(z))^\beta-1$ is at most $Cr\eta$
for $0<\eta<1/2$. On $d/2\le z<(1-\eta)d$ it is at most $Cr$
and the mass relative to $a$ tends to zero for fixed $\eta$.
Use the decreasing rearrangement of $u^{-\beta}$ in each fiber.
If $r\log L\to0$, \eqref{eq:rareN} bounds the negative part by
$A_-^\alpha+o_{L^{1/\alpha}}(r)$, since
$p^\alpha(1+\log L)\to0$ by \eqref{eq:rarebad}. Furthermore
\[
        A_-^\alpha+A_+^\alpha=A^\alpha+o_{L^{1/\alpha}}(r).
\]
To see this, divide by $A^\alpha$ where $A>0$. The resulting
excess divided by $r$ is bounded on $0\le A_-/A\le1$ and tends
uniformly to zero at the left endpoint, by differentiation of
$x^\alpha+(1-x)^\alpha$. Under $A\,d\gamma$ the ratio tends to
zero in probability. If instead $r\log L$ is bounded below,
$p=O(r)$ and $rd^2\to\infty$. The terms involving $D_-$ in the
preceding split are then $o(r)$, retaining the factor
$e^{-crd^2+Cr(1+\log L)}$ in the separated term. In both cases
drop the final exponential in \eqref{eq:rareproduct}, use
\eqref{eq:rareJ} and hypercontractivity on the error terms.
The result is at most $S_r(A^\alpha-R)+o(r)$.
Since $0\le R\le A^\alpha$, positivity gives
\eqref{eq:rarevertical}. Subsequence selection covers every
sequence in the stated range.

\subsubsection{Rotating the axis and recovering the fibers}
By \eqref{eq:rarevertical}, $S_r(A^\alpha)=1-O(r)$ and
$\E[R T_r A^\alpha]=O(r)$. In the measure $A\,d\gamma$ the random
variable $T_r A^\alpha/A^\beta$ tends to one in probability.
Its expectation tends to one and its $1/\beta$ moment is at most
one by hypercontractivity. The $L^2$ bound already suffices.
Consequently $R/A^\alpha=O_{\PP}(r)$ in this measure. Given $D$,
\begin{equation}\label{eq:weaklog}
                   \log u-\log A(Y)=O_{\PP}(1).
\end{equation}
Indeed the relative mass with $u<Ae^{-K}$ is at most $e^{-K}$.
For the other tail, if a proportion $s$ of a positive fiber of
$D_+$ lies above $e^K A_+$, its loss relative to $A_+^\alpha$
is at least $\alpha s(1-e^{-\beta K})$. This follows by moving
those points back to the missing part of $[0,A_+]$.
Use $A_+/A\to1$ in $A\,d\gamma$-probability, take $K$ fixed
first, then let $K\to\infty$.

By Lemma~\ref{lem:drift0}, $A\,d\gamma\triangleleft N(b,I)$
for a fixed-space vector $b$ in the transverse space. Therefore
\[
     \log A(Y)=b\cdot Y-|b|^2/2+O_{\PP}(1)
           = |b|^2/2+O_{\PP}(1+|b|)
\]
given $D$. The upper tail of the log likelihood ratio is controlled
by uniform integrability and the lower tail by integration.
By \eqref{eq:weaklog}, $z/d\to1$ and Mills' formula,
$|b|=o(d)$ and
\[
  z^2=d^2-|b|^2-2b\cdot(Y-b)+O_{\PP}(1).
\]
Writing $D_0=\sqrt{d^2-|b|^2}$ gives $z-D_0=o_{\PP}(1)$
and $D_0 z+b\cdot Y=d^2+O_{\PP}(1)$. This proves
\eqref{eq:raretight} for the axis $(D_0,b)/d$.

On this new axis the transverse density $A$ is uniformly integrable.
Indeed on $d(z-d)\ge-K$ the transverse density is bounded by
$C_K$ and the omitted relative mass can be made arbitrarily small.
Estimates \eqref{eq:rarebad}--\eqref{eq:rarevertical} apply again.
If the deficit is $o(r)$, Lemma~\ref{lem:drift0} yields
$A=\exp(b\cdot Y-|b|^2/2)+o_{L^1}(1)$ with $|b|=O(1)$ by
uniform integrability. Also $R/A^\alpha=o_{\PP}(r)$ in $A\,d\gamma$.
If a fraction $s$ of a fiber of $D_+$ lies above $A_+$,
\[
 R/A_+^\alpha\ge 2-(1-s)^\alpha-(1+s)^\alpha\ge c r s^2.
\]
Rearranging the missing and added parts against $A_+$ proves the
first inequality and integration of the second derivative gives
the second. Thus the event differs by $o(a)$ from the fiber rule
$0<u<A(Y)$. The half-space with axis
$(\sqrt{1-|b|^2/d^2},b/d)$ has transverse density within $o(1)$
in $L^1$ of this same exponential. Its transverse law is that of
$(b/d)S+(I-bb^\top/d^2)^{1/2}G$, with $S$ a standard Gaussian
conditioned to exceed $d$ and $G$ an independent standard Gaussian.
Only one coordinate changes, and $S-d=o_{\PP}(1)$. Both rules are
upper intervals in $z$, so the density comparison proves the
last assertion of Theorem~\ref{thm:weakrare}. \qed

\subsection{The quadratic error near a moving threshold}\label{sec:weakkernel}

A perturbation close to a threshold can have a quadratic cost
comparable with its linear loss. We isolate the first Hermite
degree in the transverse coordinates. This is the term that can
be removed by rotating the axis. Let $r\downarrow0$, $d\to\infty$,
$a=\tail(d)$, $J=J_r(a)$, $C_d=e^{\beta d^2}/\sqrt{1-r^2}$.
Write $X=(z,Y)$ with $z$ a standard normal independent of the
remaining coordinates. Define
\[
 v=d(z-d),\qquad
 \psi_z=K_{\sqrt r}(z,\cdot)/\sqrt{C_d}\in L^2(\gamma_1)
\]
for the scalar Mehler kernel relative to Gaussian measure. Then
\begin{equation}\label{eq:weakvectors}
   \|\psi_z\|=e^{\beta(z^2-d^2)/2},\qquad
   \left\langle\frac{\psi_z}{\|\psi_z\|},\psi_d\right\rangle
            =e^{-r(z-d)^2/(2(1-r^2))}.
\end{equation}
These are the diagonal and normalized off-diagonal entries
of the kernel at $r$.

Suppose $|F|\le1$, $\E F=0$, $q=\E |F|/a=o(1)$.
Let $v_0=v_0(Y)\ge-d^2$, $w=w(z,Y)\in(0,1]$ and put
\[
 dm=|F|d\gamma/a,\qquad
 D=\int w\min(1,r|v-v_0|)\,dm,\qquad
 \chi_R(v)=e^{-v^2/R^2}.
\]
We specify the following mild tail assumptions used below.
\begin{enumerate}
\item All fixed exponential moments of $(-v_0)_+$ are bounded.
The two variables $(v_0)_+$ and
$((d+v_0/d)^2-d^2)_+$ have bounded exponential moments
of some fixed positive order.
\item On the strip $|v-v_0|\le1$ we have $w\ge w_*(Y)>0$,
where all fixed negative moments of $w_*$ are bounded.
Off the strip put $p=m(\{w<1,\ |v-v_0|>1\})$ and assume
$p^{2\alpha-1}=o(r\inf w)$, with the convention that the
requirement is empty when $p=0$.
\end{enumerate}

\begin{lemma}\label{lem:weakstrip}
For every fixed $R\ge1$,
\begin{equation}\label{eq:weakstrip}
 \sqrt{S_r(F)/J}\le
       (o(1)+\eta_R)\sqrt D+
              C\sqrt r\,|\E[F\chi_R(v)Y]/a|,
     \qquad \eta_R\longrightarrow0\quad(R\to\infty).
\end{equation}
The $o(1)$ is for fixed $R$. Also, if $I=I(Y)$ is uniform
on $[k]$ with $k\to\infty$, and a measure-preserving action on
$Y$ is transitive on $I$ and preserves $v_0$ and the fibers
$z\mapsto F(z,Y)$, then
\begin{equation}\label{eq:weakremovals}
       \sum_{i\le k} S_r(F1_{\{I=i\}})=o(J D).
\end{equation}
\end{lemma}

\begin{proof}
For \eqref{eq:weakstrip} take $b=1$ and for
\eqref{eq:weakremovals} take $b=e_I$. The squared norm of
\[
            T_{\sqrt r}^Y B,\qquad
            B=b\otimes\int F\psi_z\,d\gamma_1(z)/a
\]
times $a^2 C_d$ is the relevant quadratic form, by the semigroup
identity. By \eqref{eq:rareJ}, $a^2 C_d/J\to1$. In degree zero
in $Y$ subtract $\psi_d$ in the integrand, using $\E bF=0$.
For $b=1$ in degree one subtract $\chi_R(v)\psi_d$ and keep
the resulting linear moment in \eqref{eq:weakstrip}. All these
subtractions are made only on the indicated degrees. For vector
fields $U$ use
\begin{equation}\label{eq:oneLinmoment}
 \|\Pi_1 U\|_2=
  \sup_{\|A\|_{\rm HS}=1}|\E\langle U,A Y\rangle|,
                  \qquad \|\,|A Y|\,\|_j\le C_j\quad(1\le j<\infty).
\end{equation}
The norm bound follows by Minkowski applied to the sum of squares.

\emph{The strip.}
Write $g_1(Y)=\int_{\{|v-v_0|\le1\}} |F|\,d\gamma_1(z)/a$.
The density in $v$ is at most $Ce^{-v}$, so filling the
smallest distances first gives
\begin{equation}\label{eq:onestrip}
                \E[w_* e^{v_0}g_1^2]\le C D/r .
\end{equation}
On the strip put $P_0=\sup_z(1+\|\psi_z\|)$ and
$P_1=\sup_z\|\psi_z-\psi_d\|/\sqrt r$, with suprema restricted
to this strip. For fixed finite $j$,
\[
 \|w_*^{-1/2}e^{-v_0/2}P_0\|_j=O_j(1),\qquad
 \|w_*^{-1/2}e^{-v_0/2}P_1\|_j=o(1).
\]
Indeed $\|\psi_z-\psi_d\|\le |e^{\beta(z^2-d^2)/2}-1|
+C\sqrt r\,|z-d|$ by \eqref{eq:weakvectors}.
Use the two moment assumptions and truncation, since $r\to0$
and $d\to\infty$. The corrected constant has norm $o(\sqrt D)$
by \eqref{eq:onestrip}. For $b=1$, the corrected linear part
after smoothing costs $(o(1)+\eta_R)\sqrt D$ by the same argument,
\eqref{eq:oneLinmoment} and $\chi_R\to1$ uniformly on compact sets.

The $L^{3/2}$ norm of the unsubtracted integral on this strip
is $O(\sqrt{D/r})$ by H\"older with the same weights. For $b=e_I$
the norm of each component is smaller than this bound by a factor
$k^{-2/3}$ since the integral depends on the fiber of $F$.
For this last statement it suffices to bound its norm by
\[
       g_2(Y)=\int_{\{|v-v_0|\le1\}} |F|\|\psi_z\|\,d\gamma_1(z)/a
\]
and use symmetry of the fibers and of $v_0$.
Smoothing the linear part then costs
$O(k^{-1/6}\sqrt D)$ in joint norm, using the
$L^{3/2}\to L^2$ bound for $T_{1/\sqrt2}$ and summing squares.
In both cases degrees at least two cost $O(\sqrt{rD})$ since
$\|T_{\sqrt r}\Pi_{\ge2}U\|_2\le2r\|U\|_{3/2}$, also for Hilbert
vectors by positivity.

\emph{Off the strip.}
For any portion of mass $p'$ the unsubtracted smoothed norm
is at most $C(p')^\alpha$ by \eqref{eq:rarep} and kernel
positivity, and the constant subtraction costs $p'$.
For the linear subtraction write $G(Y)$ for the integral of
$F\chi_R(v)$ over this portion against $d\gamma_1/a$. We have
$\|G\|_1\le p'$ and $\|G\|_\infty\le C_R$ since the normalized
density in $v$ is at most $Ce^{-v}$. Thus the cost is at most
\[
 \sqrt r\,\|\Pi_1G\|_2\le\|T_{\sqrt r}G\|_2
                           \le\|G\|_{1+r}\le C_R(p')^\alpha .
\]
We also have $\sqrt r\,\|\Pi_1G\|_2\le C_R\sqrt r\,(p')^{3/4}$
by \eqref{eq:oneLinmoment} and interpolation in $L^{4/3}$.
Using the first bound on $w<1$ off the strip, all three costs are $o(\sqrt D)$
by $D\ge rp\inf w$ and the assumption there. On $w=1$ we may
discard $r|v-v_0|\ge1$ in the same way since $D\ge p'$.
Elsewhere off the strip $D\ge r p'$ and the second bound makes
the linear subtraction $o(\sqrt D)$.

First consider $|z|\ge d$ or $|v|\le 2(-v_0)_++1$ in this remaining
region. There
\begin{equation}\label{eq:onefar}
          \int\frac{\|\psi_z-\psi_d\|^2}{r|v-v_0|}\,dm=o(1).
\end{equation}
For $z\ge d$ use the bound on $\|\psi_z-\psi_d\|$ above,
since $z^2-d^2$ has uniformly bounded small exponential moment
under the restricted measure $d\gamma_1/a$. For $z\le-d$ we have
$|v-v_0|\ge |v|/2$ since $v_0\ge-d^2$. The unit-vector term
in the ratio is bounded by $C(1+|z|/d)$ and the radial factor
is handled as for $z\ge d$. For $-d<z<d$ and $|v|\le 2(-v_0)_++1$
the ratio is bounded by $C(1+|v_0|^2)$, and each fiber has
normalized mass at most $C(1+e^{2(-v_0)_+})$ by integration in $v$.
These bounds give uniform integrability and hence
\eqref{eq:onefar} since $q\to0$. The corrected constant costs
$o(\sqrt D)$. The norm of the integral defining $B$ on this part
is bounded by $C(1+e^{2(-v_0)_+})$ and its $L^1$ norm by
$C(p')^{7/8}$ by H\"older on the two tails. Interpolating
with $L^8$ gives $L^{3/2}$ norm at most $C(p')^{13/24}$.
The nonconstant part after smoothing therefore costs
$O(\sqrt r\,(p')^{13/24})=o(\sqrt D)$.

For the remaining portion $-d<z<d$, split $2^j\le|v|<2^{j+1}$,
$j\ge0$, with masses $p_j$. We have $|v|\le 2|v-v_0|$,
$r2^j\le2$, $\sum r2^j p_j\le2D$ and
$\|\psi_z-\psi_d\|\le C\sqrt{r2^j}$ from \eqref{eq:weakvectors}
and $|v|\le2d^2$. The corrected constants together cost
$O(\sqrt{qD})$. The norm of the integral on a piece is bounded
by its fiber mass, itself at most $C e^{2^{j+1}}$.
With $r_j=\max(r,2^{-j-1})\le1/2$ the $L^{1+r_j}$ norm is
therefore at most $C p_j^{1/(1+r_j)}$. Use
$T_{\sqrt{r_j}}:L^{1+r_j}\to L^2$ followed by smoothing on the
nonconstant degrees. Its cost after summing is at most
\[
 C\sum_j \sqrt{r2^j}\,p_j^{1/(1+r_j)}
    \le C\sqrt D\left(\sum_j p_j^{(1-r_j)/(1+r_j)}\right)^{1/2}
       =o(\sqrt D).
\]
Indeed $r_j\le 2^{1-j}$ on nonempty pieces, so for $p_j\ge e^{-2^j}$
each term in the last sum is at most $C p_j$ and otherwise at most
$e^{-2^j/3}$. This proves the lemma.
\end{proof}

\subsection{A sharp comparison to a single projection}\label{sec:weakprofile}

For the optimization problem we need a projection chosen by its
pairing with the cell after smoothing. The estimates of
Section~\ref{sec:weakrare} also apply to $0\le f\le1$ of mass
$a$. In that case conditioning on $D$ means using $f\,d\gamma/a$
and all fiber lengths are integrals of $f$. In the vertical
comparisons, filling a prescribed length next to an endpoint
bounds fractional weights as well. All other steps use Borell's
comparison in its fractional form or only positivity.

For a unit vector $e$ let $H_e=1_{\{e\cdot X\ge d\}}$. Write
\[
   \Delta=1-S_r(f)/J,\qquad
   l_e=1-\langle f,T_r H_e\rangle/J,\qquad l=\min_e l_e .
\]
The minimum exists by compactness of the unit sphere and
continuity of the smoothed half-space test.

\begin{theorem}\label{thm:weakprofile}
As $r\downarrow0$, $a\downarrow0$ at arbitrary relative rates,
\begin{equation}\label{eq:weakprofile}
       l=O(\Delta+r),\qquad
       2l-\Delta=o(r)\quad\text{if }\Delta=O(r).
\end{equation}
The estimates are uniform in the dimension. Equivalently in the
second case, for a direction minimizing $l_e$,
$\|T_{\sqrt r}(f-H_e)\|_2^2=o(rJ)$.
\end{theorem}

\subsubsection{A preliminary bound at the scale of the defect}
We first explain the extension of Theorem~\ref{thm:weakrare}
needed when $\Delta/r$ can diverge. Set $\tau=\Delta+r$ and
$M_1=\tau/r$. If $\tau\to0$ and $M_1=o(d^2)$ there is an axis with
\begin{equation}\label{eq:weakloose}
               d(z-d)=O_{\PP}(M_1)\quad\text{under }f/a .
\end{equation}
Here $z$ is the scalar projection.

The preliminary centroid argument still applies since
$\Delta/\min(1,rd^2)\to0$. The split at $d/2$ gives
$p=O(\tau/\min(1,rd^2))$, hence $p\to0$.
If $rd^2$ is bounded, $p=O(M_1/d^2)$ and
$r(1+\log L)p^\alpha=o(\tau)$, using
$M_1\ge1$ and $d^{2\beta}=O(1)$. Thus the proof of
\eqref{eq:rarevertical} gives the same estimate with error
$o(\tau)$. If $rd^2\to\infty$, $p=O(\tau)$ and
$p^\alpha=O(\tau)$ since $r\le\tau$.
The terms involving $D_-$ are $o(\tau)$ by the separated
estimate and the middle piece of vanishing mass. Again
\eqref{eq:rarevertical} holds with error $o(\tau)$.
In particular $1-S_r(A^\alpha)=O(\tau)$ and
$R/A^\alpha=O_{\PP}(\tau)$ under $A\,d\gamma$.
In the proof of \eqref{eq:weaklog} use $K M_1$ in place of $K$.
For fixed $K$ the factor $1-e^{-\beta K M_1}$ is asymptotic
to $K\tau$. We get $\log u-\log A(Y)=O_{\PP}(M_1)$.

With $e=O(\tau)$ in \eqref{eq:drift-tight}, the same two-ball
argument gives $\|U-v\|=O_{\PP}(\sqrt{M_1})$ under $\mu$.
Stop at $R=K\sqrt{M_1}$. For any terminal event of
$P_v$-probability at most $e^{-C M_1}$ its $\mu$-probability is
at most
\[
  \mu(\tau_{\rm stop}<1)+\frac{K^2 M_1/2+\log 2}{C M_1}
\]
by binary relative entropy on the stopped sigma field. First
choose $K$ large, then $C$ large. For $b=\int_0^1v_sds$ this gives
\[
 \log A(Y)= b\cdot Y-|b|^2/2+O_{\PP}(M_1),\qquad
 b\cdot(Y-b)=O_{\PP}(|b|\sqrt{M_1}).
\]
Apply the event bound to the likelihood ratio and the Gaussian
projection respectively. The lower likelihood tail follows
directly by integration. The estimate \eqref{eq:drift-tight} only used $e=o(1)$ and
$r\to0$. The $o(r^2)$ regularization error in
Lemma~\ref{lem:drift0} transfers the event bound to the original
measure by total variation.
Thus $|b|=o(d)$ by $z/d\to1$ and $M_1=o(d^2)$, and
\[
 z^2=d^2-|b|^2-2b\cdot(Y-b)+O_{\PP}(M_1),\qquad
        (z-\sqrt{d^2-|b|^2})^2=O_{\PP}(M_1).
\]
Rotation as before proves \eqref{eq:weakloose}.

\subsubsection{The comparison in the smoothed norm}
Write $v=d(z-d)$, $F=f-H_e$ for an axis under consideration,
$dm=|F|d\gamma/a$, and
\[
 P(v)=\frac aJ\tail((d-r(d+v/d))/\sigma),\qquad
 k_r(v)=\exp(\beta v-r^2v^2/(2\sigma^2d^2)),\quad
 \sigma=\sqrt{1-r^2}.
\]
Then
\begin{align}
 &P(0)=\alpha+O(r/d^2),\quad
 P'(v)=r\alpha^2(1+O(d^{-2})) k_r(v),\label{eq:weakP}\\
 & l_e=\int |P(v)-P(0)|\,dm,\qquad
       l_e\ge c\int\min(1,r|v|)\,dm .\label{eq:weakcost}
\end{align}
For the first value integrate \eqref{eq:rareproduct} at $z=d$
against $z'\ge d$, as in \eqref{eq:rareJ}. The derivative follows
from the normal density formula, and integration up to
$\min(1/r,|v|)$ proves the lower bound. The equality uses
$\E F=0$ and the sign of $F$.

With $\psi_z$ as in Section~\ref{sec:weakkernel} define
$B(Y)=\int F(z,Y)\psi_z\,d\gamma_1(z)/a$. Thus
\begin{equation}\label{eq:weakfeature}
   2l_e-\Delta=S_r(F)/J
       =(a^2 C_d/J)\|T_{\sqrt r} B\|_2^2 .
\end{equation}
Below, for any range of $v$ the constant component is evaluated
using $\psi_z-\psi_d$ instead of $\psi_z$. These contributions
add to the correct constant because $\E F=0$.

We record a tail estimate. On $\{|v|>K\}$, $K\ge2$, if the
$m$-mass there tends to zero in an iterated limit, the sum of
the corrected constant and the smoothed nonconstant part has norm
$o(\sqrt{l_e})$ in that limit. In fact the following bounds apply.
\begin{itemize}
\item On $r|v|\ge1$, of mass $p$, use \eqref{eq:rarep} and
kernel positivity for the full norm, and add $O(p)$ for the
constant subtraction. This costs $O(p^\alpha+p)$ while
$l_e\ge cp$.
\item On $|z|\ge d$ and $r|v|<1$ use
\[
      \int \frac{\|\psi_z-\psi_d\|^2}{r|v|}\,dm=o(1)
\]
on the portion considered. For $z\ge d$ use the exponential
tail of $z^2-d^2$ under $d\gamma_1/a$. For $z\le-d$ the
unit-vector contribution is at most $C(1+|z|/d)$ and the
length contribution has the same bound in moments as for
$z\ge d$. This controls the corrected constant by
\eqref{eq:weakcost}. The unsubtracted integral on this part
has $L^1$ norm at most $C p^{7/8}$, $L^\infty$ norm bounded,
and hence $L^{3/2}$ norm at most $C p^{7/12}$.
The smoothed nonconstant part costs at most
$C\sqrt r\,p^{7/12}$ while $l_e\ge c r p$.
\item For the remaining region split $2^j\le |v|<2^{j+1}$,
of masses $p_j$. The calculation at the end of
Section~\ref{sec:weakkernel} applies with
$\sum r2^j p_j\le C l_e$ and $r_j=\max(r,2^{-j-1})$.
It bounds the corrected constant by
$C(\sum p_j)^{1/2}\sqrt{l_e}$ and the smoothed nonconstant
part by
$C\sqrt{l_e}(\sum p_j^{(1-r_j)/(1+r_j)})^{1/2}$.
The latter sum tends to zero by the same summable majorant.
\end{itemize}
These bounds apply in particular to a cutoff $K$ varying along
a sequence as long as the omitted mass tends to zero.

\begin{proof}[Proof of Theorem~\ref{thm:weakprofile}]
To prove $l=O(\tau)$ we can assume $\tau\to0$.
If $rd^2=O(\tau)$ then $J-a^2=O(\tau J)$ by \eqref{eq:rareJ}.
The Cauchy--Schwarz inequality on the positive Hermite degrees
gives $l_e\le 2(J-a^2)/J$ for every direction. Otherwise we
can pass to a subsequence with $M_1=o(d^2)$.
Use the axis of \eqref{eq:weakloose}. On $|v|\le K M_1$ with
$K$ fixed, $\|\psi_z-\psi_d\|=O_K(\sqrt\tau)$ by
$M_1=o(d^2)$ and $r M_1=\tau$. The integral defining $B$ on
this region is bounded by $C e^{K M_1}$ in norm and has $L^1$
norm bounded. Its $L^{1+r'}$ norm for $r'=1/(2K M_1)$ is thus
bounded for fixed $K\ge2$. Since $r<r'$ eventually, the smoothed
nonconstant part has norm $O_K(\sqrt\tau)$ by hypercontractivity
followed by the degree-one bound. The corrected constant satisfies
the same bound. The tail estimate above then gives
\[
       2l_e-\Delta\le C_K\tau+o_{K\to\infty}(1)l_e
\]
in the sense of taking $K$ sufficiently large and then the index
sufficiently large. Absorption gives the first assertion.

Suppose now $\Delta=O(r)$ and take a minimizing axis for $l$.
By \eqref{eq:weakcost} the mass $m$ is tight in $v$.
On $|v|\le K$ the corrected constant is $o_K(\sqrt r)$ as
$d\to\infty$ and $r\to0$, and the degrees at least two cost
$O_K(r)$ by the $L^2$ bound on the truncated $B$.
On the first degree we use the derivative in the axis:
\begin{equation}\label{eq:weakaxis}
               \frac1a\E[Y F\,k_r(v)]=0 .
\end{equation}
For dimension one this is empty. Otherwise differentiate the
smooth half-space test along each tangent, using
\eqref{eq:weakP} and independence for $H_e$. On $|v|\le K$
we have $\psi_z-k_r(v)\psi_d=o_K(1)$ in norm. It remains to
check that the tails in \eqref{eq:weakaxis} themselves have
vanishing norm as $K\to\infty$.

On $v>K$ use $k_r(v)\le e^{\beta v}$ and the normalized Gaussian
density at most $Ce^{-v}$, with the transverse projection independent.
On $v<-K$ group $2^j\le|v|<2^{j+1}$, of masses $p_j$.
The unsigned $Y$-density on such a piece is at most
$C\exp(2^{j+1})$. Its first absolute moment in any unit projection
is at most $C p_j\sqrt{1+2^j+\log_+(1/p_j)}$, by integrating
the Gaussian tail or maximizing on a tail interval.
Multiply this by $e^{-\beta2^j}$. The sum of the terms
$p_j\sqrt{1+2^j}\,e^{-\beta2^j}$ tends to zero by Cauchy--Schwarz,
since \eqref{eq:weakcost} gives
$\sum p_j\min(2^j,1/r)=O(1)$ and the sum of the masses tends to
zero. Where $\log(1/p_j)>2^j$ the extra terms have a summable
bound $C e^{-2^j/2}$. This proves the claim.
Apply \eqref{eq:weakfeature}, using the preceding smoothed tail
estimate and then letting $K\to\infty$, to obtain $2l-\Delta=o(r)$.
\end{proof}

\subsection{The extremal process on a sphere}\label{sec:weaksphere}

We now have one projection for each cell. To compare their
maximum with the independent maximum, we first condition on the
Gaussian radius. This retains a correction of order one when
$n$ is comparable with $(\log m)^2$.

Here and in Section~\ref{sec:weakvalue} let $m\to\infty$, $\eps=1/m$,
$d=\tail^{-1}(\eps)$, $L=\log m$ and
\[
                  \frac{d^2}{\sqrt{2n}}\to\kappa<\infty .
\]
Write $\theta=X/|X|$, $R=(|X|^2-n)/\sqrt{2n}$, and let $F_n$
be the distribution function of $\sqrt n\,\theta_1$. For a
deterministic list of unit vectors $v_i$, including possible
repetitions, put
\[
 U_i=m(1-F_n(\sqrt n\,v_i\cdot\theta)),\quad
 U_*=\min_i U_i,\qquad Z_i=d(v_i\cdot X-d).
\]

\begin{lemma}\label{lem:weakvoid}
For every fixed $t>0$,
\[
             \liminf\PP(U_*>t)\ge e^{-t}.
\]
If $U_*$ converges to the mean-one exponential, then
$\sum_i\delta_{U_i}$ converges on bounded windows to the
unit-rate Poisson process. The maximum absolute inner product
between distinct indices in each such window tends to zero in
probability.
\end{lemma}

\begin{proof}
The density of $F_n$ is proportional to
$(1-x^2/n)_+^{(n-3)/2}$. Its ratio to the normal density
is bounded by an absolute constant and at $x=d+y/d$ converges
to $e^{-\kappa^2/2}$ uniformly for bounded $y$, by Stirling's
formula and expansion of the logarithm. Integrating the tails,
using the normal bound outside a large fixed window, gives
\[
 d(F_n^{-1}(1-t/m)-d)=-\log t-\kappa^2/2+o(1).
\]
The formula is locally uniform for $0<t<\infty$. Thus
\begin{equation}\label{eq:weakrad}
        Z_i=-\log U_i-\kappa^2/2+\kappa R+o(1)
\end{equation}
uniformly in fixed bounded windows of $R$ and $\log U_i$.
One can equivalently impose the window on $Z_i$.

Let $X'=e^{-h/d^2}X+\sqrt{1-e^{-2h/d^2}}\,Y$ for fixed $h>0$,
with $Y$ an independent standard Gaussian. Then
$R'-R=o_{\PP}(1)$ by the variance formula. For indices starting
in $a\le U_i\le A$, the expected count is at most $A$ and,
simultaneously for those indices,
\begin{equation}\label{eq:weakstep}
              \log U_i'=\log U_i+h-\sqrt{2h}\,v_i\cdot Y
                                    +o_{\PP}(1).
\end{equation}
Indeed restrict first to bounded $R$ and bounded projections of
$Y$ on this tight list and use \eqref{eq:weakrad} at both ends.
Indices initially below $a$ cost at most $a$ in probability.
For each fixed $h,t$ the probability of an index entering
$[0,t]$ from above $A$ has vanishing upper limit as $A\to\infty$.
Reverse the pair, discard initial values below $a$, and use
\eqref{eq:weakstep} on $[a,t]$. The independent normal
displacement model has the same tail control by integration
against $du$.

Condition on the initial list in $[a,A]$ and use Lemma~\ref{lem:linear}
on the normal displacements. To hit $[0,t]$ the thresholds
are $(h+\log(U_i/t))/\sqrt{2h}$, tending uniformly to infinity
with $h$ for $U_i\ge a$. The expectation of the sum of exceedance
probabilities is at most
$\int_0^\infty\PP(u e^{h-\sqrt{2h}G}\le t)\,du=t$.
The small errors in \eqref{eq:weakstep} do not affect the limit,
by the bounded scalar normal density and tightness of the count.
Jensen gives the void bound by first sending $m$ and $A$ to infinity
in that order, then $h\to\infty$ and $a\downarrow0$.

Suppose now the void limit is an equality for every $t$.
The probability of two or more points in $[0,t]$ has upper
limit at most $t-1+e^{-t}\le t^2/2$ by the first moment.
For any fixed $c>0$, simultaneous hits with $v_i\cdot v_j\le-c$
on a bounded window and $|R|\le M$ have vanishing probability by
a union bound applied to $(v_i+v_j)\cdot X\ge2d-O(1/d)$.
To exclude $v_i\cdot v_j\ge c$, work on $|R|\le M$ and
$\max_i Z_i\le K$. If such a pair hits the window, choose the
pair maximizing $(v_i+v_j)\cdot X$ over \emph{all} pairs
with inner product at least $c$, using fixed tie breaking.
Both selected $Z_i,Z_j$ are bounded below by a constant $-K_1$
by the lower bound on their sum. For fixed $b>0$ translate by
$b(v_i+v_j)/d$. If $s(x)$ denotes the selected sum vector, then
$(s(x)-s(y))\cdot(x-y)\ge0$ by maximality. The translation
$x\mapsto x+bs(x)/d$ is therefore injective.
Its density ratio is $e^{-2b+o(1)}$. The change of $R$ is $o(1)$
and both $Z_i,Z_j$ increase by at least $(1+c)b$.
The image thus has two hits by $t_b=\exp(C_{M,K_1}-(1+c)b)$
for a constant independent of $b$ in the limit. The original
probability has upper limit at most $e^{2b} t_b^2/2$. Let $b$
and then $M,K$ increase to infinity. This proves the assertion
on inner products.

On each fixed initial window the displacement projections in
\eqref{eq:weakstep} may now be replaced by independent normals in
total variation, by continuity of the Gaussian densities at the
identity matrix for bounded list sizes. Thus at any finite list
of thresholds the counts after independent displacements have
asymptotically the same law as the original counts. Conditional
on the $U_i$ let $p_i(t)$ be the independent hit probabilities
and $A_h(t)=\sum_i p_i(t)$. Then
\[
   \E A_h(t)\le t,\qquad
   \E\sum_i p_i(t)^2\le t\,\E\min(e^{-h+\sqrt{2h}G},
                        e^{-h+\sqrt{2h}G'})\le t e^{-h/2}
\]
using independent $G,G'$ and the geometric mean.
Since $\prod(1-p_i)$ differs from $e^{-A_h}$ by at most
$\tfrac12\sum p_i^2$, the void equality implies
$\E e^{-A_h(t)}\to e^{-t}$ in the limit $m\to\infty$ then
$h\to\infty$. The nonnegative difference from the tangent line
of the exponential at $t$ has vanishing expectation. It is
positive off $t$ and grows linearly at infinity, so
$A_h(t)\to t$ in $L^1$ in this iterated limit. For
$0=t_0<t_1<\cdots<t_j$ the joint generating function of the
independent counts in the successive intervals, given the list,
is
\[
 \prod_i\left(1-\sum_{l=1}^j(1-z_l)
                    (p_i(t_l)-p_i(t_{l-1}))\right).
\]
The same product estimate gives the Poisson generating function
after averaging, for $0\le z_l\le1$. The comparison for each
fixed $h$ transfers the limit back to the original list.
\end{proof}

\subsection{The unrestricted optimum as the correlation tends to zero}
\label{sec:weakvalue}

Let $m\to\infty$ and $r\downarrow0$ at arbitrary relative rates.
Write $B_{m,n}(r)$ for the maximum over all balanced rules on
$\R^n$. Use the notation of Section~\ref{sec:weaksphere},
$J=J_r(1/m)$, and let $I$ be drawn from the conditional
probabilities $f_i(X)$. No group action is assumed. Write
$\gamma_{\rm E}$ for Euler's constant. The angular variables
will only be used when $\kappa<\infty$.

\begin{theorem}\label{thm:weakvalue}
If $d^2/\sqrt{2n}\to\kappa\in[0,\infty]$ then
\begin{equation}\label{eq:weakvalue}
       \frac{1-B_{m,n}(r)/(mJ)}{2r}
           \longrightarrow 1-\gamma_{\rm E}+\frac{\kappa^2}{2}.
\end{equation}
For $\kappa<\infty$, a balanced sequence attains this expansion,
that is, $B_{m,n}-S_r(f)=o(rmJ)$, if and only if there are
deterministic unit vectors $v_i$ in the original space such that
\begin{align}
     &U_*\ \Longrightarrow\ \operatorname{Exp}(1),\qquad
       \PP(I\ne\argmax_i v_i\cdot X)\to0,\label{eq:weakgeometry}\\
     &\min\{r^{-1},(-Z_I)_+\}\quad
                 \text{is uniformly integrable}.\label{eq:weakUI}
\end{align}
Equivalently the first condition on $U_*$ may be replaced by
the Poisson limit of Lemma~\ref{lem:weakvoid}.
In particular, in dimensions $n\ge m-1$,
$B_{m,n}(r)-s_m(r)=o(rmJ)$, even along sequences where the
simplex is strictly beaten.
\end{theorem}

\begin{proof}
For the function $P$ of \eqref{eq:weakP} at $a=1/m$ set
\[
           W(v)=1+(P(v)-1)/r .
\]
It is increasing, tends to $v$ locally uniformly and satisfies
\begin{align*}
 & |W(0)|=o(1),\qquad
 0\le W(v)-W(0)\le C v e^{\beta v}\quad (v\ge0),\\
 &c\min(|v|,1/r)\le W(0)-W(v)
              \le C\min(|v|,1/r)\quad(v<0).
\end{align*}
These bounds follow by integrating \eqref{eq:weakP} and using
$P\ge0$. In particular the positive parts of $W(\max_i Z_i)$
are uniformly integrable by $\PP(\max_i Z_i>t)\le e^{-t}$
for $t\ge0$.

For label $i$ write $\Delta_i=1-S_r(f_i)/J$,
$C_i=1-\Delta_i/(2r)$. Choose $v_i$ to minimize $l_e$ of
Theorem~\ref{thm:weakprofile}. For arbitrary directions the
exact expansion gives $C_i\ge\E[W(Z_I)\mid I=i]$.
For the minimizing directions the difference is $o(1)$ uniformly
over $\Delta_i\le C r$ for every fixed $C$.
For fixed $K\ge2$ abbreviate $[u]_K=\max(u,-K)$.
On $\Delta_i>4(K+1)r$ the gap from $C_i$ up to any number
at least $-K$ is at least $\Delta_i/(4r)$. Consequently
\begin{equation}\label{eq:weakchain}
 \frac1m\sum_i C_i+
 \frac{1}{4rm}\sum_{\Delta_i>4(K+1)r}\Delta_i
 \le \E[W(Z_I)]_K+o_K(1)
 \le \E[W(\max_i Z_i)]_K+o_K(1).
\end{equation}
Here $\E[W(Z)]_K$ means the expectation of the clipped variable.

Assume $\kappa<\infty$. Let $G$ be a standard Gumbel variable
and $N$ an independent standard normal. Lemma~\ref{lem:weakvoid},
\eqref{eq:weakrad} and independence of the radius give
\begin{equation}\label{eq:weakmax}
 \limsup\E[W(\max_i Z_i)]_K
        \le \E[G-\kappa^2/2+\kappa N]_K .
\end{equation}
Indeed along a subsequence $-\log U_*$ may converge to a variable
taking the value $-\infty$, stochastically dominated by $G$.
The radial formula applies on finite windows and extends to this
endpoint by monotonicity. Use the positive-tail bound to integrate.
Sending $K\to\infty$ gives the upper bound on the value. For
$\kappa=\infty$ extend the dimension to
$\lfloor d^4/(2a^2)\rfloor$ for fixed $a>0$ and then send
$a\to\infty$. This proves the infinite case.

If the value bound is attained to the stated order, the excess
sum on the left of \eqref{eq:weakchain} tends to zero as
$K\to\infty$ after the upper limit in $m$. Hence $\Delta_I/r$
is uniformly integrable. By the first estimate of
\eqref{eq:weakprofile} this yields
\begin{equation}\label{eq:weakattain}
              \E W(Z_I)=m^{-1}\sum_i C_i+o(1)
                               \longrightarrow\gamma_{\rm E}-\kappa^2/2 .
\end{equation}
Take subsequential joint limits of $-\log U_*,R,Z_I$ in the
extended line. The limiting $Z_I$ is at most the limiting maximum.
Its expectation is at least the right side of \eqref{eq:weakattain}
by positive-tail uniform integrability and truncation from below.
Stochastic domination in \eqref{eq:weakmax} forces equality throughout.
In particular $-\log U_*$ tends to the standard Gumbel law:
a strict loss under the stochastic domination would give a strict
loss of mean. The scaled gap from the maximum tends to zero in
probability. Convergence of the expectations in
\eqref{eq:weakattain} then gives uniform integrability of the
negative part of $W(Z_I)$, which is equivalent to
\eqref{eq:weakUI}. By Lemma~\ref{lem:weakvoid} and
\eqref{eq:weakrad} the gap between the first two scaled projections
has a positive limit in distribution with no atom at zero.
Thus the chosen label is the maximizer with probability tending
to one. This proves necessity. Conversely \eqref{eq:weakgeometry}
and \eqref{eq:weakUI} give the limit in \eqref{eq:weakattain}
for the displayed expectation. Use the exact lower bound for
$m^{-1}\sum C_i$ to conclude.

\subsection*{Realization with the exact quotas}
Choose the unit vectors independently and uniformly on the sphere.
Conditional on $\theta$, the angular tail coordinates $U_i$
are independent uniforms on $(0,m)$. The expected value over
directions and inputs of $W(\max_i Z_i)$ tends to
$\gamma_{\rm E}-\kappa^2/2$. We justify the lower-tail assertion.
For $0\le x\le d$, the density ratio of $F_n$ to $\Phi$ is bounded
below by a positive constant depending only on a bound on $\kappa$,
also on $[d,d+1/d]$. Thus the probability that the maximum
of the $m$ angular projections $\sqrt n\,v_i\cdot\theta$ is below
$d-t/d$ is at most $\exp(-c e^{t/2})$ for $0\le t\le d^2$.
For negative thresholds $-x$ it is at most
$\exp(-cm(1+x^2))$ by symmetry and the upper normal density bound.
These tail bounds give bounded second moments for the scaled
angular maximum. Multiplication by the independent radius preserves
this bound since $d^4/n=O(1)$. This proves the asserted convergence
using \eqref{eq:weakP}.

Write $p_i$ for the Gaussian mass of the winning region for
a fixed direction list. Then
\begin{equation}\label{eq:weakbalance}
                   \E_{\rm list} p_i^2\le m^{-2}(1+O(m^{-1/5})).
\end{equation}
Indeed use two independent input directions $\theta,\theta'$,
conditioning first on $v_i$. Their two tail coordinates for
label $i$ are independent uniforms on $(0,m)$. If either exceeds
$10L$, the chance of a common win is at most
$(1-10L/m)^{m-1}$. Their inner product exceeds $1/2$ with
probability $e^{-\Omega(n)}$. Otherwise for tail coordinates
$t,w\le10L$, one other direction can meet both thresholds only
by having projection at least
$(2/\sqrt3)(d-O(\log L/d))$ in the normalized sum direction,
in units of $\sqrt n$. This has probability $m^{-4/3+o(1)}$.
The chance all other directions avoid both caps is at most
$(1+O(m^{-1/5}))e^{-t-w}$ uniformly in this range.
Integration proves \eqref{eq:weakbalance}.

By Cauchy--Schwarz the expected total variation of the mass
vector from the balanced vector is $O(m^{-1/10})$. Move precisely
that mass from surplus regions to deficits using nonatomicity.
The change in the expected projected test tends to zero. On the
negative side use the bound $C(1+d^2+d\max_i|v_i\cdot X|)$ of
$L^2$ norm $O(L)$ for every list, and on the positive side use
the uniform tail bound. These estimates bound the loss for
\emph{any} balancing with that degree of change, so no measurable
selection of corrections is needed. Some lists therefore attain
the limiting lower bound.

For the simplex take the coordinate directions in $\R^m$.
The independent maximum satisfies $d(\max_i X_i-d)\Rightarrow G$
with bounded second moments by the same tail bounds, now using
$\Phi$ in place of $F_n$. Hence \eqref{eq:weakrad} with
$\kappa=0$ gives the angular void limit and \eqref{eq:weakUI}
holds. The converse gives the asserted value. Removing the
common mean realizes this same rule in dimension $m-1$.
\end{proof}

\subsection{A two-block comparison under convex conditioning}\label{sec:weaktilt}

When a label is distinguished, comparing its cell with the
ordinary winners will require conditioning on a convex event
at each observation. We establish the needed rearrangement
inequality here, together with its small-correlation equality
estimate. Write $J_r(a,b)$ for the probability of two
parallel upper half-lines of masses $a,b$ at correlation $r$.

\begin{lemma}\label{lem:twoblock}
For $0<r<1$ multiply the joint Gaussian law of $X,Y$ by $w_1(X)w_2(Y)$ and
normalize, where the two weights are log-concave and the integral
is finite and positive. Under the resulting probability $\nu$,
\[
 \nu(E(X),F(Y))\le J_r(\nu(E(X)),\nu(F(Y))).
\]
For nonnegative functions, their product expectation is bounded
by that of their increasing Gaussian rearrangements at correlation
$r$, and hence by the product of their marginal $L^{1+r}$ norms.
The loss in the rearrangement bound for a pair of functions is at
least the loss for their truncations at any positive levels.
\end{lemma}

\begin{proof}
We give the two-block argument. In the interior one can first
assume positive smooth weights with convex negative logarithms.
Moreau regularization followed by ordinary smoothing and passage
to the limit gives general log-concave weights. An affine lower
support for each negative logarithm gives a common integrable
Gaussian majorant after multiplication, and convex domains of
positive Lebesgue measure have null boundary.

Observe $(X,Y)$ through $Z_t=t(X,Y)+B_t$ with $B$ independent
standard Brownian motion in the product space. The posterior is
the original law tilted by
$\exp(Z_t\cdot(X,Y)-t|(X,Y)|^2/2)$. Its Gaussian precision part is
\[
  \begin{pmatrix}a&-b\\-b&a\end{pmatrix}\otimes I,
       \qquad a=(1-r^2)^{-1}+t,\qquad b=r/(1-r^2).
\]
Put $s=a/(a^2-b^2)$ and $R=b/a$. The first marginal is more
log-concave than $N(0,sI)$ by completing the square and applying
Pr\'ekopa's theorem. Each conditional second marginal given $X$ is
more log-concave than $N(0,a^{-1}I)$. Consequently, for an event
of the first block of posterior probability $p$,
\[
   |\Cov(1_E,X)|\le \sqrt s\,I(p),\qquad
   |\Cov(1_E,Y)|\le R\sqrt s\, I(p),\qquad
                          I(p)=\varphi(\Phi^{-1}p).
\]
For the first estimate use Caffarelli's contraction theorem \cite{Caffarelli} from a standard
Gaussian, then Gaussian isoperimetry. A function of Lipschitz
constant $D$ has increasing Gaussian rearrangement of Lipschitz
constant at most $D$, so its covariance with any event of mass $p$
is bounded by $D I(p)$, by upper-tail rearrangement. For the second
estimate apply this to the conditional mean of a unit projection
of $Y$. Its gradient has norm at most $b/a$ since the derivative
matrix is $b\Cov(Y\mid X)$ and the covariance is at most $I/a$.
The same bounds hold with the blocks exchanged.

The posterior probabilities $p,q$ of $E,F$ are continuous martingales
whose coefficients against the innovation Brownian motion
$dZ_t-\E[(X,Y)\mid Z_t]dt$ are the two posterior covariances just
computed for each event. This follows by differentiating the
posterior formula, since the innovation is a continuous martingale
with identity quadratic variation. Denote these coefficient pairs
divided by $I(p),I(q)$ by $u,v$. Gaussian differentiation gives
$\partial_R J=I(p)I(q)J_{pq}$ and
$J_{pp}=-R I(q)J_{pq}/I(p)$, and the analogous second identity.
Hence the drift of $J_R(p,q)$ divided by $I(p)I(q)J_{pq}>0$ is
\[
    \dot R+\sum_{l=1,2}
     \{u_l\cdot v_l-\tfrac12 R(|u_l|^2+|v_l|^2)\}.
\]
The two pairs of norm bounds are $(\sqrt s,R\sqrt s)$ and its
reverse. Each summand is at most $Rs(1-R^2)/2$, by maximizing
the scalar quadratic on this rectangle. Since $\dot R=-b/a^2$,
the drift is nonpositive. Localizing and using boundedness proves
the comparison on passage to infinity, where $Z_t/t\to(X,Y)$.
Null or full events follow directly. Integration over the two
level parameters proves the function version, including the loss
comparison since each integrand of the difference is nonnegative.
\end{proof}

\begin{lemma}\label{lem:tiltrigid}
Let $r\downarrow0$ and $X=(V,W)$, with a compact orthogonal group acting on $V$ without
fixed vectors and trivially on $W$. Let $w=w(V)>0$ be invariant
and log-concave. Suppose $\E w\to1$, $\|w\|_4=O(1)$ and
$\lim_{\eta\downarrow0}\limsup\PP(w<\eta)=0$. Let $\nu$ be the
two-block measure of Lemma~\ref{lem:twoblock} with both weights $w$,
and $\mu$ its marginal. Let $F(X)\ge0$ be invariant, of mean one
and uniformly integrable under $\mu$. If
\begin{equation}\label{eq:tiltclose}
                  \E_\nu F(X)^\alpha F(Y)^\alpha\ge 1-o(r),
\end{equation}
there are bounded vectors $b$ in the $W$-space such that
\[
           F(X)=\exp(b\cdot W-|b|^2/2)+o_{L^1(\mu)}(1).
\]
\end{lemma}

\begin{proof}
Apply Lemma~\ref{lem:twoblock}, then Lemma~\ref{lem:drift0} to
the increasing Gaussian rearrangement of $F$. Its $L^1$ distance
to a lognormal density tends to zero. The parameters stay bounded
by uniform integrability. Pass to a subsequence along which the
rearrangement converges in $L^1$ to $\exp(tz-t^2/2)$ for some
$t\ge0$. Monotonicity of the rearrangement fixes the sign.
For $t=0$ there is nothing further to show.

Fix $K>0$ and let $G=\min(K,F^\alpha)$. Its rearrangement $G^*$
converges in $L^2$ to $\min(K,\exp(tz-t^2/2))$. By the truncation
statement its covariance loss is $o(r)$. With
$Z=\E w(X)w(Y)$ we have $Z=(\E w)^2+O(r^2)$ and the density of
$\mu$ is $w T_r w/Z$. The estimates follow from the absence of a
linear part in $w$. Expanding $wG$ in Hermite degrees gives
\[
  \Cov_\nu(G(X),G(Y))
    = r\,|\E_\mu W G|^2+O_K(r^2).
\]
Indeed $wG$ has no linear part in $V$ and the change from
$w/\E w$ to $w T_r w/Z$ in the mean and the bounded-test first
moments costs $O_K(r^2)$ by Cauchy--Schwarz and independence of
$V,W$. The Gaussian rearrangement covariance is
$r(\E zG^*)^2+O_K(r^2)$. Hence $|\E_\mu W G|\to\lim \E zG^*>0$.

For integer $K\to\infty$ the directions for different truncations
can be chosen consistently as follows. Choose a diagonal sequence
$K_j\to\infty$ sufficiently slowly that the difference between
$|\E_\mu W\min(K_j,F^\alpha)|$ and $\E z\min(K_j,(F^*)^\alpha)$
tends to zero, with its direction defined. Use this unit direction
$u_j$ for \emph{all} smaller truncations. The scalar rearrangement
loss against $u_j\cdot W$ is nonnegative at each level, so it tends
to zero for every fixed smaller truncation. The projection is
standard Gaussian under $\mu$. Any weak limit of
$(u_j\cdot W,\min(K,F^\alpha))$ therefore attains maximal covariance
for its marginals. This forces the increasing coupling. At almost
every upper level set of the second coordinate the first must lie
in its upper tail, by the strict one-dimensional rearrangement
inequality. Thus the truncated variable differs in probability from
$\min(K,\exp(tu_j\cdot W-t^2/2))$ by $o(1)$. Now let $K\to\infty$
and use uniform integrability of $F$ to get the assertion with
$b=t u_j$. The subsequence argument proves the full statement.
\end{proof}

\section{The mass assigned to exceptional cells}\label{sec:masspart}
For the simplex, each projection competes with a random maximum.
An exceptional label can instead claim a share of the inputs on
which that maximum is small. To charge for these inputs we put a
floor under the ordinary scores. Above the floor we must control
the errors in approximating ordinary cells by projections. Below
it we must bound the agreements earned by the exceptional cells
themselves. The price at which the two estimates meet determines
their total mass in Theorem~\ref{thm:weakglobal}.

\subsection{Comparing convex scores with independent projections}
\label{sec:weakcompare}

Theorem~\ref{thm:weakvalue} leaves a gap of order $o(rmJ)$
between the simplex and the unrestricted optimum in dimensions
$n\ge m-1$. This gap can be positive yet smaller, relative to
$mJ$, than any negative power of $\log m$. To measure it we
compare with independent scores at a cost controlled by the
largest probability of a selected action. No symmetry is assumed.

\begin{theorem}\label{thm:weakcompare}
Let $v_i$ be any unit vectors and $X$ a standard Gaussian vector.
For a finite list of nondecreasing convex $K$-Lipschitz functions
$H_i$ on the line, choose a possibly randomized action $I$
depending on $X$. A further action of constant reward $c$ is
allowed. Write $p=\max_i\PP(I=i)$ over the nonconstant actions
only. With independent standard normals $N_i$,
\begin{equation}\label{eq:weakcompare}
 \E H_I(v_I\cdot X)\le
    \E\max\{c,\max_i H_i(N_i)\}
            +C K p(1+\log(1/p))^{3/2}.
\end{equation}
The reward on the constant action on the left is understood to
be $c$. One may omit that action on both sides. The error is
zero for $p=0$.
\end{theorem}

\begin{proof}
It suffices to consider finite maxima of affine functions with
nonnegative slopes at most $K$. Indeed take supporting lines at
an increasing finite collection of points dense in the limit,
including zero. On choosing action $i$, also choose a supporting
line attaining its score. For the finite problem the resulting
actions are lines $\lambda z+b$ with specified positive
probabilities, discarding unused lines. In a given action $i$
keep only one intercept per slope. All zero slopes can be
pooled using the greatest constant reward, increasing the
selected reward and leaving the independent maximum unchanged
before unused lines are discarded. We may therefore
assume there is at most one zero vector and that all the
positive vectors $\lambda e_i$ are distinct.

Consider the assignment to these vectors in independent Gaussian
coordinates, with precisely these line probabilities. It is realized
by adding prices to the intercepts and taking the maximum. Indeed
the objective of the price minimization is coercive after fixing
one price and is differentiable since distinct vectors tie on null
sets. Thus the prescribed probabilities are exactly the cell
masses. Use the weighted Gaussian perimeter inequality
\eqref{eq:weightedP} on this reference partition, first with
vectors $\lambda v_i$ as labels. It bounds the linear part of the
original reward by the sum of facet areas times distances between
these labels. With labels $\lambda e_i$ the corresponding sum is
the linear reward of the reference assignment, by integration by
parts. After pooling, the contributions of the intercepts coincide
because the masses match. The reference reward with the original
intercepts is at most the independent maximum on the right.

It remains to bound the change in weighted area. Distances to the
zero vector and distances on a single axis do not change. For two
different axes write $C_{ij}=v_i\cdot v_j$ and let $\lambda_i$,
$\lambda_j$ be the current slopes. Concavity of the square root
bounds the change in length by
\[
       -\frac{\lambda_i\lambda_j C_{ij}}
                    {\sqrt{\lambda_i^2+\lambda_j^2}} .
\]
For the adjusted lines let $x_i(t)$ be the largest coordinate
for which the maximum on axis $i$ is at most $t$. Only nonempty
axes are retained. Use $t$ above the adjusted constant, or on
the whole line if there is none. Each inverse $x_i$ is continuous
and piecewise affine with derivative $1/\lambda_i(t)$. Put
\[
   Q(t)=\prod_i\Phi(x_i(t)),\qquad
   H_i^0(t)=\varphi(x_i(t))/\Phi(x_i(t)).
\]
Here $\Phi,\varphi$ denote the normal distribution function and
density. The common facet at value $t$ has area element
\[
    Q(t)H_i^0(t) H_j^0(t)
        \frac{\sqrt{\lambda_i(t)^2+\lambda_j(t)^2}}
             {\lambda_i(t)\lambda_j(t)}\,dt .
\]
This follows by parametrizing the two tied coordinates by $t$
and integrating out the others. Breakpoints in $t$ give no
contribution. Thus the total change is at most
\[
 -\int Q\sum_{i<j} C_{ij} H_i^0 H_j^0\,dt
   =\tfrac12\int Q\Big(\sum_i (H_i^0)^2-
                    \big|\sum_i H_i^0 v_i\big|^2\Big)\,dt .
\]
Since $dQ=Q\sum_i (H_i^0/\lambda_i)\,dt$, this is at most
$(K/2)\int\max_i H_i^0\,dQ$.

The probability of winning on axis $i$ is at most $p$, but it
is at least $(1-\Phi(x_i(t)))Q(t)$ by independence, considering
a win above $t$ with all other axes below $t$. Also
$\Phi(x_i(t))\ge Q(t)$. For $0<Q<2p$ the inverse hazard $H_i^0$
is therefore at most $C(1+\sqrt{\log(1/Q)})$. For $2p\le Q<1$
it is at most $C(p/Q)(1+\sqrt{\log(Q/p)})$ by Mills' bounds.
Integrating from zero to one proves \eqref{eq:weakcompare}, even
if the adjusted constant accounts for positive mass. The limiting
argument uses dominated convergence for a fixed finite list of
Lipschitz functions.
\end{proof}

\subsubsection{A conditional version}

To test an error transverse to a chosen projection we will
retain a small common Gaussian component during the comparison.
Let $L=\log m$, $\eps=m^{-1}$, and $\theta=\theta_m\downarrow0$.
Use independent standard Gaussians $W,Z$ to set
\[
              X=\sqrt\theta\,W+\sqrt{1-\theta}\,Z .
\]
Fix deterministic unit vectors $v_i$, write $z_i=v_i\cdot X$
and $W_i^\perp=W-(v_i\cdot W)v_i$. A score $H_i(z_i,W_i^\perp)$
may depend arbitrarily and measurably on this last variable.
Let $h$ be a fixed increasing nonnegative scalar score (possibly
depending on $m$), and put
\begin{equation}\label{eq:poissfunctional}
 Q(x)=\exp(-m\PP(h(N)>x)),\qquad
 F_c(u)=\int_c^\infty Q(x)1_{\{u>x\}}\,dx,\qquad
 \mathcal P_c=c+\int_c^\infty (1-Q(x))\,dx
\end{equation}
for a standard normal $N$ and a positive constant $c$.

\begin{corollary}\label{cor:weakconditional}
Suppose there are at most $m^{1+o(1)}$ scores, convex and
nondecreasing in $z_i$, with Lipschitz constants at most $m^{o(1)}$.
Suppose uniformly in the remaining argument that a score above
$c$ requires $z_i\ge(1-o(1))\sqrt{2L}$. Assume the values at
$z_i=0$ are bounded in absolute value by $m^{o(1)}$.
Let a selection depending only on $X$, with independent
randomization allowed, choose each of these scores with probability
at most $m^{-1+o(1)}$. It may also choose the constant $c$ without a
mass restriction. Then its expected reward is bounded above by
\begin{equation}\label{eq:weakconditional}
        \mathcal P_c+\sum_i\E F_c(H_i(z_i,W_i^\perp))
                   -m\E F_c(h(N))+m^{-1+o(1)} .
\end{equation}
We assume $\E h(N)<\infty$ so all the integrals exist.
\end{corollary}

\begin{proof}
Given $W$, treat the scores as functions of the projections
$v_i\cdot Z$, with fixed shifts. If $p_i(X)$ are the selection
probabilities then the conditional mass is $T_{\sqrt\theta}p_i(W)$.
For $q=1+1/\sqrt\theta$, hypercontractivity gives
\[
 \E\max_i T_{\sqrt\theta}p_i(W)
        \le m^{(1+o(1))/q}(m^{-1+o(1)})^{1/(1+\sqrt\theta)}
        =m^{-1+o(1)} .
\]
The logarithmic factor in \eqref{eq:weakcompare} costs at most
$O(L^{3/2})$ above $m^{-3}$, with the smaller arguments harmless
by direct maximization. Thus conditional independent replacement
in \eqref{eq:weakcompare} costs $m^{-1+o(1)}$ after integration.

For the resulting independent scores given $W$, write $p_i(x,W)$
for the probabilities of exceeding $x$. For $x\ge c$ put
$\Lambda(x,W)=\sum_i p_i(x,W)$. The error in replacing their
product of nonexceedance probabilities by $e^{-\Lambda}$ is
at most $\tfrac12\sum_i p_i(x,W)^2$. The integral in $x$ of this
error, averaged in $W$, is $m^{-1+o(1)}$. Indeed for each
index use two independent copies of the residual Gaussian, with
the same $W$. Their two scalar projections have correlation
$\theta$ before conditioning. For both scores to exceed $c$
the sum of the projections must exceed $(2-o(1))\sqrt{2L}$.
The expected positive part of the lesser score above $c$ is at
most $m^{-2+o(1)}$ by integrating the same normal tail using the
Lipschitz bound, starting at the required threshold. Finally use
\[
        1-e^{-\Lambda}\le 1-Q(x)
                    +Q(x)(\Lambda-m\PP(h(N)>x)).
\]
The mean tail integral restores the indicated marginals, since
$z_i$ is independent of $W_i^\perp$. This gives
\eqref{eq:weakconditional}.
\end{proof}

\subsection{The price of reserving a label}
\label{sec:weakprice}

Fix $0<b_1<b_2<\infty$. We will refer to the bounded window
\begin{equation}\label{eq:weakpricewindow}
     L=\log m,\qquad \ell=\log L,\qquad b_1\le r\ell\le b_2 .
\end{equation}
Through Section~\ref{sec:weakprecision} we
allow the entire larger range
\begin{equation}\label{eq:weakpricelong}
           m\to\infty,\qquad r\to0,\qquad r\ell\ge b_1 .
\end{equation}
In particular the product $r\ell$ can tend to infinity.
Set $\eps=1/m$, $d=\tail^{-1}(\eps)$, $J=J_r(\eps)$, $s=mJ$.
We now choose the reference score for
Corollary~\ref{cor:weakconditional} by setting
\begin{equation}\label{eq:weakq}
 q(z)=e^{-m\tail(z)},\qquad h(z)=T_r q(z)/s,\qquad
 u=S_r(q)/J .
\end{equation}
The function $q$ is the conditional probability of beating a
Poisson number of independent standard normal competitors with
mean $m$. Let $Q,F_c,\mathcal P_c$ be as in
\eqref{eq:poissfunctional} for the present $h$. In particular
$Q(h(z))=q(z)$. Write
\[
   A_c=m\E F_c(h(N))
       =\int_c^\infty (-\log Q(x))Q(x)\,dx,\qquad
   E_c=\int_0^c Q(x)\,dx .
\]
We define $c_*$ and $T_*$ by
\begin{equation}\label{eq:weakstar}
       2(c_*+A_{c_*})=u,\qquad
     T_*=m\tail(h^{-1}(c_*)),\qquad w_*=e^{-T_*}.
\end{equation}
The price $c_*$ will cancel the coefficient of the number of
reserved labels in \eqref{eq:weakbudget}. Since the gain contains
$e^{-T_*}$, even an error of order one in $T_*$ would affect the
leading constant. We retain the exact Gaussian quantile at finite $m$.

\begin{lemma}\label{lem:weakscale}
The solution $c_*>0$ in \eqref{eq:weakstar} exists and is unique
for large $m$. With $\alpha=(1+r)^{-1}$, $\beta=1-\alpha$,
$\delta=1-2\beta$, $g=\Gamma(1+\alpha)$ and
$L_0=(2/(\delta\Gamma(\alpha)))^{1/\beta}$, one has
\begin{align}
  \mathcal P_c&=u+E_c,\qquad
     u=s_m(r)/(mJ)+O(m^{-1+o(1)})=g^2+O(r/L),\label{eq:weakbase}\\
  c_*&=\tfrac12\delta g^2+O(r/L+e^{-100/r}),\qquad
      T_*=L_0(1+O(\ell^2/L+e^{-100/r})),\label{eq:weakT}\\
  2 E_{c_*}&\sim \frac{2c_* \beta}{T_*}w_* .\label{eq:weakgain}
\end{align}
Here $s_m$ is the stability of the simplex. In particular
$T_*=L^{\log 2/(r\ell)+o(1)}$. If
$|c-c_*|\le C\beta/T_*$, put $T_c=m\tail(h^{-1}(c))$.
Uniformly for bounded $z$,
\begin{equation}\label{eq:weakvariation}
 c=c_*+z\beta c_*/T_*\quad\Longrightarrow\quad
     T_c=T_*-z+o(1),\quad
     E_c/E_{c_*}=e^z+o(1),\quad
     (c+A_c)'=1-T_c e^{-T_c}.
\end{equation}
\end{lemma}

\subsubsection{Scalar estimates}

Write $v=d(z-d)$ and $H(v)=h(d+v/d)$, using primes on $H$ for
derivatives in $v$. For any fixed $C$,
\begin{align}
  H(0)&=\alpha g+O(r/L),\label{eq:weakH0}\\
  (\log H)'(v)
   &=\beta-\frac{r^2 v}{(1-r^2)d^2}+O_C(r/L),
      & |v|&\le C L,\label{eq:weakH1}\\
    c_C r^2 H(v)&\le H''(v)\le C_C r^2 H(v)
      & |v|&\le C L .\label{eq:weakH2}
\end{align}
In fact the upper bound on $|H^{(j)}(v)|$ is $C_C r^j H(v)$ for
$j\le3$ there. At $\zeta(t)=\tail^{-1}(t/m)$, for fixed $B<\infty$
and $L^{-B}\le t\le L^B$,
\begin{align}
 h(\zeta(t))&=\alpha g t^{-\beta}
              \{1+O_B(r(1+|\log t|^2)/L)\},\label{eq:weakhz}\\
 -\frac{d\log h(\zeta(t))}{d\log t}
       &=\beta(1+O_B((1+|\log t|)/L)).\label{eq:weakhzd}
\end{align}

To verify these bounds, use $m q(y)\varphi(y)\,dy=e^{-t}|dt|$
with $t=m\tail(y)$. Integrate the scalar density ratio
\eqref{eq:rareproduct} at first argument $d$ against this measure.
The integral after division by $C_d$ is
$\Gamma(\alpha)+O(r/L)$. Indeed on $t\le L^B$, $B\ge2$, we
have $|y-d|\le C|\log t|/d$ and the logarithm of the ratio of
the two Gaussian hazards is bounded by $C|\log t|/L$, using
$0<\varphi(x)/\tail(x)-x<1/x$ for $x>0$. The integral of the
error against $e^{-t}t^{-\beta}$ is $O(r/L)$. Above this range
use $q(y)\le e^{-L^B}$ and integrate the conditional Gaussian
density. By \eqref{eq:rareJ}, $C_d/(ms)=\alpha^2(1+O(r/L))$.
This proves \eqref{eq:weakH0}.

For $|v|\le CL$ the additional nonconstant tilt relative to the
integral at $d$ is $\exp(rv(y-d)/(d(1-r^2)))$. On $t\le L^B$
it is bounded by $\exp(C' r|\log t|)$. The omitted part remains
negligible, even after multiplication by any fixed power of
$|y|+d$ or $e^{O_C(rL)}$, by the preceding conditional integral.
Thus the tilted distribution has
$\E|y-d|^j=O_{C,j}(d^{-j})$. Differentiating the density gives
\[
          (\log H)'(v)=\frac r{d(1-r^2)}
                        \E[y-r(d+v/d)] .
\]
This proves \eqref{eq:weakH1}. For the second derivative divided
by $H$ take the mean square of the integrand in this formula
including its prefactor, and subtract $r^2/(d^2(1-r^2))$.
This proves \eqref{eq:weakH2} and a third differentiation gives
the asserted upper bound. Mills' bounds give
$d(\zeta(t)-d)=-\log t+O((|\log t|+|\log t|^2)/L)$ on the stated
range. They also give $d\zeta'(t)t=-1+O((1+|\log t|)/L)$.
This proves \eqref{eq:weakhz}--\eqref{eq:weakhzd}.

\begin{proof}[Proof of Lemma~\ref{lem:weakscale}]
The maximum of a Poisson list of mean $m$, with score zero if
the list is empty, has distribution function $Q$ on the positive
axis and mean $m\E[q(N)h(N)]=u$. Hence $\mathcal P_c=u+E_c$.
The identity
\[
       u=\int_0^m e^{-t}h(\zeta(t))\,dt
\]
gives $u=g^2+O(r/L)$ by \eqref{eq:weakhz}. The complementary
tails can be bounded using $h\le 1/s\le m$ at the upper
end of the $t$ range, and at the lower end by
$\int_0^l h(\zeta(t))\,dt\le C l^\alpha$ for $l\le1$.
The latter follows by Cauchy--Schwarz, $u\le1$ by Borell and
\eqref{eq:rarep}. The simplex comparison in \eqref{eq:weakbase}
uses its double integral in \eqref{eq:density}. On
$0<t,w\le 12L$, replacing the probability of no competing label
at either end by $e^{-t-w}$ has relative error $m^{-1+o(1)}$.
Indeed both Gaussian thresholds exceed $\sqrt{2L-O(\ell)}$.
Their joint upper tail is at most $m^{-2+o(1)}$ by the bound
on their sum since $r\to0$. Expanding the logarithm of the
no-exceedance probability gives the estimate. Outside the square
the common-winner mass is at most $2m^{-12}$ and the exponential
weight is at most $m^{-12}$, so both errors are negligible even
after division by $J\ge m^{-2}$. The integral
with $e^{-t-w}$ is exactly $u$ after normalization.

Integration by parts gives
\[
        A_0=\int_0^m (1-t)e^{-t}h(\zeta(t))\,dt .
\]
The integral on the interval of constant $Q$ below
$h(-\infty)=e^{-m}/s$ cancels the endpoint term at $t=m$.
The same evaluation gives $A_0=\beta g^2+O(r/L)$.
Since $(c+A_c)'=1+Q(c)\log Q(c)\ge1-1/e$, the equation has
exactly one positive root and it tends to $1/2$.
For $c$ in a sufficiently small fixed neighborhood of $1/2$,
\eqref{eq:weakhz} brackets $T_c$ between $e^{b'/r}$ and
$e^{B'/r}$ for absolute constants $0<b'<B'$.
These ranks are bounded by fixed powers of $L$ by
\eqref{eq:weakpricelong}. Thus $A_0-A_c\le c T_c e^{-T_c}
=o(e^{-j/r})$ for every fixed $j$, also $o(L^{-j})$ on
\eqref{eq:weakpricewindow}.
Putting \eqref{eq:weakhz} in the equation for $c_*$ gives
\eqref{eq:weakT} upon taking logarithms and dividing by $\beta$.

Finally, on the interval $T_c\le t\le 2T_c$, integrate
$-e^{-t}(d/dt)h(\zeta(t))$ using \eqref{eq:weakhzd}.
The contribution below $h(\zeta(2T_c))$ to $E_c$ is at most
$c e^{-2T_c}$. Translating $t$ by $T_c$ and using the exponential
tail gives $E_c\sim c\beta e^{-T_c}/T_c$ uniformly.
Integrating \eqref{eq:weakhzd} over bounded changes of $T_c$
proves \eqref{eq:weakvariation}.
\end{proof}

\subsection{Accounting for cells far from a half-space}\label{sec:weakcaps}

Continue in \eqref{eq:weakpricelong}. We call a label exceptional
if its fractional indicator $f$ satisfies
\[
       \Delta=1-S_r(f)/J\ge\tau,\qquad \tau=r^{1/8}.
\]
An exceptional cell may receive a substantial contribution from
several different directions. We cover the pieces carrying its
stability by a short list of half-spaces, then assign an affine
score to each half-space.

\begin{lemma}\label{lem:weakcaps}
For $0<r\le1/16$, $d\ge2$ and $0\le f\le1$ of mean at
most $\eps=\tail(d)$ on a positive dimensional Gaussian space,
suppose $S_r(f)\ge u J_r(\eps)$ with $0<u\le1$. There is
a unit vector $v$ such that, with $B_0=\log(e/u)$,
\begin{equation}\label{eq:weakcapture}
     \E\left[f1_{\{d(v\cdot X-d)\ge-CB_0/r\}}\right]
                                       \ge \eps e^{-C B_0}
\end{equation}
for an absolute $C$.
Consequently for any fixed $B>0$ at most $e^{C_B/r}$
half-spaces of the form $d(v_j\cdot X-d)\ge-C_B/r^3$
suffice for their union $U$ to satisfy
$S_r(f1_{U^c})\le J e^{-B/r}$.
\end{lemma}

\begin{proof}
The second assertion follows by removing a captured portion
and iterating \eqref{eq:weakcapture} with $u=e^{-B/r}$.
We prove the first. A preliminary smoothing is important
here. The hypercontractive upper bound $\eps^{2\alpha}$
for the original cell can be arbitrarily large compared
with $J$, even as $r\to0$. Put
\[
      g=T_{1/\sqrt2} f,\quad s_0=2r,\quad p_0=1+s_0,\quad
       \alpha_0=1/p_0,\quad \beta_0=1-\alpha_0 .
\]
Then
\begin{equation}\label{eq:weakcapnorm}
      uJ\le S_{s_0}(g)\le\|g\|_{p_0}^2\le C J .
\end{equation}
Indeed $S_{s_0}(g)=S_r(f)$ and the middle inequality
is hypercontractivity. For the last, the moment of $g$
is maximized by an upper half-space of mass $\eps$:
each positive part expectation $\E(g-x)_+$ is the
supremum in the other set in Borell's two-set inequality,
after subtracting $x$ times its measure. Integrate these
bounds, using monotonicity in the first mass. For the
half-space, $g(y)=\tail(\sqrt2 d-y)$. At $y\le 6d/5$
we can bound this by $C d^{-1}e^{-(\sqrt2 d-y)^2/2}$.
Completing the square gives an upper bound for the
$p_0$-moment of $C d^{-p_0}e^{-p_0 d^2/(2(1+r))}$.
The omitted tail above $6d/5$ is smaller up to a constant.
This proves the last bound by \eqref{eq:rareJ} and
Mills' inequalities (the same integral bounds are uniform
for $d\ge2$, $r\le1/16$).

Apply the path argument to the density $A=g^{p_0}/\E g^{p_0}$
at correlation $s_0$. By \eqref{eq:weakcapnorm},
\[
          Z=S_{s_0}(A^{\alpha_0})=e^{-D},\qquad
                                           0\le D\le C B_0.
\]
Use the tilted Brownian path notation of Lemma~\ref{lem:drift0}
and first assume a smooth positive density as there.
On path pairs write $\Omega=Z\Pi$ and
$C(B)=\sqrt{\alpha_0\beta_0}\,U(B)$ in the Hilbert space $\mathcal H$
of drifts. Then
\begin{align}
 \Omega(E\times F)&\le\mu(E)^{\alpha_0}\mu(F)^{\alpha_0},
   &\E_\Pi\|C(B)-C(\widetilde B)\|_{\mathcal H}^2&\le 2D .
                                                        \label{eq:weakcapcouple}
\end{align}
The first bound is hypercontractivity on paths. For the second,
compensate the product martingale calculation in that lemma by
multiplication by
$\exp(\frac12\int_0^t|C_s(B)-C_s(\widetilde B)|^2ds)$.
The result is a nonnegative local martingale of initial value
one. Apply Jensen under its uncompensated terminal tilt $\Pi$.

We spell out the concentration deduction to retain the dependence
on $D$. For a finite measurable partition $(E_j)$ of the drift
space let $p_j=\mu(C\in E_j)$. By \eqref{eq:weakcapcouple}
and H\"older, with $\delta_0=2\alpha_0-1$,
\[
       \Omega(\text{same part})\le \sum p_j^{2\alpha_0}
                 \le (\sum p_j^2)^{\delta_0} .
\]
The last sum of squares is the collision probability for two
independent $\mu$-paths. The comparison remains valid after
averaging a random partition by concavity. Take any finite rank
orthogonal projection $P$, an independent standard Gaussian $N$
in its range, and an independent uniform angle $\vartheta$.
Split at the sign of
$\cos(\langle N,PC\rangle/R+\vartheta)$, with
$R=32\sqrt{1+D}$. Two projected vectors at distance $a'$ have
collision probability $Q_0(a')\ge 1-a'/R$, by averaging the
angle first. If $a'\ge2R$, then
$Q_0(a')\le(1+e^{-2})/2<3/5$, by the Fourier series of the
square wave. Its correlation is a convex combination of
$e^{-j^2 (a')^2/(2R^2)}$ over positive odd $j$.
Use $n=\lceil 20(1+D)\rceil$ independent splits and take the
joint partition. By \eqref{eq:weakcapcouple} and Jensen, the
left side averaged over splits is at least $e^{-D}(1-1/16)^n$.
The independent collision probability is at most
$\PP_{\mu\otimes\mu}(\|P(C-C')\|\le2R)+(3/5)^n$.
Since $\delta_0\ge 3/4$, the probability is at least
$e^{-C_0(1+D)}$ for an absolute $C_0$. Use increasing finite rank
projections and then fix one of the two vectors. It follows that
there is a deterministic drift $v$ with
\[
          \mu\{\|U-v\|_{\mathcal H}^2\le C(1+D)/r\}
                       \ge e^{-C(1+D)} .
\]

If $P_v$ is Wiener law with drift $v$, Girsanov's formula under
$\mu$ gives $\log(d\mu/dP_v)=M+V/2$, where $M$ is the stochastic
integral of $U-v$ against the innovation Brownian motion under
$\mu$, and $V=\|U-v\|_{\mathcal H}^2$. Since
$\E_\mu e^{M-V/2}\le1$, on an event of $\mu$-probability at
least $e^{-C B_0}$ the likelihood ratio is at most
$e^{C B_0/r}$. Project the restricted measure onto the
endpoint. Its mass is at least $e^{-C B_0}$ and it is
bounded by both $A\,d\gamma$ and $e^{C B_0/r}N(b,I)$ with
$b=\int_0^1v_sds$. Equivalently
\[
   \int\min(A,e^{C B_0/r}G_b)\,d\gamma\ge e^{-C B_0},
              \qquad G_b(x)=e^{b\cdot x-|b|^2/2}.
\]
This passes to nonsmooth $A$ by $L^1$ approximation, using
continuity of $S_{s_0}(A^{\alpha_0})$ as in
Lemma~\ref{lem:drift0}. In fact for a single sufficiently close
approximant the same $b$ works with half the lower bound, by
the Lipschitz property of the minimum. Since
$A^{\alpha_0}G_b^{\beta_0}\ge
e^{-C\beta_0 B_0/r}\min(A,e^{C B_0/r}G_b)$ and $\beta_0\le2r$,
it follows that
\[
                        \E A^{\alpha_0}G_b^{\beta_0}
                                              \ge e^{-C B_0}.
\]

Multiply by $\|g\|_{p_0}$ and return the smoothing
to the exponential. With $w=\beta_0 b/\sqrt2$ this gives
\begin{equation}\label{eq:weakcaptilt}
 \E f(X)e^{w\cdot X-|w|^2/(2\beta)}
       \ge e^{-C B_0}\sqrt J
       \ge c e^{-C B_0}\eps e^{\beta d^2/2},
\end{equation}
where the $u^{1/2}$ from \eqref{eq:weakcapnorm} has
been included in the constant in the exponent.
Here $T_{1/\sqrt2}(G_b^{\beta_0})(X)$ is exactly the
exponential on the left, since $2/\beta_0-1=1/\beta$.

If $K B_0/r\ge d^2/2$ for a large absolute $K$, take the
better sign of any unit coordinate and use $C\ge 2K$ in
\eqref{eq:weakcapture}. Indeed $\E f\ge\eps e^{-C B_0}$ follows
from $uJ\le J_r(\E f)$ and \eqref{eq:rarep}. Otherwise \eqref{eq:weakcaptilt}
forces $w\ne0$ on taking $K$ large. Set $z=w\cdot X/|w|$.
The exponent in \eqref{eq:weakcaptilt} is bounded by
$\beta(z_+)^2/2$. Below $z=d-K B_0/(rd)$ this makes
the contribution at most half the lower bound there.
On the retained cap of $f$-mass $\eps x$, the integral
of $e^{\beta(z_+)^2/2}$ against $f$ is at most
$C\eps e^{\beta d^2/2} x^\alpha$. Indeed the largest
integral is obtained on $0<\tail(z)/\eps\le x$,
where $e^{\beta(z^2-d^2)/2}\le(\tail(z)/\eps)^{-\beta}$.
Consequently $x\ge e^{-C B_0}$, proving the lemma.
\end{proof}

\begin{lemma}\label{lem:weakexception}
Suppose $|c-c_*|\le C\beta/T_*$ and $f$ is exceptional. Use the
caps of Lemma~\ref{lem:weakcaps} with $B=100$ and write
$x=\E[f1_U]/\eps$. On the covered part select one of its caps
and use the affine score in that projection given by
\[
       H_j(z)=1-\tau/32+
            \frac{\tau r^3}{32 C_B}\,d(z-d).
\]
On the uncovered part use $c$. The reward integrated against $f$
is at least $\eps\{c+(1-\tau/16-c)x\}$ and
\begin{align}
 S_r(f)/J-2(1-\tau/16-c)x
                &\le -\tfrac14\tau x+O(e^{-20/r}),\label{eq:weakbad}\\
      m\sum_j\E F_c(H_j(N))&\le e^{-20/r}.\label{eq:weakcapcost}
\end{align}
\end{lemma}
\begin{proof}
The reward bound follows at the lower endpoint of a cap.
By \eqref{eq:rarep}, the triangle inequality and exceptionality,
\[
           S_r(f)/J\le\min\{1-\tau,\ x^{2\alpha}+O(r)\}
\]
where, using $\sqrt{J_r(\eps x)/J}\le(1+Cr)x^\alpha$,
the second entry can more precisely be taken as
$(1+Cr)x^{2\alpha}+C e^{-50/r}$. For $x>0$ the maximum of
$\min\{(1-\tau)/x,(1+Cr)x^{2\alpha-1}\}$ is attained at their
crossing and equals
$(1-\tau)^{(2\alpha-1)/(2\alpha)}(1+Cr)^{1/(2\alpha)}
 \le 1-2\tau/5$
for large $m$. Since $c=1/2+O(r)$, this proves \eqref{eq:weakbad}.

For \eqref{eq:weakcapcost}, a score above $c$ requires
$v=d(z-d)\ge-C/(\tau r^3)$, whose normalized probability is
at most $C\exp(C/(\tau r^3))$. Up to height $1-\tau/64$ the
factor $Q$ is at most $\exp(-\exp(c_1\tau/r))$ for a small
constant $c_1>0$. Indeed \eqref{eq:weakH0}--\eqref{eq:weakH1}
show that $H(-c_2\tau/r)>1-\tau/64$ for small $c_2>0$,
and Mills' bounds give the claimed lower bound on the expected
exceedance count. Above that height the affine score requires
$v\ge C_B/(2r^3)$. The integral of its upper tail after
normalization by $\eps$ is $O(e^{-C_B/(2r^3)})$, by the density
bound $C e^{-v}$. Summation over $e^{C_B/r}$ caps proves the
claim.
\end{proof}

\subsection{Testing the error in the transverse variables}
\label{sec:weaktesting}

For each nonexceptional cell we will correct the projected score
using the transverse part of the common observation. The correction
must recover more than half the quadratic error to give a strict
bound in \eqref{eq:weakbudget}.

For a nonexceptional cell $f$ of mass $\eps$ choose a unit vector
$e$ maximizing $\E f(X)h(e\cdot X)$. Let $z=e\cdot X$, let $Y$
be the transverse input and put $v=d(z-d)$. Set
\[
       g_1=f-q(z),\qquad D=S_r(g_1)/J,\qquad
       \theta=(\log(1/r))^{-1/2}.
\]
Use the common observation $W$ from Corollary~\ref{cor:weakconditional}
and write $W_\perp$ for its projection in the $Y$ coordinates.

\begin{proposition}\label{prop:weaktest}
In the range \eqref{eq:weakpricelong}, $D=O(\tau)$ uniformly
in the dimension and the nonexceptional cell. For each $c$ with
$|c-c_*|\le C\beta/T_*$ there is a score $H_1(z,W_\perp)$ as in
Corollary~\ref{cor:weakconditional} such that
\begin{equation}\label{eq:weaktest}
 \frac1\eps\E\{ f(X)(H_1(z,W_\perp)-h(z))-
                [F_c(H_1(z,W_\perp))-F_c(h(z))]\}
       \ge \tfrac34D-O(e^{-2T_c}+m^{-2}) .
\end{equation}
\end{proposition}

\subsubsection{The test before truncation}

The minimization of $D$ over directions is equivalent to the
maximization defining $z$. For a direction minimizing the half-space
loss of Theorem~\ref{thm:weakprofile}, we have
$S_r(f-1_{\{z\ge d\}})/J=O(\tau)$ by that theorem. Also
$S_r(q-1_{\{z\ge d\}})/J=O(r)$. Indeed $u=1+O(r)$ and
$\E[q1_{\{z\ge d\}}]$ need not be close to $\eps$, but the
smoothed pairing $\langle q,T_r1_{\{z\ge d\}}\rangle/J$
equals $m\int_d^\infty h\,d\gamma_1=1+O(r)$ by
\eqref{eq:weakhz} and its integrated tail bound. By the triangle
inequality $D=O(\tau)$ for the chosen direction.

In the notation of \eqref{eq:weakvectors} put
\[
 B(Y)=\int g_1(z,Y)\psi_z\,d\gamma_1(z)/\eps,\qquad
 K=\eps^2 C_d/J,\qquad
 V=K T_{r/\sqrt\theta}^{Y} B(W_\perp).
\]
All the vector integrals are in $L^2(\gamma_1)$, the Hilbert space
of the $\psi_z$. Write $V_0,V_1,V_2$ for the orthogonal projections
in $W_\perp$ onto the constants, linear functions and degrees
at least two, respectively. Thus $V_2$ includes every degree
above two. By the semigroup identity,
\begin{equation}\label{eq:weaktestpair}
 D=K\|T_{\sqrt r}^Y B\|_2^2
      =\eps^{-1}\E[g_1(z,Y)\langle\psi_z,V\rangle].
\end{equation}
For $H(v)=h(z)$ let $k(v)=H'(v)/H'(0)$. Define
\begin{equation}\label{eq:weaktestb}
 b(v,W_\perp)=
 \langle\psi_z,V\rangle-\langle\psi_d,V_0\rangle
                        -k(v)\langle\psi_d,V_1\rangle.
\end{equation}
The first subtraction costs at most $C e^{-m}$ in
\eqref{eq:weaktestpair} since $\E q=\eps(1-e^{-m})$. The second
costs zero. Indeed the derivative in the choice of axis gives
$\E Y f H'(v)=0$, and $q$ is independent of $Y$. The conditional
expectation of $V_1$ given $Y$ is linear in $Y$.

Write $M=\|V_2\|$, $N=\|V_0\|+\|V_1\|+\|V_2\|$ pointwise.
For $2\le p\le1+\theta/r$, Hilbert-valued hypercontractivity and
the Hermite degrees give
\begin{equation}\label{eq:weaktesthc}
         \|N\|_p\le C\sqrt D,\qquad
         \|M\|_p\le C (rp/\theta)\sqrt D .
\end{equation}
Apply the last smoothing with correlation $1/\sqrt{p-1}$ and
use the extra factor $(p-1)r/\theta$ on degrees at least two.
The same moment bound on $N$ without the factor follows by
treating the three terms separately. This separation of the
linear part is essential when the clipping point of the price
moves.

\subsubsection{Admissibility and the two tails}

Set
\[
       \bar D=\max(D,m^{-1}),\qquad
       a=A/r,\qquad b_+= A/r+12\log(1/\bar D),
\]
where $A$ is a sufficiently large fixed constant. First set $b$
to zero if $N>\bar D^{1/4}$, calling the result $\tilde b$.
On $-a\le v\le b_+$ use $H(v)+\tilde b(v,W_\perp)$, extend
affinely by the two tangent lines outside the interval, then
take the maximum with the constant $c/3$. This defines $H_1$.
The variables $M,N$ in estimates involving the retained part may
be set to zero on the discarded event.

Here are the derivative details. On the indicated interval
$|v|\le 14 L$ eventually. From \eqref{eq:weakvectors} the unit
vectors $\psi_z/\|\psi_z\|$ have inner product at $v,v'$ equal
to $\exp(-r(v-v')^2/(2(1-r^2)d^2))$. Differentiating this
kernel gives derivative norms of orders $j=1,2$ bounded by
$C_j(\sqrt r/d)^j$. Combining with the explicit length yields
\[
   \|\partial_v^j\psi_z\|\le C r^j\|\psi_z\|,\quad
   |k^{(j)}(v)|\le C r^j H(v)\qquad(0\le j\le2)
\]
by $rd^2\to\infty$ and \eqref{eq:weakH0}--\eqref{eq:weakH2}.
Moreover
\[
  \frac{\|\psi_z\|}{H(v)}
    \le C\exp(Cr v^2/d^2+C r|v|/L)\le C_A\bar D^{-o(1)} .
\]
For the last bound use $a^2 r/d^2=O(1/(rL))$ and
$\log(1/\bar D)\le L$. Thus
$|\partial_v^j\tilde b|=o(r^j H(v))$ on this interval. This
proves convexity and monotonicity. The Lipschitz constant in $z$
is at most $m^{o(1)}$ by \eqref{eq:weakH1}, and the value at
$z=0$ is $c/3$ for large $m$. In fact $H(-a)<c/8$ on taking
$A$ large enough, by the same estimate. A score above $c$
requires $z\ge d-a/d$. The hypotheses of the conditional
comparison are satisfied.

On $v<-a$ the new score is $c/3$ and $h\le c/8$.
Both $F_c$ values are zero, so the left side of
\eqref{eq:weaktest} on that range is at least $c p_-/5$ where
$p_-=\E[f1_{\{v<-a\}}]/\eps$. In fact $p_-=O(\tau)$.
To see this, the maximizing direction satisfies
$\eps^{-1}\E f h=(u+S_r(f)/J-D)/2=1+O(\tau)$.
The excess of $h$ above $h(d)$ averaged against $f/\eps$
is $O(r)$ by monotonicity, $f\le1$ and the integrated estimate
at the start of the proof. Since $h(d)=1+O(r)$, this gives
the assertion on $p_-$.

The contribution of $g_1\langle\psi_z,V\rangle$ from this lower
tail, divided by $\eps$, has absolute value at most
\[
                   C\sqrt D\,(p_-^\alpha+q_-^\alpha),\qquad
 q_-=\eps^{-1}\E[q1_{\{v<-a\}}]\le
                   \exp(-\exp(A/(2r))) .
\]
This is \eqref{eq:weaktestpair} with the first factor restricted,
followed by \eqref{eq:rarep}. Take $A$ so large that
$q_-\le e^{-10T_c}$ by \eqref{eq:weakT}. The constant subtraction
costs $C\sqrt D(p_-+q_-)$ there. For the linear subtraction, on each portion put
$B_1(Y)=\int g_1 1_{\rm portion} k(v)\,d\gamma_1(z)/\eps$.
The magnitude of the integrated pairing is at most
$\|T_{\sqrt r}^Y B_1\|_2\sqrt{K D}$ by Cauchy--Schwarz.
Indeed $T_{\sqrt\theta}V_1=Kr\Pi_1 B$ and $\|\psi_d\|=1$.
The key is that $k(v)$ is the pairing of $\psi_z$ with a
fixed vector of bounded norm. Since $q'=m\varphi q$,
\[
 k(v)=
  \frac{\langle\psi_z,\int \psi_y q'(y)\,d\gamma_1(y)\rangle}
       {\langle\psi_d,\int \psi_y q'(y)\,d\gamma_1(y)\rangle}.
\]
The vector in the numerator integral has norm at most $C\eps d$
and the denominator is at least $c'\eps d$. For the upper
bound substitute $t=m\tail(y)$, use $q'(y)=m\varphi(y)e^{-t}$,
$\varphi(y)=t\,(\varphi(y)/\tail(y))/m$, and
$\|\psi_y\|\le t^{-\beta}$ on $0<t<1$.
On $1\le t\le m/2$ use $\|\psi_y\|\le1$ and
$\varphi(y)/\tail(y)\le Cd$. For $y<0$ the Gaussian integral
is negligible since $q\le e^{-m/2}$. The lower bound follows
by restriction to $1\le t\le2$ and \eqref{eq:weakvectors}.
Thus $\|T_{\sqrt r}^Y B_1\|_2$ is at most a constant times the
smoothed norm of the restricted $g_1$, normalized by $\sqrt J$.
This proves the same lower-tail bound as for the unsubtracted
term. In total the omitted signed pairing on $v<-a$ costs at
most
\[
          o(1)(D+p_-)+O(e^{-2T_c}),
\]
since $p_-^{2\alpha-1}=o(1)$. The reward there absorbs the
$p_-$ term.

At the upper end the normalized mass of $v>b_+$ is at most
$C e^{-b_+}$. The absolute contribution to the original pairing
with $b$ is at most $C\sqrt D(e^{-\alpha b_+}+e^{-b_+})$ by
the same vector argument. The actual score and the comparison
function $h$ on this portion cost $O(e^{-b_+/2})$ in normalized
first moment. For the tangent use
$H(b_+)\le C\exp(Cr b_+)$, the derivative bound, and integrate
using $C e^{-v}\,dv$. For $h$ use Cauchy--Schwarz and
\eqref{eq:rarep} as at the start. Since $F_c$ is 1-Lipschitz
these errors are $o(D)+O(m^{-2})$.

On $-a\le v\le b_+$ the replacement of $b$ by $\tilde b$ in
the original pairing costs $o(D)+O(m^{-2})$. Indeed by
\eqref{eq:weaktesthc} at $p=1+\theta/r$ the discarded expectation
of $N$ is at most $C\sqrt D\,\bar D^{\theta/(8r)}$ for large
$m$. In this estimate $N$ refers to the untruncated variable.
The unconditional $v$ law is independent of $W_\perp$, and
the absolute integrand is bounded using $|g_1|\le1$.
The normalized integral of $1+\|\psi_z\|+|k(v)|$ on this interval
is $O(e^{C_A/r})$. On the positive half use $e^{C r v}$
and on the negative half uniform boundedness. Now
$\theta\log(1/\bar D)\to\infty$ since $\bar D=O(r^{1/8})$.
This proves the error bound.

\subsubsection{The cost of the test}

It remains to bound the change of $F_c$ on the central interval.
Replacing $H+\tilde b$ by its maximum with $c/3$ can only help
in \eqref{eq:weaktest} since $F_c$ vanishes there. The derivative
of $F_c$ at $H(v)$ is
$q_c(v)=q(z)1_{\{h(z)>c\}}$ apart from the single jump. Its
difference from $q$ has normalized mass at most $e^{-T_c}$.
On this lower portion of the central interval
$\E_{W_\perp}|\tilde b|\le C_A\sqrt D$ by
\eqref{eq:weaktesthc}, so using $q$ in place of that derivative
costs at most $D/16+C e^{-2T_c}$.

We will prove that the remaining integral of the nonnegative
Taylor remainder is $o(D)$. For $|v|\le A/r$,
\[
     |\tilde b(v,W_\perp)|\le M+C_A r|v|N ,
\]
where $M,N$ are set to zero on discarded inputs. This bound
uses both subtractions at $v=0$. The function $H$ has derivative
at least $c_A r$ on $|v|\le 2A/r$, and $N\le\bar D^{1/4}=o(1)$.
By writing the increment of the derivative of $F_c$ as a
Stieltjes integral, the remainder is at most
\[
          |\tilde b(v,W_\perp)|
             \int_{|u'-v|\le C_A|\tilde b(v,W_\perp)|/r}
                      dq_c(u').
\]
Take the right-continuous version of $q_c$ here, including its
jump at the cutoff. Integrate against the normalized density in
$v$, bounded by $C e^{-v}$, and interchange the integrals.
For fixed $u'$ the range has length at most
$C_A(M/r+N|u'|)$ and $|v-u'|\le C_A M/r+|u'|/2$.
The resulting bound is
\begin{equation}\label{eq:weakremainder}
 C_A e^{C_A M/r}(M^2/r+rN^2)
                 \int (1+|u'|^2)e^{-u'+|u'|/2}\,dq_c(u').
\end{equation}
The integral is bounded uniformly. On the negative part the
support starts at $-O(\ell)$ by \eqref{eq:weakT} and the
inverse hazard estimate. There $q_c(u')\le\exp(-e^{|u'|/2})$
by Mills' bounds, so summing over unit intervals suffices. On
the positive part use total mass at most one.

For every fixed $C'$,
$\E\exp(C'M/r)=O(1)$ for the retained $M$. Indeed, for
$p_0=\lfloor\theta/r\rfloor$, \eqref{eq:weaktesthc} bounds
the terms of the exponential series of orders $2\le j\le p_0$
by $(C''\sqrt D/\theta)^j$. The linear term is bounded in
the same manner. Above $p_0$ use $M\le\bar D^{1/4}=o(\theta)$
to bound successive ratios by $1/2$ for large indices.
Thus by Cauchy--Schwarz and \eqref{eq:weaktesthc} with $p=4$
the expectation of \eqref{eq:weakremainder} is at most
$C_A(r/\theta^2+r)D=o(D)$.

On $A/r\le v\le b_+$, every point between $H$ and $H+\tilde b$
lies above $h(d)$, and $F_c''$ is at most $C/r$ there.
In fact $q'(z)/d$ is bounded on $z\ge d$ and $H'\ge c' r$
up to $v=15L$, sufficient since $\tilde b/H=o(1)$ and
$(\log H)'\ge c'r$. The expectation of $\tilde b^2$ is bounded
by $C D\exp(Crv)$ by \eqref{eq:weaktesthc} and the length
formula. The integral on this positive part is at most
$C(D/r)e^{-A/(2r)}=o(D)$. Collecting these bounds and
\eqref{eq:weaktestpair} proves Proposition~\ref{prop:weaktest}.
\qed

\subsection{The unrestricted gain and the number of exceptional cells}
\label{sec:weakglobal}

Recall from Theorem~\ref{thm:compact} that the unrestricted
optimum $B_m(r)$ is attained in dimension $m-1$. The estimates
below apply to fractional rules in every dimension. We continue
to use \eqref{eq:weakpricelong}--\eqref{eq:weakstar}.

\begin{theorem}\label{thm:weakglobal}
Throughout \eqref{eq:weakpricelong},
\begin{equation}\label{eq:weakglobal}
 \frac{B_m(r)-s_m(r)}{mJ}
     =2 E_{c_*}+O(w_* e^{-10/r})+O(m^{-1+o(1)}) .
\end{equation}
In particular, whenever $\limsup T_*/L<1$,
\begin{equation}\label{eq:weakrelative}
          \frac{B_m(r)-s_m(r)}{s_m(r)}
              \sim \delta\beta\, e^{-T_*}/T_* .
\end{equation}
One may replace $T_*$ in this last formula by $L_0$ if
$L_0\ell^2/L\to0$, in particular whenever
$\liminf r\ell>\log 2$ in this range.

Suppose $\limsup T_*/L<1$ and
$B_m-S_r(f)=o(B_m-s_m)$. Then
\begin{equation}\label{eq:weakcount}
    \#\{i: S_r(f_i)\le (1-r^{1/8}) J\}
                          \sim m e^{-T_*}.
\end{equation}
The average of $S_r(f_i)/J$ among these exceptional cells tends
to zero. In particular replacing $1-r^{1/8}$ by any fixed
number in $(0,1)$ gives the same asymptotic count.
An exactly balanced two-group rule with this many reserved cells
attains \eqref{eq:weakrelative}. If
$\liminf T_*/L>1$ then
\[
       0\le (B_m-s_m)/s_m\le m^{-1+o(1)}
\]
and an exact maximizer has at most $m^{o(1)}$ exceptional labels.
\end{theorem}

\subsubsection{A bound that retains the number of exceptional labels}

Write $\mathcal B$ for the exceptional indices, $p=|\mathcal B|/m$
and $x_i$ for the covered fraction in Lemma~\ref{lem:weakexception}.
For the remaining indices let $D_i$ be the cost in
Proposition~\ref{prop:weaktest}. For every fixed $C$ and
$|c-c_*|\le C\beta/T_*$ we claim
\begin{align}
 \frac{S_r(f)}{mJ}
 &+\frac1{2m}\sum_{i\notin\mathcal B}D_i
   +\frac{\tau}{4m}\sum_{i\in\mathcal B}x_i
 \nonumber\\
 &\le u+2 E_c-p\{2(c+A_c)-u\}
       +O(p e^{-20/r}+e^{-2T_c})+O(m^{-1+o(1)}).
                                                    \label{eq:weakbudget}
\end{align}
The role of the free price $c$ is twofold. At $c_*$ the term
linear in $p$ disappears. A small variation in $c$ then recovers
$p$ itself from the value bound.

For each nonexceptional label use its score $H_i$ from the
proposition, with the \emph{same} common observation $W$.
If the given rule chooses an exceptional label, select a
covering cap on its covered part, with fixed tie breaking,
and the constant $c$ on the remainder. The induced selection
depends only on $X$ and the original randomization. Each
nonconstant action has mass at most $\eps$, including each
of the cap actions. There are at most $m^{1+o(1)}$ of them
and a reward above $c$ requires a scalar projection above
$d-O(1/(\tau r^3 d))\sim d$. Thus
Corollary~\ref{cor:weakconditional} applies. Its right side is
\[
 u+E_c-p A_c
      +\sum_{i\notin\mathcal B}
          \E[F_c(H_i)-F_c(h(z_i))]
      +O(p e^{-20/r})+O(m^{-1+o(1)}).
\]
The actual reward on exceptional choices is at least
$pc+(1-\tau/16-c)\sum_{\mathcal B}x_i/m$. On all remaining
choices apply \eqref{eq:weaktest}. The exact identity
\[
          S_r(f_i)/J=2\eps^{-1}\E f_i h(z_i)-u+D_i
\]
converts the resulting bound to \eqref{eq:weakbudget} by
\eqref{eq:weakbad}. These estimates use no relation between the
chosen projection axes, even for different actions arising
from the same cell.

\subsubsection{Realizing the small gain with integer quotas}

Choose $j=\lfloor m w_*\rfloor$, $k=m-j$, $p=j/m$.
When $j\ge1$ use $A_{k,j}$ of \eqref{eq:rule}, so the ordinary
labels use $k$ independent normal scores and are suppressed on
an event of probability $p$. Let $M_k$ denote their maximum.
If $j=0$ simply use the simplex. We prove
\begin{equation}\label{eq:weakrealize}
 \frac{B_m}{mJ}\ge u+2 E_{c_*}-O(w_*^2)-O(m^{-1+o(1)}).
\end{equation}
For $j=0$ this follows from $E_{c_*}\le c_*w_*$ and
\eqref{eq:weakbase}. Otherwise put $c=c_*$. Then
\begin{equation}\label{eq:weaklowerint}
       \E\max(c,h(M_k))=u+E_c-p A_c+O(p^2+m^{-1+o(1)}).
\end{equation}
Replacing the no-exceedance probability by its Poisson
approximation costs at most
\[
              C m\int_c^\infty \PP(h(N)>x)^2dx=m^{-1+o(1)}.
\]
Indeed $\PP(h(N)>c)=T_c/m$, $T_c=L^{O(1)}$ and
$h$ is $m^{o(1)}$ up to $3d$, with negligible tail beyond
by $h\le m$. Taylor expansion of
$1-\exp(-(1-p)y)$ at $p=0$ costs at most $Cp^2 y^2e^{-y/2}$
for $p\le1/2$. For $y=m\PP(h(N)>x)$ the integral of
$y^2 e^{-y/2}$ over $x\ge c$ is bounded. Use a constant bound
below $h(d)=O(1)$. Above this point we have
\[
          \int_{h(d)}^\infty y\,dx\le m\int_d^\infty h\,d\gamma_1=O(1).
\]
This proves \eqref{eq:weaklowerint}.

The natural probability $\PP(h(M_k)\le c)=(1-T_c/m)^k$
differs from $p$ by at most
$O(m^{-1}+w_*^2 T_c+w_* T_c^2/m)$, since $T_c=T_*$.
To estimate the cost of moving the cutoff to mass $p$, note
that for $j\ge1$, $p\ge w_*/2$ and $p\le w_*$. Both cutoffs
are in $m\tail(z)=T_*+O(1)$ for large $m$, by taking logarithms.
Thus by \eqref{eq:weakhzd} the score on the changed band differs
from $c$ by at most $C\beta/T_*$. The resulting error is
$O(w_*^2+m^{-1+o(1)})$. On the ordinary cells discard the
nonnegative quadratic remainder in the expansion about $q(z_i)$.
Their total stability divided by $mJ$ is at least
\[
  2(u+E_c-p A_c-pc)-(1-p)u-O(w_*^2+m^{-1+o(1)}),
\]
which gives \eqref{eq:weakrealize} by \eqref{eq:weakstar}.
In particular this lower bound does not require any stability
from the reserved group itself.

\begin{proof}[Proof of Theorem~\ref{thm:weakglobal}]
First consider any rule at least as good as the simplex.
Take $c=c_*+\beta c_*/T_*$ in \eqref{eq:weakbudget}. By
\eqref{eq:weakvariation} the coefficient of $-p$ is at least
$c'\beta/T_*$ and $E_c=O(w_*\beta/T_*)$.
Since $T_*=e^{(\log 2+o(1))/r}$ the error $O(p e^{-20/r})$
is absorbed. Thus
\begin{equation}\label{eq:weakcountcoarse}
                 p=O(w_*)+O(m^{-1+o(1)}).
\end{equation}
Return to $c=c_*$ and combine with \eqref{eq:weakrealize}.
Here $w_*^2=o(w_*e^{-20/r})$ uniformly. This proves
\eqref{eq:weakglobal}, and \eqref{eq:weakrelative} follows from
\eqref{eq:weakT}--\eqref{eq:weakgain}. The assertions on the side
$\liminf T_*/L>1$ follow directly.

Suppose $\limsup T_*/L<1$ and the specified accuracy is attained.
Use $c=c_*+z\beta c_*/T_*$ with fixed real $z$. Combining
\eqref{eq:weakbudget}, \eqref{eq:weakrelative} and
\eqref{eq:weakvariation}, then dividing by $2\beta c_* w_*/T_*$,
gives, for every subsequential limit $a$ of $p/w_*$,
\[
                         1\le e^z-za .
\]
Both signs of $z$ tending to zero force $a=1$.
At $z=0$ the nonnegative terms on the left of
\eqref{eq:weakbudget} have sum $o(w_*\beta/T_*)$.
In particular $\sum_{\mathcal B}x_i/(mp)\to0$, and hence the
mean exceptional energy tends to zero by \eqref{eq:weakbad}.
The fixed-cutoff statement follows. This completes the proof.
\end{proof}

\subsection{Locating the exceptional decisions}\label{sec:weakgeometry}

In this section assume $\limsup T_*/L<1$ in
\eqref{eq:weakpricelong}. Write $\mathcal B$ for the exceptional
labels of the rule under consideration, $\mathcal O$ for the
other labels, and choose the deterministic unit directions
$v_i$ of Proposition~\ref{prop:weaktest} for $i\in\mathcal O$.
Put
\[
       M=\max_{i\in\mathcal O}v_i\cdot X,\qquad
       I=\argmax_{i\in\mathcal O}v_i\cdot X,
       \qquad \zeta(t)=\tail^{-1}(t/m).
\]
Ties may be broken by any fixed measurable convention. Let
$J_X$ denote the label drawn from $f(X)$. We next identify the
exceptional event to an error smaller than its probability.

\begin{theorem}\label{thm:weakgeometry}
If $B_m-S_r(f)=o(B_m-s_m)$, then
\begin{align}
 \PP(\{J_X\in\mathcal B\}\triangle\{M\le\zeta(T_*)\})
      &=o(w_*),\label{eq:weaklocation}\\
 \PP(J_X\in\mathcal O,\ J_X\ne I)
      &=o\big(\sqrt{w_*/T_*}\big).\label{eq:weakordinary}
\end{align}
For exact maximizers the following limit holds locally uniformly
for $y\in\R$ at the exceptional quantile
\begin{equation}\label{eq:weakrarevoid}
          \frac{\PP(M\le \zeta(T_*-y))}{w_*}\longrightarrow e^y .
\end{equation}
In particular conditional on an exceptional choice,
$m\tail(M)-T_*$ converges in distribution to an exponential
variable of mean one.
\end{theorem}

\subsubsection{How to use the comparison for actual maxima}

In the proof abbreviate $c=c_*$, $w=w_*$, $T=T_*$,
$p=|\mathcal B|/m$ and $a=\beta c/T$.
All scores in the maxima below depend only on $X$. We may
therefore apply Corollary~\ref{cor:weakconditional} to the
maximizing selection. Each nonconstant action can only win above
a projection threshold $(1-o(1))\sqrt{2L}$, so its probability
is at most $m^{-1+o(1)}$ by its one-dimensional normal law.
The ordinary score $h$ can be used in such maxima by extending
$H(v)$ from $[-A/r,10L]$ by its tangent lines and taking the
maximum with $c/3$. Below the interval neither version beats
the floor in a small neighborhood of $c$. At the upper end
the change in any of the expected maxima or in the sum of the
$F_c$ terms is $O(m^{-3})$ by the bounds at the upper end in
Section~\ref{sec:weaktesting}. When comparing an actual selected
score to a maximum we can always use the original $h$.

Let $K$ denote the maximum of all the cap scores of exceptional
labels, with value $-\infty$ for an empty list. For $c'$ with
$|c'-c|\le C a$, comparison gives
\begin{equation}\label{eq:weakmaxupper}
 \E\max\{c',h(M),K\}\le
       U(c')+O(p e^{-20/r}+m^{-1+o(1)}),\qquad
          U(c')=u+E_{c'}-p A_{c'} .
\end{equation}
This remains true if every cap is raised by $\tau/256$, by
the same proof as \eqref{eq:weakcapcost}, using a height
$1-\tau/128$. At $c'=c$, consider the actual choices with
the unperturbed ordinary scores $h$ and the exceptional cap
or constant scores as in the proof of \eqref{eq:weakbudget}.
Their expected reward is at least
\begin{align*}
 &\frac12\left\{\frac{S_r(f)}{mJ}+(1-p)u\right\}
                  +pc-\frac{1}{2m}\sum_{\mathcal O}D_i
                     -O(p e^{-20/r})\ge U(c)-o(wa).
\end{align*}
Indeed solving the exact identity for $\E f_i h$ subtracts
$D_i/(2m)$, and \eqref{eq:weakbad} pays for the exceptional
energies. The second inequality uses \eqref{eq:weakglobal},
\eqref{eq:weakstar} and $\sum_{\mathcal O}D_i/m=o(wa)$
from \eqref{eq:weakbudget}.
Thus the expected difference between the largest and the selected
reward is $o(wa)$.

\subsubsection{Which group wins}

For $Y_0=\max\{h(M),K\}$ define $P(t)=\PP(Y_0\le t)$.
The upper bound \eqref{eq:weakmaxupper} and the lower bound
at $c$ control the right and left difference quotients of
$\E\max(t,Y_0)$. For each small fixed $b>0$,
\[
 \begin{split}
 P(c+b a)&\le
    \frac{\E\max(c+2b a,Y_0)-\E\max(c,Y_0)}{b a}-P(c),\\
 P(c-b a)&\ge
    \frac{\E\max(c,Y_0)-\E\max(c-2b a,Y_0)}{b a}-P(c).
 \end{split}
\]
First, the difference quotients with increments $\pm b a$
give $P(c)/w\to1$ by letting $b\downarrow0$, since
\[
   U(c+y a)-U(c)=w a(e^y-1+o(1))
\]
for every fixed $y$, by \eqref{eq:weakvariation} and $p\sim w$.
There is no atom around $c$ since each scalar score is strictly
increasing there. The two displayed inequalities then give
\[
     \limsup\PP(|Y_0-c|\le b a)/w=O(b).
\]
On $|Y_0-c|>b a$ selecting the constant instead of a larger
score, or a nonconstant score below the floor when the constant
wins, costs at least $b a$. The expected deficit is $o(wa)$.
The probability of an actual covered exceptional choice is
$\sum_{\mathcal B}x_i/m=o(w a/\tau)=o(w)$ by
\eqref{eq:weakbudget}. Hence the exceptional event agrees with
$\{Y_0\le c\}$ up to $o(w)$ after letting $b\downarrow0$.
The event $h(M)\le c<K$ has probability $o(w)$. Raising every
cap by $\tau/256$ would gain that amount per occurrence in the
maximum, whereas the total possible gain is $o(wa)$.
This gives \eqref{eq:weaklocation}.

\subsubsection{Identifying the ordinary label}

Independently add fair signs times $z$ to the ordinary scores,
where $0<z\le r$ is a scalar. Average over the signs only after
applying the comparison. The change in the upper bound at $c$ is
at most $C z^2/r+O(m^{-1+o(1)})$. To check this, the linear changes
in $F_c$ cancel. For $v<-A/r$ both terms are zero, and for
$|v|\le A/r$ the argument for \eqref{eq:weakremainder} applies
with $M=z,N=0$, including the jump at $c$. For the positive tail
one uses $F_c''\le C/r$ as there, discarding $v>10L$ by its
normalized mass. All thresholds for winning still have the
required lower bound. On the other hand, if the ordinary label
selected by the rule is different from $I$, the expected maximum
exceeds the original selected score in expectation over the signs
by at least $z/2$. Indeed, with probability $1/4$ the sign for
$I$ is positive and that for the selected label negative. The
expected perturbed reward of the selection itself is unchanged.
Consequently
\[
          \tfrac z2\PP(J_X\in\mathcal O,J_X\ne I)
                         \le o(wa)+Cz^2/r .
\]
Take $z=b r\sqrt{w/T}$ and then $b\downarrow0$ to get
\eqref{eq:weakordinary}.

\subsubsection{The distribution across the rare level}

Exact optimality gives a smaller error. Equations
\eqref{eq:weakbudget}, \eqref{eq:weakrealize},
\eqref{eq:weakcountcoarse} and \eqref{eq:weakbad} give
\[
 \frac1m\sum_{\mathcal O}D_i+\frac1m\sum_{\mathcal B} S_r(f_i)/J
      \le C\tau^{-1}(w e^{-20/r}+w^2)+m^{-1+o(1)}
      =o(w a^3).
\]
Discarding all cap scores now costs little in the lower bound
for the maximum. Keep the selected ordinary scores and use the
floor $c$ on every exceptional decision.
By \eqref{eq:weakstar} and the lower bound on $B_m$ we obtain
\begin{equation}\label{eq:weakmaxprecision}
          \E\max(c,h(M))=U(c)+o(w a^3).
\end{equation}

Let $\psi$ be smooth of compact support in $(0,\infty)$.
Perturb the ordinary scalar score to
\[
             h(z)+b a^2 \psi((h(z)-c)/a)
\]
for a fixed sufficiently small $b$, of either sign. On its
support $H'=\Theta(r)$ and $H''=\Theta(r^2)$, so
\eqref{eq:weakH2} ensures convexity for $|b|$ small depending
on $\psi$. The score remains increasing and the winner and
the comparison with $c$ are unchanged. Apply the ordinary-only
version of \eqref{eq:weakmaxupper}. The change on the right,
apart from $O(m^{-1+o(1)})$, is
\[
 (1-p)b a^2 m\int q(z)\psi((h(z)-c)/a)\,d\gamma_1(z)
                                  +O_\psi(w |b|^2 a^3).
\]
Indeed the normalized measure $m\,d\gamma_1$ of the support
is bounded by \eqref{eq:weakvariation}, and $F_c''$ is at
most $C_\psi w/a$ there and throughout the displacement.
Substituting $t=m\tail(z)$ and then $y=T-t$ in the main integral
gives $w\int e^y\psi(y)\,dy+o(w)$ before the outside factors.
Use both signs in the resulting inequality and
\eqref{eq:weakmaxprecision}. We have shown
\begin{equation}\label{eq:weakraremeasure}
 w^{-1}\E\psi((h(M)-c)/a)\longrightarrow\int e^y\psi(y)\,dy .
\end{equation}
Together with $P(c)\sim w$, the negligible cap correction and
the bound on $|Y_0-c|\le b a$, this yields
$\PP(h(M)\le c+y a)/w\to e^y$ for $y\ge0$. To remove the caps
also on a right neighborhood of $c$ in the small-band bound,
notice that $h(M)\le c+b a<K$ gains at least
$\tau/256-b a$ when the caps are raised at the original floor,
or the cap already wins and gains $\tau/256$. The same argument
bounds all cases with $K>c$ and $h(M)\le c+b a$ by $o(w)$.
This justifies passage from smooth tests supported away from
zero to intervals starting at zero.

For $y<0$ use log-concavity of
$F(x)=\PP(M\le x)$, from convexity of the simultaneous half-space
constraints and Pr\'ekopa's theorem. For each bounded real $y$
we have
\[
           h^{-1}(c+y a)=\zeta(T)+(y+o(1))/(dT)
\]
by \eqref{eq:weakhzd} and Mills' formula.
The slope inequality for $\log F$ using the known limits at
$y=0,1$ gives
\[
           \limsup \PP(h(M)\le c+y a)/w\le e^y \quad(y<0).
\]
On the other hand, integrating the distribution from $c+y a$
to $c$ and using \eqref{eq:weakmaxprecision} and
\eqref{eq:weakmaxupper} without cap scores gives
\[
 \liminf \int_y^0 \PP(h(M)\le c+t a)\,\frac{dt}{w}\ge 1-e^y .
\]
Monotonicity and the upper bound force pointwise convergence
throughout the negative half-line, for example by taking
subsequences of bounded monotone functions on each compact
interval. Convergence to the continuous limit is locally uniform.
Use \eqref{eq:weakvariation} to obtain \eqref{eq:weakrarevoid}.
Finally apply \eqref{eq:weaklocation} at the central level and
\eqref{eq:weakrarevoid} with $y\le0$ to obtain the conditional
law. This proves the theorem.
\qed

\subsection{Exponential precision for the exceptional mass}
\label{sec:weakprecision}

We can sharpen both the value estimate and the count by changing
the covering of cells with very small stability. For these cells
it suffices to beat the constant score by order $r$ on a much
wider half-space. Its cost in the comparison is exponentially
small in the rank of the cutoff.

Use \eqref{eq:weakpricelong}. Let $t$ satisfy
$r^A t\to\infty$ for every fixed $A>0$, $t\le L^{B_0}$,
and take
\[
        c=h(\zeta(t)),\qquad 0<c_0\le c\le1/2+C_0r,\qquad
                               D=\min(t,L)
\]
for fixed constants. For a label of mass $\eps$ write
$\vartheta=S_r(f)/J$. The next lemma concerns an exceptional label,
so $\vartheta\le1-\tau$. The small constants may depend on
$c_0,C_0,B_0$ and the lower bound on $r\ell$.

\begin{lemma}\label{lem:weakwide}
There exist constants $\kappa,\nu>0$ with the following property.
One can assign to the label at most $\exp(o(D))$ half-spaces and
one increasing affine score $H_l$ on each of their unit axes,
all with slopes at most $rd$. Select a covering score on their
union and $c$ on the remainder. If the reward integrated against
$f$ is $\eps(c+R)$ and the mass covered is $\eps x$, then
\begin{align}
  2R&\ge \vartheta+4\nu(r x+\tau\vartheta)-O(e^{-\kappa r D}),
                                                  \label{eq:weakwidepay}\\
  2m\sum_l \E F_c(H_l(N))
          &\le \nu(r x+\tau\vartheta)+O(e^{-\kappa r D}).
                                                  \label{eq:weakwidetail}
\end{align}
Exceeding $c$ requires $d(z-d)\ge-2\eta D$ for
$\eta=1/100$. All intercepts have size $m^{o(1)}$.
\end{lemma}

\begin{proof}
Let $\lambda>0$ be small enough in terms of $c_0$ that
\[
     h(\zeta(t/2))\ge c+2\lambda r
\]
by \eqref{eq:weakhzd}. Fix a small $b>0$ depending on $\lambda$.
First suppose $\vartheta\ge b r^2$. Use the caps of
Lemma~\ref{lem:weakexception}. The proof of \eqref{eq:weakbad}
only needs the upper bound on $c$, and the proof of
\eqref{eq:weakcapcost} still applies with the present positive
lower bound. Also $\vartheta\le (1+Cr)x^{2\alpha}+Ce^{-50/r}$
implies $x\ge\vartheta/2$. Thus the margin $\tau x/4$
absorbs both old errors and gives the two estimates on taking
$\nu$ small. The threshold and count bounds hold since
$r^A D\to\infty$ for every fixed $A$.

For $\vartheta<b r^2$, use \eqref{eq:weakcapture} successively
at $u=e^{-\kappa rD}$, with $\kappa$ small enough that
$C\log(e/u)/r\le\eta D$. Take the half-spaces
$v=d(z-d)\ge-\eta D$. At most $e^{C\log(e/u)}=e^{o(D)}$
steps leave energy at most $uJ$. On each axis use
\[
                 H_l(z)=c+\frac{\lambda r}2+
                              \frac{\lambda r}{4\eta D}v .
\]
The gain on the covered part is at least $\lambda r/4$.
By the smoothed triangle inequality and \eqref{eq:rarep},
\[
  \vartheta\le\min(b r^2,3 x^{2\alpha}+2u)
               \le (\lambda/4) r x+2u .
\]
For the second inequality maximize
$\min(br^2/x,3x^{2\alpha-1})$ at the crossing, using
$r^{-O(r)}\to1$ and then choosing $b$ small. This proves
\eqref{eq:weakwidepay}. Up to $v=\eta D$ a positive increment
in $F_c$ requires $v>-2\eta D$ and uses
$Q\le e^{-t/2}$. The normalized probability of this range
is at most $C e^{2\eta D}$ by the density bound $C e^{-v}$.
The normalized integral above $\eta D$ is $O(e^{-\eta D})$
by the same bound and the affine formula. The count of axes
can be absorbed in both estimates. This proves
\eqref{eq:weakwidetail}.
\end{proof}

\begin{proposition}\label{prop:weakexp}
In the range \eqref{eq:weakpricelong} with $\limsup T_*/L<1$,
there is $\kappa_1>0$ such that
\begin{align}
 \frac{B_m-s_m}{mJ}
   &=2E_{c_*}+O(w_* e^{-\kappa_1 r T_*}),\label{eq:weakexp}\\
 \left|\frac{|\mathcal B|}{mw_*}-1\right|+
 \frac{1}{mw_*}\left(\sum_{\mathcal O}D_i+
                  \sum_{\mathcal B}S_r(f_i)/J\right)
     &=O(e^{-\kappa_1 r T_*})                         \label{eq:weakexpmass}
\end{align}
for every exact maximizer, with the sets of labels and costs of
Theorem~\ref{thm:weakglobal}. Moreover the left sides of
\eqref{eq:weaklocation} and \eqref{eq:weakordinary} are respectively
$O(w_* e^{-\kappa_1 r T_*})$ and
$O(\sqrt{w_*}\, e^{-\kappa_1 r T_*})$ for these maximizers.
\end{proposition}
\begin{proof}
Take $c=c_*+z\beta c_*/T_*$ for $|z|\le2$.
Apply Lemma~\ref{lem:weakwide} in the proof of
\eqref{eq:weakbudget}. One change in
Corollary~\ref{cor:weakconditional} is needed. The conditional
price comparison uses only the selected masses, so still costs
$m^{-1+o(1)}$. In the product estimate each auxiliary score
costs at most $m^{-2+4\eta+o(1)}$ by the same two-normal sum
bound, now starting at $d-2\eta D/d$. There are at most
$mp\exp(o(D))$ such scores, so the extra error is
$p m^{-1+4\eta+o(1)}$. The ordinary terms are unchanged.
Consequently, with $T=T_*$ and $w=w_*$,
\begin{align*}
 \frac{S_r(f)}{mJ}+\frac1{2m}\sum_{\mathcal O}D_i+
       \frac{\nu\tau}{m}\sum_{\mathcal B} S_r(f_i)/J
 &\le u+2E_c-p\{2(c+A_c)-u\}\\
 &\quad+O(p e^{-\kappa rT}+e^{-2T})+m^{-1+o(1)} .
\end{align*}
Here $t=T+O(1)$ by \eqref{eq:weakvariation}. In particular
$p m^{-1+4\eta+o(1)}=O(p e^{-\kappa rT})$ since $rT=o(L)$.
Use \eqref{eq:weakcountcoarse}, \eqref{eq:weakrealize} and
this bound at $z=0$. The assumption on $T/L$ absorbs
$m^{-1+o(1)}$. This gives \eqref{eq:weakexp} and the energy and
cost bounds, with a decreased exponent.

For the count put $a=\beta c_*/T$. On this interval
$E_c'=e^{-t}$, $|E_c''|=O(w/a)$ by \eqref{eq:weakhzd},
and $|A_c'|=O(Tw)$. Thus for both signs of $z$,
\[
       0\le 2az(w-p)+O(wa z^2+wa T w|z|+w e^{-\kappa' rT})
\]
for some $\kappa'>0$. Take $|z|=e^{-\kappa' rT/3}$, using
$\log(1/a)=o(rT)$, and decrease the final exponent.
This proves \eqref{eq:weakexpmass}.

For the last assertions we can discard the cap scores entirely.
Use $Y=h(M)$ with $M$ from Section~\ref{sec:weakgeometry}.
At $c_*$ the expected gap between $\max(c_*,Y)$ and the
selection with the floor on all exceptional decisions is
$O(w e^{-\kappa'' rT})$, by the just proved energy bounds,
the scalar identity for the ordinary labels and
\eqref{eq:weakmaxupper} without caps. The same upper bound
$U(c)+m^{-1+o(1)}$ holds throughout the indicated interval
for the expected maximum at floor $c$. Difference quotients
at $c_*$ with increments $\pm a z,\pm 2a z$, $z>0$, as in
the proof of \eqref{eq:weaklocation}, give
\[
 \PP(|Y-c_*|\le a z)
     \le C w\{z+Tw+e^{-\kappa'' rT}/(az)\}.
\]
Outside this band a wrong group costs at least $az$.
Take $z=e^{-\kappa'' rT/3}$. The independent signs argument
for \eqref{eq:weakordinary} gives an upper bound
$C(w e^{-\kappa'' rT}/z'+z'/r)$ for any $0<z'\le r$.
Choosing $z'=\sqrt{rw e^{-\kappa'' rT}}$ completes the proof.
\end{proof}

\section{A partition with one distinguished cell}\label{sec:singpart}
When the predicted mass approaches $1/m$, a single cell can
account for the entire departure from the simplex. We first let
one label play a different role and retain symmetry among the
other labels. This supplies an exact competitor and a reference
correlation $r_c$. The identification of $r_c$ with the first
unrestricted transition will require a separate proof.

\subsection{One distinguished label}\label{sec:one}
Proposition~\ref{prop:onealternative} will separate the two cases
according to the stability of the distinguished cell. A cell
which nearly attains the half-space bound leads back to the
simplex. The alternative leads to a threshold depending on the
full list of ordinary scores.

Put $m=k+1$, with ordinary labels $1,\ldots,k$ and distinguished
label $0$. Let
\[
\begin{gathered}
 V=\mathbf1^\perp\subset\R^k,\qquad X\sim N(0,I_k),\qquad
 V_X=X-\bar X\mathbf1,\\
 M=\max_i(X_i-\bar X),\qquad I=\argmax_i X_i .
\end{gathered}
\]
The domain is $V\oplus W$, where $W$ is an arbitrary finite
Euclidean space. The symmetric group $S_k$ permutes the coordinates
of $V$ and the $k$ ordinary labels. It fixes $W$ pointwise and fixes
label 0. We require equivariance and mass $\eps=1/(k+1)$ for every
label. The input has standard Gaussian measure on this domain.
The raw scores $X_i$ generate the projection $V_X$. If a rule
uses the independent mean $\sqrt{k}\,\bar X$, a unit coordinate
of $W$ supplies it. Let $U_k(r)$ be the supremum over such rules,
including fractional ones, and all $W$.

Changing every $X_i$ to $-X_i$ is permitted. In either orientation
write $P_D$ for the rule choosing 0 on an invariant event $D$ of
mass $\eps$ and $I$ elsewhere. For a unit vector $e$ in $W$, write
$Z=e\cdot W$ with $W$ also denoting the Gaussian on this space.
The simplex member and the constant-score member respectively are
\begin{equation}\label{eq:onebench}
 \begin{aligned}
 C_e&=P_{D_e},\qquad D_e=\{Z\ge M/a_0\},\qquad a_0=\sqrt{1+1/k},\\
 A&=P_{D_L},\qquad D_L=\{T\ge L\},\qquad L=\log(k+1),\\
 T&=-k\log\Phi(\max_i X_i).
 \end{aligned}
\end{equation}
Indeed the extra independent score minus the ordinary average is
a Gaussian of variance $a_0^2$, independent of $V_X$. The variable
$T$ has the exponential law of mean one. The definition of $A$
uses one fixed coordinate, and both comparisons are available as
soon as $\dim W\ge1$. Our upper bounds also hold if $W$ is zero.

The scalar $s$ below is the half-space agreement probability
conditional on one hit. In particular it differs from the
simplex value $s_{k+1}$. We use $\ell=\log L$, $d=\tail^{-1}(\eps)$, $J=J_r(\eps)$,
$s=J/\eps$, $g=\Gamma(1+\alpha)$, $\sigma=\sqrt{1-r^2}$.
Except where specified our range is
\begin{equation}\label{eq:onerange}
            k^{-2}\le r\le B/\ell,\qquad k\to\infty ,
\end{equation}
for any fixed $B>0$. Constants may depend on $B$. The notation
$k^{-A}$ for an exceptional probability permits any prescribed
fixed $A$, increasing the constants in the estimates if necessary.

\subsubsection{Scores and the law of the maximum}
Define $x(t)=\Phi^{-1}(e^{-t/k})$ and
\[
     H(X)=\PP(I(Y)=I(X)\mid X),\qquad
     h(x)=\int\varphi_\sigma(y-rx)\Phi(y)^{k-1}\,dy,\quad
     \varphi_\sigma(z)=\sigma^{-1}\varphi(z/\sigma).
\]
Here $Y$ is the correlated copy of $X$, and $H$ depends only on
$V_X$. The notation $h$ in this section is distinct from the
Gaussian hazard rate.

\begin{lemma}\label{lem:onescore}
In \eqref{eq:onerange} we have
\[
    s_{k+1}=s(g^2+o(r)),\qquad
    h(d)/s=(1+1/k)\alpha g+o(r),\qquad s_k\sim s .
\]
Outside an exceptional event of probability at most $k^{-A}$ one has
$|\bar X|\le C_A\sqrt{L/k}$, $\max |X_j|\le C_A d$, $T\le C_A L$,
and
\begin{align}
 H(X)&=h(x(T))(1+O_A(r k^{-1/4})),\label{eq:oneH}\\
 \log\frac{h(x)}{h(d)}
  &=\beta d(x-d)-\frac{r^2(x-d)^2}{2\sigma^2}
                                +O_A(r|x-d|/d),\quad |x|\le C_A d .
                                                     \label{eq:onehx}
\end{align}
In particular, uniformly on $1\le t\le C_A L$,
\[
       h(x(t))/h(d)=t^{-\beta}(1+o(r)),\qquad
       -\frac{d\log h(x(t))}{d\log t}=(1+o(1))\beta .
\]
Also $h$ increases and $H\ge c_B s$ on the good event.
\end{lemma}

\begin{proof}
For $m=k$ or $k+1$ put $d_m=\tail^{-1}(1/m)$. With $Y_m$
the maximum of $m$ independent standard normals,
$d_m(Y_m-d_m)$ converges to a standard Gumbel random variable
of mean $\gamma_{\rm E}$ and has uniformly bounded absolute
moments of every fixed order. The positive tail at $z$ is bounded
by $e^{-z}$, and the negative tail by $\exp(-e^{z/2})$ for
$0\le z\le d_m^2$, by Mills' inequalities. Beyond this range use
$\Phi(-v)^m\le 2^{-m}e^{-m v^2/2}$.
Since $h(x)=k^{-1}\E[\varphi_\sigma(Y_k-rx)/\varphi(Y_k)]$,
\eqref{eq:rareproduct} at $x=d$ gives
$kh(d)/C_d=1+\gamma_{\rm E}\beta+o(r)=\Gamma(\alpha)+o(r)$.
Indeed the positive exponential in $(Y_k^2-d^2)_+$ has bounded
moments of any fixed order for small $r$, with bounded polynomial
moments of $Y_k^2-d^2$, by the same tail bounds or a change to the
squared Gaussian coordinate. The difference $d-d_k=O(1/(kd))$
is harmless here. The probability measure on $Y_k$ tilted by the
density ratio at $x$ has mean $d+O_A(1/d)$ uniformly in
$|x|\le C_A d$. Relative to the tilt at $d$, its nonconstant
factor is $\exp(r(x-d)(Y_k-d)/\sigma^2)$, controlled by the same
tails. Differentiating $\log h$ thus gives
$r(d-rx+O_A(1/d))/\sigma^2$. This proves \eqref{eq:onehx}.
Monotonicity also follows by translating a single competitor.
For the logarithmic derivative in $t$ use
$-t x'(t)=t e^{-t/k}/(k\varphi(x(t)))=(1+o(1))/d$.
For the value use
$d(x(t)-d)=-\log t+O_A((1+\ell^2)/L)$ on the indicated range.

Here is a useful product estimate, including its precision for very
small $r$. For $y\ge x(C L)$, every product obtained by deleting
at most two factors satisfies
\begin{equation}\label{eq:oneprod}
 \prod_{j\notin E}\Phi((y-r X_j)/\sigma)
     =\Phi(y)^{k-|E|}(1+O_{A,C}(r k^{-1/4}))
\end{equation}
on a common good event. Indeed after clipping $|X_j|$ at $C_A d$
the deviations of the individual upper tails from $\tail(y)$
are at most $r k^{-1+o(1)}$ by differentiation in $r$.
Their unclipped means are $\tail(y)$ and the clipping error is
smaller than any required power by choosing $C_A$ large. Apply
the bounded differences inequality to the sum at threshold
$r k^{-1/4}/10$ on a mesh of step $k^{-8}$ up to $y=C'_A d$.
Interpolation uses the uniform derivative bound $O(k)$ for the
sum and $r\ge k^{-2}$, and above the mesh the tails are negligible.
Removal of two terms is harmless. Taylor expansion of the logarithm
around $\Phi(y)$ now gives \eqref{eq:oneprod}.
For $y<x(C L)$ bound the product by its value at the endpoint.
Choosing $C$ large and integrating proves \eqref{eq:oneH}.
The ordinary typical bounds follow from elementary Gaussian tails
and the exponential law of $T$.

The same proof for $m$ raw scores, with comparison axis $d_m$,
gives
\[
       s_m=\frac{e^{\beta d_m^2}}{m\sigma}
                   \{\Gamma(\alpha)^2+o(r)\}.
\]
Indeed averaging the ratio in \eqref{eq:onehx} contributes
$1+\gamma_{\rm E}\beta+o(r)$ by the maximum tail bounds above.
The discarded exceptional event has negligible effect since
$r\ge k^{-2}$. Apply \eqref{eq:rareJ} to conclude.
\end{proof}

\subsubsection{A log-concave substitute for the maximum tail}
Choose a sufficiently large fixed $C_0$ and set
\[
  \kappa=1-C_0(r+d^{-2}),\qquad
  t_0=\frac{\exp[-\kappa d(M/a_0-d)]}
             {\E\exp[-\kappa d(M/a_0-d)]},\qquad w=t_0^\alpha .
\]
The constant $C_0$ may depend on the exceptional power used below.
The maximum is convex, so $w$ is log-concave for all large $k$.

\begin{lemma}\label{lem:oneweight}
The random variable $t_0$ converges in law to a mean-one exponential,
with convergence of all fixed positive moments. Also
\[
   \E w=g+o(r),\qquad T_r w=g+o(r)
\]
where the second assertion holds off an exceptional event of
probability at most $k^{-A}$. With $C_0$ chosen for that event,
\begin{equation}\label{eq:onemajor}
 \frac{H-h(d)}{s}\ge
 \alpha g(t_0^{-\beta}-1)-o(r)(1+H/s)
    -O_A\big(r(r+d^{-2})\log_+T\big)
\end{equation}
on the good event. For the simplex $D_e$ one has
\begin{equation}\label{eq:onestd}
       \E[(H-h(d))/s\mid D_e]=\alpha g(g-1)+o(r),\qquad
       S_r(1_{D_e})/J=g^2+o(r).
\end{equation}
\end{lemma}

\begin{proof}
The moment statement follows from the same maximum tails as before
and the negligible common mean. In particular $\E t_0\log t_0\to
1-\gamma_{\rm E}$, giving the expansion of $\E w$ by Taylor's
formula. To check the conditional estimate write
$c=\alpha\kappa d/a_0$ and use the part
$\exp(-c\max_i Y_i+c\bar Y)$ of the weight. Completing the square
in $\bar Y$ conditional on $X$ reduces its expectation to that of
$\exp(-c\max_i Y_i)$ times
$\exp(c r\bar X-\sigma^2 c^2/(2k))$. The corresponding unconditional
factor is $\exp(-c^2/(2k))$. The ratio is $1+o(r)$.
Use \eqref{eq:oneprod} with no deleted factors and integrate the
distribution function against $ce^{-cy}dy$. Below $x(CL)$ the
tail is negligible by Cauchy--Schwarz, since $\max_i Y_i\ge\bar Y$
and the square moment of the exponential of the negative average
is bounded on the good event. Increase $C$ to dominate the
normalization, which grows at most polynomially in $k$.

In \eqref{eq:onehx}, for $x\ge d$ the exponent is at least
$\kappa\beta d(x-d)$ by choice of $C_0$. For $x<d$ the possible
loss is bounded by $C_A r(r+d^{-2})(1+\log_+ T)$.
The change of $x(T)$ to $M/a_0$ in the exponent costs
$O_A(r L/\sqrt k)$. The normalizing denominator of $t_0$ tends
to one. Thus the resulting lower bound is
$h(d)t_0^{-\beta}\exp(-o(r)-O_A(r(r+d^{-2})\log_+T))$.
For $T\ge1$ the power of $t_0$ here stays bounded.
For $T<1$ the multiplicative error costs $o(r)H/s$.
In replacing $h(d)/s$ by $\alpha g$ on the difference
$t_0^{-\beta}-1$, the $1/k$ correction is favorable for positive
differences. For negative differences its cost is at most
$O_A(r(1+\ell)/k)$ since $T\le C_A L$.
This proves \eqref{eq:onemajor}.

For the first assertion of \eqref{eq:onestd}, the conditional
density on $V$ is $t_*=\tail(M/a_0)/\eps$. It has the same
limiting law and positive moments as $t_0$. In fact the two
differ by $o_{L^p}(1)$ for each fixed $p$ by Mills' formula and the
maximum tails. Average \eqref{eq:oneH} and \eqref{eq:onehx} against
$t_*$. The first-order term of the ratio minus one is
$\beta\int_0^\infty (-\log t)t e^{-t}\,dt
=\beta(\gamma_{\rm E}-1)$, giving the desired formula.
For the second assertion, the extra Gaussian coordinate in
\eqref{eq:onebench} is an ordinary simplex score after orthogonal
change of variables. By symmetry its self term is
$s_{k+1}/(k+1)$. Apply Lemma~\ref{lem:onescore}.
\end{proof}

\subsection{Aligning the ordinary labels in any representation}
\label{sec:groupalign}

We now let a compact group $\mathcal G$ act orthogonally on
an arbitrary finite-dimensional Gaussian space $\mathcal H$,
fix label 0 and act transitively on the unordered pairs of
ordinary labels. We call this last property 2-homogeneity.
It implies transitivity on ordinary labels when $k\ge3$.
For a general group we may take the closure of its image in
$O(\mathcal H)\times S_k$, by strong continuity in $L^2$.
An equivariant rule $f$ satisfies $f(gx)=gf(x)$ almost everywhere
for each $g$. We retain the masses $\eps=1/(k+1)$ and allow
fractional rules. In formulas concerning events we can draw the
label $J_X$ from $f(X)$ independently at each observation.
Thus $D=\{J_X=0\}$ has conditional probability $f_0(X)$.
Inside Gaussian integrals and smoothing operators $1_D$ denotes
this conditional probability. In particular, for a deterministic
event $E$ we write $\PP(D\triangle E)=\E|f_0-1_E|$. The notation
$J$ without a subscript still refers to $J_r(\eps)$.

An ordinary frame is an equivariant linear isometry
$A:V\to\mathcal H$. Here $A$ as a linear map is local to the
alignment argument. The notation $S_r(A)$ always refers to the
constant-score rule of \eqref{eq:onebench}. In this frame set $V_X=A^\top X$,
$Z=X-A V_X$, $a_i=A P_V e_i/\sqrt{1-1/k}$ and
$z_i=a_i\cdot X$. Then $V_X$ is a standard Gaussian on $V$
independent of the remaining input $Z$. The latter can carry
any representation. We may adjoin an independent common mean
to $V_X$ when using raw scores as in Section~\ref{sec:one}.
Write $v_i=d(z_i-d)$ and $I=\argmax_i z_i$. Define the
ordinary transfer and its cost by
\begin{gather}
 E_i=f_i-(1-f_0)1_{\{I=i\}},\quad
 e=\PP(J_X\ne0,\ J_X\ne I),\qquad Q=\sum_{i=1}^k S_r(E_i),
                                                   \label{eq:groupchange}\\
 \theta=\sum_{j=1}^k f_j\min(1,r(v_I-v_j)),\qquad
 u_w=\E w\theta .                                      \label{eq:groupcost}
\end{gather}
Here $w$ is an invariant weight, specified below.
The ordinary transfers have mean zero separately by transitivity
and sum to zero pointwise. Write $\Psi_R'=\chi_R$ with
$\Psi_R(0)=0$, as in Lemma~\ref{lem:weakstrip}.
Choose the frame to maximize
\begin{equation}\label{eq:groupframe}
 \E\left[\sum_{i=1}^k f_i\Psi_R(v_i)+f_0\Psi_R(v_I)\right]
\end{equation}
over ordinary frames when they exist. This is a continuous
maximization on a compact set. The second term treats a decision
for label 0 as a decision for the leading ordinary label for the
purpose of alignment only.

\begin{lemma}\label{lem:groupframe}
In \eqref{eq:onerange} suppose
$S_r(f)\ge s_{k+1}-o(rmJ)$, $m=k+1$. Then ordinary frames exist
for all sufficiently large indices and in every maximizing
frame of \eqref{eq:groupframe} we have $e=o(1)$ for each fixed
$R$. In that frame
\begin{equation}\label{eq:grouptangent}
    \E E_i\chi_R(v_i)Z=b\quad(i\le k),\qquad
    \E E_i\chi_R(v_i)(V_X-(a_i\cdot X)A^\top a_i)=0
                  \quad(i\le k)
\end{equation}
for a common vector $b$.
\end{lemma}

\begin{proof}
By equality of the ordinary energies, Borell's bound on label 0
and Lemma~\ref{lem:onescore}, each ordinary cell has
$\Delta_i=1-S_r(f_i)/J=O(r)$ and
$\limsup\Delta_i/(2r)\le1-\gamma_{\rm E}$.
For one such cell choose a minimizing direction in
Theorem~\ref{thm:weakprofile} restricted to the fixed space of
its stabilizer. The conclusion $2l-\Delta_i=o(r)$ holds with
this restriction. In fact the preliminary tight direction belongs
to the fixed space by Theorem~\ref{thm:weakrare} and the proof
of \eqref{eq:weakloose}. The minimizer in that space still has
$l=O(r)$. The moment in \eqref{eq:weakaxis} is invariant under
the stabilizer, so vanishing against fixed tangent directions
makes it zero in the entire tangent space.

Transport this direction to obtain an equivariant list $u_i$.
Let $W$ denote the scalar function in the proof of
Theorem~\ref{thm:weakvalue}. Conditional on an ordinary choice,
\[
 \E[W(d(u_{J_X}\cdot X-d))\mid J_X\ne0]
          =1-\Delta_1/(2r)+o(1)\ge\gamma_{\rm E}-o(1).
\]
The maximum of the scaled projections of these $k$ vectors
has the stochastic upper bound used in \eqref{eq:weakmax} with
$\kappa=0$. To see this we may adjoin unused dimensions and
one repeated vector to obtain $m$ vectors. The conditioning has
vanishing effect on a test cut off below because
$\PP(J_X=0)=\eps$ and the positive parts are uniformly integrable.
As in \eqref{eq:weakattain}, equality is necessary. The maximum
therefore has the standard Gumbel limit and the gap between it
and the chosen projection goes to zero in probability. By Lemma~\ref{lem:weakvoid} the probability that the two
largest scaled projections differ by at most $\delta$ tends
to zero as $k\to\infty$ and then $\delta\downarrow0$. In particular the largest projection
recovers the ordinary choice up to $o(1)$ error.

By 2-homogeneity the Gram matrix of $(u_i)$ has constant
off-diagonal entry $\rho$. This entry is less than one for all
large $k$, since a list of identical vectors cannot have the
stated maximum limit. The vectors $(u_i-\bar u)/\sqrt{1-\rho}$
have Gram matrix $P_V$, so they are $AP_Ve_i$ for an ordinary
frame. Centering and scaling preserve the winning index. For
that frame the difference between \eqref{eq:groupframe} and
$\E\Psi_R(v_I)$ is $o(1)$, since $\Psi_R$ is bounded. The latter
expectation does not depend on the frame. In any maximizing frame
the gap of the top two transformed scores has vanishing small-gap
probabilities, by strict increase of $\Psi_R$ and the ordinary
Gaussian order statistics limit. Thus $e=o(1)$ in that frame.

For the first moments, the list $b_i=\E E_i\chi_R(v_i) Z$
is equivariant in the complement. Unless it is constant, its
centered Gram matrix is a positive multiple of $P_V$, so
$b_i-\bar b$ is a common positive multiple of $A'P_V e_i$ for
an equivariant isometry into the complement. Varying $A$ through
$A\cos t+A'\sin t$ gives a strictly positive derivative of
\eqref{eq:groupframe}. Indeed we may subtract $\E\Psi_R(v_I)$,
whose derivative is zero, and then only the transfers $E_i$
remain. Differentiation holds by Gaussian integrability and
uniqueness of the winner almost everywhere. This proves the
first identity. For the second put
$M_{ij}=\E E_i\chi_R(v_i)(V_X)_j$. This matrix commutes with
the label action, has zero row sums, and by transitivity also
zero column sums. Its skew part generates admissible rotations
in $V$. Differentiating along this rotation forces the skew
part to be zero, since the derivative, up to a nonzero scalar,
is its squared Hilbert--Schmidt norm. By 2-homogeneity the
off-diagonal entries of the symmetric matrix agree. Thus each
row is parallel to $P_Ve_i$ as claimed.
\end{proof}

\subsubsection{The cost of all ordinary transfers}

We use the following events defined in $V_X$. On $\mathcal B$
we require
\[
 M\ge d-C\ell/d,\qquad
 \max_i |(V_X)_i|\le C d,\qquad
       \prod_i\Phi((d-r(V_X)_i)/\sigma)\ge c .
\]
Choose $C$ large and $c$ small enough that these conditions with
$C/2,2c$ hold except on probability $k^{-60}$. This follows
from Lemma~\ref{lem:onescore}, the maximum tails and the common
mean bound in that lemma. Changing the common shift by
$O(\sqrt{L/k})$ changes the logarithm of the product by $o(1)$,
using $k^{-1+o(1)}$ for the density of a single factor on
the indicated range. Put
\[
             w_0=(k s d^2)^{-1},\qquad
       w=1\ \text{on }\mathcal B,\qquad w=w_0\ \text{elsewhere}.
\]
For large indices $0<w_0\le1$ and $w_0^{-1}=k^{o(1)}$.
In the window \eqref{eq:onewindow} we will also use a smaller
weight, setting $w=w_0$ on
\begin{equation}\label{eq:groupmask}
            \{T_r1_{D_*}>s k^{-\xi r}\}
\end{equation}
for a sufficiently small constant $\xi>0$. This option is used
only after the reference event in Section~\ref{sec:oneorder} is
constructed. By \eqref{eq:oneupper} for that event, the probability
is at most $k^{-1-\xi}$, also when the threshold is divided by
any fixed constant after decreasing $\xi$.

\begin{lemma}\label{lem:grouptransfer}
For either weight in the aligned frame of Lemma~\ref{lem:groupframe},
\begin{equation}\label{eq:grouptransfer}
                       Q\le (o(1)+\eta_R)s u_w,\qquad
                        \eta_R\longrightarrow0 .
\end{equation}
\end{lemma}
\begin{proof}
Use $z=z_i$ as first coordinate and for the other $k-1$ labels
let $M_{-i}$ denote their maximum after centering within those
labels. It is independent of $z$. Set
\[
       v_0=d\left(\sqrt{(k-1)/k}\,M_{-i}-d\right).
\]
Then $v_i\ge v_0$ exactly when $I=i$. For a transfer between $I$
and $j$ the absolute distance from the threshold for either
affected label is at most $v_I-v_j$. Therefore
\[
   \E|E_i|/\eps=2e/(k\eps)=o(1),\qquad
   \sum_i\int w\min(1,r|v_i-v_0|)\frac{|E_i|}{\eps}\,d\gamma
                  \le 2u_w/\eps .
\]
The moment assumptions on $v_0$ follow from the maximum estimates
of Section~\ref{sec:one}, by using the independent common mean,
or by a union bound for the positive tail.

We check the weight assumptions of Lemma~\ref{lem:weakstrip}.
Off the strip the exceptional relative mass is at most $2k^{-59}$
or $O(k^{-\xi})$, respectively, the second case occurring only
for $r\asymp1/\ell$. On the strip we can bound $w$ below by one
except for a set of transverse inputs of probability $O(k^{-\eta})$
for some fixed $\eta>0$, where we use $w_0$. Indeed discard first
$|v_0|>\eta_0 L$ for an arbitrarily small fixed $\eta_0>0$.
On the remaining fibers the strip has conditional probability
at least $\eps k^{-2\eta_0}$ by the normal density formula.
Changing $z$ within the strip changes $M$ and the individual
centered coordinates by at most $2/d$, and changes the sum of the
absolute coordinate increments by at most $4/d$. If the stronger
conditions for $\mathcal B$ hold anywhere on the strip the ordinary
ones hold throughout, by the density bound for the product above.
If \eqref{eq:groupmask} holds anywhere on the strip, it holds with
threshold divided by two throughout, by the $r/\sigma$-Lipschitz
property of the inverse-normal transform and Mills' estimates.
Divide the exceptional probabilities by the conditional lower
bound and take $2\eta_0<\xi$ when using the second weight.
This proves the required moment bounds.

It remains to bound the subtracted linear moments. By
\eqref{eq:grouptangent} the only one is $b$, and
\[
      kb=\E\sum_{j\le k}f_j(\chi_R(v_j)-\chi_R(v_I))Z .
\]
For $t\ge0$ we have
$\min(1,Ct/R)^2\le C(1/R+r)\min(1,rt)/r$.
Take the scalar projection in the direction of $b$ and apply
Cauchy--Schwarz with weight $w$ and the gap. Since
$\|w^{-1}\|_2$ stays bounded and $Z$ is Gaussian,
$k^2|b|^2\le C(1/R+r)u_w/r$. Summing the squared bounds
\eqref{eq:weakstrip} proves \eqref{eq:grouptransfer}.
\end{proof}

For clarity, the elementary gap bound for the ordinary comparison
is recorded here. Writing $h_i=T_r1_{\{I=i\}}$, for the first
weight (and hence also the second),
\begin{equation}\label{eq:groupgap}
       \sum_{j\le k}f_j(h_I-h_j)\ge c s w\theta .
\end{equation}
Indeed for $a=X_I-X_j\ge0$, in raw coordinates exchange the
two labels at the second observation to get
\begin{equation}\label{eq:ordswap}
 h_I-h_j=\E[1_{\{I'=I\}}(1-e^{-ra(Y_I-Y_j)/\sigma^2})\mid X].
\end{equation}
On $\mathcal B$ use means $r(V_X)_i$ (the common shift does
not matter), and require $Y_I\ge d$, $Y_j\le d/2$, all other
coordinates at most $d$. This has probability at least $c s$
by the product bound and Mills' inequalities, using $r\ell=O(1)$.
Everywhere one can instead require the independent noise in $I$
to exceed $d$, in $j$ to be negative and all others at most $d$.
This gives probability at least $c/k$ and gap at least $\sigma d$.
Since $v_I-v_j=da/\sqrt{1-1/k}$ we obtain \eqref{eq:groupgap}.

Let $R_i(D)=f_0 1_{\{I=i\}}$ and $P_D$ be the rule giving
probability $f_0$ to label zero and the rest to $I$. The sum
of the nonconstant energies of $R_i(D)$ is bounded by
\[
         k\{J_r(\eps/k)-(\eps/k)^2\}
                  \le r J k^{-1+o(1)}
\]
by integration of the bivariate density in $r$.
Thus for $R$ sufficiently large, first fixed and then $k$ large,
the exact expansion and Cauchy--Schwarz give
\begin{equation}\label{eq:ordreduce}
       S_r(f)\le S_r(P_D)-c s u_w+r J k^{-1+o(1)} .
\end{equation}
Here the cross term from the removals is bounded by twice the
square root of $Q$ times the square root of their nonconstant
energy. The term $rJ k^{-1+o(1)}$ is the cost of the removals.
It will disappear in the final comparison with an exact
maximizer.

\subsection{Two alternatives for the distinguished cell}\label{sec:onesplit}

We continue in \eqref{eq:onerange}, with the ordinary frame and
general representation of Section~\ref{sec:groupalign}. Here the
weight called $w$ reverts to $t_0^\alpha$ from Section~\ref{sec:one}.
For an invariant event $D$ of
mass $\eps$ put
\[
   \Delta=1-S_r(1_D)/J,\quad H_D=\E[H\mid D],\quad
   p_u=\PP(T\ge u\mid D).
\]
When $\Delta=o(1)$ the distinguished cell retains almost all
of the possible agreement of a half-space. A cell cut out by
a low maximum instead reduces $H_D$, the agreement lost on
ordinary labels. The exact tradeoff is \eqref{eq:oneinsert}.

The notation $\PP(\,\cdot\,\mid D)$ includes an independent mean
coordinate if it is needed to define $T$. For fractional $D$ this
is the probability law with density $f_0/\eps$. The inequalities
below apply to fractions by integrating the set comparisons over
levels, using concavity of $J_r(a,b)$ in either variable separately
for the two applications of Jensen in a two-set comparison.

\begin{lemma}\label{lem:onetail}
If $F\subset\{T\ge u\}$, $\PP(F)=p\eps$ and $1\le u\le L$, then
\begin{equation}\label{eq:onetail}
   \sqrt{S_r(1_F)/J}\le
       (1+Cr)e^{-\beta u/2}p^\alpha+O(k^{-8}).
\end{equation}
In particular, for all $1\le u\le L$,
\begin{equation}\label{eq:onepay}
 \Delta\ge 1-\big(1-p_u(1-e^{-\beta u/2})\big)^2-C r,
 \qquad p_u\le C(\Delta+r)/\min(ru,1).
\end{equation}
\end{lemma}

\begin{proof}
The box $B_u=\{X_i\le x(u),\,i\le k\}$ has mass $e^{-u}$.
By \eqref{eq:oneprod} its conditional probability at the second
end given the first input equals $e^{-u}(1+O(r k^{-1/4}))$
except on a set of probability at most $k^{-60}$, uniformly in
$u$. Thus the probability of two boxes is
$e^{-2u}(1+O(r k^{-1/4}))$. Under this conditioning each marginal
probability of $F$ is at most
$p\eps e^u(1+O(r k^{-1/4}))+O(k^{-55})$.
Apply Lemma~\ref{lem:twoblock} with the box indicators.
The additive error costs $O(k^{-8})$ in the assertion because
$J_r$ is 2-Lipschitz and $J\ge\eps^2$.
For $1\le u\le L/2$ the Mills estimates of
\eqref{eq:rareJ} give, for $0<z\le e^u$,
\[
       \sqrt{J_r(\eps z)/J}\le z^\alpha
                     \exp(Cr(1+u)/L).
\]
For $z\ge1$ use
$d_{\eps z}^2-d^2\le-2\log z+C(\log z)/L$, from
$0<h(x)-x\le 1/x$ for the Gaussian hazard rate, and for $z<1$
use the proof of \eqref{eq:rarep}. For $u>L/2$,
hypercontractivity gives the same bound with exponential factor
$\exp(Cr(1+\log L))$, by \eqref{eq:rareJ}. In each case the
factor $e^{-u}$ from the boxes absorbs the error, leaving
$e^{-\beta u/2}$. The small relative error in the argument of
$J_r$ may be removed by scaling the larger half-space indicator.
This proves \eqref{eq:onetail}. Use the triangle inequality for
$\|T_{\sqrt r}1_D\|_2$ and \eqref{eq:rarep} for the complementary
piece. Since $x^\alpha=x+O(r)$ for $x\in[0,1]$, both claims in
\eqref{eq:onepay} follow.
\end{proof}

For $R_i(D)=1_D1_{\{I=i\}}$ the exact identity is
\begin{equation}\label{eq:oneinsert}
 S_r(P_D)=s_k-2\eps H_D+S_r(1_D)+\sum_{i\le k}S_r(R_i(D)).
\end{equation}
The last sum is $\eps^2/k+o(rJ)$ uniformly over $D$.
Indeed its excess over the constant term is at most
$k(J_r(\eps/k)-(\eps/k)^2)=O(r L k^{-1+o(1)}J)$, by integration
of the bivariate density in the correlation parameter.
Thus
\begin{equation}\label{eq:onestdcomp}
 S_r(P_D)\ge s_{k+1}-o(rJ)
 \ \Longrightarrow\
 \frac{S_r(1_D)}{J}
 \ge g^2+2(H_D-h(d))/s-2\alpha g(g-1)-o(r).
\end{equation}
In particular $H_D=O(s)$. Write $b=\lim r\ell$ after taking
a subsequence.

\begin{proposition}\label{prop:onealternative}
Suppose $S_r(P_D)\ge\max(s_{k+1},S_r(A))-o(rJ)$. For $b=0$
it suffices that $S_r(P_D)\ge s_{k+1}-o(rJ)$. The benchmarks
may use an additional independent coordinate. After passage to a further
subsequence one of the following holds.
\begin{enumerate}
\item $b\le\log 2$, $\Delta=O(r)$ and
$\PP(D\triangle D_e)=o(\eps)$ for a fixed-space unit vector $e$
which may vary with $k$.
\item $b\ge\log 2$, $S_r(1_D)=o(J)$ and
$\log T/\ell\to1$ in probability given $D$.
\end{enumerate}
In the first alternative the fixed space cannot be zero.
\end{proposition}

\begin{proof}
First suppose $b>0$. Put $u=\ell^3$ and take $p_u\to p$.
The triangle inequality and \eqref{eq:onetail} give
$S_r(1_D)/J\le(1-p)^2+o(1)$. The score estimates give
$H_D/s\ge 1-p+p e^{-b}-o(1)$, using $h$ increasing and
$T\le C L$ outside a negligible set. For $D_L$ the corresponding
limits are $0,e^{-b}$. Thus \eqref{eq:oneinsert} and
\eqref{eq:onestdcomp} give
\[
     \max(0,1-2e^{-b})
           \le p^2-2p e^{-b}.
\]
The left side is the larger of the two endpoint values of the
strictly convex quadratic on the right. Hence $p\in\{0,1\}$,
even when the endpoint values coincide. For $p=1$ we must have
$b\ge\log 2$ and $H_D/s\to e^{-b}$. The lower bound for the
score on $T\le L^{1-\eta}$ is strictly larger for each $\eta>0$,
proving the second assertion. For $p=0$ we have $b\le\log 2$,
$\Delta=o(1)$ and $H_D/s\to1$. When $b=0$, monotonicity and
the same estimates give $H_D/s\ge1-o(1)$ directly and
\eqref{eq:onestdcomp} gives $\Delta=o(1)$.

We strengthen the remaining conclusion to $\Delta=O(r)$.
By \eqref{eq:onestdcomp} and the uniform lower bounds for $H$,
\[
 \Delta\le C r+2(1+o(1))
           \E[(1-T^{-\beta})_+\mid D].
\]
The omitted conditional probability at $T>C L$ is at most
$e^{-C L}/\eps=o(r)$ for $C>3$ by \eqref{eq:onerange}.
Fix a large constant $K$ and put $u_0=\min(L,K/r)$.
On $T\le u_0$, the conditional expectation of $\log_+T$
is bounded above by
\[
  \log M_0+C(\Delta+r)
       \left(\frac{1}{r M_0}+1+\log_+ K\right)
\]
for any fixed $M_0>1$, by integrating \eqref{eq:onepay} against
$du/u$. Here and below an expectation restricted to an event uses
its indicator. If $u_0=L$, the remaining integrand on
$[L,C L]$ is at most $C r\ell$, and its contribution is
$O(r\ell(\Delta+r)/\min(rL,1))=o(\Delta+r)$, because $rL\le K$.
If $u_0=K/r<L$, then $p_{u_0}=o(1)$ by \eqref{eq:onepay}.
The first inequality there gives
\[
      (2(1-e^{-K/3})-o(1))p_{u_0}\le\Delta+Cr.
\]
The remaining integrand is bounded by $1-e^{-b}+o(1)\le1/2+o(1)$.
Take $K$ large, then $M_0$ large. The coefficient of $\Delta$
on the right is strictly less than one. This proves $\Delta=O(r)$
and also $\E[\log_+T\mid D]=O(1)$ by another integration, since
$r\ell=O(1)$.

Apply Theorem~\ref{thm:weakrare} to $D$. Write $z$ for the coordinate
on its new fixed axis, and $Y$ for the transverse variables.
In applying Lemma~\ref{lem:tiltrigid} we put all remaining fixed
coordinates in $W'$ and the entire complement of the fixed space,
including $V_X$, in the other block of that lemma. Use $A_1(Y)$ for the
transverse density denoted by $A$ in \eqref{eq:rarevertical}. It is
uniformly integrable under the standard Gaussian. Put
\[
        U=\E[A_1 t_0^{-\beta}],\quad
        F=A_1/t_0,\qquad
        d\nu= w(Y)w(Y')\,d\gamma_r(Y,Y')/Z_0 ,
\]
where $Y'$ is a correlated copy, $Z_0=S_r(w)=g^2+o(r)$ and $\mu$
is the first marginal of $\nu$. Since $\E_D\log_+T=O(1)$, where
$\E_D$ denotes conditional expectation, \eqref{eq:onemajor} gives
\[
  (H_D-h(d))/s\ge\alpha g(U-1)-o(r),\quad
  U=1+O(r),\qquad
  \E_\mu F=(gU+o(r))/Z_0 .
\]
Here $U\le1+O(r)$ follows from \eqref{eq:onestdcomp} and the first
inequality. For the opposite bound use
$(1-t_0^{-\beta})_+\le\beta\log_+t_0$ and
$\log_+t_0\le C(1+\log_+T)$ on the good event. For the last equality
use $T_r w=g+o(r)$ there. All contributions of exceptional sets
in these estimates are $o(r)$ by H\"older, since $A_1\le1/\eps$,
$w$ and $t_0^{-\beta}$ have bounded moments of each fixed order
for large $k$, and we can take $A$ in the exceptional power as
large as needed. For $t_0^{-\beta}$ this uses the upper Gumbel tail.

With $R$ as in \eqref{eq:rarevertical}, we now have
\begin{align*}
 g^2+2\alpha g(U-g)-o(r)
 &\le S_r(1_D)/J\\
 &\le S_r(A_1^\alpha)-\E[R T_r A_1^\alpha]+o(r)\\
 &\le Z_0(\E_\mu F)^{2\alpha}-\E[R T_r A_1^\alpha]+o(r)\\
 &= g^2+2\alpha g(U-g)-\E[R T_r A_1^\alpha]+o(r).
\end{align*}
The third line applies Lemma~\ref{lem:twoblock} to $F^\alpha$,
since $A_1^\alpha=w F^\alpha$. The last line uses
$(U-g)^2=O(r^2)$. Thus the loss at each step is $o(r)$. In particular
$\E[R T_r A_1^\alpha]=o(r)$, and the two-block inequality for
the normalized density $F/\E_\mu F$ has deficit $o(r)$.

The measures $F\,d\mu$ and $A_1\,d\gamma$ differ by $o(1)$ in
total mass norm. Indeed $t_0^{-\beta}$ tends to one under
$A_1\,d\gamma$ in probability by uniform integrability, and
$U\to1$ gives $L^1$ convergence in that measure. Use the same
bound for $T_r w$ as above. Since $A_1$ is uniformly integrable
and $t_0$ stays away from zero in probability, $F$ is uniformly
integrable under $\mu$. Apply Lemma~\ref{lem:tiltrigid} to
$F/\E_\mu F$. Because the fixed coordinates are independent of
$V_X$ under $\mu$ as well as under $\gamma$, it follows that
\[
          A_1=t_* \exp(c\cdot W'-|c|^2/2)+o_{L^1(\gamma)}(1),
                       \qquad |c|=O(1).
\]
Indeed $d\mu/d\gamma=w T_r w/Z_0=t_*+o_{L^1}(1)$.
The $o(r)$ vertical loss recovers the upper intervals with these
fiber lengths, as in the last paragraph of the proof of
Theorem~\ref{thm:weakrare}. These agree up to $o(\eps)$ in mass
with the simplex event of axis $(\sqrt{1-|c|^2/d^2},c/d)$ in the
fixed space. To verify this last assertion condition on $V_X$.
The threshold is $M/a_0=d+O_{\PP}(1/d)$ under $t_*\,d\gamma$.
Use the transverse half-space calculation there with this threshold
in place of $d$, so the transverse shift differs from $c$ by
$o_{\PP}(1)$ and the changed variance tends to one. The integrand
in total variation is bounded. This proves the first alternative.
\end{proof}

\subsection{Exact comparison in the first alternative}\label{sec:onelocal}

In the first alternative the distinguished cell is already
close to $D_e$. The direction $e$ can still rotate within
the fixed space. We choose it by a second maximization so
that the transverse moment in \eqref{eq:weakstrip} vanishes.
We retain the ordinary frame of Lemma~\ref{lem:groupframe}. The auxiliary common mean used to generate
the raw scores is independent of the actual inputs. All conditions
on $D$ and modifications of labels are understood for fractional
rules as in Section~\ref{sec:groupalign}.

\begin{proposition}\label{prop:onelocal}
Suppose the first alternative in Proposition~\ref{prop:onealternative}
holds along a sequence in \eqref{eq:onerange}. For large indices
there is a fixed-space axis $e'$ such that
\begin{equation}\label{eq:grouplocal}
       s_{k+1}-S_r(f)\ge c(JD_f+s u_w),
       \quad D_f=\frac1\eps\E |F|w\min(1,r|v-v_0|),
\end{equation}
where $F=f_0-1_{D_{e'}}$, $v=d(e'\cdot X-d)$,
$v_0=d(M/a_0-d)$, and $w$ is the first transfer weight of
Section~\ref{sec:groupalign}. In particular equality with the
simplex value requires $f=C_{e'}$.
\end{proposition}

\begin{proof}
Maximize $\E f_0\Psi_R(d(e'\cdot X-d))$ over fixed-space unit
vectors, with $R$ fixed sufficiently large. We have
$\E |F|/\eps=o(1)$. To check this, replace $f_0$ in the test
by the original event $1_{D_e}$ at cost $o(\eps)$ uniformly in
$e'$. For this original event the best test is in direction $e$
by conditional upper-tail rearrangement. More explicitly, with
$v_e=d(e\cdot X-d)$, its loss in using $e'$ equals
\[
 \tfrac12\E[(1_{\{v_e\ge v_0\}}-1_{\{v\ge v_0\}})
                 (\Psi_R(v_e)-\Psi_R(v))]\ge0
\]
by exchangeability. If $d|e-e'|$ stays bounded below this loss
is at least $c\eps$. Restrict to $|v_0|\le1/4$, $1<v_e<2$,
$v<-1$. Conditional on $v_e$ the mean of $v$ is
$(e\cdot e')v_e-d^2(1-e\cdot e')$ with standard deviation
$d\sqrt{1-(e\cdot e')^2}$. The conditional probability of the
last inequality is bounded below. Hence $d|e-e'|\to0$. The
symmetric difference now has mass $o(\eps)$ by first restricting
to bounded $v_0,v_e$ under the original event and then using
the bounded density near the threshold in these coordinates
and the conditional normal formula. Tightness under that event
follows from the maximum tails and the bound on $t_*$ in
Lemma~\ref{lem:oneweight}.

With $Y$ the complement of $z=e'\cdot X$, the vector
$\E F\chi_R(v)Y$ is zero. Indeed it is fixed by the group,
its fixed components vanish by differentiating the test, and
the subtracted event itself has zero such components by
independence. All hypotheses of Lemma~\ref{lem:weakstrip}
hold with $a=\eps$. Here $w$ depends only on $V_X$ and the
moment assumptions follow from the maximum bounds. Moreover
the action on $Y$ is transitive on $I$ and preserves the fibers
of $F$ and the threshold. Thus
\[
 S_r(F)+\sum_i S_r(F1_{\{I=i\}})
                   \le (o(1)+\eta_R)J D_f .
\]
Together with Lemma~\ref{lem:grouptransfer} this gives
$S_r(f-C_{e'})\le(o(1)+\eta_R)(J D_f+s u_w)$ by the triangle
inequality after smoothing.

The linear loss satisfies
\[
      \langle T_r C_{e'},C_{e'}-f\rangle
                      \ge c(JD_f+s u_w).
\]
Indeed use the ordinary scores $(V_X)_i$ and the extra score
$a_0 z$, which give the probabilities in a simplex after removal
of a common shift. The exchange argument of \eqref{eq:ordswap}
applies to the largest and any other score. On $\mathcal B$ the
largest is at least $d-C\ell/d$ and all losers are at most $Cd$,
including the extra score if it loses. The same events as in
\eqref{eq:groupgap} give $c s$ times the gap truncated after
multiplication by $rd$. The possible extra distribution factor
for a losing label is bounded below by a positive constant since
$r=o(1)$. Off $\mathcal B$ the elementary bound $c/k$ replaces
$c s$. If a nonleading ordinary label is chosen when the extra
score wins, the full gap dominates each of the two constituent
gaps. This proves the bound. The exact quadratic expansion gives
\eqref{eq:grouplocal} on fixing $R$ large enough and then taking
$k$ large.
\end{proof}

\subsection{Concentration in the second alternative}\label{sec:oneactual}

The second alternative initially locates only the scale of
$\log T$. We now locate the event itself, in relative measure
and in the cost of changing labels. For an invariant event $D$
of mass $\eps$ in any of our representations, write
\begin{equation}\label{eq:oneprice}
   G_D=\max_{1\le i\le k}(h_i-T_rR_i(D))-T_r1_D,\qquad
   \lambda_D=\text{a lower $\eps$-quantile of }G_D .
\end{equation}
In particular $H-2T_r1_D\le G_D\le H$.

\begin{lemma}\label{lem:groupcut}
Suppose $b_1\le r\ell\le b_2$ for fixed $0<b_1<b_2<\infty$.
Suppose further that
\begin{equation}\label{eq:onebarrier}
                 S_r(P_D)\ge S_r(A)-J k^{-1/4}.
\end{equation}
If $\PP(T<\sqrt L\mid D)=o(1)$, then
\begin{align}
 \PP(D\triangle D_L)&\le \eps k^{-cr},&
  S_r(1_D)&\le J k^{-cr},\label{eq:onefine}\\
 \E[1_{D\triangle D_L}H]&\le J k^{-cr},&
           |\lambda_D-h(x(L))|&\le s k^{-cr}\label{eq:onefine2}
\end{align}
for some $c>0$. Here $1_{D\triangle D_L}=|f_0-1_{D_L}|$.
\end{lemma}

\begin{proof}
Positive constants $c$ in powers $k^{-cr}$
can be decreased at any occurrence. These bounds are smaller
than every negative power of $L$.

By \eqref{eq:oneinsert}, \eqref{eq:onebarrier} and Borell's
bound we first have $H_D=O(s)$, since $H_{D_L}=O(s)$.
Using \eqref{eq:oneH}, equal masses and
$\sum_i S_r(R_i(D))=\eps^2/k+O(rJ k^{-1+o(1)})$ gives
\begin{equation}\label{eq:onecutloss}
 \frac2J\E[1_{D\triangle D_L}|h(x(T))-h(x(L))|]
                         \le S_r(1_D)/J+O(k^{-1/5}).
\end{equation}
Put $p=\PP(T<\sqrt L\mid D)=o(1)$. On this portion the absolute
difference is at least $c s$ since $b_1>0$. On the other hand
\eqref{eq:onetail} and \eqref{eq:rarep} give
$S_r(1_D)/J\le C p^{2\alpha}+C e^{-c r\sqrt L}$.
Since $2\alpha-1\to1$ and $p=o(1)$, the first term is $o(p)$.
Absorbing it yields $p\le C e^{-c r\sqrt L}$.
Repeat with $T<L/2$ where the difference is at least $c r s$ by
Lemma~\ref{lem:onescore}. Its relative mass is already at most
$C e^{-c r\sqrt L}/r$ by \eqref{eq:onecutloss}, so the first
term can again be absorbed. This proves the second estimate in
\eqref{eq:onefine}. The loss is at least $c r s\,\min(1,|T-L|)/L$
on $T\le C L$ by monotonicity and the derivative estimate.
Since $\PP(|T-L|\le v)\le C\eps v$ for $v\le1$, we obtain the
mass bound by taking $v=k^{-c' r}$ with $c'$ small and using
the loss bound on the complement. The triangle inequality
$H\le |H-h(x(L))|+h(x(L))$ now gives the first estimate of
\eqref{eq:onefine2} by \eqref{eq:onecutloss}.

For the price note that, for some $\eta>0$,
\begin{equation}\label{eq:oneupper}
   \PP(T_r1_D>s k^{-\eta r})\le k^{-1-\eta}.
\end{equation}
Indeed $\|T_r1_D\|_{1+1/r}\le\sqrt{S_r(1_D)}$ and
$\sqrt J/s=k^{-\beta+o(r)}$, with $(1+1/r)\beta=1$.
Thus $|G_D-H|\le 2s k^{-\eta r}$ off this exception.
Compare the lower $\eps$-quantile
with $h(x(T))$ by \eqref{eq:oneH}. On either side of $L$ the
interval of length $k^{-\eta/2}$ has probability at least
$\eps k^{-\eta/2}/2$, and the score change there is
$O(s k^{-\eta/2})$. This proves \eqref{eq:onefine2} and gives
$\lambda_D>0$ for all large $k$.

\end{proof}

For later use, \eqref{eq:onecutloss} holds under the value condition
\eqref{eq:onebarrier} alone. Thus the hypothesis on $\PP(T<\sqrt L\mid D)$
can also be verified by proving $S_r(1_D)=o(J)$, since the cost on
$T<\sqrt L$ is at least $c s$ per unit of mass.

\subsection{The location and order of the crossing}\label{sec:onecrossing}

A sign change in the asymptotic gain locates a possible
transition. To prove uniqueness we also need a slope estimate,
uniform over the competitors localized in Lemma~\ref{lem:groupcut}.
At a common correlation $r$ put
\[
   D_f(r)=\frac{S_r(f)-s_{k+1}(r)}{J_r(1/(k+1))}.
\]
Here $D_f$ denotes a normalized gain, unrelated to the local loss
used in Section~\ref{sec:onelocal}.

\begin{lemma}\label{lem:oneslope}
On $b_1\le r\ell\le b_2$ for any $0<b_1<b_2<\infty$,
\begin{align}
 D_A(r)&=g^2\left(\delta-\frac{2L^{-\beta}}{\Gamma(\alpha)}\right)
                                      +O(\ell^2/L),\label{eq:oneasym}\\
 D_A'(r)&=\frac{2\alpha^2 g^2 L^{-\beta}}{\Gamma(\alpha)}
                                         \ell+O(1).\label{eq:oneprime}
\end{align}
At any such $r$, for any $f=P_D$ satisfying
\eqref{eq:onefine}--\eqref{eq:onefine2}, with the partition held fixed,
\begin{equation}\label{eq:oneactualslope}
    |D_f(r)-D_A(r)|+|D_f'(r)-D_A'(r)|\le k^{-c r}
\end{equation}
for some $c>0$, uniformly for all sufficiently large $k$.
\end{lemma}

\begin{proof}
We include details of differentiation since an error in the
stability itself cannot simply be differentiated. In the notation
of Section~\ref{sec:maxima} use $t=k\tail(x)$ and $w=k\tail(y)$
only within this integral calculation. The density for the same
winner is $c_k\psi_k$ of \eqref{eq:psi}. Write
$q=\Phi^{-1}(e^{-L/k})$, $Q=k\tail(q)=L+O(L^2/k)$.
By \eqref{eq:split} and the exact adjacent difference,
\begin{align*}
 D_A(r)
 =\frac{c_k}{kJ}\int\psi_k
   \left((k+1)(1-B_r(x,y))-1
                    -k1_{\{\max(t,w)\ge Q\}}\right)\,dt\,dw
                  + B_r(q,q)^k/J .
\end{align*}
The last term and its derivative are $O(k^{-cr})$, by the
two-box bound or \eqref{eq:oneprod}, Plackett's identity
$\partial_r B_r=b_r$ and $|J'/J|=O(L)$.
Also $c_k/(kJ)=\alpha^2+O(1/L)$ with derivative $O(1)$.
For the derivative use \eqref{eq:rareproduct} integrated over
the unit square in the two tail masses divided by $\eps$.
The derivatives of the hazard correction and the last exponential
are bounded by $C(1+|\log u|+|\log v|)^2/L$ there, by Mills'
bounds, and $d_k^2-d^2=O(1/k)$.

On $0<t,w\le12L$ we make the replacements below with errors
$O(k^{-1+o(1)})$ also after differentiation. The error is
relative in the first formula and absolute in the second.
\[
          B_r^{k-1}\ \longmapsto\ e^{-t-w},\qquad
           (k+1)(1-B_r)\ \longmapsto\ t+w .
\]
Indeed $x,y\ge\sqrt{2L-O(\ell)}$, and both the joint upper tail
and $b_r(x,y)$ are bounded by $k^{-2+o(1)}$ uniformly.
The integral outside this square, including its derivative, is
negligible. To see this without a boundary estimate, integrate
the two probabilities for the common winner and for the adjacent
difference in the original Gaussian law. The excluded event
has probability $O(e^{-12L})$ for $k$ and for $k+1$ scores, and
the $L^2$ norm of the logarithmic density derivative is
$O(\sqrt k)$ by independence of coordinate pairs. The original
probabilities are divided by $J\ge\eps^2$.

On the square, with $P=1+|\log t|+|\log w|$, the factor of
\eqref{eq:factor} obeys
\[
       |F_k-1|+|\partial_r F_k|\le C P^2/L .
\]
Use $|\log(h(d_k)/h(x))|\le C|\log t|/L$ and
$|x-y|\le CP/\sqrt L$, where $h$ is the Gaussian hazard.
Differentiating $(tw)^{-\beta}$ costs one additional factor $CP$.
The integrals of all fixed powers of $P$ with respect to the two
gamma densities are bounded. On the cutoff part they are
$O_j((1+\ell)^j/k)$ for the $j$th power by translation past $Q$.
Thus replacing $F_k$ by 1 costs $O(\ell^2/L)$ and the derivative
error is $O(\ell^3/L)$. Extending the resulting gamma integrals
to infinity costs exponentially little. The first integral is
$(2\alpha-1)\Gamma(\alpha)^2$, and the subtracted part is
$2\Gamma(\alpha)L^{-\beta}(1+O(1/L))$ up to an overlap $O(1/k)$.
The derivative of the cutoff integral is obtained by integrating
$\log t$ against its tail, with $\log(Q+v)=\ell+O((1+v)/L)$.
Since $\beta'=\alpha^2$, this proves the first two assertions.

For the last assertion apply \eqref{eq:oneinsert}.
For a fixed set $F$ (or a fixed fractional indicator), the
Hermite series and monotonicity of its derivative give
\[
     0\le\partial_r S_r(1_F)\le C L S_{r+1/L}(1_F).
\]
For $F=D,D_L$ the right side is $O(J k^{-cr})$ by
\eqref{eq:onefine}, \eqref{eq:rarep} at $r+1/L$, and the
two-box estimate, since $J_{r+1/L}(\eps)\le C J$ by
\eqref{eq:rareJ}. Here use the triangle inequality with the
symmetric difference of $D,D_L$. The terms $R_i$ are smaller
still by their masses.

For the linear term we use $|\partial_r H|\le C L^2 H+k^{-10}$
on $\max|X_i|\le 12d$. To verify this, integrate the shifted
density of the winning coordinate over $y$, with the conditional
distribution functions of all other coordinates as factors.
On $|y|\le20d$ the logarithmic derivative of the density is
$O(L)$, and for a distribution factor $p=\Phi((y-rX_j)/\sigma)$
the absolute derivative is bounded by $C L(1-p)$, by Mills'
inequalities. For $p\ge1/2$ this gives a logarithmic derivative
bounded by $CL|\log p|$ and for $p<1/2$ the same bound follows
by using the lower tail instead. The product $P$ therefore
has derivative bounded by $CLP|\log P|$. Split at $P=k^{-20}$.
The remaining tails of the scalar integral are negligible by
the Gaussian density and the crude $O(k(1+|y|+d)^2)$ bound on
the absolute derivative of the product. Off the input bound
use Cauchy--Schwarz, since the conditional Gaussian logarithmic
density derivative has second moment $O(k)$ averaged over $X$.
Now \eqref{eq:onefine2} gives the required estimate for the
derivative of the linear difference. The undifferentiated
difference follows from the same bounds. This proves
\eqref{eq:oneactualslope}.
\end{proof}

\section{The curved branch and its effective dimension}\label{sec:curvedpart}
The second candidate must choose an event of prescribed small
mass. Even if its mass is known, replacing it by a box loses
information about the other scores. We construct the event in
the space of centered ordinary scores, prove strict optimality
there and show why access to additional coordinates cannot help.
The boundary of this event will distinguish the exact answer from
the constant-score example.

\subsection{The problem without a fixed direction}\label{sec:oneinvariant}

We now identify the maximizing rule on the broken-symmetry side.
The proof will also give an iteration for computing it. In
Sections~\ref{sec:oneinvariant}--\ref{sec:onetrace} fix
$0<b_1<b_2<\infty$ and let
\begin{equation}\label{eq:onewindow}
                   b_1\le r\ell\le b_2,\qquad k\to\infty .
\end{equation}
We first work on $V$ alone, so $W=0$. The simplex on $k+1$
labels cannot be realized there. Write $U_k^0$ for the maximum
in this space. All estimates will be uniform on
\eqref{eq:onewindow}.

\begin{lemma}\label{lem:invariant}
If $D\subset V$ is invariant under the coordinate permutations and
has mass $\eps$, then $S_r(1_D)=o(J)$.
\end{lemma}
\begin{proof}
Take $t=A/L$ for an arbitrary fixed $A>0$. We claim that
$T_{\sqrt t}1_D/\eps\to1$ in $L^2$. At $2t$ in place of $t$
its norm is bounded by $e^{2A}$ by hypercontractivity, so it
suffices to check each fixed positive Hermite degree $j$.
Indeed the squared norm above degree $n$ at $t$ is at most
$2^{-n}e^{4A}$ by comparison with $2t$.
The degree-one projection vanishes. For $j\ge2$, let $P$ be
an invariant polynomial of pure degree $j$ in the Hermite
expansion with $\|P\|_2=1$. Its tensor of derivatives of order $j$
has Hilbert--Schmidt norm $\sqrt{j!}$, and as a linear map from
$V$ into the tensors of order $j-1$ has norm
$\sqrt{j!/(k-1)}$. Indeed its Gram operator commutes with every
permutation and hence is scalar on $V$. The tensor
$\nabla^{j-1}P$ is this map applied to a standard Gaussian.
Gaussian Lipschitz concentration gives
\[
 \|\,|\nabla^{j-1}P|_{\rm HS}\,\|_p\le C_j(1+\sqrt{p/k})
                    \qquad (p\ge2).
\]
For any earlier tensor field $U$ in this sequence use
$\|\,|U|\,\|_p\le\E |U|+C\sqrt p\,\|\,|\nabla U|_{\rm HS}\,\|_p$.
For example, subtract the value on an independent copy by Jensen
and integrate along the quarter-circle between the two Gaussians.
The velocity at each angle is an independent Gaussian, so the
moment bound follows by conditioning and Minkowski. The means
are bounded by the $L^2$ norms of the derivative tensors, bounded
in terms of $j$ by the Hermite expansion. Thus
\[
             \|P\|_p\le C_j p^{(j-1)/2}(1+\sqrt{p/k}).
\]
Apply this with $p=L$ to the normalized degree-$j$ projection of
$1_D$ when nonzero. Its pairing with $1_D/\eps$ is bounded by
$e\|P\|_L$, by H\"older. Multiplication by $t^{j/2}$ proves the
claim.

Split off a common input of variance $t$, as in
Section~\ref{sec:weakrare}. With $u=(r-t)/(1-t)$ and
$B=T_{\sqrt t}1_D/\eps$,
\[
 S_r(1_D)\le\E J_u(\eps B)
      \le J_u(\eps)\E\max(1,B^2)=(1+o(1))J_u(\eps).
\]
The second inequality uses scaling and the fractional half-space
bound. By \eqref{eq:rareJ},
$J_u(\eps)/J\to e^{-2A}$, since $d^2/L\to2$ and
$(r-u)L\to A$. Let $A$ grow.
\end{proof}

\subsubsection{A starting event}

Let $D^{(0)}=\{M\le q^0\}$, with $q^0$ chosen for mass $\eps$.
In the raw coordinates
\begin{equation}\label{eq:oneinit}
 \PP(D^{(0)}\triangle D_L)\le \eps k^{-1/2+o(1)},\qquad
 S_r(P_{D^{(0)}})=S_r(A)+O(Jk^{-1/3}).
\end{equation}
Indeed outside a set of probability $k^{-30}$ the maximum and
centered maximum differ by at most $C\sqrt{L/k}$. The probability
that the raw maximum lies within $2C\sqrt{L/k}$ of $x(L)$ is
$O(\eps L d\sqrt{L/k})$ by its density. This first compares
with the event $\{M\le x(L)\}$, and changing the threshold to
the correct quantile at most doubles the disagreement. On
$\max_i |X_i|\le 10d$, $H\le k^{-1+o(1)}$ by comparison with
independent normals shifted by at most $10rd$, or by
Lemma~\ref{lem:onescore} outside an additional exceptional set.
Use \eqref{eq:oneinsert}, Cauchy--Schwarz and \eqref{eq:rarep}
for the quadratic terms to get the second assertion.

\begin{proposition}\label{prop:onezero}
Every $D\subset V$ invariant under all permutations, of mass
$\eps$ and satisfying \eqref{eq:onebarrier}, satisfies
\eqref{eq:onefine}--\eqref{eq:onefine2}.
\end{proposition}
\begin{proof}
Use Lemmas~\ref{lem:invariant} and \ref{lem:groupcut} and the
observation following the latter.
\end{proof}

\subsection{Order in the gaps between successive ranks}\label{sec:oneorder}

For $x\in\R^k$ write $x_{(1)}\ge\cdots\ge x_{(k)}$ in decreasing
order and set $a_j=x_{(j)}-x_{(j+1)}$, $1\le j<k$. We call an
event in $V$ a lower set in the gaps if its indicator is a
nonincreasing function of these $k-1$ nonnegative numbers, modulo
null sets. The order condition makes the construction compact.
The strict comparison in Section~\ref{sec:onetrace} will allow
arbitrary competing events.

For an invariant event $D$ in $V$ of mass $\eps$, let
\[
 F_i=D^c\cap\{I=i\},\quad
 P_i=T_r1_{F_i}-T_r1_D,\quad G_D=\max_i P_i,\quad
 \mathcal T D=\{G_D\le\lambda_D\},\qquad \PP(\mathcal T D)=\eps .
\]
These are functions and events on the raw scores ignoring their
common mean. On $I=i$ we have $G_D=P_i$, by interchanging the
labels at the second observation. Indeed an assignment of the
largest second score to $i$ has at least the weight of the
assignment obtained by interchanging $i$ with any other label,
and $D$ is invariant. Each $P_i$ is real analytic by Gaussian smoothing and
nonconstant by injectivity. Every level of $G_D$ lies in a
finite union of null levels of these functions. Thus $G_D$
has no atoms, and its continuous image of the connected
domain is an interval. This proves uniqueness of the quantile.

\begin{lemma}\label{lem:oneorder}
For any lower set in the gaps, $G_D$ is nondecreasing in all the
gaps. In particular $\mathcal T$ preserves the class of lower sets.
On the chamber $I=i$ one has
\[
             \partial_i G_D\ge\partial_i T_r1_{F_i}\ge0 .
\]
\end{lemma}
\begin{proof}
In an ordered chamber the distributional gradient of $1_{D^c}$ is
a positive measure times a unit normal $N$ whose components, in
rank order, satisfy
\[
            \sum_{p=1}^j N_p\ge0\quad (1\le j<k),
                        \qquad\sum_{p=1}^kN_p=0.
\]
Increasing gap $j$ amounts to increasing all the first $j$
coordinates equally. Local finite perimeter follows directly by
slicing along the gap coordinates, since on each line the
indicator jumps at most once. The resulting variations on a ball of radius
$R\ge1$ are $O_k(R^{k-1})$, also after summing the finitely many
chambers. Across the walls the two traces agree by reflection.
These facts also follow by integrating on the chambers and
taking one-sided traces along the gap axes. For $1_{F_i}$ keep
the same interior gradient only where $i$ has rank one, and add
on the walls with $i$ tied for first with $l$ the nonnegative
trace times $(e_i-e_l)/\sqrt2$ against area. All the Gaussian
integrals of these measures converge.

Fix a point $x$ in decreasing order with $i$ first. For any
initial segment $B$ of its labels differentiate in the direction
$1_B$. For $T_r1_{D^c}$ the derivative is $r$ times the average
of the directional derivative measure against the density of
$N(rx,\sigma^2I)$. At a fixed ordered point $y$ on the interior
surface sum over the assignments of its ranks to labels, with
weights proportional to
$\exp((r/\sigma^2)\sum_l x_l y_l)$. The probabilities that rank
$p$ belongs to $B$ decrease with $p$ because for $p<q$ exchanging
assignments in which $p$ is outside $B$ and $q$ is inside
cannot decrease the weight. Summation by parts with the prefix
inequalities for $N$ gives a nonnegative contribution. For
$T_r1_{F_i}$ repeat with the first rank assigned to $i$. The
probability for the first rank is one and the remaining ones
are still nonincreasing. The wall contributions are nonnegative
as well since $i\in B$. Adding the two derivatives gives the
conclusion for $G_D$, including on closed ordered chambers by
continuity from the interior.
\end{proof}

\begin{lemma}\label{lem:oneref}
There is a lower set $D_*$ in the gaps, of mass $\eps$, with
$\mathcal T D_*=D_*$ and
$S_r(P_{D_*})\ge S_r(P_{D^{(0)}})$. Its distinguished boundary
is the level $G_{D_*}=\lambda_{D_*}$ in the sense made precise
below, with $\lambda_{D_*}\asymp s$.
\end{lemma}
\begin{proof}
The class of lower sets is compact in the metric
$\PP(D\triangle E)$ for fixed $k$. Indeed
in each bounded rectangle of gap space a diagonal subsequence
converges on the rational interior points for monotone
representatives. The two monotone extensions coincide almost
everywhere, by taking lines parallel to $(1,\ldots,1)$ and
squeezing by rational points on both sides. The gaps have a
density. Thus one can maximize $S_r(P_D)$ on the lower sets of
the prescribed mass. This class contains $D^{(0)}$ since
$M=\sum_j(k-j)a_j/k$.
Replacing $D$ by $\mathcal T D$ increases the linear functional
with scores $T_rP_D$ strictly unless $D=\mathcal T D$ in measure.
The quadratic remainder is nonnegative. Apply
Lemma~\ref{lem:oneorder}, \eqref{eq:oneinit} and
Proposition~\ref{prop:onezero}. This yields the assertion about
the quantile. The description of the level follows from the
next lemma.
\end{proof}

\subsubsection{A lower bound on the derivative, including the tails}

Use $D=D_*$, $G=G_{D_*}$ and $\lambda=\lambda_{D_*}$. Take
$R_0=d/(12r)$, $R_j=2^j R_0$ for $j\ge0$, and
$|x|_\infty=\max_i|x_i|$ in the raw coordinates.

\begin{lemma}\label{lem:onegrowth}
If $i$ attains the maximum of the coordinates of $x$,
$|G(x)-\lambda|\le\lambda/2$ and $|x|_\infty\le R_j$, then
\begin{equation}\label{eq:onegrowth}
            \partial_i P_i(x)\ge A_j,\qquad
         A_0=c r d s,\qquad A_j=A_0 k^{-3j}.
\end{equation}
Thus the boundary in each open chamber is a regular real analytic
graph in the winning coordinate wherever it is present. At a tie
the assertion concerns the indicated analytic function.
\end{lemma}
\begin{proof}
Put $p=T_r1_{F_i}(x)$. Since $p-T_r1_D(x)=G(x)$ and
$p+T_r1_D(x)\le1$, we have $p\ge c s$, $p\le 3/4$ for large $k$.
For $j=0$ write the second input as $rx+\sigma Z$.
If $i$ wins there and $Z_i<d/4$, all the other $Z_l$ are
at most $d/2$. This has probability at most $\Phi(d/2)^{k-1}$,
smaller than any power of $k^{-1}$. By the Gaussian derivative
formula and Cauchy--Schwarz,
\[
       \partial_i T_r1_{F_i}(x)
       =(r/\sigma)\E[Z_i1_{F_i}(rx+\sigma Z)]
           \ge c r d p .
\]
Apply Lemma~\ref{lem:oneorder}.

Suppose the assertion is proved for $j-1$. Under $N(rx,\sigma^2I)$,
the cube $|y|_\infty<R_{j-1}$ omits probability at most $k^{-30}$
and its Gaussian surface area is at most $k^{-30}$. In fact
$R_{j-1}-rR_j\ge 10d$ for all sufficiently large $k$, uniformly
in $j\ge1$. Apply Gaussian isoperimetry to $F_i$ intersected with
this cube, subtracting the area on its walls. The interior
perimeter of $F_i$ under this law is at least $cs$. On the part
where $i$ is the unique winner the inner normal of $F_i$ has
$i$-component at least $A_{j-1}/(Cr)$ since the interface
$P_i=\lambda$ is regular there by induction and
$|\nabla P_i|\le Cr$ by the Gaussian derivative formula.
On a wall where $i$ is tied for first the component is $1/\sqrt2$
on the reduced boundary, and other chamber walls make no
contribution. Outside the cube the $i$-component remains
nonnegative, by monotonicity in the first gap or by the gradient
description in Lemma~\ref{lem:oneorder}. It follows that
\[
     \partial_i P_i(x)\ge\partial_i T_r1_{F_i}(x)
                 \ge c' s A_{j-1}\ge A_j .
\]
Continuity gives the one-sided assertion for all maximizing
indices at ties. This completes the induction.

In fact all nontrivial prefix derivatives of $P_i$ in an ordered
chamber with winner $i$ are strictly positive. Indeed at every
regular interior boundary point the first component of $N$ is
strictly positive by \eqref{eq:onegrowth}. Such points exist,
since both choices have positive measure in an open chamber.
In the assignment sum for $F_i$, conditional on $i$ first,
rank two has positive probability of lying outside any proper
prefix $B$ containing $i$. Its weight in the summation by parts
therefore leaves a strictly positive coefficient on $N_1$.
This last argument works also at ties of the input $x$. Hence
a point of the level has points of larger and smaller $G$ in
every neighborhood. Indeed $G\le1/k<\lambda$ at zero by
symmetry, so at least one gap is positive on the level and we
can vary that gap in both directions. This
proves the boundary assertion.
\end{proof}

\subsection{A strict comparison with the reference solution}\label{sec:onetrace}

We keep the notation of Lemma~\ref{lem:onegrowth}. The reference
event $D=D_*$ on $V$ is extended by unused coordinates. These can
include the common mean of the $k$ raw scores. For a competing
event $E$ of mass $\eps$, define
\[
      \nu(E)=\int_{E\triangle D}|G-\lambda|\,d\gamma .
\]
This is the exact linear loss, since the price cancels at
equal masses. The crucial point in the next estimate is that
the quadratic error is small \emph{relative to this loss}, down
to arbitrarily small perturbations. No symmetry of $E$ is assumed.

\begin{proposition}\label{prop:onetrace}
For any fixed $a>0$ there is $c>0$ such that, uniformly in
\eqref{eq:onewindow} and in the number of unused coordinates,
\begin{equation}\label{eq:onetrace}
   \PP(E\triangle D)\le\eps k^{-ar}
      \quad\Longrightarrow\quad
      S_r(1_{E\triangle D})\le k^{-cr}\nu(E).
\end{equation}
\end{proposition}

\begin{proof}
Write $F=1_{E\triangle D}$. On the portion
$|G-\lambda|\ge s k^{-a r/4}$ let $\eps p$ be the mass and
$\nu'$ its contribution to $\nu(E)$. Then $\nu'\ge J p k^{-a r/4}$
and the squared norm after $T_{\sqrt r}$ is at most $C J p^{2\alpha}$
by \eqref{eq:rarep}. This is at most $k^{-ar/2}\nu'$ for large
$k$. We estimate the complementary band in shells. Shell zero
is $|x|_\infty\le R_0$, shell $j\ge1$ is
$R_{j-1}<|x|_\infty\le R_j$. Let $F_j$ and $\nu_j$ denote the
corresponding restrictions of $F$ in the band and their costs.

\subsection*{Integrating in the winning coordinate}
Let $g=T_{\sqrt r}\psi$ with $\|\psi\|_2=1$.
Put $h_j=L^{-10}/(1+R_j)$. Divide the winning coordinate
$x_i$ in $[-R_j,R_j]$ into at most $C(1+R_j)/h_j$ intervals
of length at most $h_j$, using a regular mesh cut off at the
ends. Fix all coordinates except $x_i$ and restrict to the
chamber $I=i$. On any one interval let $B$ be the set in the
band and the shell, and let $p_B=\int_B F\,d\gamma_1$. Then
\begin{equation}\label{eq:onefiber}
  p_B^2\le\frac{4\sup_B\varphi}{A_j}
                \int_B F |P_i-\lambda|\,d\gamma_1 .
\end{equation}
Indeed the part with $|P_i-\lambda|<u$ has length at most
$2u/A_j$ since $P_i$ is nondecreasing along this half-line and
\eqref{eq:onegrowth} holds between any two such points in $B$.
Integrate this distribution bound from zero. Empty sections can
be skipped.

For each $z\in B$, bound $|g(z)|^2$ by $2/h_j$ times the integral
of $|g|^2+h_j^2|\partial_i g|^2$ on $[z,z+h_j]$. On all these
segments the density is comparable to $\sup_B\varphi$ and $i$
remains the winner. The segments are contained in the original
interval extended at its right end by $h_j$. For $j\ge1$ they
lie in $\mathcal A_j=\{|x|_\infty\ge R_{j-1}/2\}$. For $j=0$
they lie in
\begin{equation}\label{eq:oneextend}
   \mathcal A_0=\{|H-\lambda|\le s L^{-5}\}
                   \ \cup\ \{T_r1_D\ge s L^{-11}\}.
\end{equation}
In fact $H-2T_r1_D\le G\le H$. If initially $T_r1_D\le sL^{-10}$
then $H$ differs from $\lambda$ by at most $3sL^{-10}$. The
inverse-normal transform of $h_i$ is $r/\sigma$-Lipschitz, as is
that of $T_r1_D$, by the one-dimensional first moment bound
applied to the derivative. Since $s=k^{-1+o(1)}$, Mills' inequalities
give the first inclusion in this case and the second one otherwise.

Multiply \eqref{eq:onefiber} by the bound for $\sup_B |g|^2$.
Cauchy--Schwarz in the other coordinates, intervals and winners,
using the bounded overlap of the extended intervals inside each
of the disjoint chambers, gives
\begin{equation}\label{eq:oneshell}
   |\E F_j g|^2\le
       \frac{C}{h_j A_j}\,\nu_j
            \int_{\mathcal A_j}(|g|^2+|\nabla g|^2)\,d\gamma .
\end{equation}
One can use the full extended interval intersected with the
chamber and $\mathcal A_j$ for the integral on each line.
In particular the estimate does not require a measurable choice
of a maximizing point of $g$ or any bound on the number of
components of the competing event.

\subsection*{Mass of the enlarged shells after smoothing}
Both $g$ and $\nabla g$ are $T_{\sqrt{2r}}$ applied to scalar
or vector fields of $L^2$ norm at most an absolute constant,
by the Hermite expansion and $j r^j/(2r)^{j-1}=O(1)$ for $j\ge1$.
Thus the last integral in \eqref{eq:oneshell} is at most
$C\PP(\mathcal A_j)^{(1-2r)/(1+2r)}$ by hypercontractivity.
For $j\ge1$, $\PP(\mathcal A_j)\le 2k e^{-R_{j-1}^2/8}$
and this bound suffices. In particular after multiplication by
$C/(h_j A_j)$ the sum over $j\ge1$ is at most $k^{-10}$
since the negative exponent has order $4^{j-1}L/r^2$, whereas the
positive terms in the logarithm are $O((j+1)L)$.

For $j=0$ we get the better bound
\[
             \int_{\mathcal A_0}(|g|^2+|\nabla g|^2)\,d\gamma
                            \le C\eps .
\]
Indeed by \eqref{eq:oneupper}, \eqref{eq:oneH}, \eqref{eq:onefine2}
and the derivative in Lemma~\ref{lem:onescore}, the enlarged set
is contained in $\mathcal C=\{T\ge L-1\}$ apart from probability
$O(k^{-1-\eta})$ for a fixed $\eta>0$. The preceding
hypercontractive estimate suffices on that exception since $r\to0$.
By \eqref{eq:oneprod} at $2r$,
$T_{2r}1_{\mathcal C}\le C\eps$ except on a set of probability
at most $k^{-30}$. Remove this exception from $\mathcal C$ to
obtain $\mathcal C'$. On $L^2$,
\[
  \|1_{\mathcal C'}T_{\sqrt{2r}}\|_{\rm op}^2
   =\|1_{\mathcal C'}T_{2r}1_{\mathcal C'}\|_{\rm op}
   \le C\eps
\]
where the indicators on both sides stand for multiplication.
The last inequality is Schur's test for the symmetric positive
kernel, whose row integrals are bounded by $C\eps$. This also applies to vector fields.

Finally $\eps/(h_0 A_0)=k^{-2\beta+o(r)}$ since
$s/\eps=k^{2\beta+o(r)}$ and $\log L=o(rL)$.
Here $h_0$ is the mesh width of this proof. Sum the square
roots in \eqref{eq:oneshell} using Cauchy--Schwarz and include
the part outside the band. Taking the supremum in $\psi$
gives \eqref{eq:onetrace}.
\end{proof}

\subsection{Removing all additional input coordinates}\label{sec:groupexact}

The strict comparison with $D_*$ does not require the ordinary
symmetries on the competing event. This fact permits a return
to the general representation of Section~\ref{sec:groupalign},
where ordinary decisions may depend on additional coordinates
and need not respect the full permutation group.

\begin{lemma}\label{lem:groupreserve}
In \eqref{eq:onewindow}, let $f$ satisfy the hypotheses of
Lemma~\ref{lem:groupframe} and use its aligned frame, with $R$
fixed sufficiently large. Suppose in this frame
$\E|f_0-1_{D_*}|\le\eps k^{-ar}$ for some fixed $a>0$. Then
for all sufficiently large indices, with the second weight
of Section~\ref{sec:groupalign},
\begin{equation}\label{eq:groupreserve}
 S_r(P_{D_*})-S_r(f)\ge c\left(
      \E[|f_0-1_{D_*}|\,|G-\lambda|]+s u_w\right).
\end{equation}
Equality of the stabilities forces $f=P_{D_*}$.
\end{lemma}

\begin{proof}
Put $F=|f_0-1_{D_*}|$ and $\nu=\E[F|G-\lambda|]$.
Proposition~\ref{prop:onetrace} applies verbatim with $F$ between
zero and one, since its proof uses only the mass, the pointwise
bound, and Borell's fractional inequality. In particular
$S_r(P_D-P_{D_*})\le 2 S_r(F)\le 2k^{-cr}\nu$. At each location
the change in these two rules is a multiple of $e_0-e_I$.
With Lemma~\ref{lem:grouptransfer} this gives
\[
           S_r(f-P_{D_*})\le 4k^{-cr}\nu+(o(1)+\eta_R)s u_w .
\]
For the linear term write $h_i^*=T_r1_{\{I=i\}\cap D_*^c}$.
The exact loss against the reference scores equals
\[
        \langle T_rP_{D_*},P_{D_*}-f\rangle
          =\nu+\E\sum_{j\le k} f_j(h_I^*-h_j^*).
\]
Indeed the price term cancels by equality of masses and the
ordinary maximum of the reference scores is at $I$.
All the differences are nonnegative. On $w=1$ the proof of
\eqref{eq:groupgap} applies with the second input restricted to
$D_*^c$, at cost at most $s k^{-\xi r}=o(s)$ in the probability
of its good event. The exchange is valid since $D_*$ is invariant
under all permutations of the ordinary coordinates.

Where $w=w_0$ and $T_r1_{D_*}\le 3/5$ we claim the lower bound
$c\theta/(kd^2)$ for the sum over $j$. Given the first input
the second raw scores have arbitrary means and common variance
$\sigma^2$, independently. The probability that their leading
gap is at least $t$ is at least
\[
      \exp(-t\E\max_l N_l/\sigma-t^2/(2\sigma^2))
\]
for independent standard normals $N_l$. Raising the winning
score by $t$ maps the chambers onto the event in question.
Integrate the density ratio and apply Jensen, using that the
noise in the selected score is at most the largest noise.
Hence the leading gap exceeds $c/d$ with probability at least
$4/5$ for a small constant $c$. Given the second order statistics,
the conditional probability that the winner has label $I$ is
at least $1/k$, by pairwise exchange in the Gaussian density.
The gap and membership in $D_*^c$ depend only on these order
statistics. With conditional probability at least $1/(5k)$,
all three requirements hold. Insert this event in
\eqref{eq:ordswap} with the additional restriction $D_*^c$.
This proves the claimed bound.

Finally where $T_r1_{D_*}>3/5$ we have $G< -1/5$, hence
$1_{D_*}=1$ and $F=1-f_0\ge\theta$. Half of $\nu$ more than
pays for $c s w\theta$ there. We have proved a lower bound
$c(\nu+s u_w)$ for the linear term. The quadratic expansion,
first fixing $R$ large enough, proves \eqref{eq:groupreserve}.
\end{proof}

\begin{theorem}[Exact recovery of the second branch]\label{thm:onedrop}
In \eqref{eq:onewindow}, for all sufficiently large $k$ the only
maximizers in $V$ with the full permutation action are $P_{D_*}$
and its reversal. They use exactly $k-1$ dimensions. Starting
with the centered maximum event $D^{(0)}$, set
$D^{(l+1)}=\mathcal T D^{(l)}$. Then
\begin{equation}\label{eq:oneiter}
   \nu(D^{(l+1)})\le k^{-cr}\nu(D^{(l)}),\qquad
   0\le U_k^0-S_r(P_{D^{(l)}})\le 2 k^{-cr l}\nu(D^{(0)})
\end{equation}
for a constant $c>0$, and $D^{(l)}\to D_*$ in measure.
In particular $D_*$ is independent of the choice made in
Lemma~\ref{lem:oneref}.
\end{theorem}

\begin{proof}
A maximizer exists by weak compactness of the equivariant feasible
set and compactness of $T_r$. Its value is at least
$S_r(A)-O(J k^{-1/3})\ge s_{k+1}-O(J)$ by
\eqref{eq:oneinit} and \eqref{eq:oneasym}. As $1/k=o(r)$,
Lemma~\ref{lem:groupframe} applies. On $V$ the only equivariant
frames are the two orientations, since an endomorphism of $V$ commuting
with all permutations is scalar by extending by zero on the
diagonal line. In the chosen orientation \eqref{eq:ordreduce}
gives \eqref{eq:onebarrier}. Proposition~\ref{prop:onezero}
also holds for a fractional $1_D=f_0$ by its identical proof.
Thus both $D$ and $D_*$ satisfy \eqref{eq:onefine}, and
Lemma~\ref{lem:groupreserve} gives the conclusion. The ordinary
first moments are a common nonzero multiple of $P_Ve_i$, since
their total pairing with the centered scores is $\E M1_{D_*^c}>0$.
They span $V$. The reversal is distinct by its opposite first
moments. Since $P_D$ always uses the largest ordinary score outside
$D$, only one orientation occurs in Lemma~\ref{lem:oneref}.

Each iterate satisfies \eqref{eq:onebarrier} since the value
increases weakly. For $E=D^{(l)}$, $E'=\mathcal T E$ the linear
maximality of $P_{E'}$ against $T_rP_E$ among these replacements
gives
\[
 \nu(E')\le\langle T_r(P_E-P_{D_*}),P_{E'}-P_{D_*}\rangle
       \le 2k^{-cr}\sqrt{\nu(E)\nu(E')}.
\]
Use \eqref{eq:onetrace} twice, which is legitimate by
Proposition~\ref{prop:onezero}. Decreasing $c$ and expanding
about $P_{D_*}$ gives \eqref{eq:oneiter}. Since the level
$G=\lambda$ has zero measure, convergence of the costs to zero
implies convergence in measure.
\end{proof}

\begin{theorem}[A single exceptional label]\label{thm:groupuniversal}
For any fixed $B>\log 2$, all sufficiently large $k$, and
$k^{-2}\le r\le B/\ell$, the greatest stability of an equivariant
balanced rule for \emph{any} action fixing label zero and
2-homogeneous on the ordinary labels, over all finite input
representations, is $U_k(r)$. The following description applies
also to each given representation, with equality available
precisely when it supports a maximizing frame and, if needed,
a fixed unit vector.
\begin{enumerate}
\item For $r\ell\le(\log 2)/2$ only simplices can attain this
value, which equals $s_{k+1}$. They use an ordinary frame and
an orthogonal fixed axis as in \eqref{eq:onebench}.
\item For $(\log 2)/2\le r\ell\le B$ the value is exactly
$\max(s_{k+1},U_k^0)$. Equality holds only for the indicated
simplices or $P_{D_*}$ in an ordinary frame, and only for the
branches realizing this maximum.
\end{enumerate}
For each fixed $k,r$ in this range, any sequence approaching the
stated value approaches this list in disagreement probability,
even with varying groups and dimensions. In particular it
eventually admits the required representations.
\end{theorem}

\begin{proof}
Let $U$ be the proposed value in the two ranges, available in the
original model of Section~\ref{sec:one}. On the upper range
$U\ge S_r(A)-O(Jk^{-1/3})$ by \eqref{eq:oneinit}, and on the
lower range the same comparison is needed only on subsequences with
$r\ell\to b>0$, where it follows from \eqref{eq:oneasym}.
In fact the case $b=0$ of Proposition~\ref{prop:onealternative}
uses only the simplex comparison.

Consider any rule with $S_r(f)\ge U-rJ k^{-4}$.
Lemma~\ref{lem:groupframe} and \eqref{eq:ordreduce} apply.
Pass to subsequences as $k\to\infty$. By
Proposition~\ref{prop:onealternative}, either we are in the
first alternative and \eqref{eq:grouplocal} applies, or we
are in the upper range and the second alternative applies.
In the latter case \eqref{eq:ordreduce} gives \eqref{eq:onebarrier}
and $\PP(T<\sqrt L\mid D)=o(1)$. Lemma~\ref{lem:groupcut}
and \eqref{eq:onefine} for $D_*$ give the hypothesis of
Lemma~\ref{lem:groupreserve} with a fixed positive $a$.
In particular one of \eqref{eq:grouplocal}, \eqref{eq:groupreserve}
holds with a uniform positive constant for all sufficiently large
$k$. Otherwise a violating sequence would contradict the
subsequence argument, taking $R$ fixed large enough for both
comparisons. This proves the value and equality statements,
including for the model defining $U_k$.

For fixed $k,r$ a branch with strictly smaller value is
excluded eventually along a maximizing sequence by the positive
gap between the two values. At equality either branch may occur.
In either estimate, $u_w\to0$ forces $e\to0$ by the continuous distribution
of the gap between the first two ordinary scores and $w\ge w_0$.
The remaining cost forces disagreement on label zero to vanish,
because the threshold has no atom and its law is the same in
all the frames. This proves the last assertion.
\end{proof}

\subsection{A transition between two exact maximizers}\label{sec:oneconclude}

\begin{theorem}\label{thm:onephase}
Let $B>\log 2$ be fixed. For all sufficiently large $k$ the
equivariant problem of Section~\ref{sec:one} has a unique transition
$r_c(k)$ in $(0,B/\ell]$. The following statements describe all
maximizers on $V\oplus W$ with $\dim W\ge1$, up to null sets. For a general
action fixing one label and transitive on unordered pairs of
the others, Theorem~\ref{thm:groupuniversal} gives the same
optimal value over representations and the corresponding
description in every admissible frame. At $r<k^{-2}$ the
value and equality condition follow from Theorem~\ref{thm:low}.
\begin{enumerate}
\item Below $r_c$ precisely the oriented simplices $C_e$ maximize.
\item At $r_c$ the two rules $P_{D_*}$, in the two orientations,
and the simplices $C_e$ are exactly the maximizers. The right
derivative of $U_k-s_{k+1}$ at $r_c$ is
$(1+o(1))\ell J_{r_c}(\eps)$, and the left derivative is zero.
\item For $r_c<r\le B/\ell$ the optimum strictly exceeds the simplex
value. The only maximizers are the two orientations of $P_{D_*}$.
Here and at coexistence each non-simplex uses exactly $k-1$ dimensions
and satisfies \eqref{eq:onefine}--\eqref{eq:onefine2}. The optimal
value differs from $S_r(A)$ by at most $J k^{-cr}$ on this closed
upper interval. The same estimate holds for the slopes of the
normalized gains with each optimizing rule held fixed.
\end{enumerate}
Writing $\gamma_{\rm E}$ for Euler's constant, the transition satisfies
\begin{equation}\label{eq:onerc}
 r_c(k)=\frac{\log 2}{\ell}
     +\frac{\log2\,(\log2+2-\gamma_{\rm E})}{\ell^2}
     +O(\ell^{-3}).
\end{equation}
More precisely, $D_A(r)$ has a unique zero in a fixed small
neighborhood of $r\ell=\log2$ and $r_c$ lies below that zero by a
strictly positive amount at most $k^{-cr_c}/\ell$.
\end{theorem}

\begin{proof}
For $0<r<k^{-2}$ apply the small-correlation comparison of
Theorem~\ref{thm:low}. Any equivariant simplex is of the stated
form. Indeed its centroid rows are proportional to a regular
simplex and transform under the label action. The row for 0 is
fixed, and differences between ordinary rows belong to $V$.
On $V$ any map commuting with all permutations is a scalar, as
is seen by extending by zero on the diagonal line. The Gram
matrix then gives the two orientations and the threshold of
\eqref{eq:onebench}.

Fix $\eta>0$ small. The preceding results, applied by contradiction
to a sequence, exclude non-simplex maximizers for
$k^{-2}\le r\le(\log2-\eta)/\ell$ and give strict improvement for
$(\log2+\eta)/\ell\le r\le B/\ell$ by \eqref{eq:oneasym}.
On the full interval $(\log2-\eta)/\ell\le r\le B/\ell$,
Theorems~\ref{thm:groupuniversal} and \ref{thm:onedrop} give
\begin{equation}\label{eq:oneenvelope}
        U_k=\max(s_{k+1},U_k^0),\qquad U_k^0=S_r(P_{D_*}).
\end{equation}
The second branch is continuously differentiable. Indeed with
$k$ fixed, weak limits of maximizers in $V$ at nearby parameters
are maximizers by compactness and operator norm continuity of
$T_r$. Their derivatives with the rule held fixed converge
along these subsequences by the same properties of $\partial_r T_r$.
The two orientations have identical derivatives. Comparing the
two maxima using the optimizing rules at the two endpoints of
a difference quotient proves differentiability and continuity of
the derivative. Now \eqref{eq:oneactualslope} holds for $P_{D_*}$
on this entire interval, since the proof only uses
\eqref{eq:onefine}--\eqref{eq:onefine2}, available by
Proposition~\ref{prop:onezero}. Thus $(U_k^0-s_{k+1})/J$ is strictly
increasing by \eqref{eq:oneprime} and has a unique zero.

At the transition \eqref{eq:oneasym}--\eqref{eq:oneactualslope}
give $r_c\ell\to\log 2$ and
\[
       \beta_c\ell=\log2-\log\big((1-2\beta_c)
                              \Gamma(1-\beta_c)\big)+O(\ell^2/L).
\]
Expand at zero and use $r_c=\beta_c/(1-\beta_c)$ to obtain
\eqref{eq:onerc}. At coexistence the second branch has normalized slope
$(1+o(1))\ell$ by Lemma~\ref{lem:oneslope}. This gives the claimed
jump. To prove strictness of the last assertion, condition on
$V_X$ in \eqref{eq:onebench}. The event $D_L$ is
$\{\bar X\le x(L)-M\}$ and has conditional probability strictly
between zero and one. Thus $A$ cannot coincide with either
orientation of $P_{D_*}$. Its distinguished cell contains a
neighborhood of the origin for large $k$, which excludes a
simplex. Theorem~\ref{thm:groupuniversal} therefore excludes
$A$ at coexistence.
Thus $D_A(r_c)<0$. Integrating the positive slope in
\eqref{eq:oneprime} proves the last assertion, decreasing $c$
if necessary.
\end{proof}

\begin{corollary}\label{cor:onegeometry}
In \eqref{eq:onewindow} the distinguished cell of $P_{D_*}$
in its effective space is star-shaped about zero, contains a
neighborhood of zero and has the whole space as its convex hull.
Its boundary meets every ray with distinct coordinates exactly
once and contains no straight segment. At points where $j$ ordinary
coordinates tie for first, this boundary, when present, is the
boundary of a real analytic corner of codimension $j$.
On every regular analytic open
patch the Gauss curvature is nonzero on a dense open subset.
The distance of the whole rule from all simplices, allowing arbitrary
ambient rotations and relabeling after extending by unused coordinates,
is $(2+o(1))/(k+1)$ in probability of disagreement.
\end{corollary}

\begin{proof}
Use the open representative $\{\max_i T_r f_i-T_r f_0<\lambda\}$.
At the origin the ordinary scores are equal, so their maximum is
at most $1/k<\lambda$ by \eqref{eq:onefine2}. All gap derivatives
are strictly positive by Lemma~\ref{lem:onegrowth}. Thus along
any nonzero ray $G$ is strictly increasing. With all coordinates
distinct it tends to one. Indeed some finite gap vector lies
outside the lower set, and at the second observation all gaps
tend to infinity in probability with the same winner. Conversely if
$j$ coordinates tie for first then $G\le1/j$. In particular
the $k$ rays through $-P_V e_i$ lie entirely inside the cell
since $1/(k-1)<\lambda$. Their positive hull is $V$, proving
the assertion on convexity even after null changes, since
neighborhoods of every point of those rays are included.

At a top tie, $P_i=P_l$ for the tied indices and all other
scores are strictly smaller by the strict exchange comparison
on $D^c$. By symmetry the gradient differences are multiples
of $e_i-e_l$, with a common strictly positive coefficient.
Indeed differentiate the two exchanged Gaussian densities in
the direction $e_i-e_l$ at the tie. On $\{I=i\}\cap D^c$ the
resulting integrand for the difference is a positive multiple
of $y_i-y_l$, of strictly positive integral. Thus the differences
have rank $j-1$. The average of the tied gradients has positive
pairing with the radial direction by strict gap monotonicity,
whereas the differences vanish on that direction. This proves
independence of the $j$ gradients and the corner description by
the analytic inverse function theorem.

At every boundary
point one of the analytic differences $T_r f_i-T_r f_0$ equals
$\lambda>0$. A line segment in the boundary would force one
such equality along a full affine line by analytic continuation.
But $f_i\le1_{\{I=i\}}$. In at least one of the two directions
of any line in $V$ another coordinate grows strictly faster
than coordinate $i$, and $T_r f_i$ tends to zero in that direction.
This is impossible. Regular patches exist on rays with all
coordinates distinct.

For a graph of a smooth function $h$ an open patch of identically
singular Hessian would have a subpatch of constant rank $j$
less than the dimension of the base. Choose coordinates $(x,y)$
so that $h_{xx}$ is an invertible $j$-square block. The partial
Legendre transform $p\cdot x-h(x,y)$ at $p=h_x$ has zero
$yy$ Hessian by the Schur complement. Thus it is affine in $y$
for fixed $p$, and so is its $p$ derivative $x$. Varying $y$
on a line yields a segment on the graph. Rank zero is immediate.
This proves the curvature claim.

For the distance, compare $P_D$ with $C_e$ in a common
extension. They use the same ordinary label whenever both
choose an ordinary label, giving the upper bound $2\eps$. By \eqref{eq:onefine} it suffices in the lower
bound to use $D_L$. Conditional on that box the $k$ raw scores
are independent upper-truncated Gaussians. Their joint mean has
norm $\sqrt k\,\varphi(x(L))/\Phi(x(L))=O(L^{3/2}/\sqrt k)$.
Each centered projection is 1-subgaussian by log-concavity of
$\Phi$ applied to the scalar moment generating function.
Any simplex cell of mass $\eps$ has a unit projection distributed
conditionally as $\sqrt{(k+1)/k}$ times the maximum of $k+1$
independent standard normals minus their average. It exceeds
$d/2$ with probability tending to one. Thus its overlap with
$D_L$ is $o(\eps)$ uniformly in the cell. The symmetric difference
on the distinguished label gives the lower bound.
\end{proof}

\chapterhead{V}{The first transitions without symmetry assumptions}

\section{Resolving the value to less than one cell}\label{sec:finepart}
If the exceptional mass were continuously divisible, its predicted
size $w_*$ would settle the allocation. In a partition this mass
is a multiple of $1/m$. A comparison with independent projections
must therefore retain terms of order $1/m$ even after division by
$mJ$. This is also the size of the correction coming from the
dependence of the simplex scores themselves.

\begin{center}\small
\renewcommand{\arraystretch}{1.19}
\begin{tabular}{@{}ll@{}}
\hline
Quantity & Meaning in the comparison of integer counts\\ \hline
$\mathcal O,\ \mathcal B$ & Ordinary and exceptional indices, with cutoff $S_r(f_i)/J=1-r^{1/8}$\\
$k=|\mathcal O|,\ j=|\mathcal B|$ & Counts with $k+j=m$ and exceptional mass $p=j/m$\\
$C_{il}=v_i\cdot v_l,\ V=\sum_{i\in\mathcal O}v_i$ & Gram matrix and sum of the ordinary directions in Section~\ref{sec:finepart}\\
$\lambda_m=1+L-T_*$ & Location relative to the first change of count\\
$a_m=\beta/L$ & Unit for a change in $(B_m-s_m)/J$ near the first transition\\
$W_j,\ W_{j+1}-W_j$ & Predicted gain in units of $J$ and its next increment\\
\hline
\end{tabular}
\end{center}

For the comparison of counts we let $m\to\infty$ with
$b_1\le r\ell\le b_2$ for fixed $0<b_1<b_2$. The more precise
estimates for moving counts use \eqref{eq:finefast}.
In Section~\ref{sec:finepart}, $\doteq$ allows an error of
$m^{-1-1/20+o(1)}$ on the scale $mJ$. On passing to the scale
$J$ in Section~\ref{sec:countpart}, this becomes $m^{-1/20+o(1)}$.
We keep errors proportional to $p$ separate so that the bound
still distinguishes adjacent counts. When the count is zero,
even this precision does not give rigidity. Sections~\ref{sec:zeropart}
and \ref{sec:initialpart} compare the error with the deformation
itself and prove rigidity for every $0<r<r_0$.\par

\subsection{Resolving the contribution of a single label}\label{sec:finestart}

Changing the number of exceptional labels by one can change the
normalized stability by much less than $1/m$. The error in
Theorem~\ref{thm:weakglobal} therefore leaves open even the
location of the first change. To resolve it we keep two terms
in the independent comparison. One measures the covariance of
the competing projections. The other measures how the decision
in one cell depends on the remaining projections. As functions
of the angle parameter $a=v_i\cdot v_l$, these corrections have
the same derivative at zero. Their difference controls the
angular error in Lemma~\ref{lem:fineDG}.

The resulting upper bound, Theorem~\ref{thm:finebudget}, can
be compared with an explicit balanced construction for each
integer count. Theorem~\ref{thm:finesteps} gives the limiting
count, and Theorem~\ref{thm:finejumps} locates the crossings
for finite $m$. Neither comparison assumes symmetry.

For the finer comparison assume \eqref{eq:weakpricewindow} and impose
\begin{equation}\label{eq:finerange}
 \liminf T_*/L\ge1,\qquad S_r(f)\ge s_m(r),\qquad
 c=h(\zeta(t)),\qquad (1-o(1))L\le t\le L^{B_0}.
\end{equation}
Here $\zeta(t)=\tail^{-1}(t/m)$. As before $\mathcal O,\mathcal B$
are the ordinary and exceptional labels, $j=|\mathcal B|$,
$k=m-j$, $p=j/m$, and $v_i$ for $i\in\mathcal O$ maximize the
one-dimensional pairings of Proposition~\ref{prop:weaktest}.
Define
\[
      C_{il}=v_i\cdot v_l,\qquad V=\sum_{i\in\mathcal O}v_i .
\]
The floor $c$ is a free parameter subject to \eqref{eq:finerange}.
Here $B_0$ is any sufficiently large fixed number. We impose
$c\le 1/2+C_0 r$ for a fixed $C_0$, so that the exceptional
cell comparison still applies. By \eqref{eq:weakhz} the floor
is bounded away from zero. We may increase $A_{\rm cut}$ below depending
on these constants.

We write $a\lessapprox m^\lambda$ for
$|a|\le m^{\lambda+o(1)}$ and $a\doteq b$ for
$|a-b|\lessapprox m^{-1-1/20}$. The latter convention applies to
values normalized by $mJ$. For an inequality up to an additive
error of the latter size use $\le_{\rm e}$. We also retain errors
$p m^{-\kappa_0 r}$ with $\kappa_0>0$ sufficiently small,
separately. In the bounded window these are smaller than
$p e^{-B/r}$ for every fixed $B$.
All the arguments are along arbitrary sequences subject to the
indicated restrictions. We use $A\asymp B$ only for bounds with
constant factors.

\subsubsection{A preliminary estimate on the Gram matrix}

We write $P(x)=\tail(x)$ and use $b_a(x,y)$ and $B_a(x,y)$
for the normal density and lower distribution function at
correlation $a$. Put
$J_a[x,y]=\PP(N>x,N'>y)$ at that correlation. Retain the common
observation with $\theta=(\log(1/r))^{-1/2}$, and set
\begin{align*}
 W_i&=v_i\cdot W,\quad \sigma_0=\sqrt{1-\theta},\quad
 Z_i^o=\sqrt\theta W_i+\sigma_0 N_i,\\
 p_i(x)&=P((x-\sqrt\theta W_i)/\sigma_0),\qquad
 l_i(x)=-p_i'(x),\qquad A(x)=\sum_{\mathcal O}(p_i(x)-P(x)).
\end{align*}
The $N_i$ are independent standard normals independent of $W$.
In this reference system the projections are independent given
$W$. For each $i$ the pair $(W,Z_i^o)$ has the same law as
$(W,v_i\cdot X)$ in the original system.

\begin{lemma}\label{lem:finegram}
Under \eqref{eq:finerange},
\begin{equation}\label{eq:finegram}
 p+\frac1m\sum_{\mathcal O}D_i\lessapprox m^{-1},\qquad
                  |V|^2+\operatorname{tr} C^2\lessapprox m .
\end{equation}
The second estimate still holds when $m^{o(1)}$ arbitrary unit
vectors are appended.
\end{lemma}

\begin{proof}
Use \eqref{eq:weakcountcoarse} and \eqref{eq:weakbudget} at $c_*$
together with \eqref{eq:weakbase}. The first assertion follows.
In the conditional comparison of Corollary~\ref{cor:weakconditional}
use the ordinary $h$ scores and the constant $c_*$ on exceptional
choices. Extend $h$ by tangents outside $-A_{\rm cut}/r\le d(x-d)\le12L$
and take the maximum with $c_*/3$ as in
Section~\ref{sec:weakgeometry}. The actual reward is at least
$u-m^{-1+o(1)}$ by the identity for $S_r(f_i)$, the first assertion
and $S_r(f_i)\le J$. The upper bound in the corollary is at most
$u+m^{-1+o(1)}$. Hence the integrated mean slack of the tangent
inequality for $1-e^{-\Lambda}$ is at most $m^{-1+o(1)}$.
Restrict to $x\in[d,d+1/d]$ with score $h(x)$. The derivative in
$d(x-d)$ is bounded below by a positive multiple of $r$.
At some such $x$ the mean slack for $\Lambda=\sum_{\mathcal O}p_i(x)$
is $\lessapprox m^{-1}$, the tangent being at $mP(x)\asymp1$.
For nonnegative arguments this slack controls a constant times
$\min(|\Lambda-mP|^2,|\Lambda-mP|)$.
For each fixed $s_0>2$ the $L^{s_0}$ norm of $\Lambda$ is at
most $m P(x)^{1/(1+(s_0-1)\theta)}\lessapprox1$
by hypercontractivity. Interpolating on $|\Lambda-mP|>1$ and
letting $s_0$ increase shows that $\operatorname{Var}\Lambda
\lessapprox m^{-1}$.
The contributions of degrees one and two in $W$ are
\[
           \theta\varphi(x)^2 |V|^2,\qquad
     \tfrac12\theta^2 x^2\varphi(x)^2 \operatorname{tr}C^2 ,
\]
respectively. This proves \eqref{eq:finegram}. Appending the
indicated number of axes preserves the bounds by $|C_{il}|\le1$.
\end{proof}

\subsubsection{Bounds under conditional independence}

Call an estimate typical if for every fixed $D>0$ it holds
outside an event of probability at most $m^{-D}$, with the
$o(1)$ exponents allowed to depend on $D$. We will only use this
convention for quantities with polynomially bounded moments of
each fixed order, or on events where they are further bounded
explicitly. Put
\[
     \mathcal I=\{x:-A_{\rm cut}/r\le d(x-d)\le12L\}
\]
for a sufficiently large fixed $A_{\rm cut}$. Enlarge constants freely
if the left endpoint is moved to $-O(1/(\tau r^3))$ in the
scaled coordinate. Recall $\tau=r^{1/8}$.

\begin{lemma}\label{lem:finetypical}
The following bounds hold typically and uniformly on $\mathcal I$,
also for any fixed number of derivatives in $x$.
\begin{align}
 \max_i(|p_i(x)|+|l_i(x)|)&\lessapprox m^{-1},\label{eq:finep}\\
 |A(x)|+\left|\sum_{\mathcal O}v_i l_i(x)\right|
                    &\lessapprox m^{-1/2} .\label{eq:fineA}
\end{align}
They hold with the same exponents in every fixed $L^s$ norm.
For $h(x)$ as in \eqref{eq:weakq}, on this interval
\[
 h(x)+h'(x)+|h''(x)|\lessapprox1,\qquad
 h'(x)\ge c_{A_{\rm cut}} r d
\]
with the lower bound on the original $\mathcal I$.
\end{lemma}

\begin{proof}
The last estimates are \eqref{eq:weakH0}--\eqref{eq:weakH2}.
Equation~\eqref{eq:finep} follows from the conditional Gaussian
formula and $|W_i|\le C_D\sqrt L$ simultaneously.
For \eqref{eq:fineA} we give the moment argument, which also
justifies the typical estimates. To bound a norm of fixed order
$s>2$ it suffices by hypercontractivity to bound the second
moment with $\theta$ replaced by $\theta'=(s-1)\theta$.
This works for density derivatives by the semigroup identity
or differentiation after the first smoothing. The covariance
of $p_i(x),p_l(y)$ after replacement equals
\[
  J_{\theta'C_{il}}[x,y]-P(x)P(y)
       =\theta' C_{il}\varphi(x)\varphi(y)
                   +O(m^{-2+o(1)}C_{il}^2).
\]
The bound also holds after differentiating in $x,y$, with the
first term differentiated. This follows from
$\partial_a J_a[x,y]=b_a(x,y)$ and the explicit density.
Sum and apply \eqref{eq:finegram}. For the vector expression
the covariances have the extra factor $C_{il}$ so the absolute
sum of the first-order terms is also $\lessapprox m^{-1}$.
The squared mean is bounded by the same quantity. These arguments
apply to the supremum on $\mathcal I$ by integrating one more
derivative, since its length is $O(d)$. Markov's inequality with
arbitrarily large fixed orders proves the stated typical version
(by a diagonal choice of the $o(1)$). For single tails and
densities the moments follow either by the same change in
$\theta$ or by splitting off $|W_i|>C_D\sqrt L$.
\end{proof}

\subsection{A covariance correction with moving prices}\label{sec:fineprices}

The comparison in Theorem~\ref{thm:weakcompare} adjusts the
prices of the supporting lines to preserve the selection
probabilities. At the present precision we must evaluate the
covariance term \emph{after} this adjustment. We show that it
can nevertheless be expressed in terms of the original scalar
score alone.

Let $\widehat h$ equal $h$ on $\mathcal I$, extended by its
tangents outside. Conditional on $W$, allow scores $H_i(x,W)$
for $i\in\mathcal O$ and at most $m^{o(1)}$ auxiliary scores on
arbitrary unit axes. They will be the affine covering scores of
Lemma~\ref{lem:weakwide}. Always allow the floor $c$. In the
reference system the ordinary residual coordinates are independent,
and we use one additional independent Gaussian vector for \emph{all}
auxiliary projections, retaining their mutual covariances.
The common shifts from $W$ are unchanged. Write $M_W$ for the
maximum of the scores and $c$ in this system.
A superscript $0$ denotes the comparison using
only the ordinary scores $\widehat h$ and $c$.
In particular
\[
                  M_W^0=\max(c,\widehat h(\max_{\mathcal O} Z_i^o)).
\]
We make the selection on the original variables as in
Corollary~\ref{cor:weakconditional}, but may now depend on $W$
as well. Denote its expected reward by $R_{\rm sel}$.
Assume the following conditions.
\begin{enumerate}
\item The ordinary scores are convex, continuously differentiable and
have slopes between $c_1\tau r^3 d$ and $m^{o(1)}$, with derivatives
of Lipschitz constant at most $m^{o(1)}$. Values at zero are at most
$m^{o(1)}$ in absolute value. A score exceeding $c$ requires
$x\ge (1-o(1))d$. These bounds hold uniformly, including in $W$.
For each large fixed $D$, let $B_i$ be the supremum on
$|x|\le Dd$ of $|H_i-\widehat h|+|H_i'-\widehat h'|$
on ordinary axes. Then $\E\sum_{\mathcal O} B_i^2\lessapprox1$.
Auxiliary scores are affine with positive slopes and absolute
intercepts at most $m^{o(1)}$, and their slopes are at most
$m^{o(1)}$. We impose no threshold or lower slope bound on them.
\item Typically in $W$, the conditional probability of selecting
each individual axis or the constant is $\lessapprox m^{-1}$.
The sum of the conditional selection probabilities with tangent
slope exceeding $C_1rd$ is typically $o(1)$ for a fixed $C_1$.
\item We have $\E M_W-R_{\rm sel}\le m^{-1+o(1)}$.
\end{enumerate}
We use $\E$ for full expectation, with conditional expectations
specified explicitly.

\begin{proposition}\label{prop:fineprices}
Under these assumptions,
\begin{equation}\label{eq:fineprice}
 R_{\rm sel}\le_{\rm e}\E M_W-
 (1-\theta)\sum_{\substack{i<l\\i,l\in\mathcal O}} C_{il}
           \int_{\zeta(t)}^\infty h'(x)q(x)b_{\theta C_{il}}(x,x)\,dx .
\end{equation}
\end{proposition}

\subsubsection{Quantiles of the adjusted independent maximum}

Use the supporting lines and price adjustment in the proof of
Theorem~\ref{thm:weakcompare}, with $W$ fixed, in the reference
system just specified. Thus conditional slopes include the factor
$\sigma_0$. In the auxiliary group pool identical slope vectors,
using the largest original intercept and the sum of their masses.
This can only increase the selected reward and preserves its
upper mass bound up to $m^{o(1)}$. Distinct reference vectors
tie on null sets, so the same price construction applies. We can take a finite grid of tangents
including tangents at the endpoints of $[-m,m]$, of mesh $m^{-30}$
in the $x$ variable. Take a nearest tangent on selection. Its error
in total expected reward is $O(m^{-20})$ by the hypotheses and
the Gaussian tails. The estimates below use the actual smooth
scores for the independent maximum. The selected slope bound
can use $2C_1$ in place of $C_1$. Prices and probabilities
can be taken measurable. For instance, on each stratum of positive
masses minimize the continuous objective with one price fixed,
taking the minimizer of smallest Euclidean norm. This selection
is a limit of unique minimizers with a positive quadratic penalty,
each approximable using a countable dense set.

Denote the winning action after price adjustment by $J^a$,
including its line information. Let $\Delta(W)$ be the difference
between the conditional expectation of $M_W$ and the expected
\emph{original line reward} of $J^a$ in the reference system.
It is nonnegative. We will show
\begin{equation}\label{eq:finedelta}
                    \E\Delta(W)\lessapprox m^{-1}.
\end{equation}

For the adjusted maximum write $u$ for its distribution function
at a level above the adjusted floor. Thus $u$ runs from the
constant's probability to 1. Write $x_i^a(u)$ for the inverse
on axis $i$ in standard normal coordinates $N_i$, and put
\[
     P_i^a=P(x_i^a),\qquad H_i^a=\varphi(x_i^a)/\Phi(x_i^a),
       \qquad D_o=\sum_{i\in\mathcal O} H_i^a/\lambda_i^a ,
\]
where $\lambda_i^a$ is the active slope in $N_i$. The inverses
and vectors $H^a$ hereafter use only ordinary indices. For
an unused axis set $P_i^a=H_i^a=0$. Use superscript $0$
for the corresponding quantities of $M_W^0$ and $D_0$ for
its logarithmic derivative. Put $K=C-I$ on the ordinary list.

At level $y$ write $P_A(y)$ for the distribution function of the
adjusted auxiliary maximum, equal to one for an empty list.
Let $\rho_l(y)$ be the density at $y$ of this maximum winning on
auxiliary axis $v_l$, divided by $P_A(y)$. These are densities
of subprobabilities before division, since the list is finite
and each affine variable has positive variance. Almost everywhere
on the positive range of the distribution,
\[
  u=P_A(y)\prod_{i\in\mathcal O}\Phi(x_i^a),\qquad
  \frac{du}{dy}=uD_a,\quad D_a=D_o+D_A,\quad
                         D_A=(\log P_A)'=\sum_l\rho_l.
\]
The densities of ordinary and auxiliary wins in $du$ are
$H_i^a/(\lambda_i^aD_a)$ and $\rho_l/D_a$ respectively. These
identities omit the atom at the adjusted constant. In particular
\[
          \int (D_A/D_a)\,du=\pi_A ,
\]
where $\pi_A$ is the total mass assigned to auxiliary scores.
Typically $\pi_A\lessapprox m^{-1}$.

The increase in expected reward from replacing the reference
vectors by the original ones at fixed masses is at most
\begin{align}
  -\tfrac12\int\frac{(H^a)^\top K H^a}{D_a}\,du
  -\int\frac{\langle\sum_i H_i^a v_i,\,
                      \sum_l\lambda_l^a\rho_l v_l\rangle}{D_a}\,du .
                                                    \label{eq:finefacet}
\end{align}
Indeed all distances inside the auxiliary group stay fixed.
The ordinary facets give the first term by the calculation in
Theorem~\ref{thm:weakcompare} with an extra factor $P_A(y)$.
For an ordinary and an auxiliary line the same parametrization
leaves the auxiliary density $\rho_l P_A$ in place of its
single-axis density divided by its slope and multiplied by the
other distribution factors. This follows by conditioning the
auxiliary vector on the value of its $l$th line and requiring
the remaining lines to be below it. The slopes in the two
orthogonal blocks have reference distance
$\sqrt{(\lambda_i^a)^2+(\lambda_l^a)^2}$, which cancels as before.
No nonsingularity within the auxiliary block is required.
We will replace the first term by the base expression and omit
the second, up to an upper error $\lessapprox m^{-1-1/20}$.

First, typically,
\begin{equation}\label{eq:fineuniform}
              \max_i H_i^a\lessapprox m^{-1}
                           \quad(m^{-10}\le u<1)
\end{equation}
on its domain. To see this, at $u=1/2$ the conditional mass
bound gives $P_i^a\lessapprox m^{-1}$ for all ordinary $i$.
At any level $u$ we have $1-P_A(y)\le\pi_A/u$, since the
auxiliary maximum can exceed $y$ while all ordinary scores stay
below it. Thus at the median $P_A=1-o(1)$, and the sum
of the ordinary tails tends to $\log 2$ by the product identity.
The sum of tails on axes with right slope larger than $2C_1rd$
there is $o(1)$. Otherwise with probability bounded below at
least one of those axes exceeds its threshold while all the
other ordinary axes stay below theirs and the auxiliary maximum
stays below the median. This would select a line of large
slope by convexity. On the remaining axes the sum of the tails
is bounded below, and the thresholds are at least $(1-o(1))d$.
A decrease of $C r\ell$ from the median level decreases each
of these thresholds by at least $C\ell/(2C_1d)$ as long as the
floor has not been reached. Mills' inequalities show that the
tail sum would exceed $10L$ for $C$ large, so the product would
fall below $m^{-10}$. Thus the relevant decrease is at most
$C r\ell$. Even at the smallest allowable slope every inverse
decreases by at most $O(\ell/(\tau r^2 d))=o(d)$. This proves
\eqref{eq:fineuniform}, also for $u>1/2$ by monotonicity.
For $u<m^{-10}$ the bound $H_i^a\le C(1+\sqrt{\log(1/u)})$
from Theorem~\ref{thm:weakcompare} suffices.

We can now estimate the second integral of \eqref{eq:finefacet}.
For $u\ge m^{-10}$, typically
\[
   \left|\sum_i H_i^a v_i\right|
       \le \|C\|_{\rm op}^{1/2}|H^a|
       \lessapprox m^{-1/4}
\]
by Lemma~\ref{lem:finegram}. The absolute integral there is at
most $m^{-1/4+o(1)}\pi_A\lessapprox m^{-5/4}$. For $u<m^{-10}$
use the crude $C m(1+\sqrt{\log(1/u)})$ bound for the vector
and $D_A/D_a\le1$. The first integral is bounded above by
$m^{o(1)}\int\max_i H_i^a\,du\lessapprox m^{-1}$, using
$K\ge-I$, $D_a\ge D_o$ and the slope bound. On atypical inputs
both upper estimates have polynomial bounds using the crude
inverse hazard estimate on the whole range. These facts, the
grid error and the third hypothesis give \eqref{eq:finedelta}.

Take $\nu=1/16$ and $\mathcal U=[m^{-\nu},1-m^{-\nu}]$.
All the following level estimates are on typical inputs.
Outside $\mathcal U$, the first term in \eqref{eq:finefacet}
is bounded above
by $m^{-1-\nu+o(1)}$ by positive semidefiniteness, the upper
slope bound and \eqref{eq:fineuniform}. On $\mathcal U$ both
quantile systems are defined. Indeed the unadjusted floor
has mass at most $m^{-1+o(1)}$, by
Lemma~\ref{lem:finetypical} and the product formula at $x=\zeta(t)$.
Moreover
\begin{equation}\label{eq:finedenom}
       m^{-\nu-o(1)}\le D_o,D_0\le m^{o(1)} .
\end{equation}
For the lower bound use
$\sum_i P_i^a\ge1-u/P_A\ge(1-u)/2$ since $1-P_A\le\pi_A/u$.
For the upper
bound use \eqref{eq:fineuniform}. For the base system use
\eqref{eq:finep} since a level above the floor has original
threshold at least $\zeta(t)$.

\subsubsection{Controlling the inverse coordinates and slopes}

Let $B_i^*$ be the conditional probability, under the same
reference coordinates, that membership in winning ordinary axis $i$
differs between $J^a$ and the base maximum. We have
\begin{equation}\label{eq:finemismatch}
 \int_{\mathcal U}|P_i^a-P_i^0|\,du\le B_i^*,
       \qquad \E\sum_i (B_i^*)^2\lessapprox m^{-2}.
\end{equation}
For the first assertion, at $N_i=y$ the conditional chance that
axis $i$ wins, multiplied by $\Phi(y)$, is the distribution
function of the full maximum at the score of that axis, taken
as zero below the constant. Its generalized inverse above the
floor mass is $x_i^a(u)$, with the same statement for the base.
Integrate the difference between the two subgraphs in $du$
and $d\Phi(y)$. This proves the bound, including unused axes.

For the second assertion count outcomes where $J^a$ is
auxiliary separately. Their contribution to the sum of squared
ordinary mismatch probabilities is at most $\pi_A^2$ since
at most one base axis wins. On the other outcomes compare
$J^a$ to the maximizer of the perturbed ordinary scores and $c$.
The expected original line loss to this maximum on those
outcomes is bounded by $\Delta(W)$.
In a neighborhood of any level at least $c$ of width $r^5$,
the density of each nonconstant score is at most $m^{-1+o(1)}$ because
the inverse is still at least $(1-o(1))d$ by the lower slope
bound. Thus the chance of a wrong choice involving axis $i$ with
loss at most $z$, $0<z\le r^5$, is at most $m^{-1+o(1)}z$.
Condition on all other coordinates and compare to the best other
option including the floor. If $\Delta_i$ is the portion of the
conditional expected line loss on wrong choices involving $i$,
the remaining probability is at most $\Delta_i/z$, and
$\sum_i\Delta_i\le2\Delta(W)$. For $z>r^5$ the first bound
also holds, using the conditional mass bound for $J^a$ and the
normal tail for a true win. Optimizing in $z$ and using
\eqref{eq:finedelta} gives the required sum of squares for
this comparison.

Next compare the perturbed ordinary and base maxima. Here
we can ignore coordinate tails $|Z_i^o|>Dd$ at total cost
$m^{-10}$ by taking $D$ large. For the comparison at $i$ let
$B_{-i}$ be the absolute change of the best other ordinary
score including the floor, with the same truncation of the
coordinates. Its conditional expectation is at most
$m^{-1+o(1)}\sum_l B_l$, because a winner improving on the
floor in either problem requires a high coordinate. One may
implement the truncation by ignoring out-of-range coordinates.
A change of winner involving $i$ requires the base comparison
at $i$ to be within $B_i+B_{-i}$. Conditional on the others,
the density bound applies for a width at most $r^5$. For larger
width use that $i$ must beat the floor in at least one comparison.
Thus the probability is at most
$m^{-1+o(1)}(B_i+\E[B_{-i}\mid W])$ up to the indicated tails.
The assumed sum of squares of $B_i$ proves
\eqref{eq:finemismatch}.

Write $H^a,H^0$ for the vectors of inverse hazards. From
\eqref{eq:finemismatch} we obtain
\begin{align}
 &\int_{\mathcal U}|H_i^a-H_i^0|\,du
              \le m^{o(1)}B_i^*+m^{-10},\label{eq:finehaz}\\
 &\E\int_{\mathcal U}|D_o-D_0|\,du
                       \lessapprox m^{-1/2} .\label{eq:fineDs}
\end{align}
The expectations here and below can be restricted to typical
inputs. For \eqref{eq:finehaz} restrict first to inverses at
most $6d$, since the smaller tails and densities cost less than
$m^{-10}$. The derivative of the inverse hazard as a function
of the upper tail probability is bounded there by $C d$ on the
relevant range. For \eqref{eq:fineDs} the change from the
numerators is now bounded by Cauchy--Schwarz. We detail the
slopes. The squared difference of the slope of any supporting
line and the derivative of its score at a point is at most
twice the Lipschitz constant of the derivative times the
vertical loss to that line. This follows by moving in the
direction of steepest decrease of the nonnegative difference.
Consequently the integral of the absolute slope mismatch at
the winning coordinate with respect to winning probability
is $\lessapprox m^{-1/2}$ in expectation by
\eqref{eq:finedelta}. The same bound holds for the change
of derivative from a perturbed score to the base score at
that coordinate, using the conditional mass bound, Cauchy--Schwarz
and $\E\sum B_i^2\lessapprox1$. On $D_A\le D_o$ we may pass
to the weights $H_i^a\,du$ because $\lambda_i^a D_a\lessapprox1$.
The remaining levels have length at most $2\pi_A$ and contribute
$\lessapprox m^{-1}$ by \eqref{eq:fineuniform} and the slope bounds. Finally changing the argument
of the base derivative from $x_i^a$ to $x_i^0$ costs at most
$m^{o(1)}|P_i^a-P_i^0|$ when multiplied by
$\min(H_i^a,H_i^0)$, by monotonicity of $\varphi$ for positive
arguments. The change of weight to this minimum costs the
bound \eqref{eq:finehaz}. All reciprocal slopes incur only
$m^{o(1)}$ factors. This proves \eqref{eq:fineDs}.

\subsubsection{Removing the prices from the correction}

Put $R=K H^0$. Typically on $\mathcal U$,
\begin{equation}\label{eq:fineR}
 \sup |(H^0)^\top K H^0|\lessapprox m^{-1},
       \qquad \sum_i\sup |R_i|^2\lessapprox m^{-1/2}.
\end{equation}
Indeed at a base threshold $x$, $H_i^0=\sigma_0 l_i(x)/(1-p_i(x))$
on the ordinary axes. Thus
$|\sum_i v_i H_i^0|\lessapprox m^{-1/2}$ with the same bound
on its first derivative in $x$, by Lemma~\ref{lem:finetypical}.
Only $\mathcal I$ is needed on $\mathcal U$, since the upper
coordinate tail beyond it is negligible. This gives the first
assertion and the pointwise bound on $|R|^2$, using
$\|C\|_{\rm op}\le(\operatorname{tr} C^2)^{1/2}
\lessapprox m^{1/2}$. The same norm estimate holds for $R'$,
so integration on this interval gives the sum of coordinate
suprema in \eqref{eq:fineR}.

For $E=H^a-H^0$, positive semidefiniteness gives
\[
     (H^a)^\top K H^a\ge
        (H^0)^\top K H^0+2E^\top R-|E|^2 .
\]
The integral of $|E|^2$ has expectation $\lessapprox m^{-3/2}$
by \eqref{eq:fineuniform}, \eqref{eq:finehaz} and
\eqref{eq:finemismatch}. The integral of $|E^\top R|$ has
expectation $\lessapprox m^{-5/4}$ by Cauchy--Schwarz across
coordinates using \eqref{eq:fineR} and \eqref{eq:finehaz}.
Thus after division by $D_a\ge D_o$ both errors are allowed.
Replacing $D_a$ by $D_o$ in the remaining term costs
$\lessapprox m^{-1+\nu}\pi_A$ by \eqref{eq:fineR} and
$1/D_o-1/D_a=(D_A/D_a)/D_o$. To replace $D_o$ by $D_0$ use
\eqref{eq:finedenom}, \eqref{eq:fineDs} and the first estimate
of \eqref{eq:fineR}. This costs $\lessapprox m^{-3/2+2\nu}$.

It remains to restore the missing ends of the base integral.
Changing variables to the original threshold $x$, the integrand
without the factor $-1/2$ becomes
\[
   \prod_i(1-p_i(x))\,(H^0)^\top K H^0\,\widehat h'(x)\,dx
\]
over $x\ge\zeta(t)$, with the product on ordinary axes.
Below $u=m^{-\nu}$ it has absolute integral
$\lessapprox m^{-1-\nu}$ by the first bound of \eqref{eq:fineR}
in this parameter. Above $u=1-m^{-\nu}$ one has
$P(x)\lessapprox m^{-1-\nu}$ by \eqref{eq:fineA}. On this range
in $\mathcal I$, the proof of Lemma~\ref{lem:finetypical} gives
$|\sum v_i l_i(x)|\lessapprox m^{-1/2-\nu}$ and
$\max l_i(x)\lessapprox m^{-1-\nu}$ by the smaller density
bound in its covariance calculation. Beyond $\mathcal I$
the density tails are negligible, also after summation over
pairs. These estimates justify restoring both ends.
Atypical inputs in the base expression can be discarded as well,
by the bound on each facet integral obtained by dropping all
distribution factors other than the two tied densities.

Finally replace $H_i^0$ by $\sigma_0 l_i$ and the product by
$q(x)$ on $\mathcal I$. The vector change in $\sum v_i H_i^0$
has norm $\lessapprox m^{-1}$ and the product error is
$\lessapprox m^{-1/2}$ by \eqref{eq:fineA}, \eqref{eq:finegram}
and Taylor expansion. Thus the change in the integral is
$\lessapprox m^{-3/2}$. Taking expectation uses
$\E l_i(x)l_l(x)=b_{\theta C_{il}}(x,x)$. In the restored tails
we can use $h'$ itself by monotonicity, $h\le m$ and the density
bound. This proves \eqref{eq:fineprice}.
\qed

\subsection{The contribution of the other projections}\label{sec:fineprofile}

A large value of a competing projection suppresses the chance
that label $i$ wins. We isolate the linear response to the
centered number of competitors above a prescribed level $z$.
Its energy will supply the second correction to the comparison.

Let $z$ be standard normal, independent of a standard Gaussian
vector $U$ in the original space. For $i\in\mathcal O$
write $P_i^{\perp}$ for orthogonal projection off $v_i$ and
$\mathcal E_i$ for conditional expectation given $P_i^\perp U$
on functions of $U$. Define
\begin{align}
 F(z,U)&=-q(z)\sum_{l\in\mathcal O}
       (1_{\{v_l\cdot U>z\}}-P(z)),\qquad
       R_i=\mathcal E_i F,\qquad R_i^+=\Pi_{\ge2}^U R_i .
                                                    \label{eq:fineF}
\end{align}
The projection $\Pi_{\ge2}^U$ commutes with $\mathcal E_i$.
Identify a function of $(z,P_i^\perp U)$ with one of
$(v_i\cdot X,P_i^\perp X)$ when computing its energy.
For such a function $g$ or one of $(z,U)$ set
\[
  \mathcal N(g)^2=S_r(g)/J,\qquad
  \mathcal B g=\frac1\eps\int g(z,\cdot)\psi_z\,d\gamma_1(z),
  \qquad K_0=\eps^2 C_d/J .
\]
Thus $\mathcal N(g)^2=K_0\|T_{\sqrt r}^U\mathcal B g\|_2^2$.
Use the same notation for the associated bilinear pairing
$\mathcal N(g_1,g_2)$.

\begin{lemma}\label{lem:fineF}
For any fixed $s_0\ge2$ and $\xi=o(1)$, and $z\in\mathcal I$,
\begin{align}
 \|T_{\sqrt{\xi}}^U F(z,\cdot)\|_{s_0}&\lessapprox m^{-1/2},
          \label{eq:fineFbound}\\
 \frac1m\sum_{\mathcal O}
    \|T_{\sqrt{\xi}}^U(F-R_i)(z,\cdot)\|_{s_0}^2
                      &\lessapprox m^{-3/2}.             \label{eq:fineFdiff}
\end{align}
Here $\xi\ge0$. Both estimates hold after projecting on degrees
at least two, and hold also with $\mathcal B$ applied to the
displayed functions before smoothing. Moreover
\[
 \mathcal N(R_i^+)^2\lessapprox m^{-1},\qquad
 R_i-R_i^+=-\frac{q'(z)}m(P_i^\perp V)\cdot U .
\]
In particular for $g_i=f_i-q(z)$ in its maximizing coordinates,
$\mathcal N(g_i,R_i-R_i^+)=0$.
\end{lemma}

\begin{proof}
For the first bound repeat Lemma~\ref{lem:finetypical} with
$\theta=\xi$. For the difference it again suffices to treat
second moments with $\xi$ replaced by $(s_0-1)\xi$.
Orthogonal projection subtracts the squared norm of the projected
function. The two squared norms have kernels
\[
    K_z(a)=q(z)^2(J_{\xi a}[z,z]-P(z)^2)
\]
at arguments $C_{jl}$ and $C_{jl}-C_{ij}C_{il}$ respectively,
summed over $j,l\in\mathcal O$. For the projected function
this uses independent resampling along $v_i$ in the two copies.
For the linear part use
$K_z'(0)\le m^{-2+o(1)}$ and
\[
   \frac1m\sum_i |v_i\cdot V|^2
                       \le \|C\|_{\rm op}|V|^2/m\lessapprox m^{1/2}.
\]
For the remainder $|K_z''|\lessapprox m^{-2}$ on $[-1,1]$ and
\begin{equation}\label{eq:finetriple}
 \frac1m\sum_{i,j,l}
  \big(|C_{jl}C_{ij}C_{il}|+C_{ij}^2 C_{il}^2\big)
                  \lessapprox m^{1/2} .
\end{equation}
Indeed the first sum before division is the trace of the cube
of the entrywise absolute matrix and is bounded by its Frobenius
norm cubed. For the second use
$\max_i\sum_j C_{ij}^2\le\|C\|_{\rm op}$
and \eqref{eq:finegram}. This proves \eqref{eq:fineFdiff}.
The argument works for the higher degrees by deleting the linear
part before computing the second moment.

For the operator $\mathcal B$, use Minkowski also in the
square sum over axes. In these estimates one may keep the
factor $q(z)$ outside all the moment bounds. The integral of
$q(z)\|\psi_z\|\,d\gamma_1(z)/\eps$ is bounded by the Gaussian
tail substitution in Section~\ref{sec:weaktesting}. Outside
$\mathcal I$ use $|F|\le m q(z)$ and \eqref{eq:weakvectors}.
At the lower end $q(z)\le\exp(-\exp(A_{\rm cut}/(2r)))$ and at the
upper end the normalized integral of $\|\psi_z\|$ is
$\lessapprox m^{-12}$ by direct integration. Choose $A_{\rm cut}$ so
the lower end is smaller than any power of $1/m$.
This proves the stated integral bounds. The linear component
uses $q'=m\varphi q$. Finally
$T_r(q'(z)Y)=s h'(z)Y$ with $Y$ transverse, so the orthogonality
is exactly stationarity of the maximizing direction.
\end{proof}

The energy of this response and the covariance correction lead
to the following functions of $a\in[-1,1]$.
\begin{align}
 \mathcal D(a)&=\frac1J\int q(x)q(y)
         (J_{ra}[x,y]-P(x)P(y))\,d\gamma_r(x,y),\label{eq:fineD}\\
 \mathcal G(a)&=\int_{\R} h'(x)q(x)
       \{J_{\theta a}[x,x]-P(x)^2
                       +(1-\theta)a b_{\theta a}(x,x)\}\,dx .
                                                        \label{eq:fineG}
\end{align}
The measure $\gamma_r$ here is the correlated scalar Gaussian
pair. The next estimate identifies the common linear term and gives a
strict lower bound for the difference away from $a=0$.

\begin{lemma}\label{lem:fineDG}
Put
\[
   \mathfrak r=\mathcal D'(0)=\mathcal G'(0)
      =\frac{r}{m^2J}\langle q',T_r q'\rangle
                     \sim \frac{r d^2}{m^2}.
\]
Then
\begin{equation}\label{eq:fineRenergy}
  \frac1m\sum_{\mathcal O}\mathcal N(R_i^+)^2
         \doteq\sum_{j,l\in\mathcal O}
              \{\mathcal D(C_{jl})-\mathfrak r C_{jl}\}.
\end{equation}
For a constant $c_2>0$ and every $|a|\le1$,
\begin{equation}\label{eq:fineGdom}
 \mathcal G(a)-\mathcal D(a)\ge
        \frac{c_2 r}{m^2}\min\{\theta d^4 a^2,1\}.
\end{equation}
\end{lemma}

\begin{proof}
Use $q'=m\varphi q$ and $h'=r T_r q'/s$ to obtain both
derivatives at zero. Moreover
\begin{equation}\label{eq:fineqvec}
                  \mathcal B q'/d=\psi_d+o(1)
\end{equation}
in norm. Substitute $t=mP(z)$ and use
$q'(z)/d=t e^{-t}\varphi(z)/(dP(z))$, with the length and angle
in \eqref{eq:weakvectors}. At fixed $t>0$ the hazard ratio to
$d$ tends to one and the vector difference tends to zero.
Domination on $t\ge1$ with $z\ge0$ follows from the bound $Cte^{-t}$
and for $0<t<1$ use $C t^{1-\beta}(1+\sqrt{|\log t|})$.
The negative $z$ part is negligible. This proves
\eqref{eq:fineqvec} and the equivalent for $\mathfrak r$.

Using \eqref{eq:fineF} and projecting away degree one, the exact
summand in \eqref{eq:fineRenergy} before averaging in $i$ is a
sum over $j,l$ of $\mathcal D(a)-\mathfrak r a$ at
$a=C_{jl}-C_{ij}C_{il}$. Here $\mathcal D''\lessapprox m^{-2}$
uniformly since on $\mathcal I^2$ the differentiated kernel
has this bound and $\int q(x)q(y)d\gamma_r/J=u\le1$.
For the complementary tails use the same Gaussian estimates
as in the preceding lemma. Thus \eqref{eq:finetriple} bounds
the change to $C_{jl}$ by $m^{-3/2+o(1)}$ after averaging.
The factor $k/m$ may be replaced by one since
$\sum C_{jl}^2\lessapprox m$ and $p\lessapprox m^{-1}$.

For the comparison define $L_b(x,y)=b_b(x,y)/(\varphi(x)\varphi(y))$.
Consider the probability measure
\[
      d\omega(x,y)=q'(x)q'(y)\,d\gamma_r(x,y)/
                                      \langle q',T_r q'\rangle .
\]
Then
\[
  \mathcal D'(a)/\mathfrak r=\E_\omega L_{ra}(x,y),\qquad
  \mathcal G'(a)/\mathfrak r=
     \E_\omega\big[L_{\theta a}(x,x)
          +(1-\theta)a\theta\,\partial_b L_b(x,x)|_{b=\theta a}\big].
\]
In the second formula the marginal in $x$ is precisely
$h'q\varphi^2\,dx/\mathfrak r$. On $d/2\le x,y\le 3d$
the explicit Gaussian density gives
\[
  c d^2\le\partial_b\log L_b(x,y)\le C d^2
                     \qquad (|b|\le\theta).
\]
Since $r/\theta\to0$, for $a>0$ the equal-argument ratio
$L_{\theta a}(x,x)$ exceeds $L_{ra}(x,y)$ by at least
$c'\theta a d^2$ there. For $a<0$ the ordering is reversed,
with difference at least $c'\theta |a|d^2$ as long as
$\theta |a|d^2\le1$. The extra derivative term has the
favorable sign on this rectangle. The complement contributes
an error at most $m^{-3}|a|$ to the difference of normalized
derivatives. Indeed subtract the value at zero in both ratios
and use the mean value theorem. The first two density derivatives
are bounded by a fixed polynomial times
$\exp(O(\theta)(x^2+y^2))$. On a coordinate below $d/2$ use
$q\le e^{-m^{1/2}}$, and above $3d$ use the Gaussian tail
in $q'=m\varphi q$ as well as the joint density.
The denominator is asymptotic to $Jd^2$.
Integrating from zero, retaining at least the segment
$|a|\le1/(\theta d^2)$ along either ray, proves
\eqref{eq:fineGdom}.
\end{proof}

\subsection{Separating a common perturbation of the scores}\label{sec:finetests}

The response $R_i^+$ is nearly common to all ordinary labels
after smoothing, by \eqref{eq:fineFdiff}. A common increasing
score preserves their order. To exploit this fact we test the
response and the residual separately. For each ordinary axis put
\[
 E_i=g_i-R_i^+,\qquad e_i=\mathcal N(E_i)^2,\qquad
         \bar e=\frac1m\sum_{\mathcal O} e_i .
\]
By Lemmas~\ref{lem:finegram} and \ref{lem:fineF},
$\bar e\lessapprox m^{-1}$ and $\max e_i=O(\tau)$.
Since $E_i$ may have either sign and may exceed one in absolute
value, we specify how the truncations of
Section~\ref{sec:weaktesting} apply.

\subsubsection{Definition of the tests}

Write $v=d(z-d)$ and use $k(v)$ from \eqref{eq:weaktestb}.
For any of the functions $g$ in the preceding section set
\[
       \mathcal V g=K_0 T_{r/\sqrt\theta}^U\mathcal B g,\qquad
       b[g](z,W)=\langle\psi_z,\mathcal V g(W)\rangle .
\]
The variable $W$ is the common observation. If $g$ lives on
the transverse coordinates of $i$, only $P_i^\perp W$ is used.
In a pairing involving $U$ the observation has correlation
$\sqrt\theta$ with $U$ and is independent of the extra scalar $z$.
Thus
\begin{equation}\label{eq:finepair}
      \frac1\eps \E[g_1(z,U)b[g_2](z,W)]
                              =\mathcal N(g_1,g_2).
\end{equation}
In pairings on the original input this is understood with
$z=v_i\cdot X$ and the transverse block of $X$ correlated with
$P_i^\perp W$.

For $E_i$ let $V_0,V_1,V_2$ be the three pieces of $\mathcal V E_i$
as in \eqref{eq:weaktestb}, and define the raw perturbation
\[
      b_i^e=b[E_i]-\langle\psi_d,V_0\rangle
                            -k(v)\langle\psi_d,V_1\rangle .
\]
Use exactly the clipping of Section~\ref{sec:weaktesting}, with
$D=e_i$, $\bar D_i=\max(e_i,1/m)$, $A=A_{\rm cut}$,
$a=A_{\rm cut}/r$ and $b_{+,i}=a+12\log(1/\bar D_i)$.
That is, discard if $N=\sum_{j=0}^2\|V_j\|>\bar D_i^{1/4}$.
On retained inputs use this perturbation for $-a\le v\le b_{+,i}$
and its tangent extensions outside. Denote the result by $\eta_i$.
If $b_{+,i}>12L$ we can cut at $12L$ instead.
This extension is applied to the perturbation alone.

Use $b[R_i^+]$ on $\mathcal I$, with tangent extensions outside
and with the perturbation set to zero whenever
$\|\mathcal V R_i^+\|>m^{-1/3}$. Call the result $\xi_i$.
Define the \emph{common} perturbation $\xi$ in exactly the same
way from $\Pi_{\ge2}^U F$ on the full block. Our scores are
\begin{equation}\label{eq:finescores}
       H_i=\widehat h+\xi_i+\eta_i,\qquad H^b=\widehat h+\xi .
\end{equation}
The second is the same function of $z$ for every ordinary axis
once $W$ is specified. Use the first at the $i$th ordinary
decision, allowing the floor $c$ instead if $H_i<c$.
The actual reward at such a decision is thus $\max(c,H_i)$.

On every fixed $|z|\le C d$ use the norm $\|\cdot\|_*$ of the
function and its first derivative in $z$, taking both suprema.
By Lemma~\ref{lem:fineF} with $\xi$ there set to $r^2/\theta$,
\eqref{eq:weakvectors}, and the indicated clipping, for all
fixed $s_0\ge2$ we have
\begin{align}
 \big\|\,\|\xi\|_*+\|\xi_i\|_*\,\big\|_{s_0}
           &\lessapprox m^{-1/2},\quad
 \frac1m\sum_i\E\|\xi_i-\xi\|_*^2\lessapprox m^{-3/2},
                                                    \label{eq:finexi}\\
 \big\|\,\|\eta_i\|_*\,\big\|_{s_0}
           &\le m^{o(1)}\sqrt{e_i}.                    \label{eq:fineeta}
\end{align}
The first two clippings at $m^{-1/3}$ are on events of probability
smaller than every fixed power of $1/m$, by fixed high moments.
For \eqref{eq:fineeta} use \eqref{eq:weaktesthc}, which holds for
$E_i$ by its norm definition alone. Factors $\|\psi_z\|$ and the
tangent extensions cost $m^{o(1)}$ on the indicated intervals.

The smoothness, slope and threshold assumptions of
Proposition~\ref{prop:fineprices} follow from the derivative
bounds in Section~\ref{sec:weaktesting}. In particular on
$-a\le v\le b_{+,i}$ the residual and its first two derivatives
in $v$ are $o(r^l H(v))$ at order $l=0,1,2$. Beyond the
right endpoint while still in $\mathcal I$, its tangent obeys
the same bounds since $(\log H)'\ge c' r$, and the base score
remains convex. The reference perturbations have the same
bounds by the deterministic clipping. Increasing $A_{\rm cut}$ as needed
we have $H(-a)<c/8$ and no score in \eqref{eq:finescores}
can beat the floor for $v<-a$. The derivatives are continuous,
including at tangent extensions.

\subsubsection{The reward on the original selection}

Define
\[
 \mathcal L=\sum_{\mathcal O}\E[(q(z)+R_i(z,U))(\eta_i+\xi_i)(z,W)]
\]
with the pairing convention of \eqref{eq:finepair}.
The following inequality keeps the cost of the residual.
\begin{lemma}\label{lem:finepay}
Under \eqref{eq:finerange},
\begin{align}
 \sum_{\mathcal O}\E f_i(X)(\max(c,H_i)-h)(v_i\cdot X,W)
  \ \ge_{\rm e}\ 
     \mathcal L+\frac1m\sum_{\mathcal O}
                \{ e_i+\mathcal N(E_i,R_i^+)\}
       -o(\bar e)-o(\mathfrak r |V|^2).                  \label{eq:finepay}
\end{align}
Here $\ge_{\rm e}$ uses the same tolerance as $\le_{\rm e}$,
and a loss written as $o$ of a nonnegative quantity is bounded
by that quantity times a scalar tending to zero.
\end{lemma}

\begin{proof}
First ignore clipping and the floor, and use $h$ in place of
$\widehat h$. After subtracting $\mathcal L$ with the same raw
tests, the pairing on each axis divided by $\eps$ is the pairing
of $E_i-(R_i-R_i^+)$ with $b_i^e+b[R_i^+]$.
Before the two subtractions in $b_i^e$ this is exactly
$e_i+\mathcal N(E_i,R_i^+)$, by \eqref{eq:finepair} and
Lemma~\ref{lem:fineF}. The constant subtraction costs
$O(e^{-m})$ as in Section~\ref{sec:weaktesting}, and the linear
one pairs to zero with $g_i$ by the axis derivative. It pairs
with $R_i-R_i^+$ at a cost at most
\begin{equation}\label{eq:finelinearaxis}
                  o(1)\sqrt{e_i\,\mathfrak r}\,|P_i^\perp V|.
\end{equation}
Indeed the degree-one part of $\mathcal B E_i$ is orthogonal
in its scalar Hilbert coordinate to $\mathcal B q'$ in every
transverse direction. Thus by \eqref{eq:fineqvec},
$\|\langle\psi_d,V_1\rangle\|_2=o(\sqrt{r e_i/\theta})$.
In the pairing there is a factor $\sqrt\theta$ from the
transverse degree. Also
$\int q'(z) k(v)\,d\gamma_1(z)/\eps=O(d)$ by the vector
formula for $k(v)$ in Section~\ref{sec:weaktesting} and
\eqref{eq:fineqvec}. This proves \eqref{eq:finelinearaxis}, which
sums to the indicated errors by Cauchy--Schwarz.

Here are details on clipping, in particular on the part where
$E_i$ need not be bounded. The common-profile terms $\xi_i$
can be truncated at $m^{-1/3}$ with error smaller than every
power of $1/m$ by \eqref{eq:finexi} before clipping and the
bound $|F|\le m$. Below $-a$ use the floor on actual choices.
As in Section~\ref{sec:weaktesting}, its gain over $h$ after
division by $\eps$ is at least $cp_-/2$, where
$p_-=\E[f_i 1_{\{v<-a\}}]/\eps=O(\tau)$.
The signed raw test against $g_i$ on that part costs at most
\[
          C\big(\sqrt{e_i}+m^{-1/2+o(1)}\big)p_-^\alpha
                       +O(m^{-8})
\]
by the vector pairing and the bound for $k(v)$ there.
The first term with $\sqrt{e_i}$ is $o(e_i+p_-)$.
For the other term Young's inequality with exponents
$1/(1-\alpha)$ and $1/\alpha$ bounds it by $cp_-/8+O(m^{-8})$.
Terms with $R_i$ or $q$ on this portion are negligible, since
$|R_i|\le m q$ and $q\le\exp(-\exp(A_{\rm cut}/(2r)))$.
For raw pairings this can also be seen by restricting the
first factor in \eqref{eq:finepair}. Beyond $12L$ the normalized
coordinate mass is $\lessapprox m^{-12}$. Even with the factor
$m$ in $R_i$ all such errors are negligible, by
\eqref{eq:weakvectors}, the vector bound on $k(v)$, and Gaussian
integration, using $h\le m$ for the actual base score.

For the earlier extension of $\eta_i$ at $b_{+,i}<12L$,
the absolute error paired against $f_i,q$ in normalized units
is at most $C\sqrt{e_i}\exp(-b_{+,i}/2)$. Indeed on the positive
part the unextended perturbation has mean absolute value at most
$C\sqrt{e_i}e^{Cr v}$ by \eqref{eq:weaktesthc}, and the same
estimate with adjusted constants holds for its tangent. Use
$f_i\le1$ and independence of $z,W_i^\perp$. For $R_i$ use
$\|T_{\sqrt\theta}^U R_i(z,\cdot)\|_2\lessapprox m^{-1/2}$
from Lemma~\ref{lem:fineF} before this integration.
The resulting cost is $o(e_i)+O(m^{-2})$.
Finally on $[-a,b_{+,i}]$ discarding large $N$ costs
$o(e_i)+O(m^{-2})$ against $f_i,q$ exactly as in
Section~\ref{sec:weaktesting}. Against $R_i$ the same argument
works by Cauchy--Schwarz with $T_{\sqrt\theta}^U R_i$,
using $\|N1_{\{N>\bar D_i^{1/4}\}}\|_2
\le C\sqrt{e_i}\,\bar D_i^{\theta/(16r)}$ from
\eqref{eq:weaktesthc}. These estimates prove \eqref{eq:finepay}.
\end{proof}

We verify the selection hypotheses needed later.
Under \eqref{eq:finerange} the total probability of a change to
the floor on an ordinary choice is $\lessapprox m^{-1}$.
Indeed
\begin{equation}\label{eq:finebasegap}
 \E\max(c,h(\max_{\mathcal O} v_i\cdot X))
             -\sum_{\mathcal O}\E f_i h(v_i\cdot X)-pc
                   \lessapprox m^{-1}.
\end{equation}
The upper bound follows by the scalar comparison as in
Section~\ref{sec:weakgeometry}, now with $E_c\le ce^{-t}$
and $p\lessapprox m^{-1}$. The lower bound for the selected
reward follows from \eqref{eq:finegram} as in its proof.
For the conditional mass bound choose $c'=c+r/L^2$, so $T_{c'}\ge (1-o(1))L$ by
\eqref{eq:weakhzd}. Equation~\eqref{eq:finebasegap} at $c'$
shows that ordinary choices with $h\le c+r/(2L^2)$ have
probability $\lessapprox m^{-1}$, since the maximum at $c'$
exceeds their score by at least $r/(2L^2)$. These choices
depend only on $X$ and the original randomization, so their
conditional probability is typically $\lessapprox m^{-1}$
by hypercontractivity. If a choice with larger $h$ changes to
the floor, it must have $B_i\ge r/(2L^2)$ on $|z|\le Dd$.
Typically there are at most $m^{o(1)}$ such axes, by
\eqref{eq:finexi}, \eqref{eq:fineeta}, Minkowski and
\eqref{eq:finegram}. Each original label has conditional
probability typically $\lessapprox m^{-1}$ by hypercontractivity
and a union bound. The extreme $|z|$ tails are harmless, and
all exceptional choices together have conditional probability
typically $\lessapprox m^{-1}$ by the same argument.

Lastly a selected ordinary tangent of slope above $C_1rd$ for
a sufficiently large fixed $C_1$ requires $v\ge2\ell$ by
\eqref{eq:weakH1} and the derivative estimates. The conditional
sum of these tail probabilities is $o(1)$ typically by
\eqref{eq:fineA}. The auxiliary scores of
Lemma~\ref{lem:weakwide} have smaller slopes.
This proves the second hypothesis of Proposition~\ref{prop:fineprices}.

\subsection{Expansion under conditional independence}
\label{sec:fineindependent}

We now compute the three contributions to the reference
maximum. The unperturbed scores give the pair correction in
\eqref{eq:fineM0}. The perturbations contribute the linear
functional $\mathcal L$ of Section~\ref{sec:finetests}, and the
auxiliary scores are controlled by the covering estimate.
Write $M_W^1$ for the maximum of the ordinary scores
\eqref{eq:finescores} and the floor $c$ on conditionally
independent inputs.
\begin{proposition}\label{prop:fineindependent}
We have
\begin{align}
 \E M_W^1&\le_{\rm e}\E M_W^0+\mathcal L+o(\bar e),
                                                      \label{eq:fineM1}\\
 \E M_W^0&\doteq u+E_c-p A_c+
     \frac m2\int h'(x)q(x)P(x)^2\,dx \nonumber\\
 &\hspace{18mm}-
  \sum_{\substack{i<l\\i,l\in\mathcal O}}
      \int h'(x)q(x)\{J_{\theta C_{il}}[x,x]-P(x)^2\}\,dx .
                                                      \label{eq:fineM0}
\end{align}
Adding the covering caps for the exceptional labels changes the
upper bound in \eqref{eq:fineM1} by at most
\begin{equation}\label{eq:fineauxcost}
       \frac{\nu}{m}\sum_{\mathcal B}(r x_i+\tau\vartheta_i)
                             +O(p m^{-\kappa_0 r})
\end{equation}
up to the same additive tolerance, with the notation and
assignments of Lemma~\ref{lem:weakwide}. Here and below
$\kappa_0>0$ may be decreased by a fixed factor.
\end{proposition}

\subsubsection{Expanding the base maximum}

For $x\ge\zeta(t)$ the conditional void probability is
$Q_W(x)=\prod_{\mathcal O}(1-p_i(x))$.
On $\mathcal I$ the estimates in Lemma~\ref{lem:finetypical} give
\[
   Q_W(x)=q(x)
   \left\{1+jP(x)-A(x)+\tfrac12 A(x)^2
                      -\tfrac12\sum_i p_i(x)^2+O(m^{-3/2+o(1)})\right\}
\]
typically. The mean of $A$ is zero. The diagonal terms of
$\E A^2$ cancel those in $\E\sum p_i^2$ except for $-kP(x)^2$
in the difference. For distinct indices,
$\E p_i p_l=J_{\theta C_{il}}[x,x]$. Integrate $1-Q_W$
against $\widehat h'(x)\,dx$ above the floor and add $c$.
Use $\mathcal P_c=u+E_c$, $A_c=\int_{\zeta(t)}^\infty
mP(x)q(x)h'(x)\,dx$. Replacing $k$ by $m$ in the diagonal term
costs $\lessapprox m^{-2}$. We may extend the correction integrals
to the whole line. Indeed on the omitted lower range in $\mathcal I$
there is a factor $q(x)\le e^{-t}\lessapprox m^{-1}$, and the
sum of the covariance terms is $\lessapprox m^{-1}$ by
\eqref{eq:fineA} and \eqref{eq:finep}. Outside $\mathcal I$
use the bounds in Lemma~\ref{lem:fineF} and the small upper
Gaussian tails. This proves \eqref{eq:fineM0}.

\subsubsection{The common perturbation and the order of the scores}

We first prove \eqref{eq:fineM1} with $\mathcal L$ replaced by
\begin{equation}\label{eq:fineL0}
   \mathcal L_0=\sum_i \E\int_{\zeta(t)}^\infty
        l_i(z)\prod_{l\ne i}(1-p_l(z))(\xi_i+\eta_i)(z,W)\,dz ,
\end{equation}
where all indices in this subsection are ordinary. Use $H^b$ in
\eqref{eq:finescores} on all axes simultaneously. It is increasing
and the winning nonconstant index is unchanged. Its comparison
with the floor can change only within
$m^{-1/2+o(1)}$ of $\zeta(t)$ in the coordinate, typically by
\eqref{eq:finexi} and the lower derivative bound. The conditional
probability that the maximum is in or below this band is
$\lessapprox m^{-1}$ by Lemma~\ref{lem:finetypical}. Thus this
first change in expected maximum equals \eqref{eq:fineL0}
with $\xi$ in place of $\xi_i+\eta_i$ up to $m^{-3/2+o(1)}$.

It remains to compare the scores $H^b+d_i$ to $H^b$, with
$d_i=\eta_i+\xi_i-\xi$. All estimates that follow may be
restricted to typical $W$ at arbitrary polynomial precision.
For each reward level $y\ge c$ let $p_i^b,p_i^1$ be the conditional
probabilities of exceeding it using $H^b$ and $H_i$ respectively.
Both are $\lessapprox m^{-1}$ uniformly. The elementary product
bound
\begin{align}
 \prod_i(1-p_i^b)-\prod_i(1-p_i^1)
 &\le \sum_i(p_i^1-p_i^b)\prod_{l\ne i}(1-p_l^b)
                     +C\sum_i(p_i^1-p_i^b)^2
                                                     \label{eq:fineprod}
\end{align}
follows by taking logarithms of the ratio, Taylor expansion of
each logarithm and $1-e^x\le-x$. The quadratic term integrated
in $y$ and averaged is $\lessapprox m^{-2}$.
Indeed the change of the exceedance probability is at most
$m^{-1+o(1)}\|d_i\|_*$ up to negligible coordinate tails.
The conditional density bound holds along the interval between
the two inverses, and their separation is bounded by the
supremum norm divided by the minimum slope. Alternatively one
can restrict both tail events to $|Z_i^o|\le Dd$ and use the
length of the interval on this restricted set. The reward range
there has length $m^{o(1)}$, and both the first and second
powers of the remaining tails integrate to $\lessapprox m^{-10}$
for large $D$. Now use \eqref{eq:finexi}--\eqref{eq:fineeta}.

The integral of the linear term of \eqref{eq:fineprod} is the
sum of increments, averaged over $Z_i^o$ conditional on $W$,
of convex functions with derivatives
\[
     1_{\{y>c\}}\prod_{l\ne i}(1-p_l^b(y)).
\]
Their first variations at $y=H^b(z)$ use the factor
$\prod_{l\ne i}(1-p_l(z))$, with the lower endpoint set by
$H^b$ rather than $\widehat h$. Moving this endpoint back to
$\zeta(t)$ costs $\lessapprox m^{-3/2}$ after summation,
by the small band estimate for the maximum and the uniform
polynomially small band width. More explicitly the density of
the winning coordinate on the band is at most $m^{-1+o(1)}$
by \eqref{eq:finep} and the product bound, and the perturbations
there are $m^{o(1)}$.

For clarity, we bound the nonnegative convex remainders.
The jump at the floor has size $\lessapprox m^{-1}$ uniformly,
by the same product estimate. Its total cost is bounded by that
factor times $\sum_i\E[|d_i|1_{\{v\ge-a\}}]\lessapprox m^{-1/2}$,
where $v=d(Z_i^o-d)$ here. This follows from \eqref{eq:finep},
\eqref{eq:finexi}--\eqref{eq:fineeta}. For the continuous part
we may bound the remainder for $d_i$ by half the sum of those
for $2\eta_i$ and $2(\xi_i-\xi)$ by convexity. The continuous
derivative has Lipschitz constant $\lessapprox1$ above the
floor by \eqref{eq:finep} and the minimum slope, including the
extensions above the central interval. Hence the second of
these two remainders costs $\lessapprox m^{-3/2}$ by
\eqref{eq:finexi}. In these estimates no perturbed or doubled
score is above the floor below $-a$, by the endpoint bounds and
the corresponding derivative bounds.

For $2\eta_i$ we need a small constant relative to $\bar e$.
In the coordinate $v$ on $|v|\le 2a$, the continuous derivative
measure just described, pulled back by $H^b$, is bounded by
\[
                  C\,d\big(q(d+v/d)\big).
\]
Indeed $\prod_{l\ne i}(1-p_l)=q(1+o(1))$ there by
\eqref{eq:finep}--\eqref{eq:fineA}. The sum of the conditional
densities divided by the corresponding nonexceedance probabilities
is at most $C m\varphi(z)$ by the same estimates, since
$m\varphi(z)\ge m^{-o(1)}$. This bound is deterministic
on typical inputs. Moreover $\partial_v H^b\ge c_{A_{\rm cut}} r$
there, using the tangent on the low side. Hence for $|v|\le a$
the proof of \eqref{eq:weakremainder} applies with $\eta_i$
as perturbation and without a jump. In using the normalized
density $C e^{-v}\,dv$ there, first remove the typical-event
restriction in the resulting nonnegative upper bound and integrate
$l_i(z)$ over $W_i$. This is legitimate because $\eta_i$ and
the quantities $M,N$ for this residual depend only on
$P_i^\perp W$. The remaining law of $z$ is standard normal.
The integral against $dq$ is bounded uniformly on $[-2a,2a]$
by the same Mills estimates. This gives $o(e_i)$ in normalized
units by \eqref{eq:weaktesthc}.

For $v\ge a$ the continuous derivative as a function of reward
has Lipschitz constant at most $C/r$ on the relevant segment.
Indeed the segment stays above $H^b(d)$ and
$\sum_l l_l(z)\le Cd$ for $z\ge d$ by \eqref{eq:fineA}
and then by monotonicity of the tail densities. The base
derivative in $z$ is at least $c'rd$. The positive-tail estimate
of Section~\ref{sec:weaktesting} applies, using again the
independence of $W_i$ and the residual. For its tangent
extension the same bound $\E\eta_i^2\le C e_i e^{Cr v}$
holds. Thus this range costs $o(e_i)$ in normalized units.
This proves the assertion with \eqref{eq:fineL0}.

\subsubsection{Recovering the transverse pairing}

On $\mathcal I$ we have typically
\[
       \prod_{l\ne i}(1-p_l(z))
                 =q(z)\{1-A(z)+O(m^{-1+o(1)})\}.
\]
The integrated error in \eqref{eq:fineL0} is $\lessapprox m^{-3/2}$
by the averaged second-moment bounds on the tests. We may
extend this last linear expression below $\zeta(t)$, since
$q\le e^{-t}\lessapprox m^{-1}$ there. Outside $\mathcal I$
the lower $q$ and upper normal tails absorb all factors as in
Lemma~\ref{lem:fineF}. The part of order zero in $A$ gives
the $q$ term of $\mathcal L$, since $l_i(z)$ integrates to
$\varphi(z)$ in $W_i$. The other part uses
$-q(z)A(z)=T_{\sqrt\theta}^U F(z,W)$. We may replace this by
$T_{\sqrt\theta}^U R_i(z,W)$ at total cost $\lessapprox m^{-5/4}$.
On $\mathcal I$ we use $l_i(z)\lessapprox m^{-1}$, Cauchy--Schwarz,
\eqref{eq:fineFdiff} and \eqref{eq:finexi}--\eqref{eq:fineeta}.
This now also integrates in $W_i$ and gives exactly the $R_i$
term of $\mathcal L$. This proves \eqref{eq:fineM1}.

\subsubsection{Adding the auxiliary scores}

On a typical input $W$ the conditional probability that all
ordinary scores are at most $1-\tau/64$ is at most
$\exp(-\exp(c_3\tau/r))$ for a constant $c_3>0$.
Indeed at most $m^{o(1)}$ ordinary axes have
$B_i>\tau/256$ by \eqref{eq:finexi}--\eqref{eq:fineeta}
in high moments. On the remaining axes the argument of
\eqref{eq:weakcapcost} bounds the sum of conditional exceedance
probabilities from below by $\exp(c_3\tau/r)$,
by \eqref{eq:fineA} and \eqref{eq:finep}. For a cap score
to improve on this range it must at least exceed $c$. Its
conditional probability of doing so is $\lessapprox m^{-1}$,
but we need a more precise integrated estimate. The auxiliary
coordinates are independent of the ordinary ones given $W$.
Thus after multiplying by the displayed small probability
we may average the cap exceedance probability without conditioning.
As in \eqref{eq:weakcapcost} it is at most
$\eps C\exp(C/(\tau r^3))$. Above $1-\tau/64$ the unconditioned
integrated upper tail of a cap is at most
$C\eps\exp(-c_4/r^3)$. These estimates are for
$\vartheta_i\ge b r^2$ in Lemma~\ref{lem:weakwide}, with
$B=100$ and at most $e^{C_B/r}$ caps per such label. Their cost
per label after division by $\eps$ is $o(\tau\vartheta_i)$.

For the remaining labels use the lower height $c+\lambda r$,
where $\lambda$ is as in that lemma. Typically the probability
that every ordinary score is below this height is at most
$e^{-t/3}$. Indeed $h(\zeta(t/2))\ge c+2\lambda r$,
and only $m^{o(1)}$ axes have $B_i>\lambda r/2$.
The sum of the conditional tails at $\zeta(t/2)$ over
the other ordinary axes is $t/2+o(1)$ by
\eqref{eq:finep}--\eqref{eq:fineA}. Conditional independence
of the auxiliary vector from the ordinary list now allows the
same argument as for \eqref{eq:weakwidetail}, with $e^{-t/3}$
in place of $e^{-t/2}$. Since $D=\min(t,L)\sim L$, the cost
per label after division by $\eps$ is exponentially small in $L$.
Both arguments use only sums of marginal tail bounds inside
the auxiliary group. Atypical inputs are harmless by the polynomial
moment bounds. This proves \eqref{eq:fineauxcost}.
\qed

\subsection{A comparison accurate below the mass of one cell}
\label{sec:finebudget}

We can now compare the reward earned on the given rule with
the maximum in the reference system. The common linear term
$\mathcal L$ cancels. The two pair corrections combine to give
a nonnegative penalty for the ordinary directions.

Use the two choices of caps in Lemma~\ref{lem:weakwide},
writing $x_i$ for the fraction covered,
$\vartheta_i=S_r(f_i)/J$ and $P_i^*=\nu(r x_i+\tau\vartheta_i)$
on the exceptional labels. Write
\[
    \mathcal A(C)=\sum_{\substack{i\ne l\\i,l\in\mathcal O}}
                      \{\mathcal G(C_{il})-\mathcal D(C_{il})\}.
\]
This sum is nonnegative by Lemma~\ref{lem:fineDG}.

\begin{theorem}\label{thm:finebudget}
Under \eqref{eq:finerange} with $c\le1/2+C_0r$,
\begin{align}
 \frac{S_r(f)-s_m}{mJ}
      +\tfrac12\bar e+\tfrac12\mathfrak r |V|^2
      +\mathcal A(C)+\frac1m\sum_{i\in\mathcal B}P_i^*
   \ \le_{\rm e}\ 
        2E_c-p\{2(c+A_c)-u\}+O(p m^{-\kappa_0 r}).
                                                     \label{eq:finebudget}
\end{align}
In particular if $j=0$ then
$0\le (S_r(f)-s_m)/(mJ)\lessapprox m^{-1-1/20}$.
\end{theorem}

\begin{proof}
Use the scores from Section~\ref{sec:finetests}. On exceptional
choices use the cap or constant from \eqref{eq:weakwidepay}.
Its assumptions hold since $r\ell$ stays bounded away from
zero and $t\ge(1-o(1))L$. We have the lower bound
\begin{align}
 2 R_{\rm sel}
 &\ge_{\rm e}
       \frac{S_r(f)}{mJ}+(1-p)u
         -\frac1m\sum_{\mathcal O}\mathcal N(R_i^+)^2
         +\bar e+2\mathcal L+2pc+\frac4m\sum_{\mathcal B}P_i^*
        \nonumber\\[-2mm]
 &\hspace{18mm}-o(\bar e)-o(\mathfrak r |V|^2)-O(p m^{-\kappa_0 r}).
                                                      \label{eq:finesellow}
\end{align}
Indeed insert \eqref{eq:finepay} into the exact identity for
$S_r(f_i)/J$ with
$D_i=\mathcal N(R_i^+)^2+2\mathcal N(E_i,R_i^+)+e_i$.
In particular the mixed terms cancel.

The last hypothesis of Proposition~\ref{prop:fineprices} now
follows by \eqref{eq:finesellow}, Proposition~\ref{prop:fineindependent}
and \eqref{eq:weakbase}. Here the covariance correction in
\eqref{eq:fineM0} is $\lessapprox m^{-1}$ as in its proof.
By \eqref{eq:fineprice} and \eqref{eq:fineM1}--\eqref{eq:fineM0},
\begin{align*}
  2R_{\rm sel}\le_{\rm e}
   2(u+E_c-p A_c)+m\int h' q P^2
     -\sum_{i\ne l}\mathcal G(C_{il})
     +2\mathcal L+o(\bar e)+\frac2m\sum_{\mathcal B}P_i^*
                                  +O(p m^{-\kappa_0 r}),
\end{align*}
where the off-diagonal sum is over ordinary axes. The lower
cutoff in \eqref{eq:fineprice} can be removed because the scalar factor
$q$ is at most $m^{-1+o(1)}$ in the omitted part, while the
signed sum $\sum_{i\ne l} C_{il}b_{\theta C_{il}}(x,x)$ is
$\lessapprox m^{-1}$ on $\mathcal I$ by Taylor expansion,
\eqref{eq:finegram} and
$\sum_{i\ne l} C_{il}=|V|^2-k$. The lower tail beyond
$\mathcal I$ is negligible.

Subtract \eqref{eq:finesellow} and apply \eqref{eq:fineRenergy}.
The entire contribution involving the angular configuration
and the diagonal of $\mathcal D$ becomes
\[
        k\mathcal D(1)-\mathfrak r|V|^2-\mathcal A(C).
\]
We can replace $k$ by $m$ on the diagonal since
$|\mathcal D(1)|\lessapprox m^{-2}$. The remaining identity is
\begin{equation}\label{eq:finesimplex}
    \frac{s_m}{mJ}
         \doteq u+m\int h'q P^2+m\mathcal D(1).
\end{equation}
To see it, integrate $B_r(x,y)^{m-1}$ against $d\gamma_r/J$
using the independent scores of the simplex. For
$mP(x),mP(y)\le 12L$, the integrand before the measure is
\[
 q(x)q(y)\left[
  1+P(x)+P(y)-\tfrac m2(P(x)^2+P(y)^2)
    +m\{J_r[x,y]-P(x)P(y)\}+O(m^{-2+o(1)})\right].
\]
This follows by expanding the logarithm, since
$J_r[x,y]\lessapprox m^{-2}$ there by the sum of the two
Gaussian coordinates. The complementary tails cost at most
$m^{-8+o(1)}$ after normalization by $J$. Now use
\[
      \int h'qP^2\,dx
       =\int h q(2P-mP^2)\,d\gamma_1+O(e^{-m}/s)
\]
by integration by parts. This proves \eqref{eq:finesimplex}
and hence \eqref{eq:finebudget}. If $j=0$ take $t\ge2L$ with
$t\le L^{B_0}$ large enough that the floor constraint holds,
using \eqref{eq:weakhz}.
\end{proof}

\subsubsection{A matching construction for each integer count}

Define, for any positive integer $j=m^{o(1)}$,
\begin{equation}\label{eq:fineinteger}
 t_j=L-\log j,\quad c_j=h(\zeta(t_j)),\qquad
 W_j=2m E_{c_j}-j\{2(c_j+A_{c_j})-u\},\qquad W_0=0.
\end{equation}
Here $W_j$ denotes a scalar gain. In the next formula $A_0$
means $A_c$ at $c=0$. We claim that
\begin{equation}\label{eq:fineW}
    W_j=j\left\{u-2A_0
                  -2\int_0^\infty e^{-y}h(\zeta(t_j+y))\,dy\right\}
                   +O(m^{-1+o(1)}).
\end{equation}
In this integral and below set $h(\zeta(t))=0$ for $t>m$.
Indeed $A_0-A_{c_j}\le c_j t_j e^{-t_j}$.
Integration by parts gives exactly
\[
        E_{c_j}=c_j e^{-t_j}
                    -\int_{t_j}^m e^{-t}h(\zeta(t))\,dt .
\]

\begin{lemma}\label{lem:finelower}
For $j=m^{o(1)}$, $j\ge1$, the total stability contributed by
the ordinary labels of the two-group rule $A_{m-j,j}$ satisfies
\[
         (S_{\rm ord}-s_m)/J=W_j+O(m^{-1+o(1)}).
\]
The reserved labels contribute between zero and
$jJ m^{-c_5 r}$ in total for an absolute $c_5>0$.
\end{lemma}
\begin{proof}
The exact integral for $S_{\rm ord}/(mJ)$ is
\[
    \frac{k}{m}\int_{x,y\ge a_j} B_r(x,y)^{k-1}
                       \frac{d\gamma_r(x,y)}J,\qquad
             a_j=\Phi^{-1}(e^{-t_j/k}).
\]
We have $mP(a_j)=t_j+O(m^{-1+o(1)})$.
In the expansion of \eqref{eq:finesimplex} the new prefactor
and power add
\[
               q(x)q(y)\{-p+j(P(x)+P(y))\}
\]
up to an integrated error $O(m^{-2+o(1)})$.
For every term of order $m^{-1+o(1)}$ relative to $q(x)q(y)$
we may omit the truncation at this cost because the integral on one
deleted tail of $q(x)q(y)d\gamma_r/J$ equals
$\int_{mP(a_j)}^m e^{-t}h(\zeta(t))\,dt\lessapprox m^{-1}$.
For the constant term subtract this tail twice. Its overlap
costs at most $m^{-2+o(1)}$. Indeed $q\lessapprox m^{-1}$
on each deleted tail and on $t_j+O(m^{-1+o(1)})\le mP(x),mP(y)\le12L$
the unweighted pair probability is at most $m^{-2+o(1)}$
by the bound on $J_r[x,y]$, so division by $J\ge m^{-2}$
preserves this estimate after multiplication by $q(x)q(y)$.
The remaining tails are negligible.
The endpoint can be replaced by $t_j$ at the same precision.
Using $A_0=\int_0^m (1-t)e^{-t}h(\zeta(t))dt$ now gives
\eqref{eq:fineW} after multiplying by $m$.
Finally all reserved wins require both maxima below $a_j$,
of probability $B_r(a_j,a_j)^k=e^{-2t_j}(1+O(m^{-1+o(1)}))$.
For $A_{k,j}$ the reserved winner uses an independent
$j$-list, so multiply this probability by
$s_j\le j^{1-2\alpha}$ by hypercontractivity, with $s_1=1$.
Since $J\ge c m^{-2\alpha}$ here and $\log j=o(L)$,
the result divided by $jJ$ is at most
$C(j/m)^{2\beta}\le m^{-c_5r}$.
\end{proof}

\section{Successive transitions and their slopes}\label{sec:countpart}
The comparison has left one integer free. We optimize over this
integer first. A limiting maximum of affine functions predicts
where the count changes, but allows extra changes in a shrinking
neighborhood of each corner. To exclude these we estimate the
derivative for every maximizing rule separately, keeping the
rule fixed as we differentiate.

\subsection{Successive integer changes without symmetry}\label{sec:finesteps}

We maximize the scalar gains $W_j$ over integer $j$. The
transition $r_c=r_c(m-1)$ for one distinguished label, obtained
in Theorem~\ref{thm:onephase}, fixes the origin of the correlation
scale. Put
\[
  \lambda_m=1+L-T_*,\qquad a_m=\frac{\beta}{L},\qquad
  \Lambda_j=(j+1)\log(j+1)-j\log j\quad(j\ge0)
\]
with $0\log0=0$. The symbol $a_m$ in this section is a scale of
the gain. In particular $\Lambda_0=0$ and $\Lambda_1=2\log 2$.

\begin{theorem}\label{thm:finesteps}
Use the window \eqref{eq:weakpricewindow} with no assumption
on label symmetry. Write $j$ for the number of exceptional
labels of a maximizer. Then the following hold.
\begin{enumerate}
\item If $\lambda_m\to-\infty$, even a rule as good as the
simplex has no exceptional labels for all sufficiently large
indices. In this case
\[
               0\le (B_m-s_m)/J\lessapprox m^{-1/20}.
\]
\item If $\lambda_m\to\lambda\in\R$, then
\begin{equation}\label{eq:finesteps}
      \frac{B_m-s_m}{J a_m}\longrightarrow
                 \max_{l\in\mathbb Z_{\ge0}} l(\lambda-\log l),
\end{equation}
with value zero for the term at $l=0$.
Every balanced rule with deficit $o(Ja_m)$ from $B_m$ has,
eventually, an exceptional count in the maximizing set on the
right. This set is
$\{0\}$ below zero, $\{j\}$ on $\Lambda_{j-1}<\lambda<\Lambda_j$,
and $\{j,j+1\}$ at $\Lambda_j$. Equivalently the parameter range
in this part is
\begin{equation}\label{eq:finephysical}
           r=r_c+\frac{\log 2}{L\ell^2}\{\lambda+o(1)\}.
\end{equation}
\item If $\lambda_m\to+\infty$,
\eqref{eq:weakrelative} and \eqref{eq:weakcount} hold, including
the count assertion at deficit $o(B_m-s_m)$. In particular
$j\to\infty$ for optimizers.
\end{enumerate}
In the second part, whenever an optimizer has $j\ge1$, the
ordinary contribution of the exactly balanced rule $A_{m-j,j}$
alone is within $O(jJ m^{-\kappa_0 r})$ of $B_m$.
This last estimate also holds in the third part if $T_*/L\to1$.
\end{theorem}

\begin{proof}
All estimates leading to \eqref{eq:finebudget} remain valid if
the inequality $S_r(f)\ge s_m$ is relaxed by $O(J)$, since in
the proof of \eqref{eq:finegram} and in \eqref{eq:finebasegap}
this costs $O(m^{-1})$ in normalized units. For clarity,
\eqref{eq:weakcountcoarse} then follows by using the same floor
and dividing the added error by a constant times $\beta/T_*$,
which costs at most a power of $L$. This covers all the stated
near-maximizing rules whenever we use the fine comparison.

Suppose first $\liminf T_*/L\ge1$. Take
$c=c_*+\beta c_*/T_*$ in \eqref{eq:finebudget}. As in
\eqref{eq:weakcountcoarse} we obtain, for a rule at least
as good as the simplex,
\begin{equation}\label{eq:finecoarse}
      j\le C m e^{-T_*}+m^{-1/20+o(1)} .
\end{equation}
Indeed the coefficient of $p$ is at least $c'\beta/T_*$,
and $m^{-\kappa_0 r}$ is smaller than every fixed power of $1/L$.
For $S_r(f)\ge B_m-o(Ja_m)$ the last error in
\eqref{eq:finecoarse} has the additional term $o(T_*/L)$.
In the first case of the theorem \eqref{eq:finecoarse}
forces $j=0$ for any rule as good as the simplex.
The end of Theorem~\ref{thm:finebudget} gives the assertion
on the value.

For bounded $\lambda_m$, counts in this comparison are bounded.
For a positive bounded integer $j$, \eqref{eq:weakvariation} gives
\[
 c_j=c_*+\frac{\beta c_*}{T_*}
          \{T_*-L+\log j+o(1)\},\qquad
 \frac{W_j}{a_m}=j(\lambda_m-\log j)+o(1).
\]
Apply \eqref{eq:finebudget} at $c_j$ for this count and at a
floor of negligible contribution for $j=0$. For the reverse
inequality use Lemma~\ref{lem:finelower} for each positive
fixed integer and the simplex for zero. The maximum on the
right of \eqref{eq:finesteps} is attained since the terms tend
to $-\infty$. This proves the limit and forces the stated
membership of the counts. Taking differences gives the
breakpoints, strictly increasing by strict convexity of $x\log x$.

Here is the conversion to the correlation parameter.
Use $D_A=(S_r(A_{m-1,1})-s_m)/J$ in
Lemma~\ref{lem:oneslope}. By Lemma~\ref{lem:finelower},
\begin{equation}\label{eq:fineanchor}
 D_A=W_1+O(m^{-c_6 r}),\qquad D_A(r_c)=O(m^{-c_6 r_c}).
\end{equation}
On the whole window $W_1=O(a_m)$ implies $T_*=L+O(1)$.
In fact $m E_{c_1}\asymp\beta/L$ by the proof of
\eqref{eq:weakgain}, and $(c+A_c)'\ge1-1/e$. Thus
$|c_1-c_*|=O(\beta/L)$ and \eqref{eq:weakhzd} gives the assertion.
Conversely the bounded case proved above gives
$W_1/a_m=\lambda_m+o(1)$. In particular $T_*(r_c)=L+1+o(1)$.
On any compact positive window for $r\ell$ containing $\log 2$
in its interior, $D_A'$ is bounded below by a positive multiple
of $\ell$ by \eqref{eq:oneprime}. When $r\ell\to\log 2$
it is asymptotic to $\ell$. The mean value theorem and
$a_m\sim(\log2)/(L\ell)$ in this last range now give both
directions of \eqref{eq:finephysical}.

For the third case it remains to treat $T_*/L\to1$, since
subsequences with $\limsup T_*/L<1$ are covered by
Theorem~\ref{thm:weakglobal}. Now $m w_*\to\infty$ but
$m w_*=m^{o(1)}$. The lower bound with
$l=\lfloor m w_*\rfloor$ yields
\[
       W_l\sim 2 m E_{c_*},
\]
since $t_l=T_*+o(1)$ and
$|c_l-c_*|=o(\beta/T_*)$ by \eqref{eq:weakhzd}.
The upper bound follows by \eqref{eq:finecoarse} and
\eqref{eq:finebudget} at $c_*$. Rules with the claimed deficit
are eventually better than the simplex. Using
$c=c_*+z\beta c_*/T_*$ for both signs of $z$ in
\eqref{eq:finebudget} gives exactly the count argument of
Theorem~\ref{thm:weakglobal}, including the vanishing mean
normalized stability of the exceptional labels. Finally whenever $j\ge1$
for an optimizer in the indicated ranges,
$t_j=T_*+O(1)$ and $c_j=c_*+O(\beta/T_*)$. Comparing
\eqref{eq:finebudget} at $c_j$ with Lemma~\ref{lem:finelower}
for that same integer proves the last assertion.
\end{proof}

The scale on which a second exceptional label becomes profitable
is $1/(L\ell^2)$, smaller than the error of a fixed-order
expansion in $1/\ell$ for the first crossing. For count zero
the absolute error here could still hide a positive gain.
Sections~\ref{sec:exactstart}--\ref{sec:lowerexact} remove that
error, yielding Theorem~\ref{thm:firstphase}.

\begin{corollary}\label{cor:finebreak}
In \eqref{eq:finephysical} with $\lambda>2\log 2$, no global
optimizer for sufficiently large $m$ can have a symmetry group
fixing one label and acting 2-homogeneously on the others.
The same holds when $\lambda_m\to+\infty$ in
\eqref{eq:weakpricewindow}. In every open interval of the
integer comparison with prescribed count $j\ge1$,
all global optimizers preserve a set of exactly $j$ exceptional
labels under their full groups of orthogonal symmetries with
label permutations.
\end{corollary}
\begin{proof}
The set of exceptional labels is intrinsic since the individual
stabilities are preserved. Under the stated transitivity its
size must be $0,1,m-1$ or $m$. Theorem~\ref{thm:finesteps}
excludes all these sizes in the indicated ranges.
\end{proof}

\subsection{Testing the unrestricted upper bound at equality}
\label{sec:fineenvelope}

The limiting integer problem leaves two counts tied at a
breakpoint. To distinguish the two sides for fixed $m$ we need
the slopes of their optimal values. A small error in the value
alone gives no derivative estimate. Instead, we test the
comparison at an optimizer with perturbations of both signs,
holding the optimizer fixed.

Choose a fixed $\chi>0$ sufficiently small, with
$10^6\chi<\min(1,\kappa_0,c_6)$ in \eqref{eq:finebudget} and
\eqref{eq:fineanchor}, with the fixed window
$(\log 2)/2\le r\ell\le 2\log 2$ and floors $t\le L^4$,
$c\le1/2+10r$. We analyze
\begin{equation}\label{eq:finefast}
                      |\lambda_m|\le6\chi rL
\end{equation}
in this window. Then $r\ell\to\log 2$. All estimates remain
valid on decreasing $\chi$ by the fixed factor needed in
Section~\ref{sec:insidesolve}.

Throughout this section $f$ is an unrestricted optimizer and
the maximizing axes and the sets of ordinary and exceptional
labels are fixed at the given $r$. All derivatives in a new
correlation parameter $b$ will hold these objects fixed.
Write
\[
     h_b=T_b q/(m J_b(\eps)),\quad u_b=S_b(q)/J_b(\eps),
       \quad \mathcal R_b=\frac1m\sum_{i\in\mathcal O}
                            S_b(R_i^+)/J_b(\eps).
\]
In $\mathcal D_b,\mathcal G_b,\mathfrak r_b$ use $b$ instead
of $r$ and keep $\theta$ fixed. Use a dot for a derivative at
$b=r$. In a statement of error size, $O_\infty(L^{-1})$
will mean $O_N(L^{-N})$ for \emph{every} fixed $N>0$.
Such errors below are absolute errors at the scale of a single
cell, after division by $J$.

By Theorem~\ref{thm:finesteps} and its proof,
$j\le m^{7\chi r}$ eventually. If $j\ge1$ then $t_j=T_*+O(1)$
uniformly. In fact if $\lambda_m\to+\infty$ then
$j/(m w_*)\to1$, if it stays bounded then the counts stay
bounded, and if it tends to $-\infty$ they are zero.
Use $t=t_j$ if $j\ge1$ and $t=2L$ if $j=0$. Then
\begin{align}
 \left|\frac{B_m-s_m}{J}-W_j\right|
     +m\{\bar e+\mathfrak r |V|^2+\mathcal A(C)\}
           +\sum_{\mathcal B} S_r(f_i)/J
                       &=O(m^{-48\chi r}).
                                                    \label{eq:fineequal}
\end{align}
Indeed apply \eqref{eq:finebudget} and
Lemma~\ref{lem:finelower} for the same count. The resulting
error before division by the coefficient $\nu\tau$ is
$O(j m^{-\kappa_0 r})+m^{-1/20+o(1)}$.
Use the simplex itself at count zero. In particular,
$S_r(f_i)=o(J)$ for each exceptional label, uniformly in $i$.
In the normalization $u_i=S_r(f_i)/J$ of the introduction,
the exceptional energies are $o(1)$ and the ordinary energies
are at least $1-\tau$.

For a differentiable scalar function $H$ define the linear functional
\begin{align}
 \mathcal P_t(H)&=H(\zeta(t))+
       \int_{\zeta(t)}^\infty(1-q(x))H'(x)\,dx,\qquad
 \mathcal Q_t(H)=\int_{\zeta(t)}^\infty mP(x)q(x)H'(x)\,dx,\nonumber\\
 \mathcal U_t(H)&=\mathcal P_t(H)-p\mathcal Q_t(H)
      +\frac{m}{2}\int H' q P^2
      -\sum_{\substack{i<l\\i,l\in\mathcal O}}\mathcal G[H](C_{il}).
                                                   \label{eq:fineU}
\end{align}
Here $\mathcal G[H]$ means \eqref{eq:fineG} with $H'$ in place
of $h'$. In particular $\mathcal P_t(h)=u+E_c$ and
$\mathcal Q_t(h)=A_c$.
On each axis put
\[
 B_i^b(z,W)=\frac{T_b^z T_{b/\sqrt\theta}^U R_i^+(z,W)}
                         {m J_b(\eps)} .
\]
This notation uses $T_b^z$ for smoothing the first argument.
For $b=r$ this is the raw reference test $b[R_i^+]$ of
Section~\ref{sec:finetests}. Write $B_i^r$ or $\dot B_i$ only
for these tests in this section.

\begin{lemma}\label{lem:finelinear}
Let $t$ have the preceding value, also allowing a bounded shift
of $t$ when $j\ge1$. Consider the following pairs of tests
$(H,Y_i)$.
\[
  (h,B_i^r),\qquad
  (h+\sigma\dot h,\ B_i^r+\sigma\dot B_i),
                 \quad \sigma=\pm L^{-10}.
\]
For $j\ge1$ one may also take
\[
 H(x)=h(x)+\sigma_0' a^2
          \psi((h(x)-h(\zeta(t)))/a),\qquad Y_i=B_i^r,\qquad
 a=\beta h(\zeta(t))/t ,
\]
where $\psi$ is a fixed smooth function compactly supported
in $(0,\infty)$ and $\sigma_0'$ is a sufficiently small fixed
constant of either sign. Set $\mathcal R[Y]=\mathcal R_r$
in the first and last cases, $\mathcal R_r+\sigma\dot{\mathcal R}$
in the second. Then
\begin{align}
 \sum_{\mathcal O}\E f_i(X)(H(v_i\cdot X)+Y_i(v_i\cdot X,W))
           +p H(\zeta(t))\ &\le_{\rm e}\ 
                        \mathcal U_t(H)+\mathcal R[Y].
                                                       \label{eq:finelinear}
\end{align}
The right side also bounds the expected pointwise maximum
of the indicated scores and the constant, up to the same error.
For the first pair and the original choice of $t$, the left
and right sides differ by at most $O(m^{-1-48\chi r})$.
\end{lemma}

\begin{proof}
We give details on the precision and the dependence of the
corrections on $b$. On $\mathcal I$ the derivative perturbation
of the scalar score satisfies, in the variable $v=d(z-d)$,
\[
      |\partial_v^s\dot h|\le C L^3 h,\qquad 0\le s\le2.
\]
Indeed differentiating the scalar kernel in the proof of
\eqref{eq:weakH1} multiplies it by a polynomial of size
$O(L+|y-d|^2)$ before the two coordinate derivatives.
The tilted moments there and $|(\log J_b)'|=O(L)$ suffice.
For the compact perturbation, on its support $h$ is bounded
above and below, and the two derivatives in $v$ of the change
are respectively $O_\psi(|\sigma_0'|ar)$ and
$O_\psi(|\sigma_0'|r^2)$. Thus all these $H$ are increasing and
convex on $\mathcal I$, with first and second derivatives
comparable to those of $h$. Extend by tangents as before.
In the lower tail $d(z-d)<-A_{\rm cut}/r$ one may use the constant
$H(\zeta(t))$ instead for a selected score. Indeed even the
unextended scalar score is below half the floor on $|z|\le Dd$
there for any fixed large $D$ by the same kernel bound
\eqref{eq:weakH1}. The upper and extreme tails are negligible.
For example $h\le m$ and differentiation of the Gaussian
transition kernel gives $|\dot h(z)|\le C m(L+1+|z|)$.

The estimates \eqref{eq:finexi} on the reference tests and
their common versions hold also after one derivative in $b$.
Here are explicit justifications. In $B_i^b$ first smooth in $U$.
For a derivative of $T_{b/\sqrt\theta}^U$ at $b=r$, the same
$L^{s_0}$ estimates as in Lemma~\ref{lem:fineF} hold with
a factor $O(1/r)$. To see this, use a final hypercontractive
smoothing at $1/\sqrt{s_0-1}$ and bound the degree $l$ multiplier
by $(C/r)2^l(r\sqrt{s_0-1}/\sqrt\theta)^l$ before this final
smoothing. The resulting correlation still tends to zero.
Next integrate in the scalar argument $y$ using
$T_b^z$ at $z\in\mathcal I$. On $\mathcal I^2$ the scalar density
ratio and its first $b$ derivative, also after zero, one or two
$z$ derivatives, are $\lessapprox1$ by the explicit Mehler
formula. The bounds of Lemma~\ref{lem:fineF} contain the factor
$q(y)$, with integral at most $\eps$, and $1/(mJ)\le m$.
For $y$ outside the interval use the negligible tails of $m q(y)$
under the conditional density, also with these derivatives.
The same bounds hold in supremum norm in $z$ by integration of
one more derivative. These arguments work on $|z|\le Dd$
as well and for the difference from the common version. Thus
after discarding a set of $W$ of probability smaller than
any inverse power of $m$ one has the required derivative bounds.
In extending the reference perturbations by tangents outside
$\mathcal I$, one may clip their first two derivatives and value
simultaneously by setting the perturbation to zero if any
supremum on $\mathcal I$ exceeds $m^{-1/3}$. This has negligible
effect. For the raw tests outside $|z|\le Dd$ one may use
Cauchy--Schwarz and polynomial moment bounds. Indeed $|R_i^+|\le
C m(1+|V\cdot U|+|U\cdot v_i|\,|V|)$ by \eqref{eq:fineF}.
For a transverse derivative of the semigroup use the multiplier
bound just given. Taking $D$ large handles all such tails.

We apply Proposition~\ref{prop:fineprices} with $H$ as base,
using no auxiliary scores. Its proof and that of
Proposition~\ref{prop:fineindependent} use only the derivative,
tail and slope bounds just checked, the common base winner and
the fixed threshold $\zeta(t)$ in the coordinate. In particular
the conditional product expansion giving \eqref{eq:fineM0}
is integrated against $H'$ instead of $h'$, and
\eqref{eq:fineL0} with $Y_i$ as perturbation gives
$\mathcal R[Y]$ up to the allowed error. Indeed its pairing
with $q$ vanishes by transverse degree, and with $R_i$ it
selects $R_i^+$, also for the derivative since the axes and
$\theta$ are held fixed. This proves the asserted right side
provided the selection hypotheses hold.

For a maximum selection, the conditional probability of winning
on any given axis is typically $\lessapprox m^{-1}$ by the
threshold. The probability of the constant is bounded in the
same way, since it requires
$h(\max_{\mathcal O}v_i\cdot X)\le h(\zeta(t))+m^{-1/3+o(1)}$
outside negligible events, by monotonicity and the bounds on
the reference perturbations. This last event, depending on
$X$ alone, has probability $\lessapprox m^{-1}$ by
\eqref{eq:finebasegap} at a floor increased by $r/L^2$.
Apply hypercontractivity to condition on $W$.
The large slope bound is the one following \eqref{eq:finebasegap}.
Finally, the maximum has expected reward at least
$u+O(m^{-1+o(1)})$ for the first test, and for each test its
expected reward falls short of $\E M_W$ by at most
$m^{-1+o(1)}$. We detail the latter assertion to avoid assuming
that a first-order change in a value estimate can be differentiated.

First compare with the selection made by $f$, using the constant
on the exceptional labels. Its unperturbed scalar loss to the
actual scalar maximum is $\lessapprox m^{-1}$ by
\eqref{eq:finebasegap}. On $\mathcal I$ the derivative ratios
to $h$ are bounded, so the same upper bound holds with $H$ and
the corresponding floor. On the lower tail the mass in the
selection is $\lessapprox m^{-1}$ by the floor argument. An
affine extension over $|z|\le Dd$ costs only $m^{o(1)}$
per unit of that mass. In the conditional independent model
the unperturbed maximum has expectation
$\mathcal P_t(H)+O(m^{-1+o(1)})$. For the actual scalar maximum
we need a lower bound of the same order for this \emph{changed}
base. For the original $h$ it follows from \eqref{eq:finegram}
and the identity for $S_r(f_i)$. For the change, apply the
scalar comparison of Theorem~\ref{thm:weakcompare} also to
$2h-H$, with its corresponding constant. This reflected test
has the same monotonicity and convexity. The three maxima use
the same winning coordinate and threshold. The upper bound for
the reflected test is $\mathcal P_t(2h-H)+O(m^{-1+o(1)})$
by conditional independence or direct Poisson expansion.
Subtract it from twice the lower bound for $h$.
This proves the required lower bound for $H$.

The reference terms paired with $f_i$ have sum
$\lessapprox m^{-1}$ in absolute value. They pair to zero
with $q$, and for the other part use Cauchy--Schwarz in
$\mathcal N$, \eqref{eq:finegram} and Lemma~\ref{lem:fineF}.
For the derivative use the same argument with the Hermite
multiplier $l/r$ on the smoothed $R_i^+$ and the derivative
of $1/J_b$. Its norm is still $\lessapprox m^{-1/2}$ in
the normalization of $\mathcal N$. We absorb $l$ by a factor
$2^l$ and use the lemma at correlation $4r$,
where $J_{4r}(\eps)/J=m^{o(1)}$.
Together with \eqref{eq:fineM1} this verifies the last hypothesis
of Proposition~\ref{prop:fineprices} for the maximum selection.
It proves the upper bound on that maximum, hence also
\eqref{eq:finelinear}.

For the final assertion of the lemma we have the exact identity
\begin{align}
 2\sum_{\mathcal O}\E f_i (h_b+B_i^b)
       &= \frac{S_b(f)}{m J_b(\eps)}+(1-p)u_b+\mathcal R_b
                -\frac1{m J_b(\eps)}
                     \left\{\sum_{\mathcal B}S_b(f_i)
                                      +\sum_{\mathcal O} S_b(E_i)\right\}.
                                                        \label{eq:fineexact}
\end{align}
This is the quadratic expansion about $q+R_i^+$.
At $b=r$ insert \eqref{eq:fineequal} and use the same cancellations
as in \eqref{eq:finesellow}--\eqref{eq:finesimplex}.
Since $mE_c=O(m^{-1})$ when $t=2L$, the assertion follows.
\end{proof}

\subsection{Coexistence and jumps in the derivative}
\label{sec:fineslopes}

Define $W_j(b)$ by \eqref{eq:fineinteger} using the same $t_j$
with $b$ in place of $r$, and write
\[
             D_f(b)=\frac{S_b(f)-s_m(b)}{J_b(1/m)} .
\]
We differentiate $D_f$ with the rule fixed, including when $f$
maximizes stability at $r$. The following estimate holds
throughout \eqref{eq:finefast}.

\begin{proposition}\label{prop:fineslope}
Uniformly over unrestricted maximizers with exceptional count $j$,
\[
          D_f'(r)=W_j'(r)+O(m^{-40\chi r}).
\]
For $0\le j\le m^{8\chi r}$ the differences satisfy
\begin{equation}\label{eq:finespaced}
                    (W_{j+1}-W_j)'(r)=(1+o(1))\ell .
\end{equation}
\end{proposition}
\begin{proof}
Apply \eqref{eq:finelinear} with both signs of $\sigma$.
The test enters both sides linearly.
The error after dividing by $|\sigma|=L^{-10}$ and multiplying
by $m$ is $O(m^{-45\chi r})$. Thus
\begin{align}
  m\left\{\sum_{\mathcal O}\E f_i(\dot h+\dot B_i)
        +p\dot h(\zeta(t))-\mathcal U_t(\dot h)
                          -\dot{\mathcal R}\right\}
                &= O(m^{-45\chi r}) .              \label{eq:finetestder}
\end{align}
We check each passage to a derivative in the cancellations
of Section~\ref{sec:finebudget}.

First, the last brace in \eqref{eq:fineexact} divided by
$J_b(\eps)$ has derivative $O(m^{-45\chi r})$. Its value is
$O(m^{-48\chi r})$ at $r$ by \eqref{eq:fineequal}. For any of the
unscaled quadratic forms use the Hermite expansion, splitting
at degree $\lceil 20L\rceil$. Below the split, the derivative
costs at most $21L/r$ times the value of the form. Above it,
the $L^2$ norms before smoothing have a polynomial bound in
$m$ by the definitions of $F,R_i^+$, and $r^{20L}$ dominates any
inverse power of $m$. Also $|(\log J_b)'|=O(L)$.
Next, \eqref{eq:finesimplex} remains valid after one derivative
with the same tolerance. On $mP(x),mP(y)\le12L$ the expansion
of $B_b^{m-1}$ there can be differentiated with the same
$O(m^{-2+o(1)})$ remainder relative to $q(x)q(y)$,
since $\partial_b B_b=b_b\lessapprox m^{-2}$ on this square.
The derivative of $d\gamma_b/J_b(\eps)$ multiplies by a
polynomially bounded function of $L,|x|,|y|$, of size
$O(L)$ on $|x|+|y|\le 20d$. The complementary large-coordinate
tails are negligible. On $mP(x)>12L$ or $mP(y)>12L$ bound the
power by $(1-12L/m)^{m-2}$ before differentiation and account
for one factor $m$. For the other terms the $q$ factors give
the same bound. These estimates also justify differentiation
of the integrals. Likewise \eqref{eq:fineRenergy} holds after
one derivative by \eqref{eq:finetriple}. In fact the same argument gives
$|\partial_b \partial_a^2\mathcal D_b(a)|\lessapprox m^{-2}$
since the extra differentiated kernels on $\mathcal I^2$
cost only fixed powers of $L$.

Finally,
\begin{equation}\label{eq:fineangularD}
  |\dot{\mathfrak r}|\le C L^3\mathfrak r,\qquad
   |\dot{\mathcal G}(a)-\dot{\mathcal D}(a)|
       \le C L^4(\mathcal G(a)-\mathcal D(a))+m^{-4}.
\end{equation}
For the first inequality differentiate the integral of $q'q'$
against the correlated density and use the same tail estimates.
For the second use the proof of \eqref{eq:fineGdom} with
$\theta$ fixed. On $d/2\le x,y\le3d$ the signed difference
of the two normalized $a$-derivative integrands has a constant
sign along each ray. Differentiating $\mathfrak r\,d\omega$
costs a factor $O(L)$ there. The only other derivative in $b$
is that of $L_{ba}(x,y)$. It costs at most
$C |a|d^2 L_{ra}(x,y)$, at most a factor $C L^2$ times the
absolute difference of the two ratios at $r$. Indeed the
ratio of the larger to the smaller is at least
$\exp(c'\theta |a|d^2)$ on this rectangle. Outside, the tail
estimate in Lemma~\ref{lem:fineDG} absorbs the additional
polynomial factors. Integrate from zero to obtain
\eqref{eq:fineangularD}. Thus after multiplication by $m$ all
angular terms have derivatives $O(m^{-45\chi r})$ by
\eqref{eq:fineequal}. Insert these conclusions and the derivative
of the identity \eqref{eq:fineexact} into \eqref{eq:finetestder}.
The remaining scalar expression is $W_j'$ by \eqref{eq:fineU}
and \eqref{eq:fineinteger}. For $j=0$ the derivative of $2mE_c$
at $t=2L$ is $m^{-1+o(1)}$. This proves the first claim.

For the second claim use \eqref{eq:fineW} with the error and
its first derivative $\lessapprox m^{-1}$. For the error, one
can integrate $(1-t)e^{-t}h_b(\zeta(t))$ or its derivative
above $t_j$ as in Section~\ref{sec:weakprice}. The terms depending
on the lower endpoint in $A_0-A_{c_j}$ cost the same amount,
by $j\le m^{8\chi r}=m^{o(1)}$. Write
\[
          F_b(t)=\int_0^{m-t}e^{-y}h_b(\zeta(t+y))\,dy .
\]
Uniformly for $|t-L|=O(r L)$,
\begin{equation}\label{eq:fineFprime}
    \dot u,\dot A_0=O(1),\qquad
    \dot F(t)=-(1/2+o(1))\ell,\qquad
                   \partial_t\dot F(t)=O(1/L).
\end{equation}
Here and below $\dot A_0$ refers to its dependence on $h_b$.
We give the details on these scalar derivatives. With
$z=\zeta(t)$ and $d=\tail^{-1}(\eps)$, in the range
$L^{-K}\le t\le L^K$ for any fixed $K$,
\begin{align*}
   \partial_b\log h_b(z)|_{b=r}
              &=-\alpha^2\log t+O(1+\ell^2/L),\\
   \left|\partial_{\log t}\partial_b\log h_b(z)|_{b=r}\right|
              &\le C_K .
\end{align*}
At $z=d$ the first expression is $O(1)$ by dividing the
Mehler ratio in \eqref{eq:rareproduct} by $C_d$ and differentiating
the integral and its normalization \eqref{eq:rareJ}. In both
integrals the additional factors are bounded by a constant times
$1+\sum |\log t_i|^2$ on the respective tail ranges, as in
Lemma~\ref{lem:oneslope}. For the change in $v=d(z-d)$
differentiate the tilted mean formula of
Section~\ref{sec:weakprice}. The derivative of the mean of $y$
is $O(1/d)$, since the nonconstant part of the log-density
derivative is bounded by
$C(d|y-d|+(y-d)^2)$ and the tilted moments of $y-d$ are
$O_s(d^{-s})$. This gives
$\partial_b\partial_v\log H_b=\alpha^2+O((1+|v|)/L)$,
where $H_b(v)=h_b(d+v/d)$. Integrate and use the normal
hazard estimate there. These bounds prove \eqref{eq:fineFprime}
by integration. For the $t$ derivative one can integrate the
derivative of the integrand up to $y=12L$ and differentiate the
remaining tail using the shifted integral with lower endpoint
$t+12L$. For $\dot u,\dot A_0$ the omitted $t$ ranges can
be cut at $L^{-K},12L$ for large $K$. Below $L^{-K}$ use
$|\dot h|\le C L^3 h$ up to $d+12L/d$ and the tail bound in
Section~\ref{sec:weakprice}, then the crude derivative bound
beyond that coordinate. Above $12L$ the exponential weight
suffices.
Now $t_j-t_{j+1}=\log(1+1/j)$ for $j\ge1$ and
$j\log(1+1/j)\le1$. Subtracting the expressions in
\eqref{eq:fineW} proves \eqref{eq:finespaced}, also for $j=0$
directly.
\end{proof}

\begin{theorem}[Unrestricted coexistence]\label{thm:finejumps}
For each fixed $j\ge0$ and all sufficiently large $m$, there is
a unique change from $j$ to $j+1$ exceptional labels in the
window \eqref{eq:finephysical} near $\lambda=\Lambda_j$.
At that correlation $r_j$ there are global maximizers of
both counts and no others. In a sufficiently small fixed neighborhood in the rescaled
parameter, the only count below the crossing is $j$ and the
only count above it is $j+1$. Moreover
\begin{align}
 r_j&=r_c+\frac{\log 2}{L\ell^2}\{\Lambda_j+o(1)\},
                                                     \label{eq:finejump}\\
             B_m'(r_j+)-B_m'(r_j-)&\sim J_{r_j}(\eps)\,\ell .
                                                     \label{eq:finejumpD}
\end{align}
Within this window $r_j$ differs from the root of
$W_{j+1}(r)=W_j(r)$ by $O(m^{-40\chi r_j})$.
The two types of maximizers at coexistence are separated, even
after arbitrary rotations and relabeling, by disagreement
probability at least $(2-o(1))/m$.
The uniqueness asserted here concerns the crossing. The
classification of maximizers at a given count is a separate
question.
\end{theorem}

\begin{proof}
For fixed $m$, work in dimension $m-1$ by
Theorem~\ref{thm:compact}. The balanced feasible set is weakly compact and the
quadratic forms and their first derivatives are jointly
continuous in the weak topology and in the correlation on
compact subintervals of $(0,1)$. This follows by operator norm
continuity and compactness of $T_r$ and $\partial_r T_r$.
All maximizers are hard by strict convexity. The counts are
locally constant on this compact set of maximizers over a
closed parameter interval in the indicated window, by
\eqref{eq:fineequal} and the gap in individual stabilities.
Here one can use the fixed cutoff $J/2$.

Choose a small closed interval in the rescaled variable around
$\Lambda_j$ containing no other $\Lambda_l$. At its endpoints
the prescribed counts are forced, and only these two counts
occur throughout for large $m$, by Theorem~\ref{thm:finesteps}
applied along sequences. Each count occurs on a closed subset
of the interval by compactness. Hence they coexist somewhere.
At a point with both counts every maximizing derivative for
$j+1$ exceeds each for $j$ by $(1+o(1))\ell$ in the normalization
$D_f$, by Proposition~\ref{prop:fineslope}. This forces the
larger count alone immediately to the right. Otherwise compare
a sequence of smaller-count maximizers on the right with a
fixed larger-count maximizer at the point, using a difference
quotient and passing to a maximizing weak limit of smaller count.
This contradicts the strict derivative ordering. Similarly only
the smaller count occurs immediately to the left. Thus a return
to the smaller count anywhere on the interval is impossible,
by closedness and the same argument at a first return.
This proves uniqueness, and shrinking the interval proves
\eqref{eq:finejump}. The same difference quotients show that
the two one-sided derivatives of the maximum are the largest
and smallest active derivatives. At coexistence the normalization
term involving $J'$ cancels. This gives \eqref{eq:finejumpD}.
Use \eqref{eq:fineequal}, \eqref{eq:finespaced} and the opposite
strict signs at the two endpoints for the scalar-root assertion.

Under any matching of labels one exceptional cell must be
paired with an ordinary cell. If the two cells overlap in mass
$\eps u$, their common part has energy at most $o(J)$ by
positivity. The remainder of the ordinary cell has energy at most
$(1+O(r))(1-u)^{2\alpha}J$ by \eqref{eq:rarep}. The triangle
inequality in the smoothed norm and its energy at least
$(1-\tau)J$ imply $u=o(1)$. Thus the symmetric difference
of this pair alone has mass $(2-o(1))/m$ and forces that much
disagreement. This proves the stated separation.
\end{proof}

\section{Conditioning on a low maximum}\label{sec:conditioningpart}
Two uses of conditioning will enter the equality arguments.
For the ordinary labels we need relative estimates even when the
maximum is unusually low. For the exceptional labels this same
event is the entire domain of the decision. In both applications
the directions are chosen from the partition and may be dependent.
We quantify which Gaussian observations survive the conditioning.

\subsection{Gaussian decisions inside a rare polyhedron}
\label{sec:insidefaces}

The error in \eqref{eq:fineequal} can exceed the entire
contribution from agreement within the exceptional group. We
therefore compare the conditional decision problems directly.
The face estimates used below will also control the lower tail
of the ordinary maximum in Lemma~\ref{lem:exactalign}.

We first show that conditioning on a polyhedron with sufficiently
distant faces has little effect on the set of smoothed decisions
with prescribed masses. The estimate concerns all labels jointly
and is uniform in the number of decisions. Its key input is a
bound for the Gaussian area of each face relative to the mass
of the polyhedron, even when that mass is very small.

Let $v_1,\ldots,v_k$ be unit vectors in a finite-dimensional
space, $k\le m^{1+o(1)}$, with Gram matrix $C$ satisfying
$\operatorname{tr}C^2\lessapprox m$. Thus
$\|C\|_{\rm op}\lessapprox m^{1/2}$. Write
\[
     D=\{x:v_i\cdot x\le x_i,\ 1\le i\le k\},
           \qquad \mu_D=\gamma(\cdot\mid D).
\]
Write $H_i$ for the Gaussian area of the $i$th face divided
by $\gamma(D)$. Redundant constraints may be omitted, and a
repeated face is counted once.

\begin{lemma}\label{lem:insidefaces}
If all $x_i\ge b d$, for $0.99\le b\le1$, then
\[
      H_i\le \exp(-(x_i-2)^2/2),\qquad
               |\E_{\mu_D} X|\lessapprox m^{3/4-b^2}.
\]
In particular for $x_i\ge(1-o(1))d$ the face bound is
$\lessapprox m^{-1}$, without a lower bound on $\gamma(D)$.
\end{lemma}
\begin{proof}
Every unit projection conditional on a convex set is
1-subgaussian about its conditional mean. Indeed its moment
generating function is $e^{t^2/2}$ times the ratio of the
Gaussian probabilities of the translated and original set.
The logarithm of the translated probability is concave by
Pr\'ekopa, so use its tangent at zero. The conditional projection
has a log-concave density by the same theorem.

First suppose the conditional mean vector has norm at most one.
The density in direction $v_i$ has a point of height at least
$1/10$ in $[-3,3]$, by variance at most one. Its value at the
upper endpoint $x_i$ from within the support equals $H_i$
by slicing (zero when there is no face). Integrate over
$[x_i-1,x_i]$. By log-concavity this integral is at least
$\min(H_i,1/10)$, while the subgaussian bound gives at most
$\exp(-(x_i-2)^2/2)$. This proves the first assertion for
large $m$. By Gaussian integration by parts,
\[
      \E_{\mu_D}X=-\sum_i H_i v_i,\qquad
      |\E_{\mu_D}X|\le \|C\|_{\rm op}^{1/2}
                            \left(\sum_i H_i^2\right)^{1/2}.
\]
Thus the conditional mean has norm $o(1)$ under the temporary
assumption. Add a common positive constant to all thresholds
and decrease it continuously from infinity to zero. The
conditional mean depends continuously on the shift, starts at
zero in the limit and cannot reach norm one. This proves the
lemma. The same argument works without change for a sequence
$b=1-o(1)$.
\end{proof}

For $l$ possible decisions and prescribed probabilities
$\pi=(\pi_1,\ldots,\pi_l)$, define two subsets of $L^2(\gamma;\R^l)$
\[
 \begin{split}
  \mathcal K_D(\pi)&=\{T_\rho(1_D f/\gamma(D)):
          f\text{ takes values in the probability simplex},
                                \ \E_{\mu_D} f=\pi\},\\
  \mathcal K(\pi)&=\{T_\rho g:g\text{ takes values in the
                        probability simplex},\ \E_\gamma g=\pi\}.
 \end{split}
\]
Both sets use the same input space. For a band between
nested polyhedra define $\mathcal K_{D_2\setminus D_1}$ by the
first formula with the band in place of $D$.

\begin{theorem}\label{thm:insidetransfer}
Suppose $x_i\ge(1-o(1))d$, $\gamma(D)\ge m^{-A}$ for a fixed
$A$, and $0\le\rho=o(1)$. Uniformly in the dimension, the
number of decisions and $\pi$, the Hausdorff distance of
$\mathcal K_D(\pi)$ and $\mathcal K(\pi)$ is
$\lessapprox m^{-1/4}$. For $D_1\subset D_2$ both satisfying
the hypotheses, and a band $E=D_2\setminus D_1$ of positive mass,
the bound is
\begin{equation}\label{eq:insideband}
        m^{-1/4+o(1)}\frac{\gamma(D_2)}{\gamma(E)}.
\end{equation}
The smaller set may also be empty. With $l=1$ the result
in particular estimates $T_\rho(1_D/\gamma(D))-1$.
\end{theorem}

\begin{proof}
Consider any $u=(u_1,\ldots,u_l)$ of joint $L^2$ norm at most
one, arbitrary prices $z_i$, and the function
\[
                  g=\max_{i\le l}(T_\rho u_i+z_i).
\]
We prove the uniform estimate
\begin{equation}\label{eq:insidesupport}
                |\E_{\mu_D}g-\E g|\lessapprox m^{-1/4}.
\end{equation}
For a smooth function, differentiation of $T_s$ and Gaussian
integration by parts give
\begin{equation}\label{eq:insideOU}
    \E_{\mu_D}g-\E g
      =-\int_0^1\sum_i H_i \E_{\text{face }i}T_s\partial_{v_i}g\,ds ,
\end{equation}
where face expectation is with respect to normalized Gaussian
area. Indeed $\partial_s T_s=-\mathcal L T_s/s$ with
$\mathcal L=\Delta-x\cdot\nabla$ and
$\partial_{v_i}T_s=s T_s\partial_{v_i}$. The face indices in
this formula are unrelated to the decision indices.
We may first take smooth compactly supported $u_i$ and a smooth
maximum obtained by log-sum-exp, and then pass to limits.
For all these approximations
\[
    |T_s\partial_{v_i}g|
        \le 2\rho\, T_{2\rho s} U_i,\qquad
    U_i=\left(\sum_{j\le l}
                    |\partial_{v_i}T_{1/2}u_j|^2\right)^{1/2}.
\]
This follows from the convex combination of derivatives of
the smoothed maximum, positivity and the semigroup law.
Also
\begin{equation}\label{eq:insidegrad}
     \sum_i\|U_i\|_2^2\le\|C\|_{\rm op}
            \sum_j\|\nabla T_{1/2}u_j\|_2^2\lessapprox m^{1/2}
\end{equation}
by the Hermite expansion.

For $\xi=2\rho s$ use the Mehler row norm in the normal direction
and hypercontractivity in the transverse coordinates. For any
fixed $q_0>2$ and large $m$,
\[
   \|T_\xi U_i(x_i,\cdot)\|_{L^{q_0}(\gamma_{v_i^\perp})}
       \le (1-\xi^4)^{-1/4}
             e^{\xi^2 x_i^2/(2(1+\xi^2))}\|U_i\|_2 .
\]
The Gaussian fraction of the affine face in transverse coordinates
is $H_i\gamma(D)/\varphi(x_i)$. H\"older therefore bounds the
absolute face term in \eqref{eq:insideOU} by
\[
 C H_i^{1-1/q_0}
       \left(\frac{\varphi(x_i)}{\gamma(D)}\right)^{1/q_0}
       e^{O(\rho^2 x_i^2)}\|U_i\|_2
              \le m^{-1+A/q_0+o(1)}\|U_i\|_2 .
\]
Use Lemma~\ref{lem:insidefaces}. The Gaussian decay also handles
arbitrarily large $x_i$. Now sum, apply \eqref{eq:insidegrad}
and take $q_0$ arbitrarily large. This proves
\eqref{eq:insidesupport}. Approximation in $L^2$ is sufficient
for the original functions since at fixed $m$ the conditioning
density is bounded. The estimate is uniform in the price vector $z$.

The support function of either set at $u$ is the infimum over
$z$ of the corresponding expectation of $g$ minus $\pi\cdot z$.
For completeness, delete
zero quotas, fix one price and minimize the coercive convex
objective. At a minimum the subgradient condition assigns the
specified probabilities among the maximizing indices. Equivalently,
if those probabilities were outside the compact convex set of
masses obtainable by splitting ties, separation would give a
negative directional derivative. Both feasible image sets are
convex and compact by weak compactness and compactness of $T_\rho$
in the fixed finite-dimensional input space. The support bound
therefore implies the Hausdorff bound by separation. For a band
subtract \eqref{eq:insidesupport} multiplied by $\gamma(D)$
at its two endpoints before taking the infimum over prices.
This proves \eqref{eq:insideband}.
\end{proof}

\subsection{The lower tail of the ordinary maximum}\label{sec:insidevoid}

Under \eqref{eq:finerange}, write
\[
 M=\max_{i\in\mathcal O}v_i\cdot X,\qquad
 I=\argmax_{i\in\mathcal O}v_i\cdot X,\qquad
             F_M(x)=\PP(M\le x).
\]
Break ties by any fixed measurable rule. Near the first
crossing, the exceptional group wins with probability of order
$1/m$. We therefore need a relative estimate for the lower tail
of $M$ down to probabilities of that order and smaller. We
obtain it by estimating the logarithmic derivative of $F_M$
from the individual face areas.

\begin{theorem}\label{thm:insidevoid}
For each fixed $D_0>0$, uniformly for $0<t\le D_0 L$,
\begin{equation}\label{eq:insidevoid}
           F_M(\zeta(t))=e^{-t}(1+O(m^{-1/25})).
\end{equation}
For each fixed $D_0>1$ and $0<t\le (D_0-1)L$,
\begin{equation}\label{eq:insidewin}
        \PP(I=i,\ M\le\zeta(t))\le e^{-t} m^{-1+o(1)}
                     \quad(i\in\mathcal O).
\end{equation}
\end{theorem}

\subsubsection{Excluding too many nearly parallel pairs}

In addition to the Gram bound, we will use the estimate
\begin{equation}\label{eq:insideparallel}
       \#\{i:\ \exists l\ne i,\ C_{il}>9/10\}
                    \le m^{0.82}
\end{equation}
for all sufficiently large indices. Put $x_0=\sqrt{5/4}\,d$.
In the scalar test $\widehat h$ of Section~\ref{sec:fineprices}
replace the part above $x_0$ by its tangent line and call the
result $\widehat h_0$. Both tests are increasing and convex.
Let $D(x)=\widehat h(x)-\widehat h_0(x)$, zero below $x_0$
and increasing above it. Use the same floor $c$ in the two
tests. For $\widehat h$ the expectation of the maximum on
our ordinary axes is at least $u-m^{-1+o(1)}$ by
\eqref{eq:finegram} and the original selection as in
\eqref{eq:finebasegap}. For $\widehat h_0$ its expectation is at
most the independent expectation plus $m^{-1+o(1)}$, by
Theorem~\ref{thm:weakcompare}, since each winner must beat the floor,
so has probability at most $m^{-1+o(1)}$. The independent
expectation for $\widehat h$ is $u+O(m^{-1+o(1)})$.
The difference between the two maxima in either model equals
$D$ of the maximum projection. Consequently
\[
         \E\left[\sum_{\mathcal O}D(v_i\cdot X)-D(M)\right]
                               \lessapprox m^{-1/2}.
\]
Indeed in the independent model the surplus requires two scores
above $x_0$. Use $m^2 P(x_0)^2=m^{-1/2+o(1)}$, the bound on
scores up to $10d$ and the Gaussian tails. By \eqref{eq:weakH2}
we have $D(x_0+1/d)\ge m^{-o(1)}$. For each index in
\eqref{eq:insideparallel} select one such neighbor. If both
projections exceed $x_0+1/d$, charge this ordered pair. With
$N$ exceedances there are at most $2(N-1)_+$ charges. Each
specified pair has probability at least
$m^{-2(5/4)/(1+9/10)+o(1)}$ by monotonicity in the covariance
and integration on a square of side $1/d$ at covariance $9/10$.
The bound on the surplus proves \eqref{eq:insideparallel}.

\subsubsection{Conditional face probabilities}

Put $D_y=\{M\le y\}$ and $y_0=\zeta(D_0L)$.
For $y_0\le y\le 2d$ suppose temporarily
$F_M(y)\ge m^{-D_0-2}$. We prove
\begin{equation}\label{eq:insidehaz}
      \frac{F_M'(y)}{F_M(y)}
                  =m\varphi(y)(1+O(m^{-1/22})).
\end{equation}
We may count a repeated vector just once in the derivative.
All its occurrences belong to \eqref{eq:insideparallel}.
By Lemma~\ref{lem:insidefaces} each normalized face area is
at most $m^{o(1)}\varphi(y)$ on this range, so the indices
in \eqref{eq:insideparallel} can be omitted at the claimed
precision.

Fix an index $i$ outside \eqref{eq:insideparallel}. Call $l\ne i$ a weak neighbor when
$|C_{il}|\le\eta$, where $\eta>0$ is a sufficiently small fixed
constant depending only on $D_0$. The number $n_i$ of all
other neighbors satisfies
\[
             n_i\lessapprox m^{1/2},\qquad
                         \sum_i n_i\lessapprox m
\]
by \eqref{eq:finegram} and
$\sum_l C_{il}^2\le\|C\|_{\rm op}$.
Condition on $v_i\cdot X=z$ and first impose just the weak
constraints. In the transverse space their unit normals are
$P_i^\perp v_l/\sqrt{1-C_{il}^2}$ at thresholds
$(y-C_{il}z)/\sqrt{1-C_{il}^2}$. The squared Frobenius norm
of their Gram matrix is $\lessapprox m$ because projection subtracts
a matrix of rank one of Frobenius norm at most
$\sum_l C_{il}^2\lessapprox m^{1/2}$, and the diagonal rescaling
is bounded. Choose $D_1$ so large that $P(D_1d)\le m^{-D_0-5}$
and then $\eta$ small enough that all these thresholds are
at least $0.99d$ for $|z|\le D_1d$. Lemma~\ref{lem:insidefaces}
shows that the logarithm of the conditional probability of
the weak constraints has derivative of magnitude at most
\[
         m^{-0.99^2+o(1)}\,2\sum_l |C_{il}|
                      \le m^{-0.23+o(1)}
\]
on this interval. The bound follows by varying the individual
thresholds. At coincident faces use either one-sided derivative,
or the sum of the absolute face contributions as an upper bound.
The probability is locally Lipschitz and positive there.
Averaging in $z$ and using the temporary lower bound shows that
at $z=y$ the conditional probability of the weak constraints
is their unconditioned probability times $1+O(m^{-0.2})$.

Putting back the other constraints under the unconditioned
weak event, including the constraint on $i$, changes the
probability by a relative $O((1+n_i)m^{-1+o(1)})$.
This follows by the subgaussian estimate and the small
conditional mean for the weak polyhedron. At $z=y$ each
additional transverse threshold is at least
$y\sqrt{(1-0.9)/(1+0.9)}=y/\sqrt{19}$ since $i$ is not in
\eqref{eq:insideparallel}. Correlation $-1$ costs nothing.
Again use the small mean and conditional subgaussian estimate.
Thus the additional relative loss at $z=y$ is at most
$n_i m^{-1/19+o(1)}$. It need not be small on every axis.
Summing the normalized face areas and using the bound on
$\sum n_i$ proves \eqref{eq:insidehaz}, since $k=m-m^{o(1)}$
up to the possibility of zero exceptions.
All differentiations here may equivalently be made almost
everywhere, since the distribution functions are locally
Lipschitz.

For $y\ge2d$ a union bound gives $F_M(y)=1+O(m^{-3+o(1)})$.
Integrating \eqref{eq:insidehaz} down to $y_0$ now gives
\eqref{eq:insidevoid}. The temporary lower bound cannot fail
along the integration, since $e^{-D_0 L}=m^{-D_0}$ and the
maximum cumulative log error is $O(Lm^{-1/22})$.
For \eqref{eq:insidewin} use the single normalized face bound
$m^{o(1)}\varphi(y)$ in the same integral. The probability
at a given height with winner $i$ is at most the corresponding
ordinary face area times $dy$, also for a tie on a repeated
vector. The part below $y_0$ is bounded by $F_M(y_0)$ and
the very high part by $P(2d)$ when needed. Integrating
$e^{-mP(y)}\varphi(y)$ gives the stated estimate.
\qed

\subsubsection{The joint distribution on a moving face}

Conditionally on $M=y$, the winning label is nearly uniform and
nearly independent of every projection onto a sufficiently small
subspace. The subspace may depend on the ordinary directions.
Let $\nu_k$ be the uniform law on the $k$ ordinary labels. Let $P_E$ denote projection onto a subspace $E$,
and $\gamma_E$ standard Gaussian measure there.

\begin{proposition}\label{prop:insideTV}
Under the hypotheses of Theorem~\ref{thm:insidevoid}, for
every subspace $E$ of dimension at most $m^{1/4}$ and almost every
$y\in[\zeta(D_0L),2d]$,
\begin{equation}\label{eq:insideTV}
 d_{\rm TV}\big(\mathcal L(I,P_E X\mid M=y),\,
                         \nu_k\otimes\gamma_E\big)
                                  \le C_{D_0}m^{-1/22}.
\end{equation}
We use the conditional law given by Gaussian area on the
faces. The estimate is uniform over the subspace. In particular
with $U=m F_M(M)$, for $m^{-2}\le u\le m^{1/1000}$ the law of
$(U/u,I,P_E X)$ given $U\le u$ differs from the product
of the uniform law on $[0,1]$, $\nu_k$ and $\gamma_E$ by
$O(m^{-1/22})$ in total variation.
\end{proposition}

\begin{proof}
We first give a useful estimate for any polyhedron of
Lemma~\ref{lem:insidefaces}, with normals $v_l$ and relative
areas $H_l$. For any subspace $E'$ in its ambient space, the
total variation distance between the projection of $\mu_D$
and $\gamma_{E'}$ is at most
\begin{equation}\label{eq:insideproject}
 C\sum_l H_l|P_{E'}v_l|
 \le C \Big(\sum_l H_l^2\Big)^{1/2}
                 (\dim E'\,\|C_D\|_{\rm op})^{1/2},
\end{equation}
where $C_D$ is the Gram matrix of the normals.
Indeed in \eqref{eq:insideOU} use a smooth test $g(P_{E'}X)$
of supremum norm at most one. Gaussian integration by parts
in the Mehler formula bounds $|T_s\partial_{v_l}g|$ by
$C|P_{E'}v_l|/\sqrt{1-s^2}$. Integrate in $s$ and approximate
bounded tests. No lower bound on the mass of $D$ is required.

Given $M=y$, the law of $X$ is the mixture of normalized face
measures with weights proportional to their Gaussian areas. A repeated face may split its weight by
any convention. The proof of \eqref{eq:insidehaz} gives a
bound $O(m^{-1/22})$ for the total variation of these weights
from $\nu_k$. Indeed after division by
$\varphi(y)F_M(y)$ the sum of absolute deviations from one is
at most
\[
  m^{0.82+o(1)}+O(m^{0.8})+
                   m^{-1/19+o(1)}\sum_i (1+n_i).
\]
The same estimates show that we may omit the indices of
\eqref{eq:insideparallel} and on each remaining face use
only the weak constraints of the preceding proof, at a total
variation cost $O(m^{-1/22})$ after averaging. The conditional
cost on a face is at most the relative probability removed
from the weak event. Zero-area faces have no weight. We may
replace the weights by $1/k$ before this latter comparison,
assigning an arbitrary law to a zero-area face with removed
fraction one.

Write $a_i=P_Ev_i$. We have
$\sum_i |a_i|^2\le \dim E\,\|C\|_{\rm op}\lessapprox m^{3/4}$.
The indices with $|a_i|>1/2$ can be discarded. On a remaining
face, in the transverse space $v_i^\perp$ the weak constraints
have thresholds at least $0.99d$ and Gram operator norm
$\lessapprox m^{1/2}$ as proved above. Apply
\eqref{eq:insideproject} there with $E'$ the image of $E$
under orthogonal projection onto $v_i^\perp$. The cost is
at most
\[
                       m^{1/2-0.99^2+3/8+o(1)}.
\]
Under the unconditioned transverse Gaussian, the desired
projection has law $N(ya_i,I_E-a_i a_i^\top)$. Its distance
from $\gamma_E$ is at most $C(1+|y|)|a_i|$ by the Gaussian
relative entropy formula and Pinsker's inequality.
Averaging costs at most $m^{-1/8+o(1)}$. This proves
\eqref{eq:insideTV}. The last assertion follows by integration
with $D_0=5$, since $U$ is uniform on $(0,m)$ and
$\PP(M\le\zeta(5L))=(1+o(1))m^{-5}$.
\end{proof}

\section{Rigidity in the absence of exceptional cells}\label{sec:zeropart}
A count of zero leaves open the possibility of a small deformation
of every ordinary cell. To exclude it we compare the loss with
the size of the deformation itself. Aligning the frame removes the
directions corresponding to rotations. The remaining comparison
separates a common displacement of the scores from the error in
each pair of directions.

\subsection{Rigidity in the absence of exceptional labels}\label{sec:exactstart}

When all labels are ordinary, the estimate \eqref{eq:finebudget}
bounds a possible improvement over the simplex by
$Jm^{-1/20+o(1)}$. Even this bound leaves room for a strict
improvement. To prove exact optimality we need errors that
vanish with the deviation of the rule from the simplex.

Throughout Sections~\ref{sec:exactstart}--\ref{sec:exactend} assume
\eqref{eq:weakpricewindow}. The proof will use a common Gaussian
observation with $\theta=(\log(1/r))^{-1/2}$. In particular
$r/\theta^2\to0$, $rL/\ell\to\infty$ and
$\theta=o(1)$. We retain the conventions of Sections~\ref{sec:weakprice}
and \ref{sec:finestart}, in particular $\lessapprox$ allows a
factor $m^{o(1)}$. All comparisons are dimension independent.

\begin{theorem}[Rigidity of the ordinary phase]\label{thm:exactzero}
Suppose that $\liminf T_*/L\ge1$. For all sufficiently large
indices every balanced rule of stability at least $s_m(r)$ whose
individual energies $S_r(f_i)/J$ all exceed $1-r^{1/8}$ is a
regular simplex, up to null sets.
\end{theorem}

The cutoff enters only through the preliminary estimates. Those
estimates also apply if labels at equality are counted as
ordinary, giving the same conclusion with a weak inequality.

The proof runs through Section~\ref{sec:exactend}. We center the
directions and adjoin a common Gaussian coordinate so that the
simplex corresponds exactly to an orthonormal list. There are
then two errors, the deviation of the Gram matrix from the
identity and the discrepancy of the conditional cell functions
from the independent model. The identity
\eqref{eq:exactidentity} separates their contributions. We
estimate the first by a sum over pairs and recover the second
by testing against the conditional discrepancy. The final
comparison \eqref{eq:exactresult} is strict unless both vanish.

\subsubsection{Constrained alignment}

Adjoin an independent standard Gaussian coordinate in direction
$e_0$, not used by $f$, and put $a=\sqrt{1-1/m}$, $b=1/\sqrt m$.
Use a list of unit vectors $v_i$ in the original space and write
\[
  u_i=a v_i+b e_0,\qquad D_{ij}=u_i\cdot u_j-\ind_{\{i=j\}},
       \qquad \mathcal E=\sum_{i,j}D_{ij}^2 .
\]
Here $D$ is the Gram error matrix and $u_i$ denotes a direction.
The centering constraint implies $D\mathbf 1=0$ because
$\sum_i u_i=\sqrt m\,e_0$. Let $X$ include
the added coordinate. Recall $q,h$ from \eqref{eq:weakq},
and put $k(z)=h'(z)/h'(d)$.
Write $P_i$ for projection perpendicular to $u_i$ and $P_i^v$
for projection in the original space perpendicular to $v_i$.
\begin{lemma}\label{lem:exactalign}
Under the assumptions of Theorem~\ref{thm:exactzero} the list
can be chosen so that
\begin{align}
 &\sum_i v_i=0,\quad D\mathbf1=0,\quad
     \mathcal E\le m^{0.97},\qquad
       \max_i S_r(f_i-q(u_i\cdot X))/J\le m^{-0.02},\label{eq:exactalign}\\
 & P_i^v\E[f_i(X)k(u_i\cdot X)X]/\eps=P_i^v\lambda
                                      \quad(1\le i\le m)
                                                       \label{eq:exactlag}
\end{align}
for a single vector $\lambda$ in the original space, where
$P_i^v$ kills the added coordinate. Moreover for each fixed $A$,
\begin{equation}\label{eq:exactmax}
       \PP\left(\max_i u_i\cdot X<d-3\ell/d\right)\le m^{-A}
\end{equation}
for large $m$.
\end{lemma}

\begin{proof}
Begin with the maximizing directions $v_i^0$ of
Section~\ref{sec:finestart}. In Theorem~\ref{thm:finebudget}
use $j=0$ and $t\ge 2L$ large enough for the allowed floor.
By \eqref{eq:fineGdom}, the lower bound on $\mathfrak r$
and \eqref{eq:fineFbound} we have
\begin{align*}
 |\textstyle\sum v_i^0|^2+\sum_{i\ne l}(v_i^0\cdot v_l^0)^2
      &\lessapprox m^{0.95},\\
 \max_i S_r(f_i-q(v_i^0\cdot X))/J
      &\lessapprox m^{-0.05}.
\end{align*}
Indeed the residual energies sum to at most $m^{-0.05+o(1)}$
and the squared norm of each removed profile is
$\lessapprox m^{-1}$. Write
\[
      \phi_i(v)=\eps^{-1}\E[f_i(X) h((a v+b e_0)\cdot X)].
\]
On the unit sphere within distance $m^{-0.01}$ of $v_i^0$ the
spherical Hessian of $\phi_i$ lies between $-Crd^2$ and
$-crd^2$ as quadratic forms, and
$|\nabla_{\rm sph}\phi_i(v_i^0)|\lessapprox m^{-1/2}$.

For details, $\phi_i$ is the inner product of
$T_{\sqrt r}f_i/\sqrt J$ and $T_{\sqrt r}q(u\cdot X)/\sqrt J$.
The latter vector and its first three derivatives along unit
great circles of $u$ are $\lessapprox1$ in joint $L^2$ norm.
Indeed in univariate Hermite degree $l$ the directional tensor
is $u^{\otimes l}$ and the derivatives cost at most
$C(l+1)^3$. Split at $20L$, using $S_r(q)\le J$ below and
$r^{20L}\|q\|_2^2/J$ with polynomial factors above. The same
bound holds for mixed derivatives on spheres by polarization
or differentiating the tensors. This gives the gradient bound
by stationarity before adding $e_0$. For the Hessian we can
replace $f_i$ by $q(v_i^0\cdot X)$ and evaluate at $v_i^0$
with $a=1,b=0$, at cost $\lessapprox m^{-0.01}$. There its
value on a unit tangent is $-r\langle q',T_r q'\rangle/J
\sim-rd^2$, by \eqref{eq:fineqvec}. This proves the assertions.

To impose exact centering, proceed as follows. Use the exponential
chart at each $v_i^0$, with tangent coordinate $w_i$.
The differential of $w\mapsto\sum_i v_i(w_i)$ at zero has
product with its transpose $mI-\sum v_i^0(v_i^0)^\top$,
whose least eigenvalue is $m-o(m)$ by the Gram bound.
For a vector $p$ with $|p|\le m^{-0.45}$ maximize
$\phi_i(v)+p\cdot v$ in the chart ball $|w_i|\le m^{-0.01}$.
The chart Hessian retains the same two negative bounds by the
derivative estimates. Thus the maximizer $v_i(p)$ is unique,
interior and $|v_i(p)-v_i^0|\lessapprox m^{-0.45}$, with
the sharper $m^{-1/2+o(1)}$ at $p=0$. The sum of the maximized
functions has gradient $\sum_i v_i(p)$ and Hessian bounded
below by $c m/(rd^2)$ times the identity. This follows by
implicit differentiation, since the product of the chart
differential of the sum with its transpose is still
$mI+o(m)$ in operator norm. At $p=0$ the gradient is
$\lessapprox m^{1/2}$. Its scalar product with the outward
normal is therefore positive on the bounding sphere. At the
interior minimum $\sum_i v_i(p)=0$ and stationarity gives
\eqref{eq:exactlag}.

The list has changed in Frobenius norm by at most $m^{0.05+o(1)}$.
Its original operator norm was $\lessapprox m^{1/4}$, so the
Gram change has norm $\lessapprox m^{0.30}$, which proves the
bound on $\mathcal E$. The tensor bounds give the individual
energy estimates in \eqref{eq:exactalign}. By the Gaussian
union bound all projections change by less than $m^{-0.4}$
outside a set of probability smaller than every fixed inverse
power. Apply \eqref{eq:insidevoid} at $t=(A+2)L$ to the original
list to obtain \eqref{eq:exactmax}.
\end{proof}

\subsubsection{The conditional cell functions}

Let $W$ be a standard Gaussian with correlation $\sqrt\theta$
to $X$ in the enlarged space. Put
\[
 W_i=u_i\cdot W,\quad Z_i=u_i\cdot X,\quad
 Z_i^o=\sqrt\theta W_i+\sigma_0 N_i,\quad
 \sigma_0=\sqrt{1-\theta},
\]
where $N_i$ are independent standard normals independent of $W$.
The original list $Z$ has the same conditional description with
the noise covariance $I+D$ in place of $I$. Let
$F_i^o=\ind_{\{Z_i^o=\max_l Z_l^o\}}$. With $w=P_i W$ set
\[
 \widetilde f_i(z,w)=\E[f_i(X)\mid Z_i=z,P_iW=w],
 \qquad g_i(z,w)=\E[F_i^o\mid Z_i^o=z,P_iW=w].
\]
In either expression the variables $z,w$ are independent standard
Gaussians on their spaces. Write
\begin{align}
 K_i&=T_r^z T_{r/\theta}^w,\qquad
 \delta_i=\widetilde f_i-g_i,\qquad
 e_i=\langle\delta_i,K_i\delta_i\rangle/J,\quad
       \bar e=m^{-1}\sum_i e_i ,\label{eq:exacterror}\\
 S_0&=\sum_i\langle g_i,K_i g_i\rangle,\qquad
       B_i=K_i g_i/s .\label{eq:exactmodel}
\end{align}
The semigroup law gives
$\langle\widetilde f_i,K_i\widetilde f_i\rangle=S_r(f_i)$
exactly, by smoothing in $w$ with parameter $\sqrt\theta$ on
both sides. If $D=0$, $S_0=s_m(r)$.

For $z$ on axis $i$, denote averaging in $W_i$ with distribution
$N(\sqrt\theta z,1-\theta)$ at fixed $P_iW$ by $\mathbb E_i$.
Put $\sigma^2=1-r^2$, $\sigma_1^2=1-r^2/\theta$ and
\begin{align}
 H(z,W)&=\frac1s\int
  \frac{\varphi_\sigma(y-rz)}{\Phi((y-rz)/\sigma)}
      \prod_l\Phi\left(\frac{y-rW_l/\sqrt\theta}{\sigma_1}\right)dy ,
                                              \label{eq:exactcommon}\\
 \eta_i(z,w)&=B_i(z,w)-\mathbb E_i H(z,W),\qquad
 \mathcal C=\sum_i\E[(F_i^o-g_i(Z_i^o,P_iW))H(Z_i^o,W)] .
                                               \label{eq:exactcov}
\end{align}
The second conditioning produces the same increasing score $H$
for every label. If $D=0$ the factor indexed by $i$ cancels the
denominator upon averaging. Then $\eta_i=0$ and
$\mathcal C=0$, since the probability of the other coordinates
losing, given $z,W$, does not involve $W_i$. We shall bound
all three changes $S_0-s_m,\eta_i,\mathcal C$ relatively to
the Gram error, including for arbitrarily small errors.

For a family of scores $Q_i(z,W)$ use the notation
\[
 \mathcal R(Q)=\sum_i \E[f_i(X)Q_i(Z_i,W)-F_i^o Q_i(Z_i^o,W)] .
\]
If a score depends only on $z,P_iW$, its summand is the pairing
with $\delta_i$. For the common score in the first expectation,
$W_i$ is conditionally independent of $f_i(X)$ given $z,P_iW$.
Consequently, for any tests $b_i(z,P_iW)$,
\begin{equation}\label{eq:exactidentity}
 \mathcal R(H+\eta+b)=
     \frac{S_r(f)-S_0}{2mJ}-\frac{\bar e}2-\mathcal C
                                 +\sum_i\langle\delta_i,b_i\rangle .
\end{equation}
The identity is exact. We will choose the tests to recover
$\bar e$ in the last term while adding only $o(\bar e)$ and a
small multiple of the angular error to the upper bound.

\subsection{A pair expansion for the reference stability}\label{sec:exactpairs}

In the independent model the Gram error still enters through
the common observation $W$. We expand $S_0$ from
\eqref{eq:exactmodel} by retaining the full dependence on each
individual pair. The zero row sums of
$D$ cancel the leading mixed terms, leaving a remainder
proportional to $\mathcal E$ even when $\mathcal E$ is
arbitrarily small. Recall $\mathcal D$ from \eqref{eq:fineD}
and put
\[
    K_c[x,y]=J_c[x,y]-P(x)P(y),\qquad P=\tail .
\]
Write $t_i=\sum_j|D_{ij}|$,
$\rho_i=\sum_j D_{ij}^2$. The elementary bounds we use are
\begin{equation}\label{eq:exactrows}
 \|I+D\|_{\rm op}\lessapprox m^{1/2},\quad
 \rho_i\lessapprox m^{1/2},\quad t_i\lessapprox m^{3/4},\quad
 \sum_i t_i^2\le m\mathcal E,\qquad \sum_i t_i\le m\sqrt{\mathcal E}.
\end{equation}
Indeed the diagonal of $(I+D)^2$ is bounded by $\|I+D\|_{\rm op}$.
Write $\sum_e$ for a sum over unordered pairs, with $D_e=D_{ij}$
on the pair $\{i,j\}$.

\begin{proposition}\label{prop:exactpairs}
For the list \eqref{eq:exactalign},
\begin{align}
 \frac{S_0-s_m}{mJ}
 &= 2\sum_e\left\{\mathcal D(D_e)-
          \int h'(x)q(x) K_{\theta D_e}[x,x]\,dx\right\}
          +O(m^{-2-1/8}\mathcal E),                    \label{eq:exactpairs}\\
 |\mathcal C|&\lessapprox m^{-2-1/4}\mathcal E,\qquad
 \frac1m\sum_i |m\E g_i-1|^2\lessapprox m^{-5/2}\mathcal E,\qquad
 \max_i e_i\le m^{-0.015}.                             \label{eq:exactmeans}
\end{align}
\end{proposition}

\subsubsection{Differentiating a bounded number of constraints}

For the Taylor expansions, replace
$D$ by $A=tD$, $0\le t\le1$, or keep just one pair with entry
$tD_e$. In either case $I+A$ is positive semidefinite. Given
the two observations $z,z'$ on label $i$, a standard normal
pair of correlation $r$, the term $\langle g_i,K_i g_i\rangle$
is the probability that the other scores fall below $z,z'$
in their respective lists, integrated against $d\gamma_r(z,z')$.
Write $a_j=A_{ij}$ for $j\ne i$. The conditional means and
covariance blocks on these other labels are
\begin{align}
  &\theta z\,a,\quad \theta z'\,a,\qquad
  \Sigma=I+\theta A_{-i,-i}-\theta^2 aa^\top,\qquad
  \Sigma_{12}=r(I+A_{-i,-i}-aa^\top).
                                                         \label{eq:exactblocks}
\end{align}
This follows by conditioning on $W_i$ in each list and using
correlation $r/\theta$ between the two transverse observations.
The two residual noises of variance $1-\theta$ are independent,
so the full conditional covariance is bounded below by
$(1-\theta)I$. The same description with just one list applies
to $\E g_i$ after averaging over $z$.

In these probabilities, a partial derivative in a mean
differentiates the corresponding threshold with sign reversed.
A partial derivative in an off-diagonal covariance differentiates
both thresholds, and a diagonal derivative gives half a second
derivative. This is Gaussian integration by parts, or the heat
equation for the density. In any fixed number of derivatives,
a term touching $h$ distinct scalar constraints costs at most
$m^{-h+o(1)}$ when all thresholds lie between
$d-C\ell/d$ and $C'd$, for fixed constants. Indeed the marginal
density on those coordinates is $\lessapprox m^{-h}$, since
all means are $o(d)$, variances $1+o(1)$ and correlations
$o(1)$ there. For repeated derivatives the same estimate holds
with polynomial factors in $d$. To see this, integrate once
at each touched boundary and differentiate the full Gaussian
density there for the remaining derivatives. The resulting
logarithmic derivatives are polynomials in components of the
inverse covariance times the centered input. Given the touched
coordinates their fixed moments are polynomially bounded in $d$,
since the inverse covariance is bounded in operator norm.
This also works with higher fixed derivatives and with one or
both lists.

These estimates can be integrated, in units $J$ for two lists
or $\eps$ for one. The base integral on the indicated range
divided by its unit is $\lessapprox1$. With $C=4$ and $C'$
sufficiently large, the remaining integrals, including derivatives,
are smaller than any prescribed inverse power of $m$. For the
upper tail use the Gaussian density and the same polynomial
bounds. For the lower tail a winning score below $d-4\ell/d$
requires the entire list $N(0,I+\theta A)$ to be below that
level. Conditional on the common observation with covariance
$I+A$, the product of distribution functions there is at most
$\exp(-L^3)$ typically. In fact the sum of the upper tails is
$mP(d-4\ell/d)+o(1)\sim L^4$ by the proof of
Lemma~\ref{lem:finetypical}. Here $\operatorname{tr}(I+A)^2=O(m)$
and $\mathbf1^\top(I+A)\mathbf1=O(m)$ suffice. Thus the event
has probability smaller than every inverse power. For derivative
integrals use Cauchy--Schwarz on this event, differentiating
the conditional density before integrating over the constraints.
Each specified mean or covariance derivative has bounded
second moment as a density ratio up to polynomial factors in
the fixed scores, by the lower eigenvalue bound. The same tail
argument works for products with a fixed number of the
constraints deleted, or when integrating a density along a
tie among a fixed number of labels. In the latter case, in
the conditional independent representation drop the tied
density factors by their constant upper bounds and use the
remaining product. Derivatives cost only polynomial factors by
the conditional moment argument just given, with the tied
coordinates fixed and Cauchy--Schwarz on the other constraints.

Consequently in the normalized sum $S_0/(mJ)$ a specified
mixed derivative of order at most three in entries $A_e$,
involving $v$ distinct labels, has magnitude
\begin{equation}\label{eq:exactgraph}
                         \lessapprox m^{-v}.
\end{equation}
If $i$ is one of these labels it already costs the factor $1/m$
in front of its term, and every other specified label is touched.
Otherwise all $v$ labels are touched. Terms differentiating
$aa^\top$ can bring in additional indices, but each such new
index costs another factor $\lessapprox m^{-1}$, compensating
the sum over its choices. This proves \eqref{eq:exactgraph}
even at a singular $I+A$ because the differentiated covariance
in \eqref{eq:exactblocks} is nonsingular. In applying this
argument we differentiate the displayed conditional formula, which
is smooth in a neighborhood of the path.

\subsubsection{Removing the mixed terms}

Let $F(A)$ denote this normalized sum. Denote by $A_e^*$ the
matrix agreeing with $D$ on the pair $e$ and zero elsewhere.
Then
\begin{equation}\label{eq:exactedge}
 F(D)-F(0)=\sum_e(F(A_e^*)-F(0))
                        +O(m^{-2-1/8}\mathcal E).
\end{equation}
Apply the second-order integral formula along $tD$ and along
$tA_e^*$. Terms with two distinct edges taken at zero have
coefficients depending only on whether the edges meet.
The signed sums of their products in each class are
$O(\mathcal E)$ by $D\mathbf1=0$. Sum first over pairs with a
common endpoint and use the square of each row sum, then use
the square of the total sum. By \eqref{eq:exactgraph} these
terms cost $\lessapprox m^{-3}\mathcal E$.
For two distinct edges vary the derivative from zero to $tD$
using a third derivative. For a repeated edge the difference
from the single-edge second derivative can be treated by
varying the other entries from zero to those of $tD$ with
that edge fixed. The intervening matrix is a convex combination
of $tD$ and $tA_e^*$. The preceding estimates hold on these
segments as well, by the same covariance bounds.

Here are the absolute estimates for three edges not all equal.
If the first two distinct edges meet, the sum of the absolute
products divided by $m^3$ is at most $\mathcal E/m^2$ by
\eqref{eq:exactrows}. For disjoint edges use the same bound
with denominator $m^4$. Adding an edge with a new endpoint
costs a further factor at most $C\max_i t_i/m$ or
$\sum_i t_i/m^2$. A repetition on the existing vertices costs,
for adjacent pairs, at most $C\sum_i\rho_i t_i/m^3$, and for
disjoint pairs at most $C\mathcal E\sum_i t_i/m^4$. The triangle
costs at most $\mathcal E^{3/2}/m^3$ by the Frobenius norm of
the entrywise absolute matrix. A nonrepeated edge joining two
disjoint edges gives a path, already covered by ordering two
adjacent edges first. Thus the third-order errors are
$\lessapprox m^{-2-1/4}\mathcal E$, proving \eqref{eq:exactedge}.

\subsubsection{Evaluation on one pair}

Fix an edge with entry $c$. In the following computation we can
discard errors with second derivative $\lessapprox m^{-3}$ in
$c$, since their constant parts are subtracted and the linear
parts sum to zero by permutation symmetry and $D\mathbf1=0$.
If the winner is outside this edge, there is a factor
$B_r(z,z')^{m-3}$ for the other competitors. The change in the
four-constraint probability for the two edge labels is
\begin{equation}\label{eq:exactfour}
 K_{\theta c}[z,z]+K_{\theta c}[z',z']+2K_{rc}[z,z']
\end{equation}
up to the allowed error. Indeed expand by inclusion and
exclusion of exceedances. The marginal probabilities and
the two cross-observation probabilities for identical labels
do not change. Three or four simultaneous exceedances cost
$\lessapprox m^{-3}$ including their first two derivatives,
by the same marginal density bounds, integrating the upper
tails if some thresholds have not been differentiated.
In the retained terms we may replace the factor $1-2/m$
by one and $B_r^{m-3}$ by $q(z)q(z')$ with that precision, by
the expansion in \eqref{eq:finesimplex}. The argument on the
larger square $mP(z),mP(z')\le O(L^4)$ is identical, since
fixed powers of $L$ are absorbed in $\lessapprox$.

When one of the two labels wins there is just one special
competitor. Its conditional probability of exceeding $z$ is
$P(z\sqrt{(1-\theta c)/(1+\theta c)})$. The increase from
$P(z)$ is
$-(dK_{\theta c}[z,z]/dz)/(2\varphi(z))$, by differentiating
the two equal thresholds. A simultaneous exceedance at both
observations costs $\lessapprox m^{-2}$ with two derivatives,
now multiplied by $2/m$. The other competitors contribute
$B_r^{m-2}$, again replaceable by $q(z)q(z')$. These replacements
also have the stated derivative accuracy after integration.
At a low threshold the powers or the $q$ factors are smaller
than every inverse power, and at a high threshold use the
original conditional probabilities and Gaussian tails.

For a function $b(z)$ we have
$\int q(z)q(z')b(z)\,d\gamma_r/J=m\int qh b\,d\gamma_1$.
Thus, writing $K(z)=K_{\theta c}[z,z]$, the contribution from
one end of the two observations, including both possibilities
for the winning label, is
\[
     \int q'hK\,dz+\int qhK'\,dz=-\int qh'K\,dz .
\]
Here $q'=m\varphi q$ and the endpoint terms vanish.
The remaining cross term in \eqref{eq:exactfour} gives
$2\mathcal D(c)$. This proves \eqref{eq:exactpairs}.

\subsubsection{The means and a face estimate}

For the normalized winning probability $m\E g_i$ the first
derivative at zero along $D$ vanishes by the zero row sums
and total sum. In the second derivative count only vertices
other than $i$ as in \eqref{eq:exactgraph}. This gives
\begin{equation}\label{eq:exactmass}
 |m\E g_i-1|\lessapprox
              \rho_i/m+\mathcal E/m^2 .
\end{equation}
Indeed two edges incident to $i$ cost
$\rho_i/m+t_i^2/m^2$. For one such edge and one other use
$\sum_j|D_{ij}|t_j/m^2+t_i\sum_l t_l/m^3$, bounded by the
right side by Cauchy--Schwarz. For neither incident use
\eqref{eq:exactrows}. Squaring and averaging proves the
second estimate in \eqref{eq:exactmeans}.

We record a variant. With $Y$ of covariance $I+\theta D$ put
\[
  L_{ij}=\E[k(Y_i)\,\delta_0(Y_i-Y_j)
                 \ind_{\{Y_l\le Y_i,\ l\ne i,j\}}]\quad (j\ne i),
\]
where $\delta_0$ means integration against the density of the
difference at zero. Write $L^0$ for the common value at $D=0$.
Then
\begin{align}
 |L_{ij}-L^0|
   &\lessapprox m^{-2}\left(|D_{ij}|+
                        (t_i+t_j+\sqrt{\mathcal E})/m\right),
 &\sum_{i\ne j}|L_{ij}-L^0|^2&\lessapprox m^{-4}\mathcal E.
                                                   \label{eq:exactface}
\end{align}
The two tied labels cost $\lessapprox m^{-2}$ on integrating
their density at a common high score. Differentiate along
$tD$. By the preceding estimates each additional vertex
costs $\lessapprox m^{-1}$. One can first integrate the tied
density and condition on the two tied coordinates. In the
conditional covariance the inverse of their two by two
covariance and its derivatives are bounded. Differentiating the
remaining regression coefficients and covariance, each free
extra index touches its own constraint. The factor $k$ is
$\lessapprox1$ for $|Y_i|\le C'd$ by
\eqref{eq:weakH1}. Elsewhere its uniform polynomial bound in
$m$ suffices. This proves both assertions.

For the last estimate of \eqref{eq:exactmeans}, the conditional
one-list winning probability differs from $q(z)$ by
$\lessapprox m^{-1/4}$ in the indicated high range. At zero
matrix use $\Phi(z)^{m-1}=q(z)+O(m^{-1+o(1)})$, and for the
change use the derivative bounds $t_i/m+\sqrt{\mathcal E}/m$
above. For two lists, the difference from the product of the
conditional marginals is $\lessapprox m^{-1/2}$ in that range.
Turn on the cross covariance in \eqref{eq:exactblocks} from
zero. Each differentiated entry costs $\lessapprox m^{-2}$
even if the label is the same, and the sum of absolute entries
is at most $r(m+\sum_j t_j+t_i^2)$. Thus
$\langle g_i-q,K_i(g_i-q)\rangle/J\lessapprox m^{-1/2}$
by expanding around the two conditional marginals. Low tails
are negligible as before, using the one-list bound on a low
winning score or the factor $q$ on a low coordinate.
Now apply \eqref{eq:exactalign} and the triangle inequality.

\subsubsection{The averaging correction}

It remains to estimate $\mathcal C$. Conditional on $Z_i^o=z$,
the first product requires the $m-1$ other scores to be at most
$z$. The second product in \eqref{eq:exactcommon} requires all
$m$ scores $r W_l/\sqrt\theta+\sigma_1 N_l'$ to be at most $y$,
using fresh independent noises. For $F_i^o$ use the same $W_i$
in both products. For $g_i$ resample it independently in the
second product conditional on $z$. The marginals do not change.
With $d_{il}=D_{il}$ for $l\ne i$ and $d_{ii}=1$, the change
in cross covariance at indices $(j,l)$ with $j\ne i$
and any second-list index $l$, including $j$, is
\[
                   r(1-\theta)D_{ij}d_{il}.
\]
Interpolate this change by a factor $t\in[0,1]$. Both
lists contain independent noises of variance $1-o(1)$ and
their fixed off-diagonal covariances are $o(1)$, also between
lists. Each touched constraint costs $\lessapprox m^{-1}$ on
the high range, even if the same label is touched in both lists.
The integration in $z,y$ has weight
\[
      \varphi(z)\,\frac{\varphi_\sigma(y-rz)}
                       {s\Phi((y-rz)/\sigma)}\,dz\,dy .
\]
It costs $\lessapprox m^{-1}$ on this range. For the lower
tails the same estimates apply after dropping constraints.
For the second list, given $z$, the common coordinates $W_l$
conditional on $W_i$ differ from unconditioned ones by
$d_{il}O(d)$ outside arbitrarily small polynomial tails, for
$|z|\le C'd$. At $y=d-4\ell/d$ the resulting change of the
sum of exceedance probabilities is at most
$m^{-1+o(1)}(1+t_i)=o(1)$ by the individual conditional
density bound, as the shift in the means is $o(d)$. The
unconditional sum is typical by Lemma~\ref{lem:finetypical}
with $r^2/\theta$ in place of $\theta$. This proves the
low-tail bound including derivatives by Cauchy--Schwarz.
For $y<-C'd$ use also one marginal Gaussian lower tail
and the at most linear growth of the inverse Mills ratio.
For $|z|>C'd$ integrate first in $y$, using a single
second-list constraint for $y$ below the smallest relevant
mean and the Gaussian upper tail of the numerator for
$y>r z$. This gives at most polynomial growth in $m,|z|$,
also for fixed derivatives by Cauchy--Schwarz.

The integrated coefficient of each change is therefore
$\lessapprox m^{-3}$. Its difference from its value at $D=0$
is at most
\begin{equation}\label{eq:exactcovcoef}
 m^{-3+o(1)}
 \left(\sum_{\substack{a,b\in\{i,j,l\}\\a\ne b}}|D_{ab}|
            +\frac{t_i+t_j+t_l+\sqrt{\mathcal E}}m\right).
\end{equation}
To check this, vary the matrix on the path from $0$ to $D$ in
the coefficient at fixed interpolation parameter $t$. Conditional
means are $\theta z D_{ij}$ in the first list and $rz d_{il}$
in the second. All covariance entries are affine combinations
with bounded coefficients of the identity, entries of $D$ and
products $d_{ia}d_{ib}$. For example the cross block before
the indicated change is $r((I+D)_{jl}-D_{ij}d_{il})$.
Each additional index of a derivative outside $\{i,j,l\}$
requires at least one further scalar constraint. Indices from
an undifferentiated factor in a product cost at most one in
absolute value, with their sums paid for by their constraints.
This proves \eqref{eq:exactcovcoef}.

For $l=i$ the constant coefficient cancels by the row sum.
Multiply \eqref{eq:exactcovcoef} by $|D_{ij}|$ and sum,
obtaining $\lessapprox m^{-3}\mathcal E$ by
\eqref{eq:exactrows}. For $l\ne i$ there are two constant
coefficients according to whether $j=l$. Their signed sums
cost $O(\mathcal E)$ before the factor $m^{-3+o(1)}$, again
by the row sums. For the change in the coefficient multiply
by $|D_{ij}D_{il}|$. The terms with a third entry in the
numerator sum to at most
$C(\sum_i\rho_i t_i+\mathcal E^{3/2})$, and the remaining
terms to at most $C m^{-1/4+o(1)}\sum_i t_i^2$. This proves
the claimed bound on $\mathcal C$ and completes the proof of
Proposition~\ref{prop:exactpairs}.
\qed

\subsection{Estimates for the common score}\label{sec:exactcommon}

We next compare each score $B_i$ with the conditional average
of the common score $H$. The difference must vanish with the
Gram error. Centering lets us retain this factor in the estimates
for random sums.

Throughout the proof of Theorem~\ref{thm:exactzero} we use the
convention for typical bounds from Section~\ref{sec:finestart}.
The exceptional probability may be taken to be $m^{-A}$ for
each fixed $A$, with the $o(1)$ in the exponents depending on
$A$. In cutoffs $|x|\le Cd$ we may choose $C$ arbitrarily large
before applying the estimates.

\subsubsection{Centered sums}

Suppose
$W_l=u_l\cdot W$ as before, $U_l=F(W_l)$, with $F$ and its
first derivative bounded by $M$ on the real line. Then, for
each fixed $p\ge2$,
\begin{align}
 \|(DU)_i\|_p&\le C_p M \|I+D\|_{\rm op}^{1/2}\sqrt{\rho_i},
                                                       \label{eq:exactDU}\\
 \|U^\top D U\|_p&\le C_p M^2(\mathcal E+
                      \|I+D\|_{\rm op}\sqrt{\mathcal E}).
                                                       \label{eq:exactDUD}
\end{align}
Apply the Gaussian $L^p$ Poincar\'e inequality to the first
expression, which has mean zero. This inequality follows by
joining independent Gaussians by $X\cos t+Y\sin t$ and integrating
the derivative, whose velocity is independent of the location.
For the second use the gradient bound
$2M\|I+D\|_{\rm op}^{1/2}|DU|$, then the first inequality.
The mean is bounded by $M^2\mathcal E$, since the constant
cancels and the covariance of two copies of $F$ is bounded by
$M^2 |D_{ij}|$ for distinct labels by Gaussian interpolation.

For later use take $x$ between $d-C\ell/d$ and $C'd$. The
conditional upper tails, densities and inverse Mills ratios
\begin{equation}\label{eq:exactlh}
 \begin{gathered}
 p_i(x)=P((x-\sqrt\theta W_i)/\sigma_0),\quad
 l_i(x)=\varphi_{\sigma_0}(x-\sqrt\theta W_i),\quad
 h_i(x)=\sigma_0 l_i(x)/(1-p_i(x))
 \end{gathered}
\end{equation}
and any fixed number of their derivatives in $x,W_i$ satisfy
the preceding hypotheses with $M=m^{o(1)}P(x)$ after clipping
$|W_i|\le C''d$. The same is true with $\sqrt\theta$ replaced
by $r/\sqrt\theta$ and $\sigma_0$ by $\sigma_1$.
This follows from the explicit densities, since all displacements
are $o(d)$. Apply \eqref{eq:exactDU}--\eqref{eq:exactDUD} to
the clipped functions, with $C''$ as large as needed.
Uniform typical bounds on these intervals follow by integration
of one more derivative (normalizing by $P(x)$), Markov's
inequality and a union bound. Thus for any one of these vectors
$U$ we have typically
\begin{equation}\label{eq:exacttyp}
 \begin{split}
 |(DU)_i|&\lessapprox P(x)m^{1/4}\sqrt{\rho_i},\\
 |U^\top D U|&\lessapprox P(x)^2 m^{1/2}\sqrt{\mathcal E},
 \quad
 \sum_l p_l(x)=mP(x)+O(m^{1/2+o(1)}P(x)).
 \end{split}
\end{equation}
For the last assertion use the covariance calculation of
Lemma~\ref{lem:finetypical}, with the extra factors $mP(x)$
retained in the moment bounds. The same estimate applies to
the alternate scale. All these estimates permit arbitrarily
small $\mathcal E$.

\subsubsection{The difference between the common and individual scores}

\begin{lemma}\label{lem:exactcommon}
The score $H$ of \eqref{eq:exactcommon} is increasing in $z$.
For $|z|\le Cd$, typically and including derivatives in $z$
through order two,
\begin{equation}\label{eq:exactHtyp}
    H(z,W)=h(z)+O(m^{-1/2+o(1)}),\qquad
    |\eta_i(z,P_iW)|\le m^{o(1)} b_i^* ,
\end{equation}
where
\[
 b_i^*=\frac{m^{1/4}\sqrt{\rho_i}+\rho_i}{m}
                      +m^{-3/2}\sqrt{\mathcal E},
 \qquad
 \frac1m\sum_i (b_i^*)^2\lessapprox m^{-5/2}\mathcal E .
\]
In particular the maximum of the $b_i^*$ is
$\lessapprox m^{-1/2}$. Globally, with $M_W=\max_l |W_l|$,
\begin{align}
 H'(z,W)&\ge m^{-C_1}
       \exp\{-o(1)(z^2+M_W^2)\},\label{eq:exactHlower}\\
 |H(z,W)|+|H'(z,W)|&\le C m^3(1+|z|+M_W)^3,\qquad
 |\eta_i(z,P_iW)|\le C m^6\sqrt{\mathcal E}(1+|z|+M_W)^6 ,
                                                        \label{eq:exactHrough}
\end{align}
where $C_1$ is an absolute constant.
\end{lemma}

\begin{proof}
The inverse Mills ratio $\varphi/\Phi$ is decreasing, by
differentiating and using $\varphi(x)>-x\Phi(x)$ for negative
$x$. This gives monotonicity. For the lower bound integrate
the derivative over a unit interval starting at
$3d+2rM_W/\sqrt\theta+2r|z|$. The product is bounded below
by a positive constant, and the magnitude of the derivative
of the inverse Mills ratio at a positive argument $t\ge1$ is
at least $t\varphi(t)$. This proves \eqref{eq:exactHlower}
with, for example, $C_1=30$ for all sufficiently large $m$.
For the upper bound use one factor of the product at negative
$y$, the at most linear growth of the inverse Mills ratio and
its bounded derivative, and the Gaussian decay of both at
positive arguments. Here and below $1/s\le m$.

For the first typical estimate put $y_0=d-4\ell/d$.
On $y_0\le y\le C'd$, \eqref{eq:exacttyp} at the alternate scale
shows that the product in \eqref{eq:exactcommon} equals
$q(y)(1+O(m^{-1/2+o(1)}))$. The extra denominator is
$1+O(m^{-1+o(1)})$, also with its first two derivatives.
The remaining density and its derivatives divided by $s$
have integrals $\lessapprox1$ on this range, by
$|rz|=o(d)$. Below $y_0$ the product is at most
$\exp(-L^3)$ by monotonicity and \eqref{eq:exacttyp}. One can
leave out one factor to integrate the far negative tail.
For the positive tail choose $C'$ large. This proves the first
estimate, including its derivatives.

To compare the two scores in $\eta_i$, write
$d_j=D_{ij}$ for $j\ne i$ in this proof,
$w_j=W_j-d_jW_i$ and $a_1=r/\sqrt\theta$.
In the integral with density $\varphi_\sigma(y-rz)/s$ the
remaining probability for $B_i$ is that the other labels are
at most $y$ for a Gaussian with means and covariance
\begin{align}
  \mu_j&=a_1 w_j+\theta d_j y,\nonumber\\
  \Sigma&=\sigma_1^2 I+(\theta-r^2/\theta)D_{-i,-i}
                           +(r^2/\theta-\theta^2)d d^\top .
                                                     \label{eq:exactB}
\end{align}
In this formula alone $d$ in $d d^\top$ denotes the column
$(d_j)_{j\ne i}$. To verify it, first condition on
$Z_i^o=y$ in $g_i$. Then apply $T_{r/\theta}$ to the transverse
input, adding covariance
$(\theta-r^2/\theta)(I+D_{-i,-i}-d d^\top)$ on those labels.
The remaining added noises have covariances $(1-\theta)I$
and $\theta(1-\theta)d d^\top$.

For $\mathbb E_i H$, let $\xi\sim N(0,1)$. Its remaining
probability uses means $a_1 w_j+a_1d_j(\sqrt\theta z+\sigma_0\xi)$
and covariance $\sigma_1^2 I$. Average against the nonnegative
factor
\begin{equation}\label{eq:exacttilt}
       \Phi((y-a_1(\sqrt\theta z+\sigma_0\xi))/\sigma_1)
                                      /\Phi((y-rz)/\sigma)
\end{equation}
of mean one. This proves in particular the cancellation at
zero matrix. For both probabilities expand about the common
means $a_1 W_j$ and independent covariance $\sigma_1^2 I$.
On the segment to \eqref{eq:exactB} the covariance is bounded
below by $(1-\theta)I$ since it has the preceding independent
noise representation. The probability at the common base
is independent of $\xi$. Its contribution cancels exactly.

We give the error bounds for this expansion. First on
$y_0\le y\le C'd$ and for typical $W$, restricting
$|\xi|\le C''d$, every mean increment is a common factor of
size $m^{o(1)}$ times $d_j$. The first-order mean term thus
costs $\lessapprox m^{-3/4}\sqrt{\rho_i}$ by the first bound
of \eqref{eq:exacttyp}, since its vector of coefficients is a
common product times the inverse hazards. The first-order
term from $D_{-i,-i}$ is bounded by
$\lessapprox m^{-3/2}\sqrt{\mathcal E}
       +m^{-2+1/4+o(1)}\sqrt{\rho_i}$,
by the quadratic estimate there, removing the terms incident
to $i$. For the rank-one term use absolute values to obtain
$\lessapprox \rho_i/m+t_i^2/m^2$ with the same convention on
powers of $m$. In the Taylor remainder each distinct constraint
touched costs $\lessapprox m^{-1}$ as in
Section~\ref{sec:exactpairs}. Two mean changes cost
$\lessapprox\rho_i/m+t_i^2/m^2$. Two off-diagonal changes
from $D$ cost $\lessapprox\mathcal E/m^2$ by
\eqref{eq:exactrows}. A mixed mean and matrix term costs
$\lessapprox\sum_j |d_j|t_j/m^2+t_i\sum_l t_l/m^3
\lessapprox\rho_i/m+\mathcal E/m^2$.
One may integrate the rank-one change separately without
expanding it, using its absolute first-derivative estimate
on the segment above, or use Taylor's formula on the segment
and the same counts for all terms containing this change, since
summing any extra index with its $m^{-1}$ cost is bounded,
and all entries are bounded. These estimates apply also
after at most two $z$ derivatives, which differentiate the
density, the scalar means or the tilt, and cost only fixed
powers of $L$ on this range. In bounding derivatives of a
remainder, each new summation index is again accompanied by
a further constraint.

Here are tail details for the relative estimates. In these
bounds keep the factor $\sqrt{\mathcal E}$ by subtracting
the common base before integrating. A global mean value bound
on each probability difference follows by differentiating
on the segment. Each mean or covariance derivative costs at
most a constant by the lower covariance bound, and the sum of
the magnitudes of the increments is at most
$C m^2\sqrt{\mathcal E}(1+|z|+|y|+M_W+|\xi|)$. The tilted
moments of $\xi$ of fixed order $l$ are at most
$C_l(1+|y|+|z|)^l$ because the tilt conditions a standard Gaussian
pair by a half-space, so use regression and the one-dimensional
truncated Gaussian moments. This proves \eqref{eq:exactHrough}.
On $|y|\le C'd$, tails of $\xi$ can be made smaller than any
prescribed inverse power by increasing $C''$, also for the
tilt and two derivatives, since $\Phi((y-rz)/\sigma)^{-1}$
is at most a fixed power of $m$. Beyond this $y$ range the
density $\varphi_\sigma(y-rz)$ absorbs polynomial factors,
also for the derivatives. For derivatives of the tilt one
can use that differentiating a Gaussian lower probability
divides it by at most a polynomial factor in the absolute
standardized argument in the logarithmic derivative estimate,
by the inverse Mills bound.

For $-C'd\le y\le y_0$ all interpolated probabilities and
their required derivatives are smaller than every fixed inverse
power, for typical $W$. To see this on the segment to
\eqref{eq:exactB}, separate independent noise of variance
$1-\theta$. The remaining Gaussian shift has covariance of
operator norm $O(m^{1/2})$, coordinate variances $o(1)$,
and deterministic means $a_1W_j+O(d\,|d_j|\,o(1))$.
At $y_0$ the sum of the unconditional upper tails on this
segment, conditional on $W$, is $(1+o(1))L^4$. Indeed the
changes from the alternate scale in \eqref{eq:exacttyp}
are bounded by $m^{-1+o(1)}(1+t_i+\rho_i)=o(1)$, since the
variance changes are $O(d_j^2)$ and the means change as
indicated. The sum of the upper tails after conditioning also
on the remaining random shift differs from this sum by $o(1)$
outside probability $m^{-A}$ for any fixed $A$. Clip the
centered shifts at $C_A\sqrt{\theta}\,d$, increasing $C_A$ if
needed, and apply the Gaussian $L^p$ Poincar\'e inequality.
The gradient norm is at most
$m^{1/4+o(1)}\sqrt m\,m^{-1+o(1)}=m^{-1/4+o(1)}$.
The clipping error has arbitrarily small polynomial probability
and mean. Hence the probability that all coordinates are below
$y_0$ is smaller than every inverse power. This argument
also works for the independent segment with the tilt.
As $y$ decreases all thresholds after subtracting the
interpolated means decrease. Gaussian differentiation and
Cauchy--Schwarz now give the same estimates for derivatives.
These bounds are uniform in the segment parameter since the
probability estimate is integrated over the shifts at each
fixed parameter. This justifies the tail discards with their
factor $\sqrt{\mathcal E}$. Combining the estimates proves
\eqref{eq:exactHtyp}. Squaring the bound for $b_i^*$ and using
\eqref{eq:exactrows} gives the last assertion on its average.
\end{proof}

\subsection{A common linear term in the transverse tests}\label{sec:exacttests}

The centering constraint in Lemma~\ref{lem:exactalign} leaves a
common Lagrange multiplier in the first derivatives. We shall
isolate the corresponding linear term in the transverse tests.
For fixed $W$ the resulting scalar score is common to every
label. Wherever it is increasing, the largest raw projection
still wins.

Use the vectors $\psi_z$ in \eqref{eq:weakvectors} and the
operator $\mathcal B$ of Section~\ref{sec:fineprofile} in
the $z$ coordinate. Put
\[
 \rho=r/\theta,\quad K_0=\eps^2 C_d/J,\qquad
       V_i=K_0 T_\rho^w\mathcal B\delta_i.
\]
Then $K_i\delta_i/s=\langle\psi_z,V_i(w)\rangle$ and
$K_0\|T_{\sqrt\rho}^w\mathcal B\delta_i\|_2^2=e_i$.
For degrees $0,1,\ge2$ in $w$ write $V_i^0,V_i^1,V_i^2$,
respectively. By hypercontractivity for each fixed $p\ge2$,
\begin{equation}\label{eq:exactV}
 \|V_i^0\|\le C\sqrt{e_i},\quad
 \|V_i^1\|_p\le C_p\sqrt{\rho e_i},\quad
 \|V_i^2\|_p\le C_p\rho\sqrt{e_i}.
\end{equation}
These are norms with values in the Hilbert space of $\psi_z$.

We have $k(z)=\langle\psi_z,b_*\rangle$ with
$b_*=\mathcal B q'/\langle\psi_d,\mathcal B q'\rangle$ and
\begin{equation}\label{eq:exactk}
      \|b_*-\psi_d\|\le C(r+\sqrt r/d),\qquad
      \eps^{-1}|\E \delta_i j(z)|\lessapprox\sqrt{e_i}
              \quad (j=k,k',zk).
\end{equation}
For the first bound integrate
$\|\psi_y-\psi_d\|\le
|e^{\beta(y^2-d^2)/2}-1|+C\sqrt r|y-d|$
against $q'(y)d\gamma_1(y)/(\eps d)$. The substitution of
\eqref{eq:fineqvec} gives the stated rate since on
$mP(y)\le L^4$ we have $d|y-d|\le C|\log(mP(y))|$ and
$|y^2-d^2|\le C|\log(mP(y))|$. On the complementary range
$q$ gives a smaller error by direct integration.
For the second bound the three tests are pairings with vectors
of norm $\lessapprox1$. For $zk$ use
$T_r(y q')=rz\,T_r q'+(1-r^2)T_r q''$, and for $k'$ use
$(T_r q')'=r T_r q''$. The vectors $\mathcal B(y q')$
and $\mathcal B q''$ have norms $\lessapprox1$ by the same
substitution, since $q''=q'(m\varphi-y)$.
This proves \eqref{eq:exactk} by Cauchy--Schwarz.

Define
\begin{equation}\label{eq:exactL}
        L_i=\eps^{-1}\E[\delta_i(z,w)k(z)w],
       \qquad \lambda_*=\sqrt\theta\,\lambda ,
\end{equation}
using \eqref{eq:exactlag}. Recall $\bar e$ from
\eqref{eq:exacterror} and put
$\xi_m=\bar e+m^{-2}\mathcal E$.
\begin{lemma}\label{lem:exactlinear}
With all vectors embedded in the enlarged input space,
\begin{align}
 \frac1m\sum_i |L_i-\lambda_*|^2
           &\lessapprox m^{-1/2}\xi_m,\label{eq:exactlinear}\\
 |\lambda_*|^2&\le C\bar e/\rho+
                           m^{-1/2+o(1)}\xi_m .          \label{eq:exactlam}
\end{align}
\end{lemma}
\begin{proof}
Initially $|L_i|\le C\sqrt{e_i/\rho}$ by the degree-one part
of the smoothed norm. The component of the $\widetilde f_i$
moment in $P_i^v$ is exactly $P_i^v\lambda_*$ by conditioning
and \eqref{eq:exactlag}. For $g_i$ the corresponding component
before projection to $P_i^v$ is
\begin{equation}\label{eq:exactgL}
       \eps^{-1}\E[g_i k(z)w]=
        -\frac{\sqrt\theta}{\eps}\sum_{j\ne i}P_i u_j L_{ij}.
\end{equation}
This is Gaussian integration by parts in $P_i W$, which does
not affect $Z_i^o$. In $P_i^v$ the $L^0$ term vanishes since
$\sum u_j=\sqrt m\,e_0$. By \eqref{eq:exactface} and the
operator norm of the list, the average squared error on these
subspaces is $\lessapprox m^{-5/2}\mathcal E$.

The last direction perpendicular to $u_i$ is
$e_i'=(e_0-bu_i)/a$. As $f_i$ does not use $e_0$,
\[
  \E[\widetilde f_i k(z)w\cdot e_i']
         =\sqrt\theta\,\frac b a\E[\widetilde f_i(k'(z)-zk(z))].
\]
For the other moment \eqref{eq:exactgL} gives
$-\sqrt\theta(b/a)\sum_{j\ne i}(1-D_{ij}) L_{ij}$ before
division by $\eps$. Also integration by parts in $Z_i^o$
gives
$\E[g_i(k'-zk)]=-\sum_{j\ne i}(1-\theta D_{ij})L_{ij}$.
Hence after subtraction the remaining terms are bounded by
\[
 m^{-1/2+o(1)}\sqrt{e_i}
      + C\sqrt m\left|\sum_{j\ne i}D_{ij}(L_{ij}-L^0)\right|,
\]
by \eqref{eq:exactk} and the row sum. Their average square is
at most $m^{-1+o(1)}\bar e+m^{-7/2+o(1)}\mathcal E$ by
\eqref{eq:exactrows} and \eqref{eq:exactface}.
Finally the average of $|v_i\cdot\lambda_*|^2$ is at most
$m^{-1/2+o(1)}|\lambda_*|^2$. Thus the average of the squared
norms of $P_i^v\lambda_*$ controls $|\lambda_*|^2$, giving
\eqref{eq:exactlam}. Inserting this bound proves
\eqref{eq:exactlinear}.
\end{proof}

\subsubsection{The test and its size}

Project $V_i^1$ off $b_*$ in its Hilbert-valued output and
denote the result by $\widehat V_i^1$. The omitted pairing
with $\psi_z$ is precisely $k(z)K_0\rho L_i\cdot w/\|b_*\|^2$.
Define
\begin{align}
  H_*(z,W)&=H(z,W)+k(z)c_*\!{}^{\,\rm lin}\cdot W,\qquad
          c_*\!{}^{\,\rm lin}=K_0\rho\lambda_*/\|b_*\|^2 ,
                                                     \label{eq:exactHstar}\\
  l_i^*(z,W)&=\eta_i(z,P_iW)+
                 \langle\psi_z-\psi_d,V_i^0\rangle
             +\langle\psi_z,\widehat V_i^1(P_iW)+V_i^2(P_iW)\rangle .
                                                     \label{eq:exactpert}
\end{align}
The vector in \eqref{eq:exactHstar} is unrelated to the scalar
floor $c_*$. The notation $l_i^*$ is for a perturbation,
whereas $l_i$ in \eqref{eq:exactlh} is a density.

\begin{proposition}\label{prop:exacttest}
For $Q_i=H_*+l_i^*$ we have
\begin{equation}\label{eq:exactpay}
 \mathcal R(Q)\ge\frac{S_r(f)-S_0}{2mJ}+
             (1/2-o(1))\bar e-O(m^{-2-1/8}\mathcal E).
\end{equation}
For each fixed $C$, typically on $|z|\le Cd$,
\begin{align}
  |H_*-H|_{C^2}&\lessapprox\sqrt{\xi_m},\qquad
       |l_i^*|_{C^2}\lessapprox\sqrt{e_i}+b_i^* .
                                                        \label{eq:exacttestsize}
\end{align}
Here $C^2$ includes the function and derivatives in $z$ through
order two. On the same typical set $\mathcal T$, with
$v=d(z-d)$,
\begin{equation}\label{eq:exactcentral}
  \frac1m\sum_i\E\big[\ind_{\mathcal T}|l_i^*(z,W)|^2\big]
 \le o(r)(1+v^2)e^{C' r|v|}\bar e+
                                m^{-5/2+o(1)}\mathcal E .
\end{equation}
The global bound
\begin{equation}\label{eq:exactglobal}
 |H_*-H|+|l_i^*|\le m^{12}\sqrt{\xi_m}
               (1+A_i(W))\,e^{o(1)(z^2+M_W^2)}
\end{equation}
holds with $\sup_i\|A_i\|_p\le C_p$ for each fixed $p$ and
all sufficiently large indices.
\end{proposition}

\begin{proof}
Apply \eqref{eq:exactidentity} initially with
$b_i=K_i\delta_i/s$. The last term is $\bar e$.
Removing $\langle\psi_d,V_i^0\rangle$ costs at most
$m^{-5/4+o(1)}\sqrt{\mathcal E\bar e}$ by
\eqref{eq:exactmeans}. Changing $L_i$ to $P_i\lambda_*$ in
the removed direction costs at most
$m^{-1/4+o(1)}\xi_m$ by \eqref{eq:exactlinear} and the
bound on $\sum |L_i|^2/m$. To pass from this projection to
the full common term, the new $W_i$ component can be averaged
to $\sqrt\theta z$ except for the covariance with $F_i^o$.
Its pairing after averaging costs at most
$m^{-1/4+o(1)}\xi_m$ by \eqref{eq:exactk} and
$\sum_i|\lambda_*\cdot u_i|^2\lessapprox m^{1/2}|\lambda_*|^2$.
The covariance before multiplying by the coefficient is
\[
 \E[F_i^o k(Z_i^o)(W_i-\sqrt\theta Z_i^o)]
       =-\sqrt\theta(1-\theta)\sum_{j\ne i}D_{ij}L_{ij},
\]
by conditioning on $Z_i^o$ and integrating by parts in the
remaining scalar Gaussian. The sum of the squares on the right
is $\lessapprox m^{-7/2}\mathcal E$ by the same row cancellation
as above. This gives the same allowed error. Young's inequality
proves \eqref{eq:exactpay}.

The typical size bounds follow from \eqref{eq:exactHtyp},
\eqref{eq:exactV} and \eqref{eq:exactlam}, using the derivative
estimates on $\psi_z$ from Section~\ref{sec:weaktesting} and
the explicit inner products \eqref{eq:weakvectors}. In particular
$\max_i(\sqrt{e_i}+b_i^*)\le m^{-0.007}$ for large $m$.
For the improved bound near $d$,
\[
 \|\psi_z-\psi_d\|\le C_C(r+\sqrt r/d)|v|e^{C_Cr|v|}.
\]
The $\widehat V_i^1$ term can use $\psi_z-b_*$ because its
pairing with $b_*$ vanishes. Thus after squaring, the extra
factors on $e_i$ in the three terms are bounded by
$C(r^2+r/d^2)(1+v^2)e^{C' r|v|}$ for the constant and linear
parts and $C\rho^2 e^{C' r|v|}$ for the remaining degrees.
Since $\rho^2=o(r)$, this gives \eqref{eq:exactcentral}.
Finally \eqref{eq:exactglobal} follows from
\eqref{eq:exactHrough}, \eqref{eq:weakvectors}, and the
same moment bounds with the Gaussian linear form and
$V_i^1,V_i^2$ divided by their respective size bounds.
Here one may absorb fixed polynomial factors in $z,M_W$
in the exponential with coefficient $1/\sqrt L$, at cost
$m^{o(1)}$. Use $\sqrt{e_i}\le\sqrt{m\xi_m}$ and
$\sqrt{\mathcal E}\le m\sqrt{\xi_m}$.
\end{proof}

\subsection{The tangent term at the independent maximum}\label{sec:exacttangent}

The pair expansion \eqref{eq:exactpairs} accounts for the
covariance of the common shifts. We now compute the first
variation in the covariance of the residual noises. Together
the two contributions will give the same difference
$\mathcal G-\mathcal D$ as in Lemma~\ref{lem:fineDG}.

Let $Z^o$ be the conditionally independent list of
Section~\ref{sec:exactstart}. With $p_i,l_i$ as in
\eqref{eq:exactlh}, put
\begin{align}
  P_0(x)&=\prod_i(1-p_i(x)),\qquad
  K_{ij}^0(x)=l_i(x)l_j(x)\prod_{l\ne i,j}(1-p_l(x)),\nonumber\\
  \mathcal T(H)&=-\sigma_0^2\sum_{i<j}D_{ij}
                           \int \E[H'(x,W) K_{ij}^0(x)]\,dx .
                                                      \label{eq:exacttangent}
\end{align}
Here $H'$ denotes the derivative in $x$. The functional
$\mathcal T(H)$ is the derivative at $t=0$ of the expected
common score of the largest projection when the residual
covariance is $I+tD$. It also occurs in the tangent inequality
for assignments with adjusted prices.

\begin{lemma}\label{lem:exacttangent}
The full correction satisfies
\begin{equation}\label{eq:exacttangentvalue}
 \mathcal T(H)=-(1-\theta)\sum_e D_e
      \int h'(x)q(x)b_{\theta D_e}(x,x)\,dx
                               +O(m^{-2-1/8}\mathcal E).
\end{equation}
\end{lemma}

\begin{proof}
We specify the cancellation needed to use the typical estimates
when the matrix error is very small. Let $G_e(A)$ be the integral
in \eqref{eq:exacttangent} for one pair, using covariance $I+A$
in the expectation over $(W_i)$. The conditional functions of
the scalar variables $W_i$ themselves are unchanged. At $tD$
or $t A_e^*$, and on the connecting segment, the following
bounds hold for any two edges $e',e''$, permitting repetitions.
\begin{equation}\label{eq:exactGt}
 |\partial_{e'}G_e|\lessapprox m^{-|e\cup e'|},\qquad
 |\partial_{e''}\partial_{e'}G_e|
                        \lessapprox m^{-|e\cup e'\cup e''|}.
\end{equation}
The cardinalities count vertices. To see this, differentiate
in the Gaussian variables, once in each endpoint per derivative.
This identity for smooth functions of polynomial growth follows
by the Gaussian heat equation. If needed use $t<1$ and take
limits, since the integrands already contain independent
Gaussian smoothing. On $d-4\ell/d\le x\le C'd$, the two
density factors cost $\lessapprox m^{-2}$. Each newly
differentiated index costs $\lessapprox m^{-1}$, whether
the derivative hits an $x$-constraint or a $y$-constraint
in \eqref{eq:exactcommon}. Indeed on the corresponding high
range in $y$ every differentiated factor of the product has
that bound typically, while the remaining density ratio and
its first derivative divided by $s$ integrate to
$\lessapprox1$. The proof of \eqref{eq:exactHtyp} applies to
all the matrices here, including omission of up to six factors.
Thus the low ends of both integrals are negligible. More
explicitly, on the lower $x$ tail retain the product of the
undifferentiated constraints and integrate one density factor
on the entire line, using the other factor and its derivatives
as bounded functions. On the lower $y$ tail omit one more
constraint to integrate the negative half-line. The high tails
can be discarded to any fixed polynomial precision by taking
$C'$ large and the exceptional inputs by Cauchy--Schwarz.
All products and derivatives integrated in this way have
fixed moments bounded by fixed powers of $m$ by the Gaussian
kernel bounds of Lemma~\ref{lem:exactcommon}. This proves
\eqref{eq:exactGt}.

Replace $G_e(D)$ in the sum by $G_e(A_e^*)$ using the integral
of the first derivatives in the other edges, followed by
expansion of these derivatives about zero. The distinct-edge
terms at zero sum to $\lessapprox m^{-3}\mathcal E$ by the
zero row sums and permutation symmetry. The errors are
$\lessapprox m^{-2-1/4}\mathcal E$ by the three-edge calculation
following \eqref{eq:exactedge}. For the single edge, the
difference between $G_e(A_e^*)$ and
$\int h'q\,b_{\theta D_e}(x,x)\,dx$ has derivative in $D_e$
bounded by $m^{-5/2+o(1)}$. Indeed
$\E[l_i l_j]=b_{\theta D_e}(x,x)$. In the difference,
$H'\prod_{l\ne i,j}(1-p_l)-h'q$ is $\lessapprox m^{-1/2}$
on the high range by \eqref{eq:exacttyp} and
\eqref{eq:exactHtyp}. Its first or mixed derivatives in $W_i,W_j$
are $\lessapprox m^{-1}$ by differentiation of the $y$-product.
Apply the same two-endpoint differentiation and the tail bounds.
At zero the difference is common to all edges and cancels after
multiplication by $D_e$. This proves \eqref{eq:exacttangentvalue}.
\end{proof}

\subsubsection{The loss between two independent assignments}

We give a useful exact formula for comparing a system of
increasing scores with one in which both the prices and
the supporting lines may change. Work conditionally on $W$.
Use standard normal variables $N_i$ in the independent list.
Denote $j(x)=\varphi(x)/\Phi(x)$ and $p(x)=-\log\Phi(x)$.
For strictly increasing continuous scores on these variables,
write $x_i(u)$ for the inverse at the $u$-quantile of their
maximum. The winning action is denoted by $I$.
An unused coordinate has $x_i(u)=+\infty$. With scores
unbounded in both directions on the active coordinates,
\[
                    \sum_i p(x_i(u))=-\log u.
\]
For arbitrary integrable rewards $A_i$ with absolutely
integrable selected value one has
\begin{equation}\label{eq:exactquant}
  \E[A_I(N_I)\mid W]=
   \int_0^1\sum_i\int_{x_i(u)}^\infty A_i(y)j(y)\,dy\,du .
\end{equation}
Indeed the conditional probability of winning at $N_i=y$
times $\Phi(y)$ is the distribution function of the maximum
at that score. Integrate its subgraph and apply Tonelli, first
for nonnegative rewards. This also proves the identity for
piecewise affine scores. If the base system has scores $A_i$
and inverses $x_i^0$ with common value $M_0(u)$, the exact
loss in those rewards for a second system with inverses $x_i^a$
is the integral of
\begin{equation}\label{eq:exactcost}
 D(u)=\sum_i D_i(u),\qquad
 D_i(u)=\int_{x_i^0(u)}^{x_i^a(u)}
                   (A_i(y)-M_0(u)) j(y)\,dy\ \ge0 .
\end{equation}
The common value cancels by the two sums of $p$. Here and in the next section, $D(u)$ and its summands denote
losses. The symbol $D$ without an argument denotes the Gram
error.

\subsection{The price adjustment with a relative error}\label{sec:exactprices}

We use the loss formula \eqref{eq:exactcost} to control the
effect of adjusting the prices in \eqref{eq:exactpay}. The
argument below discards exceptional sets of small absolute
probability and therefore requires a lower bound on
$\xi_m=\bar e+m^{-2}\mathcal E$. Section~\ref{sec:exactend}
will remove this restriction.
\begin{proposition}\label{prop:exactprices}
If $\xi_m\ge m^{-400}$, the scores of
Proposition~\ref{prop:exacttest} satisfy
\begin{equation}\label{eq:exactupper}
       \mathcal R(Q)\le\mathcal T(H)+o(\bar e)
                                 +O(m^{-2-1/16}\mathcal E).
\end{equation}
\end{proposition}

\subsubsection{Working interval and conditional masses}

Choose the exceptional probability in the typical estimates as
small an inverse power as needed. Since $\xi_m\ge m^{-400}$,
an error of at most $m^{-600}$ costs at most $m^{-200}\xi_m$.
Work on the interval
\[
                      d-10\ell/d\le z\le 200d .
\]
There $H_*$ and the $Q_i$ are strictly increasing and strictly
convex, with first derivatives between $c rd$ and $m^{o(1)}$
and second derivatives at most $m^{o(1)}$. Indeed apply
\eqref{eq:weakH0}--\eqref{eq:weakH2} on this interval with
\eqref{eq:exactHtyp} and \eqref{eq:exacttestsize}. The lower
bound for the second derivatives before perturbation is
$c(rd)^2$, since $r\ell$ is bounded.
Extend by the two tangent lines. In conditional independent
coordinates use the scores
\[
      A_i(y)=H_*(\sqrt\theta W_i+\sigma_0 y,W),\qquad
      A_i(y)+B_i^*(y)=Q_i(\sqrt\theta W_i+\sigma_0 y,W)
\]
with these extensions. The notation $B_i^*$ refers to the
extended perturbation. Its derivative is
$\lessapprox\sqrt{e_i}+b_i^*$ everywhere.

In the first expectation in $\mathcal R$ take the maximum
of the scores. Up to the allowed error this maximum and the
second expectation in $\mathcal R$ may use the extensions.
Indeed the original maximum projection exceeds $d-3\ell/d$
except with arbitrarily small polynomial probability by
\eqref{eq:exactmax}. The independent list has the same bound
by \eqref{eq:exacttyp}. All coordinates have absolute value
at most $200d$ except with probability at most $m^{-30000}$.
The common $H$ is increasing everywhere and separates the
lower endpoint from $d-3\ell/d$ by at least $c r\ell$.
On $[-200d,200d]$ the perturbations are uniformly $o(1)$
by \eqref{eq:exacttestsize}. Thus a maximizing coordinate is
in the interval for either the original or the extended
scores, and the unperturbed independent winner is there too.
The discarded integrals are covered by Cauchy--Schwarz and
\eqref{eq:exactHrough}, \eqref{eq:exactglobal}. We can restrict
to a typical set of $W$ on which the conditional exceptional
probability for the original maximum is at most $m^{-4000}$,
by Markov's inequality with a larger exceptional power.

Condition on such a $W$. For the extended maximum with residual
covariance $I+D$, take supporting lines at the winning coordinate.
As in Section~\ref{sec:fineprices}, a finite grid of mesh
$m^{-4000}$ on the interval with the two endpoint tangents
suffices. The score error is at most $m^{-7000}$ and the
slope error at most $m^{-3000}$. Assign the same line masses
by prices in independent coordinates. Unused lines are removed.
All slopes in the standard normal variable are at least $c rd$.
Any axis has conditional winning probability $\lessapprox m^{-1}$
in the original selection, since its winning coordinate must be
at least $d-10\ell/d$ outside the conditional exceptional set.
The sum of probabilities of lines with slope above $C rd$ is
$o(1)$ for some fixed $C$. Indeed at $z\le d+1/(rd)$ the slope
is bounded by $Crd$ by \eqref{eq:weakH1}, and the sum of the
conditional tail probabilities above this level tends to zero
by \eqref{eq:exacttyp}. Both mass bounds hold after adjustment
in the independent list.

Write $x_i^a(u)$ for the inverses of the adjusted maxima of lines
on the individual axes, and $x_i^0(u)$ for the base system $A_i$.
For $b'=0,a$ let
\[
  J_i^{b'}=j(x_i^{b'}),\qquad
  R_{b'}=\sum_i J_i^{b'}/\lambda_i^{b'},
\]
where the slopes are the base derivative and the active adjusted
slope, respectively. Inactive terms are zero. The share of a
win at quantile $u$ on axis $i$ is $J_i^{b'}/(\lambda_i^{b'}R_{b'})$.
These are identities for almost every $u$. The weighted
perimeter comparison of Theorem~\ref{thm:weakcompare}
bounds the increase from the independent assignment, paid
its \emph{original} line rewards, by
\begin{equation}\label{eq:exactmatrix}
                  -\frac12\int_0^1
                   \frac{(J^a)^\top D J^a}{R_a}\,du .
\end{equation}

Put $t=-\log u$ and restrict to
$\mathcal I_u=[m^{-3000},1-m^{-3000}]$. Uniformly here,
\begin{align}
 x_i^a,x_i^0&\ge(1-o(1))d,\quad J_i^a\lessapprox m^{-1},
 \quad J_i^0\lessapprox t/m,\quad R_0,R_a=t m^{o(1)} .
                                                        \label{eq:exactlevels}
\end{align}
The last notation means upper and lower bounds with factors
$m^{\pm o(1)}$. For the adjusted inverses the median mass
argument of \eqref{eq:fineuniform} applies. At the median
each tail is $\lessapprox m^{-1}$. A fixed positive sum of
tails is on axes with right slope at most $Crd$, since otherwise
large slopes would have positive total winning probability.
Lowering the level by $C' r\ell$ would increase the tail sum
on those axes past $3000L$, by convexity and Mills' bounds.
All inverse coordinates therefore decrease from the median by
at most $O(\ell/d)$ on $\mathcal I_u$. For the base list the
common raw threshold $x=x(u)$ solves $P_0(x)=u$, so
\eqref{eq:exacttyp} gives $mP(x)=(1+o(1))t$ uniformly here.
These thresholds are strictly inside the working interval.
For both systems $\sum_i p(x_i)=t$, and the hazards are at
least the corresponding log tails $p(x_i)$ on this range.
Their sum is $\lessapprox t$ by Mills' bounds, ignoring inverses
above $150d$ whose total hazards are $O(m^{-10000})$.
This proves \eqref{eq:exactlevels}. Outside $\mathcal I_u$ the
upper bound on \eqref{eq:exactmatrix} costs at most $m^{-2000}$
by $D\ge-I$, the slope bound and
$j(x_i^a)\le C(1+\sqrt{\log(1/u)})$. In \eqref{eq:exactquant}
the same discard for the rewards costs at most $m^{-2000}$
since they have at most linear growth with coefficient
$m^{o(1)}$ and $x_i^a\ge\Phi^{-1}(u)$. Nonnegative losses may
always be dropped at the ends.

\subsubsection{Paying for the perturbations and the supporting lines}

Use \eqref{eq:exactcost} with $A_i$ as above. In addition let
$D_s(u)$ be the mean loss at quantile $u$ of the supporting
lines used by the adjusted assignment relative to the extended
scores $A_i+B_i^*$ at the same coordinates. The line is evaluated
before adding its price. Thus, writing $L_i^a$ for this vertical
loss on axis $i$,
\[
       D_s(u)=\sum_i\frac{J_i^a L_i^a}{\lambda_i^a R_a},
       \qquad
        |\lambda_i^a-(A_i+B_i^*)'(x_i^a)|^2
                                     \le m^{o(1)} L_i^a .
\]
For the latter inequality use the Lipschitz constant of the
derivative as in \eqref{eq:fineDs}.

By \eqref{eq:exactquant} the gain of the independent assignment
over using the unperturbed winner, both paid the perturbed
scores but the former paid only its supporting lines, is
bounded above on $\mathcal I_u$ by the integral of
\begin{equation}\label{eq:exactrewards}
         -\tfrac34 D(u)-D_s(u)+
               \frac C{rd}\sum_i J_i^0 |l_i^*(x(u),W)|^2 .
\end{equation}
Indeed the extra integral of $B_i^*$ relative to the base
winner is over the interval between $x_i^0,x_i^a$. Subtract
$D_i(u)/4$ from this increase. A positive integrand requires
$|y-x_i^0|\le C |B_i^*(x_i^0)|/(rd)$ by the lower bound on
the base derivative and $|(B_i^*)'|=o(rd)$. On that interval
$j(y)\le 2J_i^0$, since $|B_i^*(x_i^0)|\le m^{-0.006}$
and $|x_i^0|=O(d)$. Integration gives \eqref{eq:exactrewards}.

The last term of \eqref{eq:exactrewards} integrated in $u,W$
is $o(\bar e)+O(m^{-2-1/4}\mathcal E)$. Indeed, on these quantiles
\[
 du=P_0(x)\sum_i\frac{l_i(x)}{1-p_i(x)}\,dx
                  \le C q(x)m\varphi(x)\,dx .
\] For the sum of densities use the same
proof as for the tails in \eqref{eq:exacttyp}. Since
$J_i^0\le 2l_i(x)$ and $\E l_i(x)=\varphi(x)$, the bound
\eqref{eq:exactcentral} can be used with this extra density
factor after extracting $C\varphi(x)$. To justify this on
the typical set, bound the $\eta_i$ term there deterministically
by $m^{o(1)}b_i^*$ and integrate the remaining squared terms
on the full space. They depend on $P_i W$ only and hence are
independent of $W_i$. It remains to use
\begin{equation}\label{eq:exactint}
 \frac{m^2}d\int q(x)\varphi(x)^2
                 (1+v^2)e^{C' r|v|}\,dx\le C'',\qquad v=d(x-d),
\end{equation}
on the working range. This follows by substituting $mP(x)$
as in \eqref{eq:fineqvec}, since $r\to0$.

\subsubsection{Stability of the covariance correction}

Write $J^\Delta=J^a-J^0$. First, by the lower derivative
bound and the largest hazard on the interval between two
inverses, \eqref{eq:exactcost} gives
\begin{align}
  |p(x_i^a)-p(x_i^0)|^2+|J_i^\Delta|^2
                &\le m^{o(1)}(J_i^a+J_i^0)D_i(u),\nonumber\\
   \sum_i |J_i^\Delta|&\le m^{o(1)}\sqrt{t D(u)} .
                                                    \label{eq:exactdelta}
\end{align}
Indeed the first moment of any density bounded by $J_{\max}$
on an interval about one end is at least its mass squared
divided by $2J_{\max}$. To pass from $p$ to $j$ use
$-j'(x)=(x+j(x))j(x)$. The average of $x+j(x)$ with density
$j(x)$ between the two positive endpoints is at most
$C(1+\min(x_i^0,x_i^a))$ by the Gaussian tail bound. This
also covers an infinite upper endpoint.

For the contribution of the highest quantiles we use
\begin{equation}\label{eq:exactsquare}
       \int_{\mathcal I_u}|J^\Delta|^2/R_a\,du
                         \le o(1)\int_{\mathcal I_u}D(u)\,du .
\end{equation}
For $J_i^a\le t m^{-1/100}$ this follows immediately from
\eqref{eq:exactlevels}--\eqref{eq:exactdelta}. Otherwise
$t\le m^{-0.99+o(1)}$ and $J_i^0=o(J_i^a)$.
Write $t=m^{-v}$, $0.98\le v\le3001$. The square of
$x_i^a(u)$ divided by $d^2$ is at most $v+1/100+o(1)$
by Mills' bounds. At the \emph{lower} quantile
$u'=\exp(-m^{1/4}t)$, still in $\mathcal I_u$, the square of
$x_i^0(u')$ divided by $d^2$ is $1+v-1/4+o(1)$ by
\eqref{eq:exacttyp}. Hence $x_i^0(u')-x_i^a(u)\ge c d$.
As $x_i^a(u')\le x_i^a(u)$, the integral defining $D_i(u')$
contains the entire interval $[x_i^a(u),x_i^a(u)+1/d]$.
There $j$ is bounded below by a constant times $J_i^a(u)$,
and the slope bound on $A_i$ gives
\[
             D_i(u')\ge c rd\, J_i^a(u).
\]
On the other hand $(J_i^a)^2/R_a\le\lambda_i^a J_i^a
\le m^{o(1)}rd\,J_i^a$. The change $u\mapsto u'$ increases
Lebesgue measure by a factor $(1+o(1))m^{1/4}$ on this
range. Integrating and summing proves \eqref{eq:exactsquare}.
This comparison of two quantiles also works when $rd^2$
is small.

We also have
\begin{equation}\label{eq:exactden}
 |R_a-R_0|\le m^{o(1)}
      \big(\sqrt{t D(u)}+t\sqrt{D_s(u)}+t\sqrt{\xi_m}\big).
\end{equation}
For a change of numerator use \eqref{eq:exactdelta}.
All reciprocal slopes cost at most $m^{o(1)}$.
Changing the slope to the derivative at $x_i^a$ costs
$\lessapprox t\sqrt{D_s(u)}$ by Cauchy--Schwarz with the winning
weights. The perturbation derivative costs
$\lessapprox\sum_i J_i^a(\sqrt{e_i}+b_i^*)$ by
\eqref{eq:exacttestsize}. Replace $J_i^a$ by $J_i^0$ using
\eqref{eq:exactdelta} and apply Cauchy--Schwarz. Finally
changing the argument of the base derivative costs
$\lessapprox\sum_i|p(x_i^a)-p(x_i^0)|$ when multiplied by the
smaller hazard, since that hazard times the interval length
is bounded by the integrated hazard. This proves
\eqref{eq:exactden}.

Applying $D\ge-I$ to the matrix in \eqref{eq:exactmatrix} gives
\[
     (J^a)^\top D J^a\ge
       (J^0)^\top D J^0+2(J^\Delta)^\top D J^0-|J^\Delta|^2.
\]
By \eqref{eq:exacttyp} and $mP(x)=(1+o(1))t$ we have
\[
   |D J^0|\lessapprox t m^{-3/4}\sqrt{\mathcal E},
   \qquad |(J^0)^\top D J^0|\lessapprox t^2 m^{-3/2}\sqrt{\mathcal E}.
\]
Also $|J^\Delta|\lessapprox m^{-1/2}\sqrt{D(u)}$ by
\eqref{eq:exactdelta}. Use \eqref{eq:exactsquare} for the last
term. The mixed term after division costs
$\lessapprox m^{-5/4}\sqrt{\mathcal E D(u)}$, and replacing
$R_a$ by $R_0$ in the base term costs
$\lessapprox m^{-3/2}\sqrt{\mathcal E}
(\sqrt{tD(u)}+t\sqrt{D_s(u)}+t\sqrt{\xi_m})$.
Young's inequality and $t\le3000L$ allow all these errors
to be paid by half of each of the two losses in
\eqref{eq:exactrewards} and $O(m^{-1/8}\xi_m)$.

It remains to integrate the base term. Change variables to
$x=x(u)$ as in the proof of \eqref{eq:fineprice}. This gives
\eqref{eq:exacttangent} with $H_*$ in place of $H$ on the
retained range. Replacing $H_*'$ by $H'$ costs
$\lessapprox m^{-3/2}\sqrt{\mathcal E\xi_m}$ by the quadratic
bound for $J^0$, \eqref{eq:exacttestsize} and the length of the
working interval. The omitted low end costs at most $m^{-2000}$
on typical inputs because the product over all but two indices at
the lower quantile is at most $2m^{-3000}$, and decreases
below it. At the upper quantile $P(x)\lessapprox m^{-3001}$,
so one tied density has an integrated upper tail
$\lessapprox m^{-3001}$, also with fixed polynomial weights.
Use \eqref{eq:exactHrough} and take the typical exceptional
power sufficiently large to restore the whole expectation.
Now \eqref{eq:exactrewards} and \eqref{eq:exactmatrix} give
\eqref{eq:exactupper}.
\qed

\subsection{Arbitrarily small perturbations and exact equality}
\label{sec:exactend}

It remains to prove \eqref{eq:exactupper} for
$0<\xi_m<m^{-400}$. A fixed probability cutoff would now lose
the required precision. Instead we expand the density of the
conditional residuals about independence, using
$\|D\|_{\HH}=\sqrt{\mathcal E}\le m\sqrt{\xi_m}<m^{-199}$.

Use $I^c,M^c$ for the index and value of the largest raw
projection in the original conditional list, and $I^o,M^o$
for the conditionally independent list. Write
$p_i^*(x,W)=Q_i(x,W)-H(x,W)$ and $L_i(x)=(x-\sqrt\theta W_i)/\sigma_0$.
Taking the maximum in the original list separates the change
in the common score, the change in the perturbation at the
original winner, and the gain from changing the winner. Thus
\begin{align}
 \mathcal R(Q)\le&
  \E[H(M^c,W)-H(M^o,W)]\nonumber\\
 &+\E[p_{I^c}^*(M^c,W)-p_{I^o}^*(M^o,W)]\nonumber\\
 &+\E[\max_i Q_i(Z_i,W)-Q_{I^c}(M^c,W)] .
                                                 \label{eq:exactthree}
\end{align}

\subsubsection{The conditional density}

For a standard normal vector $N$ the likelihood ratio of
covariance $I+tD$ to covariance $I$ is
\[
  R_t(N)=\det(I+tD)^{-1/2}
               \exp\left(\tfrac12 N^\top tD(I+tD)^{-1}N\right).
\]
For $0\le t\le1$ and $l\le3$ its $l$th derivative has $L^2$
norm at most $C_l m^{2l}\mathcal E^{l/2}$. Indeed its fourth
moment before differentiation is bounded by two by the
determinant formula and $m\|D\|_{\rm op}=o(1)$.
Each logarithmic derivative of order $j$ costs at most
$C_j(m+|N|^2)\mathcal E^{j/2}$. These estimates apply to
the residual normals and also to the list of $W_i$.

In the first expectation of \eqref{eq:exactthree} expand in
the residual covariance through order two, with $W$ fixed.
The remainder after integration is at most
$C m^{12}\mathcal E^{3/2}$ by \eqref{eq:exactHrough}.
The linear term is $\mathcal T(H)$ by Gaussian differentiation
of the distribution function of the maximum. Indeed its derivative
on a pair is $\sigma_0^2 K_{ij}^0(x)$ and integrating against
the increasing score contributes a minus sign. In the second
derivative we may use independent $W_i$ by the same likelihood
bound, at cost at most $C m^{14}\mathcal E^{3/2}$.
The coefficient of a repeated pair in this second derivative
is nonpositive up to $O(m^{-1000})$. In fact, differentiating
the pair density on the tie at covariance zero multiplies it
by $L_i(x)L_j(x)$. The sign is favorable on the high range
for typical $W$. The tails of these coefficient integrals
are bounded as in \eqref{eq:exactGt}, using $x\ge d-4\ell/d$
and upper cutoff $200d$ and increasing the exceptional power.
For two different edges the coefficients are bounded by
$m^{-|e\cup e'|+o(1)}$, since each touched constraint gives
a density or its derivative. This follows by differentiating
the independent product in the thresholds, as for
\eqref{eq:exactgraph}. They depend only on the intersection
size by permutation symmetry. The signed sum is therefore
$\lessapprox m^{-3}\mathcal E$. This proves that the first
expectation is at most $\mathcal T(H)+O(m^{-2-1/4}\mathcal E)$.

For the second expectation expand only to first order in
the residual covariance. The remainder is at most
$C m^{20}\sqrt{\xi_m}\mathcal E$ by \eqref{eq:exactglobal}
and the same density bounds. Since $R_0'(N)=\sum_{i<j}D_{ij}N_iN_j$,
the linear term is the mean of the sum over $i$ of
\begin{align*}
 \int p_i^*(x,W)l_i(x)\prod_{j\ne i}(1-p_j(x))
 \left\{\sum_{\substack{j<l\\j,l\ne i}}D_{jl}h_j(x)h_l(x)
                   -L_i(x)\sum_{j\ne i}D_{ij}h_j(x)\right\}dx .
\end{align*}
Here $p_j,h_j$ without stars are the tails and hazards of
\eqref{eq:exactlh}. This formula conditions on the winner
and integrates each other coordinate below the winning score.
By \eqref{eq:exacttyp}, on the typical high range the braces
are bounded by
\[
        m^{-3/2+o(1)}\sqrt{\mathcal E}
                      +m^{-3/4+o(1)}\sqrt{\rho_i}.
\]
The other factors are bounded by
$m^{-1+o(1)}(\sqrt{\xi_m}+\sqrt{e_i}+b_i^*)$.
Summing and applying Cauchy--Schwarz gives
$\lessapprox m^{-5/4}\sqrt{\mathcal E\xi_m}$.
For the omitted tails use the original likelihood derivative
with \eqref{eq:exactglobal} and Cauchy--Schwarz, retaining
$\sqrt{\xi_m\mathcal E}$. All moments of fixed finite order
of the other factors are bounded by $m^{20}$ for large $m$.
The low maximum, high maximum and exceptional probabilities
can all be taken below $m^{-4000}$ by the preceding bounds.
This gives an upper bound $O(m^{-1/8}\xi_m)$ for the second
expectation.

\subsubsection{The possible change of winner}

The last integrand in \eqref{eq:exactthree} is nonnegative.
Conditionally on $W$ we can bound its integral by twice that
for independent residual normals of variance
$1+2\sqrt{\mathcal E}$, by comparing the two Gaussian densities.
This variance exceeds the operator norm of $I+D$ and the
determinant prefactor is $1+o(1)$. On typical $W$, with
$|Z_i|\le200d$ for all $i$ and $M^c\ge d-3\ell/d$, a changed
winner $j$ in place of $i$ must have score coordinate within
\[
          \frac C{rd}(|l_i^*(x,W)|+|l_j^*(x,W)|)
\]
of the top coordinate $x$. The gain is at most $C$ times the
same sum of absolute values. Indeed the common $H_*$ increases
on the working interval with derivative at least $c rd$, and
the derivative bounds on $l_i^*$ there are $o(rd)$. A coordinate
below the interval cannot win, by the separation used in
Section~\ref{sec:exactprices}. Integrate in the second coordinate.
Its density varies by at most a factor two on this interval.
Keeping all other coordinates below $x$, the resulting bound is
\begin{equation}\label{eq:exacttie}
 \frac C{rd}\E\int\sum_{i\ne j} K_{ij}^0(x)
             (|l_i^*(x,W)|^2+|l_j^*(x,W)|^2)\,dx
\end{equation}
on the typical set and high range. The slight enlargement of
variance changes the product and the two densities by a factor
$1+o(1)$ on this range, by differentiating the factors and
$m\sqrt{\mathcal E}=o(m^{-190})$. The estimate of
\eqref{eq:exactrewards} using \eqref{eq:exactint} bounds
\eqref{eq:exacttie} by $o(\bar e)+O(m^{-2-1/4}\mathcal E)$.

We bound the contribution of the omitted events by
$O(m^{-1}\xi_m)$, retaining the factor $\xi_m$ by integration
over the two competing coordinates. Set $A=1+\sum_i |A_i(W)|$
as in \eqref{eq:exactglobal}. Given raw coordinates $x\ge y$
on the two axes, the possible gain is at most
\[
      m^{13}\sqrt{\xi_m}\, A\,e^{o(1)(x^2+y^2+M_W^2)}.
\]
For a positive gain, \eqref{eq:exactHlower} gives the same
bound on $x-y$ with $m^{44}$ in place of $m^{13}$.
On $l\le\max(|x|,|y|)<l+1$ for integers $l\ge0$, the
enlarged conditional density is at most
$C\exp(-l^2/5+O(\theta)M_W^2)$. Integrate first over $y$
using the bound on the width, then over $|x|\le l+1$.
The integral is at most
\[
       C m^{58}\xi_m A^2\exp\{-l^2/6+o(1)M_W^2\}.
\]
Now sum over $l$ and pairs. The exceptional $W$ contribution
is negligible by H\"older, since the moments of $A$ are
$O_p(m)$ in $L^p$ and
$\E e^{o(1)M_W^2}\le m^{1+o(1)}$ by a union bound.
The range $l\ge200d-1$ has a summable tail of the required size.
On typical $W$ the independent probability that a different
coordinate lies outside $[-200d,200d]$ is below $m^{-4000}$
by a union bound. For a low maximum retain the probability
that all but the two specified coordinates fall below
$d-3\ell/d$, smaller than every fixed inverse power on the
typical set by \eqref{eq:exacttyp}, also at the enlarged variance.
These probabilities multiply the same two-coordinate integral.
This proves the bound on all discarded terms, and establishes
\eqref{eq:exactupper} without any lower bound on a positive
$\xi_m$.

\begin{proof}[Proof of Theorem~\ref{thm:exactzero}]
When $\xi_m>0$ insert \eqref{eq:exactupper} and
\eqref{eq:exacttangentvalue} in \eqref{eq:exactpay}, then
use \eqref{eq:exactpairs}. This gives
\begin{align}
 \frac{S_r(f)-s_m}{mJ}+(1-o(1))\bar e
 &\le -2\sum_e\{\mathcal G(D_e)-\mathcal D(D_e)\}
                             +O(m^{-2-1/16}\mathcal E) .
                                                  \label{eq:exactresult}
\end{align}
By \eqref{eq:fineGdom} the sum dominates $c r\mathcal E/m^2$,
since $|D_e|\le1$ and $\theta d^4\to\infty$. As
$m^{-1/16}=o(r)$, nonnegative gain is impossible.
Thus $D=0$ and all $e_i=0$. The $u_i$ are orthonormal and
the two conditional lists agree in law. Injectivity of
$K_i$ gives $\widetilde f_i=g_i$. For this orthonormal list
$g_i$ is the conditional smoothing in $u_i^\perp$ of the
actual simplex indicator, with the $u_i$ coordinate fixed.
Injectivity of this smoothing gives equality of the input
rules. The common $e_0$ coordinate cancels and the original
directions have simplex Gram matrix. This proves the theorem.
\end{proof}

\section{The interval of simplex optimality}\label{sec:initialpart}
There are two ranges to join. At the scale of the predicted
transition, the count and the relative comparison give exact
optimality from below. At very small correlations, first moments
give the same conclusion. We close the interval between these
ranges before proving the ordering of the successive transitions.

\subsection{Eliminating exceptions below the transition scale}
\label{sec:lowerwindow}

We next connect the window $r\ell\asymp1$ to the explicit
interval in Theorem~\ref{thm:low}. When $r\ell\to0$, a higher
floor suffices to exclude exceptional cells without the covering
argument. The difficulty is uniformity as $r$ tends to zero.
If $rL$ stays bounded, the errors must retain a factor of $r$
and the convexity of the perturbed scores requires a separate
argument.

\begin{proposition}\label{prop:lowerpre}
Suppose $r\ell\to0$, $r\ge m^{-2}$ and $S_r(f)\ge s_m(r)$.
For the axes $v_i^0$ maximizing $\E f_i h(v_i^0\cdot X)$ one has
\begin{align}
 \max_i\frac{S_r(f_i-q(v_i^0\cdot X))}{rJ}
  &\lessapprox m^{-1/20},\qquad
 |\textstyle\sum_i v_i^0|^2+
          \sum_{i\ne j}(v_i^0\cdot v_j^0)^2\lessapprox m^{1-1/20}.
                                                    \label{eq:lowerpre}
\end{align}
The maximum of this list satisfies \eqref{eq:insidevoid}.
\end{proposition}

Use the notation of \eqref{eq:weakq} and take
\[
  t=10L,\qquad c=h(\zeta(t)),\qquad
  \tau=\begin{cases}
          \sqrt{r\ell},&rL\to\infty,\\
          100r\ell,&rL=O(1).
        \end{cases}
\]
It suffices to work along these two kinds of subsequences. In
both cases we have, by the proofs of
\eqref{eq:weakH0}--\eqref{eq:weakhzd} and \eqref{eq:weakbase},
\begin{equation}\label{eq:lowerfloor}
 \begin{gathered}
 u=1+O(r),\qquad c=1-(1+o(1))r\ell,\qquad
 A_c=O(r),\\
 E_c\le m^{-10},\qquad u-s_m/(mJ)=O(rm^{-1+o(1)}).
 \end{gathered}
\end{equation}
No estimate of $T_*$ is needed. For the last bound, when
$rL=O(1)$ subtract the value at $r=0$ before estimating the
error of replacing $B_r^{m-1}$ by $q q$. At zero the discrepancy
is $O(e^{-m})$. For $0\le r'\le r$ differentiate the difference
of the two integrals, including their common normalization.
On $mP(x),mP(y)\le 30L$ the derivative of the power costs
at most $m b_{r'}(x,y)\lessapprox m^{-1}$, and differentiation
of $d\gamma_{r'}/J_{r'}$ costs only polynomial factors in
$L,|x|,|y|$. On the complement the exponential tails suffice.
The other scalar estimates follow at the stated precision by
the same tilt argument as before. Errors $e^{-m}$ can be
absorbed since $r\ge m^{-2}$.

Call a cell exceptional in this section if
$\Delta_i=1-S_r(f_i)/J\ge\tau$. Let $p$ be their proportion.
On an exceptional choice use the constant $c$, requiring no
caps. For large indices
\begin{equation}\label{eq:lowerexception}
       2(c+A_c)-u-S_r(f_i)/J\ge\tau/2
                               \quad(i\text{ exceptional}).
\end{equation}
For ordinary cells
$D_i=S_r(f_i-q(v_i^0\cdot X))/J=O(\tau)$ by
Theorem~\ref{thm:weakprofile} and the initial argument of
Proposition~\ref{prop:weaktest}, using the scalar integral in
\eqref{eq:lowerfloor} for the pairing of $q$ with the half-space.
This comparison applies to fractional rules.

The two estimates we need from the coarse and refined comparisons
are, in the notation of those sections,
\begin{align}
 \frac{S_r(f)-s_m}{mJ}
        +\frac1{2m}\sum_{\mathcal O}D_i+\frac{p\tau}2
                  &\le r m^{-1+o(1)},                    \label{eq:lowerweak}\\
 \frac{S_r(f)-s_m}{mJ}
        +\frac{\bar e}2+\frac{\mathfrak r}2|V|^2+
         \mathcal A(C)+\frac{p\tau}2
                  &\le r m^{-1-1/20+o(1)} .              \label{eq:lowerfine}
\end{align}
In the second line $\bar e$ denotes the mean residual of
Section~\ref{sec:finetests}. We return to the convention of
\eqref{eq:exacterror} in Section~\ref{sec:lowerexact}.

\subsubsection{The regime $rL\to\infty$}

In this case $1/r=o(L)$, so all fixed powers of $1/r$ are
$m^{o(1)}$. Use $\theta=(\log(1/\tau))^{-1/2}$, for which
$\sqrt\tau/\theta\to0$ and $\theta\log(1/\tau)\to\infty$.
The tests of Section~\ref{sec:weaktesting} apply with
$a=A/r=o(L)$, $b_+=a+12\log(1/\bar D)$ and the present floor.
For clarity, the lower end has $q\le\exp(-\exp(A/(2r)))$
smaller than every inverse power of $m$ since $1/r\gg\ell$,
where here $1/(r\ell)\to\infty$. Also $H(-a)<c/8$ for large
fixed $A$. The jump is at $v=-O(\ell)$ and has height
$m^{-10}$. In the derivative and length estimates use
$rd^2\to\infty$. The discarded moment bound
$\bar D^{\theta/(8r)}$ pays for $e^{C_A/r}$ since
$\bar D=O(\tau)$ and $\theta\log(1/\tau)\to\infty$.
The exponential moment in \eqref{eq:weakremainder} uses only
$\sqrt\tau/\theta\to0$ and $\tau^{1/4}=o(\theta)$.
The remaining upper-tail estimates hold without change.
Thus \eqref{eq:weaktest} holds with error $O(m^{-2})$.
Use \eqref{eq:weakconditional}, \eqref{eq:lowerfloor} and
\eqref{eq:lowerexception} instead of the cap comparison in
\eqref{eq:weakbudget}. This gives \eqref{eq:lowerweak} and
retains the Jensen loss on $d\le x\le d+1/d$ as before.
That interval is above the floor by \eqref{eq:lowerfloor}.
It follows that \eqref{eq:finegram} and all estimates of
Lemma~\ref{lem:finetypical} hold on $\mathcal I$ with lower
endpoint $-A_{\rm cut}/r$ in $v$. The enlargement for auxiliary
scores is unnecessary.

In the proof of Proposition~\ref{prop:fineprices} all slopes
are now at least $c'rd$ in the original variable, so that
the inverse decrease in \eqref{eq:fineuniform} is only
$O(\ell/d)=o(d)$. All remaining estimates there apply as
stated, with no auxiliary axes. The residual tests of
Section~\ref{sec:finetests} use just the bounds verified for
Section~\ref{sec:weaktesting}. The common corrections obey
\eqref{eq:finexi} since $\mathcal I$ has its lower end at
$(1-o(1))d$ in the original variable. For the conditional floor
probability take $c'=c+r/L^2$ in the argument following
\eqref{eq:finebasegap}. Then $mP(h^{-1}(c'))=(10+o(1))L$,
and there are typically at most $m^{o(1)}$ axes with
perturbation larger than $r/(2L^2)$, by the same second
moment argument. For the maximum comparison in
Section~\ref{sec:fineindependent}, keep the same jump and
continuous remainder estimates, since the jump is even smaller,
$-a$ is below the floor and $m\varphi(z)\ge m^{-o(1)}$
on $|v|\le2a$. The exceptional axes contribute only the
floor. Insert \eqref{eq:lowerexception} in the subtraction
of the two bounds in Section~\ref{sec:finebudget}. This proves
\eqref{eq:lowerfine}. Factors $1/r$ are absorbed in
$m^{o(1)}$ here.

\subsubsection{The regime $rL=O(1)$}

In this range use $\theta=\ell^{-1/8}$ and measure all
score differences in units $r$. In the conditional maximum
inequalities subtract $h(d)$ from every score, including the
floor, and divide by $r$. The integrated functions $F_c$
transform by division by $r$ under this change of variable.
In \eqref{eq:weakconditional} the proof integrates only above
the floor and therefore also applies to the shifted scores
and floor even if negative. The assignment losses and the
Gram term scale in the same way. We check that each error retains its order in these rescaled
units.

Use the untruncated tests of Sections~\ref{sec:weaktesting} and
\ref{sec:finetests} on $|z|\le10d$, with continuous tangent
extensions at the two endpoints for the full score. For the
coarse comparison take the full score $h+b$ of
\eqref{eq:weaktestb}. For the refined comparison use
$h+b_i^e+b[R_i^+]$. As in \eqref{eq:finescores} use the
common test obtained by adding $b[\Pi_{\ge2}^U F]$ to $h$.
We will discard perturbations on exceptional transverse inputs
of probability smaller than every inverse power of $m$.
This discarding is made separately for each axis and only
using its transverse input. On a discarded input use the base
score. For the common test make its own discard. The probability
bounds below imply that this costs less than any fixed inverse
power in each pairing and in fixed moments, by Cauchy--Schwarz.
For example $|R_i|\le m q$, $f_i\le1$ and the kernels on
the indicated interval have polynomially bounded moments.
The test norms have the bounds below before discarding. The
endpoint extensions and omitted tails cost at most $m^{-30}$
in all the normalized integrals used here, by the scalar Gaussian
tail, \eqref{eq:weakvectors}, $r\ge m^{-2}$ and $|R_i|\le m$.
Only the portion
\[
                 -L^{0.85}\le v=d(z-d),\qquad z\le10d
\]
will enter the conditional upper comparison above the floor.

\subsubsection*{Size of the perturbations}
For the three components of the coarse or residual test write
$N=\sum_{j=0}^2\|V_j\|$, $M=\|V_2\|$, and let $D$ denote its
squared smoothed norm divided by $J$ (respectively $D_i,e_i$).
In the first comparison $D=O(r\ell)$. The same holds in the
second once \eqref{eq:lowerweak} and the Gram bound are available,
as verified below. We use
\begin{equation}\label{eq:lowerclip}
          N\le\sqrt r\,L^{1/10},\qquad M\le r L^{3/4}.
\end{equation}
These hold typically. For the first use \eqref{eq:weaktesthc}
at order $\lfloor\theta/r\rfloor$, since
$(\theta/r)\log L\gg L$ in the sense that the ratio tends
to infinity. When $r\ge L^{-1.3}$ the first bound also implies
the second. When $r<L^{-1.3}$ use \eqref{eq:weaktesthc}
at order $\lceil A L\rceil$ for arbitrary fixed $A$, since
$C r A L\sqrt{r\ell}/\theta=o(rL^{3/4})$.
For a fixed moment order $p$ the estimates, prior to discarding,
are
\[
   \|N\|_p\le C_p\sqrt D,\quad
   \|V_1\|_p\le C_p\sqrt{rD/\theta},\quad
   \|M\|_p\le C_p (r/\theta)\sqrt D .
\]
They follow from the same degree decomposition.

On $|z|\le10d$, $H(v)=h(z)$ is bounded above and below by
positive constants depending on the bound on $rL$,
$H'\asymp r$, $H''\asymp r^2$ and $|k^{(l)}(v)|\le C r^l$
for $l=0,1,2$, by the tilt calculation in
Section~\ref{sec:weakprice}. Here $k(v)=H'(v)/H'(0)$.
By \eqref{eq:weakvectors} the first and second derivative
bounds for $\psi_z$ in $v$ are now $C b_0$ and $C b_0^2$
with $b_0=r+\sqrt r/d$. The two subtractions in the raw
test give
\begin{equation}\label{eq:lowerraw}
          |b(v)|\le M+C b_0 |v| N,\qquad
          |b^{(l)}(v)|\le C b_0^l N,\quad l=1,2 .
\end{equation}
The bounds hold also for the residual test. By
\eqref{eq:lowerclip}, $b_0N=o(r)$, and
$b_0^2N=o(r^2)$ if $r\ge L^{-3/2}$. At fixed moment order
the supremum of the raw perturbation and its derivative in
$z$, divided by $r$, has norm
$\lessapprox\sqrt{D/r}$. This follows from \eqref{eq:lowerraw}
and $|v|=O(L)$. The same bound for the values at zero after
centering follows by integration. In particular a score above
$c$ requires $v\ge-L^{0.85}$ by \eqref{eq:lowerfloor} and
\eqref{eq:lowerclip}. Derivatives on the extended part obey
the same upper and lower slope bounds as at the endpoints.

\subsubsection*{Convexity at the smallest correlations}
For $r<L^{-3/2}$ we use positivity of the actual cell to
prove convexity. In fact the uncorrected score $h+b[f_i-q]$
in either comparison is
\begin{equation}\label{eq:loweractual}
                 T_r^z T_{r/\sqrt\theta}^Y f_i/s .
\end{equation}
This follows from the definition of $\mathcal B$ and the
semigroup identity, also in the refined comparison by adding
$R_i^+$ back. On the axis used here, $z/d\to1$ in probability
under $f_i\,d\gamma/\eps$, uniformly in the ordinary labels.
Indeed the pairing with $h$ is $1-O(r\ell)$ in normalized
units by the formula for $D_i$ and \eqref{eq:lowerfloor}.
The positive excess above $h(d)$ is $O(r)$ by the density
on the upper tail and \eqref{eq:weakH1}. On $|z|\le10d$
the derivative in $v$ is at least $c'r$. Outside use the
Gaussian tails and monotonicity. Thus the relative mass below
$(1-\eta)d$ is $O_\eta(\ell/L)$ for each fixed $\eta>0$.

The first two derivatives in $z$ of \eqref{eq:loweractual},
divided respectively by $rd$ and $(rd)^2$, are $1+o(1)$
typically, uniformly for $|z|\le10d$. For the unconditioned
means differentiate the density $\varphi_\sigma(y-rz)$.
The two factors after division, apart from this density, are
\[
     \frac{y-rz}{d\sigma^2},\qquad
         \frac{(y-rz)^2-\sigma^2}{d^2\sigma^4}.
\]
They tend to one on the indicated cell law. On $|y|\le20d$
the density ratio to $\varphi(y)$ is $1+o(1)$ since $rL\to0$,
and $s/\eps\to1$. The rest is negligible. For the typical
assertion the transverse functions before the last smoothing
have absolute values bounded by $C\,\E_z f_i(z,Y)/\eps$
plus a negligible deterministic tail. For this majorant
smoothing by $1/\sqrt L$ gives bounded $L^2$ norm by
hypercontractivity and $0\le\E_z f_i\le1$. Thus at moment
order $p=\lceil A L\rceil$ the centered part after smoothing
by $r/\sqrt\theta$ has norm at most
$C r\sqrt{pL/\theta}=o(1)$, by separating degree zero and
using the hypercontractive last step. The same estimates
apply to one further $z$ derivative with at most a fixed
power of $L$ loss, or use a mesh of size $m^{-5}$ and the
deterministic polynomial derivative bound from the integral.
This proves the assertion. The constant and linear corrections
to \eqref{eq:loweractual} have second derivative in $v$ at
most $C r^2 N=o(r^2)$. Hence the full test is convex also in
this range.

\subsubsection*{Quadratic cost}
On the central range the proof of \eqref{eq:weakremainder}
now uses $M+C b_0|v|N$ in place of $M+C r|v|N$.
The slope is bounded below by $c r$ in $v$. The distance to
any crossed level is therefore at most
$C(M/r+(b_0/r)|v|N)$ and the coefficient of $|v|$ is
$o(1)$ on retained inputs. For the integral over $v$ this gives
the bound
\[
  C e^{CM/r}
       \left(M^2/r+(b_0^2/r)N^2\right)
                \int (1+|u'|^2)e^{-u'+|u'|/2}\,dq_c(u').
\]
As before the integral is bounded, with the jump at
$mP(z)=10L$. For every fixed $C$, the exponential factor has
bounded second moment. Up to order $\lfloor\theta/r\rfloor$
use $\sqrt D/\theta=o(1)$ and \eqref{eq:weaktesthc}, and
above that order use $M\le r L^{3/4}=o(\theta)$.
The expectation of this display is $o(D)$ since
$r/\theta^2+b_0^2/r=o(1)$. The calculation applies over the
whole range needed here. For $|z|\le 8d$ all crossed levels
are inside $|z|\le10d$, by the distance bound. Larger
coordinates have negligible tail at the stated precision.
Use $\max(c,H+b)$ in the actual reward if needed, or pay
$H+b$ itself in the coarse comparison since $F_c$ vanishes
below $c$. The first variations differ from the pairing with
$q$ only on its lower tail of normalized mass $m^{-10}$
and by the negligible endpoint errors. The constant and
linear subtractions in the coarse pairing are justified
exactly as in \eqref{eq:weaktestb}. Consequently
\eqref{eq:weakconditional} in the shifted units, followed by
\eqref{eq:lowerfloor} and \eqref{eq:lowerexception}, gives
\eqref{eq:lowerweak}. Here the coarse choice can always be
made on the original label, without switching to the floor,
as required by the conditional mass hypothesis.

\subsubsection*{The correction at the scale of one cell}
We verify the rest of \eqref{eq:lowerfine} in the same units.
Retaining the Jensen loss as in \eqref{eq:finegram} gives
\[
    p+\frac1m\sum_{\mathcal O}D_i/r\lessapprox m^{-1},
      \qquad |V|^2+\operatorname{tr} C^2\lessapprox m .
\]
In that argument the derivative in $v$ after scaling is
bounded below by a positive constant on $[0,1]$, and the
mean slack is $\lessapprox m^{-1}$ in the shifted units.
All conditional tail and derivative estimates in
Lemma~\ref{lem:finetypical} hold for $v\ge-L^{0.85}$ up to
$z=10d$, because the lower endpoint in $z$ is still
$(1-o(1))d$. This is the only interval needed for probability
estimates on individual upper tails.

For $R_i^+$ in \eqref{eq:fineF} we have
$\mathcal N(R_i^+)^2\lessapprox r^2/m$. Indeed its transverse
degrees are at least two, so use Lemma~\ref{lem:fineF} at
a parameter tending to zero slowly, say $\ell^{-1/16}$,
then pay a factor $\lessapprox r$ in norm by the remaining
smoothing. The same argument at $r^2/\theta$ gives
\eqref{eq:finexi} for the common and projected perturbations
\emph{divided by $r$}, also for their derivatives through
order two in $z$. More precisely their first two derivatives
in $v$ before division are bounded typically by
$m^{-1/2+o(1)} r^2 b_0^l$ at derivative order $l=1,2$.
The $\mathcal B$ integral here uses the same bounded vector
moments as in \eqref{eq:fineqvec}. The tails outside the
working interval are negligible because $q$ is smaller than
every inverse power at the lower end and the scalar Gaussian
tails at $10d$ absorb the polynomial factors.
Thus $e_i=O(r\ell)$, $\bar e/r\lessapprox m^{-1}$ and
\eqref{eq:fineeta} holds for the divided perturbation with
$\sqrt{e_i/r}$ on its right. The full and common scores
therefore satisfy the slope and convexity assumptions used
above, including when $r<L^{-3/2}$. In using the common and
individual clippings, take the intersection of the required
good events for each individual axis before discarding either
of its two contributions. This preserves the identity with
\eqref{eq:loweractual}. None of these transverse restrictions
uses the scalar coordinate of its axis.

The actual pairing \eqref{eq:finepay} now has errors
$o(\bar e)+o(\mathfrak r|V|^2)+O(rm^{-2})$. In the untruncated
pairing the cancellations are identical, using
$\|\psi_d-\mathcal B q'/\langle\psi_d,\mathcal B q'\rangle\|
=O(r+\sqrt r/d)$ as in \eqref{eq:exactk}.
For this use of \eqref{eq:exactk} only the vector estimate
is needed. It follows from \eqref{eq:weakvectors} and the same
integral even for $rL=O(1)$. The endpoint and discarded-input
errors have already been bounded, and taking the maximum with
the floor only increases the actual reward. In particular no
lower-tail estimate loses a factor $1/r$.

For the hypotheses of Proposition~\ref{prop:fineprices}
all slopes after division are between $c'd$ and $C'd$,
where the constants may depend on the bound on $rL$.
The envelope $B_i$ of Section~\ref{sec:fineprices} in the
shifted units satisfies $\E\sum B_i^2\lessapprox1$, also with
the corresponding high moment estimates by Minkowski and
the preceding bounds. The unperturbed comparison
\eqref{eq:finebasegap} now has right side $r m^{-1+o(1)}$
by \eqref{eq:lowerweak}, \eqref{eq:lowerfloor} and the scalar
comparison in shifted units. For this last claim use the
identity for $D_i$ and $S_r(f_i)\le J$ on the exceptional
labels. The missing terms are bounded by $O(p r\ell)$ since
$u=1+O(r)$ and $c=1-O(r\ell)$. As before take
$c'=c+r/L^2$ and use the high moments for perturbations above
$r/(2L^2)$. This bounds the conditional mass of changes to
the floor as required. The conditional independent maximum
and the actual reward are within the required one-sided
tolerance $\lessapprox m^{-1}$ in shifted units, by the
pairing just proved and the maximum estimate verified below.
Thus \eqref{eq:fineprice} applies with the same exponents in
these units.

For clarity, in the independent expansion \eqref{eq:fineM0}
all integrated density errors contain $h'$ and hence a factor
$r$. In \eqref{eq:fineM1} use the perturbations divided by
$r$ and the shifted scores. The integrated error of
\eqref{eq:fineprod}, the changes of the lower endpoint and
the passage from \eqref{eq:fineL0} to $\mathcal L$ use only
the stated envelope norms, the lower slope bound and the
conditional probability estimates above the floor. They
therefore give the same powers of $m$ after division. For
the continuous quadratic remainder use the calculation after
\eqref{eq:loweractual}, with the jump omitted. The measure
of the derivative pulled back by the common score is bounded
by $C\,dq$ on $-L^{0.85}\le v\le L^{0.85}$, using the relative
sum-of-densities estimate of \eqref{eq:exacttyp}, whose proof
works on this range by the same clipping, since the raw
coordinate is $(1+o(1))d$. The product differs from $q$ by
a factor $1+o(1)$ there. A doubled perturbation has the same
lower cutoff for exceeding the floor. On $v>L^{0.85}$ the
part up to $10d$ in $z$ contributes $o(e_i/r)$ in shifted
units. The derivative of the continuous part as a function of
the shifted score is bounded there by $C$ for levels above
the base value at $d$, and the squared perturbation in these
units has expectation at most a polynomial in $L$ times
$e_i/r$ by \eqref{eq:lowerraw}. Integrate $Ce^{-v}\,dv$,
using independence of the transverse test and the scalar
density as for \eqref{eq:weakremainder}. The jump contribution
uses the stronger factor $m^{-10+o(1)}$. The contribution from
the projected minus common perturbation still has the bound
$m^{-3/2+o(1)}$ in shifted units. This proves the independent
comparison with $o(\bar e/r)$ and the same additive tolerance
in those units.

Finally, $\mathfrak r\sim rd^2/m^2$, the comparison
\eqref{eq:fineGdom} and the error in \eqref{eq:fineRenergy}
divided by $r$ hold throughout. Indeed the bound on $\mathcal D''$
is now $\lessapprox r^2 m^{-2}$ by the two derivatives of
the pair covariance $ra$, and the proof of the signed
comparison only uses $r/\theta\to0$ and $\theta d^2\to\infty$.
For \eqref{eq:finesimplex} the error is $O(rm^{-2+o(1)})$
by subtracting at zero as in \eqref{eq:lowerfloor}. In detail,
the differentiated logarithm expansion of $B_{r'}^{m-1}$
uses $\partial_{r'}B_{r'}=b_{r'}\lessapprox m^{-2}$
on the retained tail square, so the discarded terms after
differentiation are still $\lessapprox m^{-2}$ relative to
$q(x)q(y)$. The integrated difference at zero is $O(e^{-m})$,
and outside the square and for the density derivative use
the same derivative bounds as in \eqref{eq:lowerfloor}.
All remaining terms in the subtraction of
Section~\ref{sec:finebudget} are either exact cancellations
or include this factor of $r$. Keeping \eqref{eq:lowerexception}
on the exceptional choices proves \eqref{eq:lowerfine}.

\begin{proof}[Conclusion of Proposition~\ref{prop:lowerpre}]
Equation~\eqref{eq:lowerfine} forces $p=0$ since $p$ is a
multiple of $1/m$ and $\tau\ge r$. It bounds the sum of
the residual energies divided by $r$ by $m^{-1/20+o(1)}$.
The profile energies are at most $rm^{-1+o(1)}$ individually,
by the extra smoothing above when necessary. Now
\eqref{eq:fineGdom} and the bound on $\mathfrak r$ give
\eqref{eq:lowerpre}.

For \eqref{eq:insidevoid} the only role of the lower bound
on $r\ell$ was to obtain \eqref{eq:insideparallel}. Here
\eqref{eq:lowerpre} already bounds the number of axes with a
neighbor of correlation $>9/10$ by $m^{0.95+o(1)}$, by summing
squares. Their relative contribution $m^{-1/20+o(1)}$ is
sufficient in \eqref{eq:insidehaz} since $1/22<1/20$.
The remaining face and tail estimates use just the Gram
bounds. This completes the proof.
\end{proof}

\subsection{Exact optimality below the transition scale}
\label{sec:lowerexact}

\begin{theorem}\label{thm:lowerexact}
Let $m\to\infty$ and $0<r<1$ with $r\ell\to0$. For all
sufficiently large indices, every balanced rule satisfying
$S_r(f)\ge s_m(r)$ is a regular simplex up to null sets.
In particular, $S_r(f)<s_m(r)$ in dimensions below $m-1$.
\end{theorem}

\begin{proof}
Theorem~\ref{thm:low} covers $r<m^{-2}$ for all large $m$.
For $r\ge m^{-2}$ we apply Proposition~\ref{prop:lowerpre} and
consider separately the subsequences $rL\to\infty$ and $rL=O(1)$.

When $rL\to\infty$, the proof of Theorem~\ref{thm:exactzero}
applies directly. Indeed the input estimates in the first display of the proof of
Lemma~\ref{lem:exactalign} and the maximum bound are supplied
by Proposition~\ref{prop:lowerpre}. We still have $1/r=m^{o(1)}$,
$\theta=(\log(1/\tau))^{-1/2}$, $r/\theta^2\to0$, and
$r\ell=O(1)$. On the working interval in
Section~\ref{sec:exactprices} all lower derivative bounds
continue to hold. The separation of the two lower levels there
is at least $c r\ell$, which dominates the polynomially small
perturbations. Estimate \eqref{eq:exactsquare} uses the change
of quantile and no lower bound on $r\ell$. All discarded
powers and the final absorption therefore hold as stated.

Suppose now $rL=O(1)$ and take $\theta=\ell^{-1/8}$. We
detail the relative comparison in the units of
Section~\ref{sec:lowerwindow}. In this proof, estimates for
different $r'$ between zero and $r$ keep $\theta$ and the
directions fixed.

\subsection*{Alignment and removal of the constant degree}
In Lemma~\ref{lem:exactalign} use the same criterion and
divide the nonconstant pairing by $r$. Directional derivatives
through order three of
$(T_{\sqrt r}q-\E q)/\sqrt{rJ}$ are $\lessapprox1$ by the
same tensor calculation. Indeed
$S_r(q)-(\E q)^2=O(rL J)$ by the nonconstant degrees and
hypercontractivity at a fixed multiple of $1/L$ above $r$.
Explicitly choose $r_1=C/L\ge r$ with $C$ fixed. The sum at
$r_1$ is at most $\eps^{2/(1+r_1)}=O_C(\eps^2)$ and the
positive degrees cost a further $r/r_1$ at $r$.
This applies also to $f_i$. The input error vector now has
norm $\lessapprox m^{-1/40}$ by \eqref{eq:lowerpre}, and
the spherical Hessian after division is asymptotic to $-d^2$
at the reference direction. Thus the same centering proof
gives \eqref{eq:exactalign}--\eqref{eq:exactmax} with the
individual bound in \eqref{eq:exactalign} divided by $r$.

Let $\Pi_0$ project onto constants in $z,w$, and put
\begin{align*}
 \delta_i^\circ&=\delta_i-\E\delta_i,\qquad
 e_i^\circ=\langle \delta_i^\circ,K_i\delta_i^\circ\rangle/(rJ),
 \quad \bar e^\circ=\frac1m\sum_i e_i^\circ,\quad
 \xi_m^\circ=\bar e^\circ+\mathcal E/m^2,\\
 S_0^\circ&=\frac1m+\sum_i\langle g_i,(K_i-\Pi_0)g_i\rangle
            = S_0-\sum_i(\E g_i-\eps)^2,\\
 \eta_i^\circ&=B_i-\mathbb E_i H-(\E g_i-\eps)/s .
\end{align*}
The identity for $S_0^\circ$ uses $\sum_i\E g_i=1$.
For any transverse tests $b_i(z,w)$ the exact identity is
\begin{equation}\label{eq:loweridentity}
 \mathcal R(H+\eta^\circ+b)
    =\frac{S_r(f)-S_0^\circ}{2mJ}
          -r\bar e^\circ/2-\mathcal C+\sum_i\langle\delta_i,b_i\rangle .
\end{equation}
Indeed $\E\delta_i=\eps-\E g_i$, so the price change cancels
the two half contributions of the squared mean error.
This subtraction prevents a constant term from being amplified
by division by $r$.

\subsection*{Pair and common-score estimates in these units}
The upper bound $e_i^\circ\le m^{-0.015}$ follows by applying
the estimate on $g_i-q$ in the proof of \eqref{eq:exactmeans}
at $r'=1/\ell$. The conditional rule $g_i$ does not involve
$r$ and the positive degrees of $K_i$ at $r$ are bounded by
$r/r'$ times their values at $r'$. The proof at $r'$ uses
only that $r'=o(1)$, $r'/\theta\to0$ and the Gram bounds.
Also $J_{r'}/J=m^{o(1)}$. Use the new alignment estimate
for the other factor.

In \eqref{eq:exactpairs} one may use $S_0^\circ$ on the
left with an error $O(r m^{-2-1/8}\mathcal E)$. To verify
this, start the calculation with $(S_0-s_m)/(m\eps^2)$
and subtract its value at zero, which is precisely
$\sum_i(\E g_i-\eps)^2/(m\eps^2)$. All the terms
\eqref{eq:exactgraph} and all the error estimates on a
single pair hold after one derivative in $r'$ with the
same exponents. In \eqref{eq:exactblocks} the new derivative
touches the cross block of the two lists or the density
of $z,z'$. Each new constraint costs $m^{-1+o(1)}$ as before,
including for an additional, summed index with the same name
in both lists. The density derivative costs a polynomial in
the two coordinates. The power and four-constraint expansions
in \eqref{eq:exactfour} retain their derivative bounds since
each differentiated simultaneous exceedance costs its two
densities and $\partial_{r'}B_{r'}=b_{r'}$. The implicit
constants are uniform because even with the extra derivative all
covariances have eigenvalues bounded below on these conditional
lists, and the low-tail argument applies to derivatives of
any fixed order. Thus the discarded errors vary by at most
$r m^{-2-1/4+o(1)}\mathcal E$ including the mixed-edge sums.
The retained terms vanish at zero, since $h'=0$ and
$K_0[x,y]=0$ there. Restore the factor $\eps^2/J$ to obtain
the claim. The averaging error in \eqref{eq:exactmeans} has
the additional factor $r$ directly from the displayed cross
covariance change in its proof. The mass and face estimates
are unchanged.

On $|z|\le Cd$, \eqref{eq:exactHtyp} becomes
\begin{align}
  |(H-h)/r|_{C^2}&\lessapprox m^{-1/2},\qquad
        |\eta_i^\circ/r|_{C^2}\lessapprox b_i^* .
                                                     \label{eq:lowereta}
\end{align}
For the first bound use $H=1$, $h=1-e^{-m}$ at zero
(the difference is negligible since $r\ge m^{-2}$) and differentiate in
$r'$ at fixed $\theta$. The relative sum estimates used in
\eqref{eq:exacttyp} apply to a derivative of the conditional
tails as well. Their unconditioned sums are constant in $r'$.
For example the centered sum has $L^p$ norm
$\lessapprox m^{1/2}P(y)$ by the proof of
Lemma~\ref{lem:finetypical}. After hypercontractivity the
corresponding tail is at smoothing parameter
$\sqrt{p-1}\,r'/\sqrt\theta$, and differentiating on its two
copies in the second moment gives a linear term in the Gram
entries and a remainder $O(m^{o(1)}P(y)^2)$ times their squares.
Here $\theta^{-1}=m^{o(1)}$. The same holds after one more
derivative, permitting integration to take suprema on
$0\le r'\le r$. Differentiating the $y$-product therefore
costs no change in the exponent of its deviation from $q$.
Also $|(\log J_{r'})'|=O(L)$, and the density and inverse
Mills factors have derivatives of polynomial cost in $L$ on
the retained square. This proves the first bound. For the
second, $\eta_i^\circ$ vanishes at zero. In the expansion of
\eqref{eq:exactB}--\eqref{eq:exacttilt} a derivative preserves
all the factors of $D_{ij}$ or $(D_{-i,-i})_{jl}$ in the
increments. A derivative of a base mean or covariance in a
probability derivative adds at most as many free indices as
new scalar constraints. In the first-order terms use
\eqref{eq:exactDU}--\eqref{eq:exactDUD} for the differentiated
vectors, by polarization for quadratic forms. The first
$W_i$ derivatives after clipping still have size
$m^{o(1)}P(y)$. These observations prove the second bound
by integration in $r'$. In these bounds the typical estimates
can be taken on one event, by the derivative estimates or
a polynomial mesh and the bounds on one more derivative.
All estimates of discarded tails here retain the Gram factor
as before.

For use without cutoffs, the global estimates
\eqref{eq:exactHlower}--\eqref{eq:exactHrough} apply to
$(H-1)/r$ and $\eta_i^\circ/r$, increasing the polynomial
powers if necessary. More explicitly an upper bound in
\eqref{eq:exactHrough} for the two quantities and the first
$z$ derivative of the former is
\[
   C m^{12}(1+|z|+M_W)^{12}
\]
with a further factor $\sqrt{\mathcal E}$ for the latter
quantity $\eta_i^\circ/r$. This follows from the same
mean value bound, differentiating once in $r'$. At most two
extra summation indices occur and the additional Gaussian
and tilt moments have order at most four. Alternatively on
$r\ge m^{-2}$ divide the original bound by $r$ and use
\eqref{eq:exactmass}. For $(H-1)/r$ the lower derivative
bound follows immediately from \eqref{eq:exactHlower}.
Finally \eqref{eq:exacttangentvalue} holds with the error
multiplied by $r$, since every term includes $H'$ or $h'$, with
their bounds after division supplied by \eqref{eq:lowereta}
and the derivative of the inverse Mills ratio in
\eqref{eq:exactcommon}. This division works also for each
of the fixed $W$ derivatives in \eqref{eq:exactGt}.

\subsection*{Transverse tests after removing constants}
Construct the tests of Section~\ref{sec:exacttests} from
$\delta_i^\circ$ and use \eqref{eq:loweridentity}.
The $V_i$ estimates use $r e_i^\circ$ in place of $e_i$.
The vector $V_i^0$ is now orthogonal to constants in the
scalar Hilbert space, since $\E\delta_i^\circ=0$, and
$\psi_d$ has nonconstant norm $O(\sqrt{rL})$ by the scalar
Mehler kernel. Thus
$|\langle\psi_d,V_i^0\rangle|\lessapprox r\sqrt{e_i^\circ}$.
The moment $L_i$ of \eqref{eq:exactL} is unchanged by the
constant and $|L_i|\le C\sqrt{\theta e_i^\circ}$.
In the estimate for the last transverse direction we use
\[
   \eps^{-1}|\E[\delta_i(k'-zk)]|
       \lessapprox\sqrt{e_i^\circ}+|m\E g_i-1| .
\]
Indeed the norm of the scalar test vector for $zk$ is
$\lessapprox r^{-1/2}$. Multiply the Hermite representation
of $k$ by $z$, which shifts degree by one with coefficients
$\sqrt l,\sqrt{l+1}$. More explicitly, the defining coefficients
of $b_*$ have the weights $r^{l/2}$ times the Hermite
coefficients of $q'$ divided by
$\sqrt{C_d}\,T_r q'(d)/C_d$. Their squared norms with weight
$(1+l)^2$ are $\lessapprox1$ by splitting at $20L$ as in
Lemma~\ref{lem:exactalign} and using $\|q'\|_2\le m$ and
$\langle\psi_d,\mathcal B q'\rangle\asymp d$.
The shifted coefficients give the stated bound, and $k'$
has the smaller factor $\sqrt r$ in place of $1/\sqrt r$.
The omitted mean uses $\E(k'-zk)=0$.
It follows that \eqref{eq:exactlinear} holds with
$\xi_m^\circ$ in place of $\xi_m$, and
$|\lambda_*|^2\le C\theta\bar e^\circ+
m^{-1/2+o(1)}\xi_m^\circ$ by the same proof.

The test $K_i\delta_i^\circ/s$ pairs to $r\bar e^\circ$ in
\eqref{eq:loweridentity}. The constant correction has the new
factor $r$ just proved, and the changes in the linear moment
cost that factor by $K_0\rho=O(r/\theta)$ and the preceding
estimates. In particular \eqref{eq:exactpay} holds with
$S_0^\circ$, $r\bar e^\circ$ and an error
$O(r m^{-2-1/8}\mathcal E)$. Use $H_*$ and $l_i^*$ with the
new tests and $\eta_i^\circ$. The typical estimates
\eqref{eq:exacttestsize} apply to the perturbations divided
by $r$, with $e_i^\circ,\xi_m^\circ$. Indeed in
$\psi_z-\psi_d$ the bound is $C(r+\sqrt r/d)|v|$
on $|z|\le200d$. Its first two derivatives in $v$ are
$O(b_0),O(b_0^2)$ as in \eqref{eq:lowerraw}.
For the higher degrees use \eqref{eq:exactV}. The proof of
\eqref{eq:exactcentral} gives, for the divided perturbations,
\[
 \frac1m\sum_i\E[\ind_{\mathcal T}|l_i^*(z,W)/r|^2]
   \le o(1)(1+v^2)\bar e^\circ+m^{-5/2+o(1)}\mathcal E,
\]
since $b_0^2/r=o(1)$ and $\rho^2/r=o(1)$.
The global estimate \eqref{eq:exactglobal} for the divided
perturbations holds with $m^{20}$ in place of $m^{12}$
even by using $r\ge m^{-2}$.

\subsection*{Verification of convexity and conclusion}
The first and second derivatives of $H$ in $z$ are
$(1+o(1))h'$ and $(1+o(1))h''$ typically on $|z|\le200d$.
For the second derivative observe in \eqref{eq:exactcommon}
that both differentiations on the ratio supply a factor $r$,
so the original product approximation has error
$\lessapprox r^2m^{-1/2}$ there, also for $h''$.
For $\mathbb E_iH$ the same assertion holds. The shifted
$W_i$ only changes the arguments of the product by
$r(u_i\cdot u_l)$ per derivative. On the high range in $y$
these extra terms are at most
$r^j m^{o(1)}((1+t_i)/m+(1+t_i)^2/m^2)$ at orders $j=1,2$,
by \eqref{eq:exactrows} and the individual density bound.
For averaging over $W_i$ use \eqref{eq:exacttilt} with
$|\xi|\le C'd$ and then its tail bounds. Thus the difference
$H-\mathbb E_iH$ has second $z$ derivative $o((rd)^2)$.

If $r\ge L^{-3/2}$, the second derivatives of the residual
tests are negligible by the same $b_0^2 N=o(r^2)$ estimate
as in \eqref{eq:lowerraw}. In this case
$\eta_i^\circ$ has second derivative $\lessapprox r b_i^*$
by \eqref{eq:lowereta}, which is also negligible. If
$r<L^{-3/2}$, before the constant and linear corrections,
the full score equals \eqref{eq:loweractual} plus
$H-\mathbb E_iH$ and constants in $z$, since
$K_i\widetilde f_i=T_r^z T_{r/\sqrt\theta}^Y f_i$.
The concentration used for \eqref{eq:loweractual} still holds
for the centered raw directions by \eqref{eq:lowerpre}
and \eqref{eq:exactalign}. The original projection was
concentrated under each cell as proved above, and the new
projection differs by $o(1/d)$ outside a set of probability
smaller than every inverse power. The derivative estimates
there work on $|z|\le200d$ by increasing the fixed tail
cutoff. The corrections proportional to $k$ have coefficient
$o(1)$ typically. This proves convexity in both ranges,
including for the common system.

We can now apply Sections~\ref{sec:exactprices} and
\ref{sec:exactend} with scores $(Q_i-1)/r$,
common score $(H-1)/r$ and error $\xi_m^\circ$.
The working derivatives are between $cd$ and $Cd$ and the
separation of the two lower levels is at least $c\ell$ in
these units. The proof of \eqref{eq:exactsquare} uses only
the slope bounds. In \eqref{eq:exactrewards} and
\eqref{eq:exacttie} use the displayed divided second-moment
bound and $Cd$ in place of a constant times $rd$ in the
slope comparisons. The small-error likelihood calculation
still applies for $\xi_m^\circ<m^{-400}$. The cubic terms
are bounded by $m^{25}\mathcal E^{3/2}$, the quadratic
perturbation remainder by
$m^{30}\sqrt{\xi_m^\circ}\mathcal E$, and the global
two-coordinate bound by
$m^{85}\xi_m^\circ A^2\exp(-l^2/6+o(1)M_W^2)$ prior to
summing. These follow from the global powers above and are
absorbed by the same cutoffs. We obtain \eqref{eq:exactresult}
in the divided units, with $\bar e^\circ$ and
$(\mathcal G-\mathcal D)/r$ and the same angular error.
Thus $D=0$ and $\bar e^\circ=0$. Now $\E g_i=\eps$ exactly,
so all the omitted means vanish. Injectivity gives the
simplex as in Theorem~\ref{thm:exactzero}.
\end{proof}

\subsection{The first transition and a growing sequence of crossings}
\label{sec:firstphase}

We can now locate the first loss of global optimality of the
simplex without a symmetry assumption. The count comparison
identifies the change from zero to one exceptional label, and
the rigidity theorems identify the rules on its lower side.
Theorem~\ref{thm:firstbranch} will identify the competing
maximizer and strengthen \eqref{eq:firstcompare} to equality.

\begin{theorem}[The initial interval]\label{thm:firstphase}
For all sufficiently large $m$ there is a number $r_0(m)$
with the following properties.
\begin{enumerate}
\item If $0<r<r_0(m)$, the only maximizers are regular simplices.
At $r=r_0(m)$ the simplex and a global maximizer with exactly
one exceptional label coexist. Every nonsimplex maximizer
there has this count.
\item For each $\eta>0$ and all sufficiently large $m$ depending
on $\eta$, one has $B_m(r)>s_m(r)$ throughout
$r_0(m)<r\le 1-\eta$.
\item With $r_c=r_c(m-1)$ as in Theorem~\ref{thm:onephase},
\begin{align}
 0\le r_c-r_0 &= O_N(L^{-N}) \quad\text{for every fixed }N>0,
                                                   \label{eq:firstcompare}\\
 r_0&=\frac{\log2}{\ell}
       +\frac{\log2\,(\log2+2-\gamma_{\rm E})}{\ell^2}
       +O(\ell^{-3}).                             \label{eq:firsttwo}
\end{align}
The slope jump and the separation in Theorem~\ref{thm:finejumps}
hold at $r_0$. In particular $B_m'(r_0-)=s_m'(r_0)$.
\end{enumerate}
Here the optimum is over all finite dimensions, or equivalently
in any dimension at least $m-1$. A rule of lower dimension tying
the optimum is interpreted by adding unused coordinates.
\end{theorem}

\begin{proof}
Let $r_0$ be the crossing for $j=0$ in
Theorem~\ref{thm:finejumps}. The maximizers with no exceptional
labels at this crossing are simplices by
Theorem~\ref{thm:exactzero}, since $T_*/L\to1$ there.
The same theorem applies on the lower side whenever
\eqref{eq:weakpricewindow} holds and $\lambda_m\to-\infty$,
by Theorem~\ref{thm:finesteps}. For bounded $\lambda_m$ use
\eqref{eq:finephysical}, the count statement of that theorem
and the local statement at the change. If $\lambda_m\to+\infty$
we have strict improvement. To check the ordering in $r$, observe that throughout this
window $\lambda_m\to\pm\infty$ forces $W_1/a_m\to\pm\infty$, by the monotonicity bound for
$c+A_c$, \eqref{eq:weakhzd} and $mE_{c_1}=O(a_m)$.
Use \eqref{eq:fineanchor} and \eqref{eq:oneprime} to compare
with $r_c$. This proves both assertions within each fixed
positive window for $r\ell$ containing $\log 2$ in its interior.

Below that scale apply Theorem~\ref{thm:lowerexact}.
If $r\to0$ but $r\ell\to\infty$, the ordinary part of
$A_{m-1,1}$ already gives strict improvement. Indeed the
undifferentiated integral calculation in Lemma~\ref{lem:oneslope}
applies without the box probability term, since $r=o(1)$ suffices
for the two replacements, the error bound for $F_k$ and the
gamma integrals there. The normalized gain of the ordinary
part tends to one, since $\beta\ell\to\infty$.
If $r$ stays in a compact subinterval of $(0,1)$, use
Theorem~\ref{thm:one} with its uniform estimates in
Section~\ref{sec:maxima}. These cases exhaust subsequences
with $r\le1-\eta$. The equivariant problem gives $r_0\le r_c$.
At $r_c$ one has $W_1=O_\infty(L^{-1})$ by \eqref{eq:fineanchor}, and
the same estimate holds at $r_0$ by \eqref{eq:fineequal}.
Use \eqref{eq:finespaced} to get \eqref{eq:firstcompare},
and then \eqref{eq:onerc}.
\end{proof}

The same comparison resolves a growing number of successive
crossings. The key point is that the discrete second differences
of $W_j$ remain larger than the approximation error uniformly
over the range of counts in the next theorem.

\begin{theorem}[Successive crossings]\label{thm:manysteps}
There is an absolute $a_0>0$ such that for all sufficiently
large $m$ the successive changes $r_0,\ldots,r_{N_m}$, where
$N_m=\lfloor m^{a_0/\ell}\rfloor$, are strictly
ordered. There are precisely the two counts $j,j+1$ at $r_j$,
and the sole count between $r_{j-1}$ and $r_j$ is $j$.
The separation and the jump in \eqref{eq:finejumpD} are uniform
in this range. Here $r_j$ is within $O(m^{-20a_0/\ell})$ of
the unique nearby root of $W_{j+1}-W_j$.
For $1\le j\le N_m$,
\begin{equation}\label{eq:firstspacing}
 r_j-r_{j-1}
       =(1+o(1))\frac{\log2}{L\ell^2}
                          (\Lambda_j-\Lambda_{j-1}).
\end{equation}
\end{theorem}

\begin{proof}
Put $a_0=\chi\log 2$ and take the connected interval
\[
       -1\le y=\frac{(r-r_c)L\ell^2}{\log2}
                       \le 2a_0 L/\ell .
\]
Throughout, $r\ell\to\log2$. We first check that
\eqref{eq:finefast} holds. By \eqref{eq:fineanchor} and
\eqref{eq:oneprime}, $W_1/a_m=(1+o(1))y+o(1)$ uniformly,
so $W_1=O(r^2)$. Since $mE_{c_1}=O(a_m)$ and
$(c+A_c)'\ge1-1/e$, we get $|c_1-c_*|=O(r^2)$.
Integrating \eqref{eq:weakhzd} gives $|\log(T_*/L)|=O(r)$.
On this shorter range $2(c_*-c_1)=(1+o(1))a_m(L-T_*)$,
and the change in $A_c$ has size at most $m^{-1+o(1)}$.
Consequently $|L-T_*|\le(1+o(1))|y|+O(1)$.
This proves \eqref{eq:finefast}, so \eqref{eq:fineequal} holds.
All active counts are at most $m^{7\chi r}$.

Extend $W_x$ to positive real arguments $1\le x\le m^{8\chi r}$
by \eqref{eq:fineinteger}, with $t=L-\log x$ and $c=h(\zeta(t))$.
Then $Q(c)=x/m$ and
\[
  \partial_x W_x=u-2(c+A_c)+2(x^2/m)t\,\partial_x c,\qquad
  \partial_x^2 W_x=-(1+o(1))\frac{\beta}{L x}.
\]
Indeed $\partial_x c=(1+o(1))\beta/(2Lx)$ by
\eqref{eq:weakhzd} and $h(\zeta(L))\to1/2$.
The second derivative of $c$ is $O(L^2/x^2)$ by the same
hazard bounds and \eqref{eq:weakH2}. All errors are uniform.
Integration with the triangular weight on $[j-1,j+1]$
gives, writing $d_j=W_{j+1}-W_j$,
\[
   d_{j-1}-d_j=(1+o(1))(\beta/L)(\Lambda_j-\Lambda_{j-1})
          \quad(1\le j\le m^{7\chi r}).
\]
For $j=1$ this follows directly by subtracting $W_2$ from
$2W_1$, using $mE_{c_j}=j(1+o(1))\beta/(2L)$
for $j=1,2$, and integrating $\partial_x c$.
In particular the gaps are at least $m^{-8\chi r}$ because
$\Lambda_j-\Lambda_{j-1}\asymp 1/j$.

Now $d_0(r_c)=O(m^{-c_6 r_c})$ and $d_j'=(1+o(1))\ell$
by \eqref{eq:finespaced}. Summing the gap formula gives
$d_j=d_0-(1+o(1))a_m\Lambda_j$ for $j\ge1$.
Since $\Lambda_j\le a_0 L/\ell+O(1)$ for $j\le N_m$,
all the stated scalar roots exist in the interior, are ordered
and have successive differences as in \eqref{eq:firstspacing}
by the mean value theorem. For every count in the comparison
Lemma~\ref{lem:finelower} and the simplex give a lower bound
$W_j-m^{-1+o(1)}$ in normalized units. Place intervals of radius
$m^{-20a_0/\ell}$ about the listed roots. They are disjoint,
and $\ell$ times this radius dominates the error in
\eqref{eq:fineequal}, since $\chi r\sim a_0/\ell$.
Inside each interval only the two neighboring counts can occur,
by the lower bound on the gaps of the successive differences.
Between the intervals, and to the left of the first within our
window, only the maximizing count of the scalar comparison can occur. Indeed the signs of the two adjacent differences,
or one at count zero, hold with margins larger than the
two errors, and all more distant differences have the same
sign on their respective sides. This reasoning also controls
all larger active counts up to $m^{7\chi r}$ at the last
interval. The compactness and strict ordering
argument of Theorem~\ref{thm:finejumps} applies at every root.
It gives a unique actual change in each neighborhood,
the stated precision, and the jump and separation uniformly.
\end{proof}

\chapterhead{VI}{The geometry of the exceptional cells}

\section{A second simplex inside the exceptional event}\label{sec:insidepart}
Fix a positive count $j$ at a maximizer. In the full partition the
exceptional group has small mass. Conditional on entering that
group, the choice of label is again a Gaussian optimization problem.
This time the total mass available to the group can vary with
the observation. The ordinary competition determines its cost.

\begin{center}\small
\renewcommand{\arraystretch}{1.19}
\begin{tabular}{@{}ll@{}}
\hline
Section~\ref{sec:insidepart} & Inner problem for $j$ exceptional labels\\ \hline
$\eps=1/m,\ J=J_r(1/m)$ & Actual quota and its half-space bound\\
$a=\eps^2/J$ & Coefficient of the inner stability in \eqref{eq:insideproblem}\\
$H=P_0',\ W=\sum_{i\le j}w_i$ & Marginal cost and total mass in units of $\eps$\\
$V(Z)$ & Optimizing total mass at the inner simplex coordinates $Z$\\ \hline
Sections~\ref{sec:branchpart}--\ref{sec:endpart} & Exact comparison for $j=1$, $k=m-1$\\ \hline
$e=1/m,\ \epsilon_k=1/k$ & Actual quota and ordinary reference quota\\
$J=J_r(1/k),\ s=kJ$ & Bounds computed at the reference quota\\
$a=e/s,\ d=\tail^{-1}(1/k)$ & Relative mass and ordinary reference quantile\\
$y_*$ & Threshold of the constant score, $\Phi(y_*)^k=e$\\
\hline
\end{tabular}
\end{center}

The inner comparison is uniform in the window
$|\lambda_m|\le6\chi rL$ of \eqref{eq:finefast} as $m\to\infty$.
The error in the optimal value is $O(Jm^{-1/200})$ in
\eqref{eq:insidevalue}. For the exact identification, we restrict
to $|\lambda_m|\le C\ell$ with $C$ fixed. Now the error must
vanish with the deviation from $P_{D_*}$. In both comparisons
$L=\log m$ and $\ell=\log L$. The change of reference quota in
Section~\ref{sec:branchpart} affects the scores even though
$J_r(1/m)/J_r(1/k)\to1$.\par

\subsection{Uniform stability and changes of quota}\label{sec:innerstable}

To resolve the smaller cells we must use the original problem
again, with a new number of labels. An exact equality theorem
alone would give no control of the error from that substitution.
We give a quantitative version with a polynomial dependence on
the number of labels. It is useful also for rules with a small
imbalance.

For $j\ge2$ and any probability-simplex-valued rule $p$ write
\[
 \Delta(p)=s_j(r)-S_r(p),\qquad b=\E p-\mathbf1/j,\qquad
 \mathcal L(p,C)=\langle C-p,T_r C\rangle,\qquad
 \mathcal L(p)=\min_C\mathcal L(p,C),
\]
where $C$ ranges over all regular simplex rules in the given
space. If necessary first extend to dimension $j-1$ by unused
variables. All extrema over frames are attained by compactness
and continuity in measure. Use $c_j^0=\E\max_{i\le j}G_i/(j-1)$
for independent standard normals. In the next theorem $T_*(j,r)$
is defined by \eqref{eq:weakstar} with $j$ in place of $m$.

\begin{theorem}\label{thm:innerstable}
For an absolute constant $A$, put $P=(j/r)^A$.
Along sequences $r\to0$, the estimates below hold eventually
under any of the following conditions:
\begin{enumerate}
\item $j$ is fixed;
\item $j\to\infty$ and $r\log\log j\to0$;
\item $j\to\infty$, $r\log\log j$ stays in a compact subset
of $(0,\infty)$ and $\liminf T_*(j,r)/\log j>1$.
\end{enumerate}
At exact quotas,
\begin{equation}\label{eq:innerbalanced}
  \mathcal L(p)+\min_C S_r(p-C)\le P\Delta(p),\qquad
                        d(p)^2\le P\Delta(p).
\end{equation}
For arbitrary quotas,
\begin{equation}\label{eq:innerimbalance}
        \Delta(p)\ge P^{-1}\mathcal L(p)-P |b|^2 .
\end{equation}
In fact the two minima in \eqref{eq:innerbalanced} can be
taken in the same frame, by the exact identity
$S_r(p-C)=2\mathcal L(p,C)-\Delta(p)$.
\end{theorem}

\subsubsection{A fixed-count estimate with imperfect quotas}

For $j\ge2$ let $p$ be any probability-simplex-valued rule
with $j$ components, not necessarily balanced. In this subsection
$p$ denotes the whole rule. Let $b=\E p-\mathbf1/j$.
Choose the frame for $C$ by the polar decomposition of
$\E p(X)X^\top$ as in the proof of Theorem~\ref{thm:low}.
Represent $C$ using raw coordinates $G_i$ by adjoining a common
mean if necessary. Write $I=\argmax_i G_i$ and put
\[
       K=\E\sum_i p_i\min(D,G_I-G_i),\qquad
       e=\sum_{i\ne I}p_i ,
\]
where $D$ is a large fixed number depending only on $j$.
There are constants $c_*,C_*>0$ depending only on $j$ such
that for all sufficiently small $r>0$,
\begin{align}
  2\langle C-p,T_r C\rangle
       &\ge (2c_j^0-O_j(r))r K,\label{eq:insidefixedlin}\\
  S_r(p-C)&\le (2c_j^0-c_*)r K+C_*|b|^2,\qquad
                  S_{1/2}(e)\le C_* K .\label{eq:insidefixedquad}
\end{align}
For the linear bound use the exchange estimate
\eqref{eq:lowexchange}, integrating its derivative at zero
up to $r\min(D,G_I-G_i)$ with $j,D$ fixed. To see the bound
for $e$, sum over the finitely many transfers $i\to l$.
At gaps greater than one their squared $L^2$ mass is controlled
by $K$. At gaps at most one, condition on the coordinates
perpendicular to $(G_i-G_l)/\sqrt 2$. The square of the
line integral of the transfer is bounded by a constant times
its integral against the gap, by filling nearest zero first.
The one-dimensional Mehler kernel at $1/2$ is bounded on
the resulting compact square, and smoothing in the transverse
coordinates is a contraction. This proves $S_{1/2}(e)\le C_jK$,
and hence the analogous bound for $p-C$ componentwise.
In particular $(\E e)^2\le C_j K$ and degrees at least two
cost $O_j(r^2 K)$ for $p-C$ at correlation $r$.

For the first degree use the notation $B,H,h$ of the polar
argument of Theorem~\ref{thm:low}, with the present $j,c_j^0$
in place of $m,c$. Thus $h^2$ is the squared first-degree norm
of $p-C$. The weighted perimeter estimate gives
\[
   F(B)-c_j^0\operatorname{tr}B\le(1-\eta_j)h^2/2,
                     \qquad \eta_j>0.
\]
Indeed the same squared-distance proof applies with row norms
at most one, since $0\le p_i\le1$. For $j=2,3$ the identical
argument only requires $c_j^0>0$. An optimal centered price
vector $z$ satisfies $|z|\le C_j h$. For $h$ close to zero
the score matrix is nondegenerate on the zero-sum space, and
the mass map is smooth in the covariance and the price.
Its price derivative at the simplex is an invertible complete
graph Laplacian on that space, as follows by differentiating
on the positive-area faces. Thus this bound follows locally
from the inverse function theorem. Away from zero it follows
by coercivity and the bounded row norms.
Outside $G_I-G_l>D$ retain the original simplex decision in
the linear comparison against $BG+z$. If $\delta$ is the
probability of these omitted transfers, the error from $HG+z$
is at most $C_j h\delta^{3/4}$ by the fourth moment bound.
The lack of balance adds at most $C_j h|b|$ to the error.
We conclude, just as in the truncated comparison in
Theorem~\ref{thm:low},
\[
          (1+\eta_j)h^2\le 2c_j^0 K+
                             C_j h(\delta^{3/4}+|b|).
\]
Now $\delta\le K/D$ and $\delta\le1$. Absorb a small multiple
of $h^2$ and take $D$ sufficiently large. This gives
$h^2\le(2c_j^0-c_*') K+C_j|b|^2$ for some $c_*'>0$.
Adding degree zero and the higher degrees gives
\eqref{eq:insidefixedquad}. This derivation works for
all finite input dimensions after the indicated embedding.

\subsubsection{From the relative comparison to the energy distance}

We prove \eqref{eq:innerbalanced}. Temporarily write $m$ for
$j$. For any frame, if $I$ is its winning index, use
\[
 e=1-p_I,\qquad K_1=\E\sum_l p_l \min(1,G_I-G_l).
\]
There are absolute constants and a fixed exponent $B$ such that,
for $0<r\le 1/2$,
\begin{equation}\label{eq:innertame}
 (\E e)^2+S_{1/2}(e)\le C_0 m^B K_1,\qquad
       \mathcal L(p,C)\ge c r m^{-B}K_1 .
\end{equation}
Indeed the proof of the small-gap estimate in
\eqref{eq:insidefixedquad} loses at most a factor $m^2$
by the squared triangle inequality over transfers. For the
second bound use \eqref{eq:lowexchange}. A lower bound for
$b'(t)$ on $[0,1]$ there follows by integrating over
$[\sqrt{2\log m},\sqrt{2\log m}+1]$, at a loss of only a
power of $m$. In particular for $0<r\le1/2$ we also have
\begin{equation}\label{eq:innercoarseenergy}
 S_r(p-C)\le 4 S_{1/2}(e)\le (m/r)^{B'}\mathcal L(p,C)
\end{equation}
for an absolute $B'$, by positivity and the Hermite expansion.

For fixed $m$ and $b=0$, \eqref{eq:insidefixedlin} and
\eqref{eq:insidefixedquad} give $\Delta(p)\ge c_m r K$ in
the polar frame, and $S_r(p-C)\le C_m r K$.
These estimates suffice since $r\to0$. For $m\to\infty$ and
$r<m^{-2}$, the proof of Theorem~\ref{thm:low} gives
$\Delta(p)\ge rcK/(100m)$ and
$S_r(p-C)\le150 cK$ with the notation of that proof.
Thus both cases give \eqref{eq:innerbalanced} by the identity
in the theorem and \eqref{eq:innertame}.

Let $m\to\infty$ and $r\ge m^{-2}$ in cases 2 and 3.
We need only consider $\Delta(p)\le r m^{-30}$, since
$\mathcal L(p,C)\le1$. The preliminary comparisons in
the proofs of Theorems~\ref{thm:exactzero} and
\ref{thm:lowerexact} apply with this tolerance. Here are the
details of that use. In case 3 the relaxation is $o(Ja_m)$
in the notation of Section~\ref{sec:finesteps}; directly
in \eqref{eq:finecoarse} the extra error is
$O((r m^{-30}/J)T_*/\beta)=o(1)$ by \eqref{eq:weakT}.
Thus the number of exceptions is zero. In the first display
of the proof of Lemma~\ref{lem:exactalign} the estimates are
unchanged since the new error in \eqref{eq:finebudget} is
at most $r m^{-29}$. The estimate on parallel pairs in
Section~\ref{sec:insidevoid} uses only
\eqref{eq:finegram} and \eqref{eq:finebasegap} at this point.
In case 2 the same error $r m^{-29}$ in
\eqref{eq:lowerweak}--\eqref{eq:lowerfine} is absorbed by
their remainders. The preliminary use of
\eqref{eq:lowerweak} to obtain the Gram bound is unaffected
after division by $r$, and the proof of
Proposition~\ref{prop:lowerpre} gives the same conclusions.

Use the resulting axes, Gram error $\mathcal E$, and
$\widetilde p_i,g_i,K_i$ of \eqref{eq:exacterror} with $p$
in place of $f$. The estimates after alignment and before the
last sign comparison use only the preliminary bounds just
verified. By \eqref{eq:exactresult} and its divided version
at the end of Section~\ref{sec:lowerexact}, as $mJ\ge1/m$,
\begin{equation}\label{eq:innerrel}
  \mathcal E\le C_1 m^3\Delta(p)/r,\qquad
  \sum_i\langle \delta_i^\circ,K_i\delta_i^\circ\rangle
                  \le C_1\Delta(p),\qquad
  \delta_i^\circ=(\widetilde p_i-g_i)-\E(\widetilde p_i-g_i).
\end{equation}
Indeed when $rL\to\infty$ the inequality controls even the
uncentered errors, and when $rL=O(1)$ its left side contains
$r\bar e^\circ$. Both conclusions hold also at zero comparison
error, by the orthonormal case of the same proof. In particular
$\Delta(p)\ge0$ and $\sqrt{\mathcal E}=o(m^{-10})$.

We give the conversion of \eqref{eq:innerrel} to a single
frame. Let $F_i$ denote the indicator that $Z_i=u_i\cdot X$
is largest in the actual list and let $\widetilde F_i$ be its
conditional smoothing just like $\widetilde p_i$.
Given $Z_i=z,P_iW=w$, the other coordinates have means
$\sqrt\theta\, u_l\cdot w+D_{li}z$ and covariance
$(1-\theta)(I+D_{-i,-i}-D_{-i,i}D_{i,-i})$. For the
conditionally independent list defining $g_i$ the means are
$\sqrt\theta\,u_l\cdot w+\theta D_{li}z$ and the covariance is
$(1-\theta)(I+\theta D_{-i,i}D_{i,-i})$. This follows by
integrating $W_i$ of conditional mean $\sqrt\theta z$ and
variance $1-\theta$. For large indices all these covariances
have eigenvalues in $[1/2,2]$. Their squared total variation
distance, including the means, is at most
$C_2(1+z^2)\mathcal E$, by the normal relative entropy formula.
Hence $\|\widetilde F_i-g_i\|_2^2\le C_3\mathcal E$.

If $U$ is the matrix of rows $u_i$, replace it by
$U'=(I+D)^{-1/2}U$ and let $C$ be the corresponding regular
simplex. We have $\|U-U'\|_{\HH}^2\le C_4\mathcal E$,
and $D\mathbf1=0$ preserves the common coordinate so it
cancels from $C$. For the whole Gaussian list the same normal
comparison at correlation zero gives
$|\E F_i-1/m|^2\le C_5\mathcal E$.
Thus the means omitted from \eqref{eq:innerrel} cost at most
$C_6 m\mathcal E$ in total. By the conditional semigroup
identity of \eqref{eq:exactmodel} and contraction of $K_i$,
\[
           S_r(p-F)\le C_7(\Delta(p)+m\mathcal E).
\]
Finally compare the winners after smoothing by $T_{\sqrt r}$.
Given the input, the two conditional lists have means
$\sqrt r\,U X,\sqrt r\,U'X$ and covariances
$(1-r)(I+D),(1-r)I$. The expected squared total variation
distance is $O(\mathcal E)$ by the same calculation, so
$S_r(F-C)=O(\mathcal E)$. This proves
$S_r(p-C)\le C_8 m^4\Delta(p)/r$, and the identity for
$\mathcal L$ proves \eqref{eq:innerbalanced} using
\eqref{eq:innertame}. This use of smoothing preserves the
square of the angular change.

\subsubsection{Restoring the quotas on narrow strips}

Return to $j$ labels. In this paragraph $Q$ in inequalities
denotes a bound by a fixed power of $j/r$, which can increase
from line to line. Take the frame $C$ minimizing the loss and
write $l=\mathcal L(p)$. By \eqref{eq:innertame} and
\eqref{eq:innercoarseenergy}, $\E e\le Q\sqrt l$ and
$S_r(p-C)\le Q l$. We construct a balanced rule $q$ satisfying
\begin{equation}\label{eq:innerrepair}
 S_r(p-q)+|\Delta(q)-\Delta(p)|
                       \le Q(\sqrt l\,|b|+|b|^2).
\end{equation}
Write $b_+=\sum_i (b_i)_+\le\sqrt j |b|$. The case $b_+=0$
is immediate. For each ordered pair of distinct labels define
a strip where $i$ wins, $l'$ is second and
$0<G_i-G_{l'}<w$ with $0<w\le1$. These events involve only
score differences. They are disjoint and each has measure
at least $j^{-B_1}w$ for an absolute $B_1$. Indeed take the
second score in $[\sqrt{2\log j},\sqrt{2\log j}+1]$ and all
others apart from the first two below $\sqrt{2\log j}$.
Use
\[
                   w=2j^{B_1}(\E e+b_+).
\]
If $w>1$, move the required masses arbitrarily from the
surpluses to the deficits. Both terms of \eqref{eq:innerrepair}
are at most $C b_+$ by positivity, boundedness and
$\E\sum|p_i-q_i|=2b_+$, which suffices since
$1\le Q(\sqrt l+|b|)$.

Otherwise fix nonnegative flows $t_{il'}$ from surplus to
deficit labels, with row and column sums the respective
surpluses and deficits. In each strip the available $p_i$
mass is at least $j^{-B_1}w-\E e\ge j^{-B_1}w/2$.
Move a constant fraction of $p_i$ there, chosen to transfer
exactly $t_{il'}$. Its size is at most $2j^{B_1}t_{il'}/w$.
The squared $T_{\sqrt r}$ norm of a strip indicator is at
most $C w^2$ by the bivariate density bound for the gap
coordinate, since $r\le1/2$. The triangle inequality now gives
$S_r(p-q)\le Q |b|^2$. Moreover the difference of the two
simplex scores on the strip has absolute value at most $Cw$.
This follows by exchanging the two input scores and using the
Lipschitz bound for Gaussian smoothing at $r\le1/2$.
Thus $|\langle p-q,T_r C\rangle|\le Cwb_+$.
Expand the difference of the two energies about $C$, using
Cauchy--Schwarz on the pairing with $p-C$, to prove
\eqref{eq:innerrepair}.

Let $C'$ minimize the loss for $q$ and let $P_1$ be the
polynomial bound already obtained in \eqref{eq:innerbalanced}.
Then
\[
  2l\le\Delta(p)+S_r(p-C')
       \le\Delta(p)+2P_1\Delta(q)+2S_r(p-q).
\]
Substitute \eqref{eq:innerrepair}, divide by $1+2P_1$ and
absorb the term in $\sqrt l\,|b|$ by Young's inequality.
This proves \eqref{eq:innerimbalance}, with an absolute power
as asserted.
\qed

\subsection{An optimization problem for the exceptional labels}
\label{sec:insidereduce}

In the window \eqref{eq:finefast} put
\[
  R=m^{1/1000},\qquad a=\eps^2/J,\qquad
  H(x)=h(\zeta(L-\log x)),\quad
               P_0(v)=\int_0^v H(x)\,dx\quad(0\le v\le R).
\]
The letter $H$ is now a function of a mass measured in units of
one label. Use $H=0$ if $L-\log x>m$. For $1\le j\le m^{8\chi r}$
let
\begin{equation}\label{eq:insideproblem}
 \mathcal V_j=\sup\left\{
       a\sum_{i\le j}S_r(w_i)-2\E P_0(W):
       \quad w_i\ge0,\quad \E w_i=1,\quad
                     W=\sum_{i\le j}w_i\le R\right\},
\end{equation}
on arbitrary finite-dimensional standard Gaussian spaces.
For the ordinary list we return to the notation $\bar e,V,C$
and $\mathcal A(C)$ of Sections~\ref{sec:finetests}
and \ref{sec:finebudget}. Here $W$ denotes a total mass, not the common observation.
Set $\mathcal V_0=0$.
Note that $a\asymp m^{-2\beta}$ in this window and the cost is
convex. Its derivative is the ordinary score at the corresponding
rare quantile.

\begin{theorem}\label{thm:insidereduce}
Let $f$ be any unrestricted optimizer with $j$ exceptional
labels. For all sufficiently large indices,
\begin{equation}\label{eq:insidevalue}
 \left|\,\frac{B_m-s_m}J-j(u-2A_0)-\mathcal V_j\,\right|
                                      \le C' m^{-1/200}.
\end{equation}
Maximizing the scalar expression over $0\le j\le m^{8\chi r}$
gives the same estimate. For $j\ge1$, on the original Gaussian
space one can choose admissible functions $w_i$ within
$O(m^{-1/200})$ of \eqref{eq:insideproblem} with
\begin{equation}\label{eq:insidereal}
 \left(\sum_{i\in\mathcal B}
    \|T_{\sqrt r}(f_i/\eps-w_i)\|_2^2\right)^{1/2}
                       \le m^{-1/300},\qquad
    m\sum_{i\in\mathcal B}\E f_i h(M)=
                            \E P_0(W)+O(m^{-1/300}).
\end{equation}
The indices of the $w_i$ in this formula are identified with
the exceptional labels. Furthermore for every optimizer
\begin{equation}\label{eq:insidegram}
    m\{\bar e+\mathfrak r |V|^2+\mathcal A(C)\}=O(m^{-1/200}).
\end{equation}
\end{theorem}

\subsubsection{Realizing the lower bound}

Take arbitrary functions as in \eqref{eq:insideproblem} on a
Gaussian block $G$ independent of $k=m-j$ ordinary raw scores.
Write $M_k$ for their maximum. On
\[
                       m\Phi(M_k)^k\le W(G)
\]
choose among the $j$ reserved labels with probabilities
$w_i(G)/W(G)$; elsewhere use the largest ordinary score.
The left side is uniform on $(0,m)$, so the exceptional quotas
are exactly $\eps$ and symmetry gives the ordinary quotas.
Conditional projection onto $G$ and nonnegativity of the
remaining Hermite energies give a reserved contribution
at least $\eps^2\sum_i S_r(w_i)$.

The ordinary contribution is at least $s_k$ minus twice the
intercepted linear reward. With $x=m\Phi(M_k)^k\le R$ this
reward per unit of mass, divided by $s=mJ$, is
$H(x)+O(m^{-1/6})$ in the integrated estimate below. Indeed, conditional on $M_k=z$ and its
index, the other $k-1$ scores are independent standard normals
truncated at $z$. The conditional probability of the same
ordinary winner at the second input is therefore
\[
 \int \varphi_\sigma(y-rz)
       \left(\frac{B_r(z,y)}{\Phi(z)}\right)^{k-1}\dd y,
                 \qquad \sigma^2=1-r^2 .
\]
Here $B_r$ is the bivariate distribution function of
Section~\ref{sec:maxima}. For $m^{-3}\le x=m\Phi(z)^k\le R$,
taking logarithms gives $mP(z)=L-\log x+O(m^{-1+o(1)})$.
When $mP(y)\le20L$, the joint exceedance bound \eqref{eq:sum}
gives $B_r(z,y)/\Phi(z)=\Phi(y)+O(m^{-2+o(1)})$.
The power in the integral is $q(y)(1+O(m^{-1+o(1)}))$ since
$j=m^{o(1)}$. On the rest of the line monotonicity bounds it
by $O(m^{-20})$. Divide by $s$ and apply \eqref{eq:weakhzd}
for the change of quantile. The range $x<m^{-3}$ costs
$O(m^{-2})$ in the integral in $dx$ even using $1/s\le m$. Thus the total
normalized linear cost after division by $J$ is
$\E P_0(W)+O(m^{-1/8})$.
The untruncated expansion in Lemma~\ref{lem:finelower} gives
$(s_k-s_m)/J=j(u-2A_0)+O(m^{-1+o(1)})$. Consequently
\begin{equation}\label{eq:insidelower}
 \frac{B_m-s_m}J\ge
          j(u-2A_0)+\mathcal V_j-O(m^{-1/8})
\end{equation}
for all the indicated $j$, including zero. No additional
dimension is needed for the upper value $B_m$ since it is the
supremum over all dimensions.

\subsubsection{Removing the ordinary decisions}

For the reverse bound assume $j\ge1$. Write
$1_F=\sum_{\mathcal B}f_i$ for the exceptional decision;
the optimizer is hard. Define
\[
          U=m F_M(M),\qquad D_R=\{U\le R\},\qquad
             \delta_0=m\PP(F\setminus D_R).
\]
The distribution of $U$ is uniform on $(0,m)$, since the
finite maximum has no atom. Theorem~\ref{thm:insidevoid} implies
\begin{equation}\label{eq:insideU}
   |h(M)-H(U)|\le O(m^{-1/26})
                  \quad\text{on }m^{-2}\le U\le R .
\end{equation}
Indeed take logarithms in \eqref{eq:insidevoid} up to $4L$ and
use \eqref{eq:weakhzd}. In particular on $D_R^c$ the gap
$h(M)-c_j$ is at least $c_7 r$ by integrating
\eqref{eq:weakhzd}, since $\log R=L/1000$ and
$\log j=o(L)$. The expected loss in the pointwise maximum
of Lemma~\ref{lem:finelinear} for the first pair at $t_j$
is $m^{-1}O_\infty(L^{-1})$. The reference perturbations there
are uniformly $\lessapprox m^{-1/2}$ on all axes on typical
inputs with $|v_i\cdot X|\le Dd$ for fixed large $D$,
by \eqref{eq:finexi}. Hence
\begin{equation}\label{eq:insideoutside}
                    \delta_0=O_\infty(L^{-1}).
\end{equation}

Return to the tests \eqref{eq:finescores} including the
residuals, this time at $t=2L$. Use the same ordinary choices
and floor convention as in Section~\ref{sec:finetests}. Upon
an exceptional decision take the better of the floor and the
ordinary test at $I$. There are no auxiliary axes.
The conditional mass and large-slope hypotheses remain valid
since all exceptional decisions together have conditional
probability typically $\lessapprox m^{-1}$. The third hypothesis
of Proposition~\ref{prop:fineprices} follows as for
\eqref{eq:finesellow}, even using just the floor on $F$ and
$S_r(f_i)\le J$ on the $j$ exceptional labels.

The reward on $F$ is at least
\begin{equation}\label{eq:insidepayment}
   \E 1_{F\cap D_R}h(M)+\eps\delta_0 H(\sqrt R)
                                  -O(m^{-1-1/8}).
\end{equation}
On $D_R^c$ use monotonicity of every test and evaluate at
the projection corresponding to $U=R$. The deterministic
bounds at this coordinate on $\xi_i$ and $\eta_i$ are
$O_\infty(L^{-1})$: for the latter use
$\max e_i\le m\bar e$ and \eqref{eq:fineequal}, together with
the clipping at $\bar D_i^{1/4}$ at negative $v$.
The gap between $H(R)$ and $H(\sqrt R)$ is at least $c_8 r$,
which suffices by \eqref{eq:insideU}. On $D_R$, the part below
the left endpoint of $\mathcal I$ is paid by the floor.
For the rest use \eqref{eq:insidewin} and
\eqref{eq:insidevoid} to get
$\PP(I=i,D_R)\le R m^{-2+o(1)}$. By H\"older with arbitrary
fixed high moments in \eqref{eq:finexi}--\eqref{eq:fineeta},
the integrated absolute perturbations on all these events
are bounded by
\[
       R m^{-2+o(1)}
          \sum_{\mathcal O} (m^{-1/2}+\sqrt{e_i})
                                \lessapprox R m^{-3/2}.
\]
This proves \eqref{eq:insidepayment}.

Combining \eqref{eq:finepay} and
Propositions~\ref{prop:fineprices}, \ref{prop:fineindependent}
as in the proof of Theorem~\ref{thm:finebudget}, but retaining
the full exceptional energies and using \eqref{eq:insidepayment}
in place of the cap payment, gives
\begin{align}
 \frac{B_m-s_m}J+\frac m2(\bar e+\mathfrak r|V|^2+\mathcal A(C))
   &\le j(u-2A_0)+\sum_{\mathcal B}S_r(f_i)/J \nonumber\\
   &\quad -2m\E 1_{F\cap D_R}h(M)-2\delta_0 H(\sqrt R)
                                      +O(m^{-1/24}).
                                                   \label{eq:insideouter}
\end{align}
Here $2mE_c$ at $t=2L$ and $j(A_0-A_c)$ are negligible.
The left side uses a weaker exponent of precision than in
\eqref{eq:finebudget} so that its $o(1)$ in the power of $m$
is absorbed.

\subsubsection{Transferring the exceptional choices}

Divide $[0,R]$ into equal intervals of length
$\Delta\le m^{-1/100}$, taking the smallest possible number
of intervals. For each interval apply Theorem~\ref{thm:insidetransfer}
to the corresponding band of $U$, with $\rho=\sqrt r$,
the $j$ exceptional labels and one label for all other choices.
The endpoints except zero have mass at least $m^{-2}$ and
are at coordinate thresholds $(1-o(1))d$ by
Theorem~\ref{thm:insidevoid}; use the empty smaller set for
the first interval. We obtain ordinary Gaussian fractions
$g_{i,l}$ for label $i$ in interval $l$, all defined on the
same standard Gaussian space as the original rule. Put
\[
        w_i^0=\sum_l\Delta g_{i,l},\quad
                 W^0=\sum_{\mathcal B} w_i^0\le R .
\]
Then $\E w_i^0=m\E f_i1_{D_R}\le1$ and
$\sum(1-\E w_i^0)=\delta_0$. The triangle inequality and
\eqref{eq:insideband} give
\begin{equation}\label{eq:insideapprox}
       \left(\sum_{\mathcal B}
         \|T_{\sqrt r}(m f_i1_{D_R}-w_i^0)\|_2^2\right)^{1/2}
                     \le m^{-1/5}.
\end{equation}
In fact the cost per interval is at most
$R m^{-1/4+o(1)}$ after multiplying by $\Delta$.
Also
\begin{equation}\label{eq:insidefill}
      m\E 1_{F\cap D_R} h(M)
                 \ge \E P_0(W^0)-O(m^{-1/100}).
\end{equation}
Replace $h(M)$ by $H(U)$ using \eqref{eq:insideU} and discard
the smallest $m^{-2}$ interval in the $U$ variable at cost
$O(m^{-2})$. Taking the infimum on each band costs at most
$\Delta$ times the total variation of $H$, bounded by a constant.
The masses on every band have been preserved. On the new Gaussian
space, for each point the least cost to place mass $W^0$ with
density at most one on this interval of length $R$ is obtained
by filling $[0,W^0]$ first, with the same band error.
This proves \eqref{eq:insidefill}.

To complete the quotas, on $\{W^0\le2j\}$, of probability at
least $1/2$, add a constant to each $w_i^0$ giving it mean one.
The resulting $w_i$ are feasible by \eqref{eq:insideoutside}
and their added cost is at most $\delta_0 H(2j+1)$ in $\E P_0$.
The added functions are nonnegative. For the energies of the
discarded choices use hypercontractivity and the triangle
inequality. With $a=\eps^2/J$ the inside norm normalized by
$\sqrt J$ is at most
$\sqrt a (j R^{2\beta})^{1/2}+O(m^{-1/5})$
by \eqref{eq:insideapprox} and
$\|w_i\|_{1+r}\le R^\beta$. The corresponding outside norm
is at most $C\delta_0^\alpha$ by \eqref{eq:rarep} and kernel
positivity. Consequently
\begin{align}
 \sum_{\mathcal B}S_r(f_i)/J
     &\le a\sum_i S_r(w_i)
       +O\big(\delta_0^{2\alpha}
                 +\sqrt{aj}\, R^\beta\delta_0^\alpha
                         +m^{-1/5+o(1)}\big) \nonumber\\
     &\le a\sum_i S_r(w_i)+o(r\delta_0)+O(m^{-1/12}).
                                                   \label{eq:insideabsorb}
\end{align}
For the first error use \eqref{eq:insideoutside}.
For the second use $\delta_0\ge m^{-1/10}$ and
$\sqrt{aj}\,R^\beta\le m^{-0.99\beta}$, or the direct bound when
$\delta_0<m^{-1/10}$. Since
$H(\sqrt R)-H(2j+1)\ge c_9 r$ by \eqref{eq:weakhzd},
the linear cost absorbs both errors.

Combining \eqref{eq:insideouter}--\eqref{eq:insideabsorb}
and \eqref{eq:insidelower} proves \eqref{eq:insidevalue},
\eqref{eq:insidegram} and near optimality in
\eqref{eq:insideproblem}. It also gives
$r\delta_0=O(m^{-1/100})$ and an upper bound of the same
order for the slack in \eqref{eq:insidefill}. Thus
\eqref{eq:insideapprox} extends to the full labels with
error at most $m^{-1/300}$ by hypercontractivity again,
now in units of $\eps$. The outside linear reward
$m\E1_{F\setminus D_R}h(M)$ is $O(m^{-1/300})$:
use $h(M)\lessapprox1$ on $M\le10d$ by the scalar estimates
and $h\le m$ on the complementary tail. This proves
\eqref{eq:insidereal}. When $j=0$ the same value and angular
bounds follow directly from Theorem~\ref{thm:finebudget}.
\qed

\subsection{A second simplex and a variable threshold}
\label{sec:insidesolve}

We solve \eqref{eq:insideproblem} simultaneously for all
$1\le j\le m^{8\chi r}$ in \eqref{eq:finefast}, reducing the
absolute constant $\chi$ if necessary. Recall $a=\eps^2/J$
and $R=m^{1/1000}$. Write $C$ for the regular $j$-simplex
indicator vector. Use its effective zero-sum space with
coordinates $Z_i=G_i-\bar G$ from $j$ independent standard
normals, and put $M_j=\max_i Z_i$. A frame for these variables
is an isometric embedding of the zero-sum space. We may adjoin
unused coordinates to choose one. Put
\[
            Y_j=\max_{i\le j}(T_r C)_i,\qquad
            \sigma_j^2=\operatorname{Var}(Y_j).
\]
By exchange $\E Y_j=s_j(r)$.

\begin{theorem}\label{thm:insidesolve}
There is a unique solution $V$, $j/2\le V\le 2j$ on the
zero-sum space, with price $\lambda$, to
\begin{equation}\label{eq:insidefixed}
  H(V)=\lambda+a\max_{i\le j}T_r(V C_i),\qquad \E V=j .
\end{equation}
It is permutation invariant and computed by iterating this
equation, choosing the price for the mean at each step.
The contraction factor in the supremum norm is $O(a jL/r)$.
All maximizers of \eqref{eq:insideproblem} are exactly
$w^*=V C$ in such frames. In particular
\begin{equation}\label{eq:insidesolution}
             \mathcal V_j=a S_r(V C)-2\E P_0(V).
\end{equation}
For $j=1$ we have $V=1$. For $2\le j\le m^{8\chi r}$,
uniformly,
\begin{align}
 \left\|V-j-\frac{a j}{H'(j)}(Y_j-s_j)\right\|_2
      &=o\left(\frac{a j\sigma_j}{H'(j)}\right),
                                                 \label{eq:insidelinearV}\\
 \mathcal V_j-\{a j^2 s_j-2P_0(j)\}
      &\sim\frac{a^2 j^2 \sigma_j^2}{H'(j)}.    \label{eq:insideaddition}
\end{align}
For fixed $j\ge2$ these give
\begin{align}
  \frac{V-j}{a L}
       &\longrightarrow 2j^2 c_j^0(M_j-\E M_j)
                                \quad\text{in }L^2,\label{eq:insidechange}\\
  \mathcal V_j-\{a j^2 s_j-2P_0(j)\}
       &\sim 2 j^3 (c_j^0)^2 \operatorname{Var}(M_j)
                                         \,a^2 r L .\label{eq:insideimprove}
\end{align}
\end{theorem}

\subsubsection{Why the smaller problem is in the ordinary phase}

Theorem~\ref{thm:innerstable} applies throughout the stated
range of $j$. To check this along any sequence, pass first to
a subsequence of constant $j$ or one with $j\to\infty$.
In the latter case $r\log\log j\le\log2+o(1)$. If this product
tends to zero we have case 2. If it stays bounded below by
a positive constant, apply \eqref{eq:weakT} at both sizes.
The scale $L_0$ depends only on $r$. Since
$T_*(m,r)\sim L$ and $\log j=o(L)$, we obtain
\begin{equation}\label{eq:insiderecurse}
          T_*(j,r)\sim L_0\sim L,\qquad
                         T_*(j,r)/\log j\to\infty .
\end{equation}
This is case 3. Thus the stability result is available even
if the number of exceptional labels tends to infinity.

Below $Q$ in bounds denotes a fixed power of $2jL/r$, allowed
to increase a finite number of times. The exponents are absolute
and independent of $\chi$ by Theorem~\ref{thm:innerstable}.
We choose $\chi$ small enough for all such powers below that
\begin{equation}\label{eq:insidepolys}
                 Q a R^{2\beta}=o(1).
\end{equation}
Indeed $\log(2jL/r)\le 8\chi rL+O(\ell)$,
$a\asymp m^{-2\beta}$ and $\beta/r\to1$. This choice is
compatible with every preceding bound, and $Q=m^{o(1)}$.

\subsubsection{Solving for the total mass}

Uniformly for $1/4\le x\le4m^{8\chi r}$,
\begin{equation}\label{eq:insideHder}
        H'(x)=(1+o(1))\frac{r}{2 L x}
\end{equation}
by \eqref{eq:weakhzd} and $r\ell\to\log2$, since
$L-\log x\sim L$. For any proposed $V$ between $j/2$ and
$2j$ the oscillation in $a\max_i T_r(V C_i)$ is at most
$2ja=o(r/L)$. Taking the inverse of $H$ gives a unique price
for mean $j$ with the output in this interval. Indeed the
prices aligning the largest and smallest inputs with $H(j)$
bracket the required price; all intermediate outputs are
within $O(aj^2L/r)$ of $j$. A uniform change in the input
to the inverse shifts the compensating price by at most the
size of that change. Thus we have the asserted contraction,
and iteration from $V=j$ gives a permutation-invariant solution.
For $I=\argmax_i G_i$ the winner is exactly $I$ off ties.
In fact by exchanging coordinates and using permutation
invariance, with $\eta=\|V-j\|_\infty=O(aj^2L/r)$,
\begin{equation}\label{eq:insideexchange}
       T_r(V C_I)-T_r(V C_l)
          \ge (j-\eta)\{(T_r C)_I-(T_r C)_l\}.
\end{equation}
The subscript $I$ means evaluation of the vector at the winning
index. The solution is Lipschitz since smoothing bounded
functions is Lipschitz at $r<1$, as is the inverse of $H$
on the indicated range.

\subsubsection{Strict comparison with arbitrary profiles}

Let $w$ be admissible and choose $p_i=w_i/W$ on $W>0$, with
an arbitrary probability vector on the other points. Use the
frame minimizing $\mathcal L(p,C)$ and take $V$ on that frame.
Write $l=\mathcal L(p)$ (set $l=0$ if $j=1$), $b=\E p-\mathbf1/j$ and
\[
   Z=\E\{P_0(W)-P_0(V)-H(V)(W-V)\}.
\]
Then
\begin{align}
 Z&\ge c\,\frac r{jL}\E\min\{|W-V|^2,|W-V|\},
                                                     \label{eq:insideZ}\\
 S_r(|W-V|)&\le Q R^{2\beta}Z,\qquad
                  |b|^2\le Q\{Z+\eta^2 l\}.         \label{eq:insideZ2}
\end{align}
For \eqref{eq:insideZ} use \eqref{eq:insideHder} within
distance $1/4$ of $V$ and convexity elsewhere. For the energy
split at $|W-V|=1$ and use $L^2$ contraction below and
hypercontractivity above, since $|W-V|\le R$,
$\E|W-V|\le2j$ and $2\alpha>1$.
For the mean use
\[
           j b=\E(V-W)p-\E(V-j)(p-C),
\]
by the quotas of $w$ and $VC$. The first term has squared
norm at most $QZ$ by \eqref{eq:insideZ}, splitting at one
as above. For the second use $(\E e)^2\le Ql$ from
\eqref{eq:innertame}.

The objective at $VC$ minus that at $w$ is exactly
\begin{equation}\label{eq:insideexact}
    2Z+2a\,\E W\langle C-p,T_r(V C)\rangle_{\R^j}
                              -a S_r(w-V C).
\end{equation}
Indeed $H(V)=\lambda+a(T_r(V C))_I$ and $\E(W-V)=0$.
We claim that this is at least
\begin{equation}\label{eq:insidestrict}
                          Z+Q^{-1} a l
\end{equation}
for all sufficiently large $m$. When $j\ge2$, let
$P=(j/r)^A$ be as in Theorem~\ref{thm:innerstable} and
take $\delta=1/(100P)$. Omit the event $W<j-\delta$
in the nonnegative linear term. Its probability is at most
$Q Z$ by \eqref{eq:insideZ} and $\eta=o(\delta)$.
Using \eqref{eq:insideexchange}, twice the linear expectation
before multiplication by $a$ is at least
\[
                 2(j-\delta)(j-\eta)l-QZ .
\]
For the last term decompose
$w-V C=j(p-C)+(V-j)(p-C)+(W-V)p$.
Positivity of the kernel, \eqref{eq:innertame},
\eqref{eq:insideZ2}, \eqref{eq:innerimbalance} and the squared
triangle inequality with parameter $\delta$ give
\begin{align*}
 S_r(w-V C)&\le (1+\delta)j^2 S_r(p-C)
                         + Q(\eta^2 l+R^{2\beta}Z)\\
            &\le (1+\delta)j^2(2-1/P)l
                         + Q(\eta^2 l+R^{2\beta}Z).
\end{align*}
The difference of the displayed coefficients of $l$ is at
least $j^2/(2P)$. Now \eqref{eq:insidepolys} absorbs both
errors, proving \eqref{eq:insidestrict}. For $j=1$ the same
argument with the transfers absent gives the lower bound $Z$.
Equality forces $W=V$ and the simplex winner almost everywhere.
The frame can be taken in the original space at equality,
since for $j\ge2$ the first moments of $V C$ span the whole
effective space by symmetry and $\E[V M_j]>0$.
This proves \eqref{eq:insidesolution}. We also obtain
\begin{equation}\label{eq:insideclose}
       \E\sum_i|w_i-V C_i|\le m^{-1/400+o(1)}
\end{equation}
for every profile within $O(m^{-1/200})$ of optimality.
Indeed $l+\E\min(|W-V|^2,|W-V|)\le m^{-1/200+o(1)}$
and \eqref{eq:innertame} controls $\E e$.

\subsubsection{The increase over a constant threshold}

First we record a uniform lower bound on $\sigma_j$.
The variable $Y_j$ is Lipschitz and its winning index does
not change along a positive ray. Since the conditional winner
probabilities depend on the argument through
$rZ/\sqrt{1-r^2}$, differentiation along the ray gives
$Z\cdot\nabla Y_j=r(1-r^2)\partial_r Y_j$ almost everywhere.
Gaussian integration by parts yields
\[
 \operatorname{Cov}(|Z|^2,Y_j)=r(1-r^2)s'_j(r),\qquad
 \sigma_j\ge \frac{r(1-r^2)(j-1)(c_j^0)^2}{\sqrt{2(j-1)}}.
\]
Here the conditional probabilities and their derivatives
are bounded on compact correlation intervals by a constant
depending on $j$ times $1+|Z|$, and we used the first
Hermite degree to bound $s'_j(r)$. Thus $\sigma_j^{-1}\le Q$
for $j\ge2$.

The error in replacing $T_r(V C)$ by $T_r(j C)$ in the
maximum is at most $\eta=o(j\sigma_j)$. Subtract the mean
in \eqref{eq:insidefixed} and use \eqref{eq:insideHder} on
the range of $V$. More precisely, the lower bound on the
derivative and two independent copies imply
$\|V-j\|_2=O(a j\sigma_j/H'(j))$. Thus the centered
linearization error is $o(a j\sigma_j)$ in $L^2$, proving
\eqref{eq:insidelinearV}. The increase over $j C$ is
\[
  2aj\E[(V-j)(Y_j-s_j)] + a S_r((V-j)C)
                     -2\E[P_0(V)-P_0(j)] .
\]
The first term is asymptotic to $2a^2j^2\sigma_j^2/H'(j)$.
The second is at most $a\|V-j\|_2^2$, negligible by
\eqref{eq:insidepolys}. The last is
$-(1+o(1))H'(j)\E(V-j)^2$, cancelling half the first.
This proves \eqref{eq:insideaddition}.
For fixed $j$ the first two Hermite levels give
$Y_j=1/j+c_j^0 r M_j+O_{L^2,j}(r^2)$. Substitution proves
\eqref{eq:insidechange}--\eqref{eq:insideimprove}, completing
Theorem~\ref{thm:insidesolve}.
\qed

\subsection{Fluctuations of the second threshold}\label{sec:insidelimit}

For a growing exceptional group the variable threshold has a
universal shape after rescaling. We first state the underlying
fact about the ordinary simplex, which requires no restriction
on the rate of decrease of the correlation.

\begin{proposition}\label{prop:insideGumbel}
Suppose $j\to\infty$ and $r\to0$ with $r>0$. With
$D=\tail^{-1}(1/j)$ and $M_j$ the maximum of the centered
scores as in Section~\ref{sec:insidesolve},
\begin{equation}\label{eq:insideGumbel}
 \left\|\frac{Y_j-s_j}{r s_j}
                    -D(M_j-\E M_j)\right\|_2\longrightarrow0,
 \qquad
           \frac{\sigma_j^2}{r^2 s_j^2}\longrightarrow\frac{\pi^2}{6}.
\end{equation}
\end{proposition}

\begin{proof}
Write $N_j=\max_i G_i$ for the raw maximum, $N_{j-1}$ for
an independent maximum of $j-1$ normals and
$\sigma=\sqrt{1-r^2}$. Given only the raw score of one label
at $x$, its conditional probability of winning at the other
observation is
\[
        p_j(x)=\E\tail((N_{j-1}-r x)/\sigma).
\]
First we prove
\begin{equation}\label{eq:insideYerror}
                 \|Y_j-p_j(N_j)\|_2\le r j^{-3/2+o(1)} .
\end{equation}
Fix the input coordinate $i$ at $x$. On the other coordinates
the full conditional win probability is $T_r F_x$, where
\[
         F_x(g)=\int \varphi_\sigma(y-rx)
                             \prod_{l\ne i}\ind_{\{g_l\le y\}}\,dy .
\]
Thus $\E F_x=p_j(x)$. For $v=\max(\sqrt r,1/\log j)$ the
squared norm of $T_v F_x-p_j(x)$ is the integral with densities
$\varphi_\sigma(y-rx)\varphi_\sigma(z-rx)$ of
\[
            B_{v^2}(y,z)^{j-1}
                         -\{\Phi(y)\Phi(z)\}^{j-1}.
\]
If $y$ or $z$ is below $D-3\log\log j/D$, the contribution
is smaller than every negative power of $j$, by the marginal
power. Above this level the difference is at most
$j^{-1+o(1)}$, by the union bound on a joint exceedance
using the sum of two correlated normals and the difference
of powers. The two densities integrate there to at most
$j^{-2+o(1)}$ together, uniformly for $|x|\le10D$.
Since constant degrees cancel, the $L^2$ error at parameter
$r$ is bounded by $r/v$ times that at $v$. This gives the
desired bound for the fixed coordinate even before imposing
that it wins. Restrict $x$ to
$[D-3\log\log j/D,10D]$, a set of mass $j^{-1+o(1)}$,
and sum the squared bounds over $i$. On the discarded event
for $N_j$ use $\|T_r(F_x-p_j(x))\|_4\le \sqrt3 r$
by hypercontractivity and removal of the constant term.
This is uniform in $x$, and the event has probability at most
$j^{-90}$ for large $j$. Cauchy--Schwarz on each of the $j$
indices proves \eqref{eq:insideYerror} even for arbitrarily
small $r$.

For the scalar variation put
\[
      A=\varphi_\sigma((1-r)D)/D,\qquad
      W=D(N_{j-1}-D),\qquad W'=D(N_j-D).
\]
Both $W,W'$ converge to the Gumbel law with distribution
$\exp(-e^{-t})$, with convergence of the exponential moments
of every fixed order $p<1$ (including negative ones).
For clarity, the normal tail ratios at $D+t/D$ converge to
$e^{-t}$ on compact intervals. For $t\ge0$ the upper tails of
the maxima in these units are bounded by $Ce^{-t}$ by the
normal hazard. At $-t$ with $0\le t\le D^2$ the ratio is
at least $e^{t/2}$ by integration of the same hazard. The
lower tail is thus bounded by $\exp(-c e^{t/2})$ there.
For $t>D^2$ use
$\Phi(-x)\le 2^{-1}e^{-x^2/2}$ at $x=t/D-D$, raised to the
power $j-1$.

An exact density ratio gives
\begin{equation}\label{eq:insideYderivative}
 \frac{p'_j(D+t/D)}{r D A}
     =\E\exp\left\{-\frac{W-rt}{1+r}
                  -\frac{(W-rt)^2}{2\sigma^2 D^2}\right\}.
\end{equation}
It tends to one uniformly on compact $t$ intervals, since
for a standard Gumbel variable $\mathcal G$ one has
$\E e^{-\mathcal G}=1$. It is bounded by $C e^{\beta t}$
for all real $t$. Also $p_j(D)/A\to1$ by integrating the
same exponential with $W+u$ in place of $W-rt$ over $u\ge0$.
Consequently
\[
 \left\|\frac{p_j(N_j)-p_j(D)}{r A}-W'\right\|_2=o(1).
\]
Indeed integrate \eqref{eq:insideYderivative} from zero to
$W'$ and use the uniform bound $C|W'|e^{\beta(W')_+}$
and the tail estimates. Since $A=j^{-1+o(1)}$,
\eqref{eq:insideYerror} implies $s_j\sim A$. Center the
preceding display and use $\|D\bar G\|_2=D/\sqrt j=o(1)$.
This proves the first assertion. The second follows from
$\operatorname{Var}(\mathcal G)=\pi^2/6$, obtained by
differentiating $\E e^{t\mathcal G}=\Gamma(1-t)$.
\end{proof}

\begin{corollary}\label{cor:insideVlimit}
Let $j\to\infty$ in the range of Theorem~\ref{thm:insidesolve}.
Then
\begin{align}
 \left\|\frac{V-j}{2a j^2 L s_j}
                         -D(M_j-\E M_j)\right\|_2&\to0,
                                                     \label{eq:insideVlimit}\\
 \mathcal V_j-a j^2 s_j+2P_0(j)
             &\sim \frac{\pi^2}{3}a^2 j^3 r L s_j^2 .
                                                     \label{eq:insideVgain}
\end{align}
In particular the normalized threshold change converges in
distribution to $\mathcal G-\gamma_{\rm E}$, with convergence
of second moments.
\end{corollary}
\begin{proof}
Combine \eqref{eq:insideHder}, \eqref{eq:insidelinearV} and
\eqref{eq:insideaddition} with \eqref{eq:insideGumbel}.
\end{proof}

\subsection{The two groups in an actual optimizer}\label{sec:insidegeometry}

The auxiliary problem has fewer labels. We now transfer its
solution to the original space, including the individual
decisions and the change from a constant threshold.

\begin{theorem}\label{thm:insidegeometry}
Suppose \eqref{eq:finefast} holds and an unrestricted optimizer
has $j\ge1$ exceptional labels. The conclusions below are uniform
over these counts, including all the positive counts in
Theorem~\ref{thm:manysteps}. Put
$M=\max_{i\in\mathcal O}v_i\cdot X$, $I=\argmax_{i\in\mathcal O}
v_i\cdot X$ and $U=mF_M(M)$.
There is a $j$-simplex frame on the input space, with centered
coordinates $Z$, such that the following statements hold
for the function $V$ of Theorem~\ref{thm:insidesolve}.
\begin{enumerate}
\item The exceptional decision, including its label, agrees
with
\begin{equation}\label{eq:insidepolicy}
         U\le V(Z),\qquad \text{choose }\argmax_{i\le j} Z_i
\end{equation}
up to probability at most $m^{-1-1/1000}$. For $j=1$ this means
$U\le1$. One may replace $U$ by $m\exp(-mP(M))$ with the same
conclusion.
\item On ordinary choices the disagreement with the largest
ordinary projection has probability $\lessapprox m^{-1/2}$.
\item Given $U\le u$ for $m^{-2}\le u\le R$, the law of
$(U/u,I,Z)$ has total variation distance $O(m^{-1/22})$
from uniform times uniform times standard Gaussian on the
zero-sum space. Given the actual exceptional decision has
label $i$, the law of $(U,I,Z)$ is within $O(m^{-1/1000})$
of the probability measure
\begin{equation}\label{eq:insidelabel}
     \ind_{\{0<x\le V(z)\}}C_i(z)\,dx\,d\nu_k\,d\gamma(z) .
\end{equation}
\end{enumerate}
Here disagreement of exceptional decisions counts any change
of group or any change within the exceptional group, and ignores
changes between ordinary labels. No orthogonality of the two
frames is imposed.
\end{theorem}

\begin{proof}
Take $w$ as in \eqref{eq:insidereal}. A frame satisfying
\eqref{eq:insideclose} can be chosen in the original space
when its dimension is at least $j-1$, since the minimization
of $\mathcal L$ and the quota repair both take place there.
If the space is smaller, first extend it. All first moments
of $w_i$ remain in the original space. Their matrix differs
from that of $V C$ by $m^{-1/400+o(1)}$ in Frobenius norm,
by \eqref{eq:insideclose} and the bound $w_i\le R$.
Indeed on each unit normal projection truncate at $10d$ and
bound the remaining tail by $O(R\varphi(10d))$.
The latter matrix has $j-1$ nonzero singular values equal to
$\E[V M_j]/(j-1)$ by symmetry, bounded below by
$j c_j^0/2$ for $j\ge2$. This precludes the smaller dimension.

Set $S_i^*=T_r(V C_i)$ in this frame and
$D_i^*=\lambda+a S_i^*$. Then $\max D_i^*=H(V)$, the winner
being $C$. On $0<U\le R$, \eqref{eq:insidepolicy} is the
pointwise best decision among the exceptional rewards
$D_i^*-H(U)$ and a single ordinary reward of zero.
By \eqref{eq:insidereal}, \eqref{eq:insideclose} and
\eqref{eq:insideU}, the reward of the actual rule on this
range, multiplied by $m$, equals
\begin{equation}\label{eq:insideactual}
      \E\sum_i V C_i D_i^*-\E P_0(V)+O(m^{-1/400+o(1)}).
\end{equation}
Indeed pair $S_i^*$ against $m f_i-w_i$ by Cauchy--Schwarz
after $T_{\sqrt r}$, at total cost $O(j m^{-1/300})$. The
change to $V C$ costs $m^{-1/400+o(1)}$ against the bounded
rewards and for $P_0$ by its Lipschitz bound. The outside mass
and linear reward were bounded after \eqref{eq:insideabsorb}.
For $U<m^{-2}$ the cost after multiplication by $m$ is
$O(m^{-2})$, by monotonicity and the bound at $U=m^{-2}$.

The leading expression in \eqref{eq:insideactual} is exactly
the expected maximum integrated in a free mass variable $x$
in $[0,R]$ and an independent standard Gaussian frame, since
\[
       \int_0^R\max(0,\max_i D_i^*-H(x))\,dx
                                   = V H(V)-P_0(V).
\]
By Proposition~\ref{prop:insideTV} with $u=R$, replacing the
free integral of any bounded test by the actual expectation
times $m$ costs at most $O(Rm^{-1/22})$ times its supremum
norm. This applies to the maximum, so the actual decision
loses at most $m^{-1/400+o(1)}$ in integrated reward.

Take $z=m^{-1/800}$. In the free integral the gap between
the best two rewards is at most $z$ on a set of measure
at most $m^{o(1)}z$. In fact a near tie with the ordinary
group requires $|x-V|\le C jzL/r$ by
\eqref{eq:insideHder} and monotonicity. Two leading
exceptional labels can matter only for $x\le2j$.
By \eqref{eq:insideexchange} and the derivative bound in the
proof of \eqref{eq:innertame}, their score gap at most $z$
requires a raw top-two gap at most $(j/r)^{B} z/a$ for an
absolute $B$. Use the bounded density of each pair difference
and sum over pairs. For $j=1$ omit this case.
The same bound up to $O(Rm^{-1/22})$ holds for the actual
inputs in the scaled measure. The loss divided by $z$
controls the remaining disagreement. This proves the first
bound, adding the outside error in \eqref{eq:insideabsorb}.
For the change of variable note that
$|U-m\exp(-mP(M))|\le O(jm^{-1/25})$ on $j/3\le U\le 3j$
by \eqref{eq:insidevoid}, and the two choices can differ
only there by monotonicity. The same free integral bound
applied to $|U-V|\le O(jm^{-1/25})$ gives the stated precision.

For ordinary choices, use the scalar floor and gap estimate
\eqref{eq:finebasegap} with the unperturbed ordinary scores.
Add independent signs times $z=m^{-1/2}$ to them.
The argument of Section~\ref{sec:weakgeometry} gives an upper
cost $O(z^2/r)+m^{-1+o(1)}$, while each wrong ordinary choice
contributes at least $z/2$ in the comparison. This proves
the second assertion.

The first conditional statement follows from
Proposition~\ref{prop:insideTV}. Apply it at $u=R$ and
restrict to \eqref{eq:insidepolicy} with winner $i$. The
unconditional mass of the actual decision is $1/m$ and
$\E V C_i=1$. The scaled error after restriction is at most
$O(Rm^{-1/22})+m^{-1/1000}$ by the first assertion, proving
\eqref{eq:insidelabel}.
\end{proof}

\begin{corollary}\label{cor:insidebetter}
For every $2\le j\le m^{8\chi r}$ the rule with a constant
lower threshold for $j$ reserved labels and an independent
$j$-simplex inside is strictly improvable throughout
\eqref{eq:finefast}, for all sufficiently large $m$.
The improvement obtained by the variable threshold $V$ of
\eqref{eq:insidefixed}, divided by $J$, is asymptotic to
\begin{equation}\label{eq:insidegainunif}
        \frac{a^2j^2\sigma_j^2}{H'(j)}
     \sim
     \begin{cases}
       2j^3(c_j^0)^2\operatorname{Var}(M_j)a^2 rL,
                       & j\text{ fixed},\\
       (\pi^2/3)a^2 j^3 r L s_j^2,& j\to\infty .
     \end{cases}
\end{equation}
If an optimizer has count $j$, this is also asymptotic to
the full normalized difference from the constant-threshold
rule. In the optimizer's own frames the probability that its
exceptional decision differs from the rule using $U\le j$
and the same inner winner is
\[
               (1+o(1))\,m^{-1}\E|V-j|.
\]
For $j\to\infty$ this is asymptotic to
$2a j^2 L s_j\,\E|\mathcal G-\gamma_{\rm E}|/m$.
\end{corollary}
\begin{proof}
Compare the constructions of Section~\ref{sec:insidereduce}
on $k+j-1=m-1$ coordinates with mass functions $V C$ and $j C$.
In both cases the intercepted ordinary quadratic contribution
divided by $J$ is at most
$k(j/(mk))^{2\alpha}/J=m^{-1+o(1)}$, by symmetry and
hypercontractivity. The reserved energies divided by $J$
are $a S_r(V C)$ and $a j^2 s_j$ respectively up to
$m^{-1+o(1)}$. Indeed for $x,x'\in[j/2,2j]$, set
$y(x)=\Phi^{-1}((x/m)^{1/k})$. The ordinary box probability is
\[
  B_r(y(x),y(x'))^k
         =m^{-2}xx'(1+O(m^{-1+o(1)}))
\]
by the joint exceedance bound in Lemma~\ref{lem:finelower}.
Integrate this identity conditional on the two inner frames.
Together with the linear estimate preceding
\eqref{eq:insidelower} this gives the gain up to
$O(m^{-1/8})$. Use \eqref{eq:insideaddition},
\eqref{eq:insideimprove} and \eqref{eq:insideVgain}.
The leading expression is at least $m^{-o(1)}$ by the
variance bound in Section~\ref{sec:insidesolve}. Apply
\eqref{eq:insidevalue} when the count is optimal.

In the actual frames the scaled disagreement of the two
thresholds differs from $\E|V-j|$ by $O(Rm^{-1/22})$ by
Proposition~\ref{prop:insideTV}. The additional scaled error
from the optimizer is at most $m^{-1/1000}$. Both are
negligible by \eqref{eq:insidechange} and \eqref{eq:insideVlimit},
giving the last claims.
\end{proof}

\section{The geometry of the first replacement}\label{sec:branchpart}
For $j=1$ the inner simplex is a point. The approximation just
obtained still leaves room to change the shape of the exceptional
cell on a set of positive measure. We keep the first fluctuation
of its threshold, which depends on the entire ordinary list.
This will let us compare the gain from optimizing the event with
the loss from distorting that list.

\subsection{The first unrestricted replacement}\label{sec:firstbranch}

Theorem~\ref{thm:firstphase} locates the first transition and
identifies the number of exceptional labels on either side.
It leaves open whether the unrestricted problem has an earlier
crossing than the equivariant one. We now prove that the two
crossings coincide. In particular, permutation symmetry of the
ordinary labels is a consequence of optimality on the first
new branch.

\begin{theorem}\label{thm:firstbranch}
Fix $C>0$ and consider the part $|\lambda_m|\le C\ell$ of
the window \eqref{eq:finefast}, where $\lambda_m=1+L-T_*$.
For all sufficiently large $m$, every unrestricted global
maximizer with exactly one exceptional label is the partition
$P_{D_*}$ of
Section~\ref{sec:oneorder}, up to isometry, permutation of
the labels and null sets. In particular $r_0(m)=r_c(m-1)$.
At $r_0$ there are precisely two equivalence classes of
maximizers. On $(r_0,r_1)$ there is precisely one, of
dimension $m-2$ and value $U^0_{m-1}$. This class is still
optimal at $r_1$.
\end{theorem}

The loss from a bounded number of nonorthogonal pairs of
ordinary scores can be much smaller than the agreement
probability of the exceptional label. We therefore make two
comparisons. First, optimizing the exceptional threshold to
second order gives a bound tending to zero on the \emph{sum}
of squared errors in the ordinary Gram matrix
(Corollary~\ref{cor:branchnear}). We can then compare with
the curved partition itself. Permutation averaging makes the
errors in this second comparison small relative to the loss
from any nonzero deformation of the frame.

\subsubsection{Notation and alignment}

Throughout this part let $k=m-1$, $e=1/(k+1)$ and assume the
hypotheses of Theorem~\ref{thm:firstbranch}. Write $E$ for
the exceptional event of the given maximizer $f$. We identify
events with their indicators. By Theorem~\ref{thm:compact} the
maximizer is a partition. Take
\[
 \begin{gathered}
 \epsilon_k=1/k,\qquad J=J_r(1/k),\qquad s=kJ,\qquad P=1-\Phi,\\
 d=P^{-1}(1/k),\qquad y_*=\Phi^{-1}(\exp(-L/k)),\qquad a=e/s .
 \end{gathered}
\]
Here $L=\log m$, so $\Phi(y_*)^k=e$. We reserve $e$ for the
actual quota and use $\exp$ for exponentiation. The ordinary
reference quota is $1/k$, and \eqref{eq:rareJ} gives
$a=k^{-2\beta+o(r)}$ with $r\ell\to\log 2$.
All ordinary comparisons of
Sections~\ref{sec:exactstart}--\ref{sec:exactend}, including
the functions $q,h$ and the matrices of errors, now use $k$
as the list length and $1/k$ as the ordinary reference quota.
Write $\kappa(z)=h'(z)/h'(d)$ for the function formerly denoted
by $k(z)$. The parameter $\theta=(\log(1/r))^{-1/2}$ is unchanged.
Powers in $\lessapprox$ are understood with an extra factor
$k^{o(1)}$. We use $c>0$ for constants which may decrease.
All assertions are along arbitrary sequences in this window.

\begin{lemma}\label{lem:branchinput}
One can adjoin a Gaussian coordinate $e_0$ unused by $f$ and
choose ordinary axes
\[
 u_i=(1-1/k)^{1/2}v_i+k^{-1/2}e_0,\qquad
      v_i\perp e_0,\quad |v_i|=1,\quad \sum_{i\le k}v_i=0 .
\]
Put $Z_i=u_i\cdot X$, $M=\max_i Z_i$, $I=\argmax_i Z_i$,
$B=\{M\le y_*\}$, and
\[
 C=(u_i\cdot u_j)=I_k+D,\qquad
     \mathcal E=\|D\|_{\HH}^2,\qquad \rho_i=\sum_j D_{ij}^2.
\]
Then $D\mathbf1=0$ and
\begin{align}
  \mathcal E&\le k^{0.996},&
  \max_i S_r(f_i-q(Z_i))/J&\le k^{-0.004},&
  \PP(E\triangle B)&\le e k^{-0.0008}.           \label{eq:branchinput}
\end{align}
For a vector $\lambda_0\perp e_0$,
\begin{equation}\label{eq:branchalign}
  k P_i^v\E f_i(X)\kappa(Z_i)X=P_i^v\lambda_0 ,
\end{equation}
where $P_i^v$ projects off both $v_i$ and $e_0$.
\end{lemma}

\begin{proof}
Start with the directions in Theorem~\ref{thm:insidegeometry}.
By \eqref{eq:insidegram}, \eqref{eq:fineGdom} and the estimate
on $\mathfrak r$, the squared sum of the axes and the sum of
squared off-diagonal entries of their Gram matrix are
$\lessapprox k^{0.995}$. By the same bound and
\eqref{eq:fineFbound}, the individual normalized squared
errors from $q$ are $\lessapprox k^{-0.005}$.
For the change from $m$ to $k$ in $q$, the absolute pointwise
difference is bounded by $P(z)\exp(-kP(z))$, of integral
$O(k^{-2})$. By hypercontractivity the norm of the smoothed
difference divided by $\sqrt J$ is $\lessapprox k^{-1}$.
The quota change in $J$ costs a factor
$1+O(1/k)$ by the same scaling bound as in
Lemma~\ref{lem:invariant}. The first three derivatives of the
pairings change by $\lessapprox k^{-1}$ under this replacement,
using the Hermite split in Lemma~\ref{lem:exactalign}.

Apply the same constrained alignment as in that lemma, with
objective $k\E f_i h(Z_i)$ on each sphere. The initial spherical
gradients after the addition of $e_0$ are $\lessapprox k^{-1/2}$.
The Hessian estimate holds on the ball of radius $k^{-0.01}$,
since the initial norm errors are at most $k^{-0.002+o(1)}$.
The balancing multiplier of size at most $k^{-0.45}$ again gives
displacements at most $k^{-0.45+o(1)}$ per axis. Here the
operator norm of the original list is still $O(k^{1/4})$.
This proves the first two estimates and \eqref{eq:branchalign}.
The maximum changes by at most $k^{-0.4}$ typically. The old
exceptional decision agrees with the bottom $e$ of the old
maximum to within $m^{-1-1/1000}$ by
Theorem~\ref{thm:insidegeometry}. At $y_*\pm k^{-0.4}$ the
distribution function of the old maximum is
$e(1+O(k^{-1/25}))$ by \eqref{eq:insidevoid}, since
$mP(y_*)=\log m+O(L^2/k)$. This proves the last estimate.
The same argument at $mP(z)=A L$ for arbitrarily large
fixed $A$ gives \eqref{eq:exactmax}. Ties on identical axes
can for now be broken by the least index.
\end{proof}

\subsubsection{The objective to be compared}

For $X$ on the given input space and $Z$ as above, let
\begin{align}
 H(x,Z)&=\frac1s\int
   \frac{\varphi_\sigma(v-rx)}{\Phi((v-rx)/\sigma)}
       \prod_{l\le k}\Phi((v-rZ_l)/\sigma)\,dv,
 &\sigma^2&=1-r^2,                                      \label{eq:branchscore}\\
 h_0(x)&=\frac1s\int\varphi_\sigma(v-rx)\Phi(v)^{k-1}\,dv,
 & R(z)&=1_{\{z\le y_*\}}\Phi(z)^{k-1}.                  \label{eq:branchmean}
\end{align}
In particular $sH(M,Z)$ is the chance that $I$ wins again
with independent noises added to the drift $rZ$. The noise covariance of the actual correlated copy is
$\sigma^2 C$. The independent-noise score isolates the effect
of changing the exceptional event from that of changing the
ordinary frame. Define
\begin{equation}\label{eq:branchfunctional}
       \mathcal F_C(E)=-2\E[E H(M,Z)]+S_r(E)/s .
\end{equation}
Here $E$ can involve all input coordinates. For $C=I_k$ and
a permutation-invariant $E$ of mass $e$, assigning the other
points to $I$ gives exactly
\begin{equation}\label{eq:branchidentity}
 S_r(P_E)/s=s_k/s+\mathcal F_{I_k}(E)
                         +\frac1s\sum_i S_r(E1_{\{I=i\}}).
\end{equation}
This is the quadratic expansion of the stability of the
ordinary labels before removing $E$.

\subsection{A relative comparison for one and two boxes}
\label{sec:branchboxes}

We keep the notation of Lemma~\ref{lem:branchinput}.
A pair of ordinary axes with $D_{ij}>1/2$ will require a
separate estimate. Put
\[
 N_+=\#\{i<j:D_{ij}>1/2\},\qquad
 \Delta_C=k^{-1-1/20}(1+\mathcal E)+L^{10} N_+/k .
\]
The stronger loss for these pairs in \eqref{eq:branchstrong}
will absorb the second error term. Let $B_x=\{M\le x\}$ and use a superscript
$\circ$ for the model with independent axes, including in the
definition of $H$. Use $\E_C$ and $\E_\circ$ when the law
requires clarification.

\begin{proposition}\label{prop:branchboxes}
Suppose $1\le kP(x)\le 40L$. For either one or two observations
the probability that all observations lie in $B_x$ is its
counterpart for independent axes times $1+O(\Delta_C)$.
The two observations have correlation $r$ on the input space
in both models. For $kP(x)$ and $kP(z)$ in this same interval,
\begin{equation}\label{eq:branchboxscore}
 \left|(\E_C-\E_\circ)
     \big[1_{B_x}\partial_z^j H(z,Z)\big]\right|
      \le C'\Phi(x)^k\Delta_C,\qquad j=0,1 .
\end{equation}
Consequently
\begin{equation}\label{eq:branchboxfunctional}
 |\mathcal F_C(B)-\mathcal F_{I_k}(B^\circ)|
       +|\PP_C(B)-e|\le C'' e\Delta_C .
\end{equation}
We also have typically
\begin{equation}\label{eq:branchboxsmooth}
 \left|T_r B(X)-\prod_l\Phi((y_*-rZ_l)/\sigma)\right|
                         \lessapprox e\,k^{-1}(1+\mathcal E).
\end{equation}
\end{proposition}

\subsubsection{Faces in a covariance interpolation}

The interpolation uses one block per label. In the one-list
case take $R_0=(1)$,
and in the two-list case take $R_0$ to be the $2$ by $2$
correlation matrix with off-diagonal $r$. Use covariance
$(I_k+tD)\otimes R_0$ with $0\le t\le1$. Temporarily delete
all constraints on labels incident to pairs counted by $N_+$.
Keep the corresponding random variables in any integrand.
All costs of the deletions will be estimated separately.

Write $p_t$ for the probability of the remaining constraints.
We first allow thresholds $x_l=(1+o(1))d$, possibly unequal,
with $p_0\ge k^{-100}$. Work on the part of the path where
$p_t\ge k^{-101}$. We establish the following conditional
estimate for one or two specified coordinates at their thresholds.
For two coordinates the labels must be distinct. Let $b$ be
their correlation and suppose $b\ge-1+\xi$ with a small fixed
$\xi>0$. If there is just one coordinate the same argument
uses a scalar variance of one. Given these values the chance
of satisfying all the other remaining constraints is at most
\begin{equation}\label{eq:branchfacecost}
                       p_t(1+O(k^{-1/6})).
\end{equation}
It is equal to $p_t(1+O(k^{-1/6}))$ if every other coordinate
has correlations of absolute value at most $\eta$ to the
specified ones. Here $\eta>0$ is a sufficiently small fixed
constant depending on $\xi$.

Indeed omit the selected coordinates and their neighbors with
correlations exceeding $\eta$ in absolute value. The number
omitted is $O_\eta(1+\max_i\rho_i)=O_\eta(k^{1/2})$.
The probability of the reduced constraints before conditioning
differs relatively from $p_t$ by $O(k^{-1/2+o(1)})$.
To see this, use the subgaussian bound under convex conditioning
and the small mean in Lemma~\ref{lem:insidefaces} on the reduced
constraints to bound each deleted constraint's failure probability by
$\lessapprox k^{-1}$. For the reduced constraints conditional on
the specified values in $[-30d,30d]$, the new unit normals are
the normalized projections off the span of the conditioned
normals. The thresholds are at least $0.99d$, by taking $\eta$
small. Orthogonal projection decreases the original matrix
in the positive semidefinite order and the diagonal rescaling
is bounded. Thus the new Gram matrix has squared Frobenius
norm $O(k)$. The sum of absolute
regression coefficients in any of the specified variables is
$O_\xi(k^{3/4})$ by \eqref{eq:exactrows}. Therefore the logarithm
of this conditional probability varies by at most
$k^{3/4-0.99^2+o(1)}$ on this square by
Lemma~\ref{lem:insidefaces} and differentiation of the thresholds.
One can work first with $t<1$ so the density is nonsingular.
Averaging in the specified coordinates, whose joint law has
tail outside the square at most $k^{-800}$, proves the estimate.
Restoring conditions can only decrease the probability, and
for the equality case no other constraints were removed.

Differentiate the box probability in $t$. Every changing pair
of scalar coordinates has two distinct labels $i,j$ and contributes
its covariance derivative, of magnitude at most $|D_{ij}|$,
times its bivariate density at the thresholds times the conditional
probability just estimated. For $b<-1+\xi$ the two positive high
thresholds give density at most $k^{-300}$ by choosing $\xi$
small, by the explicit density even with the determinant factor.
These terms need no conditional estimate. For $b\le1/2$ and
$b\ge-1+\xi$ the density is $\lessapprox k^{-4/3}$.
When $|D_{ij}|\le1/L$ it is $\lessapprox k^{-2}$.
There are at most $O(L^2\mathcal E)$ other pairs in the latter
split, and $\sum |D_{ij}|\le k\sqrt{\mathcal E}$. Hence
\begin{equation}\label{eq:branchroughbox}
 |\partial_t\log p_t|\lessapprox
        k^{-1}\sqrt{\mathcal E}+k^{-4/3}\mathcal E+k^{-100}.
\end{equation}
The right side is $o(1)$ by \eqref{eq:branchinput}. Integrating
from $0$ excludes a first drop below $k^{-101}$ and proves the
bound on the entire path. Continuity gives the endpoint even
for a singular covariance, since each individual threshold has
zero Gaussian mass. The deleted constraints can be restored at
either end with relative cost $\lessapprox N_+/k$, by the same
subgaussian argument. When the thresholds are all $x$ with
$1\le kP(x)\le40L$, this cost is $O(L^2 N_+/k)$ since the
conditional mean is $O(k^{-1/4+o(1)})$ and
$\exp(-x^2/2)\le C d L/k$. At these equal thresholds the
initial lower bound holds for both lists, since
$B_r(x,x)^k\ge\Phi(x)^{2k}$ for $r>0$. For
\eqref{eq:branchboxsmooth} the thresholds are
$(y_*-r Z_i)/\sigma$. Their independent probability is
$e(1+O(k^{-1/2+o(1)}))$ typically, by
Lemma~\ref{lem:finetypical} at scale $r^2$ and the logarithm
of the product. Since $N_+\le 2\mathcal E$, this proves
\eqref{eq:branchboxsmooth}.

\subsubsection{Cancellation at equal thresholds}

Call a label good if $|D_{ij}|\le\eta/4$ for all $j\ne i$.
At most $O_\eta(\mathcal E)$ labels are not good. All correlations
of a good label with other scalar coordinates are at most
$\eta$ in absolute value, including a second copy of its own
label for sufficiently large $k$. For $|D_{ij}|\le1/L$ the
bivariate density in the preceding derivative is
$\varphi(x)^2+O(k^{-2+o(1)}|D_{ij}|)$. On pairs of good
labels the conditional multiplier after division by $p_t$
is $1+O(k^{-1/6})$. Thus the sum of errors in replacing the
multipliers by one and the densities by $\varphi(x)^2$
on these pairs is
\[
       \lessapprox k^{-1-1/6}\sqrt{\mathcal E}
                                    +k^{-2}\mathcal E .
\]
The sum of $|D_{ij}|$ on pairs meeting a label which is not
good is at most $C_\eta k^{1/2}\mathcal E$ by Cauchy--Schwarz.
The analogous sum on $|D_{ij}|>1/L$ is at most $L\mathcal E$.
Thus both their actual derivative costs (using the stronger
density bound on $|D_{ij}|\le1/L$) and their contributions
to the constant-density replacement are bounded by
$k^{-1-1/10}\mathcal E+O(k^{-100})$. This includes the
\emph{missing} terms of the replacement on deleted labels.
After this replacement each choice of the two observation
indices gives a constant times $\sum_{i\ne j} D_{ij}$.
This sum vanishes by centering, $D\mathbf1=0$, and the zero
diagonal. This proves the probability assertion after integration
and restoration of the deleted labels.

For \eqref{eq:branchboxscore}, use the same argument on the
one-list interpolation with the integrand
$G=\partial_z^j H(z,Z)$ retained. Typically under every interpolating law we have, uniformly
on the stated range,
\begin{align}
 G&=h_0^{(j)}(z)+O(k^{-1/2+o(1)}),&
        |h_0^{(j)}(z)|&\le C'(1+d)^j,\nonumber\\
 |(D\nabla G)_i|&\lessapprox k^{-3/4}\sqrt{\rho_i},&
 \left|\sum_{i,l}D_{il}\partial_{il}G\right|
                     &\lessapprox k^{-3/2}\sqrt{\mathcal E}.
                                                        \label{eq:branchG}
\end{align}
These are the product estimates of Section~\ref{sec:exactcommon}
with scale $r$ instead of $r/\sqrt\theta$. In detail, integrate
first on $d-4\ell/d\le v\le C'd$ with $C'$ fixed large. The
product equals $\Phi(v)^k(1+O(k^{-1/2+o(1)}))$, the denominator
is $1+O(k^{-1+o(1)})$, and $\Phi(v)^{k-1}$ gives $h_0$.
Its derivative bound follows by Lemma~\ref{lem:onescore}.
The first coordinate derivatives are the product times a
vector of inverse hazards multiplied by $-r/\sigma$, the mixed
ones the product times the corresponding pair of factors.
Use \eqref{eq:exactDU}--\eqref{eq:exactDUD} with matrix $D$
and list of covariance $I_k+tD$. The same bounds hold since
the row sums still vanish and the covariance estimate in the
mean calculation gains a factor $t$. Integrate the ratios as
in \eqref{eq:exactHtyp}. The lower tail of the integral retains
all but at most two constraints, and the upper tail can be
discarded to any fixed polynomial precision. Globally all
quantities needed here, including fixed derivatives, have at
most polynomial growth in $k$ and $\max_i|Z_i|$, as follows
by retaining one factor at negative $v$ in \eqref{eq:branchscore}.

For clarity, the same typical estimates can be used at a
specified one- or two-coordinate boundary with $b\ge-1+\xi$.
Couple the conditional list with an unconditioned one by
Gaussian regression. The changes are bounded by $O_\xi(d)$
times the sum of the corresponding one or two absolute covariance
columns on a typical set. Their total is $O_\xi(d k^{3/4})$,
so for $G$ the bound $O(k^{-1/4+o(1)})$ in the first line
suffices there. For $(D\nabla G)_i$ at a single boundary $i$,
the change in the vector of hazards costs at most
$k^{-1+o(1)}\rho_i$ in the $i$th row by differentiation.
This is covered by $k^{-3/4+o(1)}\sqrt{\rho_i}$.
All omitted conditional tails have arbitrarily small polynomial
cost by increasing the exceptional powers. At $b<-1+\xi$,
conditional means at the two equal thresholds have at most
polynomial growth in $d,(1+b)^{-1}$. The bivariate density
absorbs these factors by reducing $\xi$ if necessary.

Differentiating the expectation with the constraints gives
three terms by Gaussian integration by parts. With both derivatives
on the constraints use the preceding cancellation with the
common factor $h_0^{(j)}(z)$. The new error is bounded by
$k^{-1/4+o(1)}$ times the unsigned estimate
\eqref{eq:branchroughbox} times $p_t$. With one derivative on a
constraint the sum is bounded by
\[
           p_t\,k^{-1+o(1)}\sum_i k^{-3/4}\sqrt{\rho_i}
                  \lessapprox p_t k^{-5/4}\sqrt{\mathcal E}
\]
by \eqref{eq:branchfacecost}. With neither derivative on a
constraint use the last estimate of \eqref{eq:branchG}. These
rules follow by differentiating smooth approximations to the
indicators, or from the heat equation integrated by parts on
the rectangular region. For a deleted label there is no boundary
term, but the derivatives of the integrand on all labels are
still present, so the sums with $D$ are complete. Restore the
omitted constraints using the typical bound on $G$.
This proves \eqref{eq:branchboxscore}.

Finally on $B$, integrate $H(M,Z)$ backwards from $y_*$ using
$1_{B_x}\partial_x H(x,Z)$. One may stop at $kP(x)=40L$ with
error $O(k^{-20})$ by the box probability bound and
$0\le H(M,Z)\le1/s$. Apply \eqref{eq:branchboxscore}. The
two-observation probability at $y_*$ in the independent model
is $O(e^2)$ by \eqref{eq:oneprod} or the two-box calculation.
As $e/s$ is bounded, these estimates give
\eqref{eq:branchboxfunctional}.
\qed

\subsection{Filling the exceptional cell and removing it again}
\label{sec:branchfill}

Set $R_i=E1_{\{I=i\}}$ and $F_i=f_i+R_i$. The vector $F$ is
a partition of the full space into $k$ ordinary cells. Its
quotas may be unequal. We first compare $F$ with the ordinary
simplex and then subtract the contribution of the filled region.
Recall $R$ in \eqref{eq:branchmean}, of mean $e/k$.
Use the independent comparison of Section~\ref{sec:exactstart}
for the $k$ ordinary axes with $\widetilde F_i$ in place
of $\widetilde f_i$. Thus $\delta_i=\widetilde F_i-g_i$,
$e_i=\langle\delta_i,K_i\delta_i\rangle/J$,
$\bar e=k^{-1}\sum_i e_i$, and $S_0,\mathcal C$ retain their
definitions. Put
\[
     p_{\rm out}=\PP(E,\ M>y_*+1/(Ld)),\qquad
     \mathcal A=2\sum_{i<j}
             \{\mathcal G(D_{ij})-\mathcal D(D_{ij})\}.
\]

\begin{proposition}\label{prop:branchfill}
With some absolute $c>0$,
\begin{align}
 \frac{S_r(f)}s+\frac{\bar e}2+\mathcal A
    &\le \frac{s_k}s+\frac{k S_r(R)}s+
                \mathcal F_C(E)\nonumber\\
   &\hspace{7mm}+O(k^{-2-c}(1+\mathcal E)+k^{-c}p_{\rm out}),
                                           \label{eq:branchfill}\\
 \mathcal A&\ge\frac{c r}{k^2}
        \big(\mathcal E+N_+\exp(c\theta L)\big).          \label{eq:branchstrong}
\end{align}
The estimate \eqref{eq:branchfill} only requires the input
bounds of Lemma~\ref{lem:branchinput}, \eqref{eq:exactmax}
and the indicated balance of $f$.
\end{proposition}

\subsubsection{The ordinary removals}

Put $b_0=k^{-2-0.0006}+k^{-0.0006}p_{\rm out}$.
We first prove
\begin{align}
   \frac1s\sum_i S_r(R_i-R(Z_i))
        +\frac1k\sum_i |k\E F_i-1|^2&\le b_0,
                                                    \label{eq:branchR}\\
        \frac1s\sum_i S_r(R_i)&=\frac{k S_r(R)}s+
                                O(b_0+k^{-1+o(1)}\sqrt{b_0}).
                                                    \label{eq:branchR2}
\end{align}
For the energy estimate first take the box removals
$1_{B}1_{\{I=i\}}$. Use the good labels of Section~\ref{sec:branchboxes}.
For $kP(z),kP(z')$ between $kP(y_*)$ and $40L$, condition on
the projections of label $i$ at the two observations taking
values $z,z'$, respectively. For a good label, the conditional
probability of winning in both lists is
\[
             \Phi(z)^{k-1}\Phi(z')^{k-1}(1+O(k^{-0.002})).
\]
For one list the corresponding probability is
$\Phi(z)^{k-1}(1+O(k^{-0.002}))$. Indeed the unconditioned
probability for the two boxes with thresholds $z,z'$ is
$B_r(z,z')^k(1+O(k^{-0.003}))$ by \eqref{eq:branchroughbox}
and restoration of omitted labels, since
$\mathcal E\le k^{0.996}$. Moreover
$B_r(z,z')^k=(\Phi(z)\Phi(z'))^k(1+O(k^{-1+o(1)}))$
by the joint upper-tail estimate. Use the conditioning proof
of \eqref{eq:branchfacecost}, now with the two copies of
the same label. Their correlation is $r=o(1)$, so the proof
applies, with no other neighbors removed for a good label.
This argument uses the full list with any previously deleted
labels restored. For a bad label the upper bound with the same
relative precision follows by omitting the strong neighbors
when conditioning. Ties do not affect the upper bound.
The one-list probability at the first observation stays the
same when we additionally condition on the copy of $Z_i$
at the second, by Gaussian regression.

Integrate against $d\gamma_r(z,z')$ on this square, of mass
$\lessapprox k^{-2}$. For good labels the three terms in
the square of the smoothed norm have their common leading
term canceled. The cost per good label is at most
$k^{-4-0.002+o(1)}$ before division by $s$, since both powers
of $\Phi$ are $O(e)$. For the $O(k^{0.996})$ bad labels it
is $\lessapprox k^{-4}$. Below the square a winning coordinate
requires a maximum below the lower cutoff, of probability
$O(k^{-40})$, and the scalar $R$ has the same bound there.
To change the box to $E$, first make the changes with
$M\le y_*+1/(Ld)$. Each of these sets on axis $i$ has mass
$\lessapprox k^{-2}$ by integrating the single-face estimate above
up to this slightly larger threshold, at which the box has
probability $O(e)$ by Proposition~\ref{prop:branchboxes}.
The sum of their masses is at most $e k^{-0.0008}$.
Therefore the sum of their energies divided by $s$ is
$\lessapprox k^{-2-0.0008}$ by applying $q^{2\alpha}$
to each mass $q$, retaining one factor $q$ in the sum.
For the rest use $p_{\rm out}^{2\alpha}/s
\lessapprox k^{-0.0008}p_{\rm out}$ since
$p_{\rm out}\le e k^{-0.0008}$. Positivity bounds the sum of
the energies by the energy of the total absolute change.
This gives the first estimate since the mean errors are
controlled by the constant degrees with multiplier $sk=k^{o(1)}$,
using $\E R=e/k$. For the second, expand the square around $R(Z_i)$ and apply
Cauchy--Schwarz using $k S_r(R)/s\lessapprox k^{-2}$.
In particular for independent axes and a permutation-invariant
event within $e k^{-0.0008}$ of its box, the second estimate
has error $O(k^{-2-0.0002})$ even without a bound on
$p_{\rm out}$ other than the mass discrepancy. Indeed all
changes are then equidistributed among the winners, so the
first argument applies to every change.

\subsubsection{The ordinary comparison with a common subtraction}

We give the modifications to the relative comparison, specifying
the precision because the term $k S_r(R)/s$ cannot be discarded.
In this subsection $H_{\rm com}$ denotes the common score
\eqref{eq:exactcommon}, to distinguish it from \eqref{eq:branchscore}.
Use $H_{\rm com}-b$ in the comparison of the two maxima, where
\[
                        b(z)=T_r R(z)/s .
\]
Set $\xi=\bar e+\mathcal E/k^2+b_0$.
We claim that
\begin{align}
 \frac{S_r(F)-s_k}s-\frac2s\sum_i\langle\delta_i,K_i R\rangle
                  +(1-o(1))\bar e
       \le -\mathcal A+O(k^{-2-c}(1+\mathcal E)+k^{-c}p_{\rm out}).
                                                     \label{eq:branchord}
\end{align}
Here $R$ denotes the function of the single coordinate $z$
in each pairing. First note that on $|z|\le200d$,
$\|b\|_{C^2}\lessapprox k^{-1}$, by integrating on
$kP(v)\le40L$ and using the bound on $R$ below this range.
Indeed the conditional density of $v$ on the retained range is
$\lessapprox k^{-1}$ and $R=O(k^{-1})$ there. The derivatives
cost powers of $L$. Globally $|b|\le1/s$.

Proposition~\ref{prop:exactpairs} holds with the bound
$\max_i e_i\le k^{-0.0012}$ instead of $k^{-0.015}$.
Its proof uses only $\mathcal E=O(k)$ and
\eqref{eq:exactrows} for the matrix estimates. For the last
assertion use \eqref{eq:branchinput} and \eqref{eq:branchR}
with $S_r(R)/J\lessapprox k^{-2}$. The constrained gradient
in \eqref{eq:exactlag} now holds for $f_i$ alone. The extra
term from $R_i$ in the projected moment of
\eqref{eq:exactL} has mean square over the labels
$\lessapprox b_0$, using \eqref{eq:branchR},
the degree-one bound of Lemma~\ref{lem:exactlinear} and the
zero transverse moment of $R$. Along the last direction of
that lemma the original identity is exact for $F_i$, since
the common coordinate affects neither $I$ nor $E$.
Thus \eqref{eq:exactlinear} and \eqref{eq:exactlam} hold with
their error terms increased by $O(k^{o(1)}b_0)$.

Use the scores of Proposition~\ref{prop:exacttest} less $b$,
with $\delta_i$ defined from $F_i$. The subtraction changes
the reward difference by exactly
$-\sum_i\langle\delta_i,K_i R\rangle/s$.
The contribution of removing the constant in the transverse
test of that proposition is now bounded by
\[
    k^{o(1)}\sqrt{\bar e}\,
        (k^{-5/4}\sqrt{\mathcal E}+\sqrt{b_0})
\]
by \eqref{eq:branchR} and \eqref{eq:exactmeans}.
The new error in the linear correction is at most
$k^{o(1)}\sqrt{b_0\xi}$ by Cauchy--Schwarz
and the amended moment estimate. Thus both are
$o(\bar e)+O(k^{-2-c}(1+\mathcal E)+k^{-c}p_{\rm out})$.
The central estimate \eqref{eq:exactcentral} for $l_i^*$
is unchanged since it uses just the individual $e_i$ and
$b_i^*$. For the common linear part use $\xi$ in
\eqref{eq:exacttestsize}. The new uniform bound for the
individual perturbations and their derivatives on the working
interval is $k^{-0.0005}$ for large $k$.

Apply Proposition~\ref{prop:exactprices} with this precision.
For detail, all cutoffs there are absolute with errors at most
$k^{-600}$, now permitted even at zero original error.
Use $H_*-b$ as the increasing convex base there, with the same
derivative bounds, and $k^{-0.0004}$ in the short interval in
the proof of \eqref{eq:exactrewards} instead of $k^{-0.006}$.
The separation below the working interval holds since $b\ge0$
and it is small on the interval. The bounds
\eqref{eq:exactlevels}--\eqref{eq:exactden} use the same
quantiles for the base raw maximum. The change of its tangent
term from $b'$ costs
$\lessapprox k^{-5/2}\sqrt{\mathcal E}$ by the bound on $(J^0)^\top D J^0$ below
\eqref{eq:exactden}, integrated against the product of
distribution functions and $|b'|$. All other errors in that
argument are $o(\bar e)+O(k^{-1/8}\xi)$ on the upper side.
Combining with \eqref{eq:exactpairs} and
\eqref{eq:exacttangentvalue} now gives \eqref{eq:branchord}.

\subsubsection{Subtracting the contribution on the exceptional event}

For $z=Z_i$ write
\[
           A_i(X)=\E[B_i(Z_i,P_i W)\mid X],\qquad
                  B_i=K_i g_i/s .
\]
Then typically
\begin{equation}\label{eq:branchAi}
    |A_i-H(Z_i,Z)|\lessapprox b_i^*,
    \quad b_i^*=(k^{1/4}\sqrt{\rho_i}+\rho_i)/k+
                                       k^{-3/2}\sqrt{\mathcal E}.
\end{equation}
In fact in \eqref{eq:exactB} averaging the transverse $W$ at
fixed $X$ gives, with $d_i=(D_{il})_{l\ne i}$ as a column,
\[
   \mu_l=r Z_l+(\theta v-rZ_i)D_{il},\qquad
   \Sigma=\sigma^2 I+(\theta-r^2)D_{-i,-i}
                                      +(r^2-\theta^2)d_i d_i^\top
\]
when the integration variable of the winning density is $v$.
The comparison product has means $rZ_l$ and covariance
$\sigma^2 I$. These are precisely the mean, off-diagonal
and rank-one changes estimated after \eqref{eq:exacttilt},
with no tilt needed. The independent noise variance is at
least $1-\theta$. The proof there, using \eqref{eq:exactDU}
and \eqref{eq:exactDUD} for the list $Z$, proves
\eqref{eq:branchAi}. On $M\le y_*+1/(Ld)$,
the masses of the individual removals are $\lessapprox k^{-2}$
by the same face bound used above. On the remainder use
$\max b_i^*\lessapprox k^{-1/2}$. Thus by Cauchy--Schwarz and
$\sum_i(b_i^*)^2\lessapprox k^{-3/2}\mathcal E$,
\[
 \left|\sum_i\E R_i(A_i-H(Z_i,Z))\right|
    \lessapprox k^{-9/4}\sqrt{\mathcal E}
                 +k^{-1/2}p_{\rm out}+k^{-10}.
\]
The atypical cost uses $|A_i|,H(Z_i,Z)\le1/s$.

Expand the ordinary stability at $F$ using $f_i=F_i-R_i$.
In the pairing of $\delta_i$ with the conditional smoothing
of $R_i$ replace the latter by $R$, at a cost at most
$\sqrt{b_0\bar e}$ in units of $s$, by
\eqref{eq:branchR} and the semigroup identity. Thus
\begin{align*}
 S_r(f)/s={}&S_r(F)/s-\frac2s\sum_i\langle\delta_i,K_i R\rangle
        +k S_r(R)/s+\mathcal F_C(E)\\
       &+o(\bar e)+O(k^{-2-c}(1+\mathcal E)+k^{-c}p_{\rm out}).
\end{align*}
Use \eqref{eq:branchord} to prove \eqref{eq:branchfill}.
For \eqref{eq:branchstrong} the first term is
\eqref{eq:fineGdom}. For $D_{ij}>1/2$ integrate the derivative
comparison in that proof over $[1/4,1/2]$. There the difference
of the two density ratios on $d/2\le x,y\le3d$ is at least
$\exp(c\theta L)$ for small $c>0$ since $r/\theta\to0$.
The same omitted tails are negligible. This proves the second
term and completes the proposition.
\qed

\subsection{The fluctuation of the exceptional threshold}
\label{sec:branchfield}

The gain from correcting the box can exceed the loss from a
bounded number of distorted angles.
We find this correction by linearizing the score difference
at the box boundary. The resulting equation for the displacement
$w$ is $(b-aT_r)w=U$. Its quadratic contribution to
\eqref{eq:branchfunctional} will be $e\,\E_C[wU]$.

Write
\[
       \ell_0=k\varphi(y_*)/\Phi(y_*),\qquad
       b=h_0'(y_*)/\ell_0,\qquad
       v=\ell_0(M-y_*),\qquad \lambda=h_0(y_*)-a .
\]
Here $\ell_0\asymp Ld$, $b\asymp r/L$ by
Lemma~\ref{lem:onescore}, and $a/b$ tends to zero faster than
every negative power of $L$. Put
\begin{align}
 p_y(z)&=\Phi((y-rz)/\sigma),\qquad
        l_y(z)=p_y(z)/\Phi(y)-1,\nonumber\\
 A(z)&=a\,l_{y_*}(z)-
  \frac1s\int_{x_0}^{x_1}\varphi_\sigma(y-r y_*)\Phi(y)^{k-1}
                                                l_y(z)\,dy,
                                                    \label{eq:branchA}\\
 U&=\sum_i A(Z_i),\qquad
 w=(b-aT_r)^{-1}U=\sum_i A_1(Z_i),\qquad
            A_1=(b-aT_r)^{-1}A ,                    \label{eq:branchw}
\end{align}
where $x_0=d-4\ell/d$, $x_1=30d$. In $A_1$ the operator
acts on the line. This representation is valid even if $C$
is singular, since $T_r$ on the input commutes with pullback by
a unit projection. The inverses are convergent geometric
series on every $L^p$, including $L^\infty$.
Both univariate functions are centered.

\begin{lemma}\label{lem:branchfield}
For each fixed $p\ge2$, the $L^p$ norms of $A,A_1$ and of
any fixed number of their derivatives are $\lessapprox k^{-1}$.
Their suprema on $|z|\le C'd$ have the same bounds, for
any fixed $C'$. Moreover
\begin{align}
  \|U\|_p+\|w\|_p+
       \|\,|\nabla w|\,\|_p &\lessapprox k^{-1/2}, \label{eq:branchgrad}\\
  |(\E_C-\E_\circ)[wU]|&\lessapprox k^{-2}\mathcal E.
                                                    \label{eq:branchlaw}
\end{align}
Here $\E_\circ$ uses the same functions on independent
coordinates. Typically, with $\widehat B=\{v\le w\}$,
\begin{align}
 Z_*&=\lambda-H(M,Z)+T_r B/s+aT_r w, \nonumber\\
 Z_*&= b(w-v)+O\left(k^{o(1)}
       \{v^2+k^{-1/2}|v|+k^{-1}(1+\mathcal E)\}\right)
                                      \quad(|v|\le1).\label{eq:branchlin}
\end{align}
Typically $c b\ell_0\le\partial_x H(x,Z)\le C b\ell_0$
throughout $|x-y_*|\le1/\ell_0$, with $Z$ held fixed.
For every $Z$ the function $H(\,\cdot\,,Z)$ is increasing
on the whole line.
\end{lemma}

\begin{proof}
The bound on $l_y$ and its derivatives is $\lessapprox k^{-1}$
on the indicated ranges, since $r=o(1)$ and $\Phi(y)$ is
bounded away from zero. Outside the scalar cutoff all
these functions are bounded by constants depending on the
derivative order. The integral of the weight in
\eqref{eq:branchA} is bounded. These facts also prove the
bounds after applying the geometric series since $T_r$
takes a bounded function with the stated cutoff estimate
to one satisfying the same estimate by Gaussian tails,
and differentiation of $T_r$ adds a factor $r$.
In particular the functions and their fixed derivatives are
globally bounded by $k^{o(1)}$.

For the gradient and function bounds use
Lemma~\ref{lem:finetypical} with scale $r^2$, integrating
in $y$ against the bounded total weight. More explicitly the
sum of the centered $l_y(Z_i)$ has squared norm
$\lessapprox k^{-1}$ by expanding the pair probability in
the correlation $r^2 C_{ij}$ and using $D\mathbf1=0$ and
$\operatorname{tr} C^2=O(k)$. For the gradients the
covariances of the $l_y'$ terms are multiplied by $C_{ij}$,
and their common mean contributes its square times
$\mathbf1^\top C\mathbf1=k$. Higher norms use the same
estimate at $\sqrt{p-1}\,r$ and hypercontractivity.
The bounds are uniform on $[x_0,x_1]$ by the same density
calculation as in that lemma. This proves the estimates for
$U$ and its gradient. Sum the geometric series, using
$\nabla T_r=r T_r\nabla$, to obtain \eqref{eq:branchgrad}.
By the univariate Hermite expansion the difference of the
expectations in \eqref{eq:branchlaw} is a sum of the terms
of degree at least two off the diagonal, since centering
cancels the first-degree sum. Each is bounded in absolute sum over degrees
by $D_{ij}^2\|A\|_2\|A_1\|_2$ as claimed.

Typically uniformly on the same $y$ range,
\[
 \prod_l p_y(Z_l)=\Phi(y)^k
        \left(1+\sum_l l_y(Z_l)+O(k^{-1+o(1)})\right).
\]
This uses the bound on the sum just proved, uniformly by
one more derivative, and the bound on the largest summand.
On $|x-y_*|\le1/\ell_0$, replacing the extra factor
$\Phi(y)/p_y(x)$ by one costs $\lessapprox k^{-1}$, including
two derivatives in $x$. The integrals outside $[x_0,x_1]$
cost $O(k^{-50})$ by the tails in \eqref{eq:exactHtyp}.
In particular $H(x,Z)-h_0(x)$ and its first two $x$
derivatives are $\lessapprox k^{-1/2}$ typically.
At $x=y_*$ the product expansion and
\eqref{eq:branchboxsmooth} give
\[
      \lambda-H(y_*,Z)+T_r B/s=U+O(k^{-1+o(1)}(1+\mathcal E)).
\]
Since $U+aT_r w=bw$, Taylor's formula gives
\eqref{eq:branchlin}. The derivative bounds use the estimates
in Lemma~\ref{lem:onescore} and monotonicity of the inverse
Mills ratio in \eqref{eq:branchscore}.
\end{proof}

\subsubsection{Tests on the moving faces}

Here is a transfer estimate at a single height of the maximum.
It will be applied to functions of the field $w$, whose
restriction to a face can involve every coordinate. Write
$\langle g\rangle_x$ for the integral of $g$ on the faces
of $B_x$ against Gaussian area divided by $F_M'(x)$,
where $F_M$ is the distribution function of $M$.
Repeated normals are counted just once. In particular
$\E g\,1_{\{M\in dx\}}=\langle g\rangle_x F_M'(x)\,dx$.
The following assertions for heights can be taken almost
everywhere.
Fix $\zeta=10^{-6}$ and put $W_0=\sqrt k\,w$.
For $|t|\le 2 k^\zeta$, $x=y_*+t/(\sqrt k\,\ell_0)$, let
$g$ be of the form
\[
           g=\phi(W_0)T_{\sqrt r}\psi,\qquad
            \|\psi\|_2\le1,\qquad
              |\phi|+|\phi'|\le k^{10\zeta}.
\]
For Lipschitz tests the derivative bound is understood
almost everywhere. Then
\begin{align}
 F_M'(x)&=e\ell_0(1+O(k^{-0.002})),\qquad
 |\langle g\rangle_x-\E g|\le k^{-0.001}.             \label{eq:branchtransfer}
\end{align}

We give details of the conditioning in this estimate.
For a good $i$, conditional on $Z_i=x$, the chance of
the remaining constraints is $F_M(x)(1+O(k^{-1/6}))$
by \eqref{eq:branchfacecost}. For a bad $i$ use just the
upper bound. Since their number is $O(k^{0.996})$,
Proposition~\ref{prop:branchboxes} gives the first estimate
in \eqref{eq:branchtransfer}. Indeed the density on each
face is $\varphi(x)$ times the conditional probability and
$F_M(x)=e(1+O(k^{-0.003}))$.
The contribution of the bad labels to a test average is at
most $k^{-0.004+10\zeta+o(1)}$. To verify this, on $Z_i=x$
the $L^p$ norm of $T_{\sqrt r}\psi$ is $\lessapprox1$ for
any fixed $p$ by the row estimate in
Theorem~\ref{thm:insidetransfer}. Use H\"older with the
conditional probability upper bound, then take $p$ arbitrarily
large. This argument also permits arbitrary fixed powers of
$W_0$ in place of the bounded factor at a cost $k^{o(1)}$.
Indeed conditioning on one coordinate $Z_i=x$, $|x|\le3d$,
changes $W_0$ in $L^p$ by at most
\[
      k^{-1/2+o(1)}(1+\textstyle\sum_{l\ne i}|D_{il}|)
\]
by the univariate derivative estimates. For a bound uniform
even on bad labels, expand to second order. The linear change
is bounded by
$k^{-1/2+o(1)}(1+k^{1/4}\sqrt{\rho_i})$
by \eqref{eq:exactDU} applied to $A_1'$.
The remainder is at most
$k^{-1/2+o(1)}(1+\rho_i)$. These are $\lessapprox1$,
also in each fixed moment, after using the cutoff and its
tails as in Lemma~\ref{lem:branchfield}.

For a good $i$, condition first on $Z_i=x$ and use the
identity \eqref{eq:insideOU} for the transverse polyhedron.
Its other unit normals are
$n_{il}=P_i u_l/\sqrt{1-D_{il}^2}$, $P_i$ projecting off $u_i$.
Its thresholds are at least $0.99d$, and its Gaussian mass
is at least $k^{-2}$. We claim that conditioning on this
polyhedron changes the expectation under $Z_i=x$ by at most
$k^{-0.1}$. Here is a detailed gradient estimate to justify
using \eqref{eq:insideOU} at such a face.

Write $G=T_{\sqrt r}\psi$. On the slice $Z_i=x$ we have
\begin{equation}\label{eq:branchslice}
       \|\,|\nabla W_0|\,\|_p+\|G\|_p+
                \|\,|\nabla G|\,\|_p\lessapprox1
\end{equation}
for every fixed $p$, also after conditioning on one additional
orthogonal unit coordinate of absolute value at most $4d$.
For $G$ use the one- or two-coordinate Mehler row norm after
splitting the operator as $T_{2\sqrt r}T_{1/2}$.
For the gradient of $W_0$, its square divided by $k$ is
$V^\top C V$ with $V_l=A_1'(Z_l)$. Before conditioning use
\eqref{eq:exactDUD} and the individual bounds, or
\eqref{eq:branchgrad}. The change in the vector $V$ upon
coupling with the slice has $\ell^2$ norm
$\lessapprox k^{-1}\|C\|_{\rm op}^{1/2}$ typically by
the second derivative bound and the projection of the list
on the two fixed directions. Multiplying by
$\sqrt{k}\|C\|_{\rm op}^{1/2}$ still gives $\lessapprox1$.
The same argument gives the moment bound by clipping with
arbitrarily large exceptional powers.

In summing directional derivatives over faces, the evaluation
point for the remaining one normal depends on the face.
We record how to use the square sum without interchanging
these points. For $W_0$ use the estimate
\begin{equation}\label{eq:branchgradrow}
 \|\partial_n W_0\|_p
 \lessapprox k^{-1/2}\left(
       \Big|\sum_b n\cdot u_b\Big|+
            k^{1/4}\Big(\sum_b |n\cdot u_b|^2\Big)^{1/2}\right)
\end{equation}
before any conditioning, for a fixed unit $n$.
This follows by the Gaussian $L^p$ Poincar\'e inequality
applied to the sum of $(n\cdot u_b)A_1'(Z_b)$, using
the second derivative bounds. The first conditioning on $i$
costs $\lessapprox k^{-1/2}
(\sum_b|n\cdot u_b|^2)^{1/2}(1+\rho_i)^{1/2}$ by
Cauchy--Schwarz on the increments. Conditioning next in
the direction $n=n_{il}$ costs
$\lessapprox k^{-1/2}\sum_b |n_{il}\cdot u_b|^2$ by
the same differentiation in that direction. Thus for $n=n_{il}$
the bounds, including both conditionings, sum to
$\lessapprox k^{3/4}$ over $l$ by
$\sum_b n_{il}\cdot u_b=(1-D_{il})/\sqrt{1-D_{il}^2}$
and $\sum_l\sum_b |n_{il}\cdot u_b|^2=O(k)$.
For $G$ use instead the Mehler row norm with
$\partial_{n_{il}}T_{1/2}\psi$ in the proof of
\eqref{eq:insidegrad}. The resulting $L^p$ bounds sum to
$\lessapprox k^{3/4}$ by Cauchy--Schwarz.
The same estimates apply in the face integrals of
\eqref{eq:insideOU}, with the transverse smoothing parameter
anywhere in $[0,1]$. In fact one may couple the unconditioned
transverse Gaussian to one whose normal coordinate is
$s' x_l+\sqrt{1-(s')^2}N$, $0\le s'\le1$, using a fresh
standard $N$ and the transverse threshold $x_l$.
The increment estimates for $W_0$ then use any fixed moment of
the normal displacements, and the row estimates for $G$ integrate
the extra Gaussian with a bounded factor. These arguments
justify the bounds even at endpoints by approximation.

Use the product rule on $g$. In \eqref{eq:insideOU}, each
normalized face coefficient after H\"older at a sufficiently
large fixed order is at most $k^{-0.99^2+o(1)}$, since the
mass is at least $k^{-2}$ and the face height is at least
$0.99d$. The sum just obtained, times $k^{10\zeta}$, proves
the claimed $k^{-0.1}$ bound. Smooth approximation of $\phi$
and of $\psi$ followed by the row estimates gives the same
conclusion for the stated tests.

Finally remove the single coordinate condition, averaged over
the good $i$. For $W_0$ the first-order and remainder coupling
bounds above sum to $\lessapprox k^{3/4}$ by
$\sum_i\rho_i=O(k)$, after division by $\sqrt{k}$ as in those
bounds. For $G$ integrate its derivative in $u_i$ from an
unconditioned normal coordinate to $x$. The same Mehler
row argument, now integrating over a segment of length
$O(d+|N|)$, gives a summed $L^2$ cost $\lessapprox k^{3/4}$.
Apply Cauchy--Schwarz to the product using the fixed moment
bounds, divide by $k$ and use the common face probabilities
up to relative $O(k^{-1/6})$. This proves
\eqref{eq:branchtransfer}.

\subsection{Optimizing the rare decision to the precision of the angle loss}
\label{sec:branchoptimum}

For the upper bound we allow an arbitrary change of the
exceptional event, including changes that use coordinates
orthogonal to every ordinary axis. In the independent model
a change of threshold alone realizes the bound to the required
precision.
\begin{proposition}\label{prop:branchopt}
With the quantities of Sections~\ref{sec:branchboxes} and
\ref{sec:branchfield}, for every event $E$ of mass $e$ such
that $\PP(E\triangle B)\le e k^{-0.0008}$,
\begin{align}
 \mathcal F_C(E)+c b p_{\rm out}
   &\le \mathcal F_C(B)+2\lambda(\PP_C(B)-e)
          +e\,\E_C[wU]\nonumber\\
   &\qquad +O(k^{-2-c}(1+\mathcal E)).
                                               \label{eq:branchopt}
\end{align}
For independent axes there is a permutation-invariant $E^\circ$
of mass $e$ within $e k^{-0.0008}$ of the box such that
\begin{equation}\label{eq:branchlower}
 \mathcal F_{I_k}(E^\circ)
    =\mathcal F_{I_k}(B^\circ)+e\,\E_\circ[wU]+O(k^{-2-c}).
\end{equation}
\end{proposition}

\subsubsection{Integration through a band}

For $|q'|\le1$ let $B(q')=\{\sqrt k\, v\le W_0+q'\}$,
so $B(0)=\widehat B$, and write $D(q')=1_{B(q')}-1_B$.
This use of $D(q')$ denotes a signed difference of indicators,
distinct from the matrix $D$. With $\zeta=10^{-6}$ as above,
\begin{align}
 \|T_{\sqrt r}(D(q')/e-w-q'/\sqrt k)\|_2
              &\le k^{-1/2-2\zeta},                    \label{eq:branchband}\\
 2\E_C D(q')(w-v)
     &= e\{\E_C w^2-(q')^2/k+O(k^{-1-2\zeta})\}.
                                                        \label{eq:branchband2}
\end{align}
To prove the first estimate pair against an arbitrary
$G=T_{\sqrt r}\psi$ with $\|\psi\|_2\le1$.
On $\sqrt{k}\,v=t$, use the coarea formula and
\eqref{eq:branchtransfer}. Outside $|t|\le2 k^\zeta$ the
signed difference vanishes except on $|W_0|>k^\zeta$, of
arbitrarily small polynomial probability by
\eqref{eq:branchgrad}. For the inside integral, first clip
$W_0$ to $[-k^\zeta,k^\zeta]$, at arbitrarily small polynomial
cost in the integrals by the same bound. Approximating
$1_{\{t\le W_0+q'\}}$ from both sides by linear ramps of
width $k^{-6\zeta}$ gives tests covered by
\eqref{eq:branchtransfer}, also when multiplied by $W_0-t$.
For a signed $G$ use $T_{\sqrt r}|\psi|$ to bound the absolute
error. After transfer the difference of the ramps integrates
in $t$ to at most $2k^{-6\zeta}$ for each $W_0$, so no density
bound on this field is needed. The cost even after multiplying
by $O(k^\zeta)$ is $O(k^{-5\zeta})$. Undo clipping in the
transferred integrals by \eqref{eq:branchgrad}. The changes of
density and conditional law in \eqref{eq:branchtransfer}
cost $O(k^{-0.001+12\zeta})$ in these scaled integrals.
We are left with the two elementary identities
\begin{align*}
 \int_{\mathbb R}(1_{\{t\le W_0+q'\}}-1_{\{t\le0\}})\,dt
       &=W_0+q',\\
 2\int_{\mathbb R}(1_{\{t\le W_0+q'\}}-1_{\{t\le0\}})(W_0-t)\,dt
       &=W_0^2-(q')^2 .
\end{align*}
Rescale by $e/\sqrt k$ or $e/k$. This proves
\eqref{eq:branchband}--\eqref{eq:branchband2}. In particular
\begin{equation}\label{eq:branchbandmass}
          \PP(B(q')\triangle B)\lessapprox e k^{-1/2},
\end{equation}
by the same integration with the absolute indicator
difference (or splitting the integral at $t=0$).

\subsubsection{An estimate for arbitrary changes to the threshold}

Let
\[
 P_1=|1_E-1_{\widehat B}|,\qquad
          \nu=\E P_1\min(1,|v-w|).
\]
We claim that
\begin{align}
 S_r(P_1)/s&\le o(b)\nu+O(k^{-10}),               \label{eq:branchtrace}\\
          2\E(1_E-1_{\widehat B})Z_*
      &\le -c b \nu+O(k^{-2-c}(1+\mathcal E)).
                                                       \label{eq:branchlinear}
\end{align}
Here $Z_*$ is the score difference in
\eqref{eq:branchlin}. On $|v-w|\ge1/2$ the first claim follows
by hypercontractivity from $\E P_1\le e k^{-0.0007}$,
since for a portion of mass $p$ one has
$p^{2\alpha}/s\lessapprox p k^{-0.0007}$.
For the remaining band omit atypical inputs of probability
$O(k^{-100})$ on which $\max |Z_i|>C'd$ or $|w|>1/10$,
increasing $C'$ if needed. They have negligible smoothed norm.
On any segment with $\max_l|Z_l|\le (C'+1)d$ the derivative of
$w$ in an ordinary unit direction $u_i$ has size
$\lessapprox k^{-1}(1+\sum_{l\ne i}|D_{il}|)\lessapprox k^{-1/4}$
by \eqref{eq:branchw}. On the chamber $I=i$, the derivative
of $v-w$ in $u_i$ is consequently at least $\ell_0/2$ in
this range. The chamber is an interval on each such line
and extends in its positive direction.

For $G=T_{\sqrt r}\psi$, $\|\psi\|_2\le1$, integrate first
along the $u_i$ coordinate. The argument of
\eqref{eq:onefiber}--\eqref{eq:oneshell}, with intervals
of length $h_1=L^{-10}$, now gives for this portion $P_2$
of $P_1$
\[
 |\E P_2 G|^2\le \frac{C\nu}{h_1\ell_0}
          \int_{B_{y_*+2/\ell_0}}(|G|^2+|\nabla G|^2)\,d\gamma .
\]
In detail the minimum distance cost on a fiber of mass $p$
in an interval is at least $c\ell_0 p^2/\sup\varphi$,
by monotonicity on the entire intersection of the chamber
and the coordinate bounds. The extended segments of length
$h_1$ stay in the same chamber, have comparable scalar density
and lie in the enlarged box since $\ell_0 h_1=o(1)$.
Their overlaps in the sum have bounded multiplicity.
This proves the displayed estimate also with repeated axes
by keeping only one such chamber.

The last integral is $O(e)$. Indeed the enlarged box has
probability $O(e)$ by Proposition~\ref{prop:branchboxes}, and
$T_{2r}$ of its indicator is at most $C e$ typically by
the proof of \eqref{eq:branchboxsmooth} at $2r$ and that
threshold. Restrict the box to the inputs with this bound.
The symmetric positive kernel restricted on both ends has
operator norm at most $C e$ by the row bound.
Apply this to $G,\nabla G$ after writing each as
$T_{\sqrt{2r}}$ of a bounded $L^2$ vector, as in
Proposition~\ref{prop:onetrace}. The exceptional set costs
$O(k^{-10})$ here by hypercontractivity. As $e/s=a$ tends to
zero faster than any power of $L^{-1}$, the first claim follows
by taking the supremum and combining the portions.

To check the second, freeze $Z$ and consider the score with
$x$ in place of $M$. At $x=y_*+w/\ell_0$ its absolute value
is typically at most
$d_1=k^{-1+o(1)}(1+\mathcal E)$ by \eqref{eq:branchlin}.
Here and below one may choose a deterministic upper bound of
the displayed order on a set with exceptional probability
$O(k^{-100})$. Its derivative as a function of
$\ell_0(x-y_*)$ is at most $-c b$ up to absolute scaled
argument one, and it is decreasing everywhere. Thus the
integrand is at most $-c b P_1\min(1,|v-w|)$, except for
an additional $C d_1$ on $|v-w|\le C d_1/b$.
This last band has probability at most
$k^{-1+o(1)}d_1+O(k^{-40})$.
In fact fix a winning label and the transverse coordinates.
On the good portion the fiber length is at most
$C d_1/(b\ell_0)$ as above. A point of this fiber has
$Z_i=y_*+O(1/\ell_0)$ and all other coordinates below
$y_*+O(1/\ell_0)$. At the fixed value $Z_i=y_*$, increasing
the other upper thresholds by $C'/\ell_0$ suffices since the
slopes $D_{il}$ have magnitude at most one. The transverse
probability is $O(e)$ by the upper bound
\eqref{eq:branchfacecost} for one coordinate (the proof
allows $O(1/\ell_0)$ changes in its conditioned value)
and the box estimate. The scalar density is
$\lessapprox k^{-1}$, so summing over the winners gives the
bound. Since $\mathcal E\le k^{0.996}$,
$k^{-1+o(1)}d_1^2\le k^{-2-0.003}(1+\mathcal E)$ eventually.
Atypical inputs cost $O(k^{-20})$ by the polynomial bounds and
the arbitrary exceptional power. This proves
\eqref{eq:branchlinear}. On the good set we also have
$|v-w|\ge c$ and $P_1=1$ on the event counted by $p_{\rm out}$,
since $\ell_0/(Ld)$ stays bounded below and $w=o(1)$.
Thus $p_{\rm out}\le C\nu+O(k^{-40})$.

\begin{proof}[Proof of Proposition~\ref{prop:branchopt}]
Put $D_E=1_E-1_B$. The exact quadratic identity is
\begin{align}
 \mathcal F_C(E)-\mathcal F_C(B)
   &=2\lambda(\PP_C(B)-e)
      +2\E D_E Z_*-e a S_r(w)
                         +S_r(D_E-e w)/s .             \label{eq:branchquad}
\end{align}
In the last term use \eqref{eq:branchband} at $q'=0$,
positivity and \eqref{eq:branchtrace} to bound it by
$o(b)\nu+O(k^{-2-c})$. In the linear term use
\eqref{eq:branchlinear} to replace $D_E$ by $D(0)$,
retaining the negative multiple of $b\nu$.
For $|q'|\le1$,
\begin{align}
    2\E D(q')Z_*&=e b\{\E w^2-(q')^2/k\}
                           +O(k^{-2-c}(1+\mathcal E)).
                                                     \label{eq:branchtest}
\end{align}
Indeed on the support of the difference, $|v|\lessapprox k^{-1/2}$
typically. The error in \eqref{eq:branchlin} there costs
$\lessapprox e k^{-3/2}(1+\mathcal E)$ by
\eqref{eq:branchbandmass}. Use \eqref{eq:branchband2}.
This proves the upper bound since
$b\E w^2-a S_r(w)=\E wU$.

At $C=I_k$, $\PP(B^\circ)=e$ exactly. The two choices
$q'=\pm k^{-\zeta}$ bracket this mass by \eqref{eq:branchband}
and $\E w=0$. One can adjust the threshold between them
to obtain mass $e$ by continuity, since on each open chamber
$\sqrt{k}\,v-W_0$ is analytic and nonconstant. Analyticity
of $A_1$ follows from \eqref{eq:branchA} and
$A_1=b^{-1}(A+aT_r A_1)$, and $A_1$ is bounded.
Take this event for $E^\circ$. It is permutation invariant.
For $|q'|\le k^{-\zeta}$ the extra square in
\eqref{eq:branchquad} is $O(k^{-2-c})$ by
\eqref{eq:branchband}, and the same error covers the
$(q')^2$ term in \eqref{eq:branchtest}.
This proves \eqref{eq:branchlower}.
\end{proof}

\begin{corollary}\label{cor:branchnear}
For an unrestricted maximizer as in
Theorem~\ref{thm:firstbranch}, one has
\begin{equation}\label{eq:branchnear}
                \mathcal E+k^2\bar e\le k^{-c}
\end{equation}
for some absolute $c>0$.
\end{corollary}
\begin{proof}
Use the independent candidate in \eqref{eq:branchidentity}.
The ordinary removals are $k S_r(R)/s+O(k^{-2-c})$
in total by the end of the proof of \eqref{eq:branchR2}.
Compare with \eqref{eq:branchfill} and
\eqref{eq:branchopt}. The term $O(k^{-c}p_{\rm out})$ is
absorbed by $c' b p_{\rm out}$. Use \eqref{eq:branchlaw}
and \eqref{eq:branchboxfunctional}. The resulting estimate is
\[
   \bar e/2+\mathcal A
       \le O\big(k^{-2-c}(1+\mathcal E)
                          +k^{-2}L^{10}N_+\big).
\]
Since $k^{-c}=o(r)$ and $L^{10}=o(r\exp(c'\theta L))$
for every fixed $c'>0$, \eqref{eq:branchstrong} absorbs
the terms involving $\mathcal E$ and $N_+$. Multiplying
by $k^2$ and decreasing $c$ proves \eqref{eq:branchnear}.
\end{proof}

\section{Exact identification of the first replacement}\label{sec:endpart}
Estimate \eqref{eq:branchnear} places the ordinary frame of a
maximizer near an orthonormal frame. It still allows arbitrarily
small deformations. To prove Theorem~\ref{thm:firstbranch} we
evaluate the curved rule on the actual list $Z$ and compare
the gain from reassigning points with three losses.
\begin{enumerate}
\item A change of covariance from $I_k$ to $C$ costs at least a
constant times $s r d^4\mathcal E/k^2$, where
$\mathcal E=\|C-I_k\|_{\HH}^2$. The ordinary pair integrals give
this cost after correction for the exceptional quota
in \eqref{eq:branchvalue}.
\item Changing the exceptional cell costs $\nu$, the integral
of the absolute score gap from its threshold over the disagreement
set. The trace estimate \eqref{eq:branchtrace2} bounds the
quadratic error relative to this integral.
\item The gap between the winning ordinary score and the one
chosen controls $s u_w$. Where the exceptional score is large
we also use half of $\nu$. The centering constraint controls
the first moments of these transfers and gives the quadratic
bound \eqref{eq:branchQT}.
\end{enumerate}
Finally we determine how much later the constant score
overtakes the simplex.\par

\subsection{A cancellation from permutation averaging}
\label{sec:branchperm}

Write $D=C-I_k$. Since
$\|D\|_{\rm op}\le\sqrt{\mathcal E}\le k^{-c/2}$, the list
$Z$ has a nonsingular density. To estimate its effect on the
value of the reference rule we may average over relabelings.
An additive error, however small, could hide a deformation
with still smaller $\mathcal E$.
The zero row sums of $D$ cancel the linear term, and averaging
also saves a factor $k$ in the higher terms. We will use the
unaveraged bounds for individual cells.

\begin{lemma}\label{lem:branchperm}
Write $D_\pi$ for the simultaneous permutation of rows and
columns of $D$ by a uniform random permutation $\pi$.
For any real matrix $Q$,
\begin{equation}\label{eq:branchperm}
  \E_\pi D_\pi=0,\qquad
  \E_\pi\langle D_\pi,Q\rangle^2
                \le C_1\mathcal E\|Q\|_{\HH}^2/k^2 .
\end{equation}
Consider $k$ independent standard Gaussian blocks of fixed
dimension $d_0$. Let $R_b$ be the density ratio of covariance
$(I_k+bD)\otimes I_{d_0}$ to the independent law.
Write $\overline R_b$ for its average in the permutations of
$D$, and $L_j$ for the coefficient of $b^j$ in $R_b$.
For each fixed $p\ge2$, uniformly for $|b|\le1$,
\begin{equation}\label{eq:branchdensity}
 \|\overline R_b-1\|_p\le C_p\mathcal E/k,\qquad
 \|\overline R_b-1-b^2\overline L_2\|_p
                       \le C_p\mathcal E^{3/2}/k .
\end{equation}
The same holds after an invertible linear change within
each block common to the numerator and denominator.
\end{lemma}

\begin{proof}
A pair entry has mean zero. Two off-diagonal entries of
$D_\pi$ have product mean of size $O(\mathcal E/k^v)$
when their two unordered edges meet $v$ distinct vertices.
For two or three vertices use the zero row sums, and for
four use the zero total sum after subtracting the other cases.
The absolute products of entries of $Q$ sum to at most
$C k^{v-2}\|Q\|_{\HH}^2$ for each pattern by Cauchy--Schwarz.
This proves \eqref{eq:branchperm}.

We record the tensor argument. Let $I_h$ denote the
homogeneous Hermite polynomial map on symmetric tensors of
order $h$ with $\|I_h(T)\|_2^2=h!\|T\|^2$.
Then
\[
 L_j=\frac{I_{2j}\big(\operatorname{Sym}((D\otimes I_{d_0})^{\otimes j})
                            \big)}{2^j j!}.
\]
This follows by pairing with the Gaussian exponential
$\exp(\langle z,X\rangle-|z|^2/2)$ and expanding
$\exp(b\langle z,(D\otimes I_{d_0})z\rangle/2)$.
Since $\sqrt{(2j)!}/(2^j j!)\le1$, the series converges
in $L^p$ by hypercontractivity for sufficiently small
$\sqrt{\mathcal E}$, with summands bounded by
$(C_p\sqrt{\mathcal E})^j$. Pairing with the exponentials
identifies the sum with the density. In particular, before
averaging, $\|R_b-1\|_p\le C_p\sqrt{\mathcal E}$ and
$\|R_b-1-bL_1\|_p\le C_p\mathcal E$. For $j\ge2$,
\[
 \|\E_\pi D_\pi^{\otimes j}\|^2
     =\E_\pi\langle D,D_\pi\rangle^j
     \le \mathcal E^{j-2}\E_\pi\langle D,D_\pi\rangle^2
     \le C_1\mathcal E^j/k^2 .
\]
The term of degree one in $b$ vanishes after averaging.
The tensor product with the fixed identity and symmetrization
cost at most $d_0^{j/2}$ in norm. Summing proves
\eqref{eq:branchdensity}.
\end{proof}

\subsubsection{An estimate for smoothed scores}

Let $\mathcal P_b g(z)=\E g(\sqrt r\, z+\sqrt{1-r}\,N_b)$
on $k$ coordinates, where $N_b$ is centered normal with
covariance $I_k+bD$. Use $\|\cdot\|_{2,C}$ for the norm
with input $Z$ of covariance $C$. For an event $A$ in the
independent model of mass $\mu\ge k^{-4}$, we claim that
\begin{align}
  \|(\mathcal P_1-\mathcal P_{-r})1_A\|_{2,C}
     &\lessapprox \mu\,\sqrt{\mathcal E}/k
                      &&\text{if $A$ is permutation invariant},
                                                   \label{eq:branchPc}\\
  \|(\mathcal P_1-\mathcal P_{-r})1_A\|_{2,C}
     &\lessapprox \mu\,(\sqrt{\mathcal E}/k+\sqrt{\rho_i})
                      &&\text{if permutations fixing $i$ preserve $A$}.
                                                   \label{eq:branchPi}
\end{align}

To see the first bound work initially in $L^2$ of the independent
input. In the expansion of $\mathcal P_b$ above, each coefficient
of degree $j\ge1$ in $b$ pairs $D^{\otimes j}$ with a tensor
$K_j(z)$ satisfying, for fixed $p,q>2$,
\begin{equation}\label{eq:branchtensor}
   \|\,|K_j|\,\|_p\le (q-1)^j
      \mu^{(1-1/q)/(1+(p-1)r)} .
\end{equation}
Indeed at fixed $z$ the norm is a supremum of the pairings
of $1_A(\sqrt r z+\sqrt{1-r}N)$ with the degree-$2j$
Hermite polynomial of a unit tensor divided by $2^j j!$.
Its $L^q$ norm is at most $(q-1)^j$.
Apply H\"older and then hypercontractivity to
$T_{\sqrt r}1_A$. By invariance the squared norm of each
contraction can be averaged over $D_\pi$.
The operator norm of the second moment of
$D_\pi^{\otimes j}$ is at most $C_1\mathcal E^j/k^2$, on the Hilbert space of
order-$j$ tensors over the matrix space.
For $j=1$ this is \eqref{eq:branchperm}. For $j\ge2$ its
nonzero spectrum is that of the Gram kernel on permutations
with probability measure. The absolute row integral is at
most $\E_\pi|\langle D,D_\pi\rangle|^j$, bounded as in the
proof of \eqref{eq:branchdensity}. Thus the sum in $L^2$
is at most $C_q\mu^{(1-1/q)/(1+r)}\sqrt{\mathcal E}/k$.
In $L^4$ the same bound without division by $k$ and with
$1+3r$ in the exponent follows directly. Interpolate to
$L^{2+\varepsilon}$ and apply H\"older with $R_1$, which
has bounded norms of every fixed order for all sufficiently
large $k$. Taking $q$ arbitrarily large and $\varepsilon$
arbitrarily small proves \eqref{eq:branchPc}, with
$k^{o(1)}$ multiplying the bound even for arbitrarily small
$\mathcal E$.

For \eqref{eq:branchPi} replace $D$ by $D'$ having zero row
and column at $i$ and all row sums zero. On distinct $l,h$
other than $i$ use
\[
             D'_{lh}=D_{lh}+(D_{il}+D_{ih})/(k-3)
\]
and keep the diagonal zero. Then
$\|D-D'\|_{\HH}\le C\sqrt{\rho_i}$.
The change of the contractions in \eqref{eq:branchtensor}
costs at most $C j(C\sqrt{\mathcal E})^{j-1}\sqrt{\rho_i}$
times the tensor norm, by telescoping. For $D'$ use the
first argument with the group on the other $k-1$ labels.
This proves the claim.

\subsubsection{Scores for the actual curved partition}

Write
\[
 D_*=D_*(Z),\qquad A_i=\{I=i\},\qquad
 R_i^*=D_*\cap A_i,\quad P_0^*=1_{D_*},\quad
                       P_i^*=1_{A_i}-1_{R_i^*}.
\]
Here $D_*$ is the fixed region constructed for independent
scores. We use the same functions of the raw list under
either covariance. In independent coordinates
$\PP_\circ(R_i^*)=e/k$. Let $T_{r,C}$ and $T_{r,I_k}$ be
the smoothing operators for these two covariances.
\begin{lemma}\label{lem:branchchange}
For $\Delta_i=(T_{r,C}-T_{r,I_k})P_i^*$, any vector
$g=(g_0,\ldots,g_k)$ on the full input space satisfies
\begin{equation}\label{eq:branchchange}
   \left|\sum_{i=0}^k\E[g_i(X)\Delta_i(Z)]\right|
          \le \sqrt{S_r(g)}\,
                  \big(s k^{-2-1/4}\mathcal E\big)^{1/2}.
\end{equation}
\end{lemma}

\begin{proof}
Observe that $T_{r,C}-T_{r,I_k}=T_{\sqrt r,C}
(\mathcal P_1-\mathcal P_{-r})$.
The two noise variances in the second composition add to
$r(1-r)C+(1-r)(I_k-r D)=(1-r^2)I_k$.
It suffices to bound the sum of squared norms of the
inner differences. The event $D_*$ and all its removals
$R_i^*$ together cost $\lessapprox k^{-4}\mathcal E$
by \eqref{eq:branchPc}--\eqref{eq:branchPi}.

For the full ordinary events $A_i$ we need a better bound
than \eqref{eq:branchPi}. For $|b|\le1$ we have
\begin{equation}\label{eq:branchAi2}
           \|(\mathcal P_b-\mathcal P_0)1_{A_i}\|_{2,C}
                              \lessapprox k^{-1}b_i^* .
\end{equation}
Indeed condition on the value $v$ of the $i$th smoothed
coordinate. The remaining means are
$\sqrt r\,Z_l+b D_{il}(v-\sqrt r\,Z_i)$, and their covariance
is $(1-r)(I+bD_{-i,-i}-b^2 d_i d_i^\top)$, with $d_i$
as in \eqref{eq:branchAi}. This has eigenvalues bounded
below by $1/2$ for large $k$. On $d-4\ell/d\le v\le C'd$
the expansion of \eqref{eq:branchAi} applies with scale
$\sqrt r$ and coefficients bounded by constants, using
\eqref{eq:exactDU}--\eqref{eq:exactDUD} for the first derivative
and the same absolute second derivative estimates.
The leading density for the selected coordinate now integrates
to $\lessapprox k^{-1}$ on the high range, giving the extra
factor. For the low tail, throughout interpolation the
unconditional list under $Z\sim N(0,C)$ has covariance
$I+(r+(1-r)b)D$ with $D$ of small norm. The likelihood
estimate before averaging in Lemma~\ref{lem:branchperm}
and the independent maximum bound give a probability smaller
than every inverse power of $k$. This remains true if we
interpolate in $b$ between $0$ and the desired value.
Differentiate the conditional noise density before estimating
the tail, using that its logarithmic derivative has any fixed norm
$O_p(\sqrt{\mathcal E})$ by the normal quadratic form bound,
since the inverse covariance is bounded. Cauchy--Schwarz,
also for the exceptional inputs and upper tail, thus retains
$\sqrt{\mathcal E}$ with arbitrarily small polynomial cost.
This proves \eqref{eq:branchAi2} since $b_i^*\ge k^{-3/2}
\sqrt{\mathcal E}$. Now $\sum_i(b_i^*)^2\lessapprox
k^{-3/2}\mathcal E$ as before. Sum the squared norms and
apply Cauchy--Schwarz after the common smoothing, which on
functions of $Z$ is the restriction of $T_{\sqrt r}$.
\end{proof}

\subsection{The loss from deforming the ordinary frame}
\label{sec:branchvalue}

In this section let $\lambda_*$ be the actual price
$\lambda_{D_*}$ in Section~\ref{sec:oneorder}, in probability
units. Thus $\lambda_*\asymp s$, and on $D_*$ the special
score plus $\lambda_*$ dominates every ordinary score in
the independent model. Evaluating the curved partition on
$Z$ can change its quotas. The correction in
\eqref{eq:branchvalue} is precisely the linear term that
arises when we restore the exceptional quota.

\begin{proposition}\label{prop:branchvalue}
With $S_{r,C}$ denoting stability of functions of the raw list
under covariance $C$, one has
\begin{align}
 S_{r,C}(P^*)+2\lambda_*(\PP_C(D_*)-e)
          \le U_k^0-c\,s r d^4\mathcal E/k^2 .
                                                     \label{eq:branchvalue}
\end{align}
\end{proposition}

\subsubsection{Accuracy of the box for the symmetric solution}

First,
\begin{equation}\label{eq:branchDclose}
             \PP_\circ(D_*\triangle B^\circ)
                                    \lessapprox e k^{-1/2}.
\end{equation}
We need this improvement over \eqref{eq:onefine} to estimate the
effect of changing the Gaussian law on the discrepancy set.
At $C=I_k$ equations \eqref{eq:branchtrace} and
\eqref{eq:branchlinear} hold also for $E=D_*$. Indeed the
only estimate using the a priori mass bound for $E\triangle B$
is the part away from the band in \eqref{eq:branchtrace}.
For a portion of mass $p\le e k^{-c r}$ we have
$p^{2\alpha}/s\le C p k^{-c' r}$, still $o(b)p$ by
$rL/\ell\to\infty$. Use \eqref{eq:onefine} here.
Thus \eqref{eq:branchopt} holds, retaining the subtracted
term $c b\nu$ before weakening the conclusion to
$p_{\rm out}$. In the independent model the ordinary removals
on $D_*$ have total stability divided by $s$ at most
$k(e/k)^{2\alpha}/s\lessapprox k^{-2}$ by symmetry.
On the other hand $S_r(P_{D_*})\ge S_r(P_{D^{(0)}})$ by
Lemma~\ref{lem:oneref}, and
\begin{equation}\label{eq:branchinit2}
   S_r(P_{D^{(0)}})/s\ge
                s_k/s+\mathcal F_{I_k}(B^\circ)-k^{-2+o(1)} .
\end{equation}
In fact $\PP_\circ(D^{(0)}\triangle B^\circ)
\lessapprox e k^{-1/2}$ by \eqref{eq:oneinit}. Typically the
changed points have $|v|\lessapprox k^{-1/2}$, since the
common mean is $\lessapprox k^{-1/2}$ and the two quantiles
differ by at most $k^{-1/2+o(1)}$. For the latter fact,
sandwich the centered maximum by the raw maximum plus or
minus $C'\sqrt{L/k}$, except on probability $k^{-40}$, and
use the raw density at $y_*$. The linear change of
$\mathcal F_{I_k}$ on this band is bounded by the changed
mass times $k^{-1/2+o(1)}$ by \eqref{eq:branchlin}, after
subtracting the constant price. The remaining quadratic
change is nonnegative. This proves \eqref{eq:branchinit2}
by \eqref{eq:branchidentity}.

Consequently $\nu\lessapprox k^{-2}$ since
$e\,|\E wU|\lessapprox k^{-2}$. Typically $|w|\lessapprox
k^{-1/2}$, so the portion of disagreement with
$\widehat B$ on $|v-w|\le k^{-1/2}$ has mass at most
$e k^{-1/2+o(1)}$ by the independent maximum density.
The remaining portion satisfies the same estimate by $\nu$.
This proves \eqref{eq:branchDclose} by \eqref{eq:branchbandmass}.

\subsubsection{The pair expansion at $\theta=1$}

For the full ordinary partition $A=(1_{A_i})$ we claim
\begin{align}
 \frac{S_{r,C}(A)-s_k}s
 &=2\sum_{i<j}\left(\mathcal D(D_{ij})-
    \int h'(x)q(x)\{J_{D_{ij}}[x,x]-P(x)^2\}\,dx\right)
        +O(k^{-2-1/8}\mathcal E) \nonumber\\
 &\le -c r d^4\mathcal E/k^2.                        \label{eq:branchfull}
\end{align}
We justify the use of the pair, mass and face estimates of
Section~\ref{sec:exactpairs} at $\theta=1$. The previous
covariance bound $(1-\theta)I$ degenerates here. On every
segment of the proof of \eqref{eq:exactedge}, including the
single-edge paths, the perturbation $D'$ satisfies
$\|D'\|_{\HH}\le\sqrt{\mathcal E}$. Put
$R_r=\left(\begin{smallmatrix}1&r\\r&1\end{smallmatrix}\right)$.
The full two-list covariance $(I_k+D')\otimes R_r$ is bounded
below by $(1-\sqrt{\mathcal E})(1-r)I\ge I/2$. Every conditional
covariance has the same lower bound by the variational formula
for a Schur complement. In particular, conditioning on the
two scores $x,y$ of a proposed winner $i$ gives
\eqref{eq:exactblocks} with $\theta=1$, means $x a,y a$
and covariance $(I+D'_{-i,-i}-aa^\top)\otimes R_r$,
where here $a=(D'_{ij})_{j\ne i}$.

After conditioning on any bounded number of coordinates of
size at most $C'd$, including ties, the law differs from its
$D'=0$ conditional law by $O(\sqrt{\mathcal E})$ in the
Frobenius norm of the covariance and $O(d\sqrt{\mathcal E})$
in the norm of the mean, by Gaussian regression. Its density
ratio has bounded $L^2$ norm. Indeed after whitening the latter
law, the squared norm for mean $v$ and covariance $I+H$ is
$\det(I-H^2)^{-1/2}\exp(v^\top(I-H)^{-1}v)$.
For a maximum below $d-4\ell/d$, the untouched blocks in the
independent law contribute at most
$\Phi(d-4\ell/d)^{k-O(1)}\le\exp(-L^3)$. H\"older retains
arbitrary inverse powers of $k$ even with a fixed number of
density derivatives, since the inverse covariance bound gives
polynomial moment bounds for the differentiated density ratios.
Values outside $[-C'd,C'd]$ have arbitrarily small polynomial
cost on increasing $C'$, by the Gaussian tails of the fixed
scores. On the retained high range each touched scalar
constraint costs $\lessapprox k^{-1}$ as in
\eqref{eq:exactgraph}. This proves the needed derivative bounds
also for \eqref{eq:exactmass} and \eqref{eq:exactface}.

For clarity, the mixed second derivatives at zero cost
$\lessapprox k^{-3}\mathcal E$ after the signed sums in
\eqref{eq:exactedge}. In the third derivatives, two distinct
edges cost $\lessapprox k^{-2}\mathcal E$ in absolute sum.
A new vertex gives a further factor at most
$C\max_i t_i/k$, where $t_i=\sum_j|D_{ij}|\le\sqrt{k\mathcal E}$.
For a repeated edge on adjacent pairs the bound is
$C k^{-3+o(1)}\sum_i\rho_i t_i$, and on disjoint pairs it is
$C k^{-4+o(1)}\mathcal E\sum_i t_i$. Triangles cost
$\lessapprox k^{-3}\mathcal E^{3/2}$. A path can be ordered
with two adjacent edges first. These estimates give the
remainder in \eqref{eq:branchfull}.

On a single edge of size $t$, put $K(x)=J_t[x,x]-P(x)^2$.
At one observation the winners outside the edge contribute
$\int q'hK$, while the two winners on it contribute
$\int qhK'$. Indeed the change of the conditional probability
that the other endpoint stays below $x$ is
$K'(x)/(2\varphi(x))$. As in \eqref{eq:exactfour}, the omitted
terms have second derivative $\lessapprox k^{-3}$ in normalized
units. Subtracting their constant terms and summing cancels
their common linear coefficient by $D\mathbf1=0$. Integration
by parts gives $-\int qh'K$ at each observation, and the two
cross terms give $2\mathcal D(t)$. This proves the expansion.

For the sign let $\mathcal G_1(t)=\int qh'K$ and use the
probability $\omega$ of Lemma~\ref{lem:fineDG}. Then
\[
 \frac{\mathcal G_1'(t)-\mathcal D'(t)}{\mathfrak r}
       =\E_\omega[L_t(x,x)-L_{rt}(x,y)] .
\]
For $|t|\le\sqrt{\mathcal E}$ and $d/2\le x,y\le3d$, the
integrand is $t(x^2-rxy)+O(t^2d^4)$ by the Gaussian density
formula. Here $x^2-rxy\ge c d^2$, $|t|d^2=o(1)$ and the
rectangle has $\omega$-mass $1-o(1)$.
The complementary contribution is $O(k^{-3}|t|)$ by the tail
estimate in that lemma, applied only to correlations of size
at most $\sqrt{\mathcal E}$. Integrating from zero in either
direction and using $\mathfrak r\sim rd^2/k^2$ proves the
second line of \eqref{eq:branchfull}.

\subsubsection{The change in the exceptional terms}

In the remaining terms use the identity
\begin{align*}
 S_{r,C}(P^*)-S_{r,C}(A)
  ={}&-2\PP_C(D_*,I=I')+\PP_C(D_*,D_*')\\
    &+\PP_C(D_*,D_*',I=I').
\end{align*}
A prime denotes the other observation. Every event here, and
the event in the price term, is invariant under simultaneous
permutation of the blocks. In the independent model the last
event has probability at most $k(e/k)^{2\alpha}\lessapprox k^{-3}$.
By \eqref{eq:branchdensity} its change in probability is
$\lessapprox k^{-4}\mathcal E$ by H\"older at arbitrarily
large fixed orders. For the other terms we may replace
$D_*$ by the box $B$ in the \emph{change} between the two
covariances, with total error after division by $s$ at most
$k^{-5/2+o(1)}\mathcal E$. Indeed under independence of the
axes the exceptional difference in the price term has mass
$\lessapprox k^{-3/2}$ by \eqref{eq:branchDclose}.
For agreement of both exceptional observations, the event
on which the indicators differ has mass
$\lessapprox k^{-5/2}$ by hypercontractivity of each
cross pairing. For agreement of ordinary winners with a
changed deletion at one end the same bound follows by
summing over $i$, since the changed set on winner $i$ has
mass $\lessapprox k^{-5/2}$ by symmetry and the winning event
at the other end has mass $1/k$. The exponents use
$\E 1_F T_r 1_G\le(\PP(F)\PP(G))^\alpha$.
Apply the first estimate of \eqref{eq:branchdensity} to
these differences.

It remains to bound changes for
\[
       B,\qquad (B,B'),\qquad (B,I=I').
\]
Their independent probabilities are $O(e),O(e^2),O(es)$,
respectively. Hence by the second bound in
\eqref{eq:branchdensity}, after using the price multiplier
for the first and dividing by $s$ in all cases, the
third and higher orders cost at most
$k^{-2+o(1)}\mathcal E^{3/2}$. The first order vanishes.
We detail the second order. For the first two box events
use covariance $(I_k+tD)\otimes R_0$ at zero as in
Section~\ref{sec:branchboxes}. Two specified differentiations
on edges meeting $v$ distinct labels cost at most
$k^{-v+o(1)}$ times the respective box probability. Indeed
each touched label has a high constraint with its density
or derivative. The remaining independent blocks contribute
the box probability up to a bounded factor. The coefficients
depend only on the intersection pattern of the edges, so
the signed sums for each pattern are $O(\mathcal E)$ as in
\eqref{eq:exactedge}.

For $(B,I=I')$ use the same two-list calculation as for
\eqref{eq:branchfull}, with the additional integration bound
$x\le y_*$ on the first winning coordinate. In units of $s$
the bound \eqref{eq:exactgraph} on the second derivative
at zero now has the additional factor $\lessapprox k^{-1}$.
In fact for a winning label outside the specified edges
all but a bounded number of the independent first-list
constraints remain untouched. They cost at most
$\Phi(y_*)^{k-O(1)}=O(e)$. For a winning label on an edge,
use the conditional description at the two winning values.
At zero the conditional covariance derivatives can
touch a bounded number of additional labels
but the remaining first-list constraints give the same factor.
Each additional summed index is paid for by its density as in
\eqref{eq:exactgraph}. The lower and upper tails allow
arbitrary fixed powers to be discarded in these coefficient
bounds. The coefficients again depend only on the intersection
pattern after summing over the winner.
Thus each of the three second-order contributions in normalized
units is $\lessapprox k^{-3}\mathcal E$. Since
$\sqrt{\mathcal E}\le k^{-c/2}$, the entire change outside
\eqref{eq:branchfull} costs $o(r d^4\mathcal E/k^2)$.
This proves Proposition~\ref{prop:branchvalue}.
\qed

\subsection{Closeness of every cell and the cost of changes to the exceptional cell}
\label{sec:branchchanges}

Set $h_i^*=T_{r,I_k}P_i^*$ for $0\le i\le k$.
Use the scores in the independent reference model on the
\emph{actual} input $Z$. Let $G=h_I^*-h_0^*$ and
$\lambda_*=\lambda_{D_*}$ as in Section~\ref{sec:branchvalue}.
Define
\[
   F_0=|1_E-1_{D_*}(Z)|,\quad
     \nu=\E F_0|G(Z)-\lambda_*|,\qquad
   T_i=f_i-(1-1_E)1_{\{I=i\}}\quad (1\le i\le k).
\]
The loss $\nu$ is measured in probability units. Indeed
$D_*=\{G\le\lambda_*\}$ up to null sets, so
$(1_E-1_{D_*})(G-\lambda_*)=F_0|G-\lambda_*|$ pointwise.
Each $T_i$ is the signed transfer on an ordinary label
after the exceptional decision has been made. We prove
\begin{align}
   \E F_0&\le e k^{-c},&
   \max_{i\le k} k\E |T_i|&\le k^{-c},             \label{eq:branchdist}\\
              S_r(F_0)&\le k^{-c r}\nu              \label{eq:branchtrace2}
\end{align}
for some $c>0$ and all sufficiently large indices.
In particular the bound in \eqref{eq:branchtrace2} is relative
to the linear loss, even if the two events almost coincide.

\subsubsection{Individual ordinary quotas}

By \eqref{eq:branchDclose}, the unaveraged density estimate
of Lemma~\ref{lem:branchperm} and H\"older,
$\PP_C(D_*\triangle B)\lessapprox k^{-3/2}$.
This proves the first estimate in \eqref{eq:branchdist}
by \eqref{eq:branchinput}.
For the second one, optimality gives prices $p_i$ such that
$f$ chooses a maximum of $T_r f_i/s+p_i$, including the
exceptional label. Indeed it maximizes the linear pairing
against its own smoothed scores by first variation along
the convex set of fractions, so the price argument of
Theorem~\ref{thm:insidetransfer} applies.
The individual bounds in \eqref{eq:branchinput} and
hypercontractivity give the following typical estimate
simultaneously for all ordinary labels,
\begin{equation}\label{eq:branchraw}
               |T_r f_i(X)/s-h(Z_i)|\le k^{-0.001}.
\end{equation}
For each fixed $p$ the $L^p$ estimate follows by applying
$T_{\sqrt r}$ to the once-smoothed difference and using
$\sqrt J/s=k^{o(1)}$. Take large fixed moments and a union
bound. Also
\[
     |\PP_C(I=i)-1/k|\lessapprox k^{-1}\sqrt{\mathcal E}
\]
by the unaveraged density estimate with the leading factor
$\sqrt{\mathcal E}$ retained.

We detail a price comparison using the extreme prices only.
Take a positive constant $\delta$ so small that
$\sqrt{\mathcal E}\le k^{-10\delta}$,
$\PP(E\triangle B)\le e k^{-10\delta}$ and
$10\delta<0.001$. In the independent model, for any specified
ordinary label the probability that it is one of the first
two and their coordinate gap is at most $k^{-q}/d$ is
$O(k^{-1-q})$ for any fixed small $q>0$. We also need the
bound $\lessapprox k^{-1-q}$ on the probability that a
specified coordinate is within $k^{-q}/d$ of the largest,
without being first, or is first and has a runner-up within
this distance. For the union bound over possible opponents at heights
$x,x-t$, integrate
$\varphi(x)\varphi(x-t)\Phi(x)^{k-2}$ over $x$ and
$0\le t\le k^{-q}/d$. On $|x|\le 3d$ the density ratio
is bounded, and $\int\varphi(x)^2\Phi(x)^{k-2}dx=O(d/k^2)$
by the same gap density calculation as in Section~\ref{sec:low}.
The tails are negligible. The upper bounds hold with
$k^{o(1)}$ factors under $C$ by H\"older.

Suppose the ordinary price spread exceeds $2k^{-\delta}$.
Either some label of largest price beats at least half the
other prices by $k^{-\delta}$, or a smallest price trails at
least half by this amount (using at least $(k-1)/2$ in
each assertion). In the first case the corresponding label
$i$ can lose a raw win only on $E$, on the atypical set, or
when the top gap is at most $k^{-5\delta}/d$. The latter
claim uses \eqref{eq:branchraw} and the slope bound
$h'\ge c r d$ near the maximum in the range
$d-3\ell/d\le M\le C'd$, with monotonicity below,
by \eqref{eq:weakH1}. Missing low or high maxima have
arbitrarily small polynomial probability by increasing $C'$.
Also $\PP_C(B,I=i)\lessapprox k^{-2}$ by H\"older applied
to the independent law. Thus the total loss is
$\lessapprox k^{-1-5\delta}$.

On the other hand, consider configurations in which a label
from the lower half wins at height $x\in[d,d+1/d]$, coordinate
$i$ is just below it by a distance between $k^{-2\delta}/(2d)$
and $k^{-2\delta}/d$, and all other coordinates are at most
$d-1/d$. By the product density and
$\Phi(d-1/d)^{k-2}$ bounded below, their probability is
at least $c k^{-1-2\delta}$ in the independent model.
The change to $C$ costs at most
$k^{o(1)}\sqrt{\mathcal E}$ times this probability, by the
likelihood bound at arbitrarily large fixed orders.
On these configurations $i$ must win among the ordinary
scores by the upper and lower derivative bounds at these
heights. None lie in $B$. They therefore supply a gain
at least $c' k^{-1-2\delta}$, since $E\setminus B$ and
atypical inputs are negligible. This contradicts its quota
$e$. For the smallest price an incoming win requires a
near tie, whereas the reversed pair configurations force
outgoing wins. The same bounds contradict its quota as well.
We obtain a price spread at most $2k^{-\delta}$.
It follows from \eqref{eq:branchraw} that ordinary transfers
can occur only within $k^{-\delta/2}/d$ of the maximum,
apart from negligible events. The two near-tie estimates
above prove the second assertion of \eqref{eq:branchdist}.

\subsubsection{A trace estimate on the distorted frame}

We verify that Proposition~\ref{prop:onetrace} gives
\eqref{eq:branchtrace2} in the present coordinates. The price
and derivative bounds of Lemma~\ref{lem:onegrowth} concern
the independent reference scores as functions of their
arguments, so they still hold at every list $Z$.
Let $U$ have rows $u_i^\top$. We integrate along the normalized
dual axis
\[
 w_i=\frac{U^\top C^{-1}e_i}{\sqrt{(C^{-1})_{ii}}},
 \qquad
 u_j\cdot w_i=\frac{\ind_{\{i=j\}}}{\sqrt{(C^{-1})_{ii}}}.
\]
Thus the other scores stay fixed, and $Z_i$ increases at
speed at least $1/2$ by \eqref{eq:branchnear}.
Use the same shells, including
in the maximum defining a shell all $|w_i\cdot X|$ as well
as $|Z_i|$. The derivative bound along this independent
normal coordinate is $A_j/2$ on shell $j$, and the scalar
Gaussian density is comparable on the same intervals of
length $h_j$. The extension at the right of the interval
stays in the chamber and all raw and dual coordinates
change by at most $h_j$. The bound for $j\ge1$ therefore
uses $4k\exp(-R_{j-1}^2/8)$ instead of
$2k\exp(-R_{j-1}^2/8)$. For the portion away from the
band use \eqref{eq:branchdist} and hypercontractivity as in
that proposition. No equality of masses enters the trace
estimate.

Here is a direct check of the mass of the enlarged first
shell. On the reference model,
\begin{align*}
 T_{r,I_k}1_{D_*}(Z)/s &= a+O(k^{-1/2+o(1)}),\\
             H(M,Z)&=h_0(M)+O(k^{-1/2+o(1)})
\end{align*}
typically. The first follows by \eqref{eq:branchDclose},
hypercontractivity applied to the difference of the two
indicators, and the product expansion in
Lemma~\ref{lem:branchfield}. The second uses that expansion
on $|M|\le C'd$ as in \eqref{eq:exactHtyp}.
These statements transfer to $Z$ under $C$ by H\"older.
Since $a$ is smaller than any negative power of $L$,
the second event of \eqref{eq:oneextend} is negligible.
In the first event the unnormalized score in \eqref{eq:oneextend}
is $sH(M,Z)$ in the present notation. Use \eqref{eq:onefine2}
in probability units, giving
$|\lambda_*/s-h_0(y_*)|\le k^{-c r}$ after reducing $c$.
The estimate on $h_0'$ implies $M\le y_*+1/\ell_0$,
outside an event of arbitrarily small polynomial probability.
Thus the enlarged set lies in a box of mass $O(e)$ up to
this error. As in the proof of \eqref{eq:branchtrace}, the
$L^2$ integral of a smoothed test and its gradient there is
$O(e)$, using the row bound at $2r$ with the \emph{actual}
covariance. Combining the shell estimates
\eqref{eq:onefiber}--\eqref{eq:oneshell} gives
\eqref{eq:branchtrace2}, since $e/(h_0^{\rm mesh}A_0)
=k^{-2\beta+o(r)}$, where $h_0^{\rm mesh}$ is the mesh of
Proposition~\ref{prop:onetrace}.

\subsection{Strict comparison with all reassignments}\label{sec:branchfinish}

It remains to control the first Hermite moments of the
ordinary transfers. The constraint \eqref{eq:branchalign}
leaves a common multiplier in these moments. Summing over
the labels will cancel its leading contribution.

\subsubsection{The reference moments}

Let $U$ be the matrix of rows $u_i^\top$. For the independent
reference partition on the distorted list we claim, with
some $c>0$,
\begin{align}
 \frac1k\sum_{i\le k}\left\{
      |k(\E P_i^*(Z)-e)|^2+
      |k P_i^v\E P_i^*(Z)\kappa(Z_i)X|^2\right\}
                            \le k^{-2-c}\mathcal E .     \label{eq:branchmom}
\end{align}
First use the full ordinary cells $A_i$, with quota $1/k$.
The mass estimate \eqref{eq:exactmass} holds with $\theta=1$
by the same argument as for \eqref{eq:branchfull}. Its
squared average is $\lessapprox k^{-5/2}\mathcal E$.
Gaussian integration by parts gives the projected moment
\[
   P_i^v\E 1_{A_i}\kappa(Z_i)X
         =-P_i^v\sum_{j\ne i}u_j L_{ij}
\]
with $L_{ij}$ as in \eqref{eq:exactface} at $\theta=1$.
The common coefficient cancels, since
$\sum_j u_j=\sqrt k\,e_0$. The face difference estimate
there applies by the nonsingular calculation of
\eqref{eq:branchfull}. As $\|U\|_{\rm op}\le2$, this term
costs $\lessapprox k^{-3}\mathcal E$ in the squared average.

For the removals $R_i^*$ use the unaveraged density expansion
in Lemma~\ref{lem:branchperm} and the symmetry under permutations
fixing $i$. At first order the mass change vanishes because
both the sum of entries on edges meeting $i$ and that on
edges avoiding $i$ are zero. The remainder is
$\lessapprox k^{-2}\mathcal E$ by H\"older since the removal
has independent mass $e/k$. For the vector use
\[
 P_i^v\E1_{R_i^*}\kappa(Z_i)X
       =P_i^v U^\top C^{-1}
                   \E_C[1_{R_i^*}\kappa(Z_i)Z] .
\]
All fixed moments of $\kappa(Z_i)$ are $\lessapprox1$ by
\eqref{eq:weakH1} for $|Z_i|\le C'd$ and the global
polynomial bound with the scalar Gaussian tail otherwise.
Testing against a unit vector gives a remainder in the
last expectation of norm $\lessapprox k^{-2}\mathcal E$ by
the same likelihood expansion. Its constant term is a linear
combination of $e_i$ and $\mathbf1$ with coefficients
$\lessapprox k^{-2}$. After $P_i^v U^\top C^{-1}$ it costs
$\lessapprox k^{-2}\sqrt{\rho_i}$, since $C^{-1}\mathbf1=\mathbf1$
and $|(C^{-1}-I_k)e_i|\le2\sqrt{\rho_i}$.
The first-order term has zero $i$th component. At each $l\ne i$
it is a scalar multiple of $D_{il}$ with coefficient
$\lessapprox k^{-2}$, as follows by splitting the edges according
to incidence with $i,l$ and using the two zero row sums and the
total sum.
The coefficients before this cancellation are integrals of
the indicator times $\kappa$ and three coordinate factors,
so H\"older gives the indicated size. Squaring and averaging,
the two removal estimates cost
$\lessapprox k^{-3}\mathcal E+k^{-2}\mathcal E^2$,
proving \eqref{eq:branchmom} by \eqref{eq:branchnear}.

\subsubsection{The ordinary threshold and its weight}

Set $z_i=v_i\cdot X$, $s_i=d(z_i-d)$ and
\[
  \Theta=\sum_{j\le k} f_j\min(1,r(s_I-s_j)),\quad
           u_w=\E w_{\rm g}\Theta,\qquad
                Q_T=\sum_{i\le k}S_r(T_i).
\]
Here $w_{\rm g}$ is the second weight of
Section~\ref{sec:groupalign} evaluated at $Z$, with $s=kJ$
and the common mean of $Z$ removed in the definition of
$\mathcal B$. In particular it is one off an exceptional
set, and its smaller value is $1/(ksd^2)=k^{-o(1)}$.
The event \eqref{eq:groupmask} and failure of the good
conditions (even with the strengthened constants there)
now have probability $O(k^{-40})$ upon choosing a large
coordinate cutoff. This follows from the ordinary estimates
under independence and H\"older, and for the mask from
\eqref{eq:branchDclose} and the bound on $T_{r,I_k}1_{D_*}$
in the proof of \eqref{eq:branchtrace2}.

At fixed $i$, use $z=z_i$ and the independent transverse
input $Y=X-v_i z$. Put
\[
    z_0=\max_{j\ne i}\frac{v_j\cdot Y}{1-v_j\cdot v_i},
                  \qquad s_0=d(z_0-d).
\]
Since $\sum_{j\ne i}v_j\cdot Y=0$, we have $z_0\ge0$.
The chamber is $z\ge z_0$. For a change from $I$ to $j$,
both affected coordinates lie at scaled distance at most
$2(s_I-s_j)$ from their respective thresholds, since
$\max_{i\ne j}|v_i\cdot v_j|\le k^{-c}$ after reducing $c$.
Consequently
\begin{equation}\label{eq:branchstripsum}
   D_i=k\int |T_i|w_{\rm g}\min(1,r|s_i-s_0|)\,d\gamma,
                  \qquad \sum_i D_i\le4k u_w ,
\end{equation}
where each $s_0$ is taken on the corresponding axis.

The moment and weight conditions of Lemma~\ref{lem:weakstrip}
hold uniformly on these axes. To check the moments, couple the
raw list to independent coordinates by $C^{1/2}$, whose distance
to the identity in operator norm is $O(\sqrt{\mathcal E})$.
Each error is a normal of variance $O(\mathcal E)$.
The change to $z_j$ by centering and rescaling costs
$\lessapprox k^{-1/2}$ typically, and the change to the
transverse competitor in $z_0$ costs at most
$O(k^{-c})(|z_i|+\max_j|z_j|)$. Thus $z_0$ and the independent
maximum on the other labels differ by $o(1/d)$ outside an
event of arbitrarily small polynomial probability.
For the negative tail use $s_0\ge-d^2$ and the maximum bounds
of Lemma~\ref{lem:onescore}, with the exceptional power chosen
for each moment. For the positive tail use the union bound
since the transverse comparison normals have variances
$1+O(k^{-c})$.

For the weight, outside the strip the bad mass in the units
of Lemma~\ref{lem:weakstrip} is at most $O(k^{-39})$.
On the strip discard $|s_0|>\eta L$ for fixed small $\eta>0$,
a set of probability $O(k^{-c_\eta})$ by the moments.
Each remaining strip has conditional probability at least
$k^{-1-2\eta}$. If the stronger good conditions hold anywhere
on it, the weaker ones hold throughout, with the mask threshold
weakened by a factor two in the stronger conditions. Indeed
moving along the strip changes the raw list in Euclidean
norm by at most $4/d$, since $\|U\|_{\rm op}\le2$.
The sum of absolute coordinate displacements is at most
$4\sqrt k/d$, sufficient since each derivative of a product
factor in $\mathcal B$ is at most $k^{-1+o(1)}$. Use the
inverse-normal Lipschitz bound for the mask as in the proof of
Lemma~\ref{lem:grouptransfer}. Dividing the exceptional
probability by the strip mass shows that $w_{\rm g}$ can be
bounded below throughout the strip by a function of $Y$
with all fixed negative moments bounded.

\subsubsection{Cancellation of the common moment}

Write
\[
 L_i=k P_i^v\E T_i\kappa(Z_i) X,\qquad
                 \overline L=\frac1k\sum_i L_i .
\]
Put $Q_i=(1_E-1_{D_*}(Z))1_{A_i}$. We have
$T_i=f_i-P_i^*(Z)+Q_i$. The first two terms are controlled by
the quotas, \eqref{eq:branchmom} and \eqref{eq:branchalign}.
We claim
\begin{align}
 \frac1k\sum_i\big\{|k\E T_i|^2+
               r|L_i-P_i^v\lambda_0|^2\big\}
    &\le C S_r(F_0)/s+o(\nu/s)+k^{-2-c}\mathcal E .           \label{eq:branchL}
\end{align}
For any scalar $F\in L^2$ write $X=Z_i u_i+Y_i$ and set
$A_F(z)=\E[F Y_i\mid Z_i=z]$. The first Hermite degree in
$Y_i$ contributes $r\|T_{\sqrt r} A_F\|_2^2$ to $S_r(F)$.
Since $P_i^v u_i=0$ and $\kappa(z)=\langle\psi_z,b_*\rangle$
by \eqref{eq:exactk},
\[
 r |k P_i^v\E F\kappa(Z_i)X|^2
   \le \frac{k^2\|b_*\|^2}{C_d}\,r\|T_{\sqrt r} A_F\|_2^2
   \le C S_r(F)/J .
\]
Here $J\sim C_d/k^2$ by \eqref{eq:rareJ}. Apply this to $Q_i$
and average. Positivity of the kernel and $\sum_i|Q_i|=F_0$
give $\sum_i S_r(Q_i)\le S_r(F_0)$, so the resulting bound
is $C S_r(F_0)/s$.
For the mean term, the constant degree bound
$k\sum_i|\E Q_i|^2\le k S_r(F_0)$ would lose a factor $ks$
which grows with $k$. We therefore apply the fiber proof of \eqref{eq:branchtrace2}
to the constant test $1$ separately in each chamber. This gives
\begin{equation}\label{eq:branchmassQ}
                   k\sum_i|\E Q_i|^2=o(\nu/s).
\end{equation}
On the part of the band in shell zero, the enlarged region
inside this chamber has probability $\lessapprox k^{-2}$.
Indeed the box bound used in that proof, restricted to $I=i$,
has this size by H\"older compared with the independent
model. Its exceptional set has arbitrarily small polynomial
probability. Thus \eqref{eq:oneshell}, now for a single
winner, costs at most $k^{-2+o(1)}\nu_i/s$ before multiplication
by $k$, where $\nu_i$ denotes the cost on that portion.
The higher shells use the same negligible bounds as there,
also after multiplying by $k$. Off the band the total mass is
at most $e k^{-c_0}$ for some $c_0>0$ by \eqref{eq:branchdist}.
Take the band width $s k^{-c_0 r/4}$. Thus for this part the
squared sum times $k$ is at most
$k^{-c_0+c_0 r/4}\nu/s$. This proves \eqref{eq:branchmassQ}.
This also completes the proof of \eqref{eq:branchL}.

Next,
\begin{equation}\label{eq:branchbar}
      r|\overline L|^2\le o(u_w)+k^{-1+o(1)}Q_T/s .
\end{equation}
Write $P_\perp$ for projection onto $e_0^\perp$
and $a_i=k\E T_i\kappa(Z_i)z_i$. By the definition of $T_i$,
\[
 \overline L
 =P_\perp\E\sum_{j\le k} f_j(\kappa(Z_j)-\kappa(Z_I))X
       -\frac1k\sum_i a_i v_i .
\]
The absolute difference $|\kappa(Z_j)-\kappa(Z_I)|$ is at most
$K(X)\min(1,r(s_I-s_j))$, where $\|K\|_p\lessapprox1$
for every fixed $p$. Indeed use the suprema of $|\kappa|$
and $|\kappa'|/(rd)$ on the range of the raw coordinates.
On $|Z_l|\le C'd$ this follows from \eqref{eq:weakH1} and
the same derivative estimates. Outside, increase $C'$ and
use global polynomial bounds in $k$. For each unit direction
$v\perp e_0$ the squared pairing with the first term is at most
\[
 u_w\,\E\!\left[K(X)^2(v\cdot X)^2\Theta/w_{\rm g}\right]
 \le u_w\, k^{o(1)}(\E\Theta)^{1/2}=o(u_w).
\]
Indeed $0\le\Theta\le \tfrac12\sum_i|T_i|\le1$, so
\eqref{eq:branchdist} gives $\E\Theta\le k^{-c}$, and
$w_{\rm g}^{-1}=k^{o(1)}$. For the second term we have
\[
 |a_i|\lessapprox\sqrt{S_r(T_i)/J},\qquad
 \left|\frac1k\sum_i a_i v_i\right|^2
   \le \frac4{k^2}\sum_i |a_i|^2
   \lessapprox\frac{Q_T}{ks}.
\]
Indeed the component of $v_i$ along $u_i$ uses the scalar test
$z\kappa(z)$ in \eqref{eq:exactk}. Its transverse component has
length $k^{-1/2}$, so the first-degree estimate above, with
projection onto $u_i^\perp$, costs an additional factor at most
$(kr)^{-1/2}$. The centered list has operator norm at most two
by \eqref{eq:branchnear}. This proves \eqref{eq:branchbar}.

On $e_0^\perp$, $k^{-1}\sum_i P_i^v$ differs from the identity
by $k^{-1}\sum_i v_i v_i^\top$ of norm at most $4/k$.
Averaging $L_i-P_i^v\lambda_0$ therefore gives
\[
 r|\lambda_0|^2\le 8r\left(|\overline L|^2+
               \frac1k\sum_i|L_i-P_i^v\lambda_0|^2\right).
\]
Insert \eqref{eq:branchbar} and \eqref{eq:branchL} and use
$S_r(F_0)=o(\nu)$ from \eqref{eq:branchtrace2}. Returning to
the individual moments now gives
\begin{equation}\label{eq:branchmomentall}
 \frac1k\sum_i\{|k\E T_i|^2+r |L_i|^2\}
       \le o(u_w+\nu/s+Q_T/s)+k^{-2-c}\mathcal E .
\end{equation}

\subsection{The quadratic remainder and equality}

The strip estimate now gives, for each fixed $R\ge1$,
\begin{equation}\label{eq:branchQT}
           Q_T/s\le (\eta_R+o(1))u_w+
                         o(\nu/s)+k^{-2-c}\mathcal E ,
                    \qquad \eta_R\to0 .
\end{equation}
Apply the proof of Lemma~\ref{lem:weakstrip} on the axis $v_i$,
with $z=z_i$ and $Y=X-v_i z$. The constant subtraction now
leaves $k\E T_i\,\psi_d$ in degree zero, so
\[
 \sqrt{S_r(T_i)/J}\le C|k\E T_i|+(\eta_R+o(1))\sqrt{D_i}
                      +C\sqrt r\,|k\E T_i\chi_R(s_i)Y|.
\]
To use \eqref{eq:branchmomentall}, average over the unused
coordinate $e_0\cdot X$ and put
\[
         K(z)=\int\kappa(\sqrt{1-1/k}\,z+k^{-1/2}t)\,d\gamma_1(t)
\]
so that $k\E T_i K(z)Y=L_i$. Indeed $T_i$ is independent
of the common mean, the $e_0$ component of this expectation
vanishes, and $Y$ has no $v_i$ component.

To bound the replacement error on the strip put
$B_R(Y)=\sup_{|s_i-s_0|\le1}|K(z)-\chi_R(s_i)|$.
For a unit transverse direction $v$, Cauchy--Schwarz and
\eqref{eq:onestrip} bound the squared error in the last term by
\[
 C D_i\,\E[w_*^{-1}\exp(-s_0) B_R^2(v\cdot Y)^2],
\]
where $w_*$ is the lower bound on the strip. The expectation
is $o(1)+\eta_R$ uniformly in $i,v$. On $|s_i-s_0|\le1$ the
difference between $K(z)$ and one tends to zero uniformly on
compact $s_0$ intervals by \eqref{eq:weakH1}--\eqref{eq:weakH2}.
The weighted strip moments used after \eqref{eq:onestrip}
remain bounded. Indeed on $|z|\le C'd$ one has
\[
              |K(z)|\le C\exp(Cr|s_i|)
\]
by integration of \eqref{eq:weakH1}, using
$h'(z)/h'(d)$ and the negligible shift. The global polynomial
bound controls the tail of $t$. For $|z|>C'd$
on the strip use the positive exponential moment of
$(d+s_0/d)^2-d^2$ and the global polynomial bound, increasing
$C'$ for each fixed moment. These bounds allow truncation to
compact $s_0$ intervals, where $\chi_R(s_i)\to1$ uniformly
as $R\to\infty$.
Off the strip, for a portion of relative mass
$p=k\int |T_i|1_{\rm portion}\,d\gamma\le k^{-c_1}$ by
\eqref{eq:branchdist}, the replacement error paired
against a unit transverse direction costs at most
$k^{1/q+o(1)}p^{1-1/q}$ before multiplying by $\sqrt r$,
for every fixed large $q$. This uses H\"older, the bounded
fixed moments up to $k^{o(1)}$ of $K$ and normal moments.
It is $o(\sqrt{p\inf w_{\rm g}})$ for $q$ large compared
with $1/c_1$. As $D_i\ge r p\inf w_{\rm g}$ there, its
smoothed contribution is negligible. These arguments yield
\[
       S_r(T_i)/J\le(o(1)+\eta_R)D_i
                       +C(|k\E T_i|^2+r|L_i|^2).
\]
Averaging over $i$ gives $Q_T/s$ on the left since $s=kJ$.
Use \eqref{eq:branchstripsum} and \eqref{eq:branchmomentall}
and absorb the $o(Q_T/s)$ term to obtain \eqref{eq:branchQT}.

\begin{proof}[Proof of Theorem~\ref{thm:firstbranch}]
Let $\delta=f-P^*(Z)$. By \eqref{eq:branchtrace2},
\eqref{eq:branchQT} and positivity of the smoothing kernel,
\begin{equation}\label{eq:branchquadfinal}
  S_r(\delta)\le C Q_T+C S_r(F_0)
     \le(\eta'_R+o(1))s u_w+o(\nu)+s k^{-2-c}\mathcal E .
\end{equation}
Here $\eta'_R\to0$. The linear loss against the reference
scores, including the price, is
\[
 -\sum_{i=0}^k\E\delta_i h_i^*(Z)
         -\lambda_*\,\E\delta_0
       =\nu+\E\sum_{j\le k} f_j(h_I^*(Z)-h_j^*(Z))
       \ge c'(\nu+s u_w).
\]
For the last inequality exchange labels in the independent
\emph{second} list at fixed raw first list $Z$ as in the
proof of Lemma~\ref{lem:groupreserve}.
The differences in $s_i$ are exactly those in the centered
standardized raw coordinates. On the good set the exchange
gives the gap bound, off it the smaller weight suffices when
$h_0^*\le3/5$, and otherwise the exceptional loss pays for
the gap. There is no use of the distribution or symmetries
of the competing assignments in these pointwise inequalities.

Now $\E\delta_0=e-\PP_C(D_*)$. In the expansion about $P^*(Z)$
the preceding linear estimate therefore adds
$2\lambda_*(\PP_C(D_*)-e)$ to $S_{r,C}(P^*)$, precisely the
correction in Proposition~\ref{prop:branchvalue}. The remaining
linear term uses the change of smoothing covariance and is at
most $S_r(\delta)+s k^{-2-1/4}\mathcal E$ by
\eqref{eq:branchchange} and $2xy\le x^2+y^2$. Hence
\[
  S_r(f)\le U_k^0-c s r d^4\mathcal E/k^2
     -2c'(\nu+s u_w)+2S_r(\delta)+s k^{-2-1/4}\mathcal E .
\]
First fix $R$ so that $2\eta'_R<c'/2$ in
\eqref{eq:branchquadfinal}. Then take $k$ large enough that
the remaining $o(\nu+s u_w)$ terms are bounded by
$c'(\nu+s u_w)/2$. The coefficients of $\mathcal E$ in the
two errors, divided by the coefficient of its loss, have sum
\[
 O\!\left(\frac{k^{-c_1}+k^{-1/4}}{rd^4}\right)=o(1)
\]
for some $c_1>0$, since $r\ell\to\log 2$ and $d^2\sim2L$.
This comparison holds down to $\mathcal E=0$. Thus for a
constant $c''>0$,
\[
 U_k^0-S_r(f)\ge c''\big(s r d^4\mathcal E/k^2+\nu+s u_w\big).
\]
Since $U_k^0$ is feasible and $f$ maximizes stability, we
must have $\mathcal E=\nu=u_w=0$.
The axes are now orthonormal. The level $G=\lambda_*$
has zero measure, and the maximum is unique almost everywhere.
It follows that $f=P^*(Z)$ almost everywhere. Its common mean
is unused, so the extra coordinate introduced in
Lemma~\ref{lem:branchinput} can be removed.

At $r_0$ a one-exception maximizer coexists with a simplex
by Theorem~\ref{thm:firstphase}. Thus $U_k^0=s_m$ there.
Since $r_0\ell\to\log 2$, this equality lies in the interval
where the normalized difference $(U_k^0-s_m)/J_r(1/m)$
is strictly increasing in the proof of Theorem~\ref{thm:onephase}.
Hence $r_0=r_c(m-1)$. The changes of count and the classification
at count zero in
Theorems~\ref{thm:manysteps} and \ref{thm:exactzero} prove
all the remaining assertions, including that the same curved
branch is optimal up to and including $r_1$.
\end{proof}

\begin{proof}[Conclusion of Theorems~\ref{thm:initialintro}
and \ref{thm:countintro}]
By Theorem~\ref{thm:firstbranch} we may set $r_c=r_0$
in \eqref{eq:finephysical}, so \eqref{eq:finesteps} is exactly
\eqref{eq:envelopeintro}. The uniform counts, spacings and jumps
follow from Theorem~\ref{thm:manysteps}. In particular
$\Lambda_1-\Lambda_0=2\log2$ gives the stated first spacing.
Theorem~\ref{thm:firstphase} identifies the initial interval
and gives \eqref{eq:leadingr}. On its right the first count
is one, so Theorem~\ref{thm:firstbranch} gives the asserted
list of isometry classes. The effective dimension of the curved
partition follows from Theorem~\ref{thm:onephase}.
\end{proof}

\subsection{The displacement from a constant score}\label{sec:branchgain}

The curved partition overtakes the simplex strictly before the
constant-score construction does. We determine the delay, the
gain in stability and the mass on which the two decisions differ.
Keep the independent model and the notation of Section~\ref{sec:firstbranch},
including $d=\tail^{-1}(1/k)$, and write
\[
       R_2(r)=\exp\!\left(\frac{r^2 d^2}{1+r^2}\right).
\]
In the window $|\lambda_m|\le C\ell$, $R_2$ tends to infinity
faster than any power of $L$, and is $k^{o(1)}$.

\begin{theorem}\label{thm:branchgain}
For $A=A_{k,1}$ in the same raw coordinates as $P_{D_*}$,
uniformly in this window,
\begin{align}
 \frac{U_k^0-S_r(A)}{J_r(1/m)}
         &\sim \frac{L R_2(r)}{2 k\beta},                 \label{eq:gainvalue}\\
 \frac{\PP_\circ(D_*\triangle B)}e
         &\sim \sqrt{\frac2\pi}\frac{L\sqrt{R_2(r)}}{\beta\sqrt k}.
                                                        \label{eq:gaindist}
\end{align}
Let $r_A=r_k^-$ be the lower crossing in Theorem~\ref{thm:crossings}.
This is the zero of $D_A$ near $r\ell=\log2$ in
Theorem~\ref{thm:onephase}, since $D_A$ and $D_k$ differ by a
positive factor. Then
\begin{equation}\label{eq:gaindelay}
               r_A-r_0\sim \frac{L R_2(r_0)}{2 k\log2}.
\end{equation}
\end{theorem}

\begin{proof}
By \eqref{eq:branchDclose} we may use
\eqref{eq:branchopt} with $E=D_*$. The comparison event
of \eqref{eq:branchlower} is a feasible rule for $U_k$.
It may use the common mean. To compare it with $U_k^0$
even below the crossing we apply Proposition~\ref{prop:onetrace}. Indeed an invariant event
$F$ of mass $e$ within $e k^{-c}$ of $B$ satisfies
\[
 S_r(P_F)-S_r(P_{D_*})\le
       -2\nu(F)+2S_r(1_{F\triangle D_*})\le0
\]
by the price condition and that proposition. The ordinary
removals in \eqref{eq:branchidentity} have equal contribution
up to $O(k^{-2-c})$ in normalized units for all three events
by the last observation following \eqref{eq:branchR2}.
Consequently
\begin{equation}\label{eq:gainfield}
 \frac{U_k^0-S_r(A)}s=e\,\E_\circ wU+O(k^{-2-c}).
\end{equation}
In addition the negative term retained in the proof of
\eqref{eq:branchopt} gives
$\E_\circ[|1_{D_*}-1_{\widehat B}|\min(1,|v-w|)]\le k^{-2-c}$
after decreasing $c$. The band probability estimate in
the proof of \eqref{eq:branchlinear}, applied at width
$k^{-1/2-c/2}$, now gives
$\PP_\circ(D_*\triangle\widehat B)\le e k^{-1/2-c/3}$.

We compute $\E_\circ wU$. The scalar quantities of
Section~\ref{sec:branchfield} satisfy
\begin{equation}\label{eq:gaindata}
 b\sim\beta/(2L),\qquad
         \E A(Z_1)^2\sim R_2(r)/(4k^2).
\end{equation}
Here $A(z)$ with an argument denotes \eqref{eq:branchA}.
For the first claim, $h_0(y_*)\to1/2$,
$h_0'(y_*)/h_0(y_*)\sim\beta d$ and $\ell_0\sim Ld$ by
\eqref{eq:weakhz}--\eqref{eq:weakhzd}. Replacing $q$ by
$\Phi^{k-1}$ costs $k^{-1+o(1)}$ in these estimates by
the scalar integral on $k\tail(y)\le40L$ and its tail.

Write the positive integrating measure of the second term
in \eqref{eq:branchA} as $\mu_k$ in the coordinate
$t=k\tail(y)$. Its density converges on $(0,\infty)$ to
$\exp(-t)/2$ and is bounded by
$C(1+t^{-1/4})\exp(-t/2)$, extending by zero past the
cutoffs. Indeed the density equals
\[
       \frac{\varphi_\sigma(y-r y_*)}{k s\varphi(y)}
                 (1-t/k)^{k-1}.
\]
In \eqref{eq:rareproduct} we have
$ks\sim C_d$, $N(y_*)\to1/2$ because $\beta\ell\to\log2$,
and $N(y)\le\max(1,t^{-\beta})$ on the positive range.
For $u=k\tail(x)$ and $t=k\tail(y)$ the covariance of
$l_x(Z_1),l_y(Z_1)$ is
\[
       \frac{J_{r^2}[x,y]-ut/k^2}{\Phi(x)\Phi(y)} .
\]
This uses two independent noises at the same first input.
For fixed positive $u,t$, multiplication by $k^2/R_2$ gives
a limit $ut$. To see this integrate \eqref{eq:rareproduct}
at correlation $r^2$ on the rectangle $(0,u)\times(0,t)$
in the scaled tail masses. The density after normalization
converges to one, and is bounded by
$C(1+u'^{-1/4})(1+t'^{-1/4})$ at the integration variables.
Thus the scaled covariance on the entire cutoff range
is bounded by $C(u+u^{3/4})(t+t^{3/4})$. This bound also
applies at $x=y_*$, where $u\sim L$. The terms involving
$a l_{y_*}$ are negligible since $aL\to0$. Dominated
convergence gives the second assertion of \eqref{eq:gaindata}
from $(\int_0^\infty t\exp(-t)\,dt/2)^2=1/4$.

Since $a/b\to0$, the resolvent in \eqref{eq:branchw} gives
\[
 \E_\circ wU\sim b^{-1}\E_\circ U^2
                \sim R_2/(4kb),\qquad
 \|w\|_2\sim\frac{\sqrt{R_2}}{2b\sqrt k}.
\]
By \eqref{eq:rareJ}, $e s/J_r(1/m)\to1$.
Substitution in \eqref{eq:gainfield} proves \eqref{eq:gainvalue}.
The independent sum $U/\|U\|_2$ tends to a standard normal by
the third moment bound of Lemma~\ref{lem:branchfield} and
Lyapunov's criterion. The same is true of $w/\|w\|_2$ by
the resolvent estimate. The proof of \eqref{eq:branchband2}
with the absolute indicator difference gives
$\PP_\circ(\widehat B\triangle B)=e(\E_\circ |w|+
O(k^{-1/2-2\zeta}))$. This follows by splitting at zero before
integrating the two ramps. Uniform integrability now gives
\eqref{eq:gaindist}. At $r_0=r_c$ the numerator of \eqref{eq:gainvalue} equals
$s_m-S_r(A)$. By \eqref{eq:oneprime}, $D_A'\sim\ell$
uniformly between $r_0$ and $r_A$. The mean value theorem
and $\beta(r_0)\ell\to\log2$ give \eqref{eq:gaindelay}.
\end{proof}

\chapterhead{VII}{Optimal voting and the cost of monotonicity}

\section{Optimal voting rules and their Gaussian limits}\label{sec:voting}

Let $\omega$ be uniform on $[m]^N$. Independently at each ballot,
keep the vote with probability $r$ and otherwise draw a fresh uniform
vote, giving $\omega'$. A rule $F:[m]^N\to\Delta_m$ elects candidate
$i$ with probability $F_i(\omega)$. With independent randomizations
at the two profiles, write
\[
 S_r(F)=\E\langle F(\omega),F(\omega')\rangle,\qquad
 \Inf_j(F_i)=\E\Var_{\omega_j}(F_i),
\]
where the inner variance fixes all other ballots. Balance means
$\E F_i=1/m$. For a deterministic rule this requires exactly
$m^{N-1}$ wins per candidate.

Plurality, denoted by $\PLUR_{N,m}$, elects a candidate with the
most votes. The joint central limit theorem for counts gives
$\lim_N S_r(\PLUR_{N,m})=s_m(r)$, with any tie breaking.
At fixed $m\ge2$ and $0<r<1$ put
\[
 \mathfrak S_m(r)=\lim_{\eta\downarrow0}\sup\big\{
 S_r(F): N\ge1,\ F\text{ balanced and deterministic},
                         \ \max_{i,j}\Inf_j(F_i)\le\eta\big\}.
\]
The positive-correlation part of Plurality is Stablest
\cite[Definition~1.8 and Conjecture~1.9]{IM} predicts the upper
bound $s_m(r)$. Isaksson and Mossel \cite[Theorem~1.11]{IM}
proved that this would imply the Gaussian conjecture. Heilman
and Tarter \cite[Theorem~1.10]{HT} established the plurality bound
for three candidates at sufficiently small positive correlations.

As Isaksson and Mossel observed in \cite[Section~8]{IM}, the
transfer of the optimal value survives a failure of the conjecture.
We give the transfer for exactly balanced deterministic rules and
recover the decisions of every asymptotically optimal sequence
from the original ballots.

\subsection{Recovering the decision from linear scores}
We use the low-degree influence hypothesis of the invariance
argument in \cite[Theorem~7.1]{IM}. Write $F_{N,S}$ for the
orthogonal component of $F_N$ depending on the ballots in $S$ and
centered in each of them. Require for each fixed $D$ that
\begin{equation}\label{eq:neutral_low}
 \tau_D(F_N)=\max_{j\le N}\sum_{\substack{S\ni j\\|S|\le D}}
                       \E|F_{N,S}|^2\longrightarrow0 .
\end{equation}
Vanishing full influences suffice since the sum for ballot $j$
is at most $\sum_i\Inf_j((F_N)_i)$. Also \eqref{eq:neutral_low}
is automatic when the smallest orbit of a voter symmetry group
grows without bound. Indeed the quantities maximized are constant
on each orbit and their sum over $j$ is at most $D\E|F_N|^2\le D$.

\begin{theorem}\label{thm:voteopt}
For fixed $m,r$ we have $\mathfrak S_m(r)=B_m(r)$. Allowing randomized
rules leaves the value unchanged, and every balanced sequence
satisfying \eqref{eq:neutral_low} has $\limsup_N S_r(F_N)\le B_m(r)$.
In particular
\begin{equation}\label{eq:voteopt}
       \lim_{m\to\infty}\frac{\mathfrak S_m(r)}{mJ_r(1/m)}=\V .
\end{equation}
\end{theorem}

Let $V=\mathbf1^\perp\subset\R^m$, with orthogonal projection $P$,
and represent ballot $j$ by $X_j=\sqrt m\,P e_{\omega_j}$. These are
centered with identity covariance on $V$. For fixed $d$ consider
linear maps $B_j:V\to\R^d$ depending on $N$, and write
\begin{equation}\label{eq:voteframe}
 R_B(X)=\sum_j B_jX_j,\qquad
 \sum_j B_jB_j^\top=I_d,\qquad \max_j\|B_j\|_{\HH}\to0 .
\end{equation}
Use representatives of Gaussian maximizers $H$ given by the price
rule of Section~\ref{sec:compact}, with arbitrary choices at ties.

\begin{theorem}[Optimal sequences of votes]\label{thm:voteinverse}
Fix $m\ge2$ and $0<r<1$. For balanced rules satisfying
\eqref{eq:neutral_low}, convergence $S_r(F_N)\to B_m(r)$ holds
if and only if every subsequence has a further subsequence on
which, for some fixed Gaussian maximizing partition $H$ in
$1\le d\le m-1$ variables and maps as in \eqref{eq:voteframe},
\begin{equation}\label{eq:votetransfer}
                 \E\langle F_N,H(R_B(X))\rangle\to1 .
\end{equation}
One can take $H$ on its first moment row space. Given $Z(H)$,
the maps can then be recovered from the one-ballot coefficients
of $F_N$.
\end{theorem}

\subsection{Gaussian replacement with a test of the scores}
We need to preserve both the decision in \eqref{eq:votetransfer}
and the symmetries in Section~\ref{sec:neutral_votes}.
Let $G_j$ be independent standard Gaussians on $V$. Call the
probability of electing candidate $i$ on both profiles its
\emph{individual agreement}.

\begin{lemma}\label{lem:votecompare}
Under \eqref{eq:neutral_low} there are Gaussian rules
$g_N:V^N\to\Delta_m$ retaining all candidate and voter symmetries,
with means and individual agreements differing from those of $F_N$
by $o(1)$. For every sequence \eqref{eq:voteframe} and every
bounded $\psi:\R^d\to\R^m$ continuous almost everywhere for Gaussian
measure,
\begin{equation}\label{eq:votepair}
 \E\langle F_N,\psi(R_B(X))\rangle
     =\E\langle g_N(G),\psi(R_B(G))\rangle+o(1).
\end{equation}
\end{lemma}

\begin{proof}
The coordinates of $X_j$ in an orthonormal basis of $V$, together
with the constant one, form an orthonormal basis on one ballot.
Thus $F_N$ has a unique multilinear expansion in these blocks,
with $F_{N,S}$ using exactly the blocks in $S$. Every symmetry of
the rule holds as a polynomial identity on $V^N$, since acting on
the ballots and undoing the output permutation gives the same
multilinear expansion. Products of basis functions remain
orthonormal after any subset of the Gaussian replacements.

For fixed $0<t<1$ multiply degree $l$ by $t^l$ and discard degrees
above $D$, obtaining a polynomial $Q$. We claim
\begin{equation}\label{eq:neutral_lindeberg}
       \E\operatorname{dist}(Q(G),\Delta_m)^2\le t^{2D+2}+o(1).
\end{equation}
On the ballots the full smoothing is a probability vector by
resampling, and the discarded squared norm is at most $t^{2D+2}$.
Mollify the squared distance by a symmetric smooth probability
kernel of radius $\zeta$. Its original gradient $2(x-\Pi_{\Delta_m}x)$
is $2$-Lipschitz by convex projection. Thus mollification costs
$O(\zeta^2)$ uniformly and the third derivatives are bounded by
$C_m/\zeta$.

Replace the blocks successively. Write $Q=A+L_j X_j$ conditionally
on all but block $j$. First and second moments match. Orthogonality
on any mixture of the two input laws gives
\[
 \E\|L_j\|_{\HH}^2=
 \sum_{\substack{S\ni j\\|S|\le D}}t^{2|S|}\E|F_{N,S}|^2
 \le\tau_D(F_N),\qquad \sum_j\E\|L_j\|_{\HH}^2\le D .
\]
The third moment of $\|L_j\|_{\HH}$ is at most
$C_{m,D}(\E\|L_j\|_{\HH}^2)^{3/2}$. Indeed on either single
block law, expansion of the fourth power gives
$\|a+\rho u\cdot X_j\|_4\le(a^2+|u|^2)^{1/2}$ for sufficiently
small $\rho=\rho_m>0$, using bounded third and fourth moments
in unit directions and $2|a||u|^3\le a^2|u|^2+|u|^4$.
Iterating by the mixed norm inequality $L^4(L^2)\le L^2(L^4)$
gives the contraction from $L^2$ to $L^4$ multiplying degree $l$
by $\rho^l$. Inverting these factors gives an $L^4/L^2$ bound
$\rho^{-D}$ on degrees through $D$. Apply it entrywise and sum
squares by the triangle inequality in $L^2$. The Taylor remainders
therefore sum to at most
$C_{m,D}\zeta^{-1} D\sqrt{\tau_D(F_N)}=o(1)$.
Letting $\zeta\downarrow0$ proves \eqref{eq:neutral_lindeberg}.

Choose $t\uparrow1$, $D\to\infty$ sufficiently slowly with
$t^{D+1}\to0$ by a diagonal argument. Then
$g_N=\Pi_{\Delta_m} Q(G)$ retains the symmetries and
$\|g_N-Q(G)\|_2=o(1)$. Means are preserved up to $o(1)$.
Both noise operators multiply multilinear terms of degree $l$ by
$r^l$, so for each candidate $i$,
\[
 \E[(g_N)_i T_r(g_N)_i]
 =\sum_{|S|\le D}(rt^2)^{|S|}\E|(F_{N,S})_i|^2+o(1)
 =\E[(F_N)_i(\omega)(F_N)_i(\omega')]+o(1).
\]
Here $r^{D+1}+\sup_{l\ge1}r^l(1-t^{2l})\to0$.

To prove \eqref{eq:votepair} first take $\psi$ smooth with bounded
derivatives through order three. On both input laws the sum of
the resampling variances of $\psi(R_B)$ is at most
$\operatorname{Lip}(\psi)^2\sum_j\|B_j\|_{\HH}^2
=d\operatorname{Lip}(\psi)^2$, by resampling one block at a time.
Hence the squared norm of its components centered in more than
$h$ blocks is at most this bound divided by $h+1$. In either
pairing we may therefore retain only the terms through a \emph{fixed}
degree $h$ of the original polynomial, at cost $O_{d,\psi}(h^{-1/2})+o(1)$.
Indeed on the Gaussian side first replace $g_N$ by $Q$, then
remove the factors $t^l$ on the retained degrees.

For this truncated polynomial write $A+L_j X_j$ at each replacement
and put $b_j=\|B_j\|_{\HH}$. Expand $\psi(R_B)$ in $B_jX_j$ through
order two against $A$ and order one against $L_jX_j$. The retained
terms match. Since $\E|A|^2\le1$ and $\sum_j\E\|L_j\|_{\HH}^2\le h$,
the total error is at most
\[
 C_{m,\psi}\sum_j\big(b_j^3+b_j^2(\E\|L_j\|_{\HH}^2)^{1/2}\big)
   \le C_{m,\psi}(d+\sqrt{dh})\max_j b_j=o(1).
\]
Let $h$ increase. Finally approximate a bounded almost everywhere
continuous test in Gaussian $L^1$ by smooth functions of compact
support. The error has the same limiting bound on ballots since
$R_B(X)$ converges to a standard Gaussian by the triangular array
central limit theorem and $R_B(G)$ already has this law.
\end{proof}

\begin{proof}[Proof of Theorem~\ref{thm:voteopt}]
Lemma~\ref{lem:votecompare} and continuity of $V(p,r)$ give the
upper bound. One may append unused ballots so that $N\to\infty$.
Conversely let $H$ maximize the balanced Gaussian problem on $V$
and apply $H$ to $N^{-1/2}\sum_j X_j$. By the joint central limit
theorem the output masses and individual agreements converge to
those of $H$. A change of one vote moves the input by at most
$\sqrt{2m/N}$, so the probability of a change of winner tends to
zero uniformly in the vote, by the closed null tie set.

Transfer profiles from overfull to deficient candidates until
each has $m^{N-1}$ wins. The fraction changed is the total variation
distance of the output law from uniform, hence $o(1)$. This preserves
all the limits, including vanishing influences by their expression
as half the probability of an indicator change under resampling.
Theorem~\ref{thm:main} now gives \eqref{eq:voteopt}.
\end{proof}

\begin{proof}[Proof of Theorem~\ref{thm:voteinverse}]
Sufficiency follows from the joint central limit theorem for the
two score vectors in \eqref{eq:voteframe}, whose cross-covariance
is $rI_d$, and the null tie set. For necessity apply
Lemma~\ref{lem:votecompare} to an arbitrary subsequence. The rules
$g_N$ are near maximizers for their own masses by continuity of
$V(p,r)$. By Theorem~\ref{thm:compact}, pass to a further subsequence
and write
\[
      \|Q(G)-H(R_B(G))\|_2\to0,\qquad \sum_j B_jB_j^\top=I_d,
\]
where $Q$ is the polynomial in the proof of
Lemma~\ref{lem:votecompare} and $H$ is a fixed maximizer restricted
to the row space of its first moments. This space has positive
dimension since $H$ is a nonconstant partition. The alignment in
Theorem~\ref{thm:compact} takes place inside $V^N$, which already
has at least $m-1$ dimensions. The $B_j$ are the blocks of the
projection onto this row space in orthonormal coordinates.

The matrix $Z=Z(H)$ has full column rank. Gaussian regression gives
$\E[H(R_B(G))G_j^\top]=Z B_j$, and the degree-one coefficients of
$Q$ are those of $F_N$ multiplied by $t$. Bessel's inequality yields
\begin{equation}\label{eq:votecoeff}
          \sum_j\|t\,\E[F_N X_j^\top]-Z B_j\|_{\HH}^2=o(1).
\end{equation}
Since $\|\E[F_N X_j^\top]\|_{\HH}^2\le\tau_1(F_N)$, the blocks
satisfy \eqref{eq:voteframe}. More explicitly set
\[
 D_j=(Z^\top Z)^{-1}Z^\top\E[F_N X_j^\top],\qquad
 B'_j=\Big(\sum_l D_l D_l^\top\Big)^{-1/2}D_j .
\]
By \eqref{eq:votecoeff} and $t\to1$, the sum of squared differences
between $D_j$ and $B_j$ tends to zero. Thus $\sum_l D_lD_l^\top\to I_d$
and the same approximation holds for $B'_j$. The new Gaussian
scores differ by $o(1)$ in $L^2$, so their decisions agree with
probability tending to one. Applying \eqref{eq:votepair} with
$\psi=H$ gives \eqref{eq:votetransfer} for either choice.
\end{proof}

In particular, at fixed $m,r$ the possible limiting vectors of
individual agreements for optimal sequences under
\eqref{eq:neutral_low} are exactly
those of maximizing Gaussian partitions in dimension $m-1$.
Necessity follows from \eqref{eq:votetransfer} and the joint
central limit theorem. The deterministic approximation in the proof
of Theorem~\ref{thm:voteopt} gives the converse.

\subsection{Exact quotas with monotonicity and cyclic symmetry}
Arbitrary transfers between candidates can destroy monotonicity.
We now enforce quotas by prices, so that only ties need to be
resolved. Write $n_i$ for the count of votes for candidate $i$.

\begin{lemma}\label{lem:voteprices}
Suppose scores $h_i(n)$ depend only on counts and every switch
to $i$ from a different candidate strictly increases each difference
$h_i-h_j$, $j\ne i$. For prime $N>m$, there are prices $\rho_i$
and a deterministic, exactly balanced rule invariant under cyclic
shifts of the voters which elects a maximizer of $h_i-\rho_i$ on
every nonunanimous profile. Give each unanimous profile to its
unanimous candidate. Switching a ballot to the winner preserves
the victory, and all component influences are $O_m(N^{-1/2})$.
The prices can respect any permutation symmetry of the scores.
\end{lemma}

\begin{proof}
Nonunanimous cyclic orbits have size $N$. Each candidate needs
$L=(m^{N-1}-1)/N$ such orbits, an integer by Fermat's little
theorem. Minimize $\sum_O\max_i(h_i(O)-\rho_i)$ over $\sum_i\rho_i=0$,
summing over these $mL$ orbits. The objective is coercive by
considering the least price. Convexity permits averaging a minimizer
over candidate symmetries.

For any set $A$ of candidates, raise its prices at unit speed
and subtract the common mean increment. The right derivative is
$L|A|$ minus the number of orbits whose entire maximizing set is
contained in $A$, so this number is at most $L|A|$. Join each
orbit to all $L$ slots of each of its maximizers. Taking $A$ to be
the union of the maximizing sets of any collection of orbits
verifies Hall's condition. A perfect matching gives the rule.
A switch to its winner makes every lead strict, or gives unanimity.

Delete one ballot. For a possible pair of distinct winners $i,j$,
condition on the positions of the $B$ remaining votes cast for the
pair and on the choices at all other remaining positions. The split
$u$ in favor of $i$ is $\mathrm{Bin}(B,1/2)$. For each $u$,
the smallest and largest possible adjusted lead of $i$ over $j$
after restoration occur when the restored vote is for $j$ and $i$,
respectively. The upper endpoint for $u$ equals the lower endpoint
for $u+1$, and each interval has positive length. Thus at most two
splits can allow both winners, since the interval must contain zero.
Possible unanimity contributes at most $m^{2-N}$ separately.
As $B\sim\mathrm{Bin}(N-1,2/m)$, the probability $B<(N-1)/m$
is $O_m(1/N)$ by Chebyshev's inequality. Otherwise each split
has probability $O_m(N^{-1/2})$. Sum over pairs.
\end{proof}

\begin{theorem}\label{thm:voting}
Fix $m=k+\ell\ge3$ with $k,\ell\ge1$. For every sufficiently large
prime $N$ there is a deterministic, exactly balanced rule $F_N$,
independent of $r$, invariant under cyclic shifts of the voters and
satisfying $\max_{i,j}\Inf_i((F_N)_j)=O_m(N^{-1/2})$.
Changing a vote in favor of the winner preserves that winner.
Uniformly for $r$ in compact subsets of $(0,1)$,
\begin{equation}\label{eq:votes}
 \lim_{\substack{N\to\infty\\N\ {\rm prime}}}S_r(F_N)
             =S_r(A_{k,\ell}),\qquad
 \lim_{N\to\infty}S_r(\PLUR_{N,m})=s_m(r).
\end{equation}
\end{theorem}

\begin{proof}
Let $P_0=[k]$ be the primary group and $R=[m]\setminus P_0$
the reserved group. Write
\[
 Z_i=\sqrt{m/N}\,(n_i-N/m),\quad U=\sum_{j\in R}Z_j,\quad
 a=\frac{1}{\sqrt{m\ell}+\ell},\quad \eta_N=1/N .
\]
Use scores $Z_i-aU$ on $P_0$ and $\eta_N Z_j$ on $R$.
A switch to a primary candidate raises its own count and cannot
increase $U$. A switch to a reserved candidate raises its own
count and cannot decrease $U$. In each case every lead of the
newly supported candidate strictly increases. Apply
Lemma~\ref{lem:voteprices} with constant prices within each group.
After a common shift the adjusted scores are
\begin{equation}\label{eq:groupscores}
       X_i=Z_i-aU\quad(i\in P_0),\qquad
       q_N+\eta_N Z_j\quad(j\in R).
\end{equation}

The covariance of $Z$ is $P$, and its cross-covariance with $Z'$
at the second profile is $rP$. Since $1-\ell a=\sqrt{m\ell}\,a$,
\[
 \Cov(X_i,X_{i'})=\ind_{\{i=i'\}}+\ell a^2-(1-\ell a)^2/m
                       =\ind_{\{i=i'\}}.
\]
Write $Y_j=Z_j-U/\ell$ on $R$. Its coefficients sum to zero and
are supported where each $X_i$ has constant coefficients. Thus
$\Cov(X,Y)=0$ and $\Cov(Y)=I_\ell-\mathbf1\mathbf1^\top/\ell$.
The cross-covariances are $r$ times the same matrices.

The reserved group wins when
$D_N=\max_{i\in P_0}X_i-\eta_N\max_{j\in R}Z_j<q_N$ and loses for
$D_N>q_N$, except possibly at unanimity. Thus $q_N$ is an
$\ell/m$ quantile of $D_N$ conditional on nonunanimity. The excluded
mass is $m^{1-N}$. By the central limit theorem $D_N$ tends to a
variable with distribution function $\Phi^k$, so $q_N\to q$ where
$\Phi(q)^k=\ell/m$. Within $R$ the sign of each score difference
is that of the corresponding difference in $Y$, even as
$\eta_N\downarrow0$. The Gaussian limits of $(X,X')$ and $(Y,Y')$
are independent, giving the two observations of $A_{k,\ell}$.
The group decision and the rankings within both groups have no
limiting ties. This also covers $\ell=1$. The same argument works
along every sequence $r_N\to r\in(0,1)$ by the triangular array
central limit theorem for bounded ballot vectors. Continuity of
the limiting probabilities and compactness give uniformity.
\end{proof}

\begin{corollary}[Uniform gain over plurality]\label{cor:votegain}
For every nonempty compact $J\subset(0,1)$ there are $c'_J>0$
and $m_J$ such that for each $m\ge m_J$ and every sufficiently large
prime $N$ depending on $m,J$, a single rule as in
Theorem~\ref{thm:voting} satisfies
\begin{equation}\label{eq:votegain}
       S_r(F_N)>(1+c'_J)S_r(\PLUR_{N,m})\qquad(r\in J).
\end{equation}
\end{corollary}

\begin{proof}
Use the split of Theorem~\ref{thm:fixed}. Since $s_m$ has positive
minimum on $J$, \eqref{eq:votes} gives uniform convergence of the
ratio to $S_r(A_{k,\ell})/s_m(r)>1+c_J$. Take $c'_J=c_J/2$.
\end{proof}

For one reserved candidate, \eqref{eq:finite} already allows
$r=1/2$ and $m=2^{128}+1$. At any fixed $m,r$ with
$S_r(A_{k,\ell})>s_m(r)$, \eqref{eq:votes} contradicts the proposed
plurality bound with $\xi=(S_r(A_{k,\ell})-s_m(r))/2$ at every
influence threshold. Cyclic symmetry acts on voters and leaves the
two groups of candidates intact.

\subsection{Attaining the sharp constant under monotonicity}
At fixed $r$, using $\ell=\lfloor w_0m\rfloor$ for large $m$ in
\eqref{eq:votes} gives limiting relative gain $E_0+w_0^{2-\delta}$
by \eqref{eq:fixed}, first letting the number of voters grow.
This recovers the optimal gain to relative error below $10^{-14}$
by \eqref{eq:tiny}. The same quota argument with a different
score for each type recovers the entire leading term.

\begin{corollary}\label{cor:votemonotone}
Fix $0<r<1$. There are deterministic, exactly balanced rules
$F_{N,m}$ with cyclic voter symmetry and switch monotonicity as in
Theorem~\ref{thm:voting}, with component influences $O_m(N^{-1/2})$,
such that
\[
 \lim_{m\to\infty}\lim_{\substack{N\to\infty\\ N\ {\rm prime}}}
              \frac{S_r(F_{N,m})}{mJ_r(1/m)}=\V .
\]
\end{corollary}

\begin{proof}
For $m\ge3$ take the weights of Lemma~\ref{lem:convexsupport},
$d=\tail^{-1}(1/m)$ and $Z_i=\sqrt{m/N}\,(n_i-N/m)$. Use scores
\[
 h_i(Z)=2\alpha\sqrt{w_i}\exp\!\left[
       \beta d\left(\frac{Z_i}{\sqrt{1-1/m}}-d\right)\right]-\delta w_i .
\]
Each is strictly increasing in its own count, so
Lemma~\ref{lem:voteprices} applies. For fixed $m$ the prices
normalized to sum zero stay bounded as $N\to\infty$. Indeed the
scores are tight and a candidate whose price exceeds the least
price by a diverging amount would win with vanishing probability.

Along any subsequence of converging prices the joint central limit
theorem gives the Gaussian winner with the limiting prices. The
normalized coordinates are precisely the regular simplex projections
of Lemma~\ref{lem:convexsupport}, so the limiting unpriced scores
are $S_i$ there. Every pair of projections has a density, ruling
out price-adjusted ties. The Gaussian winner $I$ is therefore
balanced and maximizes $\E S_I$ among all balanced choices, since
all pay the same expected price. It is unique almost surely since
every other maximizer must also win at these prices. Thus every
subsequence gives the same limiting partition and the inner limit
exists.

Compare with the balanced label $I_0$ of
Lemma~\ref{lem:convexsupport}. As $m\to\infty$,
$\E[M_1-S_I]\le\E[M_1-S_{I_0}]=o(1)$, since $I_0$ disagrees with
the unpriced winner with probability tending to zero and
$M_1+\delta$ is uniformly integrable. Equations
\eqref{eq:convexsupport} and \eqref{eq:voteopt} give the result.
\end{proof}

\subsection{The transitions on the ballot space}

The transfer in Theorem~\ref{thm:voteinverse} also identifies
which candidates account for agreement. Put
$s_{N,i}=\E(F_N)_i(\omega)(F_N)_i(\omega')$.

\begin{corollary}\label{cor:votesteps}
For fixed $m,r$, the limit vectors $(s_{N,i})_{i\le m}$ along
balanced sequences satisfying \eqref{eq:neutral_low} and attaining
$B_m(r)$ in the limit are precisely the vectors of individual
agreements of Gaussian maximizers in dimension $m-1$.
Deterministic rules suffice. In the range of
Theorem~\ref{thm:manysteps}, for sufficiently large fixed $m$,
the number of entries below $J_r(1/m)/2$ eventually belongs to
the set of maximizing counts. Both counts occur as limits at
each transition. The correlations and derivative jumps are
the same as in the Gaussian problem.
\end{corollary}

\begin{proof}
Apply Lemma~\ref{lem:votecompare}. To correct the Gaussian means,
thin each label of excess mass in proportion to its probability
and distribute the removed mass in proportion to the deficits.
This changes the rule by $o(1)$ in $L^1$, so all individual
agreements change by $o(1)$. The resulting fractions are balanced.
Theorem~\ref{thm:compact} gives strong convergence along a further
subsequence after rotation to a maximizing partition. Conversely,
the deterministic approximation in the proof of
Theorem~\ref{thm:voteopt} preserves each individual agreement.
By \eqref{eq:fineequal} all maximizing vectors in the window
avoid the threshold, uniformly for large $m$. Apply the subsequence
argument to any putative sequence of incorrect counts.
The last assertion follows from $\mathfrak S_m=B_m$.
\end{proof}

\section{When candidate symmetry restores plurality}\label{sec:neutral_votes}

Fix a sufficiently large number $k$ of candidates. We now ask how
the conclusion changes if renaming the candidates in the ballots
must rename the outcome. Let $V=\mathbf1^\perp\subset\R^k$ and let
$P$ be the projection onto $V$.

\begin{corollary}\label{cor:neutral_votes}
Fix $0<r<1$ and $k\ge k_0(r)$ from Theorem~\ref{thm:neutral}.
Let $\mathcal G\le S_k$ be 2-homogeneous and suppose
\begin{equation}\label{eq:neutral_votes}
        F_N(g\omega_1,\ldots,g\omega_N)=gF_N(\omega)
                                     \qquad(g\in\mathcal G).
\end{equation}
Under \eqref{eq:neutral_low},
\[
 \limsup_N S_r(F_N)\le s_k(r)=\lim_N S_r(\PLUR_{N,k}).
\]
Convergence to $s_k(r)$ holds exactly when there are linear maps
$B_j:V\to V$ commuting with $\mathcal G$, depending on $N$, with
\begin{equation}\label{eq:neutral_matrix}
       \sum_{j=1}^N B_jB_j^\top=I_V,\qquad
                  \max_j\|B_j\|_{\HH}\to0 ,
\end{equation}
such that, with any tie breaking,
\begin{equation}\label{eq:neutral_weighted}
 C_B(\omega)=\argmax_{i\le k}\Big(\sum_j B_jP e_{\omega_j}\Big)_i,
             \qquad 1-\E (F_N)_{C_B(\omega)}\to0 .
\end{equation}

For a doubly transitive group, in particular under full candidate
neutrality, these are weighted plurality rules with real weights
$v_j$, $\sum_j v_j^2=1$ and $\max_j|v_j|\to0$. The weights can be
taken nonnegative if switching a ballot to $i$ never lowers the
probability of electing $i$. Under double transitivity and this monotonicity
assumption, if a transitive group of voter permutations preserves
the rule, convergence to $s_k(r)$
is equivalent to vanishing disagreement with ordinary plurality,
without a separate influence hypothesis.
\end{corollary}

\begin{proof}
Take $g_N$ from Lemma~\ref{lem:votecompare}. It is equivariant
under the diagonal action of $\mathcal G$ on $V^N$ and so is
balanced by transitivity. Theorem~\ref{thm:neutral} gives the upper
bound. If $S_r(F_N)\to s_k(r)$, then \eqref{eq:neutral} gives an
equivariant simplex within $o(1)$ of $g_N$ in $L^2$, since squared
distance to a vertex is at most twice the disagreement probability.
The transpose of its embedding has blocks $B_j$ commuting with
$\mathcal G$, with $\sum_j B_j B_j^\top=I_V$.

We can use the recovery argument of Theorem~\ref{thm:voteinverse}
with $H(z)=e_{\argmax_i z_i}$ on $V$. That argument from
\eqref{eq:votecoeff} onward uses only the Gaussian approximation,
full rank of $Z(H)$ and continuity off a null set. Here
\[
 Z(H)=\frac{\mu_k}{k-1}I_V,\qquad
                 \mu_k=\E\max_i Z_i>0
\]
for a standard Gaussian $Z$ on $V$, identifying $V$ with its image
in $\R^k$. Indeed the matrix commutes with all permutations, has
range in $V$ and has trace $\mu_k$. Thus the recovered matrices
$D_j=(k-1)\E[F_N X_j^\top]/\mu_k$ commute with $\mathcal G$.
The symmetric matrix $\sum_jD_jD_j^\top$ is scalar on $V$ by
2-homogeneity, so normalization preserves this symmetry.
The resulting blocks satisfy \eqref{eq:neutral_matrix} and
\eqref{eq:neutral_weighted} by \eqref{eq:votepair}. Conversely,
the joint central limit theorem for the two weighted score vectors
gives the stability limit $s_k(r)$.

For double transitivity every $D_j$ is scalar on $V$. Its trace
is proportional to
\[
                     b_j=\sqrt k\big(\E(F_N)_{\omega_j}-1/k\big).
\]
Thus normalizing $b$ gives the weights $v$. Subtracting the common
mean in $P e_{\omega_j}$ leaves the winner of the weighted counts
unchanged. Monotonicity gives
$\E[(F_N)_i\mid\omega_j=i]\ge\E(F_N)_i$, so $b_j\ge0$ after
averaging over $i$. Transitivity on voters makes all entries equal.
This proves the assertions.
\end{proof}

\subsection{A quadratic bound for ordinary plurality}
For a transitive group of voters the preceding conclusion admits
a quantitative form. Write $d_+(F_N)$ and $d_-(F_N)$ for the
disagreement probabilities with the rules electing a candidate
with the most and the fewest votes, respectively, breaking ties
uniformly. For randomized rules use independent randomizations.

\begin{corollary}\label{cor:vote_stability}
Fix $0<r<1$ and $k\ge k_0(r)$. Suppose \eqref{eq:neutral_votes}
holds for a doubly transitive candidate group and $F_N$ is invariant
under a transitive group of voter permutations. With the same $c_r$
as in \eqref{eq:neutral},
\begin{equation}\label{eq:vote_stability}
 \frac{S_r(F_N)}{s_k(r)}+
   c_r\min\{d_+(F_N),d_-(F_N)\}^2\le1+o(1).
\end{equation}
If switching a ballot to $i$ never lowers the probability of
electing $i$, the minimum can be replaced by $d_+(F_N)$.
\end{corollary}

\begin{proof}
Let $\mathcal T$ be the voter group. Condition \eqref{eq:neutral_low}
is automatic. Apply Theorem~\ref{thm:neutral} to $g_N$ from
Lemma~\ref{lem:votecompare} with the product $\mathcal G\times\mathcal T$.
The voter group permutes the blocks and fixes the labels.
For an intertwining isometry $A:V\to V^N$, each block map is
scalar by double transitivity of $\mathcal G$. All blocks coincide
by transitivity of $\mathcal T$. Thus the only choices are
\[
                   A^\top G=\pm N^{-1/2}\sum_j G_j .
\]
Apply \eqref{eq:votepair} to the highest and lowest coordinate
rules. On ballots the scores are centered counts up to a common
positive factor, and ties have vanishing probability. Hence
\[
 d_{\mathcal G\times\mathcal T}(g_N)
            =\min\{d_+(F_N),d_-(F_N)\}+o(1).
\]
Equation~\eqref{eq:vote_stability} follows from \eqref{eq:neutral}
and $S_r(g_N)=S_r(F_N)+o(1)$ at fixed $k$.

Finally average a monotone rule over all voter and candidate
permutations. Both agreements are unchanged because the ballots
are uniform and both comparison rules break ties uniformly.
Monotonicity is also preserved.
The resulting rule depends only on vote counts. If $i$ has more
votes than $j$, interchange their counts and then return to the
original counts by switching votes from $j$ to $i$. By symmetry
and monotonicity the original winning probability of $i$ is at
least that of $j$. Hence $d_+(F_N)\le d_-(F_N)$.
\end{proof}

Both corollaries also hold if the maximum over $g\in\mathcal G$ of
$\E\|F_N(g\omega)-gF_N(\omega)\|_1$ tends to zero. Average
$g^{-1}F_N(g\omega)$ over the group. This changes the rule by
$o(1)$ in mean absolute distance, preserves monotonicity and voter
symmetries, and cannot increase \eqref{eq:neutral_low} by convexity.
In particular any tie breaking in plurality satisfies this relaxed
condition, since the probability of a top tie tends to zero.

\section{Which Gaussian decisions survive a switch to the winner?}
\label{sec:switchlift}

In this section and the next write $U=\mathbf1^\perp\subset\R^m$
for the ballot space $V$ of Section~\ref{sec:voting},
$B_{N,l}=B_l$ and $R_N=R_B(X)$ in \eqref{eq:voteframe}.
Call a rule monotone under switches if changing one ballot to
$i$ never lowers the probability of electing $i$, for every $i$.
For a Gaussian partition $H$ of $\R^d$ define the closed cone
\[
 K_i(H)=\{v\in\R^d:\ H_i(x+tv)\ge H_i(x)
               \text{ for a.e. }x,\ \text{for every fixed }t>0\}.
\]
Here a.e.\ can refer to either Gaussian or Lebesgue measure.
Translations are continuous in local $L^1$, which gives closedness.
Composition gives closure under addition.

\begin{theorem}[Criterion for monotone voting]\label{thm:switchlift}
Let $H$ be a balanced partition in dimension $d\ge1$ continuous
off a closed null set. The following are equivalent.
\begin{enumerate}
\item There are monotone voting rules, possibly randomized,
satisfying \eqref{eq:voteframe}--\eqref{eq:votetransfer} for $H$.
\item There are at most $d(d+1)/2$ linear maps $A_l:U\to\R^d$
such that
\begin{equation}\label{eq:switchcriterion}
  \sum_l A_l A_l^\top=I_d,\qquad
    A_l(e_i-e_j)\in K_i(H)\qquad\text{for all }l,i,j .
\end{equation}
\item There are deterministic exactly balanced monotone rules
with vanishing full influences satisfying
\eqref{eq:voteframe}--\eqref{eq:votetransfer} for $H$.
\end{enumerate}
Thus at fixed $m,r$ exactly balanced monotone sequences satisfying
\eqref{eq:neutral_low} can attain $B_m(r)$ in the limit if and
only if some maximizing partition in
its effective dimension satisfies \eqref{eq:switchcriterion}.
In particular every cell of such a partition has nonzero first
moment.
\end{theorem}

\subsection{Necessity}

Write $b_l=\|B_{N,l}\|_{\HH}$, omitting zero blocks, and
$C_l=B_{N,l}/b_l$. Pass to a weak limit $\mu$ of the measures
$\sum_l b_l^2\delta_{C_l}$ on the unit sphere of matrices. Then
$\int CC^\top\,d\mu(C)=I_d$. Fix distinct $i,j$, a nonnegative
continuous test $\psi$ and a constant $t>0$. Independently across
ballots transfer unconditional mass $a_l=t b_l\psi(C_l)$
from $j$ to $i$. This is a switch with conditional probability
$m a_l$ on choice $j$, legitimate for large $N$.
The change of $R_N$ has mean tending to
\[
               t\sqrt m\int\psi(C)C(e_i-e_j)\,d\mu(C)
\]
and total variance at most $2m\sum_l a_l b_l^2=o(1)$.
The changed profile has likelihood ratio with squared $L^2$
norm $\prod_l(1+2m a_l^2)=O(1)$. Hence the mean absolute
approximation error for each component in \eqref{eq:votetransfer}
still tends to zero under the changed law. The joint central
limit theorem, the null boundary and monotonicity imply that
the displayed translation can only increase $H_i$, almost
everywhere. Taking arbitrary $t$ and localizing $\psi$ at
each point of the support shows
$C(e_i-e_j)\in K_i(H)$ for every $C$ in the support.
The matrices $CC^\top$ have trace one. Apply Carath\'eodory's
theorem on this affine hyperplane to $I_d/d$ and absorb the
square roots of $d$ times the respective weights into the matrices.
This proves \eqref{eq:switchcriterion}.

For fixed $i$ the vectors in \eqref{eq:switchcriterion} span
$\R^d$, since the $e_i-e_j$ span $U$. For any nonzero
$v\in K_i(H)$, almost every slice parallel to $v$ is constant
or the indicator of an upper half-line modulo null sets.
Indeed one can convolve first with smooth positive approximate
identities, then pass to almost everywhere limits on the lines.
A nontrivial half-line with endpoint $b$ contributes
$|v|\varphi(b)>0$ to the component of the first moment along
$v$. If that moment vector vanishes, $H_i$ is therefore
invariant along every spanning direction, hence constant
almost everywhere. Balance excludes this possibility.

\subsection{Exact quotas for deterministic rules}

We give the discrete correction in detail. A correction by
arbitrary changes on a small set of profiles need not preserve
monotonicity.

\begin{lemma}\label{lem:switchdigits}
Fix $m\ge2$ and write $b=m-1$. For every sufficiently large $n$,
each integer $u\equiv1\pmod b$ with
\[
       c_1m^n\le u\le c_2m^n,\qquad 0<c_1<c_2<m^{-m}/2 ,
\]
where $c_1,c_2$ are fixed, is of the form
$\sum_{S\in\mathcal D} b^{|S|}$ for a down-set $\mathcal D$
of subsets of $[n]$.
\end{lemma}

\begin{proof}
Take $X\subset[n]$ with $|X|=n-m$ and set
$D=\lfloor(1-1/(2m))n\rfloor$. The total weight of subsets
of $X$ of size at most $D$ is $(1-o(1))m^{n-m}$ by the law
of large numbers for $\mathrm{Bin}(n-m,b/m)$. For $b=1$
an initial segment in increasing size order suffices.

For $b\ge2$ form an antichain of $b-1$ sets of each size
$1,\ldots,D-1$, all meeting $[n]\setminus X$. For size one
use $b-1$ distinct points outside $X$. For the larger sizes
use a further common point outside $X$, together with
$b-1$ sets of each size $1,\ldots,D-2$ inside $X$ forming
an antichain. Here are details of the latter construction.
For $t\ge1$ take the binary prefix code for $t$ consisting of
$\lfloor\log_2 t\rfloor$ zeros followed by the binary expansion
of $t$. Append a fixed-length binary index for the $b-1$ copies.
Encode each bit by choosing one point from the corresponding
pair of consecutive points of $X$. For $t$ above a fixed
threshold the code uses at most $t$ pairs and has length
$O_b(\log(t+1))$. Fill to size $t$ with points strictly after
all pairs used by that word. Two different words differ within
the common part of their lengths, so neither set contains
the other. The finitely many smaller sizes are realized by
disjoint sets in a fixed initial block, skipped entirely by
the coding construction. All these choices fit since
$|X|-D$ grows linearly.

Include the strict subsets of the antichain and the empty
set. Their total weight is at most $1+O_m(n)m^{D}=o(m^n)$.
Add the remaining subsets of $X$ through size $D$ in increasing
size order, stopping immediately before the sum would exceed
$u$. The residual is divisible by $b$ and less than $b^D$.
Its base-$b$ digits select at most $b-1$ of the antichain
members at each size. Adding them realizes the desired sum.
\end{proof}

\begin{lemma}\label{lem:switchcorrect}
Any sequence of deterministic monotone rules on uniform ballots
whose output laws tend to uniform can be made exactly balanced
and monotone by adding ballots and changing a fraction $o(1)$
of the outcomes on the extended spaces.
\end{lemma}

\begin{proof}
A rule on $N$ ballots has counts $a_i$. Take a small fixed
$\delta>0$ with $2\delta<m^{-m}/2$. Assume that
$|a_i/m^N-1/m|<\delta/(4m)$. Use one extra ballot as a guard
and $n$ further ballots. Take an integer $t$ divisible by $b$
nearest to $(1-\delta)m^{n+1-N}$ and put
\[
                           u_i=m^n-t a_i .
\]
For sufficiently large $n$ these are between $\delta m^n/2$
and $2\delta m^n$ and congruent to one modulo $b$. Use
Lemma~\ref{lem:switchdigits} for each. If the guard votes for
$i$ and the set of the $n$ further ballots not voting for $i$
belongs to $\mathcal D_i$, force the outcome $i$. Otherwise
retain the old rule. There are $u_i$ forcing profiles of the
new ballots for $i$ and $t m^N$ unforced profiles of the new
ballots. Thus the total for $i$ is
$m^N u_i+t m^N a_i=m^{N+n}$, exactly as required.

A switch to $i$ preserves a forced win of $i$ and cannot
newly force a win of any other candidate. On unforced profiles
the original monotonicity applies. The fraction forced is at
most $2\delta$. Take $\delta\downarrow0$ diagonally.
\end{proof}

\subsection{Sufficiency}

Given \eqref{eq:switchcriterion}, use $q$ copies of each map
$A_l/\sqrt q$ and take $H$ of the resulting score plus a fixed
shift of norm at most $1/q$. The shift can be chosen so that
all finitely many comparisons required for monotonicity hold
simultaneously, since each excludes only a null set of shifts.
The central limit theorem and the closed null exceptional set
give convergence of the output probabilities and vanishing
disagreement with the unshifted decision. A single switch
moves the score by $O_m(q^{-1/2})$ with a constant depending on
the maps, so every full influence tends to zero. Apply
Lemma~\ref{lem:switchcorrect}, using zero blocks in the score
for the extra ballots. The correction changes all influences by
$o(1)$. This proves sufficiency. For the assertion about optimal
values use Theorem~\ref{thm:voteinverse} on any sequence
attaining the unrestricted limit. The reverse implication is
given by the construction just proved.

\section{Delay of the first transition for monotone voting}
\label{sec:switchbound}

Write $\mathfrak S_m^\uparrow$ for the supremum of limiting
stabilities of exactly balanced monotone voting rules with
vanishing full influences. In the next theorem we may independently
choose to require deterministic rules, to require invariance under
cyclic shifts of the voters, or to allow randomized rules. We may
also weaken the influence hypothesis to \eqref{eq:neutral_low}.
Suprema allow arbitrary sequences of electorate sizes tending to
infinity. Define
\[
        r_\uparrow=\inf\{r>0:\ \mathfrak S_m^\uparrow(r)>s_m(r)\}.
\]
The value for each choice of conditions is at least $s_m$.
For example, on electorates of prime size the plurality ties can
be resolved by cyclic orbit matching, as in
Lemma~\ref{lem:voteprices}, with equal fractional shares among
tied leaders before matching. A change to the winner makes
the lead strict. The pivotal probability is $O_m(N^{-1/2})$
by the binomial estimate in that proof.

\begin{theorem}\label{thm:switchdelay}
For all sufficiently large $m$, one has
\[
 \mathfrak S_m^\uparrow(r)<B_m(r)
                  \quad (r_0<r<r_1),\qquad
                   r_\uparrow-r_0=m^{-2+o(1)}.
\]
More precisely take any $0<c<2\log 2$ and $\eta>0$. For
sufficiently large $m$ and
$0\le (r-r_0)L\ell^2/\log2\le c$,
\begin{equation}\label{eq:switchgap}
 \min\{B_m-s_m,J m^{-2-\eta}\}
    \le B_m-\mathfrak S_m^\uparrow
    \le \min\{B_m-s_m,J m^{-2+\eta}\},
                     \qquad J=J_r(1/m).
\end{equation}
At each fixed $0<r<1$, however, even the deterministic cyclic
version satisfies
\begin{equation}\label{eq:switchlimit}
       \lim_{m\to\infty}\mathfrak S_m^\uparrow(r)/(mJ)=\V .
\end{equation}
\end{theorem}

The strict inequality follows from Theorem~\ref{thm:switchlift}
by a diagonal sequence. In the specified open interval the only
optimizer is $P_{D_*}$ by Theorem~\ref{thm:firstbranch}. Its
distinguished cell has zero first moment by permutation symmetry
on the ordinary space $V=\mathbf1^\perp\subset\R^k$, $k=m-1$,
and independence of all unused coordinates. To estimate the
gap we return to the notation of Section~\ref{sec:firstbranch}.
We distinguish the actual and reference quotas by writing
\[
 e=1/m,\quad J_m=J_r(1/m),\quad J_k=J_r(1/k),\quad
 s=kJ_k,\quad J_m=(1+O(1/k))s/k.
\]

\subsection{A test using the first moments of the votes}

For a component $F_0$ of a monotone rule let
$z_l=\E F_0 X_l$, with $X_l$ as in \eqref{eq:voteframe}.
For any maps $A_l:U\to\R^k$ and any functions $\Psi_l$ of all
ballots other than $l$ with values in the unit ball of $\R^k$,
\begin{equation}\label{eq:switchtest}
  \left|\sum_l \E F_0\langle A_l X_l,\Psi_l\rangle\right|
       \le\left(\sum_l\|A_l\|_{\HH}^2\right)^{1/2}
                          \sqrt{m+1}\left(\sum_l|z_l|^2\right)^{1/2}.
\end{equation}
Indeed at fixed other ballots put
$d_{lj}=F_0(\omega_{-l},0)-F_0(\omega_{-l},j)\ge0$ and
$\bar d_l=m^{-1}\sum_j d_{lj}$. The squared Hilbert--Schmidt
norm of $\E F_0\Psi_l X_l^\top$ is at most
$m^{-1}\sum_j(\E d_{lj})^2$ by projection off the common
coordinate. This sum equals $|z_l|^2+(\E\bar d_l)^2$,
and $(z_l)_0=\E\bar d_l/\sqrt m$. Apply Cauchy--Schwarz.

Fix $m$ and a balanced sequence of monotone rules satisfying
\eqref{eq:neutral_low}. Let $f$ denote the balanced Gaussian
fractions on $U^N$ constructed in the proof of
Corollary~\ref{cor:votesteps}. In the following statement
expectations on the Gaussian side use $X$ standard in this
space. If $A=(A_1,\ldots,A_N)$ has $k$ unit rows and
$\max_l\|A_l\|_{\HH}\to0$, and $\Psi:\R^k\to\R^k$ is smooth
with norm at most one and bounded derivatives through order
four, then
\begin{align}
 \left|\E f_0(X)
   \{\langle AX,\Psi(AX)\rangle-
                  \operatorname{tr}(AA^\top\nabla\Psi(AX))\}\right|
   \le \sqrt{k(m+1)}\,|\E X f_0(X)|+o(1).
                                                     \label{eq:switchstein}
\end{align}
The rows need not be orthogonal.

To see this take $\Psi_l=\Psi(R-A_lX_l)$ with
$R=\sum_l A_lX_l$ on the ballots. Taylor expansion at $R$
costs $O_{m,\Psi}(\sum_l\|A_l\|_{\HH}^3)=o(1)$ after the
linear term. In that term replace
$\sum_l A_l X_lX_l^\top A_l^\top$ by $AA^\top$ at $L^2$
cost $O_m((\sum_l\|A_l\|_{\HH}^4)^{1/2})$. The resulting
pairing transfers to Gaussian fractions by the testing argument
in the proof of \eqref{eq:votepair} in Lemma~\ref{lem:votecompare}.
Indeed the test grows at most linearly and the score has
second moment $k$ on both spaces, so smooth truncation outside
a large ball costs uniformly little in $L^1$. At each fixed
cutoff the derivatives through order three are bounded uniformly
in $A$, since $\|AA^\top\|_{\rm op}\le k$. The block variance
and replacement estimates for smooth tests use only
$\sum_l\|A_l\|_{\HH}^2=k$ and the vanishing maximum.
In Lemma~\ref{lem:votecompare} the degree-one coefficients of
$Q$ are the ballot coefficients multiplied by a factor tending
to one. Projection changes $Q$ by $o(1)$ in $L^2$, and the
subsequent balancing correction is bounded and $o(1)$ in $L^1$,
hence also $o(1)$ in $L^2$. Thus Bessel's inequality
gives $\sum_l|z_l-\E[X_l f_0(X)]|^2=o(1)$, with Gaussian $X$
in the last expectation.
This proves \eqref{eq:switchstein}.

\subsection{Near equality with one exceptional label}

The Gaussian rule obtained from a vote may be fractional, and its
dimension grows with the electorate. We need a first moment
estimate that is uniform in that dimension.

\begin{lemma}\label{lem:switchnear}
Fix $0<c<2\log 2$ and $\eta>0$. For all sufficiently large $m$,
let $0\le(r-r_0)L\ell^2/\log 2\le c$. Suppose that
$f:\R^n\to\Delta_m$ is balanced, for any finite $n\ge1$, and
\begin{equation}\label{eq:switchnear}
 S_r(f)>s_m(r),\qquad
 \Delta=B_m(r)-S_r(f)\le J_m k^{-2-\eta}.
\end{equation}
There is exactly one exceptional label. Call it $0$ and index
the others by $1,\ldots,k$. After adjoining one independent
Gaussian coordinate in the direction $e_0$, take
$X\sim N(0,I_{n+1})$ and let $f$ ignore that coordinate.
There exist unit vectors $u_i=\sqrt{1-1/k}\,v_i+e_0/\sqrt k$
with $v_i\perp e_0$, $|v_i|=1$ and $\sum_{i=1}^k v_i=0$.
Write $Z_i=u_i\cdot X$, $C=(u_i\cdot u_j)$,
$\mathcal E=\|C-I_k\|_{\HH}^2$ and
$B=\{\max_i Z_i\le y_*\}$, where $\Phi(y_*)^k=e=1/m$.
Then, with $c_1=1/1000$,
\begin{equation}\label{eq:switchsmall}
 |\E X f_0(X)|\le k^{-2-\eta/3},\qquad
 \E|f_0-1_B|\le e k^{-c_1}.
\end{equation}
Moreover $\mathcal E=O(k^{-1-\eta}/(rd^4))$. For $1\le i\le k$
the moments $a_i=\E X f_i(X)$ satisfy
\[
       |a_i|\ge d/(2k),\qquad
       \left|\frac{a_i}{|a_i|}-u_i\right|\le k^{-c_1},
                    \qquad d=\tail^{-1}(1/k).
\]
All bounds are independent of $n$.
\end{lemma}

The strict inequality in \eqref{eq:switchnear} is essential.
At $r_0$ the simplex has zero deficit and no exceptional label.

\begin{proof}
\emph{Choosing a hard rule.}
Maximize the linear functional $\langle g,T_r f\rangle$ over
balanced rules on the original Gaussian space. The price argument
of Theorem~\ref{thm:insidetransfer} gives a maximizing assignment.
On each set with a given collection of tied maximizers, split the
set into pieces of the assigned masses by nonatomicity. Thus $g$
can be taken to be a partition, with each chosen label maximizing
$T_r f_i/s+p_i$ for suitable prices $p_i$. By feasibility of $f$
and the quadratic identity,
\begin{equation}\label{eq:switchhard}
 \begin{aligned}
 S_r(g-f)+2\langle g-f,T_r f\rangle
      &=S_r(g)-S_r(f)\le\Delta,\\
 \langle g-f,T_r f\rangle&\ge0.
 \end{aligned}
\end{equation}
Both terms on the left of the first line are nonnegative.

By Theorem~\ref{thm:firstbranch}, $r_0=r_c$. Along any subsequence
on which the rescaled parameter converges, its limit lies in
$[0,c]$ and equals the limit of $\lambda_m$ by
\eqref{eq:finephysical}. In particular $T_*/L\to1$. Both deficits
are $o(J_m\beta/L)$, so Theorem~\ref{thm:finesteps} allows only
counts zero and one, since $c<\Lambda_1$. Count zero would force
a simplex by Theorem~\ref{thm:exactzero}, contrary to
\eqref{eq:switchnear} and \eqref{eq:switchhard}.

For either rule the comparison of \eqref{eq:finebudget} at
$t_1=L$ with Lemma~\ref{lem:finelower} incurs at most
$\Delta/J_m$ in addition to the errors in \eqref{eq:fineequal}.
This is $O(k^{-2-\eta})$, absorbed even after division by
the coefficient of the exceptional stability, a constant times
$\tau=r^{1/8}$. Thus \eqref{eq:fineequal} holds with the value
of the rule in place of $B_m$. For the exceptional label $0$
of $f$ this means $S_r(f_0)=o(J_m)$, or equivalently
$S_r(f_0)/J_m=o(1)$. The same bound holds for the exceptional
component of $g$. Each ordinary component has stability at least
$(1-\tau)J_m$, and
$\|T_{\sqrt r}(f_i-g_i)\|_2\le\sqrt{\Delta}=o(\sqrt{J_m})$.
Thus label $0$ is exceptional for both rules.

\smallskip
\noindent\emph{Aligning the ordinary labels of $g$.}
We detail where the proof of Theorem~\ref{thm:firstbranch}
uses an optimal value. For the first test in
Lemma~\ref{lem:finelinear}, the upper comparison uses only the
preliminary estimates, and the estimate for its slack follows
from \eqref{eq:fineexact} and the preceding version of
\eqref{eq:fineequal}. Even allowing for the factor $1/\tau$,
the added error $O(\Delta/(m\tau J_m))$ is
$o(m^{-1-48\chi r})$. The upper comparison in
Section~\ref{sec:insidereduce} uses the indicator of the
exceptional decision, available for $g$. In \eqref{eq:insideouter}
its left side now uses $S_r(g)$ in place of $B_m$. Comparison
with \eqref{eq:insidelower} costs at most $\Delta/J_m$, smaller
than both $m^{-1/100}$ and $m^{-1/200}$. Thus \eqref{eq:insidegram},
\eqref{eq:insidereal} and the proof of Theorem~\ref{thm:insidegeometry}
at $j=1$ give the same estimates for $g$.

Adjoin the unused coordinate now. The constrained alignment of
Lemma~\ref{lem:branchinput} gives \eqref{eq:branchinput},
\eqref{eq:branchalign} and \eqref{eq:exactmax} for $g$.
These and balance suffice for Proposition~\ref{prop:branchfill},
and $E=\{g_0=1\}$ meets the mass and box hypotheses of
Proposition~\ref{prop:branchopt}. The independent competitor in
Corollary~\ref{cor:branchnear} has value at most $B_m$, since
the supremum is over all finite dimensions. The comparison
therefore costs at most
\[
   \Delta/s\le (1+O(1/k))\,k^{-3-\eta}.
\]
This error fits in $O(k^{-2-c'}(1+\mathcal E))$ for a sufficiently
small fixed $c'>0$ in that proof. We obtain \eqref{eq:branchnear},
in particular $\sqrt{\mathcal E}\le k^{-c''}$ for some $c''>0$.
Since $C$ is now positive definite, the original dimension
necessarily satisfies $n\ge k-1$.

\smallskip
\noindent\emph{Prices and the relative losses.}
The prices selecting $g$ come from $T_r f$. For each fixed $p>2$,
eventually $r(p-1)\le1$, so hypercontractivity and
\eqref{eq:switchhard} give, for every ordinary $i$,
\[
 \frac{\|T_r(f_i-g_i)\|_p}{s}
 \le \frac{\|T_{\sqrt r}(f_i-g_i)\|_2}{s}
 \le \frac{\sqrt{\Delta}}s
 \le k^{-1-\eta/2+o(1)}.
\]
Here $J_m=(1+O(1/k))s/k$ and $s=k^{-1+o(1)}$.
With $q(z)=\exp(-k\tail(z))$ and $h=T_rq/s$, the same argument
using \eqref{eq:branchinput} gives
\[
   \|T_r g_i/s-h(Z_i)\|_p\le
               k^{-0.002}\sqrt{J_k}/s=k^{-0.002+o(1)}.
\]
For any fixed $A>0$, Markov's inequality and a union bound give
\[
 \PP\left(\max_{1\le i\le k}|T_r f_i/s-h(Z_i)|>k^{-0.001}\right)
               \le k^{1-0.001p+o(1)}\le k^{-A}
\]
on choosing $p>1000(A+2)$. This proves \eqref{eq:branchraw}
for the scores selecting $g$, with the same threshold.
The extreme-price argument in Section~\ref{sec:branchchanges}
uses only this estimate, the quotas of $g$, the bound on
$\PP(E\triangle B)$ and the law of $Z$. In particular one can
still choose its $\delta>0$ with
$10\delta<\min(0.001,0.0008,c'')$. The ordinary transfers of
$g$ satisfy \eqref{eq:branchdist}.

Use the reference partition $P^*(Z)=P_{D_*}(Z)$ and scores
$h_i^*=T_{r,I_k}P_i^*$ of Section~\ref{sec:branchchanges}.
Thus the smoothing defining $h_i^*$ uses independent coordinates
before evaluation at $Z$. Put $I=\argmax_i Z_i$,
$G=h_I^*-h_0^*$ and $\lambda_*=\lambda_{D_*}$. For any balanced
rule $v$ on the extended space write
\[
 \begin{aligned}
 Q(v)&=S_r(v-P^*(Z)),\qquad
 \nu(v)=\E\big[|v_0-1_{D_*}(Z)|\,|G(Z)-\lambda_*|\big],\\
 \mathcal L(v)&=-\sum_{i=0}^k\E[(v_i-P_i^*(Z))h_i^*(Z)]
                       -\lambda_*\,\E[v_0-P_0^*(Z)] .
 \end{aligned}
\]
Pointwise maximization gives $\mathcal L(v)\ge\nu(v)$ also
for fractional $v$. In fact the difference is
$\E\sum_{i=1}^k v_i(h_I^*-h_i^*)$. Define
$\Xi=srd^4\mathcal E/k^2$ and $R_C=s k^{-2-1/4}\mathcal E$.
Since $\E[v_0-P_0^*(Z)]=e-\PP_C(D_*)$, the quadratic expansion
with \eqref{eq:branchvalue} and \eqref{eq:branchchange} gives,
for some $b_0>0$,
\[
 S_r(v)\le U_k^0-b_0\Xi-2\mathcal L(v)+2Q(v)+R_C .
\]
Indeed the error from replacing the true smoothed scores by
$h_i^*$ is at most $2\sqrt{Q(v)R_C}\le Q(v)+R_C$.

For $g$ let $\nu=\nu(g)$ and use its ordinary transfer loss
$u_w$ from Section~\ref{sec:branchfinish}. The trace estimate
\eqref{eq:branchtrace2} uses the reference scores and
\eqref{eq:branchdist}. The moment cancellation in
\eqref{eq:branchmomentall} uses the constrained alignment
\eqref{eq:branchalign} for $g$ and its balance. The transfers
are independent of the added coordinate since both $g$ and $I$
ignore it. Hence \eqref{eq:branchquadfinal} applies to $Q(g)$,
and the pointwise exchange bound in the same proof gives
$\mathcal L(g)\ge b_1(\nu+s u_w)$ for a fixed $b_1>0$.
Neither bound requires $g$ to maximize against $T_r g$.
Choose the cutoff $R$ in \eqref{eq:branchquadfinal} with
$2\eta'_R<b_1/2$, then take $k$ large. The angular remainders
are $o(\Xi)$ since $k^{-c'}/(rd^4)\to0$ for every fixed
$c'>0$. Thus
$2Q(g)+R_C\le b_0\Xi/2+b_1(\nu+s u_w)$.
By \eqref{eq:firstspacing} and Theorem~\ref{thm:firstbranch},
$U_k^0=B_m$ throughout the stated window. With
$c_2=\min(b_0/2,b_1)$ we conclude
\begin{equation}\label{eq:switchcost}
  c_2(\Xi+\nu+s u_w)
      \le U_k^0-S_r(g)\le\Delta\le s k^{-3-\eta}(1+O(1/k)).
\end{equation}
In particular
\[
  \mathcal E=O\big(k^{-1-\eta}/(rd^4)\big),\qquad
  \nu/s+u_w=O(k^{-3-\eta}),\qquad Q(g)=O(\Delta).
\]
By \eqref{eq:switchhard}, $Q(f)\le2Q(g)+2S_r(f-g)=O(\Delta)$.
Applying the same quadratic expansion to $f$ gives
$2\nu(f)\le2\mathcal L(f)\le\Delta+2Q(f)+R_C=O(\Delta)$.
This step controls the decision of the fractional rule itself.

\smallskip
\noindent\emph{From the loss to the first moments.}
Take $h_*=k^{-1-\eta/2}$. We claim
\[
              \PP_C(|G-\lambda_*|\le s h_*)
                                    \le e h_* k^{o(1)} .
\]
First work with independent coordinates. With $M=\max_i Z_i$,
the normalized score in \eqref{eq:branchscore} satisfies
\[
 H(M,Z)-2T_{r,I_k}1_{D_*}(Z)/s\le G(Z)/s\le H(M,Z).
\]
As in the proof of \eqref{eq:branchtrace2}, the product
estimate and \eqref{eq:branchDclose} give typically
$H(M,Z)=h_0(M)+O(k^{-1/2+o(1)})$ and
$T_{r,I_k}1_{D_*}(Z)/s=e/s+O(k^{-1/2+o(1)})$.
By \eqref{eq:onefine2}, $|\lambda_*/s-h_0(y_*)|\le k^{-c' r}$
for some $c'>0$. These errors, $e/s$ and $h_*$ are all
$o(rd/\ell_0)$, where $\ell_0=k\varphi(y_*)/\Phi(y_*)\asymp Ld$.
On $|x-y_*|\le1/\ell_0$, Lemma~\ref{lem:onescore} gives
$h_0'(x)\ge c'rd$. Indeed its scalar score is $s h_0(x)$,
and the normalizations $mJ_m$ and $s$ differ by a factor
$1+O(1/k)$. By monotonicity the band is contained in
$|M-y_*|\le1/\ell_0$ outside an event of arbitrarily small
polynomial probability.

On each winning fiber inside $|Z|_\infty\le C'd$,
\eqref{eq:onegrowth} and monotonicity give a band of length
$O(h_* /(rd))$, since $C'd\le d/(12r)$ and $s h_*<\lambda_*/2$
eventually.
Its relevant part has scalar density at most $k^{-1+o(1)}$,
and the remaining independent coordinates must be below
$y_*+1/\ell_0$, of probability $O(e)$. Sum over the $k$
winners, taking $C'$ and the exceptional power large in terms
of $\eta$. H\"older's inequality with the unaveraged likelihood
ratio from the proof of Lemma~\ref{lem:branchperm}, bounded
in every fixed $L^p$ for large $k$, gives the claim.
Consequently, for $v=f,g$,
\[
 \E|v_0-1_{D_*}(Z)|\le\frac{\nu(v)}{s h_*}+e h_* k^{o(1)}
                              \le k^{-2-\eta/2+o(1)} .
\]
Together with \eqref{eq:branchDclose} and the same likelihood
bound this gives $\E|f_0-1_B|\le e k^{-1/2+o(1)}$.

Under the independent law $\E_\circ Z1_{D_*}=0$ by permutation
symmetry and independence of the common mean. The linear term
of the likelihood ratio is $\sum_{i<j}D_{ij}Z_iZ_j$ with
$D=C-I_k$. In each component its integral against $Z1_{D_*}$
vanishes. The coefficients are constant on edges incident to
the component and on the remaining edges, and both sums of
entries vanish by $D\mathbf1=0$. The remainder has $L^p$ norm
$O_p(\mathcal E)$ for every fixed $p$ by the series in
Lemma~\ref{lem:branchperm}. Test against a unit vector, use
H\"older and $\PP_\circ(D_*)=e$, then apply Gaussian regression
with $\|C^{-1}\|_{\rm op}\le2$. This gives
$|\E X1_{D_*}(Z)|\le e k^{o(1)}\mathcal E$.
For $|b|\le1$ with $\E|b|=p>0$, truncate each unit projection
of $X$ at $\sqrt{2\log(2/p)}$ in absolute value. The normal
tail bound gives $|\E Xb|=O(p\sqrt{\log(2/p)})$. Applying it to $f_0-1_{D_*}(Z)$ yields
\[
      |\E X f_0(X)|\le e k^{o(1)}\mathcal E+
                           k^{-2-\eta/2+o(1)}
                       \le k^{-2-\eta/3}.
\]

Finally the degree-one terms of \eqref{eq:branchinput} and
\eqref{eq:switchhard} give, uniformly for $i\ge1$,
\[
 |a_i-u_i\E[Z_i q(Z_i)]|
   \le k^{-0.002}\sqrt{J_k/r}+\sqrt{\Delta/r}
   \le k^{-1-0.002+o(1)} .
\]
Since $\E[Z_i q(Z_i)]\sim d/k$ by the substitution
$t=k\tail(Z_i)$, this proves the assertions for $a_i$.
The last coordinate of each moment of $f$ is zero. Thus the
moments used in \eqref{eq:switchstein} remain in the original
space, regardless of its dimension.
\end{proof}

\subsection{A nonzero boundary test}

Suppose the lower bound in \eqref{eq:switchgap} fails along a
sequence $m\to\infty$. For each such fixed $m$, choose a sequence
of admissible voting rules whose limiting value exceeds both
$s_m$ and $B_m-J_m m^{-2-\eta}$. Gaussian replacement and
balancing preserve the value up to $o(1)$ as $N\to\infty$.
Thus the resulting $f$ eventually satisfies \eqref{eq:switchnear}
with $\eta/2$ in place of $\eta$. Apply Lemma~\ref{lem:switchnear}
and pass to a subsequence with the same exceptional label $0$.
Take $A$ on $U^N$ with rows $a_i/|a_i|$ for $1\le i\le k$.
By the degree-one transfer, \eqref{eq:neutral_low} and the
lower bound $d/(2k)$ on the lengths, its maximum block norm
vanishes as $N\to\infty$. The unused coordinate may be added
with a zero column when comparing $AX$ to $Z$.
In \eqref{eq:switchstein} use
\[
        \Psi_i(z)=\frac{\exp(t z_i)}{\sum_j\exp(t z_j)},
                         \qquad t=L^5 .
\]
First take $N$ so large that the replacement error in
\eqref{eq:switchstein} is below $k^{-10}$. We show that its
left side is $(1+o(1))e\ell_0$.

For this purpose replace $f_0$ by $1_B$ and $AX$ by $Z$,
replacing $AA^\top$ by $C$. These changes cost $o(e)$.
In fact all projections are bounded by $C'd$ off a set of
arbitrarily small polynomial probability, and the two lists
differ in sup norm there by $O(k^{-c_1}d)$ by
\eqref{eq:switchsmall} and Gaussian tails. The two covariance
matrices differ entrywise by $O(k^{-c_1})$. The sum of the
absolute entries of the first two derivative tensors of
$\Psi$ is bounded by $2t$ and $6t^2$, respectively, by
differentiating the probability vector. Thus the integrand
and its changes cost only powers of $L$ times the indicated
bounds, with the mass factor $O(e)$ for the latter. Finally
replace $C$ by $I_k$ in the trace and in the law of $Z$,
at cost $o(e)$ by the unaveraged likelihood bound and
$\sqrt{\mathcal E}\le k^{-1/2+o(1)}$.

Gaussian integration by parts in the independent box gives
\begin{align*}
 &\E_\circ 1_B
  \{\langle Z,\Psi(Z)\rangle-\operatorname{div}\Psi(Z)\}\\
 &\qquad =-k\varphi(y_*)\Phi(y_*)^{k-1}
       \E_\circ[\Psi_1(Z)\mid Z_1=y_*,\ Z_j\le y_*\ (j>1)]
          =-(1+o(1))e\ell_0 .
\end{align*}
Indeed the conditional probability that another coordinate
is within $L^{-3}$ of the top is $O(L^{-3}\ell_0)=o(1)$.
Otherwise $\Psi_1\ge1-k\exp(-L^2)$. This proves the claim.
By \eqref{eq:switchsmall} with exponent $\eta/2$, the right
side of \eqref{eq:switchstein} is at most
$\sqrt{k(m+1)}\,k^{-2-\eta/6}+k^{-10}=o(e)$, a contradiction.
This proves the lower bound even for randomized rules under
\eqref{eq:neutral_low}.

\section{A monotone correction of the curved threshold}
\label{sec:switchconstruct}

We prove the upper bound of \eqref{eq:switchgap}. The common
mean in the independent scores has standard deviation $k^{-1/2}$.
Using it directly as the extra coordinate in a voting rule would
give too large an error. A cancellation in the first derivative
of the fluctuating threshold permits a smaller perturbation.

Use independent raw coordinates $Z_1,\ldots,Z_k$, their centered
vector $Y=Z-\bar Z\mathbf1$, and $T=\sqrt k\,\bar Z$. Thus $T$
is standard normal independent of $Y$. In the notation of
Section~\ref{sec:branchfield}, choose $C'$ large and let $A_2$
be $A_1$ clipped in its argument to $[-C'd,C'd]$. Set
\[
 \begin{split}
   w_2(Y)&=\sum_i A_2(Y_i),\qquad
   \xi= 2\ell_0/k+4\operatorname{Lip}(A_2),\\
   E_t&=\{\ell_0(\max_i Y_i-y_*)\le w_2(Y)+\xi T+t\}.
 \end{split}
\]
The function $t\mapsto\PP(E_t)$ increases continuously from
zero to one. Take $t=t_0$ giving mass $e$, and set $E=E_{t_0}$.
We will prove
\begin{equation}\label{eq:switchvalue}
 S_r(P_E)\ge U_k^0-s k^{-3+o(1)},\qquad
       \xi\lessapprox k^{-1},\qquad |t_0|\lessapprox k^{-1}.
\end{equation}

\subsection{Cancellation and the conditional law at the threshold}

In this proof bounds using $\lessapprox$ on typical inputs
allow a deterministic factor $k^{o(1)}$ outside a set of
probability $O(k^{-40})$. One may increase the exceptional
power by taking the cutoffs and moment orders larger. The
integral in \eqref{eq:branchA} may be differentiated before
expectation. Integration by parts gives
\[
 \E A'(Z_1)=-a r\ell_0/k+h_0'(y_*)/(k-1)+O(k^{-50}).
\]
Indeed $\E l_y'(Z_1)=-r\varphi(y)/\Phi(y)$, and the second
term follows by differentiating $h_0$ and integrating in
$y$. The omitted tails cost $O(k^{-50})$ by the cutoffs.
Since $b=h_0'(y_*)/\ell_0$,
\[
       k\E A_1'(Z_1)=\frac{k\E A'(Z_1)}{b-a r}
                                  =\ell_0+O(\ell_0/k).
\]
By independence and the fixed moment bounds for the first
two derivatives in Lemma~\ref{lem:branchfield}, typically
$\sum_i A_1'(Z_i)=\ell_0+O(k^{-1/2+o(1)})$ and
$\max_i |Z_i|\le C'd/2$. Taylor expansion gives
\begin{equation}\label{eq:switchcancel}
        w_2(Y)=w(Z)-\ell_0\bar Z+O(k^{-1+o(1)}).
\end{equation}
In particular the two corrections by the common mean cancel
in $E_t$, and $\xi\lessapprox k^{-1}$ by the scalar derivative
bound.

We need an estimate finer than the general transfer bound
\eqref{eq:branchband}. Here independence gives, with
$\mathcal L$ either the original law or the conditional law
of a correlated copy given a typical first input,
\begin{align}
 \mathcal L\{v\le w+t\}-\mathcal L(B)
      &=e\big(\E_{\mathcal L}w+t+O(k^{-1+o(1)})\big)
                       \qquad (|t|\le k^{-1/2}).       \label{eq:switchband}
\end{align}
The estimate also holds for a fixed constant times this
range. We give the details. In both cases the coordinates
are independent under $\mathcal L$. Write $x=y_*+u/\ell_0$.
On $|u|\le K_k$ with $K_k=k^{-1/2+o(1)}$, chosen to
dominate $|w|+2k^{-1/2}$ except on an event of probability
$O(k^{-40})$, the density of $v$ is
\[
                         e(1+O(k^{-1/2+o(1)})).
\]
For the conditional law use the product expansion in
Lemma~\ref{lem:branchfield} at $x$ together with its
first derivative. Explicitly the centered sum of $l_x$
and the sum of its $x$ derivatives are both
$\lessapprox k^{-1/2}$, by the same independent moment
bounds on the summands and one further derivative for
uniformity. The sums of products of each summand with its
derivative are $\lessapprox k^{-1}$. The unperturbed density
is $k\varphi(x)\Phi(x)^{k-1}/\ell_0$. The tail assertion for
$w$ follows from \eqref{eq:branchgrad} at arbitrary fixed
orders and Markov's inequality also for the conditional
exceptional probability. The notation $k^{o(1)}$ here can
equivalently be obtained by a diagonal choice of fixed
positive powers decreasing to zero.

At any such height and any prescribed winner, couple the
conditional list on that face to a fresh list of law
$\mathcal L$. Set the winner to $x$, keep all other scores
below $x$, and independently redraw those above $x$ from
their laws truncated at $x$. The expected number above $x$
before redrawing is $O(L)$ by the same product estimate.
With probability $1-O(k^{-40})$ the number changed is at
most $1+L^2$ by the exponential moment bound for a sum of
independent indicators. All original and redrawn coordinates
are within the scalar cutoff except at the same negligible
cost. Thus the value of $w$ on the face differs from that
on the fresh list by at most $k^{-1+o(1)}$, uniformly in
the winner and height in this coupling. In the integral over
$u$, sandwich the face probabilities by the fresh probabilities
with $t$ shifted by $\pm k^{-1+o(1)}$. Subtract $1_{\{u\le0\}}$
before integrating. The density replacement costs
$e O(k^{-1+o(1)})$, and the sandwich gives
\eqref{eq:switchband} by integrating the indicator differences.
The omitted tails cost $O(k^{-20})$ by increasing the
exceptional power, using the scalar global bounds.

In the original law $\E w=0$. Equation \eqref{eq:switchcancel}
and $|\xi T|\lessapprox k^{-1}$ sandwich $E_t$ between
these same tests with threshold shifts $O(k^{-1+o(1)})$,
up to negligible probability. This proves the estimate on
$t_0$ by bracketing $e$. The sandwich holds for the conditional
law as well by Markov's inequality applied to the probability
of the original exception, using a larger power there. We obtain
\begin{align}
 \PP(E\triangle\widehat B)&\lessapprox e/k,&
     T_r1_E&=T_r1_B+e T_r w+O(e k^{-1+o(1)})
                                  \quad\text{typically}. \label{eq:switchE}
\end{align}

\subsection{The stability cost}

For $I=\argmax_i Z_i$ the normalized difference of ordinary
and exceptional scores of $P_E$, before adding prices, is
\[
             H(M,Z)-T_r1_E/s-
                  \sum_i1_{\{I=i\}}T_r(1_E1_{\{I=i\}})/s .
\]
The last sum is typically $\lessapprox k^{-1}$, since the
individual removed masses are $e/k$ and for any fixed $p$
hypercontractivity gives
$\|T_r1_F\|_p\le\PP(F)^{1/(1+(p-1)r^2)}$. Subtract the
displayed difference from the constant $\lambda$ of
Section~\ref{sec:branchfield}. The result is
$Z_*+O(k^{-1+o(1)})$ typically by \eqref{eq:switchE}.
For $P=|1_{D_*}-1_{\widehat B}|$ set
$\nu_1=\E[P\min(1,|v-w|)]$. The linear change from $P_E$
to $P_{D_*}$ divided by $s$ is at most
\[
                            -c b\nu_1+k^{-3+o(1)} .
\]
Indeed the constant price cancels by balance. The proof of
\eqref{eq:branchlinear} for $\mathcal E=0$ has error
$O(k^{-1+o(1)}d_1^2)$ with $d_1=k^{-1+o(1)}$ before
weakening its exponent. It applies with the additional score
error just obtained. Also $E$ and $\widehat B$ differ only
on $|v-w|\lessapprox k^{-1}$ on the typical set, where the
priced score is $\lessapprox k^{-1}$ by \eqref{eq:branchlin}.
Their mass of disagreement is bounded by \eqref{eq:switchE}.

The quadratic change divided by $s$ is at most
\[
  \frac4s\big\{S_r(P)+S_r(1_{E\triangle\widehat B})\big\}
                        \le o(b)\nu_1+k^{-3+o(1)} .
\]
Here ordinary changes are a split of the exceptional changes,
so positivity gives the first bound. Apply
\eqref{eq:branchtrace} using \eqref{eq:branchDclose},
and hypercontractivity to the second mass. This proves
\eqref{eq:switchvalue}.

\subsection{Implementing the correction by cyclic voting}

Index the candidates by $0,1,\ldots,k$. For a profile with count
vector $n$ on $N$ ballots put
\[
 U=\mathbf1_m^\perp,\qquad V=\{z\in U:z_0=0\},\qquad
 Z^N=\sqrt{m/N}\,(n-N\mathbf1_m/m).
\]
Writing $P_U,P_V$ for orthogonal projections, take $Y=P_V Z^N$
with its zeroth coordinate omitted and
$T=\langle Z^N,P_U e_0/|P_U e_0|\rangle$. Since $Z^N$ converges
to a standard Gaussian on $U$, their joint limit is exactly
the independent Gaussian pair used above. Order nonunanimous
cyclic orbits by
\[
          \ell_0(\max_i Y_i-y_*)-w_2(Y)-\xi T .
\]
Use the lowest $H=(m^{N-1}-1)/N$ orbits for candidate 0 and
the largest ordinary count otherwise, with $N>m$ prime.
If $a$ orbits lie strictly below the cutoff and $b$ lie on it,
give candidate 0 a fraction $(H-a)/b$ on each of these $b$ orbits.
Split the remaining share on each orbit equally among the leading
ordinary candidates. Permuting ordinary names preserves the score,
so each receives $H$ units. The positive assignments therefore
satisfy Hall's condition after making $H$ copies of each candidate.
Matching as in Lemma~\ref{lem:voteprices} makes the allocation
integral without introducing a new edge. Give unanimous
profiles to their candidate. These choices are consistent
with strict score comparisons for large $N$, since $w_2$ is
bounded for fixed $k$ and the cutoff tends to $t_0$ by
continuity and strict increase of its limiting distribution.

In units of $\sqrt{m/N}$ a switch from ordinary $j$ to 0
changes $Y$ by $-P_V e_j$ and increases $T$ by
$\sqrt{1+1/k}$. The maximum can increase by at most $1/k$
and the change in $w_2$ is at most $2\operatorname{Lip}(A_2)$
in those units. Thus the score strictly decreases. A switch
to a winning ordinary candidate makes its lead strict and
raises the maximum by at least $1-1/k$ with no increase of
$T$. The same Lipschitz estimate gives a strict increase of
the score. This verifies monotonicity also on tied profiles.

In fact for any cyclic monotone rule each component influence
is $O_m(N^{-1/2})$. At fixed other ballots the value on a
vote for that component is a maximum. Since the values lie
in $[0,1]$, the variance is at most this maximum minus the
mean, hence after averaging at most $m$ times the covariance
with the indicator of a ballot for that candidate. Sum over
ballots and use Cauchy--Schwarz against the total count, then
divide by $N$ using cyclic invariance. The joint central limit
theorem and the null ties give limiting stability $S_r(P_E)$.
This proves the upper bound in \eqref{eq:switchgap}.

By Theorems~\ref{thm:onephase} and \ref{thm:firstbranch},
$(B_m-s_m)/J$ starts at zero and has derivative $(1+o(1))\ell$
uniformly in the window of \eqref{eq:switchgap} on the right.
There is no improvement below $r_0$. Fix $0<\epsilon<1$ and use \eqref{eq:switchgap} with
$\eta=\epsilon/2$. Up to $r_0+m^{-2-\epsilon}$ the gain
$B_m-s_m$ is below $Jm^{-2-\eta}$, so the monotone value is
$s_m$. At $r_0+m^{-2+\epsilon}$ the gain exceeds $Jm^{-2+\eta}$,
and the monotone value is strictly larger than $s_m$.
This proves $r_\uparrow-r_0=m^{-2+o(1)}$ without assuming that
the set of strict improvement is an interval.

Finally, \eqref{eq:switchlimit} follows from
Corollary~\ref{cor:votemonotone} and Theorem~\ref{thm:voteopt}.
This proves Theorem~\ref{thm:switchdelay}.

\section{Further questions}\label{sec:questions}

For $m\ge3$ put $\mathcal R_m=\{r\in(0,1): B_m(r)>s_m(r)\}$.
For large $m$ its left endpoint is $r_0$ of Theorem~\ref{thm:initialintro}.

\begin{question}[The least number of labels]\label{qu:least}
What is the least $m$ for which $\mathcal R_m$ is nonempty?
\end{question}

The upper bound $2^{128}+1$ follows from Theorem~\ref{thm:one}
at $r=1/2$. A search restricted to constant scores could miss a
smaller example. For large $m$ there is an interval on which the
curved partition wins while the constant score still loses.

\begin{question}[The upper endpoint]\label{qu:upper}
For each sufficiently large fixed $m$, is there an $\eta_m>0$
such that the simplex maximizes throughout $(1-\eta_m,1)$?
Is $\mathcal R_m$ connected?
\end{question}

By Corollary~\ref{cor:failureinterval} the component starting
at $r_0$ extends beyond $r_{m-1}^+$. A perimeter comparison for
fixed partitions leaves open the case of competitors approaching
the simplex as $r\uparrow1$.

\begin{question}[Several exceptional cells]\label{qu:several}
Fix $j\ge2$. For all sufficiently large $m$ and $r_{j-1}<r<r_j$,
what are the maximizing partitions up to equivalence? Is there only
one equivalence class?
\end{question}

Section~\ref{sec:endpart} settles the case $j=1$. For $j\ge2$,
Theorem~\ref{thm:insidegeometry} determines entry and choice within
the group up to probability $m^{-1-1/1000}$. The remaining error
can include points close to several ties at once.

\begin{question}[Transitivity on labels]\label{qu:symmetry}
Fix $0<r<1$. For all sufficiently large $m$, does every equivariant
rule with a transitive action on the labels satisfy $S_r(f)\le s_m(r)$?
\end{question}

Equal cell energies give the simplex bound to leading order
(Theorem~\ref{thm:classes}). Transitivity on unordered pairs gives
the exact bound with a quadratic deficit (Theorem~\ref{thm:neutral}).

\begin{question}[A bounded number of convex pieces]\label{qu:pieces}
Fix $0<r<1$. Do the lower and upper limits $L_K$ and $U_K$ in
Theorem~\ref{thm:convexity} agree for each $K\ge1$? If so, does
$K^4(\V-L_K)$ converge as $K\to\infty$?
\end{question}

Already for convex cells we have $\Gamma(1+\alpha)^2<L_1\le U_1<\V$.
For general $K$, \eqref{eq:convexity} determines the order of the loss.

\clearpage
\renewcommand{\RunningHead}{Appendices}
\pdfbookmark[0]{Appendices}{part.appendices}
\appendix

\section{A finite comparison at correlation one half}\label{sec:finite}

We prove \eqref{eq:finite} directly from the density \eqref{eq:psi}.
The margin is small at the lower endpoint $k=2^{128}$. Two estimates
matter. In the difference $s_k-s_{k+1}$ we retain the cancellation
in \eqref{eq:adj} by integrating by parts. To bound the loss at the
cutoff we keep the exponential in \eqref{eq:factor}, which penalizes a
large gap between the two maxima.

Locally in this appendix $r=1/2$, $k\ge2^{128}$ and
\[
 L=\log k>88.71,\qquad T_0=4L,\qquad D=\sqrt{7L/4},\qquad
 \eps=10^{-6},\qquad a=\tfrac23,\qquad G=\Gamma(a).
\]
All terminating decimals denote rational numbers. The numerical
bounds on exponentials and logarithms can be checked using
\[
 \sum_{j=0}^{n}\frac{u^j}{j!}\le e^u\le
 \sum_{j=0}^{n}\frac{u^j}{j!}
 +\frac{u^{n+1}}{(n+1)!}\frac{1}{1-u/(n+2)}
 \qquad(0\le u<n+2),
\]
with $n=24$. In particular $88.71<128\log 2<89$. The optional
program \texttt{check\_constants.py} in the source file verifies
the scalar comparisons by rational arithmetic.
Use $x=x(t)$, $y=x(w)$ and $B=B(x,y)$ as in Section~\ref{sec:maxima}.
With $Q=k(1-(k+1)^{-1/k})$, define
\begin{align*}
 Z&=\frac{s_k}{c_k}=\int\psi_k,\\
 D_0&=\frac{k(s_k-s_{k+1})}{c_k}
       =\int\big((k+1)(1-B)-1\big)\psi_k,\\
 E_{\rm cut}&=k\int_{\max(t,w)\ge Q}\psi_k .
\end{align*}
The integrals are over $(0,k)^2$ with respect to $\dd t\dd w$ unless
otherwise indicated. Discarding agreements on the last label in
\eqref{eq:split} gives
\begin{equation}\label{eq:net}
 \frac{k}{c_k}\big(S_{1/2}(A_{k,1})-s_{k+1}\big)\ge D_0-E_{\rm cut} .
\end{equation}
We will show
\begin{equation}\label{eq:three}
 Z/G^2<1.03,\qquad D_0/G^2>0.324,\qquad E_{\rm cut}/G^2<0.3211.
\end{equation}
These bounds suffice since they imply $s_k>s_{k+1}$ and
$D_0-E_{\rm cut}>0.0029G^2>Z/400$.

\subsection*{Gamma moments}
Let $W$ have density $g(t)/G$ with $g(t)=t^{a-1}e^{-t}$ on $(0,\infty)$.
Write $\log_\pm t=\max(0,\pm\log t)$. We use the estimates
\begin{equation}\label{eq:gammaest}
 G>1.35,\quad \E\log_- W<1.7,\quad
 2\Var(\log W)<8.9,\quad \E\log W\le\log(5/3)-3/2 .
\end{equation}
The degree-five Taylor lower bound for $e^{-t}$ gives
\[
 \int_0^1g(t)\dd t\ge\sum_{j=0}^5\frac{(-1)^j}{j!(a+j)}>1.04950 .
\]
The remaining integral is $e^{-1}\E(1+U)^{-1/3}$ for a mean-one
exponential variable $U$. Conditional on $U\le1$ and $U>1$ the means
of $1+U$ are $2-1/(e-1)$ and $3$, respectively. Applying Jensen's
inequality on each event bounds the integral below by
\[
 e^{-1}\big[(1-e^{-1})(2-1/(e-1))^{-1/3}+e^{-1}3^{-1/3}\big]
 >0.3678(0.632\cdot0.89+0.3678\cdot0.693).
\]
This proves $G>1.35$, whence $\E\log_- W\le 1/(a^2G)<1.7$.
Let $U_1$ have gamma shape $a+1$ and rate one. Differentiating the
logarithm of $\Gamma(a+1)=a\Gamma(a)$ once and twice gives
\[
 \E\log W=\E\log U_1-1/a,\qquad
 \Var(\log W)=\Var(\log U_1)+1/a^2 .
\]
Jensen gives the mean bound. Integrating $t^a\log^2 t$ below one and
using $\log^2 t\le t$ above one gives
$\E[(\log U_1)^2]\le 2/((a+1)^3aG)+a+1<2.2$,
which proves the variance bound.

\subsection*{Comparison with the product gamma density}
On $\boxk=(0,T_0]^2$ both $x,y$ exceed $D$, since Mills' lower bound gives
\[
 k\tail(D)\ge\frac{e^{L/8}}{3(D+1/D)}>4L .
\]
Here $D+1/D\le L/6$ and $e^{L/8}>2L^2$ for $L\ge88.71$.
The Gaussian sum estimate \eqref{eq:sum} now gives
$0\le t+w-k(1-B)\le k e^{-2D^2/3}=k^{-1/6}<\eps$. Thus
\begin{equation}\label{eq:Bbound}
 1-\eps\le e^{t+w}B^{k-1}\le1+2\eps .
\end{equation}
Indeed $-z-z^2\le\log(1-z)\le-z$ for $0\le z\le1/2$,
$64L^2/k<\eps$ and $8L/k+\eps<\log(1+2\eps)$.
Outside the square the mass in \eqref{eq:density} is at most $2k^{-4}$,
so the contributions to $Z$ and $E_{\rm cut}$ are at most $2k^{-3}$ and
$2k^{-2}$, respectively, since $c_k\ge1/k$.

On the square, \eqref{eq:psi}--\eqref{eq:factor} become
\[
 \psi_k=g(t)g(w)F\,e^{t+w}B^{k-1},\qquad
 F=RV,\quad R=\left(\frac{h(d)^2}{h(x)h(y)}\right)^{1/3},
 \quad V=e^{-(x-y)^2/3}.
\]
For $z>0$ Mills' bounds give $z<h(z)\le z+1/z$, so that
$0<(\log h)'(z)=h(z)-z\le1/z$. Integrating along
$dx/d\log t=-1/h(x)$ yields
\begin{equation}\label{eq:hazard}
 |x-y|\le\frac{|\log t-\log w|}{D},\qquad
 -\frac{\log_-t}{D^2}\le\log\frac{h(d)}{h(x)}
                 \le\frac{\log_+t}{D^2}.
\end{equation}
In particular each factor $(h(d)/h(x))^{1/3}$ is bounded by
$\exp(\log(4L)/(3D^2))<1.013$ since $\log(4L)/L$ decreases and
$\log(4\cdot88.71)<5.88$. Hence
$Z\le(1+2\eps)1.013^2G^2+2k^{-3}<1.03G^2$.

\subsection*{The difference between adjacent simplex values}
Let $\dd\nu=g(t)g(w)\dd t\dd w/G^2$ on the positive quadrant. By
\eqref{eq:Bbound},
\begin{equation}\label{eq:Dstart}
 D_0/G^2\ge\int_{\boxk}(t+w-1)F\dd\nu-10^{-5}.
\end{equation}
Indeed $(k+1)(1-B)-1\ge t+w-(1+\eps)$ on the square. Apply the lower
bound in \eqref{eq:Bbound} to $t+w$ and the upper bound to $1+\eps$.
Since $F\le1.03$ and $\int(t+w)\dd\nu=2a$, the total error, including
the negative part outside the square, is at most
$1.03[2a\eps+(1+\eps)(1+2\eps)-1]+2k^{-3}<10^{-5}$.

The factor $t+w-1$ changes sign. To keep the two parts together, put
$\mathcal D=t\partial_t+w\partial_w$ and use
$(tg(t))'=(a-t)g(t)$. Integration by parts gives
\[
 \int_{\boxk}(t+w-1)F\dd\nu
 \ge\int_{\boxk}\left(\tfrac13 F+\mathcal D F\right)\dd\nu-\eps .
\]
The coefficient is $2a-1=1/3$. There is no boundary term at zero
because $F$ is bounded, and the upper edges contribute at most
$2\cdot1.03\,T_0^a e^{-T_0}/G<\eps$.
Now $\mathcal D\log R\ge0$ by monotonicity of $h$, while
\[
 |\mathcal D\log V|
 =\tfrac23|x-y|\,|1/h(x)-1/h(y)|
 \le\frac{2(\log t-\log w)^2}{3D^4}
\]
by $|(1/h)'(z)|\le1/z^2$ and \eqref{eq:hazard}.
For integrability one can bound each derivative of $\log R$ with
respect to $\log t$ or $\log w$ by $1/(3D^2)$ in absolute value.
For $\log V$ the corresponding bound is
$2|\log t-\log w|/(3D^2)$. The log moments in \eqref{eq:gammaest}
therefore justify the integration by parts.
Also $e^u\ge1+u$ and \eqref{eq:hazard} give
\[
 F\ge1-\frac{\log_-t+\log_-w+(\log t-\log w)^2}{3D^2}.
\]
Under $\nu$ the mean squared log difference is $2\Var(\log W)$.
Using \eqref{eq:gammaest}, $D^2>155$ and
$\nu(\boxk^c)\le2e^{-T_0}/G<\eps$ in \eqref{eq:Dstart} gives
\[
 \frac{D_0}{G^2}\ge
 \frac13\left(1-\eps-\frac{12.3}{465}\right)
 -\frac{2\cdot1.03\cdot8.9}{3\cdot155^2}-\eps-10^{-5}>0.324 .
\]

\subsection*{Agreements lost at the cutoff}
The crude bound $V\le1$ would lose too much here. On $t\ge Q$ the
first maximum is low, and we can exploit its separation from the
second. Since $Q\ge L-L^2/(2k)\ge0.99999L>88.7$,
\[
 \log Q>4.48,\qquad Q^{1/3}>4.45,\qquad ke^{-Q}<1.000001 .
\]
For $Q\le t\le T_0$ and $0<w\le T_0$ put
\[
 Y(w)=\min\{12,(4.48-\log w)_+\}.
\]
This is a lower bound on $|\log t-\log w|$. We truncate it at $12$
to stay in the interval of concavity used below. We claim that
\begin{equation}\label{eq:Vcost}
 V\le\exp\left(-\frac{Y(w)^2}{6(L+8)}\right).
\end{equation}
When $Y=Y(w)>0$, the interval $[4.48-Y,4.48]$ lies between
$\log w$ and $\log t$. For $v$ in this interval, $z=x(e^v)$ satisfies
\[
 h(z)^2\le(z+1/z)^2\le 2(L-v)\le2(L+8).
\]
Indeed $\tail(z)=e^{v-L}\le\varphi(z)/z$ gives
$2(L-v)\ge z^2+2\log z+\log(2\pi)$, and $z\ge D$.
Integrating $1/h(z)$ over the interval gives
$|x-y|\ge Y/\sqrt{2(L+8)}$, proving \eqref{eq:Vcost}.

By \eqref{eq:gammaest},
\[
 \E Y(W)\ge4.48-\E\log W-\E(-7.52-\log W)_+>5.45 .
\]
Here $\log(5/3)<0.511$, and dropping $e^{-w}$ from the density gives
\[
 \E(-7.52-\log W)_+\le
 \frac1G\int_0^{e^{-7.52}}(-7.52-\log w)w^{a-1}\dd w
 =\frac{e^{-7.52a}}{a^2G}<0.012 .
\]
The function $u\mapsto\exp(-u^2/(6(L+8)))$ is decreasing and concave
on $[0,12]$ since $12^2<3(L+8)$. Jensen's inequality in
\eqref{eq:Vcost} therefore yields, for $Q\le t\le T_0$,
\[
 \int_0^{T_0}F(t,w)\frac{g(w)}G\dd w
 \le 1.013\left[\exp\left(-\frac{5.45^2}{6(L+8)}\right)
                      +\frac{1.013\,a}{3D^2}\right].
\]
To see the second term, use \eqref{eq:hazard} to write
\[
 \left(\frac{h(d)}{h(y)}\right)^{1/3}
 \le \exp\left(\frac{\log_+w}{3D^2}\right)
 \le 1+\frac{1.013\log_+w}{3D^2}.
\]
For the contribution of the last summand, $V\le1$ and
$\E\log_+ W\le\E W=a$ suffice.

Finally $\int_Q^\infty g(t)\dd t\le Q^{-1/3}e^{-Q}$.
The product $L^{-1/3}\exp(-5.45^2/(6(L+8)))$ decreases on
$[88.71,\infty)$ by logarithmic differentiation. Using
$Q\ge0.99999L$ and evaluating at $L=88.71$ bounds
$Q^{-1/3}\exp(-5.45^2/(6(L+8)))$ by $0.9502/4.45$.
The other term in brackets is less than $0.0015$.
Adding the contributions from $t\ge Q$ and $w\ge Q$ gives
\[
 \frac{E_{\rm cut}}{G^2}\le
 \frac{2(1+2\eps)\cdot1.013\cdot1.000001}{1.35\cdot4.45}
 (0.9502+0.0015)+2k^{-2}<0.3211 .
\]
Combining \eqref{eq:net} and \eqref{eq:three} now gives
\[
 S_{1/2}(A_{k,1})-s_{k+1}
 \ge\frac{c_k}{k}(D_0-E_{\rm cut})
 >\frac{s_k}{400k}>\frac{s_{k+1}}{400k},
\]
as asserted in Theorem~\ref{thm:one}.\hfill$\square$\par

\section{How much can a second group recover?}\label{sec:betaproof}

We begin the proof of Theorem~\ref{thm:beta}. We will show that a
single type of the optimal law carries all but about $e^{-L_0}$ of
its mass. Given this mass, a truncated linear function gives the best
possible contribution of that type. It is precisely the first type
of the explicit two-group construction. This observation reduces the
error estimate to locating the first two atoms of the optimal law.

In this and the next two appendices use the notation
\begin{equation}\label{eq:cutoffnotation}
 \begin{gathered}
 g=\Gamma(1+\alpha),\quad C=2\alpha/\delta,\quad
 L=L_0=(C/g)^q,\quad w=e^{-L}=w_0,\\
 q=1/\beta,\quad p=q-1,\quad b=q/2,\quad \tau=b-1,\quad
 z=L/b,\quad D=\delta L=L-z.
 \end{gathered}
\end{equation}
In particular $L$ depends only on $r$. At this cutoff the gain
$\delta w$ to first order in the reserved mass agrees with the
upper bound $2wL^{-\beta}/\Gamma(\alpha)$ for the loss in
\eqref{eq:strict}. The small slack in the tail bound is decisive.

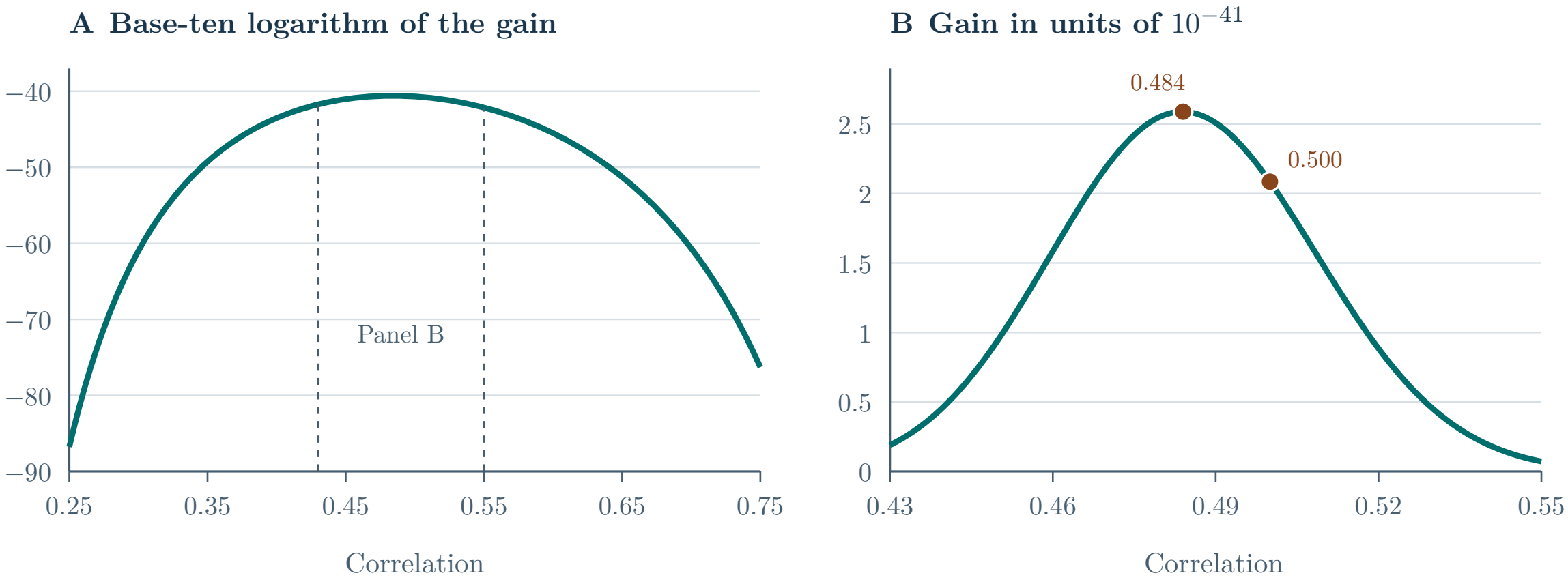
\begin{figure}[htbp]
 \centering
\begingroup\normalfont\normalsize
\setlength{\unitlength}{1bp}%
\resizebox{.98\linewidth}{!}{%
\begin{picture}(444,169)%
\put(0,0){\GraphPath{%
q 0.843 0.875 0.894 RG 0.45 w [] 0 d 1 j 24 32 m 216 32 l S Q
q 0.843 0.875 0.894 RG 0.45 w [] 0 d 1 j 24 53.132 m 216 53.132 l S Q
q 0.843 0.875 0.894 RG 0.45 w [] 0 d 1 j 24 74.264 m 216 74.264 l S Q
q 0.843 0.875 0.894 RG 0.45 w [] 0 d 1 j 24 95.396 m 216 95.396 l S Q
q 0.843 0.875 0.894 RG 0.45 w [] 0 d 1 j 24 116.528 m 216 116.528 l S Q
q 0.843 0.875 0.894 RG 0.45 w [] 0 d 1 j 24 137.66 m 216 137.66 l S Q
q 0.275 0.365 0.435 RG 0.5 w [] 0 d 1 j 24 32 m 24 29 l S Q
q 0.275 0.365 0.435 RG 0.5 w [] 0 d 1 j 62.4 32 m 62.4 29 l S Q
q 0.275 0.365 0.435 RG 0.5 w [] 0 d 1 j 100.8 32 m 100.8 29 l S Q
q 0.275 0.365 0.435 RG 0.5 w [] 0 d 1 j 139.2 32 m 139.2 29 l S Q
q 0.275 0.365 0.435 RG 0.5 w [] 0 d 1 j 177.6 32 m 177.6 29 l S Q
q 0.275 0.365 0.435 RG 0.5 w [] 0 d 1 j 216 32 m 216 29 l S Q
q 0.275 0.365 0.435 RG 0.6 w [] 0 d 1 j 24 32 m 216 32 l S Q
q 0.275 0.365 0.435 RG 0.6 w [] 0 d 1 j 24 32 m 24 144 l S Q
q 0 0.431 0.424 RG 1.6 w [] 0 d 1 j 24 38.836 m 25.44 44.783 l 26.88 50.326 l 28.32 55.499 l 30 61.109 l 31.68 66.302 l
33.36 71.117 l 35.04 75.587 l 36.96 80.314 l 38.64 84.146 l 40.56 88.209 l 42.48 91.965 l
44.64 95.858 l 46.8 99.432 l 48.96 102.719 l 51.12 105.744 l 53.52 108.828 l 55.92 111.646 l
58.56 114.471 l 61.2 117.033 l 63.84 119.358 l 66.48 121.468 l 69.36 123.547 l 72.24 125.414 l
75.36 127.218 l 78.48 128.816 l 81.84 130.327 l 85.2 131.636 l 88.56 132.762 l 92.16 133.779 l
95.76 134.614 l 99.36 135.28 l 103.2 135.814 l 107.28 136.194 l 111.6 136.395 l 115.92 136.397 l
120.24 136.206 l 124.56 135.826 l 129.12 135.221 l 133.44 134.453 l 137.76 133.493 l 142.08 132.337 l
146.4 130.976 l 150.48 129.495 l 154.56 127.814 l 158.64 125.92 l 162.48 123.93 l 166.32 121.726 l
169.92 119.448 l 173.52 116.952 l 176.88 114.407 l 180.24 111.639 l 183.36 108.852 l 186.48 105.837 l
189.6 102.575 l 192.72 99.045 l 195.6 95.525 l 198.48 91.731 l 201.12 87.992 l 203.76 83.979 l
206.4 79.667 l 209.04 75.029 l 211.44 70.502 l 213.84 65.652 l 216 60.986 l S Q
q 0.275 0.365 0.435 RG 0.6 w [2 2] 0 d 1 j 93.12 32 m 93.12 134.019 l S Q
q 0.275 0.365 0.435 RG 0.6 w [2 2] 0 d 1 j 139.2 32 m 139.2 133.13 l S Q
q 0.843 0.875 0.894 RG 0.45 w [] 0 d 1 j 252 32 m 433 32 l S Q
q 0.843 0.875 0.894 RG 0.45 w [] 0 d 1 j 252 51.31 m 433 51.31 l S Q
q 0.843 0.875 0.894 RG 0.45 w [] 0 d 1 j 252 70.621 m 433 70.621 l S Q
q 0.843 0.875 0.894 RG 0.45 w [] 0 d 1 j 252 89.931 m 433 89.931 l S Q
q 0.843 0.875 0.894 RG 0.45 w [] 0 d 1 j 252 109.241 m 433 109.241 l S Q
q 0.843 0.875 0.894 RG 0.45 w [] 0 d 1 j 252 128.552 m 433 128.552 l S Q
q 0.275 0.365 0.435 RG 0.5 w [] 0 d 1 j 252 32 m 252 29 l S Q
q 0.275 0.365 0.435 RG 0.5 w [] 0 d 1 j 297.25 32 m 297.25 29 l S Q
q 0.275 0.365 0.435 RG 0.5 w [] 0 d 1 j 342.5 32 m 342.5 29 l S Q
q 0.275 0.365 0.435 RG 0.5 w [] 0 d 1 j 387.75 32 m 387.75 29 l S Q
q 0.275 0.365 0.435 RG 0.5 w [] 0 d 1 j 433 32 m 433 29 l S Q
q 0.275 0.365 0.435 RG 0.6 w [] 0 d 1 j 252 32 m 433 32 l S Q
q 0.275 0.365 0.435 RG 0.6 w [] 0 d 1 j 252 32 m 252 144 l S Q
q 0 0.431 0.424 RG 1.6 w [] 0 d 1 j 252 39.304 m 253.81 40.241 l 255.318 41.09 l 256.827 42.005 l 258.335 42.989 l 259.843 44.043 l
261.352 45.171 l 262.86 46.374 l 264.368 47.654 l 265.877 49.012 l 267.385 50.45 l 270.1 53.241 l
273.117 56.65 l 276.133 60.378 l 278.547 63.58 l 280.96 66.969 l 283.675 70.985 l 286.39 75.191 l
291.217 83.04 l 302.077 101.313 l 304.792 105.726 l 307.205 109.505 l 309.618 113.106 l 312.032 116.491 l
314.143 119.245 l 316.255 121.78 l 317.462 123.122 l 318.668 124.382 l 320.78 126.376 l 322.892 128.088 l
324.098 128.933 l 325.003 129.503 l 326.21 130.173 l 327.115 130.608 l 328.322 131.096 l 329.227 131.393 l
330.433 131.697 l 331.338 131.854 l 332.545 131.969 l 333.45 131.985 l 334.355 131.94 l 335.562 131.787 l
336.768 131.527 l 337.975 131.162 l 338.88 130.82 l 340.087 130.274 l 341.293 129.627 l 342.5 128.882 l
343.707 128.04 l 344.913 127.104 l 346.12 126.079 l 347.327 124.966 l 349.74 122.493 l 352.153 119.717 l
354.265 117.065 l 356.377 114.228 l 358.488 111.233 l 360.902 107.647 l 365.427 100.581 l 373.873 86.922 l
377.493 81.165 l 381.113 75.604 l 384.733 70.313 l 386.845 67.375 l 388.655 64.954 l 390.465 62.627 l
392.275 60.398 l 394.085 58.269 l 395.895 56.243 l 397.705 54.322 l 399.515 52.504 l 401.325 50.79 l
403.135 49.179 l 404.945 47.669 l 407.057 46.032 l 408.867 44.733 l 410.978 43.335 l 412.788 42.233 l
414.9 41.054 l 417.012 39.986 l 419.123 39.02 l 421.235 38.151 l 423.347 37.372 l 425.458 36.676 l
427.872 35.975 l 430.285 35.364 l 433 34.773 l S Q
q 0.533 0.267 0.106 rg 1 1 1 RG 0.65 w [] 0 d 1 j 336.05 131.985 m
336.05 133.421 334.886 134.585 333.45 134.585 c
332.014 134.585 330.85 133.421 330.85 131.985 c
330.85 130.549 332.014 129.385 333.45 129.385 c
334.886 129.385 336.05 130.549 336.05 131.985 c B Q
q 0.533 0.267 0.106 rg 1 1 1 RG 0.65 w [] 0 d 1 j 360.183 112.535 m
360.183 113.971 359.019 115.135 357.583 115.135 c
356.147 115.135 354.983 113.971 354.983 112.535 c
354.983 111.099 356.147 109.935 357.583 109.935 c
359.019 109.935 360.183 111.099 360.183 112.535 c B Q
}}%
\put(19,29.3){\makebox[0pt][r]{\color[rgb]{0.275,0.365,0.435}\scalebox{0.74}{$-90$}}}%
\put(19,50.432){\makebox[0pt][r]{\color[rgb]{0.275,0.365,0.435}\scalebox{0.74}{$-80$}}}%
\put(19,71.564){\makebox[0pt][r]{\color[rgb]{0.275,0.365,0.435}\scalebox{0.74}{$-70$}}}%
\put(19,92.696){\makebox[0pt][r]{\color[rgb]{0.275,0.365,0.435}\scalebox{0.74}{$-60$}}}%
\put(19,113.828){\makebox[0pt][r]{\color[rgb]{0.275,0.365,0.435}\scalebox{0.74}{$-50$}}}%
\put(19,134.96){\makebox[0pt][r]{\color[rgb]{0.275,0.365,0.435}\scalebox{0.74}{$-40$}}}%
\put(24,20){\makebox[0pt][c]{\color[rgb]{0.275,0.365,0.435}\scalebox{0.74}{$0.25$}}}%
\put(62.4,20){\makebox[0pt][c]{\color[rgb]{0.275,0.365,0.435}\scalebox{0.74}{$0.35$}}}%
\put(100.8,20){\makebox[0pt][c]{\color[rgb]{0.275,0.365,0.435}\scalebox{0.74}{$0.45$}}}%
\put(139.2,20){\makebox[0pt][c]{\color[rgb]{0.275,0.365,0.435}\scalebox{0.74}{$0.55$}}}%
\put(177.6,20){\makebox[0pt][c]{\color[rgb]{0.275,0.365,0.435}\scalebox{0.74}{$0.65$}}}%
\put(216,20){\makebox[0pt][c]{\color[rgb]{0.275,0.365,0.435}\scalebox{0.74}{$0.75$}}}%
\put(24,154){\makebox[0pt][l]{\color[rgb]{0.098,0.208,0.298}\scalebox{0.812}{\bfseries A\enspace Base-ten logarithm of the gain}}}%
\put(120,4){\makebox[0pt][c]{\color[rgb]{0.275,0.365,0.435}\scalebox{0.785}{Correlation}}}%
\put(116.16,67.925){\makebox[0pt][c]{\color[rgb]{0.275,0.365,0.435}\scalebox{0.703}{Panel B}}}%
\put(247,29.3){\makebox[0pt][r]{\color[rgb]{0.275,0.365,0.435}\scalebox{0.74}{$0$}}}%
\put(247,48.61){\makebox[0pt][r]{\color[rgb]{0.275,0.365,0.435}\scalebox{0.74}{$0.5$}}}%
\put(247,67.921){\makebox[0pt][r]{\color[rgb]{0.275,0.365,0.435}\scalebox{0.74}{$1$}}}%
\put(247,87.231){\makebox[0pt][r]{\color[rgb]{0.275,0.365,0.435}\scalebox{0.74}{$1.5$}}}%
\put(247,106.541){\makebox[0pt][r]{\color[rgb]{0.275,0.365,0.435}\scalebox{0.74}{$2$}}}%
\put(247,125.852){\makebox[0pt][r]{\color[rgb]{0.275,0.365,0.435}\scalebox{0.74}{$2.5$}}}%
\put(252,20){\makebox[0pt][c]{\color[rgb]{0.275,0.365,0.435}\scalebox{0.74}{$0.43$}}}%
\put(297.25,20){\makebox[0pt][c]{\color[rgb]{0.275,0.365,0.435}\scalebox{0.74}{$0.46$}}}%
\put(342.5,20){\makebox[0pt][c]{\color[rgb]{0.275,0.365,0.435}\scalebox{0.74}{$0.49$}}}%
\put(387.75,20){\makebox[0pt][c]{\color[rgb]{0.275,0.365,0.435}\scalebox{0.74}{$0.52$}}}%
\put(433,20){\makebox[0pt][c]{\color[rgb]{0.275,0.365,0.435}\scalebox{0.74}{$0.55$}}}%
\put(252,154){\makebox[0pt][l]{\color[rgb]{0.098,0.208,0.298}\scalebox{0.812}{\bfseries B\enspace Gain in units of $10^{-41}$}}}%
\put(326.45,137.985){\makebox[0pt][c]{\color[rgb]{0.533,0.267,0.106}\scalebox{0.67}{\bfseries $0.484$}}}%
\put(362.583,116.535){\makebox[0pt][l]{\color[rgb]{0.533,0.267,0.106}\scalebox{0.67}{\bfseries $0.500$}}}%
\put(342,4){\makebox[0pt][c]{\color[rgb]{0.275,0.365,0.435}\scalebox{0.785}{Correlation}}}%
\end{picture}}%
\endgroup
 \caption{Size of the limiting gain. Both panels plot the formula for
 $E_0$ in Theorem~\ref{thm:beta}. The marked points in the right panel
 have correlations $0.484$ and $0.5$. The calculation uses the upper
 incomplete gamma function to retain the small difference from one.
 The estimates in the theorem are analytic.}\label{fig:excess}
\end{figure}

\subsection{The largest contribution at a given mass}
For $v>0$ put $w_v=e^{-v}$ and
\[
                       E(v)=(1-w_v)^{-\delta}P_\alpha(v)^2-1 .
\]
Thus $E(L)=E_0$. The explicit allocation \eqref{eq:trunc} gives,
by \eqref{eq:ratio} and the strict hierarchy \eqref{eq:hierarchy},
\begin{equation}\label{eq:betalower}
                       \Delta(r)>E_0+w^{2-\delta}.
\end{equation}
In the other direction, let $x$ be any type of mass $\pi\in(0,1)$
in a feasible allocation, and write $v=-\log(1-\pi)$. Then
\begin{equation}\label{eq:typecap}
                   \pi A(x)^2/g^2\le1+E(v).
\end{equation}
Indeed $y=\pi x$ satisfies $0\le y(t)\le t$ and
$\av y=\pi=\av{\min(t,v)}$. Set $y_*(t)=\min(t,v)$. Concavity gives
\[
 y^\alpha-y_*^\alpha\le\alpha y_*^{-\beta}(y-y_*)
                            \le\alpha v^{-\beta}(y-y_*),
\]
since $y-y_*\le0$ where $t<v$. Integrate and use
$\av{y_*^\alpha}=gP_\alpha(v)$ to prove \eqref{eq:typecap}.

When $\pi\ge1-2w$, the loss from replacing $v$ by $L$ is small.
In fact
\[
 E'(v)=\delta w_v P_\alpha(v)(1-w_v)^{-1-\delta}
       \big[(1-w_v)(L/v)^\beta-P_\alpha(v)\big].
\]
The sum of independent unit-rate gamma variables of shapes $\alpha$
and $\beta$ is exponential. Hence $P_\alpha(v)\ge1-w_v$, so $E$
is decreasing for $v\ge L$. On $[L-\log2,L]$ the bracket is at least
$-w_v$, so $E'(v)\ge-2e^{-2v}$ once $L>86$. Integrating gives
\begin{equation}\label{eq:typecapnear}
                 E(v)\le E_0+3w^2\qquad (v\ge L-\log2).
\end{equation}

\subsection{Uniform elementary bounds}
The cutoff $L_0$ satisfies
\begin{equation}\label{eq:Lbounds}
 L_0>86.79,\qquad z:=2\beta L_0>50,\qquad
          \delta>L_0^{-1/2}.
\end{equation}
Here are details including rational checks for the numerical constants.
Put $B_0=86.79$, $B_1=50$ and, for $j=0,1$,
\[
 F_j(\beta)=\log(2/(1-2\beta))-\log\Gamma(1-\beta)
                   -\beta\log B_j+j\beta\log(2\beta).
\]
These are $\beta\log(L_0/B_0)$ and $\beta\log(z/B_1)$ respectively.
For $\psi=(\log\Gamma)'$, the series
$\psi'(a)=\sum_{k\ge0}(a+k)^{-2}$ gives
$1/a\le\psi'(a)\le1/a^2+1/a$. Hence
\[
           F_j''=4/\delta^2-\psi'(\alpha)+j/\beta\ge2
\]
using $\delta\le\alpha\le1$. At $\beta_0=204/625$ and
$\beta_1=57/200$ respectively one has
\begin{equation}\label{eq:Fchecks}
       F_0(\beta_0)>.000032,\qquad F_1(\beta_1)>.019,\qquad
                         |F_j'(\beta_j)|<.004 .
\end{equation}
Subtracting one quarter of the squared derivative from each value
gives a positive lower bound throughout $(0,1/2)$.

The source of this article includes the rational comparisons used
here and in Appendix~\ref{sec:ladder} in the two programs
\texttt{check\_reserve\_beta.py} and \texttt{check\_reserve\_peak.py}.
Take $N=256$ and shift the gamma
function to $N+\alpha$. On $[N,N+1]$ bound its logarithm by the chord with
curvature correction $1/(N+1)$, and bound the derivative between
unit secants at $N+\alpha$. This gives
\begin{align*}
 \log\Gamma(\alpha)&\le-\beta\log N-\frac{\alpha\beta}{2(N+1)}
                                  -\sum_{k=1}^N\log(1-\beta/k),\\
 \log(N+\alpha-1)&\le\psi(\alpha)+\sum_{k=1}^N\frac1{k-\beta}
                                           \le\log(N+\alpha).
\end{align*}
Substitution gives \eqref{eq:Fchecks} using just the following
logarithm bounds. Reduce arguments to $[1,2]$ by reciprocals and
powers of two. For $v=(x-1)/(x+1)$ use
\[
   0\le\log x-2\sum_{i=0}^{16}\frac{v^{2i+1}}{2i+1}
                            \le\frac{2v^{35}}{35(1-v^2)} .
\]
For the remaining bound in \eqref{eq:Lbounds}, log convexity gives
$\Gamma(\alpha)\le\pi^\beta\le\sqrt\pi<2$, here with $\pi$ the circle
constant. Thus $\delta=2L_0^{-\beta}/\Gamma(\alpha)>L_0^{-1/2}$.
Also $g\ge1-e^{-1}$ by integrating $s^\alpha\ge\min(1,s)$.
We will use the stronger bounds
\begin{equation}\label{eq:ladderscalar}
       q\le\sqrt z,\qquad L\le z^{3/2}/2,\qquad
                      D>19.9,\qquad L\le D^2.
\end{equation}
Indeed $\Gamma(\alpha)\le\pi^\beta$ gives
$z\ge2\delta^{-q}2^q/(\pi q)\ge 2e^2\,2^q/(\pi q)$. For $q\ge7$ this exceeds $q^2$ by
monotonicity of $2^q/q^3$. For $q\le7$ use $z>50$.
Also $D\ge2^q\delta^{1-q}/\pi$. The logarithm $f(q)$ of this
lower bound satisfies
\[
 f'(q)=\log(2/\delta)-\frac{2(q-1)}{q(q-2)},\qquad
 f''(q)=\frac{4}{q^2(q-2)^2}.
\]
Since $-.1<f'(2.5)<0<f'(2.6)$, the minimum lies between $2.5$
and $2.6$. The tangent at $2.5$ bounds it below by $f(2.5)-.01$,
giving $D\ge2^{2.5}5^{1.5}e^{-.01}/\pi>19.9$.
The last bound in \eqref{eq:ladderscalar} follows from
$\delta>L^{-1/2}$.

\subsection{A positive formula for the small gain}
Write $Q(t,v)=\Gamma(t,v)/\Gamma(t)$ for the regularized upper
gamma function. We isolate the terms of first order in $w$ in $E_0$ by writing
\begin{equation}\label{eq:peakM}
 \begin{aligned}
 M(\beta)&=\delta e^{-L}-2Q(\alpha,L)
            =\delta\int_0^1 e^{-Lx^{-1/\beta}}\dd x\\
   &=\delta\beta\int_0^\infty e^{-Le^t-\beta t}\dd t
    =\frac{\delta\beta e^{-L}}{L}
      \int_0^\infty e^{-y}(1+y/L)^{-1-\beta}\dd y .
 \end{aligned}
\end{equation}
Indeed, substituting $s=Lx^{-1/\beta}$ in the first integral gives
$\delta\beta L^\beta\Gamma(-\beta,L)$. The recurrence
$\beta\Gamma(-\beta,L)=L^{-\beta}e^{-L}-\Gamma(\alpha,L)$ and
$L^\beta\Gamma(\alpha)=2/\delta$ identify this with the difference
defining $M$. For the other formulas use $x=e^{-\beta t}$ and
$y=L(e^t-1)$. In particular $M>0$.

The binomial series gives
$0\le1-\delta w-(1-w)^\delta\le w^2$, since the coefficients after
the constant term are negative and sum to $-1$. As $Q(\alpha,L)\le w/2$,
\[
 E_0=\frac{M+Q(\alpha,L)^2+1-\delta w-(1-w)^\delta}{(1-w)^\delta},
                       \qquad 0\le E_0-M\le3w^2.
\]
For the integral in $y$ bound the power between
$1-(1+\beta)y/L$ and one. Consequently
\begin{equation}\label{eq:Eestimate}
 \frac{\delta\beta w}{L}\left(1-\frac{1+\beta}{L}\right)
           \le E_0\le \frac{\delta\beta w}{L}+3w^2,\qquad
                .98<\frac{E_0L}{\delta\beta w}<1.0001 .
\end{equation}
The last inequalities use $\beta>25/L$, $\delta>L^{-1/2}$ and
$L^3e^{-L}<10^{-30}$. The remaining step is to prove that the
largest type has mass at least $1-2w$ and that the other types
have sufficiently small energies. We do this in
Appendix~\ref{sec:ladder}, independently of the desired gain estimate.

\section{The scales of the optimal types}\label{sec:ladder}

Theorem~\ref{thm:var} leaves open even the order of magnitude of
the second atom. We now determine all the scales at once. Compare
the supremum of the $j$th contribution to the barycenter,
$\pi_j K_{u_j}(0+)$, with the logarithmic distance to the next type.
Both quantities, suitably normalized, turn out to be very nearly
the cutoff $L$ in \eqref{eq:cutoffnotation}.

\begin{theorem}\label{thm:ladder}
List the optimal energies $u_j=A(x_j)^2$ in decreasing order and
denote their masses by $\pi_j$. The full contact set of $D_H$ in
\eqref{eq:dualconstraint} is $\{u_j:j\ge1\}$. Put
\[
          L_j=C^q\pi_j u_j^{-b},\qquad
          d_j=b\log(u_j/u_{j+1}).
\]
These sequences are given by the contraction
\eqref{eq:ladderupdate} below, and
\begin{equation}\label{eq:ladderbox}
   |L_j-L|<1/4,\qquad |d_j-L|<1/4,\qquad
                     u_{j+1}/u_j<e^{-49}\qquad(j\ge1).
\end{equation}
For some $\mathfrak l\in[L-1/4,L+1/4]$ we have
\begin{equation}\label{eq:laddertail}
 L_j,d_j\to\mathfrak l,\qquad
 \frac{\pi_{j+1}}{\pi_j}\to e^{-\mathfrak l},\qquad
 \frac{u_{j+1}}{u_j}\to e^{-\mathfrak l/b}.
\end{equation}
\end{theorem}

We first solve the equations $D_H(u_j)=1$ and $D_H'(u_j)=0$
on a prescribed set of widely separated scales. These equations
give no immediate control between the scales. We will count the
critical points of a finite approximation to $D_H$, so that one
test per gap suffices for all the dual inequalities. We prove
the contraction estimate on a complex domain. This also supplies
the analytic continuation needed in Appendix~\ref{sec:peak}.

\subsection{An equation on an interval of integers}
Let $I$ be any interval in $\mathbb Z$, including a half-line or all
of $\mathbb Z$. For the moment $L_i$ and $d_i$ are variables in
$[L-1/4,L+1/4]$, one $L_i$ per index and one $d_i$ per adjacent pair
$i,i+1$. Specify only the ratios $u_{i+1}/u_i=e^{-d_i/b}$. For
$k(v)=(1+v)^{-q}$ and $a=p,q$, set
\begin{equation}\label{eq:ladderR}
 \begin{aligned}
 F_j(v)&=\sum_{i\in I}L_i\big(k(vu_j/u_i)-\ind_{\{i<j\}}\big),\\
 R_{j,a}&=a\int_0^\infty (1+v)^{-a-1}e^{-F_j(v)}\dd v,\\
 J_{j,a}&=\Gamma(1+a/q)L_j^{-a/q},\qquad B_{j,a}=R_{j,a}/J_{j,a}.
 \end{aligned}
\end{equation}
Subtracting the constants makes the sum locally absolutely convergent
for $v>0$. Keeping only the term $i=j$, changing variables to
$x=k(v)$ and extending the resulting integral from $(0,1)$ to
$(0,\infty)$ gives $J_{j,a}$. Thus $B_{j,a}$ measures the accuracy
of the single-scale approximation.

Consider the simultaneous update, omitting the second formula at a
right endpoint,
\begin{equation}\label{eq:ladderupdate}
 L'_j=L(B_{j,q}/B_{j,p})^q,\qquad
 d'_j=L'_j+\log R_{j,q}-\log R_{j+1,q}.
\end{equation}
The first equation of a fixed point says precisely
$R_{j,p}/R_{j,q}=C$. The second will let us recover a common
scale compatible with all the mean constraints.

\begin{lemma}\label{lem:ladderestimate}
Fix a real $\beta\in(0,1/2)$. Put
\[
 B=4+3/\delta+\log L,\qquad \rho=(20qLB)^{-1}.
\]
For $|\widetilde\beta-\beta|\le\rho$ the integrals in
\eqref{eq:ladderR} admit continuations to the box of complex inputs
within $1/2$ of $L$ in supremum norm, with
\begin{equation}\label{eq:ladderestimate}
                  |B_{j,a}-1|<.03/(qL)\qquad(a=p,q).
\end{equation}
The map \eqref{eq:ladderupdate} on this box takes values within
$.13$ of $L$ and is a contraction of the closed box of radius $.2$,
with Lipschitz constant less than $1/2$. Its unique fixed point
depends holomorphically on $\widetilde\beta$ in each coordinate.
All bounds are independent of the index interval $I$. At the
real parameter, coordinatewise convergence of inputs on intervals
exhausting $I$ gives convergence of each fixed output coordinate
and each $B_{j,a}$.
\end{lemma}

\subsection{Scalar estimates}
Put $X=e^{-(z-1/4)/2}$ and $D_a=(a/b-1)L$, so $D_p=D$ and
$D_q=L$. We record the following inequalities with rational decimals.
\begin{equation}\label{eq:ladderconstants}
 \begin{gathered}
 X<2\cdot10^{-11},\qquad (qL)^2 X<.000025,\qquad
                2qL^2 e^{-.216 L+1}<.00104,\\
             qL(1+3q)^{a+1}e^{-D_a+.75}<.00145 .
 \end{gathered}
\end{equation}
For the first line use $qL\le z^2/2$ and $q\le L/25$, then evaluate
the decreasing bounds at $z=50$ and $L=86.79$. For the second,
$\log(1+3q)\le\log(1+3\sqrt z)\le.065z$ by differentiation from
$z=50$. Thus $(q+1)\log(1+3q)\le.195L$, sufficient for $a=q$.
For $a=p$ and $q\le2.6$ use $qL\le2.6D^2$ and
$(1+3q)^q\le8.8^{2.6}<286$. For $2.6\le q\le3$ use
$qL=q^2D/(q-2)\le12D$ and $(1+3q)^q\le1000$. These give $.00143$
and $.00116$ respectively as upper bounds at $D=19.9$. Finally,
for $q\ge3$ we have $D=(q-2)z/2\ge25$,
$q\log(1+3q)\le.39D$ and $qL\le3qD\le.36D^2$, giving $.00012$.

\subsection{Continuation in local logarithmic coordinates}
We prove Lemma~\ref{lem:ladderestimate}. A single complex change of the
spacing rotates distant scales through arbitrarily large angles.
We therefore integrate on each scale in its own logarithmic
coordinate and join successive paths at their endpoints.

Use tildes for complex parameters, retaining plain letters for the
real center, where $11<B\le5\sqrt L$ by \eqref{eq:ladderscalar}.
Take logarithms by continuation from the positive real axis.
For the coordinates $L_i,d_i$ in \eqref{eq:ladderupdate} take complex
variables $\lambda_i,d_i$ with $|\lambda_i-L|,|d_i-L|\le1/2$,
omitting $d_i$ at a right endpoint. Put
$h_i=2\widetilde\beta d_i$ and
$\widetilde a=\widetilde q-(q-a)$ for $a=p,q$. Then
\begin{equation}\label{eq:peakparams}
 |\widetilde q-q|\le\frac{q}{19 LB},\qquad
 |\widetilde L-L|<.052,\qquad
 |h_i-z|\le1.01/q.
\end{equation}
Indeed $|\psi|\le2$ on $[1/2,2]$ by monotonicity and the endpoint
values $-\gamma_{\rm E}-2\log 2,1-\gamma_{\rm E}$. Within $.001$
of this interval its derivative is bounded by
$\sum_{n\ge0}(.49+n)^{-2}<7$, so $|\psi|<3$ there.
In
$\log\widetilde L=\widetilde q(\log(2/\widetilde\delta)
-\log\Gamma(1-\widetilde\beta))$
the parentheses change by at most $(2.01/\delta+3)\rho$.
Using $|\widetilde q/q-1|\le q\rho/(1-q\rho)$ gives a logarithmic
change below $.051/L$. The other bounds follow from $q\rho=1/(20LB)$.
In particular $\Re\widetilde p>1$ since $q-2=q\delta$.
Write
\[
 J_{j,a}=\Gamma(1+\widetilde a/\widetilde q)
                  \lambda_j^{-\widetilde a/\widetilde q},\qquad
 J^0_a=\Gamma(1+a/q)L^{-a/q}.
\]
The digamma bound and $|\log(\lambda_j/L)|<.51/L$ give
$|J_{j,a}/J^0_a-1|<.01$ and $|J_{j,a}|^{-1}<2L$.

For $i<j$ put $r_{ij}=\sum_{\ell=i}^{j-1}h_\ell$ and
$S_{ji}=\sum_{\ell=i}^{j-1}\lambda_\ell$, extending both sums
antisymmetrically. In logarithmic coordinates put
\[
 k_c(x)=(1+e^x)^{-\widetilde q},\qquad
 W_a(x)=\widetilde a e^x(1+e^x)^{-\widetilde a-1}.
\]
For $\Re x<0$ use the principal $\log(1+e^x)$, and for $\Re x>0$
use $x+\log(1+e^{-x})$. We cross $\Re x=0$ only near zero, where the
branches agree. Let $\mathcal C_i$ join $-h_i/2$ to $-z/2$, then
$z/2$, then $h_{i-1}/2$ by straight segments. If $i$ is the first
index, continue the real interval to $+\infty$ instead of using the
last segment. If it is the last index, start at $-\infty$ and omit
the initial segment. Put
\[
 E_i(x)=\sum_{\ell\ne i}\lambda_\ell
                    \big(k_c(x+r_{i\ell})-\ind_{\{\ell<i\}}\big).
\]
For real inputs split the integral in \eqref{eq:ladderR} at the
geometric means of successive scales $u_i/u_j$. On the piece at $i$,
write $v=e^{x+r_{ij}}$. Then $x$ ranges from $-h_i/2$ to
$h_{i-1}/2$, with the endpoint conventions above, and
$F_j(v)=\lambda_i k_c(x)+E_i(x)-S_{ji}$. Thus the continued integral is
\begin{equation}\label{eq:peakpaths}
 B_{j,a}=\sum_{i\in I}\frac{e^{S_{ji}}}{J_{j,a}}
   \int_{\mathcal C_i} W_a(x+r_{ij})e^{-\lambda_i k_c(x)-E_i(x)}\dd x .
\end{equation}

\subsection{A uniform bound for the continued equations}
We give details of the absolute estimates to keep track of the
dependence on $q$. Recall $X=e^{-z/2+1/8}$ and
$D_a=(a/b-1)L$ from \eqref{eq:ladderconstants}. On $\mathcal C_i$,
\begin{equation}\label{eq:peake}
                  |E_i(x)|\le8qLX .
\end{equation}
Indeed for $\ell=i-m$ the real part of $x+r_{i\ell}$ is at most
$-(m-1/2)z+(m+.5)1.01/q$, so
$|1-k_c(x+r_{i\ell})|\le2q e^{\Re(x+r_{i\ell})}$.
For $\ell=i+m$ use $\widetilde q h_i=2d_i$ to get
$|k_c(x+r_{i\ell})|\le2\exp(qz/2+.6-2m(L-.5))$.
Summing gives \eqref{eq:peake} and $|e^{-E_i}-1|\le9qLX$.

For real $x$ we have
\begin{equation}\label{eq:peakreal}
 \left|\lambda_i k_c(x)-L(1+e^x)^{-q}\right|<.51,\qquad
 \int_{\R}|W_a(x)e^{-\lambda_i k_c(x)}|\dd x\le1.8J^0_a .
\end{equation}
For the first estimate use
$\sup_{v\ge0}v e^{-(q-|\widetilde q-q|)v}\le1/(q-|\widetilde q-q|)$.
For the second substitute $v=(1+e^x)^{-q}$ and extend to $v>0$,
giving the bound
$e^{.51}|\widetilde a|\Gamma(1+\Re\widetilde a/q)
L^{-\Re\widetilde a/q}/\Re\widetilde a$, then use
\eqref{eq:peakparams}. On the left connecting segment
$|k_c(x)-1|\le2qe^{-z/2+.51/q}$, hence
$|e^{-\lambda_i k_c(x)}|\le e^{-L+.51}$. On the right this last
factor is at most $1.01$.

For $i<j$, $\Re(x+r_{ij})\ge z/2-.76$, so
\begin{equation}\label{eq:peakshift}
 \begin{aligned}
 |W_a(x+r_{ij})|&\le1.01|\widetilde a|
                           |e^{-\widetilde a(x+r_{ij})}|,\\
 |e^{S_{ji}-\widetilde a r_{ij}}|&\le e^{-(j-i)(D_a-1.51)} .
 \end{aligned}
\end{equation}
For the second inequality use
$\widetilde a h_\ell=2(1-(q-a)\widetilde\beta)d_\ell$.
Thus $|\widetilde a h_\ell-az|\le1+2\rho(L+.5)<1.01$, while
$|\lambda_\ell-L|\le.5$ and $az-L=D_a$.
For $i>j$, $|W_a(x+r_{ij})|\le1.01|\widetilde a|e^{\Re(x+r_{ij})}$
and $\Re(x+r_{ij})\le-z/2+.76-(i-j-1)(z-.51)$.

On the connecting segments the central argument has imaginary part
of absolute value less than $.26$. For every shifted argument the
real part stays at distance at least $z/2-.76$ from zero. Thus the
logarithms used above continue from the real axis by the expansions
in the corresponding half-planes, even for distant indices.

\subsection{Proof of the contraction estimate}
We verify \eqref{eq:ladderestimate} by separating the central piece
from the smaller and larger scales.
For $i=j$ omit $E_j$ and integrate over the whole real line.
Dividing by $J_{j,a}$ gives $1-Q(\widetilde a/\widetilde q,\lambda_j)$
by expanding $e^{-\lambda_j k_c}$ before integration. Indeed the
integral of $W_a(x)k_c(x)^n$ on the real line is
$\widetilde a/(\widetilde a+n\widetilde q)$, by $v=1+e^x$. The omitted gamma tail
has modulus at most $3e^{-L+.5}$ by
\begin{equation}\label{eq:peakgamma}
 Q(t,\lambda)=\frac{e^{-\lambda}\lambda^{t-1}}{\Gamma(t)}
                \int_0^\infty e^{-y}(1+y/\lambda)^{t-1}\dd y .
\end{equation}
Here $t$ is $1$ or $1-\widetilde\beta$. We used
$|1/\Gamma(t)|\le1.01$, $|\lambda^{t-1}|\le1.01$ and
$|1+y/\lambda|\ge1$, $|\arg(1+y/\lambda)|<.01$ for $y\ge0$.
The cut real tails and connecting segments cost in total at most
$10qX$ before normalization, using $2q e^{\Re x}$ on the left and
$2q e^{-a\Re x+.6}$ on the right segment, with
$2q e^{-\Re\widetilde a\,x}$ on the real right tail. Equations
\eqref{eq:peake} and \eqref{eq:peakreal} now bound the central error
after normalization, including the cost of restoring $E_j$, by
\[
  3e^{-L+.5}+20qLX+9qLX(1.8/.99+20qLX)<50qLX .
\]
For $i>j$ use $\int_{\mathcal C_i}e^{\Re x}|dx|\le2e^{z/2}$
and $|e^{-\lambda_i k_c(x)-E_i(x)}|\le2$.
Since $\Re S_{ji}\le-(i-j)(L-.5)$ and
$\Re r_{ij}\le-(i-j)(z-.51)$, these pieces together cost at most
$30qL e^{-L+.5}X$.

For $i<j$ put $m=j-i$. Factor out $e^{-m(D_a-1.51)}$ by
\eqref{eq:peakshift}. On the real part with $e^x\ge1/(3q)$ use
\[
 |\widetilde a e^{-\widetilde a x}|
   \le1.01(1+3q)^{a+1}|W_a(x)|,
\]
since $|\widetilde a-a|\log(1+3q)<.01$. With the right connector
the contribution is at most $2.1(1+3q)^{a+1}e^{-m(D_a-1.51)}$
by \eqref{eq:peakreal}, since the connector costs at most
$2q e^{-az/2+.6}/|J_{j,a}|<.01$ after extracting the factor.
On the smaller side including the left connector use
$|e^{-\lambda_i k_c(x)}|\le e^{-.716L+.51}$.
The integral of $|\widetilde a e^{-\widetilde a x}|$ on the real
part starting at $-z/2$ is at most $1.03e^{az/2}$. The connector
adds at most $(.51/q)|\widetilde a|e^{az/2+.53}$. As
$D_a-az/2=(a/q-1)L$, this side costs at most
\[
           2.2(2L)e^{-(m-1)(D_a-1.51)-.216L+2.02}.
\]
After multiplication by $qL$, the terms $i\ge j$ cost below $.0013$
by \eqref{eq:ladderconstants}, and the earlier terms at most
\[
 \frac{2.1 e^{.76}\cdot.00145+2.2 e^{1.02}\cdot.00104}
                    {1-e^{-19.9+1.51}}<.014 .
\]
This proves \eqref{eq:ladderestimate}.

The estimates imply locally uniform absolute convergence in
\eqref{eq:peakpaths}. Parametrizing the connectors linearly shows
holomorphy along any holomorphic one-parameter family in the box.
On the infinite real tail use the integrable exponential bounds
of \eqref{eq:peakreal} and \eqref{eq:peakshift}. Update by
\[
 \begin{aligned}
 \lambda'_j&=\widetilde L\exp\{\widetilde q
                             (\log B_{j,q}-\log B_{j,p})\},\\
 d'_j&=\lambda'_j+\log(J_{j,q}B_{j,q})-\log(J_{j+1,q}B_{j+1,q}).
 \end{aligned}
\]
Put $\varepsilon=.03/(qL)$. By \eqref{eq:ladderestimate},
$|\log B_{j,a}|\le\varepsilon/(1-\varepsilon)$. Hence
\[
  |\log(\lambda'_j/\widetilde L)|
       \le 2|\widetilde q|\varepsilon/(1-\varepsilon),
       \qquad |\lambda'_j-\widetilde L|<.061
\]
by \eqref{eq:peakparams}. Since $J_{j,q}=1/\lambda_j$,
integrating $1/\lambda$ from $\lambda_j$ to $\lambda_{j+1}$ gives
$|d'_j-\lambda'_j|\le1/(L-.5)+.061/(qL)<.013$.
Thus all outputs lie within $.13$ of $L$.

For any input $P$ within $.2$ of $L$ and any direction $V$ of
supremum norm one, the line $P+sV$ stays in the larger box for
$|s|\le.3$. Apply Cauchy's estimate in $s$ to each output minus
$L$ at $s=0$. Integrating the derivative bound along any segment
in the smaller box gives Lipschitz constant at most $.13/.3<1/2$
in supremum norm. This closed box is complete, so iteration from
the constant sequence $L$ converges uniformly in the parameter to a
unique fixed point, holomorphic in each coordinate.
For real parameters in the disk the fixed point is real and lies within
$.074$ of $\widetilde L$. By uniqueness it coincides with the
fixed point constructed with that parameter as center.

Finally, for a fixed $j$, the bounds on the pieces at $i\ne j$
are summable in $|i-j|$ independently of the index interval.
For each fixed piece the sums defining $E_i$ have uniformly
geometric tails by \eqref{eq:peake}. The preceding real-line
bounds, with exponential decay at either unbounded end, give
dominated convergence on that piece under coordinatewise limits.
This proves the last assertion of Lemma~\ref{lem:ladderestimate}.

\subsection{Recovering the scale and the masses}
Return to real parameters and take the fixed point on $1,\dots,N$ or on $1,2,\dots$. Write
$S_{j-1}=\sum_{i<j}L_i$. Equation~\eqref{eq:ladderupdate} gives
\begin{equation}\label{eq:ladderscale}
 \frac{R_{j,p}}{R_{j,q}}=gL_j^\beta\frac{B_{j,p}}{B_{j,q}}=C,\qquad
 u_j^b=C^q e^{-S_{j-1}}R_{j,q},\qquad
 \pi_j=L_j u_j^b/C^q=e^{-S_{j-1}}B_{j,q}.
\end{equation}
The middle equation fixes the common scale with precisely the required
ratios. Set
\[
 T(v)=\sum_i L_i k(v/u_i),\qquad
 H(t)=\delta T^{-1}(t)\quad(0<t<T(0+)).
\]
On a finite interval, continue $H$ by zero for $t\ge T(0+)$. This
temporary price has an atom at zero. In both cases
$\nu\{H\le\delta v\}=e^{-T(v)}$ for $v\ge0$. For any $Z\ge0$,
including a variable with an atom at zero, Tonelli gives
\[
     \av{(1+Z)^{-a}}
         =a\int_0^\infty(1+v)^{-a-1}\nu\{Z\le v\}\dd v .
\]
Apply this with $Z=H/(\delta u_j)$ and use
$T(u_jv)=S_{j-1}+F_j(v)$ to obtain
\begin{equation}\label{eq:laddermoments}
 \av{(1+H/(\delta u_j))^{-a}}=e^{-S_{j-1}}R_{j,a}
                               =C^{-a}u_j^b\qquad (a=p,q).
\end{equation}
In particular $x_j=K_{u_j}(H)=C^q u_j^{-b}(1+H/(\delta u_j))^{-q}$
has mean one by the case $a=q$. Raising to the power $\alpha$
and using $q\alpha=p$ gives $A(x_j)=u_j^{b(1-\alpha)}=\sqrt{u_j}$
by the case $a=p$. The barycenter is
$\sum_j\pi_j x_j=T(H/\delta)=\min(t,T(0+))$.
On the half-line $T(0+)=\infty$,
so the allocation is feasible and integration gives $\sum_j\pi_j=1$.
On a finite interval we have only a device for testing the dual.

\subsection{Counting critical points}
For the temporary price on $1,\dots,N$ write
\[
 \begin{aligned}
 \mathcal D_N(u)=D_H(u)
    &= C^p u^{-b}\av{(1+H/(\delta u))^{-p}}\\
    &=p C^p u^\tau\int_0^\infty (u+v)^{-q}e^{-T(v)}\dd v .
 \end{aligned}
\]
Differentiating the first expression gives
\[
 u\mathcal D_N'(u)=\tau\mathcal D_N(u)
                   -p C^p u^{-b}\av{(1+H/(\delta u))^{-q}} .
\]
Thus \eqref{eq:laddermoments} gives $\mathcal D_N(u_j)=1$ and
$u_j\mathcal D_N'(u_j)=\tau-p/C=0$. We claim that $\mathcal D_N'$
has at most $2N$ distinct positive zeros.

We use the following elementary zero bound twice. For $a>0$ and
distinct $v_i>0$, any nontrivial combination of $k$ functions
$(x+v_i)^{-a}$ has at most $k-1$ positive zeros, counted with
multiplicity. Indeed, every initial Wronskian reduces to a Vandermonde
in $(x+v_i)^{-1}$ upon removing the column factors $(x+v_i)^{-a}$
and the row factors $(-1)^h(a)_h$, with $(a)_h$ the rising factorial.
To infer the zero bound for $f_i(x)=(x+v_i)^{-a}$, divide by $f_1$
and differentiate. The product rule gives
\[
 W\big((f_2/f_1)',\ldots,(f_m/f_1)'\big)
       =W(f_1,\ldots,f_m)/f_1^m \qquad(2\le m\le k).
\]
The shorter family therefore again has nonvanishing initial
Wronskians. Induction and Rolle's theorem give the assertion.

In the integral for $\mathcal D_N$, substitute $v=ux$ before
differentiating. The power of $u$ becomes $\tau+1-q=-b$ and
$vT'(v)$ is bounded since $T$ is a finite sum. Differentiation
under the integral and a change back to $v$ give
\begin{equation}\label{eq:ladderzeros}
 u\mathcal D_N'(u)=p C^p u^\tau\int_0^\infty
    (u+v)^{-q}e^{-T(v)}[-b-vT'(v)]\dd v.
\end{equation}
The expression in brackets divided by $qv$ equals
\[
 \sum_i L_i u_i^q(v+u_i)^{-q-1}
              -b\int_0^\infty x^{q-1}(v+x)^{-q-1}\dd x .
\]
Here the integral equals $1/(qv)$, by the substitution $x/(v+x)$.
Suppose the difference vanished at $2N+1$ distinct positive
arguments $v$. Form a linear combination $P(x)$ of the corresponding
kernels $(v+x)^{-q-1}$ with $P(u_i)=P'(u_i)=0$ for every $i$.
There are $2N$ homogeneous conditions on $2N+1$ coefficients.
For any nonzero solution the zero bound makes these zeros exactly
double, with no others, so we may take $P$ positive elsewhere.
Taking the same combination of the asserted equalities gives
\[
     0=\sum_i L_i u_i^q P(u_i)
             =b\int_0^\infty x^{q-1}P(x)\dd x>0 ,
\]
a contradiction. Thus the input to the transform in
\eqref{eq:ladderzeros} has at most $2N$ sign changes. If there are
$k$ sign changes and the output has $k+1$ distinct zeros, take a
nontrivial combination of the corresponding kernels $(u+v)^{-q}$
vanishing at the $k$ changes. Each zero must be simple and there can
be no others. Choose the overall sign to agree with the input. The
integral of their product is strictly positive, yet it is a combination
of vanishing integrals by \eqref{eq:ladderzeros}. This proves the claim.

\subsection{One test in each gap}
Take $\xi=e^{-z/2}$. By \eqref{eq:ladderscale},
\[
 \mathcal D_N(u_j\xi)=\frac{p\xi^\tau}{R_{j,p}}
              \int_0^\infty(v+\xi)^{-q}e^{-F_j(v)}\dd v .
\]
For $v\ge1/(3q)$ comparison with $R_{j,p}$ bounds this contribution
by $(1+3q)^q e^{-D/2}<.16$. For $q\le3$ use $D>19.9$, and for
$q\ge3$ use $D\ge25$ and $q\log(1+3q)\le.39D$, as in the proof of
\eqref{eq:ladderconstants}.
For $v<1/(3q)$ we have $k(v)\ge e^{-1/3}>.716$. The earlier terms
lower $F_j$ by at most
$qv(L+1/4)\sum_{m\ge1}e^{-m(z-1/4)}<.01$.
Thus this contribution is at most
\[
 R_{j,p}^{-1}\xi^{-b}e^{-.716L_j+.01}
                         \le3Le^{-.216L+.2}<.001 .
\]
The point $u_j\xi$ lies between $u_{j+1}$ and $u_j$, or between zero
and $u_N$ in the last gap.

In addition to the $N$ stationary contacts, there is now a minimum
in each gap, including the last since $\mathcal D_N(0+)=\infty$.
This exhausts the bound of $2N$. Thus the function first decreases
and then increases in each gap read from left to right. Above $u_1$
it decreases to zero. In particular $\mathcal D_N\le1$ on $[u_N,\infty)$.

Let $N\to\infty$. The fixed points converge coordinatewise to the
half-line fixed point. Indeed every diagonal limit solves
\eqref{eq:ladderupdate} by the coordinatewise continuity of
Lemma~\ref{lem:ladderestimate}. Equation~\eqref{eq:ladderscale}
and geometric decay give convergence of $T(v)$ for each $v>0$ and
$u_N\to0$. Dominated convergence in the integral for $\mathcal D_N$
gives $D_H\le1$ everywhere. In any limiting gap and for
$v_1<v<v_2$ in its interior we have
$D_H(v)\le\max(D_H(v_1),D_H(v_2))$ by passage to the limit.
If $D_H(v)=1$, take the strict test point for one of $v_1,v_2$.
Every point on the opposite side of $v$ in the gap must then have
value one, contradicting analyticity and the strict test.
Above $u_1$ use monotonicity and analyticity. Finally
$\av{Hx_j}=u_j$ by \eqref{eq:laddermoments}, so Tonelli gives
$\av{tH}=\sum\pi_j u_j$. Primal and dual values agree, identifying
the constructed solution by Theorem~\ref{thm:var}.

To prove \eqref{eq:laddertail}, translate the half-line fixed point
so that index $j$ is at zero and let $j\to\infty$. By compactness
of the coordinate intervals and Lemma~\ref{lem:ladderestimate}, every
diagonal limit solves the same equations on $\mathbb Z$. The unique
two-sided fixed point is translation invariant, and the second
equation in \eqref{eq:ladderupdate} makes its two constant sequences
equal to the same number $\mathfrak l$. Hence $L_j,d_j$ converge to
$\mathfrak l$. The definitions of $d_j,L_j$ give both ratio limits.
Since $d_j/b\ge z-1/4>49$, this completes
Theorem~\ref{thm:ladder}.

\subsection{Proof of Theorem~\ref{thm:beta}}
The key consequence for the value is the bound
\begin{equation}\label{eq:laddervalue}
     0<\Delta(r)-E_0<8e^{-L-z},\qquad
             M(\beta)<\Delta(r)<M(\beta)+16e^{-L-z}.
\end{equation}
Indeed, by \eqref{eq:ladderscale}, \eqref{eq:ladderestimate} and
\eqref{eq:ladderbox},
\[
 1-\pi_1=\sum_{j\ge2}e^{-S_{j-1}}B_{j,q}
        \le\frac{1.01 e^{-L+1/4}}{1-e^{-L+1/4}}<2w .
\]
The first type contributes at most $1+E_0+3w^2$ to $\V/g^2$ by
\eqref{eq:typecap}--\eqref{eq:typecapnear}. All remaining types have
energy at most $u_2\le u_1e^{-z+1/4}\le e^{-z+1/4}$, so their
total contribution is at most
\[
              \frac{2w e^{-z+1/4}}{(1-e^{-1})^2}<7e^{-L-z}.
\]
As $w^2=e^{-D}e^{-L-z}$ and $D>19.9$, the first bound in
\eqref{eq:laddervalue} follows using \eqref{eq:betalower}.
The second follows since $0\le E_0-M\le3w^2$.

By \eqref{eq:Eestimate}, $qL\le z^2/2$ and
$\delta^{-1}\le\sqrt L\le z/2$,
\[
 0<\frac{\Delta(r)-E_0}{E_0}
    \le\frac{8qL}{.98\delta}e^{-z}
              <4z^3e^{-z}<10^{-14}.
\]
The last bound follows by monotonicity from $z=50$. Using
$\delta\beta\le1/8$ and $L>86.79$ in \eqref{eq:Eestimate} gives
$(1+10^{-14})E_0<3\cdot10^{-41}$. This and \eqref{eq:betalower}
prove \eqref{eq:tiny}. At either endpoint of the correlation
interval $L,z\to\infty$ by \eqref{eq:cutoffnotation} and the
lower bound on $z$ in Appendix~\ref{sec:betaproof}.
Equation~\eqref{eq:Eestimate} now gives
$\Delta(r)\sim\delta\beta e^{-L}/L$ as asserted.

\section{The correlation of maximum limiting gain}\label{sec:peak}

We now use the full system of optimality equations to study the gain
as a function of the correlation. The value estimate of
Theorem~\ref{thm:beta} alone would give no derivative control. The
key is to retain a relative error estimate on a small complex disk
about each real parameter.

Use $\beta=r/(1+r)$ as coordinate and set
\[
 G(\beta)=\Delta\big(\beta/(1-\beta)\big)=\V/g^2-1 .
\]
We use $C,g,L=L_0,z,D$ as in \eqref{eq:cutoffnotation}.
The limit defining the gain has already been taken with $r$ fixed.

\begin{theorem}\label{thm:peak}
The positive function $G$ is real analytic on $(0,1/2)$ and
\[
                   (\log G)''(\beta)\le-\tfrac12 L q^3 .
\]
In particular $\Delta$ has a unique maximum at an interior
correlation $r_{\max}$, is strictly increasing to its left and
strictly decreasing to its right.
\end{theorem}

\begin{corollary}[Computer-assisted]\label{cor:peak}
With $\beta_{\max}=r_{\max}/(1+r_{\max})$,
\[
 \begin{gathered}
 .326080876611<\beta_{\max}<.326080876617,\qquad
 .48385758067<r_{\max}<.48385758069,\\
 2.588937865411316960
       <10^{41}\Delta(r_{\max})<2.588937865411316962 .
 \end{gathered}
\]
\end{corollary}

\subsection{Curvature of the leading term}
We use the positive integral for $M$ in \eqref{eq:peakM}. Write $A_0=\log L$ and $B=4+3/\delta+\log L$. Euler's product gives
\[
 A_0=\frac{\log2}{\beta}+2-\gamma_{\rm E}
          +\sum_{k\ge2}\frac{2^k-\zeta(k)}{k}\beta^{k-1}.
\]
Thus $A_0''\ge2\log(2)q^3$. Also
$A_0'=q(2/\delta+\psi(\alpha)-A_0)$ with $\psi=(\log\Gamma)'$,
so $|A_0'|\le qB$ since $|\psi|\le2$ on $[1/2,1]$.
We have $11<B\le5\sqrt L$ by \eqref{eq:ladderscalar}.
For $F(\beta,t)=Le^t+\beta t$ and $Y=Le^t$ we have
\[
 F_{\beta\beta}=Y((A_0')^2+A_0''),\qquad
 F_{\beta t}=Y A_0'+1,\qquad F_{tt}=Y.
\]
The term $Y(A_0')^2$ cancels in the Schur complement, giving
\[
 F_{\beta\beta}-F_{\beta t}^2/F_{tt}
         =Y A_0''-2 A_0'-1/Y\ge Lq^3 ,
\]
since $10q\sqrt L+1/L<(2\log2-1)Lq^3$ for $L>86.79$, $q>2$.

On any compact parameter interval take $c=\min Lq^3$. Then
$F-c\beta^2/2$ is jointly convex for $t\ge0$, so the integral in
$t$ of its negative exponential is log concave. For completeness,
let $f_0,f_1$ denote the integrands at any two parameters in the
interval and $I_i=\int_0^\infty f_i(t)\dd t$. Equating the distribution
functions of $f_i/I_i$ gives an increasing map $T$ with
$f_1(T(t))T'(t)=(I_1/I_0)f_0(t)$.
At parameter fraction $s$, evaluate the intermediate integrand at
$(1-s)t+sT(t)$. It is at least $f_0(t)^{1-s}f_1(T(t))^s$, and
the Jacobian is $(1-s)+sT'(t)\ge T'(t)^s$. The product is at least
$(I_1/I_0)^s f_0(t)$, giving the lower bound $I_0^{1-s}I_1^s$
upon integration. Multiplying by the log concave factor $\delta\beta$
shows that $e^{c\beta^2/2}M(\beta)$ is log concave throughout
the interval. Shrinking the interval to the point proves
\begin{equation}\label{eq:peakcurvature}
                       (\log M)''\le-Lq^3 .
\end{equation}

\begin{lemma}\label{lem:peakdisk}
At any real center $\beta\in(0,1/2)$ put $\rho=(20 q L B)^{-1}$.
On $|\widetilde\beta-\beta|\le\rho$ the functions $G$ and $M$ extend
holomorphically, $M$ has no zeros and
\begin{equation}\label{eq:peakerror}
             |G/M-1|\le E:=20000q^2L^3\delta^{-1}e^{-z}.
\end{equation}
The right side is evaluated at the real center of the disk.
\end{lemma}

To deduce Theorem~\ref{thm:peak}, note that $E<10^{-7}$ and
\[
 \frac{4E}{\rho^2 Lq^3}
        =32\,000\,000\,qL^4 B^2\delta^{-1}e^{-z}<1/2 .
\]
For $q\ge3$ substitute $q\le\sqrt z$, $L\le z^{3/2}/2$,
$\delta^{-1}\le3$, $B\le13+\tfrac32\log z$. For $q\le3$ use
$L\le1.5z$, $\delta^{-1}\le\sqrt{1.5z}$, $B\le5\sqrt{1.5z}$.
The resulting bounds decrease from $z=50$, where the displayed ratio
is bounded by $.05$ and $.01$, respectively. Now
$|\log(G/M)|\le2E$, and Cauchy's estimate bounds the second derivative
at the center by $4E/\rho^2$. Combine with \eqref{eq:peakcurvature}.
Theorem~\ref{thm:beta} gives $G\to0$ at both endpoints. Strict log
concavity and the monotone change of coordinate give the result.

\subsection{The extra exponential factor at the first type}
We prove Lemma~\ref{lem:peakdisk}. Use the half-line fixed point
and the notation of \eqref{eq:peakpaths} for the continuation given
by Lemma~\ref{lem:ladderestimate}. The first type has no predecessors.
With $t_a=\widetilde a/\widetilde q$ we exploit this to prove
\begin{equation}\label{eq:peakfirst}
        |B_{1,a}-1+Q(t_a,\lambda_1)|\le500qL^2e^{-L-z}.
\end{equation}
In \eqref{eq:peakpaths} subtract the integral retaining only the first
term in the exponent in global coordinates. The subtracted integral
divided by $J_{1,a}$ is $1-Q(t_a,\lambda_1)$. Indeed the paths in
the first coordinate $y=x+r_{i1}$ join end to end, and the integrand
is single-valued and exponentially decreasing towards the left in
$\Re y<0$. A closing vertical segment at the far left costs
$O_r(i e^{-(i-1)(z-.51)})$.
To see exactly what remains, put
$U_i(x)=\sum_{\ell\ge2}\lambda_\ell k_c(x+r_{i\ell})$ on $\mathcal C_i$.
The constants $S_{1i}$ cancel the subtractions in $E_i$, so
\[
 \begin{aligned}
 &J_{1,a}\big(B_{1,a}-1+Q(t_a,\lambda_1)\big)\\
 &\qquad=\sum_{i\ge1}\int_{\mathcal C_i}
 W_a(y)e^{-\lambda_1 k_c(y)}\big(e^{-U_i(x)}-1\big)\dd x,
 \qquad y=x+r_{i1}.
 \end{aligned}
\]

On $\mathcal C_1$ we have $U_1=E_1$, with
$|E_1(x)|\le4Le^{-2(L-.5)}|e^{-\widetilde q x}|$ and
$|1-e^{-E_1}|\le1.01|E_1|$. For real $e^x\ge1/(3q)$, use
$|e^{-\widetilde q x}|\le1.01(3q)^q$ and \eqref{eq:peakreal}.
The normalized difference is at most $10Le^{-2L+1}(3q)^q$,
less than $30Le^{-L-z}$ by \eqref{eq:ladderconstants} and $D=L-z$.
On the smaller side including the connector, use
$|W_a(x)|\le2qe^{\Re x}$ to get
\[
 \int |W_a(x)e^{-\widetilde q x}|\,|dx|
                                 \le6q e^{(q-1)z/2}.
\]
Here the connector has length at most $.51/q$. Multiplying by the
bound $e^{-.716L+.51}$ for the central exponential gives a normalized
cost at most $50qL^2e^{-1.716L-z/2+1.51}<qL^2e^{-L-z}$.

For $i\ge2$ we have $\Re y\le-z/2+.76$,
$|W_a(y)|\le1.01q e^{\Re y}$ and
$|e^{-\lambda_1 k_c(y)}|\le e^{-L+.51}$. Write $U=U_i(x)$.
Then $|e^{-U}|\le2$ by \eqref{eq:peake}--\eqref{eq:peakreal},
since intervening indices contribute constants of real part at least
$L-.5$ up to the bounded remainders. For $i=2$ we need only bound
the integral of $e^{\Re x}|1-e^{-U}|$. On $\Re x\le0$ use
$3e^{\Re x}$. On $\Re x\ge0$ the geometric tail and central term
give $|U|\le3Le^{-\Re(\widetilde q x)}$, so
$|1-e^{-U}|\le|U|\max(1,|e^{-U}|)$ bounds this side by $10L$ after
integration, including the connector. The two sides cost less than
$12L$. Restoring $|e^{r_{21}}|\le e^{-z+.51}$ and the other factors
gives at most $80qL^2 e^{-L-z}$ after normalization. For $i\ge3$
use $|1-e^{-U}|\le3$ and
$\int_{\mathcal C_i}e^{\Re y}|dx|\le3e^{z/2-(i-1)(z-.51)}$.
Summation proves \eqref{eq:peakfirst}.

At the fixed point \eqref{eq:peakgamma} gives
$|Q(t_a,\lambda_1)|\le3e^{-L+.5}$. Since
$500qL^2e^{-z}\le125z^4e^{-z}<.01$, the last bound and the
first update in \eqref{eq:ladderupdate} give
\[
       |B_{1,a}-1|\le6e^{-L},\qquad
       |\lambda_1-\widetilde L|\le14qLe^{-L}.
\]
The derivative of $Q(t_a,\lambda)$ in $\lambda$ has modulus
$|e^{-\lambda}\lambda^{t_a-1}/\Gamma(t_a)|\le5e^{-L}$ along the
joining segment, so
\[
        |B_{1,a}-1+Q(t_a,\widetilde L)|\le600qL^2 e^{-L-z}.
\]

\subsection{Recovering the gain}
By \eqref{eq:ladderscale} and \eqref{eq:ladderupdate}, at real
parameters
\[
 \frac{\pi_j u_j}{g^2}
       =e^{-(1+2\beta)S_{j-1}}B_{j,p}^2 B_{j,q}^{-\delta}.
\]
Continue the right side with complex parameters and
$S_{j-1}=\sum_{i<j}\lambda_i$. The sum of absolute values for $j\ge2$
is at most $10e^{-L-z}$ by \eqref{eq:ladderestimate} and
$\Re((1+2\widetilde\beta)\lambda_i)\ge L+z-1.01$.
Thus the sum minus one continues $G$. The first term satisfies
\[
 \left|B_{1,p}^2 B_{1,q}^{-\widetilde\delta}-1-
    \big(\widetilde\delta e^{-\widetilde L}
                -2Q(\widetilde\alpha,\widetilde L)\big)\right|
       \le4000qL^2 e^{-L-z},
\]
since terms of degree at least two in $B_{1,a}-1$ cost at most
$1000e^{-2L}$. Indeed $|\widetilde\delta|<1$, so the absolute values
of the coefficients of $(1+x)^{-\widetilde\delta}$ are at most one.
With $s=6e^{-L}$ the total nonlinear contribution is bounded by
$4s^2/(1-s)$. The parentheses equal $M$ by analytic continuation
of \eqref{eq:peakM}. The integral factor in the $y$-formula differs
from one by at most $2/L$, by differentiation in $y$ and
$|1+y/\widetilde L|\ge1$, $|\arg(1+y/\widetilde L)|<.001$.
Thus $|M|\ge.8\delta e^{-L}/(qL)$. Division gives
\eqref{eq:peakerror}, completing the proof of Lemma~\ref{lem:peakdisk}.

\subsection{Enclosing the maximizer}
We finish with the proof of Corollary~\ref{cor:peak}. All decimal
inputs below are rational. For reproducibility the interval
calculations use real balls in Arb \cite{Arb} via python-flint 0.9.0 at
768 bits. The calculation is implemented in
\texttt{check\_reserve\_peak.py}. The verification programs are
included as comments after the end of the article in the source
file, with extraction instructions. Define
\[
  l=.326080876611,\qquad h=.326080876617,\qquad
  x_0=.32608087661411621,\qquad d=10^{-14}.
\]
For an interval or a point $x$, evaluate in order
\[
 \delta=1-2x,\quad q=1/x,\quad
 L=(2/(\delta\Gamma(1-x)))^q,\quad z=2xL,\quad
 B=4+3/\delta+\log L ,
\]
then $\rho,E$ by Lemma~\ref{lem:peakdisk}. On $[l,h]$ this gives
\begin{equation}\label{eq:peakinterval}
 \begin{gathered}
 86.79<L<87,\quad 56.60<z<56.61,\quad L-z>30.18,\quad
 3<q<3.07,\quad .34<\delta<.35,\\
 E<10^{-13},\qquad \rho>10^{-5},\qquad 2E/\rho<1.677\cdot10^{-8}.
 \end{gathered}
\end{equation}
Cauchy's estimate bounds $|(\log G-\log M)'|$ by $2E/\rho$.
Put $s(x)=(\log M(x+d)-\log M(x))/d$, using $M=\delta e^{-L}-2Q(\alpha,L)$
from \eqref{eq:peakM} at each point with the regularized upper gamma
function. The resulting enclosures are
\[
 \begin{gathered}
  2.535<10^8s(l)<2.536,\qquad
  -2.346<10^8s(h-d)<-2.345,\\
  \max(|s(x_0)|,|s(x_0-d)|)<10^{-10}.
 \end{gathered}
\]
Concavity of $\log M$ and the derivative error bound give
\[
 (\log G)'(l)\ge s(l)-2E/\rho>0,\qquad
 (\log G)'(h)\le s(h-d)+2E/\rho<0 ,
\]
with $E,\rho$ taken at the respective endpoints.
Theorem~\ref{thm:peak} and $r=\beta/(1-\beta)$
give the first two enclosures of the corollary.

For the value, \eqref{eq:laddervalue} gives the two-sided real
estimate $M\le G\le M+16e^{-L-z}$ throughout the parameter range.
The two secants at $x_0$ bound $|(\log M)'(x_0)|$ by $10^{-10}$.
Since every point in $[l,h]$ is within $4\cdot10^{-12}$ of $x_0$,
concavity gives
\[
 M(x_0)\le\max G\le M(x_0)e^{4\cdot10^{-22}}
                         +16\max_{[l,h]}e^{-L-z}.
\]
The same ball evaluations give
\[
   2.58893786541131696080<10^{41}M(x_0)<2.58893786541131696081
\]
and $16e^{-L-z}/M(x_0)<5\cdot10^{-21}$ on the interval.
Substitution proves the last enclosure of Corollary~\ref{cor:peak}.

A second evaluation avoids the incomplete gamma function. In the
$y$-integral of \eqref{eq:peakM}, the Taylor polynomials of degrees
$79$ and $80$ for $(1+y/L)^{-1-\beta}$ bracket the integrand factor
for every $y\ge0$, by the sign of the Taylor remainder. Integration
against $e^{-y}\dd y$ cancels the factorials. The successive terms
start at $a_0=1$ and satisfy $a_j=-(j+\beta)a_{j-1}/L$. Using these
bounds at the same secant endpoints and at the center gives the
same enclosures for the peak. This calculation is included as
\texttt{check\_positive\_integral.py}.

\section{A direct Gaussian proof of assignment concavity}
\label{sec:directgram}

Here we give the Gaussian argument for the input to
Proposition~\ref{prop:weightedP}. We include the details to make
the proof independent of spherical limit theorems. We use
$\gamma_\Sigma$ for Gaussian surface measure and the notation
of Section~\ref{sec:weighted}, now with $m$ assignment sites.

\subsection{A divergence estimate in a Hessian weight}
Use the Gaussian adjoint $D_i^*=x_i-\partial_i$ in $\R^d$. For an
antisymmetric matrix field $A$ put
\[
                  (\delta A)_i=\sum_j D_j^* A_{ij}.
\]
Such a divergence is Gaussian divergence-free in the sense that
$\sum_i D_i^*(\delta A)_i=0$. Matrix inner products below are
Frobenius inner products.

\begin{lemma}\label{lem:hessian}
Let $H=\nabla^2\phi$ be smooth with $aI\le H\le bI$ for constants
$0<a\le b<\infty$. Suppose $w=\delta A_0$ with $A_0$ smooth,
compactly supported and antisymmetric. For any constant matrix $B$,
\begin{equation}\label{eq:hessian}
 \left(\int w^\top H Bx\dd\gamma\right)^2
     \le\int w^\top H w\dd\gamma\ \int\operatorname{tr}(B^\top H B)\dd\gamma .
\end{equation}
\end{lemma}

\begin{proof}
Minimize $\int\operatorname{tr}(A^\top H A)\dd\gamma$ over
antisymmetric $L^2(\gamma)$ fields with $\delta A=w$ in the
sense of distributions.
The admissible set is a nonempty closed affine subspace and the
weighted norm is equivalent to the usual one. Let $A$ be the unique
minimizer. Put $M(A)=HA+AH$. For every smooth compactly supported
alternating three-tensor $T$, the perturbation
$(\delta T)_{ij}=\sum_k D_k^* T_{ijk}$ preserves the constraint.
The derivative in this direction pairs $M(A)$ with $\delta T$,
since $M(A)$ is twice the antisymmetric part of $HA$. Hence
\begin{equation}\label{eq:dM}
 dM(A)=0,\qquad (dS)_{ijk}=\partial_i S_{jk}+
                             \partial_j S_{ki}+\partial_k S_{ij}.
\end{equation}
The central estimate is
\begin{equation}\label{eq:potential}
                   \int\operatorname{tr}(A^\top H A)\dd\gamma\le\int w^\top H w\dd\gamma .
\end{equation}

\subsubsection*{An integration identity}
Temporarily let $A$ be any smooth compactly supported antisymmetric
field and $w=\delta A$. Two integrations by parts give
\begin{equation}\label{eq:two-ibp}
 \int w^\top H w\dd\gamma=\int\operatorname{tr}(A^\top H A)\dd\gamma+
     \int\sum_{i,j,k,l}H_{ij}\partial_l A_{ik}\partial_k A_{jl}\dd\gamma .
\end{equation}
Indeed, move $D_k^*$ from $A_{ik}$ to $H_{ij}w_j$. The derivative
of $H$ drops out by symmetry in $i,k$. Use
$\partial_k w_j=A_{jk}+\sum_l D_l^*\partial_k A_{jl}$ and move the
last adjoint onto $H_{ij}A_{ik}$. The derivative of $H$ now drops
out by symmetry in $j,l$.

\subsubsection*{The sign of the three-index terms}
At a fixed point choose a constant orthogonal change of coordinates
diagonalizing $H$ there and call its eigenvalues $h_i$. Terms with
$k=l$ in the last sum give $\sum_{i,k}h_i(\partial_k A_{ik})^2$.
The other nonzero terms group into triples $i<j<k$. Put
\[
 x=\partial_i A_{jk},\qquad y=\partial_j A_{ki},\qquad
 z=\partial_k A_{ij}.
\]
The contribution of this triple is $-Q(x,y,z)$, where
\[
    Q(x,y,z)=2(h_i yz+h_j zx+h_k xy).
\]
On the other hand
\[
 (dM(A))_{ijk}=(h_j+h_k)x+(h_k+h_i)y+(h_i+h_j)z .
\]
To check the cancellation of the derivatives of $H$, the terms from
$\partial_i(H_{jr}A_{rk})$ and $\partial_j(A_{kr}H_{ri})$
cancel for each $r$ by $\partial_i H_{jr}=\partial_j H_{ri}$ and
$A_{rk}=-A_{kr}$. The other terms cancel cyclically.

The matrix of $Q$ has trace zero and determinant $2h_ih_jh_k>0$,
hence one positive and two negative eigenvalues. For $e=(1,1,1)$,
$Q(e)=2(h_i+h_j+h_k)>0$. Its polarized product with $e$ is
exactly $(dM(A))_{ijk}$. The orthogonal complement of $e$ for
this polarized form is negative definite. Splitting off the $e$
component therefore gives
\[
           Q(x,y,z)\le\frac{|(dM(A))_{ijk}|^2}{2(h_i+h_j+h_k)}.
\]
This pointwise calculation is invariant under the chosen orthogonal
change. Thus \eqref{eq:two-ibp} implies
\begin{equation}\label{eq:coercive}
 \int\operatorname{tr}(A^\top HA)\dd\gamma\le
 \int(\delta A)^\top H(\delta A)\dd\gamma+
       \frac1{6a}\int\sum_{i<j<k}|(dM(A))_{ijk}|^2\dd\gamma.
\end{equation}

\subsubsection*{Passage to the minimizer}
For the minimizing field we know only $A,\delta A,dM(A)\in L^2(\gamma)$.
Multiply by a cutoff equal to one on $B_R$ and zero off $B_{2R}$ with
gradient $O(1/R)$. All three quantities converge in $L^2(\gamma)$ because
the new terms are bounded by a constant times $|A|/R$.
For fixed cutoff, convolve with smooth compactly supported mollifiers.
On compact sets the Gaussian and Lebesgue norms are equivalent.
For clarity, the commutator of $f\partial_i$ with convolution by
$\eta_\eps$ has the form
\[
 \int(f(x)-f(y))(\partial_i\eta_\eps)(x-y)u(y)\dd y+
 \int\eta_\eps(x-y)(\partial_i f)(y)u(y)\dd y .
\]
It is bounded uniformly on $L^2$ by the local Lipschitz bound and
$\int |x||\nabla\eta_\eps(x)|\dd x=O(1)$. It tends to zero on smooth
inputs, hence on all of $L^2$ by density. The zero-order commutators
converge directly. This proves simultaneous approximation for the two
first-order operators in \eqref{eq:coercive}. Apply that inequality
and use \eqref{eq:dM} to obtain \eqref{eq:potential}.

Finally integration by parts, with the same third derivative
cancellation, gives
\[
                   \int w^\top H Bx\dd\gamma=\int\operatorname{tr}(A^\top H B)\dd\gamma .
\]
One can insert cutoffs before integrating. Their gradient terms are
bounded by a constant times $\|A\|_2$ times the square root of a
Gaussian tail. Cauchy--Schwarz and \eqref{eq:potential} give
\eqref{eq:hessian}.
\end{proof}

\subsection{Traces on the facets of an affine partition}
Assume for the moment that the $m$ vectors are affinely independent
in dimension $d=m-1$. Let
\[
 \phi(x)=\max_i(v_i\cdot x+z_i),\qquad
 d_{ij}=v_i-v_j,\quad l_{ij}=|d_{ij}|,\quad n_{ij}=d_{ij}/l_{ij}.
\]
Write $\Gamma_{ij}$ for the common winning facet, with $n_{ij}$
pointing into cell $i$. As a matrix measure the Hessian of $\phi$ is
\[
               \sum_{i<j}l_{ij}n_{ij}n_{ij}^{\top}\dd\ell_{ij},
\]
where $\ell_{ij}$ is Lebesgue surface measure on the facet. This follows
by differentiating the piecewise constant gradient. Smooth $\phi$
with a compactly supported nonnegative mollifier and add
$\eps |x|^2/2$. For each fixed smoothing scale the Hessian is bounded
above and uniformly positive. Pass to the limit in
Lemma~\ref{lem:hessian} for fixed $w=\delta A_0$. The term without
compact support converges too, since the convolved Gaussian densities
on finitely many facets have a common Gaussian tail bound.

In the Hilbert space
$\mathcal H=\bigoplus_{i<j} L^2(\Gamma_{ij},l_{ij}\dd\gamma_\Sigma)$ set
$Y_{ij}(x)=n_{ij}\cdot Bx$ and $\tau(w)_{ij}=n_{ij}\cdot w$. Then
\begin{equation}\label{eq:trace-H}
 |\langle\tau(w),Y\rangle_{\mathcal H}|^2
 \le\|\tau(w)\|_{\mathcal H}^2
           \sum_{i<j}l_{ij}\gamma_\Sigma(\Gamma_{ij})|B^\top n_{ij}|^2 .
\end{equation}

\begin{lemma}\label{lem:traces}
The orthogonal complement of the traces $\tau(\delta A_0)$ in $\mathcal H$
is precisely
\[
       \left\{\left(\frac{\xi_i-\xi_j}{l_{ij}}\right)_{i<j}
                                             :\ \xi\in\R^m\right\}.
\]
Consequently, for every constant matrix $B$,
\begin{equation}\label{eq:facets}
 \min_{\xi}\sum_{i<j}\frac1{l_{ij}}\int_{\Gamma_{ij}}
       (d_{ij}\cdot Bx+\xi_i-\xi_j)^2\dd\gamma_\Sigma
 \le\sum_{i<j}\frac{\gamma_\Sigma(\Gamma_{ij})}{l_{ij}}|B^\top d_{ij}|^2.
\end{equation}
\end{lemma}

\begin{proof}
The displayed differences are orthogonal by zero Gaussian flux
through the boundary of each cell. Conversely, in a ball meeting only
the relative interior of a facet with normal $n$, take a unit tangent
$t$ and put $A_0=f(nt^\top-tn^\top)$ for a smooth test function $f$
in the ball. There $n\cdot w=D_t^*f$. Orthogonality forces all
distributional derivatives along the facet to vanish, since $D_t^*$
is the Gaussian adjoint of the tangential derivative. Thus the
component on each connected facet is constant, say $r_{ij}$, with
$r_{ji}=-r_{ij}$ in the opposite orientation.

Every three labels have a common codimension-two winning face with
exactly these three scores tied in its relative interior. Indeed one
can use all the score differences with a fixed label as coordinates.
In a ball about a relative interior point choose $n$ normal to one
of the three facets and $\nu$ its outward conormal at this face.
Take $A_0=f(n\nu^\top-\nu n^\top)$, with $f\ge0$ supported in the
ball and positive at the point. The flux on this facet is the integral
of $D_\nu^*f$, equal to the negative Gaussian surface integral of
$f$ on the codimension-two face, hence nonzero. The three fluxes
oriented cyclically are equal by zero flux in each cell. Orthogonality
then implies $l_{ij}r_{ij}+l_{jk}r_{jk}+l_{ki}r_{ki}=0$.
On a complete graph these triangle equations imply
$l_{ij}r_{ij}=\xi_i-\xi_j$, by fixing one base vertex. For $m=2$
the only facet is a point and the assertion holds directly.

The squared distance of $Y$ to this complement is the squared norm
of its projection onto the closure of the traces. Bound it by
\eqref{eq:trace-H} to obtain \eqref{eq:facets}.
\end{proof}

\subsection{Differentiation of the assignment value}
Let all $p_i>0$ and assume $V:\R^{m-1}\to E$ invertible, so that
$C$ is positive definite on $E$. Restrict offsets to $E$. The
function minimized in the definition of $F$ is coercive there since
it is at least $\max_i z_i-p\cdot z$. The gradient of the expected
maximum in $z$ consists of the winning probabilities. Its Hessian is
\begin{equation}\label{eq:assignJ}
 J=\sum_{i<j}\frac{\gamma_\Sigma(\Gamma_{ij})}{l_{ij}}
                         (e_i-e_j)(e_i-e_j)^\top .
\end{equation}
To obtain this formula, displace the equality hyperplane of scores
$i,j$ by a change of offsets. The normal speed is the difference of
the changes divided by $l_{ij}$. Higher ties have zero facet measure.
Equivalently, pull back the distributional Hessian of the maximum
on $E$ by the invertible score map and use coarea. All facets have
positive measure, so $J>0$ on $E$. There is a unique minimizing
offset with masses $p_i$. Gaussian convolution on $E$ gives smoothness
in the offset and in the positive definite covariance. The implicit
function theorem gives smoothness of the minimizing offset.

In what follows $J$ is evaluated at this offset and inverses are on
$E$. For the affine assignment the matrix of first moments has rows
$\int_{A_i}x^\top\dd\gamma$, hence equals $JV$ by integration by parts
on the facets. In particular
\begin{equation}\label{eq:Fder}
 F=\operatorname{tr}(JC),\qquad F_p=-z,\qquad F_{pp}=-J^{-1},\qquad
                   D_C F[H]=\tfrac12\operatorname{tr}(JH).
\end{equation}
For the last identity, a variation $\dot V$ contributes
$\operatorname{tr}((JV)^\top\dot V)$, since the offset derivative vanishes at the
minimum. This equals half the trace pairing with
$\dot V V^\top+V\dot V^\top$.

\begin{proposition}\label{prop:covconcave}
For fixed $p$, $F(p,C)$ is concave on the positive semidefinite cone.
\end{proposition}

\begin{proof}
First work on $E$ under the nondegeneracy assumptions above. Every
affine covariance variation has the form
\[
 C_t=V(I+tB)V^\top,\qquad V_t=V(I+tB)^{1/2},\qquad B=B^\top .
\]
Use the trial offsets $z_t=z+t\xi/2$. The function
$\E\max_i((V_tG)_i+z_{t,i})-p\cdot z_t$ touches $F(p,C_t)$ from above
at $t=0$. Its second derivative there is
\[
 \frac14\left[-\operatorname{tr}(JVB^2V^\top)+
 \sum_{i<j}\frac1{l_{ij}}\int_{\Gamma_{ij}}
        (d_{ij}\cdot Bx+\xi_i-\xi_j)^2\dd\gamma_\Sigma\right].
\]
Indeed $V_0''=-VB^2/4$ gives the first term by the first moment
formula. Across a facet the jump of the first score derivative is
$(d_{ij}\cdot Bx+\xi_i-\xi_j)/2$. The speed in the expanding direction
of cell $i$ is this same jump divided by $l_{ij}$. Their product
gives the second term. The formula follows rigorously by the affine
change of variables to score space and distributional differentiation
of the maximum there. The transformed Gaussian densities and their
derivatives for small $t$ are dominated by a common Gaussian times a
polynomial. The distributional Hessian has only the facet terms
computed above.

The first trace is exactly the right side of \eqref{eq:facets}.
Taking the infimum over $\xi$ proves the desired concavity along this line,
$\mathrm d^2 F(p,C_t)/\mathrm dt^2|_{t=0}\le0$.

For extension to the boundary it is useful to record the dual identity
\begin{equation}\label{eq:Fdual}
 F(p,V)=\sup\big\{\E[g(G)\cdot VG]:\
        g\ \text{simplex-valued},\ \E g=p\big\}.
\end{equation}
The pointwise maximum bounds the right side from above after subtraction
of $p\cdot z$. Conversely, at an interior $p$ the right side is a
bounded concave function of the masses. A supporting affine majorant
with slope $-z$ shows that the unconstrained supremum for the scores
$VG+z$ is the constrained value plus $p\cdot z$. At zero masses
delete the corresponding labels, or send their offsets to $-\infty$
and use dominated convergence. This proves the identity including
singular covariances. Coincident labels can be merged and their
assigned probabilities split again in fixed proportions.

The value depends continuously on $p$ by transferring the excess
mass between coordinates in \eqref{eq:Fdual}. In detail, a transfer
of total mass $\delta$ changes $g$ by at most $2$ in pointwise
$\ell^1$ norm and by $2\delta$ in integrated $\ell^1$ norm, so its
cost is $O(\sqrt\delta)$ by Cauchy--Schwarz on bounded covariance
sets. For continuity in $C$ use a common standard Gaussian with the
continuous matrix square root in the score space. Approximation
gives concavity on the closed cone in $E$. Finally, centring the
score vector replaces $C$ by its compression to $E$, a linear
operation, proving the assertion for general covariances.
\end{proof}

\clearpage
\renewcommand{\RunningHead}{References}

\end{document}